\documentclass{amsbook}
\usepackage[T1]{fontenc}
\usepackage{lmodern}
\usepackage{amssymb,mathtools,bm,mathrsfs}
\usepackage{booktabs,array,longtable,enumitem}
\usepackage{microtype}
\usepackage[hidelinks,hypertexnames=false]{hyperref}
\hypersetup{
 pdftitle={Geometric Analysis on Spaces of Harmonic Fields},
 pdfauthor={Kazunori Ando, Hyeonbae Kang, Yoshihisa Miyanishi, Mihai Putinar},
 pdfsubject={Polynomial invariance, spectral inequalities, and approximation},
 bookmarksnumbered=true,bookmarksopen=false}
\allowdisplaybreaks[2]
\newtheorem{theorem}{Theorem}[chapter]
\newtheorem{proposition}[theorem]{Proposition}
\newtheorem{lemma}[theorem]{Lemma}
\newtheorem{corollary}[theorem]{Corollary}

\theoremstyle{definition}
\newtheorem{definition}[theorem]{Definition}
\newtheorem{example}[theorem]{Example}
\newtheorem{question}[theorem]{Question}
\theoremstyle{remark}
\newtheorem{remark}[theorem]{Remark}
\numberwithin{equation}{chapter}
\newcommand{\R}{\mathbb R}
\newcommand{\C}{\mathbb C}
\newcommand{\Sph}{\mathbb S}
\newcommand{\Om}{\Omega}
\newcommand{\Ga}{\Gamma}
\newcommand{\dd}{\,d}
\newcommand{\tr}{\operatorname{tr}}
\newcommand{\Tr}{\operatorname{Tr}}
\newcommand{\ran}{\operatorname{ran}}

\newcommand{\Ker}{\operatorname{Ker}}
\newcommand{\rank}{\operatorname{rank}}
\newcommand{\dist}{\operatorname{dist}}
\newcommand{\diver}{\operatorname{div}}
\newcommand{\curl}{\operatorname{curl}}
\newcommand{\diag}{\operatorname{diag}}
\newcommand{\CBA}{C_{\mathrm{BA}}}
\newcommand{\Pcal}{\mathcal P}
\newcommand{\Hcal}{\mathcal H}
\newcommand{\K}{\mathcal K}
\newcommand{\SL}{\mathcal S}

\newcommand{\cG}{\mathcal G}
\newcommand{\cMon}{\mathscr M}

\newcommand{\Kop}{\mathbb K}
\newcommand{\FF}{\mathcal F}
\newcommand{\Schat}[1]{\mathfrak S_{#1}}
\newcommand{\weakS}[1]{\mathfrak S_{#1,\infty}}
\newcommand{\cB}{\mathcal B}
\newcommand{\cM}{\mathcal M}
\newcommand{\cD}{\mathcal D}

\newcommand{\eps}{\varepsilon}

\newcommand{\norm}[1]{\lVert #1\rVert}
\newcommand{\abs}[1]{\lvert #1\rvert}
\newcommand{\ip}[2]{\langle #1,#2\rangle}

\makeatletter
\renewcommand{\maketitle}{%
  \par\thispagestyle{empty}%
  \begingroup
    \topskip\z@skip\null\vfil
    {\LARGE\bfseries\centering
      \openup\medskipamount
      \@title\par\vspace{24pt}%
      \def\and{\par\medskip}%
      \mdseries\authors\par\bigskip}%
    \vfil
    Author address: \@setaddresses
    \bigskip\vfil\vfil\vfil
  \endgroup
  \cleardoublepage
}
\renewenvironment{abstract}{%
  \cleardoublepage\thispagestyle{plain}%
  \let\@makefnmark\relax
  \let\@thefnmark\relax
  \ifdefined\H@@footnotetext\let\@footnotetext\H@@footnotetext\fi
  \@footnotetext{\textit{\subjclassname.}\enspace\@subjclass\@addpunct.}%
  \@footnotetext{\textit{\keywordsname.}\enspace\@keywords\@addpunct.}%
  \normalsize\chaptermark{Abstract}\@afterindenttrue
  \null\vskip 1.5pc\@makeschapterhead{Abstract}\@afterheading\indent
}{\par\clearpage}
\makeatother

\newcommand{\topicmark}[1]{%
  \hypertarget{topic.#1}{}\label{idx:#1}%
}
\newcommand{\topicpage}[1]{%
  \hyperlink{topic.#1}{\pageref*{idx:#1}}%
}

\makeatletter
\newcommand{\memoirpart}[2]{%
  \cleardoublepage\thispagestyle{empty}\markboth{}{}%
  \refstepcounter{part}%
  \def\@currentlabelname{#1}%
  \addcontentsline{toc}{part}{\partname\ \thepart.\protect\enspace\protect\noindent #1}%
  \null\vspace*{2.5pc}%
  \begin{center}
    {\large\scshape \partname\ \thepart\par}\vspace{1.1pc}
    {\LARGE\bfseries #1\par}\vspace{1pc}
    \rule{4pc}{.4pt}
  \end{center}
  \vspace{1pc}%
  \begingroup\noindent\ignorespaces#2\par\endgroup
  \vfill
}
\makeatother

\title[Geometric Analysis on Spaces of Harmonic Fields]
 {Geometric Analysis on Spaces of Harmonic Fields}
\author{Kazunori Ando}
\address{Department of Electrical and Electronic Engineering and Computer Science,
 Ehime University, Ehime 790-8577, Japan}
\email{ando@cs.ehime-u.ac.jp}
\author{Hyeonbae Kang}
\address{Department of Mathematics and Institute of Applied Mathematics,
 Inha University, Incheon 22212, Republic of Korea}
\email{hbkang@inha.ac.kr}
\author{Yoshihisa Miyanishi}
\address{Department of Mathematical Sciences, Faculty of Science,
 Shinshu University, A519, Asahi 3-1-1, Matsumoto 390-8621, Japan}
\email{miyanishi@shinshu-u.ac.jp}
\author{Mihai Putinar}
\address{Department of Mathematics, University of California,
 Santa Barbara, CA 93106, USA}
\email{mputinar@math.ucsb.edu}
\date{}
\copyrightinfo{}{}

\begin{document}
\frontmatter
\maketitle
\tableofcontents

\begin{abstract}
Which domains can be recognized from the action of the
Neumann--Poincar\'e operator on a finite-dimensional space of fields?
We consider the Bergman space of harmonic gradients on a smooth
bounded domain $\Om$ with connected boundary. If $\Gamma_\Om$ is the
compression of the whole-space gradient projection to this space,
then $B_\Om=I-2\Gamma_\Om$ is compact and unitarily equivalent to
twice the reduced Neumann--Poincar\'e operator.

Let $\FF_L$ consist of gradients of harmonic polynomials of degree
at most $L$. We prove that invariance of $\FF_L$ for a single
$L\ge1$ characterizes ellipsoids. The proof recovers the third
derivatives of the Newtonian potential by tensor contractions in
dimensions $d\ge3$ and uses the Cauchy transform in the plane.
Equivalent conditions are degree preservation in the polynomial
Dirichlet problem, block three-term recurrences and quadratic torsion.
In the plane we prove the Khavinson--Shapiro conjecture for bounded
domains and the Chamberland--Siegel conjecture for real polynomials
in two variables.

Using the same spaces as trial spaces, we prove sharp inequalities
for sums of positive eigenvalues. Equality at a prescribed degree
forces an ellipsoid, with an additional condition on the order of
its eigenvalues, and in the plane a disk. Equality at infinitely
many degrees, or in the sharp Schatten inequalities, characterizes
balls. For an ellipsoid $\{x^{\mathsf T}Ax<1\}$ we obtain the best
constants $C_{\mathrm{BA}}=\tr A/\lambda_{\min}(A)$ and
$\Gamma_{\mathrm{FV}}=C_{\mathrm{BA}}-1$ in the Babu\v{s}ka--Aziz
and Friedrichs--Velte inequalities.

On a bounded Lipschitz domain the union of the spaces $\FF_L$ is
dense in the space of harmonic gradients precisely when the complement
of the closed domain is connected. We use polynomial fields to study
approximation in Schatten norms, invariance residuals and matrix-valued
reproducing kernels. In the plane we use the Schiffer operator, Faber
polynomials and Grunsky matrices. Christoffel sampling on
$\FF_L+B_\Om\FF_L$ gives relative error bounds for energy and residual
matrices with $O(L^{d-1}\log(2L))$ nodes at fixed accuracy and confidence.
The leading kernel singularity determines boundary distance and, for
$d\ge3$, the unoriented normal. We obtain boundary scaling laws for
Steklov spectral projectors.

On space forms we obtain explicit spectra and rigidity under symmetry
or local hypotheses. Spectral zeta functions connect Weyl coefficients,
critical traces and curvature. Under ellipticity we compare regularized
Fredholm and zeta determinants, derive sharp inequalities and asymptotics,
and give a Selberg trace representation in a Fuchsian model.
\end{abstract}

% ============================================================================
% Notation and conventions
% ============================================================================
\chapter*{Notation and conventions}\label{sec:notation}

Throughout the memoir $\Gamma$ denotes the boundary of $\Om$, while
$\Gamma_\Om$ denotes an operator acting on fields in $\Om$. The
Friedrichs--Velte constant is written $\Gamma_{\mathrm{FV}}$.
We recall the principal notation below. When we use a symbol in a
different sense in an individual chapter, we specify its meaning there.

\renewcommand{\arraystretch}{1.18}
\begin{longtable}{@{}p{0.28\textwidth}p{0.67\textwidth}@{}}
\toprule
Symbol & Meaning\\
\midrule
\endfirsthead
\toprule Symbol & Meaning (continued)\\\midrule
\endhead
\bottomrule\endfoot
\multicolumn{2}{@{}l}{\textbf{Geometry and potentials}}\\[2pt]
$d$ & Ambient Euclidean dimension; $n=d-1$ is used locally for boundary dimension.\\
$\Om$, $\Gamma$ & Bounded connected domain and its boundary $\partial\Om$.\\
$\nu$, $d\sigma$ & Outward unit normal and surface measure.\\
$\omega_j$ & Area $|S^j|$ of the unit $j$-sphere.\\
$g_d$, $N$ & Fundamental solution of $-\Delta$ and Newtonian potential.\\
$U_\Om=N\chi_\Om$ & Uniform-density Newtonian potential.\\
$G_D=(-\Delta_D)^{-1}$ & Dirichlet Green operator; also denoted $G$ where unambiguous.\\
$\tau_\Om=G_D1$ & Torsion function, with $-\Delta\tau_\Om=1$ and zero boundary trace.\\
$E=\{x^{\mathsf T}Ax<1\}$ & Ellipsoid, $A=A^{\mathsf T}>0$; $\ell_i$ are its semiaxes.\\
$D_i$ & Newtonian depolarization factors; $\sum_iD_i=1$.\\
$\mathcal D_\Om f$ & Harmonic extension of boundary data $f$.\\[4pt]
\multicolumn{2}{@{}l}{\textbf{Hodge theory and Bergman spaces}}\\[2pt]
$\Lambda^k$, $\Lambda$ & Exterior $k$-forms and their graded direct sum.\\
$\varepsilon_j$, $\iota_j$ & Exterior multiplication by $dx_j$ and contraction by $e_j$.\\
$d$, $\delta$ & Exterior derivative and its formal Euclidean adjoint; distinguish the operator $d$ from dimension by context.\\
$D=d+\delta$ & Hodge--Dirac operator, $D^2=-\Delta$ coefficientwise.\\
$\Delta_H$ & Hodge Laplacian $d\delta+\delta d=-\Delta$.\\
$\mathrm{Cl}_{0,d}$ & Real Clifford algebra, $e_ie_j+e_je_i=-2\delta_{ij}$.\\
$\mathcal D=\sum e_j\partial_j$ & Clifford Dirac operator.\\
$\cMon(\Om)$ & $L^2$ solutions of $DF=0$ on the full exterior algebra.\\
$\cG(\Om)$ & Bergman space of harmonic gradients, with the $L^2(\Omega)$ inner product.\\
$\mathcal H_0(\Om)$ & Mean-zero scalar harmonic pressures; local notation is specified in Chapter~\ref{ch:cosserat}.\\
$E_\Om$, $R_\Om$ & Zero extension to $\R^d$ and restriction to $\Om$.\\
$J$ & Planar rotation $(v_1,v_2)\mapsto(-v_2,v_1)$, corresponding to $-i$ under $v_1-iv_2$.\\
$P_\nabla$ & Whole-space Helmholtz projection onto gradient fields, multiplier $\xi\xi^{\mathsf T}/|\xi|^2$.\\
$\Gamma_\Om$ & $R_\Om P_\nabla E_\Om|_{\cG(\Om)}$, a positive contraction.\\
$K_\Om$ & $\tfrac12I-\Gamma_\Om$, the Bergman space realization of the reduced Neumann--Poincar\'e operator.\\
$B_\Om$ & $I-2\Gamma_\Om=2K_\Om$, the normalized Neumann--Poincar\'e operator on harmonic gradients.\\
$\mathcal K_\Gamma$, $\mathcal K_\Gamma^*$ & Boundary Neumann--Poincar\'e operator and its density adjoint.\\
$\mathcal S_\Gamma$ & Single-layer potential with the chosen fundamental solution.\\
$A_\Gamma$ & $\tfrac12I-\mathcal K_\Gamma^*$.\\
$S_\Om$ & Pressure Schur complement operator $-\operatorname{div}G_D\nabla$.\\
$\Gamma_{\mathrm{FV}}$, $C_{\mathrm{BA}}$ & Optimal Friedrichs--Velte and Babu\v{s}ka--Aziz squared constants, with $C_{\mathrm{BA}}=1+\Gamma_{\mathrm{FV}}$.\\[4pt]
\multicolumn{2}{@{}l}{\textbf{Polynomials and finite sections}}\\[2pt]
$\mathcal P_m^{\mathrm{hom}}$ & Homogeneous real polynomials of degree $m$.\\
$\mathcal H_m^{\mathrm{hom}}$ & Homogeneous harmonic polynomials of degree $m$.\\
$(\cdot,\cdot)_F$ & Fischer coefficient scalar product.\\
$\mathsf H_m$ & Algebraic harmonic projection on homogeneous degree $m$.\\
$F_\psi$ & Fischer differential operator $q\mapsto\Delta(\psi q)$.\\
$\FF_L$ & Gradients of harmonic polynomials of potential degree at most $L$.\\
$P_L$ & Orthogonal projection in the field $L^2$ inner product onto $\FF_L$.\\
$N_{d,L}$ & $\dim\FF_L$ (also $d_L$ in the approximation chapters).\\
$h_{d,\ell}$ & Dimension of homogeneous harmonic polynomials of degree $\ell$.\\
$b_{d,L}$ & $\binom{L+d-2}{d-1}$, the cumulative Clifford trace bound.\\
$B_{d,L}$ & $N_{d,L}/2-b_{d,L}$, the spherical positive spectral sum.\\
$F_{d,L}(\Gamma)$ & Sum of the first $N_{d,L}$ entries of the sequence $(\lambda_j^+)$ defined below.\\
$T_L$, $H_L$ & Cumulative volume and boundary compression traces of Chapter~\ref{ch:kyfan}, respectively.\\
$\mathcal M_{L-1}$ & Clifford-valued monogenic polynomials of degree at most $L-1$.\\
$\mathcal N_L(\Gamma)$ & Normal derivatives of harmonic polynomials of degree at most $L$.\\
$\mathcal T_m$, $\mathcal E_m$ & Harmonic polynomial boundary traces and their orthogonal polynomial subspaces of each degree.\\
$M_j$ & Boundary multiplication by $x_j$, with constants retained.\\
\eqref{a:eq:KS}, \eqref{a:eq:DP} & Polynomial solvability and degree preservation for the Dirichlet problem, respectively.\\
$Q$, $G$ & In Chapter~\ref{ch:planarks}, a real polynomial and its group of changes of branch at infinity when defined. For the Dirichlet problem, $Q$ generates the boundary ideal.\\
$X_L$, $\mathcal R_L$ & Off-diagonal compression $(I-P_L)B_\Om P_L$ and residual Gram operator $X_L^*X_L$.\\
$(\mathrm{PD})$ & Density of polynomial gradients in $\cG(\Om)$; it holds when $\R^d\setminus\overline\Om$ is connected (Theorem~\ref{a:thm:density}).\\[4pt]
\multicolumn{2}{@{}l}{\textbf{Spectra and kernels}}\\[2pt]
$\lambda_j^+$ & Positive reduced NP eigenvalues in decreasing order, with multiplicity. If there are only $r$ such eigenvalues, $\lambda_j^+=0$ for $j>r$.\\
$s_j(T)$ & Decreasing singular values of a compact operator.\\
$\mathfrak S_p$, $\mathfrak S_{p,\infty}$ & Schatten and weak Schatten ideals.\\
$E_{N,p}(T)$ & Best rank-$N$ approximation error in $\mathfrak S_p$.\\
$E_x$ & Point evaluation on the Bergman space of harmonic gradients.\\
$\Kop_\Om(x,y)$ & Matrix-valued reproducing kernel $E_xE_y^*$.\\
$\Kop_L(x,y)$ & Polynomial Christoffel kernel $E_xP_LE_y^*$.\\
$\mathcal B_\Om(x,y)$ & Integral kernel on harmonic gradients $E_xB_\Om E_y^*$.\\
$\mathcal M_p(x,y)$ & Positive semidefinite matrix-valued kernel $E_x|B_\Om|^pE_y^*$.\\
$A^\dagger$ & Moore--Penrose inverse of an operator $A$ (on its natural domain).\\
$\Lambda_\Gamma$ & Dirichlet-to-Neumann operator; $\Lambda_\Gamma^\dagger$ is its reduced inverse.\\
$\sigma_j$, $\phi_j$ & Steklov eigenvalues and boundary-normalized eigenfunctions.\\
$\Psi$, $F_j$ & Exterior conformal map and Faber polynomials in the planar model.\\
$C$ & Grunsky matrix in Chapter~\ref{ch:planar}; coefficientwise conjugation is denoted separately when both occur.\\
\end{longtable}
\renewcommand{\arraystretch}{1}

\clearpage
\begin{center}
\textbf{Two examples of the conventions}
\end{center}

\noindent\emph{Degree and dimension.}
The subscript on $\FF_L$ records the degree of the \emph{potential}.
For instance, if $u(x)=x_1x_2$, then $\nabla u$ is linear and belongs
to $\FF_2$. Adding a constant to $u$ has no effect on its field.
On the boundary we must keep the constants, since multiplication by
$x_j$ takes $1$ to $x_j$.

We use the Fischer inner product to separate the homogeneous harmonic
part of a polynomial, the volume inner product to project fields onto
$\FF_L$, and a boundary inner product to orthogonalize the traces of
harmonic polynomials in Chapter~\ref{ch:dirichlet}. Even with the same
polynomial basis, these operations generally involve different Gram
matrices. Compressed traces refer to the indicated Hilbert space.

\smallskip
\noindent\emph{Signs and factors of two.}
Let $\mathbb B$ be a ball in $\R^3$ and let $u$ be a homogeneous harmonic
polynomial of degree $\ell\ge1$ about its center. The same field
$\nabla u$ occurs in three descriptions of the boundary problem.
The following table gives the eigenvalue in each description.
In the last line we have included the dimension of the space of
fields of the indicated degree.

\begin{center}
\renewcommand{\arraystretch}{1.5}
\begin{tabular}{@{}lccc@{}}
\toprule
 & $\ell=1$ & $\ell=2$ & General $\ell$\\
\midrule
$\Gamma_{\mathbb B}$ & $1/3$ & $2/5$ & $\ell/(2\ell+1)$\\
$K_{\mathbb B}=\tfrac12I-\Gamma_{\mathbb B}$ & $1/6$ & $1/10$ & $1/(4\ell+2)$\\
$B_{\mathbb B}=2K_{\mathbb B}$ & $1/3$ & $1/5$ & $1/(2\ell+1)$\\
Dimension & $3$ & $5$ & $2\ell+1$\\
\bottomrule
\end{tabular}
\end{center}

Adding the contributions of degrees one and two gives
\[
       \Tr_{\FF_2}\Gamma_{\mathbb B}=3\cdot\tfrac13+5\cdot\tfrac25=3,
       \qquad \Tr_{\FF_2}K_{\mathbb B}=\tfrac82-3=1 .
\]
Thus $\FF_2$ includes both the linear and the quadratic potentials, each represented by its gradient. The
equilibrium mode of the boundary operator would contribute an
additional $1/2$ to a Neumann--Poincar\'e trace. We always remove
it in passing to the field space. The general formulas are given
in Chapter~\ref{ch:kyfan}.

\smallskip
\noindent\emph{Local notation.}
In the ellipsoid pressure problem $m=\lambda_{\min}(A)$. Elsewhere
$m$ may be a degree or a boundary dimension. The Dirac operator $D$
and the planar rotation $J$ are distinguished by their arguments
from a Gram matrix $D$ and a coordinate projection $J_m$, respectively.
\mainmatter

% ============================================================================
% Introduction
% ============================================================================
\chapter*{Introduction}\label{ch:introduction}
\markboth{INTRODUCTION}{INTRODUCTION}
\renewcommand{\theequation}{I.\arabic{equation}}

Consider a smooth bounded body $\Om$ of unit density with connected
boundary. Denote by $U$ its Newtonian potential. At a point $x$ in
the interior we have, in the usual normalization,
\[
                -\sum_{j=1}^d \partial_j^2 U(x)=1 .
\]
The sum is the same for every body. How much can one learn from
the separate derivatives? If the matrix of
all second derivatives is independent of $x$, the body is an ellipsoid.
This is the converse, due to Dive and Nikliborc, of a classical
theorem of Newton.

One can put the question somewhat differently. Extend a constant field
$e$ on $\Om$ by zero, project it orthogonally onto gradients in
the whole space and restrict the result to $\Om$. As we shall
see, the field so obtained is $-\nabla^2 U(x)e$. On an ellipsoid
this field is constant. Suppose now that we allow the components
of the field produced by $e$ to be affine functions of $x$. What
additional experiments would enable us to conclude that they are
in fact constant?

It suffices to apply, in addition, the fields $x\mapsto Ax$, where
$A$ runs through the symmetric matrices of trace zero, and to
require that all the resulting fields be affine. Indeed, the fields
so tested, together with the constants, span the gradients of
harmonic polynomials of degree at most two. One of the principal
results of this memoir is that we can replace two by \emph{any one
prescribed positive degree}, provided we allow the same degree for
the input and output potentials. The conclusion remains the same.

A second question at first seems to call for quite different
information. In three dimensions the first three positive eigenvalues
of the reduced Neumann--Poincar\'e operator of a sphere are all
$1/6$. Can their sum be made smaller by changing the surface? The
answer is already contained in the displayed formula. We shall
explain why in Chapter~\ref{ch:bergman}. To compare the first
eight eigenvalues one must go beyond the Laplacian. The five
additional fields one needs are precisely the linear fields
$Ax$ just described. In general, the dimensions of the spaces
occurring in the first question tell us where to make the
comparisons in the second.

We first recall how a problem about the boundary of a body came
to be expressed in terms of fields in its interior.

\section*{From Neumann's integral equation to Poincar\'e's energy quotient}

The Dirichlet problem asks for a harmonic function in a domain $\Om$ with
prescribed values on the boundary $\Gamma=\partial\Om$. During the second half
of the nineteenth century it became the quintessential challenge in putting
the main questions of mathematical physics on a rigorous basis: gravitation,
electrostatics, steady heat conduction, and ideal fluid flow all lead to it.
After Weierstrass' criticism of the Dirichlet principle, constructive methods
were needed. Among the most innovative was the layer-potential technique of
Carl Neumann, first announced in 1870 and developed in
\cite{Neumann1877,Neumann}. Neumann proposed to fill the domain
with the harmonic functions produced by a dipole density $\varphi$ spread over the
boundary, the double-layer potentials. Such a potential jumps across $\Gamma$,
and its interior boundary values are $(\tfrac12I+\K_\Gamma)\varphi$ in a
suitable normalization, where $\K_\Gamma$ is a boundary integral operator with
the normal derivative of the Newtonian kernel as its kernel. To match
arbitrary boundary data one must therefore invert a linear integral equation
of the second kind. Neumann solved it by successive approximations, his
\emph{method of the arithmetic mean}, and proved convergence of the resulting
series on convex domains, where the kernel has a fixed sign; the rate of
convergence is governed by a ``configuration constant'' of the domain, and
only doubly conical shapes such as a rectangle must be excluded. The
companion problem of Robin, the equilibrium distribution of electric charge
on a conductor, leads to the adjoint integral equation for single-layer
densities. As Lichtenstein stresses in his survey
\cite[\S17]{Lichtenstein}, the lasting merit of Neumann's ansatz is that it
delivers the solution in a form from which its properties, including the
boundary behaviour of derivatives, can be read off.

Poincar\'e's way of removing the convexity restriction
\cite{h:Poincare1897} is of particular interest to us. He inserted a
parameter $\lambda$ in the boundary condition, obtaining Neumann's
and Robin's problems at the two values $\lambda=\pm1$. He then
compared two energies associated with the same potential. A charge
density $\varphi$ on $\Gamma$ produces a single-layer potential $V$ in the
whole space, with Dirichlet energy $D_i(V)$ inside $\Om$ and $D_e(V)$
outside. The critical values of the balance between these inner and outer
energies are, in the normalization of this memoir,
\[
 \mu=\frac{D_e(V)-D_i(V)}{2\,(D_i(V)+D_e(V))},
\]
and they are exactly the eigenvalues of the boundary operator; see
Chapter~\ref{ch:bergman}. The extremal potentials are Poincar\'e's
\emph{fundamental functions}, which for a ball are the spherical harmonics and
for an ellipsoid the Lam\'e functions. Poincar\'e's memoir was a programme as
much as a proof: his convergence theorem presupposed that the Dirichlet
problem had already been solved by other means, and the chapter on
fundamental functions and on the expansion of arbitrary functions in them
was a survey of expected laws without rigorous proofs. Supplying the proofs
occupied a decade. Le Roy, Steklov, and Korn were the first to develop
Poincar\'e's ideas
\cite{h:Steklov1900,h:Steklov1902,h:Korn1899}; Zaremba gave the first
complete proof of the validity of the method of the arithmetic mean for
general smooth boundaries, together with the existence of the fundamental
functions \cite{h:Zaremba1902}, and then treated piecewise smooth planar
boundaries with corners, where the resolvent remains meromorphic only in a
disc determined by the angles \cite{h:Zaremba1904}; Plemelj gave a thorough
treatment on the basis of Fredholm's theory \cite{h:Plemelj1904Potential}.
For the ensuing investigations on fundamental functions we refer
to Lichtenstein's encyclopedia article \cite{Lichtenstein} and to
Kellogg's treatise \cite{h:Kellogg1929}.

It is worth observing what Poincar\'e gained by introducing the
exterior problem. The trace of $V$ on $\Gamma$ is common to its
two harmonic extensions. If we keep this trace fixed, both energies
are determined. Thus their difference and their sum give two
quadratic forms on the \emph{same} space of boundary values. We
shall meet these two forms again in Chapter~\ref{ch:riemannian},
where there need be no Euclidean space surrounding the domain.

The theory of integral equations owes much to these roots in potential
theory. Neumann's problem, in the parametric form given to it by Poincar\'e,
was the occasion for Fredholm's memoir
\cite{h:Fredholm1903}, which introduced the determinant bearing his name and the
alternative theorem, and for the six communications of Hilbert
\cite{Hilbert}, which laid the foundations of modern spectral theory; see
also the timely book of Heywood and Fr\'echet \cite{h:HeywoodFrechet1912}.
The integral operator of potential theory is not symmetric, and the devices
invented to symmetrize it, by Plemelj, Korn, and Privalov
\cite{h:Plemelj1904Potential,h:Korn1911,h:Privalov1914}, are early instances
of what is now called a selfadjoint operator in an equivalent Hilbert-space
norm. Carleman's dissertation \cite{h:Carleman1916} extended the analysis to
domains with corners, where the operator is no longer compact, and treated
the problem there for all values of Poincar\'e's parameter.
In recognition of its origins, $\K_\Gamma$ is nowadays called the
\emph{Neumann--Poincar\'e operator}, abbreviated to NP operator.

All of these developments preceded the modern concepts of Hilbert space,
compact operator, Sobolev space, and spectral resolution. A lucid
interpretation of Poincar\'e's variational principle in Hilbert-space terms,
with the quadratic form written as a difference of interior and exterior
Dirichlet energies and with a link to the Hodge theory of differential forms,
is due to Ahlfors \cite{h:Ahlfors1952}. About the same time Bergman and
Schiffer identified, in the plane, a singular integral transform with respect
to area measure which carries the spectrum of the boundary operator, relating
it to reproducing kernels, conformal mapping, and later to Grunsky matrices
\cite{h:Bergman1950,h:BergmanSchiffer1951,h:Schiffer1957,h:Schiffer1981}.
Analysis on Bergman spaces of analytic functions, square integrable with
respect to Lebesgue measure of full dimension, is today a well-established
chapter of mathematical analysis in any number of variables. A modern
treatment of Poincar\'e's variational problem is given in \cite{h:KPS}.

\subsection*{The parameter of the integral equation}
In recent decades the same integral equation has reappeared in the physics of
composite and plasmonic materials. Let an inclusion $\Om$ of permittivity
$\varepsilon_c$ be embedded in a homogeneous medium of permittivity
$\varepsilon_m$ and exposed to an applied field with harmonic potential $H$.
The resulting potential is $H$ plus the single-layer potential of a density
$\varphi$ on $\Gamma$, and the transmission conditions reduce to
\[
 (\lambda I-\K_\Gamma^*)\varphi=-\partial_\nu H,\qquad
 \lambda=\frac{\varepsilon_c+\varepsilon_m}{2(\varepsilon_c-\varepsilon_m)},
\]
which is Poincar\'e's parametric problem with a physical meaning attached to
the parameter. This sign of the right-hand side corresponds to the
positive fundamental solution used throughout the memoir; see
Chapter~\ref{ch:bergman}. For ordinary dielectrics with distinct positive
permittivities, $\lambda$ is real with $|\lambda|>\tfrac12$ and lies
outside the spectrum. For a metallic
nanoparticle at optical frequencies, however, $\varepsilon_c$ has negative
real part and small imaginary part, so that $\lambda$ approaches the interval
$(-\tfrac12,\tfrac12)$; near an eigenvalue of $\K_\Gamma^*$ the field is
strongly amplified. These are the surface plasmon resonances, and the
eigenvalues of the NP operator are the resonant values, depending on the
shape of the particle alone and not on its size
\cite{a:MayergoyzFredkinZhang2005,a:AndoKang2016}. The accumulation of the
eigenvalues at zero, which corresponds to $\varepsilon_c=-\varepsilon_m$,
underlies cloaking by anomalous localized resonance
\cite{a:MiltonNicorovici2006,a:ACKLM2013}. In the theory of composites, the
effective permittivity of a two-phase medium is a Stieltjes function of the
contrast, and the measure in this Bergman--Milton representation is a
spectral measure of an operator of the same type as the compressed gradient
projection studied in this memoir
\cite{a:Bergman1978,a:GoldenPapanicolaou1983,a:Milton2002,a:CKL}; the
classical bounds on effective moduli are, from this point of view,
inequalities for spectral moments. The dilute limit is governed by the
polarization tensor of a single inclusion \cite{a:AmmariKang2007}, closely
related to the degree-one compression (the normalized depolarization matrix)
in our filtration. These applications have
stimulated a detailed study of the fine spectral properties of the NP
operator, such as decay rates of eigenvalues in the plane and Weyl
asymptotics in dimension three \cite{h:AKMPsurvey,h:AKMP,h:MR}.

Can one measure a moment without determining the entire spectral
measure? Mattei, Milton and Putinar \cite{a:MMPextremal} superpose
finitely many frequencies to estimate the volume fraction at a
prescribed time, uniformly in the microstructure. Under the contour
hypotheses of \cite{a:MMPvolume} a continuous superposition gives
it exactly. In Chapter~\ref{ch:kernels} we vary the spatial test
field to single out moments of the inclusion.

\subsection*{The role of ellipsoids}
Ellipsoids occupy a distinguished place in this history. By a theorem going
back to Newton, the gravitational field inside a homogeneous ellipsoid is
linear in the coordinates; Ferrers extended this to polynomial densities
\cite{h:Ferrers}, and Dive and Nikliborc proved the converse: a homogeneous body
whose interior Newtonian potential is quadratic is an ellipsoid
\cite{h:Dive,h:Nikliborc}. In the mechanics of composites the same
dichotomy is known through Eshelby's observation that a uniform applied
field induces a uniform field inside an ellipsoidal inclusion
\cite{h:Eshelby1957}; the converse, and the related conjecture of P\'olya and
Szeg\H{o} on the polarization tensor, were settled in
\cite{a:KangMilton2008} and independently in \cite{Liu}. Much of the present memoir can be read as an
operator-theoretic elaboration of this pair of statements.

Area and volume integral operators of the same kind appeared independently in
elasticity theory. In 1898 the Cosserat brothers computed polynomial elastic
modes of an ellipsoid
\cite{h:Cosserat1898Ellipsoid,h:Cosserat1898Equations,h:Cosserat1898Potentials}.
Friedrichs' inequality between the real and imaginary parts of a
square-integrable analytic function belongs to the area-norm tradition of
Bergman \cite{h:Friedrichs}. The later theories of the Cosserat spectrum,
of the Babu\v{s}ka--Aziz inequality for the divergence, and of the
Friedrichs--Velte inequality for conjugate harmonic fields explain why the
Cosserats' modes reappear in an extremal problem for the pressure
\cite{h:BabuskaAziz1972,h:Costabel2017,h:CostabelDauge,h:Kozhevnikov1999,h:Mikhlin1973,h:Velte}.

The appearance of the ellipsoid in these problems has a simple
explanation at the lowest degree. A constant field in the first
problem and a linear pressure in the second lead to two Poisson
equations with the same right-hand side. Their boundary conditions
are quite different. We shall keep the two solutions side by side
and ask which of the associated inequalities, in the tradition of
P\'olya and Szeg\H{o} \cite{h:PolyaSzego}, distinguish the ball
among ellipsoids.

\section*{Spaces of harmonic fields}
Let us now describe the space on which we shall work. A harmonic
potential is determined by its gradient up to an additive constant
on a connected domain. Moreover, the Dirichlet energy of the
potential is exactly the squared $L^2$ norm of this gradient. It is
therefore natural, in studying the energy comparison of Poincar\'e,
to take the fields themselves as elements of the Hilbert space. We put
\[
 \cG(\Om)=\{\nabla u:u\in H^1(\Om),\ \Delta u=0\},
 \qquad \|\nabla u\|^2=\int_\Om|\nabla u|^2\,dx.
\]
We call this the Bergman space of harmonic gradients, to distinguish it from
the scalar harmonic Bergman space of square-integrable harmonic functions.
Equivalently, it is a space of exact harmonic one-forms: its elements satisfy a
first-order Hodge--Dirac equation, their point evaluations are bounded, and
they possess a matrix-valued reproducing kernel.  The scalar potential is defined
modulo constants.  In a simply connected plane domain the real-linear map
$\nabla u\mapsto u_x-iu_y$ identifies this space with the holomorphic
Bergman space.  The first-order equation and the Hilbert-space geometry remain
available in every dimension, even though scalar holomorphic multiplication
has no direct higher-dimensional replacement.

To act on a field $g$ in this space we extend it by zero, project
the extension orthogonally onto gradients in the whole space and
restrict the result to $\Om$. We write
\[
 \Gamma_\Om=R_\Om P_\nabla E_\Om|_{\cG(\Om)},
 \qquad B_\Om=I-2\Gamma_\Om.
\]
Here $E_\Om$ is zero extension, $R_\Om$ is restriction, and $P_\nabla$ is the
whole-space orthogonal projection onto gradients. The quadratic form
$\langle\Gamma_\Om g,g\rangle=\|P_\nabla E_\Om g\|^2$ is the part of the energy
of $g$ retained by the gradient component of its zero extension, so that
$0\le\Gamma_\Om\le I$; this is Poincar\'e's balance of energies, transported
from the boundary to the domain. The positive contraction $\Gamma_\Om$ is not
compact.  The normalized Neumann--Poincar\'e operator $B_\Om$ on harmonic
gradients is compact for smooth boundary and is unitarily equivalent to twice
the reduced boundary operator, that is, the boundary NP operator with its
equilibrium eigenvalue $\tfrac12$ removed. Thus the eigenvalues of
$\tfrac12I-\Gamma_\Om$ are those of the reduced integral equation.
One can see why normalization is needed here. The boundary density
has a norm which accounts for the energies on both sides of $\Gamma$,
whereas restriction of its single-layer gradient to $\Om$ retains
only the interior energy. In Chapter~\ref{ch:bergman} we use the
polar decomposition of this restriction to obtain a unitary map.
Likewise, although $(I-2P_\nabla)^2=I$ in the ambient space, the
compression $B_\Om$ need not be an involution.

The finite-dimensional spaces
\[
 \FF_L=\{\nabla h:\Delta h=0,\ \deg h\le L\},\qquad L=1,2,\ldots,
\]
form an increasing sequence of subspaces, which we call the polynomial
filtration. Here $L$ refers to the degree of the potential. The fields
themselves have degree at most $L-1$. For example, $\FF_1$ is the
space of constant vectors. Orthogonality to $\FF_{L-1}$ in $\FF_L$
is understood in the energy inner product on the given domain.

The calculation with which we began can now be written
$\Gamma_\Om e=-\nabla^2U_\Om\,e$ for $e\in\FF_1$. Let $P_L$
denote orthogonal projection onto $\FF_L$. When we know the field
$\Gamma_\Om f$ for every $f\in\FF_L$, we can form two operators,
\[
        P_L\Gamma_\Om P_L,\qquad (I-P_L)\Gamma_\Om P_L .
\]
The first gives a matrix whose trace we shall estimate. The second
vanishes precisely when the polynomial space is invariant. One of
the connections between our two questions is that equality in the
estimate for an ordered eigenvalue sum will force the second
operator to vanish.

\section*{Polynomial invariance and geometric rigidity}
The central rigidity theorem characterizes ellipsoids by invariance of a polynomial subspace at any prescribed positive degree.  Under the standing smoothness and connectedness
assumptions,
\begin{equation}\label{intro:eq:invariance}
 \Gamma_\Om\FF_L\subseteq\FF_L\text{ for one }L\ge1
 \quad\Longleftrightarrow\quad \Om\text{ is an ellipsoid}.
\end{equation}
On ellipsoids every subspace $\FF_L$ is reducing (that is, invariant under both the operator and its adjoint).
For $L=1$ the space $\FF_1$ consists of the constant fields, and
\eqref{intro:eq:invariance} is the classical statement recalled above: the
field induced inside a homogeneous body by a uniform field is again uniform
exactly for ellipsoids. For $L>1$ a constant vector is still an
admissible input. The hypothesis, however, allows its image to have
degree as high as $L-1$. What requires proof is that the image of
every constant vector must in fact be constant. This is the content
of Theorem~\ref{thm:single-level}. No spectral assumption enters
this result.

Sufficiency follows from the Newton--Ferrers
theorem: the interior Newtonian potential of a polynomial density of degree
$k$ has degree at most $k+2$ \cite{h:Ferrers,h:Shahgholian}.
We supply a proof using confocal integrals and a positive Fischer pairing.
For the converse in dimensions $d\ge3$, fix an interior point and
take the harmonic projections of translated degree-$L$ monomials.  A contraction identity for real symmetric trace-free tensors relates derivatives of order $L+1$ of the
associated test potentials to all third derivatives of the uniform-density
Newtonian potential.  Invariance implies the vanishing of these higher derivatives; consequently, the Newtonian potential of the domain is quadratic.  The inverse potential theorem then
identifies the domain as an ellipsoid
\cite{h:DF,h:Dive,h:Karp,h:Nikliborc}.
The proof works at the chosen degree and does not descend through lower
degrees.  In dimension two the contraction coefficient vanishes; a
Cauchy-transform argument forces the exterior conformal map to contain only
its linear, constant, and reciprocal terms, giving an ellipse.

There is a parallel algebraic characterization, in the spirit of the
three-term recurrence for orthogonal polynomials on the line.  Let
$\mathcal T_m$ be the
boundary traces of harmonic polynomials of degree at most $m$, and let
$\mathcal E_m=\mathcal T_m\ominus\mathcal T_{m-1}$ in any full-support
boundary measure.  The coordinate multipliers form a commuting selfadjoint
tuple.  Degree preservation for polynomial Dirichlet data, meaning that the
harmonic extension of a polynomial of degree $m$ is a polynomial of degree at
most $m$, is equivalent to the three-block relations
\[
 x_j\mathcal E_m\subseteq
 \mathcal E_{m-1}\oplus\mathcal E_m\oplus\mathcal E_{m+1}
 \qquad(1\le j\le d).
\]
Here the one boundary datum $|x|^2$ suffices. Subtracting its
quadratic harmonic replacement from $|x|^2$ gives a quadratic
defining function. We follow the finite-term point of view of
\cite{a:PutinarStylianopoulos,a:RenderFischer,a:RenderSurvey}.

Allowing a coordinate to raise the degree by $r$ gives, after $m$
multiplications, the bound $rm$. For $d\ge3$ and $r>1$ we do
not know if this forces an ellipsoid. In the plane we can dispense
with every degree bound. If each polynomial agrees pointwise on the
boundary of a bounded domain with a harmonic polynomial, the domain
is an ellipse (Theorem~\ref{ks:main}). This is the conjecture of
Khavinson and Shapiro \cite{a:KhavinsonShapiroDirichlet} in dimension
two. Shao and Zhan \cite{ks:ShaoZhan} prove the result when the
boundary consists of finitely many disjoint Jordan curves.

How can a bound on the degree emerge from mere existence? Write
the solution as $A(z)+B(\bar z)$. Comparing $B$ on the different
branches of the complexified boundary curve at infinity gives a
fixed additive bound. We can then count polynomial traces.

For $0\ne Q\in\R[x,y]$, surjectivity of $q\mapsto\Delta(Qq)$
on $\R[x,y]$ likewise forces $\deg Q\le2$. This is the planar
Chamberland--Siegel conjecture \cite{cs:ChamberlandSiegel,a:RenderFischer}
(Theorem~\ref{cs:main}). In place of the maximum principle we
choose a harmonic representative of least degree for the single
class of $x^2+y^2$ modulo $Q$.

\section*{Spectral isoperimetric inequalities and rigidity}
Let $\lambda_j^+$ denote the strictly positive eigenvalues of the
reduced Neumann--Poincar\'e operator, arranged in decreasing order and
repeated with multiplicity. If their number is finite, say $r$, we
set $\lambda_j^+=0$ for $j>r$. This is a convention for writing sums
of a prescribed length and makes no assumption on the dimension of the
kernel.

By the maximum principle of Ky Fan \cite{k:Fan1951}, the sum of the
first $n$ entries of this list is at least the trace of the compression
of the selfadjoint realization to any $n$-dimensional subspace. The
question is how to choose a subspace for which we can estimate the
trace independently of the domain. We take $\FF_L$ and put
\[
 N_{d,L}=\dim\FF_L,\qquad
 b_{d,L}=\binom{L+d-2}{d-1},\qquad
 B_{d,L}=\tfrac12N_{d,L}-b_{d,L}.
\]
The Clifford-algebra trace identity and the Ky Fan principle give the inequalities
\begin{equation}\label{intro:eq:kyfan}
 \sum_{j=1}^{N_{d,L}}\lambda_j^+
 \ge\operatorname{Tr}_{\FF_L}(\tfrac12I-\Gamma_\Om)
 \ge B_{d,L},\qquad L\ge1.
\end{equation}
The right-hand side is the corresponding sum for a ball. Thus, among all
domains, balls minimize these partial sums of positive NP eigenvalues, which
is the sense in which \eqref{intro:eq:kyfan} is isoperimetric.
In dimension three $N_{3,L}=L(L+2)$ and $B_{3,L}=L/2$.
Chapter~\ref{ch:kyfan} proves the trace identity and all inequalities in
\eqref{intro:eq:kyfan} in full.  The direct field-space variational argument
gives the main inequality; the boundary Schur complement is retained because
it supplies a useful refinement and a separate exact deficit.

Suppose that the two ends of \eqref{intro:eq:kyfan} are equal.
The first inequality must then be an equality, so $\FF_L$ is a
maximizing subspace. The equality statement of the Ky Fan principle
implies that $\FF_L$ is invariant, and \eqref{intro:eq:invariance}
shows that $\Om$ is an ellipsoid. Conversely, to obtain equality for
an ellipsoid one must check that the eigenvalues on the invariant
space are precisely the first $N_{d,L}$ entries of the list above.
In the plane the symmetry of the reduced spectrum about zero forces
a disk in the equality case.

Let us return to the numerical question raised at the outset.
The trace on $\FF_1$ of $\Gamma_\Om$ is the mean over $\Om$ of
$-\Delta U_\Om$, hence is one. In dimension three this gives
\[
 \lambda_1^++\lambda_2^++\lambda_3^+\ \ge\ \tfrac32-1=\tfrac12.
\]
For $L=2$ the space has dimension eight and the bound is $4-3=1$.
On the sphere the five additional eigenvalues are each $1/10$.
On a general domain the five linear fields must first be made
orthogonal to the constants and to one another. The Clifford
calculation gives the required estimate for their total contribution
without having to find the five fields individually.

Interpolation between the prescribed partial-sum indices yields weak
majorization of the spectrum of a ball by that of $\Om$, and with it
inequalities for all convex increasing functions of the eigenvalues.
For $d\ge3$ the NP operator on a smooth boundary is a pseudodifferential
operator of order $-1$ on a manifold of dimension $d-1$, so its eigenvalues
are $p$-summable for $p>d-1$, and the positive Weyl lower bound
proved below excludes $p\le d-1$; the Schatten class $\mathfrak S_p$ of
operators with $p$-summable singular values is therefore the natural scale.
The signed Weyl law relates the leading asymptotic coefficient of the
positive eigenvalues to
a curvature functional of the boundary.  A sharp estimate for that functional gives spherical
rigidity from equality for infinitely many degrees.  The same structure gives
sharp Schatten inequalities for $p>d-1$, with equality precisely for balls.
In the smooth planar case the NP operator is smoothing, and the corresponding
moment statements hold for every $p>0$.

There are further consequences of these inequalities. The largest positive
reduced NP eigenvalue satisfies the quantitative bound
\[
 \lambda_1^+(\K_\Gamma^*)\ge\frac{d-2}{2d}+
 \frac1{(d-1)|\Omega|}\int_\Omega
 \left|\nabla^2U_\Omega+\frac1dI\right|_F^2\,dx,
\]
where $U_\Om$ is the Newtonian potential of the uniform density on $\Om$;
equality in the constant lower bound holds precisely on balls
(Theorem~\ref{thm:iso-hessian}). Weak majorization also yields inequalities
for convex spectral functions, including regularized Fredholm determinants
(Theorem~\ref{thm:iso-convex} and Corollary~\ref{cor:iso-det}). For $d\ge3$
the critical exponent $d-1$, at which the eigenvalue series diverges
logarithmically, is treated by the measurable Dixmier trace
and the leading spectral zeta coefficient
(Theorems~\ref{thm:iso-dixmier} and \ref{thm:iso-zeta}); both have sharp
spherical lower bounds. The same Weyl coefficient determines the leading
constant in optimal finite-rank Schatten approximation
(Theorem~\ref{thm:iso-rank}).
The results from pseudodifferential analysis and Weyl asymptotics are stated with their normalizations and
references \cite{h:BS,h:MR,h:Ponge}; the geometric inequality and its equality
argument are proved in Chapter~\ref{ch:weyl}.

\section*{Newtonian potentials, torsion functions, and spectral geometry}
The second spectral problem of the memoir comes from elasticity and fluid
mechanics. The Babu\v{s}ka--Aziz constant $C_{\mathrm{BA}}(\Om)$ is the best
constant in solving $\operatorname{div}u=p$ with $u$ vanishing on the
boundary and $\|\nabla u\|^2\le C_{\mathrm{BA}}\|p\|^2$, for pressures $p$ of
mean zero; the Friedrichs--Velte constant $\Gamma_{\mathrm{FV}}(\Om)$ is the
best constant in bounding a harmonic function by its harmonic conjugate, in
the generalized sense described below. The two are related by
$C_{\mathrm{BA}}=\Gamma_{\mathrm{FV}}+1$ \cite{h:Costabel2017,h:CostabelDauge},
and both are governed by the Cosserat spectrum. The potential theory behind
this problem runs parallel to that of the NP operator, with the Dirichlet
Green operator $G_D$ in place of the Newtonian potential $N$.

The relation between the two potential-theoretic problems is particularly explicit for constant
fields and linear pressures.  The Newtonian potential is
$U_\Om=N\chi_\Om$; the solution of the Dirichlet Poisson problem with the same density is the torsion
function $\tau_\Om=G_D1$.  They satisfy
\[
 \Gamma_\Om e=-\nabla^2U_\Om\,e,
 \qquad S_\Om(e\cdot x)=-e\cdot\nabla\tau_\Om,
 \qquad S_\Om=-\operatorname{div}G_D\nabla,
\]
where a linear pressure is centered by subtracting its mean.
Inside $\Om$ both potentials solve the same Poisson equation with
right-hand side one for $-\Delta$. To determine $\tau_\Om$ we impose
zero boundary values, while $U_\Om$ is obtained by integrating the
whole-space fundamental solution. Either potential is quadratic in
$\Om$ precisely when $\Om$ is an ellipsoid. To see how torsion enters
the polynomial Dirichlet problem, observe that $\Delta |x|^2=2d$.
Subtracting $|x|^2$ from its harmonic replacement gives the identity
\[
 \tau_\Om=\frac{\mathcal D_\Om(|x|^2|_{\partial\Om})-|x|^2}{2d},
\]
where $\mathcal D_\Om$ denotes harmonic extension. Thus the torsion
function measures, up to a constant factor, the change in this
particular polynomial when we solve the Dirichlet problem.

For the Friedrichs--Velte problem the relevant fields have scalar and
two-form components.  Their conjugacy equations are $\delta g=dp$, $dg=0$,
which reduce to the Cauchy--Riemann equations in the plane;
least-norm representatives require the additional Hilbert-space condition
$g\perp\ker\delta$.  The pressure Schur operator $S_\Om$ is the pressure-side
realization of the Cosserat problem, and its spectral lower endpoint determines
the Babu\v{s}ka--Aziz constant.  For the ellipsoid
$E=\{x^{\mathsf T}Ax<1\}$ we prove
\begin{equation}\label{intro:eq:sharp}
 C_{\mathrm{BA}}(E)=\frac{\operatorname{tr}A}{\lambda_{\min}(A)},
 \qquad
 \Gamma_{\mathrm{FV}}(E)=\frac{\operatorname{tr}A}{\lambda_{\min}(A)}-1.
\end{equation}
The proof contains an explicit polynomial right inverse of the divergence
and an exact nonnegative remainder, uniform in the degree.  That remainder
is what compares the first polynomial mode with every higher block;
invariance of polynomial spaces alone would not make that comparison.
The complete extremizer description, including the exceptional planar disk,
appears in Chapter~\ref{ch:sharp}.

The same chapter proves the second-moment inequality
\[
 \Gamma_{\mathrm{FV}}(\Om)
 \ge\lambda_{\max}(M)\operatorname{tr}(M^{-1})-1\ge d-1,
\]
where $M$ is the centered second-moment matrix of $\Om$.  Equality in the
first inequality characterizes ellipsoids, and equality throughout
characterizes balls.
An explicit torsion defect records what is lost away from equality.
For an ellipse with semiaxes $a>b$ the distinction between the two
problems is already apparent on the long axis. The corresponding
depolarization factor is $b/(a+b)$, whereas the eigenvalue of the
pressure operator on the first coordinate is $b^2/(a^2+b^2)$.
Both pairs of factors sum to one. Their dependence on the ratio of
the axes is different.

\section*{Operator approximation and reproducing kernels}
Suppose that we apply $B_\Om$ to a polynomial gradient of potential
degree at most $L$ and project the answer back onto $\FF_L$. The part
lost in this projection measures the failure of invariance. We write
\[
 X_L=(I-P_L)B_\Om P_L,\qquad \mathcal R_L=X_L^*X_L,
\]
where $P_L$ is the orthogonal projection onto $\FF_L$.
In fact, for $f\in\FF_L$ we have
$\langle\mathcal R_L f,f\rangle=\|(I-P_L)B_\Om f\|^2$.
Thus $\mathcal R_L=0$ if and only if $B_\Om f$ belongs to $\FF_L$
for every such $f$. By \eqref{intro:eq:invariance}, this condition
at any fixed positive degree characterizes ellipsoids.
This finite-rank residual is well defined even when the full operator is not
Hilbert--Schmidt.  The contraction identity also bounds the third derivatives
of $U_\Om$ on interior sets by $\|X_L\|$, with explicit dependence on the
degree, interior distance, and scale.  A geometric distance estimate from
small residuals remains a further question.

Approximation rests on polynomial density, denoted (PD): the gradients
of harmonic polynomials are dense in $\cG(\Om)$.  Theorem~\ref{a:thm:density}
shows that, on a bounded Lipschitz domain, this holds if and only if
$\R^d\setminus\overline\Om$ is connected; in particular it holds on every
domain considered in this memoir.  The statement is a Runge-type theorem in
the energy norm up to the boundary.  In the plane it reduces to Carleman's
theorem on the density of polynomials in the Bergman space of a Jordan domain
\cite{a:Carleman1923}; for uniform approximation by harmonic fields and
differential forms on compact sets we refer to the work of Havin and his
school \cite{a:Havin1996,a:MalinnikovaHavin1997}.  In dimensions $d\ge3$ the natural
scale is $\mathfrak S_p$ with $p>d-1$, and the critical ideal is the weak
class $\mathfrak S_{d-1,\infty}$ (definitions will be given in Chapter~\ref{ch:spectral}). Let $E_{N,p}(B_\Om)$ denote the error of
best approximation of $B_\Om$ by operators of rank $N$ in $\mathfrak S_p$, and
let $R_{N,L}$ retain the $N$ largest singular modes, with their signs, of
$P_LB_\Om P_L$.  Then
\[
 E_{N,p}(B_\Om)\le\|B_\Om-R_{N,L}\|_{\mathfrak S_p}
 \le E_{N,p}(B_\Om)+
       \|B_\Om-P_LB_\Om P_L\|_{\mathfrak S_p},
\]
and the compression term tends to zero as $L\to\infty$. Thus one
can approach the best error at a prescribed rank $N$ by enlarging
the trial space. How large a degree is needed for a given rank?
On the ball, whole eigenspaces enter the trial space at once.
For a plane domain one can follow the effect of a change of degree
in the matrices of the Schiffer operator. Chapters~\ref{ch:approximation}
and~\ref{ch:planar} treat these questions, including the Takagi
factorization, perturbations in the presence of a spectral gap and
a strictly convex example distinct from an ellipse.

The reproducing kernel $\Kop_\Om(x,y)=E_xE_y^*$, where $E_x$ is evaluation of
a field at the point $x$, and its polynomial sections
organize the same information locally.  For $p>d-1$,
\[
 \mathcal M_p(x,y)=E_x|B_\Om|^pE_y^*,\qquad
 \int_\Om\operatorname{tr}\mathcal M_p(x,x)\,dx
       =\operatorname{Tr}|B_\Om|^p.
\]
This is a matrix-valued positive semidefinite kernel whose diagonal trace integral equals the Schatten moment $\|B_\Om\|_{\mathfrak S_p}^p$.  Its polynomial approximants and the positive semidefinite kernels of the residual Gram operators are developed in Chapter~\ref{ch:kernels}.
The intrinsic kernels on the harmonic-field space must be distinguished from
the distributional kernel of the unrestricted whole-space projection.

\section*{Christoffel-weighted sampling and stability estimates}
The entries of the energy Gram matrix are volume integrals of scalar
products of polynomial gradients. To compute them we would like to
replace integration by a weighted sum over a common set of points.
We choose the points using the diagonal trace
$\kappa_L(x)=\operatorname{tr}\Kop_L(x,x)$ of the polynomial
reproducing kernel. If $n_L=\dim\FF_L$, orthonormality gives
$\int_\Om\kappa_L(x)\,dx=n_L$. Thus $\kappa_L/n_L$ is a probability
density for every $L$.

With this density and the corresponding weights,
$N\ge3n_L\eps^{-2}\log(2n_L/\delta)$ independent points suffice to
estimate all squared norms in $\FF_L$ simultaneously with relative
error at most $\eps$ and failure probability at most $\delta$.
To estimate the residual, we also need the fields $B_\Om f$ with
$f\in\FF_L$. Indeed, the squared error for $f$ is
\[
        \min_{g\in\FF_L}\|B_\Om f-g\|^2 .
\]
Every field whose norm occurs here belongs to
$\FF_L+B_\Om\FF_L$, of dimension at most $2n_L$. Sampling with the
normalized diagonal of this larger space gives a single estimate
valid for every $f$ and every $g$. We can therefore minimize in
the exact and in the sampled norm, even though the two minimizers
may differ. In matrix form we obtain
\[
 (1-\eps)D\preceq D_N\preceq(1+\eps)D,\qquad
 (1-\eps)\mathcal R_L\preceq\mathcal R_{L,N}\preceq(1+\eps)\mathcal R_L,
\]
for the energy Gram matrix $D$, the residual $\mathcal R_L$, and their
sampled counterparts.
Here $A\preceq B$ means that $c^*Ac\le c^*Bc$ for every coefficient
vector $c$. In particular, both bounds apply also to vectors for
which the exact residual is zero.
The number of nodes is of order
$\eps^{-2}L^{d-1}\log(2L^{d-1}/\delta)$ for fixed dimension.
In particular the sampled residual has exactly the same nullspace, and
all Schatten residual norms admit multiplicative estimates. Under the
rigidity hypotheses this preserves the ellipsoid test in exact arithmetic.
Section~\ref{a:sec:christoffel-sampling} also gives positive exact cubature,
an explicit ball sampler, and a robust version for densities dominating
the normalized diagonal.  It adapts positive cubature, weighted least
squares, and matrix concentration methods to the field metric
\cite{a:BayerTeichmann2006,a:CohenMigliorati2017,a:Tropp2012}; for the
Christoffel function in data analysis see \cite{a:LasserrePauwelsPutinarBook}.
The optimal densities depend on the energy and augmented spaces; their
practical construction and errors in the layer-potential evaluations remain
separate problems. The sampling lemma extends directly to the finite
Riemannian and Steklov sections.

\section*{Boundary asymptotics and geometric reconstruction}
For each fixed $L$ the polynomial kernel has finite values all the way
up to the boundary. The full reproducing kernel behaves quite
differently. If $t$ is the distance of an interior point to the
boundary, its diagonal trace grows to leading order as a constant
times $t^{-d}$. A normalized inverse $d$th root therefore recovers
the distance to first order. For $d\ge3$ the leading coefficient in
the normal direction differs from that in each tangential direction.
This enables us to recover the normal line from the matrix itself.
Polynomial kernels give qualitative boundary reconstruction, and their
bounded-evaluation locus identifies a convex domain.  These conclusions
require care with the order of limits: first the polynomial degree tends to
infinity at fixed interior points, then the point approaches the boundary,
unless a uniform tail estimate permits a coupled limit.

Spectral cutoffs defined by the Steklov eigenfunctions, the eigenfunctions of
the Dirichlet-to-Neumann operator, have a separate boundary scaling theory.  Energy
normalization, a weighted local Weyl law, and the Poisson parametrix yield a
universal boundary-layer profile and a surface-measure limit.  On a ball the
orthogonal polynomial subspaces coincide with the Steklov eigenspaces, giving exact
Christoffel--Darboux formulas and a finite-resolution offset.  Outside that
model, a general polynomial-degree scaling law requires further estimates.
Chapter~\ref{ch:steklov} separates the unconditional results from the
conditional ones;
the next curvature tensor and a general degree law are retained as research
problems.  The classical kernel perspective and the boundary calculus are
represented by \cite{a:BergmanSchiffer1953,a:Englis,a:GKLP,a:Rivera,a:WangZhang}.

\section*{Harmonic fields and spectral geometry on space forms}
The Euclidean construction has a Riemannian counterpart. In
Chapter~\ref{ch:riemannian}, the interior and exterior Dirichlet-to-Neumann
operators $\Lambda_i$ and $\Lambda_e$ replace the Euclidean layer-potential
representation. On the appropriate reduced boundary space, write
$T=\Lambda_i+\Lambda_e$. The selfadjoint boundary realization is
\[
 \widetilde K=\tfrac12 T^{-1/2}(\Lambda_e-\Lambda_i)T^{-1/2}.
\]
To see the relation with Poincar\'e's quotient at the beginning of
the Introduction, take a common boundary value $f$. The interior
and exterior energies are $\langle\Lambda_i f,f\rangle$ and
$\langle\Lambda_e f,f\rangle$, respectively. Substitution of
$T^{1/2}f$ in the Rayleigh quotient of $\widetilde K$ gives half
their difference, exterior minus interior, divided by their sum.
The polar decomposition identifies the reduced part of $\widetilde K$ with the
corresponding
operator on harmonic gradients. This representation brings out the dependence
of the operator on both the interior and exterior geometry. Its principal
symbol and signed Weyl coefficients are determined by the second fundamental
form of the boundary. In dimension three the critical trace can also be
expressed in terms of the ambient sectional curvature and the intrinsic
Gaussian curvature through the Gauss equation.

The three simply connected space forms furnish explicit spectral models.
Separation of variables on geodesic balls reduces the eigenvalues to the
logarithmic derivatives of interior and exterior radial harmonic functions.
The Euclidean eigenvalues are independent of radius; the hyperbolic and
spherical spectra depend on the radius in different ways. In particular,
the equator in the round sphere separates two isometric hemispheres and
the reduced operator vanishes. The chapter studies fixed-area critical-trace
comparisons, the spectrum of hyperbolic disks, and rigidity questions for
finite-dimensional spaces of harmonic fields defined relative to a basepoint.
The global and local rigidity statements are given with their respective
symmetry, convexity, or neighborhood hypotheses; no general classification
of domains in a space form is inferred from the Euclidean theorem.

\section*{Spectral zeta functions and curvature invariants}
On passing from the eigenvalues of a selfadjoint operator to its
singular values we lose the signs. We would like to retain the
information needed to compute traces of both odd and even powers.
For this reason in Chapter~\ref{ch:zeta} we separate the positive and
negative eigenvalues of the reduced Neumann--Poincar\'e operator $K$.
Write $m=d-1$. For $d\ge3$ and $\operatorname{Re}s>m$, we put
\[
 Z_K^\pm(s)=\sum_{\pm\lambda_j>0}|\lambda_j|^s,
 \qquad Z_K(s)=Z_K^+(s)+Z_K^-(s),
 \qquad \eta_K(s)=Z_K^+(s)-Z_K^-(s).
\]
Eigenvalues are counted with multiplicity, and the equilibrium mode and
zero eigenvalues are omitted. The absolute zeta function gives the Schatten
moments, while $\eta_K$ retains the difference between the positive and
negative spectra. For smooth planar boundaries these series converge on
$\operatorname{Re}s>0$. At integers in the domain of absolute convergence,
$\operatorname{Tr}K^n$ is $Z_K(n)$ for even $n$ and $\eta_K(n)$ for odd $n$.
The iterated layer-potential kernels give boundary integral representations
of these spectral moments.

The critical exponent connects the zeta functions with the Weyl law and
noncommutative residues. With $D_\pm$ denoting the signed counting
coefficients of Chapter~\ref{ch:riemannian}, and $\Tr_\omega$ the Dixmier
trace, one has
\[
 \lim_{s\downarrow m}(s-m)Z_K^\pm(s)=mD_\pm,\qquad
 \lim_{s\downarrow m}(s-m)Z_K(s)=m\Tr_\omega|K|^m.
\]
If the principal symbol is elliptic, the complex-power calculus yields
meromorphic continuation, and the critical limit becomes the residue
\[
 \operatorname*{Res}_{s=m} Z_K(s)
 =\operatorname{Wres}(|\widetilde K|^m)
 =m\Tr_\omega|K|^m.
\]
The distinction between the real critical limit and a meromorphic residue
is essential when ellipticity is absent. For example, in three-dimensional
Euclidean space the critical coefficient is expressed through the Willmore
energy and Euler characteristic of the boundary. The isoperimetric
inequalities of Chapters~\ref{ch:kyfan} and~\ref{ch:weyl} thus have a zeta
function formulation.

Explicit formulas on Euclidean balls involve Riemann and Hurwitz zeta
functions; the curved models are treated using the radial spectral formulas.
The planar examples also exhibit a limitation of absolute spectral data:
a hyperbolic disk and a suitable Euclidean ellipse have the same absolute
spectrum. The chapter concludes with relations to Laplace and Selberg zeta
functions and questions concerning the lower residues and their geometric
interpretation. These relations prepare the determinant theory of the next
chapter.

\section*{Infinite determinants and spectral geometry}
Fredholm introduced his determinant precisely in order to solve Neumann's
integral equation, and determinants of the NP operator close the circle opened
in the historical sketch.
Chapter~\ref{ch18:main} treats two complementary regularizations of
infinite determinants. If $p>m$ is an integer and $T$ is a compact
selfadjoint operator in $\mathfrak S_p$, its regularized Fredholm determinant is
\[
 \det\nolimits_p(I-zT)=\prod_j\left[(1-z\lambda_j(T))
  \exp\left(\sum_{k=1}^{p-1}\frac{z^k\lambda_j(T)^k}{k}\right)\right].
\]
Its zeros are the reciprocals of the nonzero eigenvalues. The Taylor
coefficients of its logarithm are the trace moments of order at least $p$;
for $T=K$ they involve both the absolute and signed zeta functions.
For $Q=|K|$ and $L=Q^{-1}$ on the nonzero spectral subspace, the other
regularization is the zeta determinant
$\det_\zeta L=\exp[-Z_K'(0)]$, when the continuation is regular at zero.
It is a determinant of the inverse modulus, not of the compact operator $K$.

Under ellipticity, the shifted zeta determinant and the regularized
Fredholm determinant are related by the formula
\[
 \frac{\det_\zeta(L-z)}{\det_\zeta L}
 =\det\nolimits_p(I-zQ)
 \exp\left[-\sum_{k=1}^{p-1}\frac{z^k}{k}(C_k+H_{k-1}R_k)\right],
\]
where $R_k$ and $C_k$ are the residue and finite part of $Z_K$ at $k$,
and $H_j=\sum_{a=1}^j a^{-1}$ with $H_0=0$. This identity is understood
initially near zero with the prescribed spectral cut. It is the
Hartmann--Lesch correspondence \cite{a:HartmannLesch2022} applied to the
inverse NP modulus. The polynomial correction has geometric content:
in dimension three its quadratic residue term contains
$(3W(\Gamma)-2\pi\chi(\Gamma))/(128\pi)$, with $W$ the Willmore energy
and $\chi$ the Euler characteristic.
The leading large-parameter logarithmic coefficient is determined by the
critical Weyl coefficient, and the constant term of the elliptic expansion
recovers the zeta determinant. Thus regularization connects spectral
asymptotics with geometric invariants at both local and global levels.

The weak majorization results of Chapter~\ref{ch:kyfan} also imply sharp
comparisons for $\det_p(I+tQ)$ and $\det_p(I-zQ)$, in the parameter ranges
and with the parity convention specified in Chapter~\ref{ch18:main}.
These Fredholm determinant inequalities do not require the ellipticity
assumption needed for the zeta-determinant correspondence. The ball is the
unique equality case in the stated Euclidean comparisons. Explicit formulas
on balls and a quantitative determinant deficit complement these results.
A final model uses the Selberg trace formula for an NP operator that is a
spectral multiplier of the Laplacian on a closed hyperbolic surface in a
Fuchsian geometry. Its determinant admits a representation in terms of the
length spectrum; this is a result for that model, not a general identity
between Neumann--Poincar\'e and Selberg determinants.

Two early appearances of the Fredholm determinant in this setting are
discussed in Chapter~\ref{ch18:main} in relation to the modern regularized
determinants. Privalov's work on symmetrizable kernels
\cite{h:Privalov1914} gives a canonical product of genus at most one, whereas
Carleman's dissertation on the Neumann--Poincar\'e problem for domains with
corners \cite{h:Carleman1916} uses a Fredholm determinant after separating
and inverting the singular corner contribution.

\section*{On reading the memoir}

Chapter~\ref{ch:bergman} realizes the boundary operator on harmonic
gradients. Its last two sections give the trace on constants and
the symmetry of the planar spectrum.

\emph{Recognition of ellipsoids.}
Begin with Theorem~\ref{thm:single-level} in Part~\ref{part:structure}.
The forward implication uses the theorem of Newton and Ferrers,
for which we give a proof. In the converse, Lemma~\ref{q:lem:local}
recovers the third derivatives in dimensions $d\ge3$ and the inverse
potential theorem applies. The algebra of harmonic projections is
in Chapter~\ref{ch:fischer} of Part~\ref{part:foundations}.

\emph{Extremal problems.}
For Part~\ref{part:spectral}, start at the middle of \eqref{intro:eq:kyfan}.
Chapter~\ref{ch:spectral} explains what a trace estimate would give,
and Chapter~\ref{ch:kyfan} supplies it. Equality at infinitely many
degrees brings in the curvature estimate of Chapter~\ref{ch:weyl}.
For \eqref{intro:eq:sharp} start with the divergence equation of
Chapter~\ref{ch:cosserat}. The weighted identity in Chapter~\ref{ch:sharp}
allows us to compare pressures of different degrees.

\emph{Approximation and reconstruction.}
The density theorem of Chapter~\ref{ch:approximation} and the
evaluation maps of Chapter~\ref{ch:kernels} in Part~\ref{part:approximation}
lead directly to Part~\ref{part:boundary}. Compare the half-space
calculation in Chapter~\ref{ch:boundary}, which gives the leading
boundary singularity, with the ball calculation in Chapter~\ref{ch:steklov},
which shows the effect of stopping the expansion at a given degree.

\emph{Two dimensions.}
For polynomial boundary values one may pass from Chapter~\ref{ch:dirichlet}
to Part~\ref{part:planar}. The first four sections of Chapter~\ref{ch:planarks}
prove the planar Khavinson--Shapiro theorem and Section~\ref{cs:section}
proves the Chamberland--Siegel conjecture in two variables. The
Bergman polynomials at the end of the chapter reappear in
Chapter~\ref{ch:planar} as singular vectors of the Schiffer operator
on an ellipse.

\emph{Spectral invariants.}
Part~\ref{part:curved} begins again with Poincar\'e's two energies.
For Euclidean zeta functions one may pass from Chapter~\ref{ch:weyl}
to Chapter~\ref{ch:zeta}, returning to Chapter~\ref{ch:riemannian}
for the curved examples. In Chapter~\ref{ch18:main} the determinant
inequalities use the variational comparison of eigenvalues and the
comparison of regularizations uses complex powers.

The appendices supply the Clifford calculation and the analytic
background on layer potentials and spectral asymptotics.

\subsection*{Standing assumptions}
Unless otherwise stated, $\Om\subset\R^d$, $d\ge2$, is a bounded
connected $C^\infty$ domain with connected boundary $\Gamma$. Then
$\R^d\setminus\overline\Om$ is connected and polynomial density follows
from Theorem~\ref{a:thm:density}. Theorem~\ref{ks:main} requires
only a bounded planar domain. Theorem~\ref{cs:main} is purely algebraic.
We use the positive Weyl coefficient only for $d\ge3$. We complexify
real fields for spectral calculus. Chapter~\ref{ch:planar} distinguishes
the intrinsic complex structure in the plane. Inner products are linear
in the first variable.

\bigskip

{\bf Acknowledgements.} We are indebted to the Banff International Research Station for hosting us in the Research in Teams program. This work began there,
in an inspiring and supportive research environment. In preparing the manuscript we have benefited from a continuous, constructive exchange with the AI models ChatGPT 6 (OpenAI) and
Claude Fable 5.2 (Anthropic). The authors take responsibility for the final manuscript.

\renewcommand{\theequation}{\thechapter.\arabic{equation}}

% ============================================================================
% Part 1. Analytic and Algebraic Foundations
% ============================================================================
\memoirpart{Analytic and Algebraic Foundations}{%
Let $P$ be the orthogonal projection onto a space $V$ of dimension
$k$, and let $A$ be selfadjoint. Suppose we can calculate the
$k$ diagonal entries of the matrix of $A$ belonging to an
orthonormal basis of $V$. Their sum tells us something about
eigenvalues which we may have no means of calculating individually.

For example, let $V$ be the space of constant vector fields in a
domain in $\R^3$, and let $A$ be the reduced Neumann--Poincar\'e
operator in its realization on harmonic gradients. We shall find that
\[
                 \operatorname{Tr}_V A=\tfrac12
\]
whatever the shape of the domain. Thus the first three positive
eigenvalues, counted as in Chapter~\ref{ch:spectral}, have sum at
least $\tfrac12$. On a sphere each is $\tfrac16$.

We should like to repeat the calculation with linear fields, then
with quadratic fields, and so on. Which fields should we admit?
How can we add their contributions without first finding an
orthonormal basis adapted to the domain? And if our estimate is
sharp, what has the calculation told us about the fields themselves?

The last question belongs to the variational principle of Ky Fan.
For the first two we use the differential equations of a harmonic
field and the algebra of harmonic polynomials. It is convenient to
study these matters separately before putting them together.
}\label{part:foundations}

% ============================================================================
% Chapter 1
% ============================================================================
\chapter{Variational Principles and Spectral Inequalities}
\label{ch:spectral}\label{k:sec:matrix}

Suppose we know the trace of the compression of a selfadjoint operator
to a given $k$-dimensional space. What can we say about the sum of the
first $k$ eigenvalues of the operator? Conversely, if this sum is equal
to the trace in question, what can we say about the subspace?

These two questions arise together in our study of harmonic polynomial
fields. The Ky Fan maximum principle answers both of them. We give its
proof, paying particular attention to the case in which the $k$th
eigenvalue is a multiple eigenvalue. For the classical theory we refer
to \cite{k:Bhatia,k:Fan1951,k:GohbergKrein,a:Simon}. In the last two
sections we recall Weyl's inequalities and Lidskii's theorem for
nonselfadjoint operators. We also give Carleman's example of a
continuous kernel whose integral operator is not of trace class.
\topicmark{ky-fan-maximum-principle}\topicmark{weak-majorization}

We shall have occasion to compare three sums. For instance, for the
matrix $\diag(2,-1,-3)$, the sum of the two largest eigenvalues is $1$
and that of the two largest singular values is $5$. If we count only
the positive eigenvalues, we obtain $2$. In the last sum we agree to
write $2+0$, since there is only one positive eigenvalue. We shall
adopt the same convention for compact operators. Clearly, the zero
so introduced need not be an eigenvalue of the operator.

\section{Finite-dimensional compressions and equality}

Let $A$ be an $n\times n$ Hermitian matrix. We denote its eigenvalues,
repeated according to their multiplicities, by
$\mu_1(A)\ge\cdots\ge\mu_n(A)$, or simply by $\mu_1,\ldots,\mu_n$
when the matrix is understood. Let $V$ be a $k$-dimensional subspace
of $\C^n$ and let $P_V$ denote the orthogonal projection of $\C^n$
onto $V$. The mapping $u\mapsto P_VAu$, $u\in V$, is an operator
on $V$, called the \emph{compression} of $A$ to $V$. If
$u_1,\ldots,u_k$ is an orthonormal basis of $V$, its trace is given by
\[
 \operatorname{Tr}_V A
 :=\operatorname{Tr}(P_VA|_V)=\sum_{a=1}^k\langle Au_a,u_a\rangle.
\]
Indeed, $P_Vu_a=u_a$ for each $a$. This trace is independent of the
choice of the orthonormal basis. If $AV\subset V$, then the compression
coincides with the restriction of $A$ to $V$. Even when $Au$ has a
component in $V^\perp$, the projection removes this component and the
above definition still applies.

For an interval $J$ of the real line, we denote by $1_J(A)$ the
orthogonal projection onto the span of the eigenvectors of $A$ whose
eigenvalues belong to $J$. We use this notation in the following theorem.

\begin{theorem}[Ky Fan maximum principle]\label{thm:kyfan-matrix}
Let $1\le k\le n$. As $X$ ranges over the $n\times k$ matrices with
orthonormal columns and $P$ over the orthogonal projections of rank $k$
on $\C^n$, we have
\begin{equation}\label{k:eq:fanmax}
 \sum_{j=1}^k\mu_j
 =\max_{X^*X=I_k}\operatorname{Tr}(X^*AX)
 =\max_{\substack{P=P^*=P^2\\\operatorname{rank}P=k}}
       \operatorname{Tr}(PA).
\end{equation}
Put $c=\mu_k$. A projection $P$ of rank $k$ attains the maximum in
\eqref{k:eq:fanmax} if and only if its range $V$ satisfies
\[
 \operatorname{ran}1_{(c,\infty)}(A)\subset V
 \subset\operatorname{ran}1_{[c,\infty)}(A).
\]
In other words, $V$ contains all the eigenspaces corresponding to
eigenvalues strictly greater than $c$. The remaining dimensions of $V$
may be chosen arbitrarily in $\ker(A-cI)$. In particular, both $V$ and
$V^\perp$ are invariant under $A$, that is, $V$ reduces $A$.
\end{theorem}
\begin{proof}
Let $P$ be an orthogonal projection of rank $k$. Choose an orthonormal
basis $e_1,\ldots,e_n$ of $\C^n$ such that $Ae_j=\mu_je_j$, and put
$w_j=\|Pe_j\|^2$. Since $P=P^*=P^2$, we have
$w_j=\langle Pe_j,e_j\rangle$. Computing two traces in this basis gives
\[
 0\le w_j\le 1,\qquad
 \sum_{j=1}^n w_j=\Tr P=k,\qquad
 \Tr(PA)=\sum_{j=1}^n\mu_jw_j.
\]
We wish to compare the last sum with $\sum_{j=1}^k\mu_j$. To do so
we subtract the same number $kc$ from both sums. The advantage of
choosing $c=\mu_k$ is that all terms with $\mu_j=c$ then disappear.
Taking the difference of the resulting expressions, we obtain
\[
 \sum_{j=1}^k\mu_j-\Tr(PA)
 =\sum_{\mu_j>c}(\mu_j-c)(1-w_j)
   +\sum_{\mu_j<c}(c-\mu_j)w_j .
\]
Every term on the right-hand side is nonnegative. The projection onto
the span of $e_1,\ldots,e_k$ makes both sums zero. This proves the
formula in \eqref{k:eq:fanmax} for the maximum over $P$.

We now determine all the projections for which equality holds. Since
$\|(I-P)e_j\|^2=1-w_j$, the first sum vanishes precisely when $Pe_j=e_j$
for every $j$ such that $\mu_j>c$. The second vanishes precisely when
$Pe_j=0$ for every $j$ such that $\mu_j<c$. These are the two inclusions
in the statement. If $r$ eigenvalues are strictly greater than $c$,
we are therefore free to choose a subspace of dimension $k-r$ in
$\ker(A-cI)$. On this eigenspace $A$ acts as multiplication by $c$,
so that every such choice gives an invariant subspace. Selfadjointness
of $A$ implies invariance of its orthogonal complement as well.

Finally, if $X^*X=I_k$, then $XX^*$ is the orthogonal projection onto
the span of the columns of $X$. Conversely, given $P$, we take as
columns of $X$ an orthonormal basis of $\ran P$. In either case
\[
 \Tr(X^*AX)=\Tr(XX^*A)=\Tr(PA).
\]
This proves that the two maxima in \eqref{k:eq:fanmax} agree.
\end{proof}

\begin{example}[Nonuniqueness of a maximizing subspace]
Let $A=\diag(3,1,1)$ on $\C^3$ and take $k=2$. Here $\mu_2=\mu_3=1$.
According to Theorem~\ref{thm:kyfan-matrix}, a maximizing plane must
contain $e_1$, and we may choose the second unit vector anywhere in the
span of $e_2$ and $e_3$. For instance, for each real $\theta$ the plane
\[
 V_\theta=\operatorname{span}\{e_1,\cos\theta\,e_2+
                              \sin\theta\,e_3\}
\]
has compressed trace $3+1=4$. There are thus infinitely many maximizing
planes. On the other hand, the plane spanned by $e_2,e_3$ is invariant
under $A$ and has compressed trace $1+1=2$. It fails to attain the
maximum precisely because it omits the eigenvector for the largest
eigenvalue.
\end{example}

Applying Theorem~\ref{thm:kyfan-matrix} to $-A$, we see that the minimum
of $\Tr(PA)$ over projections of rank $k$ is the sum of the $k$ smallest
eigenvalues of $A$. There is another useful consequence. Let $A$ and $B$
be Hermitian and choose $P$ to attain the maximum for $A+B$. Although
this $P$ need not attain the maximum for either summand, we may estimate
$\Tr(PA)$ and $\Tr(PB)$ separately by \eqref{k:eq:fanmax}. Since their
sum is $\Tr(P(A+B))$, we obtain
\begin{equation}\label{k:eq:fanadd}
 \sum_{j=1}^k\mu_j(A+B)
 \le\sum_{j=1}^k\mu_j(A)+\sum_{j=1}^k\mu_j(B)
 \qquad(A=A^*,\ B=B^*).
\end{equation}
For $k=n$ the only projection is $I$, and equality in \eqref{k:eq:fanadd} follows from additivity
of the trace. We also recall that $A\le B$ means
$\langle Au,u\rangle\le\langle Bu,u\rangle$ for all $u\in\C^n$.
Summing over an orthonormal basis of $V$ gives $\Tr_V A\le\Tr_V B$.
Taking the maximum over all $V$ of dimension $k$ now gives
$\sum_{j=1}^k\mu_j(A)\le\sum_{j=1}^k\mu_j(B)$.

\section{Singular values and unitarily invariant norms}

The singular values of $A\in M_n(\mathbb C)$ are the decreasing eigenvalues
$s_1(A)\ge\cdots\ge s_n(A)\ge0$ of $|A|=(A^*A)^{1/2}$.  Define
\begin{equation}\label{k:eq:fannorm}
 \|A\|_{(k)}=\sum_{j=1}^ks_j(A),\qquad 1\le k\le n.
\end{equation}
These sums are called the Ky Fan norms. For $k=1$ and $k=n$ they
give the operator norm and the trace norm, respectively. A norm is
said to be unitarily invariant if multiplication on the left and on
the right by arbitrary unitary matrices leaves the norm unchanged.
\topicmark{ky-fan-norm}\topicmark{singular-values}

\begin{proposition}[Singular-value variational formula]
For $1\le k\le n$, allowing $X$ and $Y$ to vary independently over
$n\times k$ matrices with orthonormal columns, we have
\[
 \|A\|_{(k)}=\max_{X^*X=Y^*Y=I_k}
                  \operatorname{Re}\operatorname{Tr}(X^*AY).
\]
Consequently these quantities are unitarily invariant norms, and
\begin{equation}\label{k:eq:fantriangle}
 \|A+B\|_{(k)}\le\|A\|_{(k)}+\|B\|_{(k)}.
\end{equation}
\end{proposition}
\begin{proof}
We first explain how to apply Theorem~\ref{thm:kyfan-matrix} to a
matrix $A$ which need not be Hermitian. To this end consider the
Hermitian matrix on $\C^n\oplus\C^n$ given by
\[
 H=\begin{pmatrix}0&A\\ A^*&0\end{pmatrix}.
\]
By the singular value decomposition there are orthonormal bases
$(u_j)$ and $(v_j)$ such that $Av_j=s_j(A)u_j$ and
$A^*u_j=s_j(A)v_j$. Consequently
\[
 H\binom{u_j}{\pm v_j}=\pm s_j(A)\binom{u_j}{\pm v_j}.
\]
After division by $\sqrt2$ these $2n$ vectors form an orthonormal
basis. In particular, the sum of the $k$ largest eigenvalues of $H$
is $\sum_{j=1}^k s_j(A)$, even if some of these singular values vanish.

Let $X,Y$ be as in the statement and put $Z=2^{-1/2}\binom{X}{Y}$.
The factor $2^{-1/2}$ ensures that $Z^*Z=(X^*X+Y^*Y)/2=I_k$.
A multiplication of the block matrices gives
\[
 Z^*HZ=\tfrac12(X^*AY+Y^*A^*X).
\]
The two terms in parentheses are adjoints of one another. Taking
traces and applying \eqref{k:eq:fanmax} to $H$, we therefore obtain
\[
 \operatorname{Re}\Tr(X^*AY)=\Tr(Z^*HZ)
 \le\sum_{j=1}^ks_j(A).
\]
For equality, take $X=(u_1,\ldots,u_k)$ and $Y=(v_1,\ldots,v_k)$.
Then $X^*AY$ is diagonal with diagonal entries $s_1(A),\ldots,s_k(A)$.

For any fixed pair $X,Y$, the real part of $\Tr(X^*(A+B)Y)$ is
the sum of the two real parts for $A$ and $B$. Each is bounded above
by its own maximum. Maximizing over the pair proves
\eqref{k:eq:fantriangle}. Finally, multiplication of $A$ by a scalar
$\alpha$ multiplies all singular values by $|\alpha|$, and unitary
factors leave them unchanged. Since $s_1(A)=0$ only for $A=0$, the
remaining assertions follow.
\end{proof}

For decreasing nonnegative vectors $a,b\in\mathbb R^n$, the notation
$b\prec_w a$ means
\begin{equation}\label{k:eq:weakmajor}
 \sum_{j=1}^kb_j\le\sum_{j=1}^ka_j\qquad(1\le k\le n).
\end{equation}
We then say that $b$ is \emph{weakly majorized} by $a$. Strict
inequality is allowed also when $k=n$. If $s(A)$ denotes the vector
of singular values of $A$, the inequalities $s(B)\prec_w s(A)$
compare just the $n$ norms in \eqref{k:eq:fannorm}. The following
theorem explains why these suffice.

\begin{theorem}[Ky Fan dominance theorem]\label{k:thm:fan-dominance}
For $A,B\in M_n(\mathbb C)$ the following are equivalent:
\begin{enumerate}
\item $s(B)\prec_w s(A)$;
\item $\|B\|_{\mathrm{ui}}\le\|A\|_{\mathrm{ui}}$ for every unitarily
      invariant matrix norm.
\end{enumerate}
\end{theorem}
\begin{proof}
Suppose that $b=s(B)\prec_w a=s(A)$. Given a unitarily invariant norm,
put $\Phi(x)=\|\diag(x_1,\ldots,x_n)\|_{\mathrm{ui}}$ for $x\in\R^n$.
This is a norm invariant under permutations and changes of signs,
usually called a symmetric gauge. The singular value decomposition
gives $\|A\|_{\mathrm{ui}}=\Phi(a)$ and $\|B\|_{\mathrm{ui}}=\Phi(b)$.
The dual norm $\Phi^*$ has the same symmetries. Since $b$ is nonnegative
and decreasing, replacing the entries of a dual vector by their absolute
values and putting them in decreasing order can only increase its scalar
product with $b$. Hence
\[
 \Phi(b)=\max\left\{\sum_{j=1}^nb_jz_j:
       z_1\ge\cdots\ge z_n\ge0,\ \Phi^*(z)\le1\right\}.
\]
For every such $z$, with $z_{n+1}=0$, summation by parts yields
\[
 \sum_{j=1}^n(a_j-b_j)z_j
 =\sum_{k=1}^n(z_k-z_{k+1})\sum_{j=1}^k(a_j-b_j)\ge0.
\]
Here the inner sums are nonnegative by the hypothesis of weak
majorization. Thus $\sum_j b_jz_j\le\sum_j a_jz_j$ for each admissible
$z$, and taking maxima gives $\Phi(b)\le\Phi(a)$. Conversely, applying
the assumed norm inequality to the $n$ Ky Fan norms gives exactly
\eqref{k:eq:weakmajor}. For this argument see also
\cite[Theorem IV.2.2]{k:Bhatia}.
\end{proof}

\section{Compact selfadjoint operators and positive eigenvalues}

Before passing to compact operators, consider the diagonal matrix
with entries $2,-1,-1/2,\ldots,-1/n$. The largest trace on a
plane is $2-1/n$. As $n$ increases these numbers tend to $2$.
For the infinite diagonal operator on $\ell^2$ the supremum is
therefore $2$, although no plane gives this value. The positive
eigenvector accounts for one dimension. We can make the contribution
of the second dimension as small in absolute value as we wish,
but it must remain negative.

Let $T=T^*$ be compact on a Hilbert space.  List its strictly positive
eigenvalues in decreasing order, with multiplicities, and append zeros if
the list is finite.  Write the resulting sequence as $\lambda_j^+(T)$, and
put $T_+=(|T|+T)/2$, $T_-=(|T|-T)/2$.
\topicmark{positive-eigenvalues-zero-padding}

\begin{theorem}[Positive Ky Fan bound with equality]
\label{thm:kyfan-compact}
If $V$ has dimension $N$, then
\begin{equation}\label{k:eq:fancompact}
 \operatorname{Tr}_VT\le S_N^+(T):=\sum_{j=1}^N\lambda_j^+(T).
\end{equation}
Equality implies $TV\subset V$.  More precisely:
\begin{enumerate}
\item If $c=\lambda_N^+(T)>0$, equality holds exactly when
\[
 \operatorname{ran}1_{(c,\infty)}(T)\subset V
 \subset\operatorname{ran}1_{[c,\infty)}(T).
\]
\item If $c=0$, equality holds exactly when $V$ contains the full positive
spectral subspace and is contained in its direct sum with $\ker T$.
\end{enumerate}
Thus no assumption on the multiplicity of the $N$th positive eigenvalue
is necessary. Equivalently, equality holds if and only if $TV\subset V$ and
\begin{equation}\label{eq:kyfan-ordering}
 \min\sigma(T|_V)\ge
       \max\{0,\sup\sigma(T|_{V^\perp})\},
\end{equation}
with the complementary term omitted if $V^\perp=\{0\}$.
\end{theorem}
\begin{proof}
Let $e_j^+$ be orthonormal eigenvectors corresponding to the strictly
positive eigenvalues of $T$, one for each occurrence of an eigenvalue.
Let $u_1,\ldots,u_N$ be an orthonormal basis of $V$. Dropping the
nonpositive contributions to the spectral expansion, we obtain
\[
 \sum_a\langle Tu_a,u_a\rangle
 \le\sum_j\lambda_j^+(T)w_j,
 \qquad
 w_j=\sum_a|\langle u_a,e_j^+\rangle|^2\in[0,1],
 \quad\sum_jw_j\le N.
\]
Here $w_j=\|P_V e_j^+\|^2$, and the bound on their sum follows by
applying Bessel's inequality to each $u_a$. If there are fewer than
$N$ positive eigenvalues, we set the unused $w_j$ equal to zero.
With $c=\lambda_N^+(T)$ we have
\[
 \sum_j\lambda_j^+(T)w_j
 \le cN+\sum_{\lambda_j^+(T)>c}(\lambda_j^+(T)-c)=S_N^+(T).
\]
Indeed, in the sum of $(\lambda_j^+(T)-c)w_j$ we discard the negative
terms and use $w_j\le1$ for the positive ones. This proves \eqref{k:eq:fancompact}.

For its equality statement when $c>0$, write $P=P_V$.  The positive part
$(T-cI)_+$ has finite rank.  The exact deficit identity is
\[
 S_N^+(T)-\operatorname{Tr}(PT)
 =\operatorname{Tr}\big((I-P)(T-cI)_+\big)
  +\operatorname{Tr}\big(P(cI-T)_+\big).
\]
To obtain this identity, write $T-cI=(T-cI)_+-(cI-T)_+$ and observe
that $S_N^+(T)=Nc+\Tr((T-cI)_+)$. All the traces are well defined
since $P$ and $(T-cI)_+$ have finite rank.
Both terms are nonnegative.  Their vanishing says that $V$ contains every
eigenspace above $c$ and is orthogonal to every spectral subspace below $c$,
including the zero and negative subspaces.  This is precisely the first
condition.  If $c=0$, there are fewer than $N$ positive eigenvalues, and
\[
 S_N^+(T)-\operatorname{Tr}(PT)
 =\operatorname{Tr}\big((I-P)T_+\big)+\operatorname{Tr}(PT_-).
\]
Its vanishing proves the second condition.  Each condition makes $V$ reducing,
and conversely gives equality.  On a reducing subspace, these conditions are
exactly the ordering rule \eqref{eq:kyfan-ordering}.
\end{proof}

It is worth distinguishing the bound in \eqref{k:eq:fancompact} for subspaces of dimension $N$
from a maximum over subspaces of dimension at most $N$. Return to
$\diag(2,-1,-3)$. The sum of the first two entries of the positive
list is $2+0=2$. Every plane has compressed trace at most $2-1=1$
by Theorem~\ref{thm:kyfan-matrix}. If a line is allowed, the first
coordinate line gives trace $2$.

In the infinite diagonal example at the beginning of this section
we saw a third possibility, namely a supremum which is not attained.
If the rank is allowed to be at most $N$, we can always take the
first $N$ positive directions, or all of them if there are fewer.
In our geometric application the dimension of the polynomial space
is fixed, so we need the equality conditions for rank exactly $N$.

How can we test the invariance condition without finding a single
eigenvector? For a line spanned by a unit vector $u$ the answer is
particularly simple. By the Pythagorean theorem,
\[
 \langle T^2u,u\rangle-\langle Tu,u\rangle^2
       =\|Tu-\langle Tu,u\rangle u\|^2 .
\]
Thus the difference between the second moment and the square of
the first vanishes precisely when $u$ is an eigenvector. The same
calculation for a subspace gives the following operator identity.

\begin{lemma}[An identity for the invariance residual]\label{lem:compression-defect}
Let $T=T^*$ be bounded and let $P$ be an orthogonal projection of finite rank.
On $\operatorname{ran}P$,
\[
 PT^2P-(PTP)^2=PT(I-P)TP=X^*X\ge0,
 \qquad X=(I-P)TP.
\]
This defect vanishes if and only if $\operatorname{ran}P$ is reducing for $T$.
\end{lemma}
\begin{proof}
Insert $I=P+(I-P)$ between the factors in $PT^2P$.  The resulting factorization
gives positivity and shows that vanishing is equivalent to $X=0$, or
invariance of $\operatorname{ran}P$.  Selfadjointness then gives invariance of
its orthogonal complement.
\end{proof}

\section{Weak majorization, moments and equality}

For decreasing nonnegative null sequences, $b\prec_w a$ means
\eqref{k:eq:weakmajor} for every finite $k$.  The sequence need not be
summable. On a ball each space of spherical harmonics of a fixed degree
contributes a repeated eigenvalue. We shall first obtain comparisons
at the dimensions corresponding to complete groups of these eigenvalues.
We explain how to recover the inequalities at the intervening dimensions.

\begin{lemma}[Interpolation between constant blocks]
\label{lem:block-majorization}
Suppose $0=N_0<N_1<\cdots\to\infty$ and $b_j$ is constant on each block
$N_{L-1}<j\le N_L$.  If
\[
 \sum_{j=1}^{N_L}a_j\ge\sum_{j=1}^{N_L}b_j\qquad(L\ge1),
\]
then $b\prec_w a$.
\end{lemma}
\begin{proof}
Linearly interpolate the partial sums $A(k)=\sum_{j\le k}a_j$ and
$B(k)=\sum_{j\le k}b_j$.  Decreasing increments make $A$ concave, while
$B$ is affine on each $[N_{L-1},N_L]$.  A concave function lies above the
chord joining its endpoint values.  The endpoint inequalities therefore
give $A\ge B$ throughout every block.
\end{proof}

For example, in dimension three the first two spherical blocks
have lengths three and five. Suppose we have established the
comparison at $3$ and at $8$. If $A(k)$ denotes the partial sum
for the unknown domain, the lemma gives
\[
             A(5)\ge \tfrac35 A(3)+\tfrac25 A(8).
\]
For the sphere the corresponding relation is an equality. Thus the
comparison at $5$ costs no further geometric estimate. We next ask
what becomes of the case of equality when we pass from sums of
eigenvalues to sums of their powers.

\begin{theorem}[Weak majorization and spectral moments]\label{thm:hinge-moments}
If $b\prec_w a$ and $p>1$, then
\begin{equation}\label{k:eq:fanmomentpre}
 \sum_jb_j^p\le\sum_ja_j^p,
\end{equation}
with infinite values permitted.  If both sums are finite and equal, their
positive sequences coincide, including multiplicities.  For $p=1$ the
inequality follows by monotone passage to the total sums, but the asserted
rigidity of the sequence need not hold.
\end{theorem}
\begin{proof}
For $t>0$ define the Riesz means of order one
\[
 h_a(t)=\sum_j(a_j-t)_+
       =\max_{k\ge0}\left(\sum_{j=1}^ka_j-kt\right).
\]
Indeed, as $k$ increases by one, the expression in parentheses increases
by $a_{k+1}-t$. We may therefore stop as soon as the next entry is at
most $t$. This occurs after finitely many steps since $a_j\to0$.
Comparing the partial sums for $a$ and $b$ before taking the maximum
gives $h_b(t)\le h_a(t)$. To pass from this inequality to moments we use
\[
 x^p=p(p-1)\int_0^\infty(x-t)_+t^{p-2}\,dt\qquad(x\ge0).
\]
Summing this identity first for $x=b_j$ and then for $x=a_j$, we may
interchange summation and integration by Tonelli's theorem. The
inequality between the two integrands proves \eqref{k:eq:fanmomentpre}.
If the finite moments
are equal, the continuous nonnegative function $h_a-h_b$ has zero integral
against the strictly positive weight $t^{p-2}$ on $(0,\infty)$ and therefore
vanishes. To recover the sequences from $h_a=h_b$, we observe that
each summand with $a_j>t$ has right derivative $-1$ and the others
have right derivative zero. In a neighborhood of $t>0$ only finitely
many summands can contribute. Hence
\[
 h_a'(t+)=-\#\{j:a_j>t\}.
\]
Thus the counting functions, and hence all positive entries with their
multiplicities, coincide.  The case $p=1$ follows directly from partial sums;
for example, $(1,1)\prec_w(2,0)$ has equal total sum and different entries.
\end{proof}

\section{Schatten--von Neumann ideals}

For a compact operator $T$ and $p>0$, write
\[
 \|T\|_{\mathfrak S_p}^p=\sum_js_j(T)^p.
\]
This is a norm when $p\ge1$ and a quasi-norm when $0<p<1$.  In particular,
$\mathfrak S_1$ is the trace class and $\mathfrak S_2$ is the Hilbert--Schmidt
class.  The operator norm is the $p=\infty$ convention.  We will use the
standard ideal inequality
\[
 \|ATB\|_{\mathfrak S_p}\le\|A\|\,\|T\|_{\mathfrak S_p}\,\|B\|
\]
and unitary invariance; see \cite{k:GohbergKrein,a:Simon}.
\topicmark{schatten-ideal}\topicmark{trace-class}\topicmark{hilbert-schmidt-class}

For compact selfadjoint $T$, singular values are the absolute eigenvalues,
and $s_j(T)\ge\lambda_j^+(T)$ term by term.  Thus a positive spectral
comparison with an operator having nonnegative spectrum also gives
singular-value weak majorization.  Theorem~\ref{thm:hinge-moments} then gives
Schatten inequalities in the range where the moments are finite.  The range
$0<p<1$ does not follow from this argument: the scalar function $x^p$ is
concave there.  The planar results of Chapter~\ref{ch:kyfan} will handle
that range separately.

In the application, the compact operator is
$K_\Omega=\tfrac12I-\Gamma_\Omega=\tfrac12B_\Omega$ on $\cG(\Omega)$,
unitarily equivalent to the reduced Neumann--Poincar\'e operator.
The compression $\Gamma_\Omega$ itself is generally not compact.  For the
polynomial space $\FF_L$, of dimension $N_{d,L}$, the trace identity reads
\[
 \operatorname{Tr}_{\FF_L}K_\Omega
 =\frac{N_{d,L}}2-\operatorname{Tr}_{\FF_L}\Gamma_\Omega.
\]
The Clifford calculation in Chapter~\ref{ch:kyfan} bounds the last trace by
$b_{d,L}$.  Theorem~\ref{thm:kyfan-compact} then gives the Ky Fan inequalities, and its
equality statement supplies the invariance hypothesis in
Theorem~\ref{thm:single-level}.  This explains why no separate spectral-gap
assumption is needed for the rigidity argument at a fixed degree.

\section{Eigenvalues, traces, and Lidskii's theorem}
\label{k:sec:lidskii}
\topicmark{lidskii-s-theorem}\topicmark{weyl-inequality}\topicmark{trace-spectral}

The preceding sections concern selfadjoint operators, for which eigenvalues
and singular values differ only by signs.  The Neumann--Poincar\'e operator
is not selfadjoint in its original realization on $L^2(\Ga)$; it becomes
selfadjoint only after Plemelj symmetrization, or after transplantation to
$\cG(\Om)$ (Chapter~\ref{ch:bergman}).  The comparison of the two pictures
rests on two theorems on nonselfadjoint compact operators.  We state them
without proof and indicate why the second one is deep.

The singular numbers $s_j(T)$ go back to E.~Schmidt's work of 1907 on integral
equations with nonsymmetric kernels; the ideals $\Schat p$ were introduced by
Schatten and von Neumann \cite{k:SchattenVonNeumann1946}.  For a compact
operator $T$ on a separable Hilbert space $H$, let $\lambda_j(T)$ denote its
nonzero eigenvalues, each repeated according to its \emph{algebraic}
multiplicity, the dimension of the root subspace
$\bigcup_n\ker(T-\lambda)^n$, and ordered so that
$\abs{\lambda_1}\ge\abs{\lambda_2}\ge\cdots$.  The list may be finite or empty.

\begin{theorem}[Weyl's inequalities \cite{k:Weyl1949}]\label{k:thm:weyl-matrix}
Let $T$ be compact and $p>0$.  For every $n$,
\[
 \prod_{j=1}^n\abs{\lambda_j(T)}\le\prod_{j=1}^ns_j(T),\qquad
 \sum_{j=1}^n\abs{\lambda_j(T)}^p\le\sum_{j=1}^ns_j(T)^p .
\]
In particular, if $T\in\Schat p$, then
$\sum_j\abs{\lambda_j(T)}^p\le\norm T_{\Schat p}^p$.
\end{theorem}

The multiplicative inequality follows from Schur's triangular form applied
to exterior powers; the additive one is then a consequence of weak
majorization, in the logarithmic form of the argument used for
Theorem~\ref{thm:hinge-moments}.  Thus the eigenvalue moments of a
nonselfadjoint operator are controlled by its Schatten norms, but not
conversely: a quasinilpotent operator has no nonzero eigenvalue at all.

If $T\in\Schat1$ and $(e_n)$ is an orthonormal basis of $H$, the series
\[
 \Tr T=\sum_n\ip{Te_n}{e_n}
\]
converges absolutely and its sum does not depend on the basis.  This
\emph{matrix trace} is defined without reference to the spectrum.

\begin{theorem}[Lidskii \cite{k:Lidskii1959}]\label{k:thm:lidskii}
If $T$ is a trace class operator on a separable Hilbert space, then
\[
 \Tr T=\sum_j\lambda_j(T),
\]
the series on the right being absolutely convergent by
Theorem~\ref{k:thm:weyl-matrix}.
\end{theorem}

For a matrix this is the statement that the trace is the sum of the roots of
the characteristic polynomial, and for a normal operator it is immediate from
the spectral theorem.  In general neither argument is available.  The root
vectors of $T$ need not span $H$, and there may be none.  The Volterra operator
$Vf(x)=\int_0^xf(t)\,dt$ on $L^2(0,1)$ is a standard example: it has no
eigenvalues, its singular numbers are $2/((2j-1)\pi)$, and $V^2$ is a trace
class operator whose trace must therefore vanish; indeed its kernel
$(x-y)_+$ is zero on the diagonal.  Lidskii's theorem contains the assertion
that \emph{every} quasinilpotent trace class operator has zero trace, a fact
with no finite-dimensional proof.  It was established only in 1959, half a
century after the theory of Fredholm, Hilbert and Schmidt.

All known proofs use function theory or a substitute for it.  One route passes
through the Fredholm determinant
\[
 \det(I+zT)=\sum_{k\ge0}z^k\,\Tr\Lambda^k(T),
\]
an entire function whose zeros are the points $-1/\lambda_j(T)$ with the
correct multiplicities.  The bound
$\abs{\det(I+zT)}\le\exp(\abs z\norm T_{\Schat1})$ shows that its order is at
most one, and a refinement shows that it is of minimal exponential type.
Hadamard's factorization theorem then gives
\begin{equation}\label{k:eq:fredholm-product}
 \det(I+zT)=\prod_j\bigl(1+z\lambda_j(T)\bigr),
\end{equation}
and the comparison of the coefficients of $z$ is Lidskii's identity.  Another
route puts $T$ in triangular form along a maximal chain of invariant
subspaces and treats the quasinilpotent remainder separately.  We refer to
\cite[Chapter~3]{a:Simon}, \cite[Chapter~III]{k:GohbergKrein}, and to the
short proofs in \cite{k:Erdos1974,k:Power1983}.  The Hilbert space structure
is essential.  Grothendieck \cite{k:Grothendieck1955} showed that on a
general Banach space the spectral trace formula holds for nuclear operators of
order $2/3$ but fails for nuclear operators, and after Enflo's
counterexample to the approximation property \cite{k:Enflo1973} even the
matrix trace of a nuclear operator is not always well defined; see
\cite{k:Pietsch1987}.

We spell out how these facts will be used. In applications it is often
easier to estimate the eigenvalues in an energy space and to compute an
integral in a space of boundary densities. To identify the two answers
we must know both that the relevant power is of trace class and that
the nonzero eigenvalues agree, with their multiplicities.

\smallskip\noindent\emph{Traces of powers.}  If $T\in\Schat p$ and $n\ge p$
is an integer, then $T^n\in\Schat1$, its nonzero eigenvalues are the numbers
$\lambda_j(T)^n$ with the same algebraic multiplicities, and
\begin{equation}\label{k:eq:trace-powers}
 \Tr T^n=\sum_j\lambda_j(T)^n .
\end{equation}
In dimension $d\ge3$ the Neumann--Poincar\'e operator of a smooth domain
belongs to $\Schat p$ exactly for $p>d-1$ (Chapter~\ref{ch:weyl}), so
\eqref{k:eq:trace-powers} applies to its powers of order $n\ge d$.  These are
the spectral moments that enter the zeta functions and determinants of
Chapters~\ref{ch:zeta} and~\ref{ch18:main}.

\smallskip\noindent\emph{Independence of the realization.}  The nonzero
eigenvalues and their algebraic multiplicities are preserved by a similarity
and by the passage from $AB$ to $BA$.  On a smooth boundary the root vectors
of the Neumann--Poincar\'e operator are smooth functions, so the same list
of eigenvalues is obtained on $L^2(\Ga)$, for the adjoint operator, for the
selfadjoint realization on the energy space $H^{-1/2}(\Ga)$, and for
$K_\Om$ on $\cG(\Om)$.  The right-hand side of \eqref{k:eq:trace-powers} is
therefore the same in all these realizations.  The left-hand side, on the
other hand, is computed in whichever realization is convenient.  Lidskii's
theorem is what permits this exchange.

\smallskip\noindent\emph{Integral kernels.}  Let $T$ be a trace class operator
on $L^2(X,\mu)$, where $X$ is a compact space and $\mu$ a finite Borel measure
with full support, and suppose that $T$ has a continuous kernel $k$.  Then
\cite[Theorem~3.9]{a:Simon}
\begin{equation}\label{k:eq:trace-diagonal}
 \sum_j\lambda_j(T)=\Tr T=\int_Xk(x,x)\,d\mu(x).
\end{equation}
For a positive semidefinite continuous kernel the hypothesis $T\in\Schat1$ is
automatic: this is Mercer's theorem \cite{a:Mercer}, which reappears in
Chapter~\ref{ch:kernels}.  Without positivity the hypothesis cannot be
omitted, as the next section shows.

\smallskip\noindent\emph{Determinants.}  Formula
\eqref{k:eq:fredholm-product} identifies Fredholm's determinant, defined by
his series of iterated diagonal integrals, with the canonical product over
the eigenvalues.  For Hilbert--Schmidt operators the first trace need not
exist; Carleman \cite{k:Carleman1921} introduced the regularized determinant
$\det_2(I+T)=\prod_j(1+\lambda_j)e^{-\lambda_j}$ for that case, and the
higher regularizations $\det_n$ serve the classes $\Schat n$.  At the
boundary of the trace class, where the Neumann--Poincar\'e operator of a
three-dimensional domain squared is located, the ordinary trace is replaced
by singular traces, such as the Dixmier traces of Chapter~\ref{ch:weyl};
spectral formulas of Lidskii type for these are developed in
\cite{k:LordSukochevZanin2013}.

\section{Carleman's continuous kernel outside the trace class}
\label{k:sec:carleman-kernel}
\topicmark{carleman-s-example}\topicmark{trace-class-continuous-kernels}

It is tempting to read \eqref{k:eq:trace-diagonal} as a definition and to
expect every continuous kernel on a compact interval to define a trace class
operator.  This is false.  The first example is due to Carleman
\cite{k:Carleman1918}, in a short note written as a letter to A.~Wiman
shortly after his dissertation on the Neumann--Poincar\'e operator of domains
with corners \cite{h:Carleman1916}, to which the note refers.  Wiman had asked
whether the order of the Fredholm determinant of a continuous kernel can
reach its upper bound $2$.  Carleman's answer is contained in the following
statement.

\begin{theorem}[Carleman \cite{k:Carleman1918}]\label{k:thm:carleman-example}
There exists a continuous, even, $2\pi$-periodic real function
\[
 F(x)\sim\sum_{n\ge1}A_n\cos nx
 \qquad\text{with}\qquad
 \sum_{n\ge1}\abs{A_n}^{2-\delta}=\infty\quad\text{for every }0<\delta<2.
\]
The kernel
\begin{equation}\label{k:eq:carleman-kernel}
 K(x,y)=\frac1\pi\bigl(F(x-y)-F(x+y)\bigr),\qquad 0\le x,y\le\pi,
\end{equation}
is real, symmetric and continuous.  The integral operator it defines on
$L^2(0,\pi)$ is selfadjoint, has the eigenfunctions $\sin kx$ with eigenvalues
$A_k$, $k\ge1$, and belongs to $\Schat2$ but to no class $\Schat p$ with
$p<2$.  In particular it is not of trace class, and its Hilbert--Schmidt regularized Fredholm determinant
has order exactly $2$.
\end{theorem}

Let us first deduce the assertions concerning the operator from the
properties of $F$. The difference of the two translates in
\eqref{k:eq:carleman-kernel} cancels the constant term. Applying the
addition formula for the cosine to the remaining terms, we obtain
\[
 F(x-y)-F(x+y)\sim2\sum_{n\ge1}A_n\sin nx\,\sin ny,
\]
with convergence in $L^2$ of the square, and
$\int_0^\pi\sin ny\,\sin ky\,dy=\tfrac\pi2\delta_{nk}$.  The functions
$\sin kx$ are complete in $L^2(0,\pi)$, so the eigenvalues are exactly the
Fourier coefficients $A_k$, and the singular numbers are their absolute
values.  The normalization in \eqref{k:eq:carleman-kernel} is ours.

The substance of the theorem is the function $F$.  Parseval's identity gives
$\sum\abs{A_n}^2<\infty$ for every square-integrable function, and for
functions of bounded variation $A_n=O(1/n)$.  Carleman shows that continuity
alone gives nothing beyond Parseval.  His construction rests on trigonometric
polynomials of S.~Bernstein whose coefficients are Legendre symbols modulo a
prime $p\equiv1\pmod 4$, averaged in the manner of Fej\'er.  The evaluation
of Gauss sums keeps them uniformly bounded, while the sum of the absolute
values of their coefficients is of order $\sqrt p$.  A series of such
polynomials, with summable weights and rapidly increasing primes, converges
uniformly to a continuous function whose coefficients satisfy
$\sum_{n\le m}\abs{A_n}\ge c\sqrt m/\log^2m$ for infinitely many $m$; H\"older's
inequality then excludes convergence of $\sum\abs{A_n}^{2-\delta}$.  A much
later theorem of de~Leeuw, Katznelson and Kahane
\cite{k:deLeeuwKatznelsonKahane1977} states that every square-summable
sequence is dominated in modulus by the Fourier coefficients of some
continuous function, which gives Carleman's function at once.

\begin{remark}[What the example shows]\label{k:rem:carleman-lessons}
(a) The integral of the kernel over the diagonal exists and equals $F(0)$,
yet the operator has no trace: the series $\sum_kA_k$ of its eigenvalues is not
absolutely convergent, and the sum over an orthonormal basis depends on the
basis.  Formula \eqref{k:eq:trace-diagonal} is a theorem about trace class
operators, not a definition of the trace.

(b) On the circle group, convolution with a continuous function $F$ is a
normal operator whose eigenvalues are the Fourier coefficients of $F$.  It is
of trace class precisely when the Fourier series of $F$ converges absolutely.
The existence of continuous kernels outside $\Schat1$ is therefore
equivalent to the existence of continuous functions outside Wiener's
algebra, and Carleman's function is the extreme case.

(c) Positivity or smoothness restores the trace.  A continuous positive
semidefinite kernel is of trace class by Mercer's theorem.  A kernel
satisfying a H\"older condition of exponent $\alpha$ has, by a theorem
going back to Fredholm \cite{h:Fredholm1903}, a determinant of order at most
$2/(2\alpha+1)$; for $\alpha>1/2$ the operator is of trace class.  The
general relation between smoothness of a kernel and the decay of its
eigenvalues is the subject of the Hille--Tamarkin theory
\cite{k:HilleTamarkin1931,k:Koenig1986}.

(d) For the Neumann--Poincar\'e operator the lesson is that membership in a
Schatten class is governed by the regularity of the boundary and by the
dimension, never by continuity of the kernel alone.  On a smooth planar
curve the kernel is smooth and the operator lies in every $\Schat p$.  On a
smooth surface in $\R^d$, $d\ge3$, the kernel is weakly singular, the
eigenvalues obey a Weyl law, and the critical ideal is $\weakS{d-1}$
(Chapter~\ref{ch:weyl}).  On a curvilinear polygon the operator is not
compact, which was the discovery of Carleman's dissertation.
\end{remark}

We shall therefore use the trace in two distinct ways. In the
variational argument the projection has finite rank, and no
summability of the eigenvalues of the operator is required. In
Chapter~\ref{ch:zeta} we shall integrate a kernel over the
diagonal. There we first take a sufficiently high power and use
Theorems~\ref{k:thm:weyl-matrix} and~\ref{k:thm:lidskii} to identify
the result with a spectral sum. Carleman's example explains why the
order of these operations matters.

% ============================================================================
% Chapter 2
% ============================================================================
\chapter{Hodge Theory and Clifford Analysis}\label{ch:hodge}\label{h:sec:hodge}

In the plane let $u$ and $v$ be conjugate harmonic functions.
The Cauchy--Riemann equations say that knowledge of $du$ gives
$dv$ by a rotation. Which of these objects should take the place
of an analytic function in higher dimensions?

We shall have occasion to give two answers. For the
Neumann--Poincar\'e problem we keep the differential $du$.
For the inequality of Friedrichs we keep the function $u$ and seek
a conjugate for it. In the latter problem the area form implicit
in a rotation in the plane becomes important. The conjugate in
$\R^d$ will have $\binom d2$ components. We introduce the exterior
algebra in order to write the equations for both problems with the
same operator $d+\delta$.

\section{The de Rham complex and its Clifford representation}
For background on Hodge decompositions, vector potentials and regularized
Poincar\'e operators, see \cite{h:ABDG1998,h:CostabelMcIntosh2010,h:Schwarz1995}.
For Clifford analysis and its reproducing kernels, see
\cite{a:BrackxSommenVanAcker1994,h:DelangheSommenSoucek1992}.
Section~\ref{h:sec:perspective} places these tools in their historical and
mathematical context.

\topicmark{de-rham-complex}\topicmark{clifford-algebra}\topicmark{hodge-dirac-operator}
The dimension is $d\ge2$. Differential forms are initially real; complexification will be used when spectral decompositions require it. The notation $d$ for the exterior derivative is distinguished from the dimension by its action on a form. The constructions on a bounded domain use its ordinary Sobolev spaces and zero extension. They do not require an inverse of an intrinsic Hodge--Dirac operator with unspecified boundary conditions.

Let $\Lambda^k=\Lambda^k(\R^d)$ and $\Lambda=\bigoplus_{k=0}^d\Lambda^k$, with the Euclidean inner product in which the $dx_J$ are orthonormal. For an increasing multi-index $J=(j_1,\ldots,j_k)$ write $dx_J=dx_{j_1}\wedge\cdots\wedge dx_{j_k}$. Contraction by the coordinate vector $e_i$ is defined by
\[
 \iota_{e_i}(dx_J)
 =\sum_{r=1}^k(-1)^{r-1}\delta_{i j_r}
 dx_{j_1}\wedge\cdots\wedge\widehat{dx_{j_r}}\wedge\cdots\wedge dx_{j_k}.
\]
The hat indicates omission. Thus $\iota_{e_1}(dx_1\wedge dx_2)=dx_2$ and $\iota_{e_2}(dx_1\wedge dx_2)=-dx_1$. Put $\varepsilon_j\omega=dx_j\wedge\omega$ and $\iota_j\omega=\iota_{e_j}\omega$. These satisfy the canonical anticommutation relations
\[
 \varepsilon_i\varepsilon_j+\varepsilon_j\varepsilon_i=0,\qquad
 \iota_i\iota_j+\iota_j\iota_i=0,\qquad
 \varepsilon_i\iota_j+\iota_j\varepsilon_i=\delta_{ij}I .
\]
For example, in the last identity with $i=j$ there are two possibilities.
If $dx_j$ occurs in a basis form, contraction followed by exterior
multiplication restores the form, while exterior multiplication first
gives zero. If $dx_j$ is absent, the roles of the two operations are
interchanged. For $i\ne j$, the signs of the two nonzero contributions,
when present, are opposite. The same description shows that
$\varepsilon_j^*=\iota_j$ for the coefficient inner product.

The exterior derivative and the coderivative are
\begin{equation}\label{h:eq:d-delta}
 d=\sum_j\varepsilon_j\partial_j,\qquad \delta=-\sum_j\iota_j\partial_j,
\end{equation}
so that $d^2=\delta^2=0$ and $d\delta+\delta d=-\Delta$ coefficientwise. On one-forms $\delta u=-\diver u$. For $u\in H^1_0(\Om;\Lambda)$,
\begin{equation}\label{h:eq:hodge-energy}
 \norm{\nabla u}_2^2=\norm{du}_2^2+\norm{\delta u}_2^2,
\end{equation}
the boundary energy identity needed later. To prove it, first take a smooth compactly supported form. Integration by parts and $\varepsilon_j^*=\iota_j$ show that $d$ and $\delta$ are formal adjoints. Therefore
\[
 \norm{du}_2^2+\norm{\delta u}_2^2
 =\ip{u}{(\delta d+d\delta)u}
 =\ip{u}{-\Delta u}=\norm{\nabla u}_2^2.
\]
The anticommutation relations give $d^2=\delta^2=0$ and $\delta d+d\delta=-\Delta$ directly. Density of compactly supported smooth forms in $H^1_0$ proves \eqref{h:eq:hodge-energy} in the stated space. In particular, for a vector field $u\in H^1_0(\Om;\R^d)$,
\[
 \norm{\nabla u}_2^2
 =\norm{\operatorname{div}u}_2^2
   +\sum_{i<j}\norm{\partial_i u_j-\partial_j u_i}_2^2.
\]
The zero boundary value of $u$ is important here. For a general $H^1$
field the integration by parts used above produces a boundary term.

The operators $c_j=\varepsilon_j-\iota_j$ satisfy $c_ic_j+c_jc_i=-2\delta_{ij}$, so $\Lambda$ carries the standard real representation of $\mathrm{Cl}_{0,d}$, and
\begin{equation}\label{h:eq:dirac}
 D=\sum_jc_j\partial_j=d+\delta,\qquad D^2=-\Delta .
\end{equation}
The defining relations of the real Clifford algebra are $e_i e_j+e_j e_i=-2\delta_{ij}$. The assignment $e_j\mapsto c_j$ realizes this algebra on $\Lambda$. For an increasing $J$, the product $c_{j_1}\cdots c_{j_k}$ applied to the scalar $1$ gives $dx_J$. Consequently the $2^d$ ordered monomials are linearly independent in this representation and form a basis of $\mathrm{Cl}_{0,d}$.

Identify that basis with the orthonormal exterior basis. Clifford conjugation is the anti-automorphism $\overline{e_j}=-e_j$, and the real scalar-part pairing is
\[
 (a,b)_{\mathrm{Cl}}=\operatorname{Sc}(\overline a b).
\]
Left and right multiplication by a basis monomial are orthogonal transformations: each permutes the ordered basis up to signs. In particular, multiplication on either side by a unit vector $q$ is orthogonal, since $\overline q q=1$. The field operator $D$ differentiates coefficients and multiplies from the left, so
\[
 D(Fa)=(DF)a\qquad (a\text{ a constant Clifford element}).
\]
It follows, in particular, that if $DF=0$, then $Fa$ is again a solution
for every constant $a$. We shall use this fact when we sum over a
Clifford basis in Chapter~\ref{ch:kyfan}. The identification we made
above concerns the underlying vector spaces and their inner products.
For example, $dx_j\wedge dx_j=0$, whereas $e_j^2=-1$.

\begin{example}[A harmonic differential]
If $h$ is a scalar function, then the exact one-form $dh$ satisfies $d(dh)=0$ and $\delta(dh)=-\Delta h$. Thus $D(dh)=0$ precisely when $h$ is harmonic. For $h(x)=x_1x_2$, for example,
\[
 dh=x_2\,dx_1+x_1\,dx_2,
\]
and both its exterior derivative and its divergence vanish. This is the simplest nonconstant member of the polynomial gradient filtration used throughout the memoir.
\end{example}

\section{Helmholtz projection and the pressure Schur complement}\topicmark{helmholtz-projection}\topicmark{hodge-beurling-reflection}

It is useful to look first at a single frequency, say $\xi=e_1$.
Separate a form into the terms containing $dx_1$ and those which
do not contain it. In the first group, removing $dx_1$ by contraction
and putting it back by exterior multiplication restores the term.
In the second group the same operation gives zero. Thus
$\varepsilon_1\iota_1$ selects the first group. Reversing the order
selects the second. On one-forms the first operation simply takes
the component in the direction of the frequency.

For $\xi\ne0$ put $\varepsilon_\xi=\sum_j\xi_j\varepsilon_j$ and $\iota_\xi=\sum_j\xi_j\iota_j$. Their anticommutator is $|\xi|^2I$, and their squares vanish. The Fourier symbols of $d$ and $\delta$ are $i\varepsilon_\xi$ and $-i\iota_\xi$, respectively. Hence
\[
 \frac{\varepsilon_\xi\iota_\xi}{|\xi|^2},
 \qquad
 \frac{\iota_\xi\varepsilon_\xi}{|\xi|^2}
\]
are complementary orthogonal projections. Indeed, they are selfadjoint,
their sum is $I$ and their product is zero since $\iota_\xi^2=0$.
These three properties imply that each is idempotent. Their values at
$\xi=0$ are immaterial for $L^2$ functions. Observe also that the
Fourier transform of an $L^2$ harmonic form on $\R^d$ is supported at
the origin and hence vanishes almost everywhere. We thus obtain
$L^2(\R^d;\Lambda^k)=\overline{\ran d}\oplus\overline{\ran\delta}$.
We denote the corresponding projections by
\[
 P_{\mathrm{ex}}=d\delta(-\Delta)^{-1},\qquad P_{\mathrm{coex}}=\delta d(-\Delta)^{-1}=I-P_{\mathrm{ex}},
\]
and let
\begin{equation}\label{h:eq:hodge-reflection}
 \mathfrak B_{\R^d}=P_{\mathrm{coex}}-P_{\mathrm{ex}}=I-2P_{\mathrm{ex}}=(\delta-d)(\delta+d)^{-1}
\end{equation}
be the Hodge--Beurling reflection, which fixes our sign convention. The last expression is understood through its bounded order-zero Fourier multiplier; it does not assert that $(\delta+d)^{-1}$ alone is bounded on $L^2$. The complementary-projection formulas prove
\[
 \mathfrak B_{\R^d}^*=\mathfrak B_{\R^d},\qquad
 \mathfrak B_{\R^d}^2=I,\qquad
 \norm{\mathfrak B_{\R^d}F}_2=\norm F_2.
\]
On one-forms, $P_{\mathrm{ex}}=P_\nabla=-\nabla(-\Delta)^{-1}\diver$, the Helmholtz projection, with multiplier $\xi\xi^{\mathsf T}/\abs\xi^2$; in the plane, \eqref{h:eq:hodge-reflection} is a form of the Beurling transform \cite{h:IwaniecMartin,h:PSW}. In terms of the Newtonian potential $N=(-\Delta)^{-1}$, with kernel $g_d$ ($-\Delta g_d=\delta_0$),
\begin{equation}\label{h:eq:free-grad}
 P_\nabla F=-\nabla\diver NF .
\end{equation}
The \emph{Dirichlet} counterpart replaces $N$ by the Dirichlet Green operator $G=(-\Delta_D)^{-1}$ of $\Om$, acting componentwise. It appears through the pressure Schur operator
\begin{equation}\label{h:eq:dir-grad}
 S_\Om p=-\diver G\nabla p,\qquad p\in L^2_0(\Om),
\end{equation}
of the Dirichlet Stokes system (Chapter~\ref{ch:cosserat}). The inverse $G:H^{-1}(\Om)\to H^1_0(\Om)$ is defined variationally by
\[
 \int_\Om\nabla(Gf)\cdot\nabla v=\langle f,v\rangle,
 \qquad v\in H^1_0(\Om).
\]
Let us compare \eqref{h:eq:free-grad} and \eqref{h:eq:dir-grad}.
In the first formula we start with a vector field, apply the Newtonian
potential componentwise, and take the gradient of a scalar function.
In the second formula we start with a scalar pressure $p$. We solve
$-\Delta u=\nabla p$ with zero Dirichlet data and then take $-\diver u$.
In particular, the boundary condition is imposed on the vector field
$u$. Interchanging differentiation and solution of this boundary value
problem would change the boundary data. The operator $S_\Om$ is in
general not a projection. We study its positivity and its action on
harmonic pressures in Chapter~\ref{ch:cosserat}.

\section{Monogenic Bergman spaces}

Let $\Om\subset\R^d$ be bounded and connected with Lipschitz boundary. The smooth domains used for the spectral results satisfy this hypothesis. The \emph{monogenic Bergman space} is
\[
 \cMon(\Om)=\{F\in L^2(\Om;\Lambda):\ DF=0\text{ in }\mathcal D'(\Om)\}.
\]
If $F_j\to F$ in $L^2$ and $DF_j=0$ distributionally, testing against compactly supported smooth forms gives $DF=0$. Thus $\cMon(\Om)$ is closed. Since $D^2=-\Delta$, every coefficient is harmonic and therefore smooth in the interior. The mean-value inequality gives bounded point evaluations, uniformly on compact subsets. Hence $\cMon(\Om)$ is a reproducing-kernel Hilbert space with values in $\Lambda$. Two graded subspaces will be used.

\emph{Harmonic gradients.} For a one-form, $D(\nabla u)=dd u+\delta\nabla u=-\Delta u$. Hence
\[
 \cG(\Om)=\{\nabla u:\ u\in H^1(\Om),\ \Delta u=0\}
\]
consists of the exact monogenic one-forms. To see that it is closed,
suppose that $(\nabla u_j)$ is Cauchy in $L^2$ and subtract the mean
from each $u_j$. The Poincar\'e inequality shows that $(u_j)$ is Cauchy
in $H^1(\Om)$. Its limit is harmonic by the weak equation, and its
gradient is the given limit of the gradients. We call $\cG(\Om)$ the
Bergman space of harmonic gradients. Its polynomial filtration is
\[
 \FF_L=\{\nabla h:\ h\text{ a harmonic polynomial},\ \deg h\le L\},
\]
with $\dim\FF_L=N_{d,L}=\binom{L+d-1}{d-1}+\binom{L+d-2}{d-1}-1$.
When $d=2$ and $\Om$ is simply connected, $\nabla u\mapsto u_x-iu_y=2\partial_zu$ is a real-linear isometry of $\cG(\Om)$ onto $A^2(\Om)$. The rotation $J(v_1,v_2)=(-v_2,v_1)$ corresponds to multiplication by $-i$, and
\begin{equation}\label{h:eq:planar-J}
 P_\nabla+J^{\mathsf T}P_\nabla J=I\qquad\text{on }L^2(\R^2;\R^2),
\end{equation}
because the longitudinal and transverse projections at each frequency add up to the identity.

\smallskip\noindent\emph{Historical perspective: energy and global exactness.}
Korn's treatment of the Dirichlet minimum principle \cite[pp.~203--205, especially (40), p.~204]{h:Korn1899} explicitly gives the energy decomposition now written as
\[
 \int_\Om |\nabla(u+v)|^2=\int_\Om|\nabla u|^2+\int_\Om|\nabla v|^2,
 \qquad \Delta u=0,\quad v\in H^1_0(\Om).
\]
Indeed, the weak harmonic equation gives $\int_\Om\nabla u\cdot\nabla v=0$. On a bounded Lipschitz domain, harmonic extension of the trace of an $H^1$ function therefore yields the orthogonal decomposition $\nabla H^1(\Om)=\cG(\Om)\oplus\nabla H^1_0(\Om)$ in the gradient norm. This is the modern Sobolev formulation of the classical energy calculation.

The restriction to exact one-forms in $\cG(\Om)$ is essential. In his treatment of toroidal surfaces, Korn allows a potential to have a constant jump across a cut while its first derivatives remain single-valued \cite[pp.~361--369, particularly (67), p.~365]{h:Korn1899}. The jump equals the circulation around a generator (with compatible orientations). In modern terms, a smooth closed and co-closed one-form need not be globally exact: exactness requires the vanishing of all periods. Connectedness of the boundary alone does not remove this obstruction, as a solid torus illustrates. Korn's cut-and-period argument is a classical antecedent of this distinction, not a general de Rham or Hodge decomposition theorem. The space used here consists of gradients of globally single-valued finite-energy harmonic potentials.

\emph{Conjugate fields.} For a scalar $p$ and a two-form $g$, $D(p-g)=dp-\delta g-dg$. Hence $p-g$ is monogenic exactly when
\begin{equation}\label{h:eq:conjugate-pair}
 \delta g=dp,\qquad dg=0 .
\end{equation}
These are the Friedrichs--Velte conjugate pairs. Suppose the affine set of $L^2$ two-forms satisfying $\delta g=dp$ is nonempty. It is closed, because the equation is interpreted in distributions, and therefore has a unique element $g_{\min}$ of least norm. This element is characterized by
\[
 g_{\min}\perp\ker\delta.
\]
Indeed, the difference of any two solutions belongs to $\ker\delta$,
so this orthogonality is exactly the condition for minimal norm. If
$\eta$ is a compactly supported smooth three-form, then
$\delta\eta\in\ker\delta$. Hence
$\langle dg_{\min},\eta\rangle=\langle g_{\min},\delta\eta\rangle=0$.
This proves the second equation in \eqref{h:eq:conjugate-pair}.
Conversely, satisfying both equations still allows us to add a closed
and coclosed two-form.

In the plane $dg=0$ holds automatically. Writing $p=u$ and
$g=v\,dx_1\wedge dx_2$, we recover the Cauchy--Riemann equations for
$u+iv$, up to the choice of orientation. Adding a constant to $v$
leaves these equations unchanged, and the least norm is attained by
choosing $v$ of mean zero. On the ambient scalar--two-form space the
grading reflection
\begin{equation}\label{h:eq:grading}
 J_{02}(p+g)=p-g
\end{equation}
compares the scalar and two-form energies. It is selfadjoint and involutive on that ambient space. It need not preserve the monogenic pair space; its orthogonal compression is the selfadjoint contraction used in the Friedrichs variational problem.

\section{Compression of the Helmholtz projection}

Let $E_\Om$ denote extension by zero to $\R^d$ and $R_\Om$ restriction
to $\Om$. If $F=\nabla u$ with $u$ harmonic in $\Om$, then $\diver F=0$
in $\Om$. One may therefore wonder how the divergence in
\eqref{h:eq:free-grad} can give a nonzero answer. The point is that we
first extend the field by zero and then take its divergence in all of
$\R^d$. More precisely, we put
\begin{equation}\label{h:eq:GammaOmega}
 \Gamma_\Om F=R_\Om P_\nabla E_\Om F,\qquad F\in\cG(\Om),\qquad
 B_\Om=I-2\Gamma_\Om=R_\Om\mathfrak B^{(1)}_{\R^d}E_\Om\big|_{\cG(\Om)} .
\end{equation}
For a smooth harmonic $u$ and a compactly supported test function $\varphi$, Green's formula gives
\[
 \langle\operatorname{div}(E_\Om\nabla u),\varphi\rangle
 =-\int_\Om\nabla u\cdot\nabla\varphi
 =-\langle\partial_\nu u,\varphi|_{\partial\Om}\rangle.
\]
The same identity holds for $u\in H^1(\Om)$ with its weak Neumann trace. Thus the discontinuity of the zero extension is essential: the distributional divergence of $E_\Om\nabla u$ is $-(\partial_\nu u)\,\delta_{\partial\Om}$. This boundary term is what links \eqref{h:eq:GammaOmega} to layer potentials (Chapter~\ref{ch:bergman}). The compression to all vector fields is a positive contraction, since
\[
 \langle R_\Om P_\nabla E_\Om F,F\rangle
 =\norm{P_\nabla E_\Om F}_{L^2(\R^d)}^2.
\]
In Chapter~\ref{ch:bergman} we shall prove that the compression
preserves $\cG(\Om)$. There is a useful way to see what happens
to the identity $\mathfrak B_{\R^d}^2=I$. Apply the reflection
to $E_\Om F$ and separate the two parts of its squared norm.
For a harmonic gradient $F$ we obtain
\[
 \|F\|_{L^2(\Om)}^2-\|B_\Om F\|_{L^2(\Om)}^2
     =\|\mathfrak B_{\R^d}^{(1)}E_\Om F\|_{L^2(\R^d\setminus\overline\Om)}^2 .
\]
The loss accounts for the part of the reflected field in the
exterior. All operations here take place in the ambient space
before restriction. No boundary condition for an inverse of
$d+\delta$ in $\Om$ has been imposed.

\section{Newtonian potentials and torsion functions}\label{h:sec:two-potentials}

We now compute the action of $\Gamma_\Om$ on constant vectors and of
$S_\Om$ on linear functions of mean zero. These are the simplest tests
for invariance of the two polynomial spaces. The functions which enter
the computations are the Newtonian potential of the domain and its
torsion function, respectively. They are given by
\[
 N\chi_\Om(x)=\int_\Om g_d(x-y)\,dy,\qquad \tau_\Om=G1\quad(-\Delta\tau_\Om=1,\ \tau_\Om\in H^1_0(\Om)).
\]
By \eqref{h:eq:free-grad}, for $e\in\R^d$ the constant field $e$ satisfies $P_\nabla E_\Om e=-\nabla(e\cdot\nabla N\chi_\Om)$, so
\begin{equation}\label{h:eq:Gamma-constants}
 \Gamma_\Om e=-\nabla^2(N\chi_\Om)\,e\qquad\text{in }\Om .
\end{equation}
By \eqref{h:eq:dir-grad}, for the centered linear pressure $e\cdot(x-c)$, where $c$ is the centroid, $G\nabla(e\cdot x)=\tau_\Om e$, so
\begin{equation}\label{h:eq:S-linear}
 S_\Om(e\cdot(x-c))=-e\cdot\nabla\tau_\Om .
\end{equation}
Thus, by varying $e$ in \eqref{h:eq:Gamma-constants} we obtain all
columns of the Hessian of $N\chi_\Om$. By varying $e$ in
\eqref{h:eq:S-linear} we obtain all first derivatives of $\tau_\Om$.
Requiring constant outputs in the first case and affine outputs in
the second case leads in either case to a quadratic potential.

Both potentials have Laplacian $-1$ in $\Om$. The first is quadratic in $\Om$ exactly for ellipsoids, by the converse of Newton's theorem \cite{h:DF,h:Dive,h:Karp,h:Nikliborc}. The second is quadratic exactly for ellipsoids by an elementary argument: a quadratic polynomial vanishing on $\partial\Om$ and positive inside has an ellipsoid as positivity set, and $\Om$ is open and closed in it (Theorem~\ref{a:thm:three-block-rigidity}). On an ellipsoid both potentials are explicit. With $A=\diag(\alpha_i)$, $\alpha_i=\ell_i^{-2}$, and $\Delta_E(s)=\prod_i(\ell_i^2+s)^{1/2}$,
\begin{equation}\label{h:eq:depol}
 \begin{aligned}
 -\partial_i^2N\chi_E&=D_i:=\frac{\prod_j\ell_j}{2}
       \int_0^\infty\frac{ds}{(\ell_i^2+s)\Delta_E(s)},\\
 \tau_E&=\frac{1-x^{\mathsf T}Ax}{2\tr A},\qquad
       -\partial_i^2\tau_E=\frac{\alpha_i}{\tr A}.
 \end{aligned}
\end{equation}
with $\sum_iD_i=1=\sum_i\alpha_i/\tr A$. The $D_i$ are the classical depolarization factors. In dimension three they are elliptic integrals; in general they retain the displayed one-dimensional integral representation. The Dirichlet factors $\alpha_i/\tr A$ are rational in the semiaxes.

For a ball of radius $R$ centered at the origin the two potentials
differ in the interior by a constant. In fact
\[
           \tau(x)=\frac{R^2-|x|^2}{2d},
   \qquad  -\nabla^2 U(x)=-\nabla^2\tau(x)=\frac1d I .
\]
On an ellipse their difference is in general a nonconstant
harmonic quadratic. Thus even the first example beyond the ball
requires us to distinguish the two inverses of the Laplacian.

\section{Harmonic forms, Clifford analysis and Dirac operators in perspective}
\sectionmark{Harmonic forms and Dirac operators}
\label{h:sec:perspective}

The formalism of this chapter is elementary, and in the memoir it is used
only on Euclidean domains.  Each of its three ingredients, harmonic forms,
the Clifford product and the operator $D=d+\delta$, has, however, a long
history and a central place in modern mathematics.  The following notes are
meant to show that the language adopted here is the natural one, and to
direct the reader to the literature.  No result stated in this section is
used later.

\subsection{Harmonic forms and algebraic geometry}
\topicmark{harmonic-form}\topicmark{hodge-theory}

The potential theory of the nineteenth century and the theory of algebraic
functions were born together.  Riemann based his theory of abelian integrals
on Dirichlet's principle: on a compact Riemann surface of genus $g$ the
holomorphic differentials form a space of dimension $g$, their real parts
are exactly the harmonic one-forms, and a harmonic one-form is determined by
its periods.  The difficulties with Dirichlet's principle which Neumann's
method of the arithmetic mean was designed to circumvent (see the
Introduction) were, in the first place, difficulties in Riemann's
existence proofs.

Hodge extended this picture to all degrees and all dimensions
\cite{h:Hodge1941}.  On a compact oriented Riemannian manifold $M$ a form
$\omega$ is harmonic if $d\omega=0$ and $\delta\omega=0$, equivalently
$(d\delta+\delta d)\omega=0$.  Hodge's theorem asserts that every de~Rham
cohomology class contains exactly one harmonic form, so that
\[
 H^k(M;\R)\cong\mathcal H^k(M)=\ker(d+\delta)\cap C^\infty(M;\Lambda^k),
\]
and that $L^2(M;\Lambda^k)=\mathcal H^k\oplus\overline{\ran d}\oplus
\overline{\ran\delta}$.  The complete proofs are due to Weyl and Kodaira
\cite{h:Weyl1940,h:Kodaira1949}; see also \cite{h:deRham1955}.  Weyl's
\emph{method of orthogonal projection} \cite{h:Weyl1940} is, in the simplest
case of vector fields on a domain, precisely the decomposition
$\nabla H^1(\Om)=\cG(\Om)\oplus\nabla H^1_0(\Om)$ and the Helmholtz
projection used throughout this memoir.  It was devised as the rigorous form
of Dirichlet's principle.

On a compact K\"ahler manifold, in particular on a smooth complex projective
variety, the Laplacians of $d$, $\partial$ and $\overline\partial$ are
proportional.  Harmonic forms then split by bidegree and one obtains the
Hodge decomposition
\[
 H^k(M;\C)=\bigoplus_{p+q=k}H^{p,q}(M),\qquad
 \overline{H^{p,q}}=H^{q,p}.
\]
The consequences are among the cornerstones of complex algebraic geometry:
the odd Betti numbers of a projective variety are even, the hard Lefschetz
theorem and the Hodge--Riemann bilinear relations hold, the signature of the
intersection form on a surface is computed by the Hodge index theorem, and
the vanishing and embedding theorems of Kodaira follow from a Bochner
identity of the same type as \eqref{h:eq:hodge-energy}.  The variation of the
decomposition in families is the subject of Griffiths' theory of period
maps, and the Hodge conjecture, which asks which classes in
$H^{p,p}(M)\cap H^{2p}(M;\mathbb Q)$ are represented by algebraic cycles,
remains open.  We refer to \cite{h:GriffithsHarris1978,h:Voisin2002}.

On a compact manifold \emph{with boundary} the harmonic fields, the forms
with $d\omega=0=\delta\omega$, form an infinite-dimensional space, and finite
dimensional cohomological spaces are recovered only after a boundary
condition is imposed: tangential or normal components vanish.  This is the
Hodge theory of Duff--Spencer, Friedrichs and Morrey
\cite{h:DuffSpencer1952,h:Friedrichs1955,h:Schwarz1995}.  The memoir is
concerned with the complementary object.  The space $\cG(\Om)$ consists of
exact harmonic fields with \emph{no} boundary condition; it is infinite
dimensional, it carries a reproducing kernel, and its role is that of a
Bergman space, not of a cohomology group.  The topology of $\Om$ enters only
through the distinction between closed and exact fields discussed above, and
through the density theorem of Chapter~\ref{ch:approximation}.

\subsection{Clifford analysis and boundary value problems on Lipschitz domains}
\topicmark{clifford-analysis}\topicmark{cauchy-integral-clifford}
\topicmark{lipschitz-domain}

Clifford introduced his algebras in 1878 as a common extension of Grassmann's
exterior algebra and Hamilton's quaternions \cite{h:Clifford1878}.  A function
theory for the associated first-order operator was begun in the 1930s by
Fueter for quaternions and by Moisil and Th\'eodoresco, whose system for a
scalar and a vector field in $\R^3$ is the system \eqref{h:eq:conjugate-pair}
of this chapter, with the two-form identified with a vector field \cite{h:Fueter1935,h:MoisilTheodoresco1931}.  The subject was
developed systematically by Delanghe and his school
\cite{h:BrackxDelangheSommen1982,h:DelangheSommenSoucek1992}.  Independently,
Stein and Weiss \cite{h:SteinWeiss1960} recognized that the gradient of a
harmonic function is the correct higher-dimensional substitute for an
analytic function: $\abs{\nabla u}^p$ is subharmonic for $p\ge(d-2)/(d-1)$,
and this is the basis of the real-variable theory of Hardy spaces.  The space
$\cG(\Om)$ is the Bergman space of the Stein--Weiss theory.

Monogenic functions have a Cauchy formula.  If $\Sigma=\partial\Om$ is a
Lipschitz surface with unit normal $\nu$, and $\omega_{d-1}=\abs{S^{d-1}}$,
the Clifford--Cauchy integral
\begin{equation}\label{h:eq:clifford-cauchy}
 \mathcal C_\Sigma f(x)=\frac{2}{\omega_{d-1}}\,\mathrm{p.v.}\!\int_\Sigma
 \frac{y-x}{\abs{y-x}^d}\,\nu(y)\,f(y)\,d\sigma(y),\qquad x\in\Sigma,
\end{equation}
in which $y-x$ and $\nu(y)$ are multiplied as Clifford vectors, has a kernel
which is monogenic in $x$ away from $y$.  When the operator is bounded on
$L^2(\Sigma)$ it satisfies $\mathcal C_\Sigma^2=I$, and
$\tfrac12(I\pm\mathcal C_\Sigma)$ are the projections onto the Hardy spaces of
boundary values of monogenic fields in $\Om$ and in its exterior.  The point
which makes \eqref{h:eq:clifford-cauchy} indispensable for potential theory
is the following.  For a \emph{scalar} density $f$, the scalar part of
$\mathcal C_\Sigma f$ is, up to sign and normalization, the double layer
potential $\int_\Sigma\frac{(y-x)\cdot\nu(y)}{\abs{y-x}^d}f(y)\,d\sigma(y)$,
that is, the Neumann--Poincar\'e operator, while the bivector part consists of
the tangential derivatives of the single layer potential.  The double layer
potential alone is not the boundary value of an operator with an algebraic
structure; the Cauchy integral is.

On a smooth boundary the double layer kernel is weakly singular, the
Neumann--Poincar\'e operator is compact, and the method of Neumann, Poincar\'e
and Fredholm applies.  On a Lipschitz boundary the kernel is of
Calder\'on--Zygmund type, the operator is in general not compact (this is
already visible at a corner, as Carleman found \cite{h:Carleman1916}), and
even its boundedness on $L^2$ was open for decades.  It follows from the
theorem of Coifman, McIntosh and Meyer \cite{h:CoifmanMcIntoshMeyer1982} on
the Cauchy integral along Lipschitz curves, through Calder\'on's method of
rotations.  Verchota \cite{h:Verchota1984} then proved, by means of Rellich
identities, that $\pm\tfrac12I+K^*$ are invertible on the appropriate $L^2$
spaces, thereby solving the Dirichlet and Neumann problems with $L^2$ data
on every Lipschitz domain by layer potentials; see \cite{h:Kenig1994}.  A
direct proof in all dimensions, with no reduction to the plane, was given
through the Clifford--Cauchy integral by Murray \cite{h:Murray1985} and
McIntosh \cite{h:McIntosh1989}, and extended by Li, McIntosh and Semmes
\cite{h:LiMcIntoshSemmes1992} and Li, McIntosh and Qian
\cite{a:LiMcIntoshQian} to a holomorphic functional calculus:
$\mathcal C_\Sigma$ is the sign of a Dirac operator on $\Sigma$.  In this
formulation a Rellich identity compares the norms of the scalar and
bivector parts of the boundary value of a monogenic field.  The same circle of ideas, quadratic estimates for perturbed Dirac
operators, led to the solution of Kato's square root problem and to its
first-order reformulation by Axelsson, Keith and McIntosh
\cite{h:AHLMT2002,h:AxelssonKeithMcIntosh2006}.  Systematic accounts are
\cite{h:GilbertMurray1991,a:Mitrea,h:Rosen2019}, and the applications to
Maxwell's equations and Hodge--Dirac operators on Lipschitz domains in
\cite{h:McIntoshMitrea,h:McIntoshMonniaux} are of direct relevance here.

We can now see why the Clifford product occurs in this boundary
problem. It allows one to realize the double layer potential as part
of a projection. The compression $B_\Om$ of the Hodge--Beurling reflection
\eqref{h:eq:hodge-reflection} studied in this memoir is the volume
counterpart of the boundary operator $\mathcal C_\Sigma$.  The trace
computation of Chapter~\ref{ch:kyfan} uses exactly this: the constants
which bound the Ky Fan sums are dimensions of spaces of monogenic
polynomials.

\subsection{Spinors, the Dirac equation, and the index}
\topicmark{spinor}\topicmark{dirac-operator}\topicmark{index-theorem}

\emph{Representations.}  The complexified Clifford algebra of $\R^d$ is a
full matrix algebra of size $2^{d/2}$ when $d$ is even, and a sum of two
matrix algebras of size $2^{(d-1)/2}$ when $d$ is odd.  Its irreducible
modules are the spaces of \emph{spinors}.  The products of an even number of
unit vectors form the group $\mathrm{Spin}(d)$, a double cover of the
rotation group, simply connected for $d\ge3$.  The restriction of a spinor
module to $\mathrm{Spin}(d)$ is a representation which does not descend to
$SO(d)$.  These representations were found by \'E.~Cartan in 1913, in his
classification of the irreducible representations of the simple Lie
algebras, as those of $\mathfrak{so}(d)$ which cannot be realized in
tensors \cite{h:Cartan1913}; their construction from Clifford algebras is due
to Brauer and Weyl \cite{h:BrauerWeyl1935}.  The exterior algebra used in
this chapter is the tensor square of the spinor module: for $d$ even,
$\Lambda\otimes\C\cong S\otimes S^*$.  A $\Lambda$-valued monogenic field is
therefore a finite family of spinor-valued solutions of the same equation,
and the right-invariance $D(Fa)=(DF)a$ noted above is the trace of this
multiplicity.

\emph{Quantum mechanics.}  Dirac \cite{h:Dirac1928} sought a first-order
relativistic wave equation whose square is the Klein--Gordon equation.  The
coefficients must anticommute and square to $\pm1$; they generate the
Clifford algebra of Minkowski space, and the wave function is a spinor
field.  The equation accounted for the spin of the electron and for its
magnetic moment, reproduced the fine structure of the hydrogen spectrum, and
predicted the positron.  The identity $D^2=-\Delta$ of \eqref{h:eq:dirac} is
the Euclidean form of Dirac's factorization.  The spectral theory of Dirac
operators with potentials is a subject of its own \cite{h:Thaller1992}.

\emph{Global analysis.}  On a Riemannian manifold the operator $d+\delta$
acting on forms is always defined; it is sometimes called the Hodge--de~Rham
or K\"ahler--Dirac operator.  The Dirac operator on spinors requires a spin
structure and was introduced in geometry by Atiyah and Singer
\cite{h:AtiyahSinger1963}.  On a compact manifold these operators are
elliptic, and the index of their restriction to the even part of a grading
is a topological invariant.  For $d+\delta$ graded by the parity of the
degree the index is the Euler characteristic, by Hodge's theorem, and the
index formula is the Gauss--Bonnet--Chern theorem.  Graded by the Hodge star
in dimension $4k$, the index is the signature, and the formula is
Hirzebruch's signature theorem.  For the Dirac operator on a spin manifold
the index is the $\widehat A$-genus, which explains the integrality of that
characteristic number.  Coupled to a holomorphic bundle on a K\"ahler
manifold, the Dirac operator becomes $\overline\partial+\overline\partial^*$
and the index formula is the Hirzebruch--Riemann--Roch theorem.  The
Atiyah--Singer index theorem \cite{h:AtiyahSinger1963,h:AtiyahSinger1968}
contains all of these, and its proof shows that, in a precise $K$-theoretic
sense, every elliptic operator on a compact manifold is a Dirac operator
with coefficients; the algebraic input is the theory of Clifford modules and
its relation to Bott periodicity \cite{h:AtiyahBottShapiro1964}.

Three further developments are close to the concerns of this memoir.
Lichnerowicz's formula $D^2=\nabla^*\nabla+\tfrac14\,\mathrm{scal}$
\cite{h:Lichnerowicz1963} is the spinor analogue of the energy identity
\eqref{h:eq:hodge-energy}; it shows that a compact spin manifold of positive
scalar curvature carries no harmonic spinors.  The heat equation proof of the
index theorem \cite{h:BerlineGetzlerVergne1992} rests on the filtration of the
Clifford algebra whose associated graded algebra is the exterior algebra,
that is, on the identification of $\mathrm{Cl}_{0,d}$ with $\Lambda$ made at
the beginning of this chapter.  Finally, on a manifold with boundary a Dirac
operator admits, in general, no local elliptic boundary condition.  Atiyah,
Patodi and Singer \cite{h:AtiyahPatodiSinger1975} imposed instead a global
condition defined by a spectral projection of the boundary Dirac operator.
That projection is of the same nature as the Hardy projection
$\tfrac12(I+\mathcal C_\Sigma)$ of the previous subsection; see
\cite{h:BoossWojciechowski1993}.  This is the reason why no intrinsic
inverse of $d+\delta$ on $\Om$ is postulated in this memoir, and why the
ambient Helmholtz projection, compressed to $\Om$, is used instead.
Standard references are
\cite{h:LawsonMichelsohn1989,h:BerlineGetzlerVergne1992}.  In Connes'
noncommutative geometry \cite{h:Connes1994} a Dirac operator encodes the
metric, and the Dixmier trace of its negative powers replaces integration;
the Dixmier traces of powers of the Neumann--Poincar\'e operator computed
in Chapter~\ref{ch:weyl} are of this type \cite{h:Ponge}.

% ============================================================================
% Chapter 3
% ============================================================================
\chapter{Harmonic Polynomials and the Fischer Decomposition}
\label{ch:fischer}

Let $p$ be a harmonic polynomial. Even multiplication by a coordinate
function need not preserve harmonicity, since
$\Delta(x_jp)=2\partial_jp$. We shall need to separate the harmonic
part of $x_jp$ from the remaining terms and to keep track of the degrees
of both parts. For this purpose we introduce an inner product on the
coefficients of polynomials for which multiplication by $x_j$ is adjoint
to differentiation with respect to $x_j$. This is the Fischer scalar
product. It is independent of the domain $\Om$. Later, when we compute
energies of the fields on $\Om$, we shall use a second inner product
given by integration over $\Om$. Background on harmonic decompositions and
Fischer operators can be found in
\cite{a:KhavinsonLundberg2018,a:RenderFischer,a:RenderSurvey,a:Reznick1996}.
Section~\ref{a:sec:fischer-perspective} relates the Fischer product to
apolarity, to the Bargmann--Fock space, and to Bombieri's inequality.

\section{Coefficients, differentiation, and adjoints}
\topicmark{fischer-scalar-product}
\topicmark{polynomial-homogeneous}
Let $\mathcal P_m^{\mathrm{hom}}$ denote the real homogeneous polynomials of degree
$m$ in $d$ variables, and let $\mathcal P_{\le m}$ denote the polynomials of
degree at most $m$.  We set these spaces equal to $\{0\}$ for negative indices.
For a multi-index $\alpha=(\alpha_1,\ldots,\alpha_d)$ write
$\alpha!=\prod_j\alpha_j!$ and $x^\alpha=\prod_jx_j^{\alpha_j}$.
The real Fischer scalar product is
\begin{equation}\label{eq:fischer-product}
 (p,q)_F=\sum_\alpha\alpha!p_\alpha q_\alpha
        =p(\partial)q(0),\qquad
 p=\sum_\alpha p_\alpha x^\alpha,\quad q=\sum_\alpha q_\alpha x^\alpha.
\end{equation}
It is positive definite, and different homogeneous degrees are orthogonal.
For complex coefficients the Hilbert-space convention is
$(p,q)_F=\sum_\alpha\alpha!p_\alpha\overline{q_\alpha}$, linear in the first
entry.  The complex bilinear extension of the real pairing is a different
object: it is nondegenerate but is not a positive scalar product.

\begin{lemma}[Multiplication and differentiation]\label{lem:fischer-adjoints}
For every pair of polynomials and every $j$,
\[
 (x_jp,q)_F=(p,\partial_jq)_F.
\]
Consequently multiplication by $|x|^2$ is adjoint to the Laplacian:
\begin{equation}\label{eq:fischer-laplacian}
 (|x|^2p,q)_F=(p,\Delta q)_F.
\end{equation}
\end{lemma}
\begin{proof}
Take $p=x^\alpha$ and $q=x^\beta$. The monomials $x_jp$ and $q$
are orthogonal unless $\beta=\alpha+e_j$. The same condition is
necessary for $(p,\partial_jq)_F$ to be nonzero. If it holds, we have
\[
 (x_jp,q)_F=\beta!=(\alpha_j+1)\alpha!
             =(p,(\alpha_j+1)x^\alpha)_F.
\]
This proves the first identity by linearity. Applying it twice gives
$(x_j^2p,q)_F=(p,\partial_j^2q)_F$. Summation over $j$ proves
\eqref{eq:fischer-laplacian}.
\end{proof}

\begin{example}[The first degrees]
The constant polynomial $1$ has norm one, $(x_i,x_j)_F=\delta_{ij}$, and
$\|x_i^2\|_F^2=2$, whereas $\|x_ix_j\|_F^2=1$ for $i\ne j$.
In particular $\||x|^2\|_F^2=2d$.  These coefficients account for the
factorials in tensor contractions; they should not be replaced by an
unweighted coefficient norm.
\end{example}

\section{Harmonic decomposition and explicit projection}
\topicmark{fischer-decomposition}
\topicmark{harmonic-projection}
Put $\mathcal H_m^{\mathrm{hom}}=\ker\Delta\cap\mathcal P_m^{\mathrm{hom}}$.

\begin{theorem}[Fischer decomposition]\label{thm:fischer-decomposition}
For every $m\ge0$,
\begin{equation}\label{eq:fischer-decomposition}
 \mathcal P_m^{\mathrm{hom}}
 =\mathcal H_m^{\mathrm{hom}}\mathbin{\oplus_F}|x|^2\mathcal P_{m-2}^{\mathrm{hom}}
 =\bigoplus_{r=0}^{\lfloor m/2\rfloor}|x|^{2r}\mathcal H_{m-2r}^{\mathrm{hom}}.
\end{equation}
The first sum is orthogonal for $(\cdot,\cdot)_F$; iteration gives the
unique decomposition in the second sum.
\end{theorem}
\begin{proof}
On $\mathcal P_m^{\mathrm{hom}}$ the orthogonal complement of the range of
multiplication by $|x|^2$ is the kernel of its adjoint.  By
Lemma~\ref{lem:fischer-adjoints} this kernel is $\ker\Delta$.
Thus each $p$ of degree $m$ in this space can be written uniquely as
$p=h_m+|x|^2q_{m-2}$, where $h_m$ is harmonic and $q_{m-2}$ is
homogeneous of degree $m-2$. Here uniqueness of $q_{m-2}$ follows from
injectivity of multiplication by $|x|^2$. We apply the same argument
to $q_{m-2}$. At each step the degree drops by two, and when it is zero
or one the polynomial is already harmonic. This proves the second
decomposition and its uniqueness.
\end{proof}

Write $\mathsf H_m$ for projection onto the first summand in
\eqref{eq:fischer-decomposition}.  Euler's identity and the product rule give,
for homogeneous $q$ of degree $s$,
\begin{equation}\label{eq:laplacian-radial-product}
 \Delta(|x|^{2r}q)
 =2r(2s+d+2r-2)|x|^{2r-2}q+|x|^{2r}\Delta q.
\end{equation}
We look for a harmonic polynomial which differs from $p$ by a multiple
of $|x|^2$. In view of \eqref{eq:laplacian-radial-product}, we can
cancel $\Delta p$ by adding a suitable multiple of $|x|^2\Delta p$ to
$p$. The term that remains in the Laplacian is then a multiple of
$|x|^2\Delta^2p$. Repeating the procedure gives the following formula.

\begin{proposition}[Projection formula]\label{prop:harmonic-projection}
If $p\in\mathcal P_m^{\mathrm{hom}}$, then
\begin{equation}\label{eq:harmonic-projection}
 \mathsf H_mp
 =\sum_{r=0}^{\lfloor m/2\rfloor}c_{m,r}|x|^{2r}\Delta^rp,
 \quad c_{m,0}=1,\quad
 c_{m,r}=-\frac{c_{m,r-1}}{2r(2m+d-2r-2)}.
\end{equation}
All denominators which occur are positive when $d\ge2$.
\end{proposition}
\begin{proof}
For $r\ge1$, the term $|x|^{2r-2}\Delta^rp$ in the Laplacian of
the proposed sum occurs twice. It occurs when the Laplacian acts on
$\Delta^{r-1}p$ in the preceding summand, and also when we use the
first term of \eqref{eq:laplacian-radial-product} with $q=\Delta^rp$.
Since $q$ has degree $m-2r$, the combined coefficient is
\[
 c_{m,r-1}+2r(2m+d-2r-2)c_{m,r}=0.
\]
There is no term left over at the end since
$\Delta^{\lfloor m/2\rfloor+1}p=0$.
The sum is harmonic and differs from $p$ by a multiple of $|x|^2$.
The uniqueness in Theorem~\ref{thm:fischer-decomposition} identifies it with
$\mathsf H_mp$.
\end{proof}

\smallskip\noindent\emph{Historical comment.}
In dimension three, Hobson \cite[Chapter~IV, \S80, pp.~127--128, formula~(10)]{h:Hobson1931} gives the terminating differential projection above, crediting Clebsch. His \S96, pp.~147--148, gives the finite harmonic decomposition by successive Laplacians, attributing the method to Gauss. These are classical differential formulas; the Fischer-orthogonal formulation and the general-dimensional proof here are distinct from that historical presentation.

Consider the $d$ squares $x_1^2,\ldots,x_d^2$. They have the same
Laplacian. Their sum is $|x|^2$, whose harmonic projection is zero.
Consequently the radial term to be subtracted from each of the
squares is $|x|^2/d$. The mixed products are already harmonic.
Together these observations give
\begin{equation}\label{eq:harmonic-quadratics}
 \mathsf H_2(x_ix_j)=x_ix_j-\frac{\delta_{ij}}d|x|^2.
\end{equation}
More generally, if $q\in\mathcal H_{m-1}^{\mathrm{hom}}$ and $m\ge2$, the
Laplacian of $x_pq$ is $2\partial_pq$, which is harmonic of degree $m-2$.
Thus only two terms survive:
\begin{equation}\label{eq:harmonic-coordinate}
 \mathsf H_m(x_pq)
 =x_pq-\frac{|x|^2}{d+2m-4}\partial_pq.
\end{equation}
This is the formula we shall use in Chapter~\ref{ch:rigidity}.
When differentiated against a harmonic function the factor $|x|^2$
in the second term will give a trace. Some care is needed as to
which indices are contracted.

\section{Dimensions and cumulative polynomial spaces}
\topicmark{harmonic-polynomial-dimension}
The number of monomials of homogeneous degree $m$ in $d$ variables is
$\binom{m+d-1}{d-1}$.  Theorem~\ref{thm:fischer-decomposition} therefore gives
\begin{equation}\label{eq:harmonic-dimension}
 h_{d,m}:=\dim\mathcal H_m^{\mathrm{hom}}
 =\binom{m+d-1}{d-1}-\binom{m+d-3}{d-1},
\end{equation}
where a binomial coefficient with upper index below the lower index is zero.
For $d\ge3$ and $m\ge1$ this is also
$(2m+d-2)(m+d-3)!/[m!(d-2)!]$.

Let $\mathfrak h_{\le L}$ denote all harmonic polynomials of degree at most
$L$, and let
\[
 \FF_L=\{\nabla h:h\in\mathfrak h_{\le L}\},\qquad \FF_0=\{0\}.
\]
The kernel of the gradient consists precisely of the constants.  Summing
\eqref{eq:harmonic-dimension}, with telescoping, gives
\begin{equation}\label{eq:cumulative-dimension}
 N_{d,L}:=\dim\FF_L
 =\binom{L+d-1}{d-1}+\binom{L+d-2}{d-1}-1.
\end{equation}
For instance, $N_{3,L}=L(L+2)$ and $N_{2,L}=2L$.
Restriction to a nonempty open set does not change these dimensions, because a
polynomial that vanishes there is identically zero.

In particular a member of $\FF_2$ has the form
\[
                     e+Ax,\qquad A=A^{\mathsf T},\quad \tr A=0.
\]
Symmetry of $A$ is the condition that the field be a gradient,
and the trace condition expresses harmonicity of the potential.
In three dimensions we can take as our five quadratic potentials
\[
        x_1x_2,\quad x_2x_3,\quad x_3x_1,\quad
        x_1^2-x_2^2,\quad x_2^2-x_3^2 .
\]
Together with the three coordinate functions these give, on
differentiation, the eight fields of the Introduction. If the
origin is the centroid of $\Om$, the constant fields are orthogonal
to all five linear fields in $L^2(\Om)$. Orthogonality among the
latter depends on the second moments of the domain.

Observe that $\FF_0\subset\FF_1\subset\cdots$ includes the gradients
of all lower degrees. For example, if we change the origin by $a$, then
\[
 (x_1-a_1)(x_2-a_2)=x_1x_2-a_1x_2-a_2x_1+a_1a_2 .
\]
On taking the gradient, a constant vector is added to the gradient
of $x_1x_2$. Both gradients belong to $\FF_2$, although the translated
one need no longer be homogeneous. In general translation preserves
harmonicity and the upper bound on the degree. This explains the use
of the whole space $\FF_L$ in the rigidity theorem.

\section{Symmetric trace-free tensors}
\topicmark{tensor-symmetric-trace-free}
Associate to a symmetric tensor $T$ of rank $m$ the polynomial
$P_T(x)=T[x^{\otimes m}]$.  Differentiation shows
\[
 \Delta P_T=m(m-1)\sum_{i,i_3,\ldots,i_m}
 T_{ii i_3\ldots i_m}x_{i_3}\cdots x_{i_m}.
\]
Thus $P_T$ is harmonic exactly when every contraction of two indices of $T$
vanishes.  This identifies $\mathcal H_m^{\mathrm{hom}}$ with the symmetric
trace-free tensors.  The tensor description permits contraction of harmonic
projections with derivatives of the Newton kernel, since these derivatives are
trace-free away from the pole.

For $m=2$, for instance, $P_T(x)=x^{\mathsf T}Tx$ and
$\Delta P_T=2\tr T$. In this expression an off-diagonal entry $T_{ij}$
occurs twice in the polynomial, as $T_{ij}x_ix_j$ and $T_{ji}x_jx_i$.
The same multiplicity must be accounted for in higher degrees.

All tensor sums used below run over ordered index tuples.  If instead one sums
over multi-indices, the corresponding multinomial multiplicities have to be
inserted.  The real argument in Chapter~\ref{ch:rigidity} avoids a
complexification and does not require a spanning theorem for isotropic powers;
that theorem is recalled in \eqref{a:eq:isotropic-powers}.

\section{Polynomial Cauchy--Kovalevskaya extension}
\topicmark{cauchy-kovalevskaya-extension-polynomial}
\topicmark{monogenic-polynomial}
Let $\mathrm{Cl}_{0,d}$ have generators $e_j$ with
$e_ie_j+e_je_i=-2\delta_{ij}$, as in Chapter~\ref{ch:hodge}, and write
$\mathcal D=\sum_je_j\partial_j$.  Let $\mathcal M_{L-1}$ be the
Clifford-valued monogenic polynomials of degree at most $L-1$.

\begin{lemma}[Polynomial extension]\label{lem:polynomial-ck}\label{k:lem:ck}
Restriction to $x_d=0$ is a real-linear bijection from $\mathcal M_{L-1}$
onto all $\mathrm{Cl}_{0,d}$-valued polynomials of degree at most $L-1$ in
$d-1$ variables.  Consequently
\begin{equation}\label{eq:monogenic-count}
 \dim_{\mathbb R}\mathcal M_{L-1}=2^d b_{d,L},\qquad
 b_{d,L}=\binom{L+d-2}{d-1}.
\end{equation}
\end{lemma}
\begin{proof}
Writing $x=(x',x_d)$ and $\mathcal D'=\sum_{j<d}e_j\partial_j$, the equation
$\mathcal DF=0$ is equivalent to $\partial_dF=e_d\mathcal D'F$.
Hence the value of $F$ on $x_d=0$ determines its first normal
derivative there. Differentiating once more and using the same equation
determines the second derivative, and so on. More precisely, if
$F(x',0)=p(x')$, then $\partial_d^rF(x',0)=(e_d\mathcal D')^rp(x')$.
The Taylor formula in $x_d$ therefore leaves only one possible extension,
\begin{equation}\label{eq:polynomial-ck}
 F(x',x_d)=\sum_{r=0}^{L-1}\frac{x_d^r}{r!}(e_d\mathcal D')^rp(x').
\end{equation}
Each application of $\mathcal D'$ lowers the degree in $x'$ by one.
Thus the series terminates, and the factor $x_d^r$ restores at most
the original total degree. Differentiating the sum verifies the equation
and proves existence. We are consequently free to specify one Clifford
coefficient for each of the $b_{d,L}$ scalar monomials in $d-1$ variables
of degree at most $L-1$. Each coefficient has $2^d$ real components,
which proves \eqref{eq:monogenic-count}.
\end{proof}

For example $p(x')=x_1$ extends to $x_1+x_de_de_1$.
There is also a useful homogeneous decomposition for $k\ge1$.  The degree-zero monogenic fields are the constants.  With
$\mathbf x=\sum_jx_je_j$, a monogenic homogeneous $g$ of degree $k-1$ satisfies
\[
 \mathcal D(\mathbf xg)=-(d+2k-2)g.
\]
If $f$ has harmonic coefficients and homogeneous degree $k$, then
$\mathcal Df$ is monogenic.  Taking $g=-\mathcal Df/(d+2k-2)$ yields
\begin{equation}\label{eq:monogenic-decomposition}
 \mathrm{Cl}_{0,d}\otimes\mathcal H_k^{\mathrm{hom}}
 =\mathcal M_k^{\mathrm{hom}}\oplus\mathbf x\mathcal M_{k-1}^{\mathrm{hom}}.
\end{equation}
Application of $\mathcal D$ proves directness.  This gives a second proof of
\eqref{eq:monogenic-count} and explains the dimension entering the Clifford
trace identity in Chapter~\ref{ch:kyfan}.

Notice the difference between the two dimension counts. A harmonic
potential gives the same gradient after addition of a constant.
In the Cauchy--Kovalevskaya construction, by contrast, constant
initial values give constant solutions, and all their Clifford
components are counted. Both facts will be needed when we subtract
one trace from another in Chapter~\ref{ch:kyfan}.

\section{Inner products and Fischer operators}
\topicmark{fischer-operator}
The algebraic scalar product above is independent of a domain.  Three other
pairings occur in the geometric arguments:
\[
 \int_\Om p\overline q,\qquad
 \int_\Om\nabla p\cdot\overline{\nabla q},\qquad
 \int_{\partial\Om}p\overline q\,d\mu.
\]
They are respectively the volume, Dirichlet, and boundary scalar products.
The Dirichlet pairing is an inner product only after constants are factored
out.  A Fischer-orthogonal decomposition need not be orthogonal in any of
these three metrics.  In particular the projections $P_L$ used for the
operator finite sections are the energy-orthogonal projections onto gradient
fields, and are not the algebraic projections $\mathsf H_m$.

\smallskip\noindent\emph{Hobson's integral formula and the spherical field metric.}\topicmark{hobson-integral-formula}
In dimension three, Hobson \cite[Chapter~IV, \S101, p.~157, equation~(37)]{h:Hobson1931} explicitly relates spherical integration to differentiation at the origin. For a real homogeneous harmonic $Y_n$ of degree $n$ and a real polynomial $f$ of degree at most $n$, his formula in our notation is
\[
 \int_{|x|=R} f(x)Y_n(x)\,dS(x)
 =\frac{4\pi R^{2n+2}}{(2n+1)!!}\,[Y_n(\partial)f](0).
\]
Here $(2n+1)!!=1\cdot3\cdots(2n+1)$. In particular, for real $h,k\in\mathcal H_n^{\mathrm{hom}}$ on the unit sphere and ball $B$,
\[
 \int_{\mathbb S^2}hk\,dS=\frac{4\pi}{(2n+1)!!}(h,k)_F,
 \qquad
 \int_B\nabla h\cdot\nabla k\,dx=\frac{4\pi n}{(2n+1)!!}(h,k)_F.
\]
The first equality is Hobson's formula written in Fischer notation; the second follows from it by Green's identity and $\partial_\nu k=nk$. This latter deduction connects the classical spherical pairing directly with the harmonic-gradient Bergman metric. It is a fixed-degree identity for the ball, not an identification of the four metrics on arbitrary domains. Hobson also notes the connection of his formula with Maxwell's theorem.

For a polynomial $\psi$, the differential map
$F_\psi q=\Delta(\psi q)$ is called a \emph{Fischer operator}.
It is related to the preceding calculus but is not itself a scalar product.
On an ellipsoid, invertibility of its finite-dimensional restrictions follows
from Dirichlet uniqueness; this gives the polynomial Dirichlet decomposition
in Chapter~\ref{ch:dirichlet}.  Keeping the scalar product, the differential
operator, and the volume projection separate makes the later equivalences
precise.

\section[Apolarity, Fock space, and Bombieri's inequality]{The Fischer product in analysis: apolarity, Fock space, and Bombieri's inequality}
\label{a:sec:fischer-perspective}

The scalar product \eqref{eq:fischer-product} is used in this memoir as a
device of linear algebra.  It is in fact one of the most frequently
rediscovered objects in analysis.  It is the \emph{apolar} pairing of
nineteenth-century invariant theory, the inner product of the Fock space of
quantum mechanics, and, with another normalization, the \emph{Bombieri norm}
of number theory and computer algebra.  This section collects these
identifications, with references, together with some classical facts about
harmonic polynomials which the later chapters do not need but which place
them in context.  The monograph of Khavinson and Lundberg
\cite{a:KhavinsonLundberg2018} treats many of these topics, with a view to
exactly the potential-theoretic questions about ellipsoids studied here.

\subsection{Fischer's theorem and apolarity}
\topicmark{apolarity}\topicmark{fischer-decomposition-general}

Theorem~\ref{thm:fischer-decomposition} is the special case $P=\abs x^2$ of a
theorem of E.~Fischer \cite{a:Fischer1918}.  For a polynomial $P$ let $P^*$
denote the polynomial with conjugate coefficients.

\begin{theorem}[Fischer]\label{a:thm:fischer-general}
Let $P$ be a nonzero homogeneous polynomial of degree $r$ in $d$ variables,
with complex coefficients.  For every $m$,
\[
 \mathcal P_m^{\mathrm{hom}}\otimes\C
 =\ker P^*(\partial)\ \oplus_F\ P\cdot\bigl(\mathcal P_{m-r}^{\mathrm{hom}}\otimes\C\bigr),
\]
orthogonally for the Hermitian Fischer product.  Consequently every
homogeneous polynomial $f$ of degree $m$ has a unique expansion
$f=\sum_{j\ge0}P^jf_j$ with $P^*(\partial)f_j=0$.
\end{theorem}

The proof is the one given above: multiplication by $P$ and the operator
$P^*(\partial)$ are adjoint, by Lemma~\ref{lem:fischer-adjoints}.  For
$P=x_1^2+x_2^2+x_3^2$ the expansion is that of Gauss and Clebsch quoted in
the historical comment after Proposition~\ref{prop:harmonic-projection}; it is also called the
Almansi expansion.  Reznick \cite{a:Reznick1996} gives a self-contained
account over arbitrary fields of characteristic zero and traces the history
of the statement through Sylvester, Clifford, Rosanes, Gundelfinger,
Cartan, Maass and Helgason.  Newman and Shapiro \cite{a:NewmanShapiro1966}
and Shapiro \cite{a:Shapiro1989} extended Fischer's theorem from polynomials
to entire functions, where it becomes a statement about Cauchy and Goursat
problems for holomorphic partial differential equations; see
\cite{a:RenderSurvey,a:KhavinsonLundberg2018}.  More generally one asks, for a polynomial $P$ and a constant coefficient
operator $Q(\partial)$, whether every polynomial is uniquely of the form
$f=Pq+r$ with $Q(\partial)r=0$.  When $Q(\partial)=\Delta$ and $P$ is the
defining quadratic polynomial of an ellipsoid this is the polynomial
Dirichlet problem of Chapter~\ref{ch:dirichlet}, solved by the
finite-dimensional argument of
\cite[Proposition~17.1]{a:KhavinsonLundberg2018}; the Khavinson--Shapiro
conjecture asserts that ellipsoids are the only bounded domains with this
property \cite{a:KhavinsonShapiroDirichlet,a:RenderFischer,a:LundbergRender}.
For recent decomposition theorems of this type see \cite{a:AldazRender2023}.

The Fischer product has a reproducing property.  For $a\in\C^d$ write
$(a\cdot x)^m=(\sum_ja_jx_j)^m$.  The multinomial formula gives, for every
$f\in\mathcal P_m^{\mathrm{hom}}\otimes\C$,
\begin{equation}\label{a:eq:fischer-reproducing}
 \bigl(f,(\overline a\cdot x)^m\bigr)_F=m!\,f(a).
\end{equation}
Thus powers of linear forms are the point evaluations of the Fischer
product, and the orthogonal complement of a family of powers
$(\overline a\cdot x)^m$, $a\in Z$, consists of the forms vanishing on $Z$.
Combined with Hilbert's Nullstellensatz this gives the \emph{fundamental
theorem of apolarity} in the form proved by Reznick
\cite[Theorem~4.1]{a:Reznick1996}: if $P$ is irreducible, the solutions of
$P(\partial)q=0$ which are homogeneous of degree $m$ are exactly the linear
combinations of the powers $(a\cdot x)^m$ with $P(a)=0$.  For the Laplacian
this is the classical statement, due to Clifford for $d=3$ and to
\'E.~Cartan in general, that
\begin{equation}\label{a:eq:isotropic-powers}
 \mathcal H_m^{\mathrm{hom}}\otimes\C
 =\operatorname{span}\bigl\{(a\cdot x)^m:\ a\in\C^d,\ a\cdot a=0\bigr\}.
\end{equation}
In the plane the isotropic vectors are the multiples of $(1,\pm i)$ and
\eqref{a:eq:isotropic-powers} reduces to the fact that a homogeneous
harmonic polynomial of degree $m$ is a combination of $(x+iy)^m$ and
$(x-iy)^m$.  A proof of \eqref{a:eq:isotropic-powers} by the argument just
described is given in \cite[Lemma~15.1]{a:KhavinsonLundberg2018}, where it is
the main step in a short proof of MacLaurin's theorem: the mean value of a
harmonic function over the members of a confocal family of ellipsoids does
not depend on the member.  The real argument of Chapter~\ref{ch:rigidity}
does not use \eqref{a:eq:isotropic-powers}, but the reader may keep it in
mind as the complex explanation of several identities there.  Further
structure of harmonic polynomials, such as the theorem of Brelot and Choquet
that a harmonic polynomial has no nonconstant factor of constant sign, is
discussed in \cite[Chapter~17]{a:KhavinsonLundberg2018} and
\cite{a:AxlerBourdonRamey2001}.

\smallskip\noindent\emph{The algebra behind the decomposition.}
Let $E=\sum_jx_j\partial_j$ be the Euler operator.  The three operators
$\tfrac12\abs x^2$, $-\tfrac12\Delta$ and $E+\tfrac d2$ satisfy the
commutation relations of $\mathfrak{sl}(2)$, and formula
\eqref{eq:laplacian-radial-product} is a consequence of them.  They commute with the
orthogonal group, and Theorem~\ref{thm:fischer-decomposition} is the
decomposition of the polynomial algebra under the joint action of $O(d)$ and
$\mathfrak{sl}(2)$: each $\mathcal H_m^{\mathrm{hom}}$ is an irreducible
representation of $O(d)$ and generates a lowest weight module
$\bigoplus_r\abs x^{2r}\mathcal H_m^{\mathrm{hom}}$.  This is the simplest
instance of Howe's theory of dual pairs \cite{a:Howe1989}; see also
\cite[Chapter~IV]{a:SteinWeiss1971} and \cite{a:Helgason1984}.  The monogenic
decomposition \eqref{eq:monogenic-decomposition} is its refinement in which
$\mathfrak{sl}(2)$ is replaced by the Lie superalgebra generated by
$\mathbf x$ and $\mathcal D$.

\subsection{The Bargmann--Fock space}
\topicmark{bargmann-fock-space}\topicmark{fock-space}

Extend polynomials to $\C^d$.  Integration in polar coordinates in each
variable gives $\pi^{-d}\int_{\C^d}\abs{z^\alpha}^2e^{-\abs z^2}\,dV(z)=\alpha!$
and the orthogonality of distinct monomials.  Hence, for all polynomials
\cite{a:Bargmann1961},
\begin{equation}\label{a:eq:bargmann}
 (p,q)_F=\frac1{\pi^d}\int_{\C^d}p(z)\overline{q(z)}\,e^{-\abs z^2}\,dV(z).
\end{equation}
The completion of the polynomials in this norm is the \emph{Bargmann--Fock}
(or Segal--Bargmann) space $\mathscr F(\C^d)$ of entire functions which are
square integrable against the Gaussian weight.  It is a reproducing kernel
Hilbert space with kernel $e^{z\cdot\overline w}$, of which
\eqref{a:eq:fischer-reproducing} is the homogeneous part of degree $m$.
Lemma~\ref{lem:fischer-adjoints} becomes the statement that multiplication
by $z_j$ and differentiation $\partial/\partial z_j$ are adjoint to each
other.  They satisfy the canonical commutation relations
$[\partial_j,z_k]=\delta_{jk}$ and are the creation and annihilation
operators of the quantum harmonic oscillator in the representation
introduced by Fock \cite{a:Fock1928}; the monomials
$z^\alpha/\sqrt{\alpha!}$ are the number states and $E$ is the number
operator.  Bargmann \cite{a:Bargmann1961} constructed the unitary integral
transform from $L^2(\R^d)$ onto $\mathscr F(\C^d)$ which intertwines the
Schr\"odinger representation with this one and carries the Hermite
functions to the monomials.  The Fock space is the natural home of
coherent states, time-frequency analysis and Toeplitz quantization
\cite{a:Folland1989,a:Zhu2012}.  The extension of Fischer's theorem to
entire functions mentioned above takes place in it
\cite{a:NewmanShapiro1966}; Render \cite{a:Render2008} introduced a real analogue, the product
$\int_{\R^d}fg\,e^{-\abs x^2}dx$ on polynomials, for which multiplication by
$\abs x^2$ and the Laplacian are adjoint only up to a term depending on the
degrees.  With it he proved that if $\partial\Om$ is contained in a bounded
algebraic set $\{P=0\}$, with $P$ irreducible and elliptic, and if the
Dirichlet problem with data $\abs x^2$ has an entire solution, then $\Om$
is an ellipsoid.  For this class of algebraic domains one can thus use a
single datum (see \cite[Chapter~18, Section~5]{a:KhavinsonLundberg2018}
and Chapter~\ref{ch:dirichlet}). In the plane we shall instead use
all polynomial data, with no restriction on the boundary
(Theorem~\ref{ks:main}). The general question in dimensions $d\ge3$
remains open.

The preceding integral representation of the Fischer product uses
complex variables. We pause to give a real integral formula which
explains its relation to the spherical inner product. Let $\gamma$
be the standard Gaussian probability measure on $\R^d$. Since
$e^{-\Delta/2}x^\alpha$ is the product of Hermite polynomials
$\prod_j\mathrm{He}_{\alpha_j}(x_j)$, and these are orthogonal in
$L^2(\gamma)$ with square norm $\alpha!$,
\begin{equation}\label{a:eq:fischer-gauss}
 (p,q)_F=\int_{\R^d}\bigl(e^{-\Delta/2}p\bigr)\bigl(e^{-\Delta/2}q\bigr)\,d\gamma
\end{equation}
for real polynomials.  The backward heat operator is a finite sum on
polynomials and is the identity on harmonic ones.  For
$h,k\in\mathcal H_n^{\mathrm{hom}}$, integration of \eqref{a:eq:fischer-gauss}
in polar coordinates, with
$\int\abs x^{2n}d\gamma=d(d+2)\cdots(d+2n-2)$, yields
\begin{equation}\label{a:eq:hobson-d}
 \frac1{\abs{S^{d-1}}}\int_{S^{d-1}}hk\,dS
 =\frac{(h,k)_F}{d(d+2)\cdots(d+2n-2)}.
\end{equation}
This is Hobson's formula of the preceding section in every dimension.  It
shows that on harmonic polynomials of a fixed degree the Fischer product,
the Gaussian product, the spherical product and, by Green's identity, the
Dirichlet product of the ball are proportional.

The restriction to a fixed degree in this observation is important.
The proportionality factor in \eqref{a:eq:hobson-d} changes with $n$.
For example, the squared Fischer norm of $x_1$ is $1$, whereas its
mean square on the unit sphere is $1/d$.
\subsection{Bombieri's inequality}
\topicmark{bombieri-inequality}\topicmark{bombieri-norm}

For a form $P=\sum_{\abs\alpha=m}a_\alpha x^\alpha$ the \emph{Bombieri norm}
is $[P]_2=\bigl(\sum_\alpha\frac{\alpha!}{m!}\abs{a_\alpha}^2\bigr)^{1/2}
=\norm P_F/\sqrt{m!}$.  Norms of polynomials are in general far from
multiplicative, and a product may be much smaller than its factors.  The
following theorem of Beauzamy, Bombieri, Enflo and Montgomery
\cite{a:BBEM1990} is therefore remarkable.

\begin{theorem}[Bombieri's inequality]\label{a:thm:bombieri}
If $P$ and $Q$ are homogeneous polynomials with complex coefficients, of
degrees $m$ and $n$, in any number of variables, then
\[
 [PQ]_2\ge\sqrt{\frac{m!\,n!}{(m+n)!}}\ [P]_2\,[Q]_2,
 \qquad\text{equivalently}\qquad
 \norm{PQ}_F\ge\norm P_F\,\norm Q_F .
\]
\end{theorem}

The inequality is sharp and independent of the number of variables.  In the
Fischer normalization it says that multiplication by a form is bounded from
below by the norm of the multiplier, uniformly in the degree.  By
\eqref{a:eq:bargmann} it is a statement about the Gaussian $L^2$ norm of a
product of holomorphic polynomials.  Equality was characterized by Reznick
\cite{a:Reznick1993}: it holds exactly when, after a unitary change of
variables, $P$ and $Q$ depend on disjoint sets of variables.  A short proof
from a binomial identity is due to Zeilberger \cite{a:Zeilberger1994}.  The
inequality remains true when only one factor is homogeneous, since
different degrees are orthogonal, but it fails for two non-homogeneous
polynomials: $\norm{x-1}_F^2\norm{x+1}_F^2=4$ while $\norm{x^2-1}_F^2=3$.
Aldaz, Bravo and Render \cite{a:AldazBravoRender2025} show that in general
\[
 (n_1+\cdots+n_s)!\,\norm{P_1\cdots P_s}_F^2
 \ge\norm{P_1}_F^2\cdots\norm{P_s}_F^2,\qquad n_j=\deg P_j,
\]
and that $\norm{P^s}_F\ge\norm P_F^s$ for every polynomial $P$, by Jensen's
inequality in \eqref{a:eq:bargmann}.  Bombieri's inequality was introduced
to bound the coefficients of factors of a polynomial in terms of the
polynomial itself, which is the basic quantitative question of polynomial
factorization; it has since been applied to products of linear functionals
on Banach spaces and to well-conditioned polynomials
\cite{a:Pinasco2012,a:Etayo2021}.

For the multiplier $\abs x^2$ of the harmonic decomposition, Bombieri's
inequality gives $\norm{\abs x^2p}_F\ge\sqrt{2d}\,\norm p_F$.  In this case
there is an exact identity.  For $p\in\mathcal P_m^{\mathrm{hom}}$,
Lemma~\ref{lem:fischer-adjoints} and \eqref{eq:laplacian-radial-product}
give
\begin{equation}\label{a:eq:radial-multiplier-norm}
 \norm{\abs x^2p}_F^2=\bigl(p,\Delta(\abs x^2p)\bigr)_F
 =(4m+2d)\norm p_F^2+\norm{\Delta p}_F^2 .
\end{equation}
In particular the lower bound for multiplication by $|x|^2$
increases with the degree. We have obtained it without specifying
a domain. We now put back the domain and change the scalar product.
For instance, the squared norm of the field $Ax$ just considered
will be the integral of $|Ax|^2$ over $\Om$. It is this dependence
of an inner product on $\Om$ which makes it possible to ask a
geometric question about the spectrum of a compression.

% ============================================================================
% Part 2. Harmonic Bergman Spaces and Geometric Rigidity
% ============================================================================
\memoirpart{Harmonic Bergman Spaces and Geometric Rigidity}{%
A homogeneous body of unit density produces in its interior a
Newtonian potential $U$ satisfying $-\Delta U=1$. At each interior
point $x$ consider the symmetric matrix
\[
                         A(x)=-\nabla^2 U(x).
\]
Its trace is one. For a ball, symmetry gives $A(x)=I/d$. For an
ellipsoid the matrix is still constant, although its eigenvalues
may all be different. The converse theorem of Dive and Nikliborc
recognizes an ellipsoid from the constancy of this matrix.

Why does the same matrix occur in a problem about a boundary
integral operator? Apply the compressed gradient projection
$\Gamma_\Om$ to a constant vector $e$. The answer, at $x$, is
just $A(x)e$. In particular, to say that the constants form an
invariant subspace is to say that $A$ is constant.

Now enlarge the subspace. Allow as inputs the gradients of all
harmonic polynomials of degree at most $L$, and suppose the outputs
belong to the same space. Even for $L=2$ we have lost the right to
say that a constant input gives a constant output. The additional
information is in the other inputs. The problem of extracting it
occupies Chapter~\ref{ch:rigidity}.

A second way of recognizing the same domains begins with the
function $|x|^2$ on the boundary. If its harmonic extension has
degree at most two, we have the equation of the ellipsoid.
What if we know only that the extension is a polynomial?
Even a cubic can occur. In Chapter~\ref{ch:dirichlet} we ask
what happens to the degree when we multiply a boundary value
by one coordinate. We shall return to this question in
Part~\ref{part:planar}, where we shall see why, in the plane,
an increase in degree for one datum makes polynomial extension
impossible for some other datum.
}\label{part:structure}

% ============================================================================
% Chapter 4
% ============================================================================
\chapter{Bergman Spaces of Harmonic Gradients and the Neumann--Poincar\'e Operator}\label{ch:bergman}\label{h:sec:np-bergman}
\chaptermark{Bergman Spaces and the NP Operator}

Throughout this chapter $d\ge2$ is the ambient dimension, $\Om\subset\R^d$ is bounded and connected with connected $C^\infty$ boundary $\Ga$, and $\nu$ is the outward unit normal.

The purpose of this chapter is to realize the Neumann--Poincar\'e
operator on a space of vector fields in $\Om$. A density on $\Ga$
gives rise to a single-layer potential, and the gradient of this
potential in $\Om$ is the natural field to associate with the density.
There are two points to be taken into account. An equilibrium density
gives the zero field in $\Om$. Moreover, the energy of a density is
computed on both sides of $\Ga$, whereas the norm of the field involves
only $\Om$. We shall see how to remove the equilibrium density and how
to normalize the correspondence so that it preserves the norm.

\section{Harmonic gradient fields and point evaluation}\topicmark{bergman-space-harmonic-gradients}\topicmark{polynomial-filtration}
We recall the two spaces introduced in Chapter~\ref{ch:hodge},
\[
 \cG(\Om)=\{\nabla u:u\in H^1(\Om),\ \Delta u=0\},\qquad
 \FF_L=\{\nabla h:\Delta h=0,\ \deg h\le L\}.
\]
The first space is closed, as we saw by choosing potentials of mean
zero. The second consists of gradients of harmonic polynomials of degree
at most $L$ and is finite dimensional. We work first over $\R$ and use
the same notation for the complexifications. Since two potentials
differing by a constant give the same field $F=\nabla u$, the quantity
$\|F\|_2^2=\int_\Om|\nabla u|^2$ is independent of this choice.

Every component of $F\in\cG(\Om)$ is harmonic. If $K\Subset\Om$ and $0<r<\frac12\operatorname{dist}(K,\partial\Om)$, the mean-value inequality and interior estimates give
\begin{equation}\label{memo:eq:field-interior-estimate}
 \sup_{x\in K}|\partial^\alpha F(x)|
 \le C_{K,\alpha}\norm F_{L^2(\Om)}.
\end{equation}
Indeed, apply the harmonic mean-value inequality on $B(x,r)$ and the standard derivative estimate on $B(x,r/2)$ to each component. Hence evaluation $E_x:\cG(\Om)\to\mathbb C^d$ is bounded and depends smoothly on $x$ in operator norm on compact subsets. The matrix-valued reproducing kernel
\[
 \Kop_\Om(x,y)=E_xE_y^*
\]
reproduces the Bergman space of harmonic gradients. More generally a bounded operator $X$ on $\cG(\Om)$ has the intrinsic kernel $E_xXE_y^*$, since for each fixed $x$ its matrix rows represent the bounded functional $F\mapsto(XF)(x)$. Thus
\[
 (XF)(x)=\int_\Om E_xXE_y^*F(y)\,dy.
\]
For example, to obtain the $i$th component on the left, we pair $F$
in $L^2(\Om)$ with $X^*E_x^*e_i$. Evaluating this last field at $y$
gives $E_yX^*E_x^*e_i$, which accounts for the order of the factors in
the integral. The kernel is smooth in the interior. We shall return
to its basis expansions in Chapter~\ref{ch:kernels}.

For comparison, the distribution kernel of the whole-space projection is
\[
 -\nabla_x\nabla_x^{\mathsf T}g_d(x-y)
 =+\nabla_x\nabla_y^{\mathsf T}g_d(x-y).
\]
The intrinsic kernel $E_x\Gamma_\Om E_y^*$ is obtained by compression to the field space, not by identifying it with the distributional kernel. In the plane it is $B_\Om=I-2\Gamma_\Om$, rather than $\Gamma_\Om$ alone, that corresponds to the Schiffer antilinear operator.

\section{Layer potentials and the boundary energy space}\label{k:sec:energy}\topicmark{single-layer-energy}\topicmark{neumann-poincare-operator}

Let $\omega_k=\abs{\Sph^k}$, $g_2(x)=-(2\pi)^{-1}\log\abs x$ and $g_d(x)=\abs x^{2-d}/((d-2)\omega_{d-1})$ for $d\ge3$, so that $-\Delta g_d=\delta_0$. Put
\[
 \SL\varphi(x)=\int_\Ga g_d(x-y)\varphi(y)\dd S_y,\qquad
 \K_\Ga^*\varphi(x)=\frac1{\omega_{d-1}}\int_\Ga\frac{(x-y)\cdot\nu(x)}{\abs{x-y}^{d}}\varphi(y)\dd S_y,
\]
with the sign convention that makes the eigenvalues on a sphere positive. The jump relations are $\partial_\nu\SL\varphi|_\mp=(\pm\tfrac12I-\K_\Ga^*)\varphi$, where $-$ is the interior. On $\mathscr H_0^*=\{\varphi\in H^{-1/2}(\Ga):\ip\varphi1=0\}$, the single-layer energy
\begin{equation}\label{h:eq:energy}
 (\varphi,\psi)_*=\ip{\varphi}{\SL\psi}=\int_{\R^d}\nabla\SL\varphi\cdot\nabla\SL\psi\dd x
\end{equation}
is an inner product equivalent to the $H^{-1/2}$ norm, in every dimension $d\ge2$. In this metric $\K_\Ga^*$ is compact and selfadjoint (Plemelj symmetrization), and $A_\Ga=\tfrac12I-\K_\Ga^*$ is positive and boundedly invertible on $\mathscr H_0^*$. The equilibrium eigenvalue $\tfrac12$ lives on the complement of $\mathscr H_0^*$. The mapping properties and jump relations used here are the classical smooth-boundary layer-potential theorems; see \cite{h:McLean}. We give the energy and invertibility argument below, including the mean-zero normalization needed in the plane. Green's formula in $\Om$ gives
\begin{equation}\label{h:eq:interior-energy}
 (A_\Ga\varphi,\psi)_*=\int_\Om\nabla\SL\varphi\cdot\nabla\SL\psi\dd x .
\end{equation}

Observe that the right-hand sides of \eqref{h:eq:energy} and
\eqref{h:eq:interior-energy} differ only in the region of integration.
Taking $\psi=\varphi$, we see that insertion of $A_\Ga$ in the first
argument of the energy inner product retains exactly the interior
part of the energy.

\smallskip\noindent\emph{Historical perspective: jumps, positive energy, and symmetrization.}
H\"older's dissertation \cite[\S\S12--14, pp.~32--42]{h:Holder1882} treats continuity of the surface potential and boundary limits of its first derivatives under power-modulus assumptions on the local surface description and density. His treatment of signed volume densities in \cite[\S\S18--23, pp.~51--66]{h:Holder1882} establishes nonnegativity of Newtonian self-energy and discusses its zero case. With the normalized three-dimensional Newton kernel used here, the classical energy identity for smooth compactly supported real volume densities $\rho$ reads
\[
 \int_{\R^3}\rho N\rho\,dx=\int_{\R^3}|\nabla N\rho|^2\,dx.
\]
H\"older uses the unnormalized kernel $1/|x-y|$ and a factor $1/2$ when counting self-energy by unordered pairs. This is an analytical antecedent of \eqref{h:eq:energy}, not a proof of the modern boundary Sobolev coercivity statement. Plemelj's reciprocity formula \cite[\S4, (10), p.~346]{h:Plemelj1904Potential} is the classical source of $\K_\Ga\SL=\SL\K_\Ga^*$, after translation of normal and normalization conventions. Korn's positive auxiliary kernels \cite[pp.~159--163]{h:Korn1911} provide a related general symmetrization framework for nonsymmetric integral kernels. The modern mapping and coercivity arguments below are retained.

\begin{lemma}[Reduced and full layer energy]\label{memo:lem:reduced-layer-energy}\label{k:lem:energy}
The form \eqref{h:eq:energy} is positive definite on $\mathscr H_0^*$ and equivalent there to the $H^{-1/2}(\Ga)$ norm. The operators $\K_\Ga^*$ and $A_\Ga=\frac12I-\K_\Ga^*$ are selfadjoint in this metric, and $A_\Ga$ is positive and boundedly invertible.
For $d\ge3$ the same single-layer form defines the full energy space $\mathscr H^*=H^{-1/2}(\Ga)$, and the equilibrium eigenvalue $\frac12$ is simple, with eigenspace $\mathbb R\SL^{-1}1$. For $d=2$ there is a unique equilibrium density $e$ of mass one. The full energy space is defined by the orthogonal sum
\begin{equation}\label{memo:eq:full-planar-energy}
 \mathscr H^*=\mathscr H_0^*\oplus\mathbb R e,
 \qquad
 \norm{\varphi_0+c e}_*^2=\norm{\varphi_0}_*^2+|c|^2.
\end{equation}
In all dimensions under consideration the full NP operator is compact and selfadjoint, and its spectrum is the reduced spectrum together with the simple eigenvalue $\frac12$. The planar construction is independent of logarithmic capacity.
\end{lemma}
\begin{proof}
For a smooth mean-zero density, integrate Green's identity in $\Om$ and in the exterior cut off by a large sphere. Continuity of the single layer and the normal jump give \eqref{h:eq:energy}. The outer boundary term vanishes. In dimension two mean zero cancels the logarithmic term: the potential is $O(|x|^{-1})$ and its gradient is $O(|x|^{-2})$. In higher dimensions the same cancellation gives at least the required decay. Density extends the identity to $H^{-1/2}_0(\Ga)$.

If the energy is zero, the global gradient vanishes and the jump of the normal derivative is zero, so the density is zero. The single-layer trace is an elliptic operator of order $-1$ with positive principal symbol $1/(2|\xi|)$ in local orthonormal coordinates. Its elliptic estimate, compactness of the lower-order remainder, and positivity just proved give coercivity on the mean-zero space. More explicitly, the G\aa rding estimate bounds the $H^{-1/2}$ norm by the energy plus an $H^{-1}$ norm. If coercivity failed, a normalized sequence with energy tending to zero would have an $H^{-1}$-convergent subsequence; positivity and the energy Cauchy--Schwarz inequality would put its weak limit in the nullspace, which is zero, contradicting that estimate. Boundedness follows from the layer mapping theorem.

The Plemelj identity $\K_\Ga\SL=\SL\K_\Ga^*$ gives energy selfadjointness. Green's formula proves \eqref{h:eq:interior-energy}, so $A_\Ga$ is positive. If $A_\Ga\varphi=0$, its potential has zero interior gradient and constant boundary value $c$. Exterior integration by parts gives exterior energy $c\langle\varphi,1\rangle=0$, with the same vanishing term at infinity. The global energy is zero, hence $\varphi=0$. Since $A_\Ga$ is a compact perturbation of $\frac12I$, injectivity and the Fredholm alternative imply bounded invertibility. This also proves strict positivity in the energy metric.

For $d\ge3$ the global energy identity holds for arbitrary densities: without the mean-zero cancellation the potential is $O(|x|^{2-d})$ and its gradient is $O(|x|^{1-d})$, which still make the cutoff term tend to zero. Positivity and ellipticity therefore make the single-layer trace an isomorphism $H^{-1/2}(\Ga)\to H^{1/2}(\Ga)$. The interior Neumann uniqueness theorem gives
\[
 \ker A_\Ga=\mathbb R\SL^{-1}1.
\]
Conversely, $\SL(\SL^{-1}1)$ is constant in the interior, so this is indeed the full kernel. Moreover
\[
 (\varphi,\SL^{-1}1)_*=\langle\varphi,1\rangle,
\]
so the mean-zero subspace is the energy-orthogonal complement of the equilibrium line. The equilibrium density has nonzero mass because its energy is positive.

For $d=2$, the full logarithmic single-layer form need not be positive. An additive constant in $g_2$ changes that full form but changes neither the mean-zero form nor the NP operator. Integration of the interior jump relation gives $\langle A_\Ga f,1\rangle=0$ for every density $f$. Choose any smooth $f$ of mass one and put
\[
 e=f-(A_\Ga|_{\mathscr H_0^*})^{-1}A_\Ga f.
\]
Then $A_\Ga e=0$ and $\langle e,1\rangle=1$. Every density in $\ker A_\Ga$ differs from its mass times $e$ by a mean-zero element of that kernel and hence is a multiple of $e$. This proves existence, uniqueness at mass one, and simplicity without a capacity restriction. The decomposition \eqref{memo:eq:full-planar-energy} is a bounded direct sum invariant under $\K_\Ga^*$. Declaring its summands orthogonal makes the full operator compact and selfadjoint. No inverse of the full logarithmic single-layer operator is used. In either dimension, adjoining this one-dimensional summand adds exactly $2^{-p}$ to a reduced Schatten $p$-moment.
\end{proof}

\section{Projection identities and unitary equivalence}

Let
\[
 \mathscr Y=\{\nabla\SL\psi:\ \psi\in\mathscr H_0^*\}\subset L^2(\R^d;\R^d).
\]
By \eqref{h:eq:energy}, $\psi\mapsto\nabla\SL\psi$ is an isometry of $\mathscr H_0^*$ onto $\mathscr Y$, so $\mathscr Y$ is closed. Its elements are the square-integrable gradients of single-layer potentials
with mean-zero source; the potentials are harmonic off $\Ga$ and have
matching traces across $\Ga$. In dimension $d\ge3$ the mean-zero condition
excludes the finite-energy equilibrium layer. In Ahlfors' language, $\mathscr Y$ is the energy space of mass distributions on $\Ga$ of total mass zero. Let $T:\mathscr Y\to L^2(\Om;\R^d)$ be restriction to $\Om$.

It is useful to see first how an eigenfunction changes under
restriction. Suppose that $T^*Tf=\alpha f$, where $\|f\|=1$ and
$\alpha>0$. Then $\|Tf\|^2=\alpha$ and
\[
          TT^*(Tf)=\alpha Tf .
\]
Thus the corresponding unit vector in the interior is
$\alpha^{-1/2}Tf$. Two questions remain. Could restriction annihilate
a field of $\mathscr Y$? Can every harmonic gradient in $\Om$ be
obtained by restriction? The answers will allow us to make this
change of normalization on the whole space, without first resolving
the operator into eigenfunctions.

\begin{theorem}[Bergman space realization of NP]\label{h:thm:bergman-realization}\label{a:prop:unitary}
\begin{enumerate}[label=\textup{(\alph*)}]
\item $T$ is injective with range $\cG(\Om)$.
\item $T^*T=P_{\mathscr Y}\chi_\Om P_{\mathscr Y}|_{\mathscr Y}$, and under $\psi\mapsto\nabla\SL\psi$ this operator is $A_\Ga=\tfrac12I-\K_\Ga^*$. Equivalently, for $V=\SL\psi$,
\begin{equation}\label{h:eq:ahlfors-d}
 (\K_\Ga^*\psi,\psi)_*=\tfrac12\bigl(D_e(V)-D_i(V)\bigr),\qquad (\psi,\psi)_*=D_i(V)+D_e(V),
\end{equation}
where $D_i$ and $D_e$ are the interior and exterior Dirichlet energies.
\item $TT^*=\Gamma_\Om$ on $\cG(\Om)$. In particular, for harmonic $u$, $\Gamma_\Om\nabla u=\nabla\SL(\partial_\nu u)|_\Om$.
\item Let $T=U\abs T$ be the polar decomposition. Then $U:\mathscr Y\to\cG(\Om)$ is unitary, and $\Gamma_\Om U=U(T^*T)$, with $T^*T$ identified with $A_\Ga$ through the boundary energy isometry. Consequently
\[
 \K_\Ga^*\big|_{\mathscr H_0^*}\ \cong\ K_\Om:=\tfrac12I-\Gamma_\Om=\tfrac12B_\Om\quad\text{on }\cG(\Om).
\]
\end{enumerate}
\end{theorem}

\begin{proof}
(a) Suppose $T\nabla\SL\psi=0$. Then $\SL\psi$ is constant in $\Om$,
so $\psi$ is a multiple of the equilibrium density. Since $\psi$ has
mean zero this multiple must vanish. Also, the restriction to $\Om$ of
each element of $\mathscr Y$ is a harmonic gradient.

Conversely, let $\nabla u\in\cG(\Om)$. Testing the weak Neumann trace
against $1$ gives $\langle\partial_\nu u,1\rangle=0$. We may therefore
apply Lemma~\ref{memo:lem:reduced-layer-energy} and set
$\psi=A_\Ga^{-1}\partial_\nu u$. By the interior jump relation,
$\partial_\nu\SL\psi|_-=A_\Ga\psi=\partial_\nu u$, where the limit is
taken from $\Om$. Thus $\SL\psi-u$ is harmonic with zero Neumann data
in $\Om$. Its gradient vanishes, which proves $T\nabla\SL\psi=\nabla u$.

(b) For $Y=\nabla\SL\psi\in\mathscr Y$, we have
\[
 \langle T^*TY,Y\rangle=\|TY\|^2
 =\int_\Om |Y|^2
 =\langle P_{\mathscr Y}\chi_\Om P_{\mathscr Y}Y,Y\rangle .
\]
Polarization proves the first identity. By \eqref{h:eq:interior-energy}
the integral is $(A_\Ga\psi,\psi)_*$. Thus $T^*T$ corresponds to
$A_\Ga$ under the energy isometry. In particular, writing $V=\SL\psi$,
we obtain
\[
 (\K_\Ga^*\psi,\psi)_*
 =\tfrac12(D_i(V)+D_e(V))-D_i(V),
\]
which proves \eqref{h:eq:ahlfors-d}.

(c) Let $F=\nabla u\in\cG(\Om)$. For every $Y\in\mathscr Y$ we have
$\langle F,TY\rangle_\Om=\langle E_\Om F,Y\rangle_{\R^d}$, so
$T^*F=P_{\mathscr Y}E_\Om F$. We claim that for this particular field
the projection onto $\mathscr Y$ agrees with the projection onto all
gradients. Indeed, $\diver(E_\Om F)=-(\partial_\nu u)\delta_\Ga$.
Hence \eqref{h:eq:free-grad} gives
\[
 P_\nabla E_\Om F=\nabla\SL(\partial_\nu u)\in\mathscr Y.
\]
The difference $E_\Om F-P_\nabla E_\Om F$ is orthogonal to all
gradients, in particular to $\mathscr Y$. These two observations prove
the claim. Restricting to $\Om$ now gives $TT^*F=\Gamma_\Om F$.

(d) In view of (a) we may regard $T$ as a one-to-one map of $\mathscr Y$
onto $\cG(\Om)$. Its polar factor $U$ is therefore unitary between
these spaces. Since $T=U|T|$ and $|T|^2=T^*T$, we have
$TT^*=U(T^*T)U^*$. By (b) and (c) this identifies $\Gamma_\Om$ with
$\tfrac12 I-\K_\Ga^*$ on the reduced space. Subtracting both operators
from $\tfrac12 I$ gives the asserted equivalence.
\end{proof}

The unitary map may also be written directly on boundary densities. Let
\[
 W\varphi=\nabla\SL\varphi|_\Om.
\]
Then $W^*W=A_\Ga$, and
\begin{equation}\label{memo:eq:normalized-layer-unitary}
 \mathcal U=WA_\Ga^{-1/2}:\mathscr H_0^*\longrightarrow\cG(\Om)
\end{equation}
is unitary. Surjectivity is part (a), and $\mathcal U^*\mathcal U=I$ follows from the displayed factorization. Moreover $\Gamma_\Om W=WA_\Ga$, while $A_\Ga$ commutes with $\K_\Ga^*$; consequently
\[
 B_\Om\mathcal U=2\mathcal U\K_\Ga^*.
\]
In particular, $\|W\varphi\|^2=(A_\Ga\varphi,\varphi)_*$ is the
interior energy. Replacing $\varphi$ by $A_\Ga^{-1/2}\varphi$ changes
this expression to $\|\varphi\|_*^2$. This explains the factor
$A_\Ga^{-1/2}$ in \eqref{memo:eq:normalized-layer-unitary}.

For instance, suppose that $\K_\Ga^*\varphi=\lambda\varphi$ and
$\|\varphi\|_*=1$. For $V=\SL\varphi$ the two equations
\eqref{h:eq:ahlfors-d} give
\[
        D_i(V)=\tfrac12-\lambda,\qquad D_e(V)=\tfrac12+\lambda .
\]
A positive eigenvalue thus means that more than half of the energy
of the layer lies outside $\Om$. It is the smaller, interior share
that enters the normalization of the restricted field.

\begin{remark}[Ahlfors and Bergman]
Part (b) is Ahlfors' interior-energy operator in every dimension. The energy-imbalance transformation is $I-2T^*T$, hence is $2\K_\Ga^*$ with the exterior-minus-interior convention in \eqref{h:eq:ahlfors-d}; the opposite imbalance is $-2\K_\Ga^*$. This specifies the sign when comparing the two conventions in the planar literature \cite{h:Ahlfors1952}. Part (c) is its Bergman-space dual: the Helmholtz projection compressed to interior solutions. The two operators $P\,Q\,P$ and $Q\,P\,Q$, built from the pair of projections $P=P_\nabla$ and $Q=\chi_\Om$, have the same spectrum away from $0$, as for any pair of projections. The Bergman side has three advantages used below. Its Hilbert-space inner product is the volume $L^2$ inner product. Its polynomial subspaces $\FF_L$ are orthogonally computable from volume moments. And the equilibrium eigenvalue is excluded automatically, because $\cG(\Om)$ corresponds to $\mathscr H_0^*$.
\end{remark}

\begin{corollary}\label{h:cor:spectral-facts}
$K_\Om$ is a compact selfadjoint operator on $\cG(\Om)$ with
$\|K_\Om\|<\tfrac12$. For $d\ge3$, $K_\Om\in\mathfrak S_p$ for every $p>d-1$. For $d=2$, $K_\Om\in\mathfrak S_p$ for every $p>0$. The positive eigenvalues of $K_\Om$ are exactly the positive reduced eigenvalues of $\K_\Ga^*$, with the equilibrium eigenvalue removed. Consequently $B_\Om=2K_\Om$ has singular numbers twice the absolute reduced NP eigenvalues.
\end{corollary}

\begin{proof}
The endpoint $1/2$ is excluded by the mean-zero realization and invertibility
of $A_\Gamma$. The other endpoint $-1/2$ would require a nonzero mean-zero
layer density with zero exterior energy by \eqref{h:eq:ahlfors-d}. Since the
exterior is connected, the layer trace would then be constant; the interior
Dirichlet problem forces the potential to be constant there as well, and the
normal jump gives zero density. Compactness therefore gives the strict
operator-norm bound.
On a smooth boundary of dimension $d-1$, the single-layer operator is elliptic of order $-1$, and $\K_\Ga^*$ is a classical pseudodifferential operator of order at most $-1$ when $d\ge3$. Conjugation by the energy isometry gives a selfadjoint operator of that order on boundary $L^2$; a finite-dimensional change on the equilibrium line has no effect on the ideal estimates. The standard compact-embedding estimate gives $s_j=O(j^{-1/(d-1)})$, hence membership in $\mathfrak S_p$ for $p>d-1$. The principal symbol and signed Weyl theorem are developed in Chapter~\ref{ch:weyl}. These layer-potential facts are discussed in \cite{h:AKMP,h:McLean}.

For $d=2$, use a smooth local boundary parametrization $\gamma(s)$. The numerator $(\gamma(s)-\gamma(t))\cdot\nu(\gamma(s))$ and the denominator $|\gamma(s)-\gamma(t)|^2$ both vanish to second order on $s=t$; division by $(s-t)^2$ gives a smooth quotient with a nonzero denominator. Thus the NP kernel extends smoothly across the diagonal. The operator is smoothing and has singular values decreasing faster than every power, including after the finite-order energy conjugation. This proves membership in every $\mathfrak S_p$, $p>0$. Unitary equivalence completes the proof.
\end{proof}

\smallskip\noindent\emph{Historical perspective: the energy parameter and ellipsoidal modes.}
The energy quotient in \eqref{h:eq:ahlfors-d} has a classical antecedent in Heywood--Fr\'echet \cite[Chapter~III, \S\S8--11, especially (34)]{h:HeywoodFrechet1912}. In the normalization of this memoir, a nonzero eigenvalue $\mu$ of the reduced NP operator and its single-layer eigenpotential $V$ satisfy
\[
 \mu=\frac{D_e(V)-D_i(V)}{2(D_i(V)+D_e(V))}.
\]
This is the modern translation of the classical characteristic-parameter formula. Plemelj \cite[\S15, pp.~381--383; \S19, pp.~399--403]{h:Plemelj1904Potential} also uses the Dirichlet energies and positive Gram matrices to construct canonical systems and finite-sum resolvent residues. Simplicity of a resolvent pole does not imply a one-dimensional eigenspace.

Poincar\'e explicitly identifies the fundamental functions of an ellipsoid with Lam\'e functions in \cite[Chapter~VI, \S1, p.~124]{h:Poincare1897}. He gives separated interior and exterior single-layer potentials and checks the proportionality of their normal derivatives; the series discussion that follows assumes representability. The finite-dimensional reconstruction and the passage from weighted boundary orthogonality to the metric of $\cG(E)$ are described in Chapter~\ref{ch:dirichlet}. Neither classical spectral eigenspaces nor their canonical bases alone assert the inverse rigidity of a prescribed polynomial filtration.

\begin{remark}[Relation to Poincar\'e's variational problem]
The compression of the orthogonal projections in this chapter is naturally related to the angle-operator formulation of Poincar\'e's variational problem in potential theory \cite{h:KPS}. In the convention of this memoir the interior energy fraction is represented by $A_\Ga=\frac12 I-\K_\Ga^*$ on the boundary energy space and by $\Gamma_\Om$ on the Bergman space of harmonic gradients. The signed energy difference divided by twice the total energy is represented by $K_\Om$, while $B_\Om=2K_\Om$ is its normalized version. Thus the comparison with an angle or energy operator must account for its sign and affine normalization.
\end{remark}

\begin{remark}[The compact operator and its identity shift]
The projection compression $\Gamma_\Om$ is positive and boundedly invertible, but it is not compact on the infinite-dimensional harmonic-gradient space. The compact operators are $K_\Om=\frac12I-\Gamma_\Om$ and $B_\Om=I-2\Gamma_\Om$. This distinction determines the Schatten scale in the approximation chapters.
\end{remark}

\section{Real structures and symmetric antilinear operators}\topicmark{complex-conjugation}\topicmark{takagi-representation}
On the complexification of the real field space let $C$ be coefficientwise complex conjugation. The whole-space Helmholtz projection has a real distributional kernel, so
\[
 B_\Om=B_\Om^*,\qquad B_\Om C=CB_\Om.
\]
With the inner product linear in its first argument, the operator $A_\Om=B_\Om C$ is antilinear and satisfies
\[
 \langle A_\Om f,g\rangle=\langle A_\Om g,f\rangle,
 \qquad A_\Om^2=B_\Om^2.
\]
Indeed,
$\langle B_\Om Cf,g\rangle=\langle Cf,B_\Om g\rangle
=\langle CB_\Om g,f\rangle=\langle B_\Om Cg,f\rangle$.
Applying the antilinear operator twice cancels the two conjugations
because $C^2=I$ and $C$ commutes with $B_\Om$. This is the symmetric
antilinear operator used below for the Takagi approximation. Here $C$
conjugates scalar coefficients. Clifford conjugation is a different
involution.

For a unit vector $q$ and a vector $v$ regarded as grade-one Clifford elements, the relation $qv+vq=-2(q\cdot v)$ gives
\[
 qvq=v-2(q\cdot v)q.
\]
Thus the Fourier symbol of the ambient one-form reflection is Clifford multiplication by $q$ on both sides. Signs on other grades must be tracked separately.

\section{Representation by Newtonian potentials}\topicmark{newtonian-potential-field-representation}

From \eqref{h:eq:free-grad}, for $F\in\cG(\Om)$,
\begin{equation}\label{h:eq:newtonG}
 \Gamma_\Om F=-\nabla\sum_{i=1}^d\partial_iN(\chi_\Om F_i)\qquad\text{in }\Om .
\end{equation}
For $F=\nabla h$, the scalar potential on the right is harmonic in $\Om$, since $\Delta N(\chi_\Om F_i)=-F_i$ there and $\operatorname{div}F=0$. Thus polynomial Newtonian potentials of the appropriate degree imply polynomial-gradient invariance. On ellipsoids this is supplied by the theorem of Newton and Ferrers \cite{h:Ferrers,h:Shahgholian}.

\smallskip\noindent\emph{Historical perspective: Newtonian differentiation.}
In \cite[\S\S4--5, pp.~9--19]{h:Holder1882}, H\"older imposes a local power-modulus condition $|\rho(y)-\rho(x)|\le C|y-x|^\alpha$, $\alpha>0$, in his study of the pure second derivatives of the three-dimensional Newtonian potential and the Poisson equation. Under the appropriate uniform condition he proves continuity of the derivatives. The diagonal second-derivative formula on p.~17 includes the local correction $-4\pi\rho(x)/3$ for his unnormalized kernel, hence $-\rho(x)/3$ for ours. For a smooth compactly supported density the normalized distributional Hessian formula is
\[
 \partial_i\partial_j N\rho(x)=\operatorname{p.v.}\!\int_{\R^3}
 \partial_i\partial_j g_3(x-y)\rho(y)\,dy-\frac{\delta_{ij}}3\rho(x).
\]
Here the principal value uses spherical excision, and the derivative in the integrand is taken away from the origin. This distributional formulation identifies the local term in the projection kernel.

The complete Newton--Ferrers proof, the converse geometric theorem, and the resulting equivalence between a single polynomial invariance condition and ellipsoidal geometry are developed in Chapter~\ref{ch:rigidity}. The identity \eqref{h:eq:newtonG} is the analytic bridge used there.

\section{Degree one: the polarization tensor}\topicmark{polarization-tensor}

Apply \eqref{h:eq:newtonG} in turn to the coordinate fields. The
resulting columns give a matrix at each point of $\Om$. If, after
this operation, we project back onto the constants, each column
is replaced by its average. This last operation loses precisely the
information which will concern us in the inverse problem.

\begin{proposition}[Degree-one multipole trace]\label{h:prop:depolarization}
Let $\mathbf P_\Om=\frac1{\abs\Om}\int_\Om-\nabla^2N\chi_\Om\dd x$. Then the compression of $\Gamma_\Om$ to the constant fields $\FF_1$ has matrix $\mathbf P_\Om$ in the orthonormal basis of normalized coordinate fields, and
\[
 T_1(\Om):=\Tr(P_{\FF_1}\Gamma_\Om)=\tr\mathbf P_\Om=1\qquad\text{for every domain}.
\]
The compression of $K_\Om$ to $\FF_1$ is $\tfrac12I-\mathbf P_\Om$, with trace $\frac{d-2}2$. It equals the spherical value $B_{d,1}$.
\end{proposition}

\begin{proof}
The $i$th coordinate field $e_i$ has squared norm $|\Om|$ in $\Om$.
Thus, by \eqref{h:eq:Gamma-constants}, the $(i,j)$ entry of the
compression in the indicated basis is
\[
 \left\langle\Gamma_\Om\frac{e_j}{|\Om|^{1/2}},
                  \frac{e_i}{|\Om|^{1/2}}\right\rangle
 =-\frac1{|\Om|}\int_\Om\partial_i\partial_jN\chi_\Om\,dx .
\]
Summing the diagonal entries replaces the Hessian by the Laplacian.
Since $-\Delta N\chi_\Om=1$ in $\Om$, we obtain $\tr\mathbf P_\Om=1$.
The identity for $K_\Om$ follows by subtracting this trace from $d/2$.
\end{proof}

The matrix $\mathbf P_\Om$ is the normalized polarization
(depolarization) tensor of P\'olya and Szeg\H{o} \cite{h:PolyaSzego}.
The trace identity is classical. We now apply
Theorem~\ref{thm:kyfan-compact} of Chapter~\ref{ch:spectral} to the compression of $K_\Om$ to
$\FF_1$. Since the reduced eigenvalues of $\K_\Ga^*$ coincide with
those of $K_\Om$, we obtain
\begin{equation}\label{h:eq:L1-kyfan}
 \sum_{j=1}^d\lambda_j^+(\K_\Ga^*)\ \ge\ \tfrac d2-1,
\end{equation}
where, by Theorem~\ref{thm:kyfan-compact}, equality holds if and
only if $\FF_1$ is invariant and the eigenvalues of
$K_\Om|_{\FF_1}$ are the first $d$ entries of the positive eigenvalue
list, completed by zeros if necessary. Here any zero occurring in the
restriction must be an actual eigenvalue. Invariance of $\FF_1$ means
that $\nabla^2N\chi_\Om$ is constant in $\Om$. By the converse of
Newton's theorem this forces an ellipsoid. On an ellipsoid the
eigenvalues on $\FF_1$ are $\tfrac12-D_i$, with $D_i$ as in
\eqref{h:eq:depol}. For a planar ellipse with semiaxes $a\ge b$ we
have $D_1=b/(a+b)$, so that $\tfrac12-D_1=\tfrac12(a-b)/(a+b)$,
the largest NP eigenvalue on the reduced space.

\section{The planar case}\label{h:sec:plane}

Let $d=2$ and $\Om$ simply connected. Harmonic conjugation shows $J\cG(\Om)=\cG(\Om)$. Compressing \eqref{h:eq:planar-J} gives
\begin{equation}\label{h:eq:planar-symmetry}
 \Gamma_\Om+J^{\mathsf T}\Gamma_\Om J=I,\qquad J^{\mathsf T}K_\Om J=-K_\Om\qquad\text{on }\cG(\Om).
\end{equation}
In fact, multiplying the second identity by $J$ on the left gives
$K_\Om J=-JK_\Om$. If $K_\Om F=\lambda F$, it follows that
$K_\Om(JF)=-\lambda JF$. Since $J$ is invertible, this correspondence
is a bijection between the two eigenspaces.
Hence the planar NP spectrum on $\mathscr H_0^*$ is symmetric,
multiplicities included. Since $J\FF_L=\FF_L$, we can also take
traces in the first identity of \eqref{h:eq:planar-symmetry}.
The two terms on the left have the same trace. The identity on
the right has trace $2L$. Thus $T_L(\Om)=L$ on every simply
connected planar domain.

Already an ellipse shows the limitation of this argument.
For $a>b$ the second constant field gives the negative of the
eigenvalue just computed for the first. The trace of $K_\Om$ on
the constants is therefore zero, although its largest eigenvalue
is positive. We shall return to this distinction in the proof of
the planar Ky Fan inequality.

There is another way to express the same symmetry. Under
$\nabla u\mapsto u_x-iu_y$, the real rotation $J$ corresponds to
multiplication by $-i$, and $B_\Om=I-2\Gamma_\Om$ becomes the
antilinear Schiffer operator
\[
 f\longmapsto\frac1\pi\,\mathrm{p.v.}\!\int_\Om\frac{\overline{f(w)}}{(z-w)^2}\,dA(w)
\]
on $A^2(\Om)$ \cite{h:KPS}. Its scalar singular values are the corresponding Grunsky singular values of the exterior conformal map \cite{h:Schiffer1981}; the real-field model records the associated signed pairs. The exact coordinate normalization is developed in the planar chapter. The symmetry \eqref{h:eq:planar-symmetry} is the real-linear expression of its antilinearity.

% ============================================================================
% Chapter 5
% ============================================================================
\chapter{Newtonian Potentials and Ellipsoidal Rigidity}
\label{ch:rigidity}
\topicmark{ellipsoid-polynomial-invariance}
\topicmark{polynomial-filtration-rigidity}

We return to the question raised in the introduction. Suppose that
for every harmonic polynomial $h$ of degree at most $L$ the field
$\Gamma_\Om\nabla h$ is again the gradient of such a polynomial.
What can we say about $\Om$ if we know this for just one value of $L$?
We shall see that the answer is independent of the prescribed degree.

Let $\Om$ be a smooth bounded connected domain with connected boundary.
We recall that $\FF_L$ is the subspace of the Bergman space $\cG(\Om)$
consisting of the gradients in question. As in the preceding chapter, put
\[
 \Gamma_\Om=R_\Om P_\nabla E_\Om|_{\cG(\Om)},\qquad
 K_\Om=\tfrac12I-\Gamma_\Om,\qquad B_\Om=2K_\Om.
\]
The operators and their boundary realization were constructed in
Chapter~\ref{ch:bergman}.  The result below uses no polynomial density
assumption and no convexity assumption.

\begin{theorem}[Ellipsoidal rigidity under polynomial invariance]\label{thm:single-level}\label{q:thm:main}
Let $d\ge2$ and fix $L\ge1$.  The following conditions are equivalent:
\begin{enumerate}[label=\textup{(\roman*)}]
\item $\Gamma_\Om\FF_L\subseteq\FF_L$;
\item $\Gamma_\Om\FF_1\subseteq\FF_1$;
\item the uniform-density Newtonian potential $U_\Om$ is quadratic in $\Om$
      (the logarithmic potential when $d=2$);
\item $\Om$ is an ellipsoid;
\item $\Gamma_\Om\FF_k\subseteq\FF_k$ for every $k\ge1$.
\end{enumerate}
The same equivalences hold with $\Gamma_\Om$ replaced by $K_\Om$ or $B_\Om$.
\end{theorem}

We explain first why the implication from (i) to (ii) requires a
proof. Since $\FF_1\subset\FF_L$, condition (i) implies that the image
of a constant vector is a polynomial field. What we need to show is
that this field is constant. For this purpose we use all the test
fields in (i), including those coming from polynomials of degree $L$.

In dimensions $d\ge3$ we shall recover the third derivatives of $U_\Om$
at an arbitrary point from higher derivatives of the potentials of
these test fields. The latter derivatives vanish by (i). This gives
(iii) directly, without proving invariance successively at degrees
$L-1,L-2,\ldots,1$. In the plane we shall use the exterior conformal
map. We begin with the other direction of the theorem, for which the
Newton--Ferrers formula supplies the required degree estimate.

\smallskip\noindent\emph{Historical scope of the inverse statement.}
The ellipsoid is given in the constructions of
B\^ocher \cite[Part~III, Chapter~III, \S3, pp.~210--218]{h:Bocher1894}
and Poincar\'e \cite[Chapter~VI, \S1, p.~124]{h:Poincare1897}.
Hobson \cite[Chapter~XI, \S289, pp.~490--492]{h:Hobson1931} treats
explicitly the extension of polynomial Dirichlet data on an ellipsoid
without increase of degree. We take up this question in
Chapter~\ref{ch:dirichlet}.

In the converse of Theorem~\ref{thm:single-level} the domain is
unknown. If we knew that its Newtonian potential were quadratic,
the classical inverse theorem would settle the matter. Our task is
to deduce this fact from the action of the operator at the one
degree specified in the hypothesis.

\section{Newton--Ferrers polynomial potentials}
\topicmark{newton-ferrers-theorem}
The following classical theorem is the direct implication
\cite{h:Ferrers,h:Shahgholian}.  We include the proof because the degree bound
is used repeatedly.

\begin{theorem}[Newton--Ferrers]\label{h:thm:ferrers}
Let $E=\{Q<1\}$, where $Q(x)=\sum_{i=1}^d x_i^2/\ell_i^2$ and $\ell_i>0$.
If $r$ is a polynomial of degree at most $k$, then
$N(\chi_Er)|_E$ is a polynomial of degree at most $k+2$.
For $d=2$, $N$ denotes the logarithmic potential with any fixed additive
normalization.
\end{theorem}
\begin{proof}
First let $d\ge3$.  Set
\[
 q_s(x)=1-\sum_i\frac{x_i^2}{\ell_i^2+s},\qquad
 \Delta_E(s)=\prod_i(\ell_i^2+s)^{1/2}.
\]
Let $\lambda(x)=0$ in $\overline E$, and outside let $\lambda(x)>0$ be the
unique root of $q_{\lambda(x)}(x)=0$.  Direct differentiation gives
\[
 \Delta_x\frac{q_s^{j+1}}{\Delta_E(s)}
 =4(j+1)\partial_s\frac{q_s^j}{\Delta_E(s)}.
\]
Consequently the confocal integral
\begin{equation}\label{eq:ferrers-confocal}
 V_j(x)=\frac{\prod_i\ell_i}{4(j+1)}
       \int_{\lambda(x)}^\infty
       \frac{q_s(x)^{j+1}}{\Delta_E(s)}\,ds
\end{equation}
has Laplacian $-(1-Q)^j$ inside $E$.  Outside $E$ it is harmonic.
For $j\ge1$ the moving-endpoint terms vanish by $q_\lambda=0$;
for $j=0$ the endpoint term in the second derivative cancels the integral
of $4\partial_s(1/\Delta_E)$, using
$\nabla\lambda=-\nabla_xq_\lambda/(\partial_sq_\lambda)$.
The value and first derivatives agree across $\partial E$.
Moreover $V_j$ decays at infinity.  Thus the distributional Poisson equation
and uniqueness of a decaying potential give
$V_j=N((1-Q)^j\chi_E)$.
Within $E$ the lower endpoint in \eqref{eq:ferrers-confocal} is zero, so the
integral is a polynomial of degree at most $2j+2$.

For $d=2$ use the renormalized expression
\[
 \frac{\prod_i\ell_i}{4(j+1)}\lim_{R\to\infty}\left\{
 \int_{\lambda(x)}^R\frac{q_s(x)^{j+1}}{\Delta_E(s)}\,ds
 -\int_0^R\frac{1}{\Delta_E(s)}\,ds\right\}.
\]
It has the same Laplacian and matching properties.  The bracket has
asymptotic $-2\log|x|+O(1)$, and
$\int_E(1-Q)^j=\pi\ell_1\ell_2/(j+1)$, so the prefactor gives exactly the
logarithmic coefficient of the Newtonian potential.  The difference is a bounded
entire harmonic function and hence is constant.  In $E$ it is again polynomial of degree at most $2j+2$.

So far the densities have been special polynomials in $Q$. To prescribe
a general homogeneous term of degree $j$, we differentiate the potential
corresponding to $(1-Q)^j$ exactly $j$ times. The reason for choosing
this exponent is that the density and all its derivatives of order less
than $j$ vanish on the boundary. Consequently, for a homogeneous
polynomial $p$ of degree $j$ we have, in the sense of distributions,
\[
 p(\partial)((1-Q)^j\chi_E)
   =[p(\partial)(1-Q)^j]\chi_E.
\]
Constant-coefficient differentiation commutes with $N$.  The potential of this
density has interior degree at most $j+2$.
Its top homogeneous density is $(-1)^jp(\partial)Q^j$.
The map $p\mapsto p(\partial)Q^j$ is invertible on $\mathcal P_j^{\mathrm{hom}}$.
Indeed if $Z$ is a centered real Gaussian vector of covariance
$2\operatorname{diag}(\ell_i^{-2})$, the Fischer product gives
\begin{equation}\label{eq:ferrers-gaussian}
 (p(\partial)Q^j,r)_F=j!\,\mathbb E[p(Z)r(Z)].
\end{equation}
One way to check this identity is to differentiate the generating function
$\mathbb E e^{t\cdot Z}=e^{Q(t)}$ a total of $2j$ times at zero; only
$Q(t)^j/j!$ contributes.  The right-hand side of
\eqref{eq:ferrers-gaussian} is positive when $r=p\ne0$.
Thus the displayed linear map has zero kernel and hence is onto, as
its domain and range space have the same finite dimension. Given a
polynomial density of degree $j$, we choose $p$ so that
$(-1)^jp(\partial)Q^j$ agrees with its highest homogeneous part.
After subtracting $p(\partial)(1-Q)^j$, the remaining density has
degree at most $j-1$. Induction, starting with the constant density,
proves the assertion.
\end{proof}

\begin{corollary}[Invariant polynomial subspaces]\label{h:cor:ell-invariance}\label{a:prop:ellinv}
On an ellipsoid every $\FF_L$ reduces $\Gamma_E$, $K_E$, and $B_E$.
The orthogonal shells $\FF_L\ominus\FF_{L-1}$ reduce these operators as well.
\end{corollary}
\begin{proof}
For a harmonic polynomial $h$ of degree at most $L$, the formula
\[
 v_h=-\sum_j\partial_jN(\chi_E\partial_jh),\qquad
 \Gamma_E\nabla h=\nabla v_h
\]
and Theorem~\ref{h:thm:ferrers} give $\deg v_h\le L$.
The potential is harmonic because $\Delta h=0$.
Thus each level is invariant.  Selfadjointness makes every invariant
finite-dimensional subspace reducing, and the difference of two nested
reducing levels is reducing.
\end{proof}

\section{Contraction identities for symmetric trace-free tensors}\topicmark{tensor-harmonic-contraction}
Write $\mathsf H_m$ for the projection onto homogeneous harmonic polynomials of degree $m$ in the Fischer decomposition of homogeneous polynomials of degree $m$:
\[
\mathcal P_m^{\mathrm{hom}}=\mathcal H_m^{\mathrm{hom}}\oplus |z|^2\mathcal P_{m-2}^{\mathrm{hom}}.
\]
For an ordered tuple $I=(i_1,\ldots,i_{m-1})$ of indices from $1$ to $d$, write $z_I=z_{i_1}\cdots z_{i_{m-1}}$ and $\partial_I=\partial_{i_1}\cdots\partial_{i_{m-1}}$. Sums over $I$ below are over all ordered tuples, with no multinomial normalization.

The essential point of the calculation is already visible for
$m=2$. Let $T$ be a symmetric matrix of trace zero. Then
\[
 \sum_{j,i}T_{ji}\partial_j
 \left(z_i z_p-\frac{\delta_{ip}}d|z|^2\right)
 =(\tr T)z_p+(Tz)_p-\frac2d(Tz)_p
 =\frac{d-2}{d}(Tz)_p .
\]
The trace of $T$ has disappeared, yet the correction which makes
the polynomial harmonic has contributed to the answer. In the
plane it cancels the entire remaining term. We shall see the same
factor $d-2$ at every degree.

\begin{lemma}[Contraction]\label{q:lem:contraction}
Let $d\geq3$, $m\geq2$, and $T$ be a symmetric trace-free tensor of rank $m$. For $1\leq p\leq d$,
\begin{equation}\label{q:eq:contraction}
\sum_{j,I}T_{jI}\partial_j\mathsf H_m(z_Iz_p)
=\frac{d-2}{d+2m-4}\sum_I T_{pI}z_I.
\end{equation}
\end{lemma}
\begin{proof}
For each $j$ put
\[
 Q_j(z)=\sum_I T_{jI}z_I=\frac1m\partial_jP_T(z),\qquad
 P_T(z)=T[z^{\otimes m}].
\]
The polynomial $P_T$ is harmonic.  Thus $\Delta Q_j=0$,
$\sum_j\partial_jQ_j=0$, and $\partial_pQ_j=\partial_jQ_p$.
By \eqref{eq:harmonic-coordinate},
\[
 \mathsf H_m(z_pQ_j)
 =z_pQ_j-\frac{|z|^2}{d+2m-4}\partial_pQ_j.
\]
By linearity the left-hand side of \eqref{q:eq:contraction} is
$\sum_j\partial_j\mathsf H_m(z_pQ_j)$. In differentiating the first
term on the right above we obtain
$Q_p+z_p\sum_j\partial_jQ_j=Q_p$. The quantity to be subtracted is
\[
 \frac{2\sum_jz_j\partial_pQ_j+
 |z|^2\partial_p\sum_j\partial_jQ_j}{d+2m-4}
 =\frac{2(m-1)}{d+2m-4}Q_p,
\]
since $\partial_pQ_j=\partial_jQ_p$ and Euler's identity gives
$\sum_jz_j\partial_jQ_p=(m-1)Q_p$. The factor multiplying $Q_p$
is therefore $1-2(m-1)/(d+2m-4)=(d-2)/(d+2m-4)$. This proves
\eqref{q:eq:contraction} and also explains why the argument gives
no information in dimension two.
\end{proof}

\section{An exact local identity for the Newtonian potential}\topicmark{newtonian-potential-third-derivatives}
Throughout this section $d\ge3$.  Let $g_d(z)=|z|^{2-d}/((d-2)|S^{d-1}|)$, so that $-\Delta g_d=\delta_0$, and set
\[
U_\Om(x)=\int_\Om g_d(x-y)\,dy.
\]
For any harmonic polynomial $h$, put
\begin{equation}\label{q:eq:v}
v_h(x)=-\int_\Om \nabla_x g_d(x-y)\cdot\nabla h(y)\,dy.
\end{equation}
This is smooth and harmonic in $\Om$: distributionally $-\Delta v_h=-\operatorname{div}(\chi_\Om\nabla h)$, which is supported on the boundary. Moreover, $\Gamma_\Om\nabla h=\nabla v_h$ in $\Om$, by the Fourier formula for $P_\nabla$. For smooth boundary, integration by parts also gives $v_h=S_\Gamma[\partial_\nu h]$, where $S_\Gamma$ uses the positive Newton kernel. Thus invariance of $\FF_L$ means that every such $v_h$ with $\deg h\leq L$ is a harmonic polynomial of degree at most $L$ in $\Om$, up to an additive constant which does not affect its degree.

\begin{lemma}[Recovery of the third derivatives]\label{q:lem:local}
Let $d\ge3$, $m\geq2$, and $x_0\in\Om$. For $h_{I,p}^{x_0}(y)=\mathsf H_m(z_Iz_p)|_{z=y-x_0}$ define $v_{I,p}=v_{h_{I,p}^{x_0}}$ by \eqref{q:eq:v}. Then for all $p,b,c\in\{1,\ldots,d\}$,
\begin{equation}\label{q:eq:mainidentity}
\boxed{\begin{aligned}
\sum_I\partial_I\partial_b\partial_c v_{I,p}(x_0)
&=-C_{d,m}\,\partial_p\partial_b\partial_c U_\Om(x_0),\\
C_{d,m}&=\frac{d-2}{d+2m-4}\frac{(d+m-1)!}{d!}>0.
\end{aligned}}
\end{equation}
The identity holds without any polynomial invariance assumption.
\end{lemma}
Let us read the identity in dimension three at degree two. Fix $p$ and use the three polynomials
$z_i z_p-\delta_{ip}|z|^2/3$, centered at $x_0$. The formula gives
\[
   \partial_p\partial_b\partial_c U_\Om(x_0)
    =-\frac34\sum_{i=1}^3\partial_i\partial_b\partial_c v_{i,p}(x_0).
\]
As $p$ varies, the polynomials used here span the five-dimensional
space of harmonic quadratics of the Introduction, in
coordinates with origin $x_0$. If $\FF_2$ is invariant, each
$v_{i,p}$ has degree at most two.
Thus the right hand side vanishes. The reason for centering the
polynomials anew at every point will be apparent in the proof.

\begin{proof}
The kernel has a singularity at the very point where we wish to
differentiate. We first show that we may remove a ball about that point
without changing either side of \eqref{q:eq:mainidentity}. Choose
$\varepsilon>0$ so that the closure of $B=B_\varepsilon(x_0)$ lies
in $\Om$, and split each potential into the contributions from $B$
and $\Om\setminus B$.

For the contribution to $v_{I,p}$ from $B$, integration by parts gives the single-layer potential on $\partial B$ of the normal derivative of $h_{I,p}^{x_0}$. On $\partial B$ this normal derivative is $m h_{I,p}^{x_0}/\varepsilon$. The spherical harmonic single-layer formula, or matching the continuous interior solid harmonic and the decaying exterior solid harmonic across the sphere using the derivative jump, gives
\[
v_{I,p}^{B}(x)=\frac{m}{2m+d-2}h_{I,p}^{x_0}(x),\qquad x\in B.
\]
Hence its derivatives of order $m+1$ vanish. The uniform-density potential $U_B$ is radial about $x_0$ and solves $-\Delta U_B=1$ inside $B$; regularity at the center yields $U_B(x)=C-|x-x_0|^2/(2d)$. Its third derivatives vanish as well.

The remaining kernels are smooth near $x_0$ and may be differentiated under the integral. In the following formulas the derivatives of the kernel are taken in the $x$ variable and then evaluated at $x=x_0$. Equation \eqref{q:eq:v} gives
\begin{equation}\label{q:eq:outside}
\sum_I\partial_I\partial_b\partial_c v_{I,p}(x_0)
=-\int_{\Om\setminus B}\sum_{j,I}
(\partial_j\partial_I\partial_b\partial_c g_d)(x_0-y)
\partial_j h_{I,p}^{x_0}(y)\,dy.
\end{equation}
For each $y\in\Om\setminus B$, the tensor
\[
T_{jI}=(\partial_j\partial_I\partial_b\partial_c g_d)(x_0-y)
\]
is symmetric and trace-free in the $m$ indices $j,I$, because $g_d$ is harmonic away from zero. Applying Lemma~\ref{q:lem:contraction} to \eqref{q:eq:outside}, we obtain
\begin{align}
\sum_I\partial_I\partial_b\partial_c v_{I,p}(x_0)
=-\frac{d-2}{d+2m-4}\int_{\Om\setminus B}
\sum_I (y-x_0)_I(\partial_I F)(x_0-y)\,dy,\label{q:eq:after}
\end{align}
where $F=\partial_p\partial_b\partial_c g_d$ is homogeneous of degree $\alpha=-d-1$.

It remains to remove the $m-1$ derivatives indexed by $I$. Each of
these indices occurs also in the monomial $(y-x_0)_I$. Thus the sum
is precisely a radial differentiation, with a sign coming from the
opposite order of $x_0$ and $y$.

For a smooth homogeneous function $F$ of degree $\alpha$ and an integer $k\geq0$, differentiation of $F(tz)=t^\alpha F(z)$ at $t=1$ gives
\[
\sum_{i_1,\dots,i_k}z_{i_1}\cdots z_{i_k}\partial_{i_1}\cdots\partial_{i_k}F(z)
=\alpha(\alpha-1)\cdots(\alpha-k+1)F(z).
\]
Use $z=x_0-y$ and $k=m-1$. The $(-1)^{m-1}$ from $(y-x_0)_I$ cancels the sign of the falling factorial of $\alpha$, giving
\[
\sum_I(y-x_0)_I(\partial_I F)(x_0-y)
=\frac{(d+m-1)!}{d!}F(x_0-y).
\]
Substitution in \eqref{q:eq:after}, and the fact that $\partial_p\partial_b\partial_c U_B=0$, prove \eqref{q:eq:mainidentity}. In particular no differentiation of a singular integral at its singularity has been used.
\end{proof}

\section{Proof of the rigidity theorem}
\begin{proof}[Proof of Theorem~\ref{q:thm:main} in dimensions $d\ge3$]
Suppose $\Gamma_\Om\FF_L\subseteq\FF_L$. When $L=1$, for a constant vector $e$, \eqref{q:eq:v} gives $\Gamma_\Om e=-\nabla^2 U_\Om\,e$. Thus the Hessian is constant, and connectedness implies that $U_\Om$ is quadratic.

Now let $L=m\ge2$ and fix $x_0\in\Om$. By translation invariance of
the polynomial space, $\nabla h_{I,p}^{x_0}\in\FF_m$ for every $I,p$.
Condition (i) therefore gives a harmonic polynomial $q$ of degree at
most $m$, depending on $I,p,x_0$, such that
\[
 \nabla v_{I,p}=\Gamma_\Om\nabla h_{I,p}^{x_0}=\nabla q
 \quad\text{in }\Om .
\]
As $\Om$ is connected, $v_{I,p}-q$ is constant. Now $\partial_I$
has order $m-1$, so $\partial_I\partial_b\partial_c$ has order $m+1$
and annihilates $v_{I,p}$. The entire left side of
\eqref{q:eq:mainidentity} is consequently zero. Since $C_{d,m}>0$,
we conclude that
\[
\partial_p\partial_b\partial_c U_\Om(x_0)=0
\quad\text{for every }p,b,c\text{ and every }x_0\in\Om.
\]
Therefore $\nabla^3 U_\Om=0$ throughout $\Om$, and connectedness yields a single quadratic polynomial
\[
U_\Om(x)=\tfrac12 x^TMx+\ell\cdot x+c,\qquad x\in\Om,
\]
with $M=M^T$ constant and $\operatorname{tr}M=-1$. This proves (i)$\Rightarrow$(iii). Formula $\Gamma_\Om e=-\nabla^2U_\Om\,e$ proves (iii)$\Leftrightarrow$(ii). The converse to Newton's ellipsoid theorem (Dive--Nikliborc, and its higher-dimensional generalization) now gives (iii)$\Rightarrow$(iv); see \cite{h:DF,h:Dive,h:Karp,h:Nikliborc} and Appendix~\ref{app:external}.

If $\Om=E$ is an ellipsoid, the Newton--Ferrers theorem states that $N(\chi_E q)|_E$ has degree at most $k+2$ whenever $q$ is a polynomial of degree at most $k$; see Theorem~\ref{h:thm:ferrers}. For $h$ harmonic of degree at most $k$, the representation
\[
v_h=-\sum_{j=1}^d\partial_j N(\chi_E\partial_jh)
\]
then gives a harmonic polynomial of degree at most $k$. Thus $\Gamma_\Om\FF_k\subseteq\FF_k$ for every $k\geq1$, proving (iv)$\Rightarrow$(v). Finally (v)$\Rightarrow$(i) is immediate.
\end{proof}

The vanishing of $\nabla^3U_\Om$ in $\Om$, which is the pivot of this proof, has an equivalent formulation on the exterior domain: by the identity \eqref{a:eq:third-derivative-identity}, it holds if and only if the third-order derivatives of the Newtonian kernel with pole in $\Om$ have zero integral over $\R^d\setminus\overline\Om$, and for an ellipsoid this expresses the fact that the exterior is a null quadrature domain.  This exterior characterization and its relation to the Schwarz potential are discussed in Section~\ref{a:sec:schwarz-potential}; see Theorem~\ref{a:thm:null-quadrature}.

\begin{remark}[A localized formulation]
The proof in dimensions $d\geq3$ uses only homogeneous degree-$L$ test polynomials about \emph{each} point $x_0\in\Om$. These are available under the cumulative-space invariance hypothesis, since their translations are harmonic polynomials of degree at most $L$. No claim is made here that invariance on the homogeneous shell about one fixed origin suffices.
\end{remark}

\section{The planar case and the boundary formulation}
For completeness, in dimension two, connected smooth boundary implies that $\Om$ is the interior of a Jordan curve. The contraction coefficient in Lemma~\ref{q:lem:contraction} degenerates in dimension two. Instead, the following argument proves invariance rigidity directly.

Write $z=x_1+ix_2$, and let $\mathcal C_q(z)=\pi^{-1}\int_\Om q(w)/(z-w)\,dA(w)$. The logarithmic kernel satisfies $\partial_z N(\chi_\Om q)=-\mathcal C_q/4$ and $\partial_{\bar z}\mathcal C_q=\chi_\Om q$. Applying the potential representation \eqref{q:eq:v} with the logarithmic kernel to $h(z)=\bar z^{k+1}/(k+1)$, for $0\leq k\leq L-1$, gives $v_h=\mathcal C_{\bar w^k}/2$. Thus invariance implies
\[
\mathcal C_{\bar w^k}(z)=\frac{\bar z^{k+1}}{k+1}+P_k(z),\qquad
\deg P_k\leq L,\quad z\in\Om,
\]
where $P_k$ is a holomorphic polynomial. The transforms are continuous across $\Gamma$, holomorphic outside $\overline\Om$ and vanish at infinity. Let the normalized exterior conformal map be
\[
\Psi(\zeta)=\gamma\zeta+a_0+\sum_{j\geq1}a_j\zeta^{-j},\qquad \gamma>0.
\]
Composing the exterior Cauchy transform with $\Psi$ gives a function
holomorphic for $|\zeta|>1$ and vanishing at infinity. Its boundary
values $\overline{\Psi}^{\,k+1}/(k+1)+P_k(\Psi)$ therefore have no
positive Fourier modes. Observe that $\Psi$ itself has highest positive
power $\zeta^1$, so that $P_k(\Psi)$ can have no power higher than
$\zeta^L$. Taking $k=0$ first, we conclude that $a_j=0$ for $j>L$.

If all the $a_j$, $j\ge1$, vanish, the domain is a disk. Otherwise let
$r$ be the largest index with $a_r\ne0$. We now use the other extreme
value $k=L-1$. The coefficient of $\zeta^{rL}$ in
$\overline{\Psi}^{\,L}/L$ is $\overline{a_r}^{\,L}/L\ne0$. To cancel
this term we must have $rL\le L$, and hence $r=1$. Thus
$\Psi(\zeta)=\gamma\zeta+a_0+a_1\zeta^{-1}$, which parametrizes an
ellipse since $|a_1|<\gamma$ by univalence and nondegeneracy.

Conversely, for such a map the highest possible positive power in
$\overline\Psi^{\,k+1}/(k+1)$ is $\zeta^{k+1}$. As $\Psi^j$ has leading
term $\gamma^j\zeta^j$, we can cancel the nonnegative powers successively,
beginning with the highest one, by adding $P_k(\Psi)$ with
$\deg P_k\le k+1$. The resulting exterior holomorphic function vanishes
at infinity and agrees with $\bar z^{k+1}/(k+1)+P_k(z)$ on the boundary.
The two functions together solve
$\partial_{\bar z}f=\chi_\Om\bar z^k$ in distributions, since their
traces agree. Uniqueness by Liouville's theorem identifies $f$ with the
Cauchy transform. We obtain invariance by using the gradients of $z^j$
and $\bar z^j$, $1\le j\le L$, which span the complexified space.

Finally, a quadratic logarithmic potential gives invariance of $\FF_1$
by $\Gamma_\Om e=-\nabla^2U_\Om e$. Applying the argument just given
with $L=1$ completes the equivalences in Theorem~\ref{thm:single-level}.

\begin{corollary}[Boundary polynomial invariance]\label{q:cor:boundary}
For every $d\geq2$ and any fixed $L\geq1$, under the standing smoothness and connectedness assumptions, define
\[
\mathcal N_L(\Gamma)=\{\partial_\nu h|_\Gamma:\Delta h=0,\ \deg h\leq L\}.
\]
Then $\mathcal K_\Gamma^*\mathcal N_L\subseteq\mathcal N_L$ if and only if $\Om$ is an ellipsoid.
\end{corollary}
\begin{proof}
Use the positive fundamental solution and the sign convention of Chapter~\ref{ch:bergman}, so that the interior jump relation is $\partial_\nu^- S_\Gamma=\tfrac12 I-\mathcal K_\Gamma^*=:A_\Gamma$. For harmonic $h$, $\Gamma_\Om\nabla h=\nabla S_\Gamma[\partial_\nu h]$; this also holds in dimension two with mean-zero densities. If $\mathcal N_L$ is invariant under $\mathcal K_\Gamma^*$, then $A_\Gamma\partial_\nu h$ is the normal derivative of a harmonic polynomial of degree at most $L$. Neumann uniqueness gives that $S_\Gamma[\partial_\nu h]$ is that polynomial plus a constant inside $\Om$. Conversely, if $\FF_L$ is invariant, the same single-layer potential is a harmonic polynomial of degree at most $L$, so its interior normal derivative belongs to $\mathcal N_L$. The jump relation proves the converse implication between the two invariance conditions. Apply Theorem~\ref{q:thm:main} or the planar result above.
\end{proof}

\section{Invariance residuals and interior estimates}
\topicmark{residual-polynomial-invariance}
Let $P_L$ be the energy-orthogonal projection onto $\FF_L$, and define
\begin{equation}\label{eq:rigidity-residual}
 X_L=(I-P_L)B_\Om P_L,\qquad
 \mathcal R_L=X_L^*X_L=P_LB_\Om(I-P_L)B_\Om P_L.
\end{equation}
These are finite-rank operators even in dimensions where $B_\Om$ itself is
not Hilbert--Schmidt.

\begin{corollary}[Characterization of ellipsoids by invariance residuals]\label{cor:residual-rigidity}
For each fixed $L\ge1$, the conditions $X_L=0$, $\mathcal R_L=0$, and
$\Om$ being an ellipsoid are equivalent.
\end{corollary}
\begin{proof}
The identity $\langle\mathcal R_Lf,f\rangle=\|X_Lf\|^2$ makes the first
two conditions equivalent.  Their common content is invariance of $\FF_L$
under $B_\Om$.  Apply Theorem~\ref{thm:single-level}.
\end{proof}

The local identity also has a quantitative version.  It measures a potential
defect on an interior set; a distance-to-ellipsoids estimate would require a
further geometric argument.

\begin{proposition}[Interior estimates for the Newtonian potential]\label{prop:interior-defect}
Let $d\ge3$, $L\ge1$, and
$\Om_\delta=\{x\in\Om:\operatorname{dist}(x,\partial\Om)>\delta\}$.
There is $C(d,L)$ such that
\begin{equation}\label{eq:interior-defect}
 \sup_{\Om_\delta}|\nabla^3U_\Om|
 \le C(d,L)|\Om|^{1/2}\operatorname{diam}(\Om)^{L-1}
           \delta^{-L-d/2}\|X_L\|.
\end{equation}
The norm on the right is the operator norm in the Bergman space of harmonic gradients.
\end{proposition}
\begin{proof}
Fix $x_0\in\Om_\delta$ and use the translated test polynomials
$h_{I,p}^{x_0}$ in Lemma~\ref{q:lem:local} when $L\ge2$.
Their gradients satisfy
\[
 \|\nabla h_{I,p}^{x_0}\|_{L^2(\Om)}
 \le C(d,L)|\Om|^{1/2}\operatorname{diam}(\Om)^{L-1}.
\]
The residual field
$r_h=(I-P_L)\Gamma_\Om\nabla h=-\tfrac12X_L\nabla h$
has harmonic coefficients.  Every derivative of order $L$ annihilates the
polynomial field $P_L\Gamma_\Om\nabla h$.  The derivatives of order $L+1$
of $v_h$ in \eqref{q:eq:mainidentity} can therefore be written as derivatives
of order $L$ of components of $r_h$.  Interior estimates for harmonic
functions on $B(x_0,\delta)$ give
\[
 |\nabla^L r_h(x_0)|
 \le C(d,L)\delta^{-L-d/2}\|r_h\|_{L^2(\Om)}.
\]
These estimates follow, for example, by differentiating the mean-value
formula with a smooth radial averaging kernel supported in that ball and
applying Cauchy--Schwarz. To combine them we use
$\|r_h\|_2\le\frac12\|X_L\|\|\nabla h\|_2$ for each test polynomial.
Substitution in \eqref{q:eq:mainidentity} and division by $C_{d,L}>0$
give the asserted bound, since the number of index tuples depends
only on $d$ and $L$.
For $L=1$, apply the first derivative estimate to
$(I-P_1)\Gamma_\Om e$ and use
$\Gamma_\Om e=-\nabla^2U_\Om e$.  This gives the same bound.
\end{proof}

The degree is fixed in this statement.  By polynomial density
(Theorem~\ref{a:thm:density}), $\|X_L\|\to0$ as $L\to\infty$ on every
smooth domain with connected boundary; the corresponding
Schatten convergence is proved in Chapter~\ref{ch:approximation}.
That approximation fact does not by itself imply that the domain approaches
an ellipsoid.

\section{Applications to the Ky Fan inequalities}
With the dimensions $N_{d,L}$ and $b_{d,L}$ of Chapter~\ref{ch:fischer}, put
$B_{d,L}=N_{d,L}/2-b_{d,L}$.  The Clifford trace estimate in
Chapter~\ref{ch:kyfan} will give
\[
 F_{d,L}(\Om)\ge
 \operatorname{Tr}(P_LK_\Om|_{\FF_L})
 =\frac{N_{d,L}}2-\operatorname{Tr}(P_L\Gamma_\Om|_{\FF_L})
 \ge B_{d,L},
\]
where $F_{d,L}$ denotes the sum of the first $N_{d,L}$ entries of
the decreasing list of positive reduced NP eigenvalues. As in
Chapter~\ref{ch:spectral}, we enter zero whenever the index exceeds
the number of positive eigenvalues. If the two ends of the displayed
inequality agree, the middle trace attains the Ky Fan bound.
Theorem~\ref{thm:kyfan-compact} then gives invariance of $\FF_L$,
and Theorem~\ref{thm:single-level} gives an ellipsoid. Conversely,
on an ellipsoid the eigenvalues on $\FF_L$ must still be compared
with those on its orthogonal complement to decide whether the
prescribed sum is attained.

% ============================================================================
% Chapter 6
% ============================================================================
\chapter{Polynomial Dirichlet Problems and Multivariate Recurrence Relations}\label{ch:dirichlet}\topicmark{dirichlet-problem-polynomial-data}\topicmark{block-jacobi-tuple}\label{a:sec:finite-term}
\chaptermark{Polynomial Dirichlet Problems and Recurrences}

The polynomial filtration by degree has a second interpretation which is independent of finite-rank approximation.  In the plane, multiplication by the complex coordinate preserves analytic polynomials, and the matrix of the Bergman shift with respect to orthogonal polynomials is Hessenberg.  For bounded simply connected domains with analytic polynomials
dense in the Bergman space, Putinar and Stylianopoulos showed that
row-finiteness of this matrix is equivalent to polynomial solvability of the Dirichlet problem, while a three-term recurrence already forces the domain to be an ellipse \cite{a:PutinarStylianopoulos}.  Render emphasized that the Dirichlet side of this statement has a natural higher-dimensional language through Fischer operators and the Khavinson--Shapiro property \cite{a:RenderFischer,a:RenderSurvey}.

There is no analog of the scalar holomorphic multiplication in dimensions $d\ge3$.  The replacement is elementary: keep all coordinate multipliers simultaneously, but let the Dirichlet problem restore harmonicity.  This produces a block rather than scalar recurrence.  The main result of this chapter is that the block three-term recurrence already characterizes ellipsoids in every dimension.

To see why the Dirichlet problem enters here, let $h$ be a harmonic
polynomial. Multiplication by $x_j$ gives
$\Delta(x_jh)=2\partial_jh$, which need not vanish. We therefore
take the boundary values of $x_jh$ and solve the Dirichlet problem
with these values. We ask first whether the solution is a polynomial
and, if so, whether its degree is at most $\deg h+1$. We shall also
consider what happens if we replace $1$ in this bound by a fixed
integer $r\ge1$ (Proposition~\ref{a:prop:wider-bandwidth}).

The general theory of orthogonal polynomials in several real variables, for which we refer throughout to the monograph of Dunkl and Xu \cite{a:DunklXu2014}, supplies the template.  Let $\mathcal L$ be a positive definite moment functional on the full polynomial ring $\Pi^d=\mathbb R[x_1,\ldots,x_d]$, and arrange the orthonormal polynomials of exact degree $n$ in a column vector $\mathbb P_n$ of length $r_n^d=\binom{n+d-1}{n}$.  Multiplication by each coordinate then satisfies the three-term relation in vector--matrix form
\begin{equation}\label{a:eq:DX-three-term}
x_i\mathbb P_n=A_{n,i}\mathbb P_{n+1}+B_{n,i}\mathbb P_n+A_{n-1,i}^{\mathsf T}\mathbb P_{n-1},
\qquad 1\le i\le d,
\end{equation}
with $B_{n,i}$ symmetric \cite[Theorem~3.3.2]{a:DunklXu2014}.  The coefficient matrices satisfy rank conditions \cite[Theorem~3.3.4]{a:DunklXu2014} and commutativity conditions \cite[Theorem~3.4.1]{a:DunklXu2014}; conversely, by the multivariate form of Favard's theorem, these properties characterize orthogonality \cite[Theorems~3.3.7 and~3.3.8]{a:DunklXu2014}, and the associated block Jacobi matrices form a commuting family of selfadjoint operators whose joint spectral measure represents $\mathcal L$ \cite[Section~3.4]{a:DunklXu2014}.  In that setting the three-term relation is automatic, because the filtration of $\Pi^d$ by degree is multiplicative: $x_i\Pi^d_n\subset\Pi^d_{n+1}$.

Our setting differs in two respects.  First, the measure is carried by the hypersurface $\partial\Om$, so the functional $p\mapsto\int p\,d\mu$ may be degenerate on $\Pi^d$.  Second, and more importantly, the filtration is by traces of \emph{harmonic} polynomials, and the blocks have the dimension of the spherical harmonics of each degree, not $r_n^d$.  For this filtration the inclusion $x_j\mathcal T_m\subset\mathcal T_{m+1}$ is no longer automatic.  It is a geometric condition on $\Om$, and the main result of this chapter identifies it: the harmonic trace filtration has the one-step coordinate property exactly on ellipsoids, where \eqref{a:eq:DX-three-term} is recovered modulo the quadratic equation of the boundary (Remark~\ref{a:rem:DX-comparison}).

\section{Harmonic polynomial traces and commuting block Jacobi operators}

Assume throughout this section that $\Om\subset\mathbb R^d$ is a bounded connected domain, regular for the Dirichlet problem, with compact boundary.  Write
\[
\mathfrak h_{\le m}
 =\{h\in\mathbb R[x_1,\ldots,x_d]:\Delta h=0,\ \deg h\le m\},
\qquad
\mathcal T_m=\{h|_{\partial\Om}:h\in\mathfrak h_{\le m}\}.
\]
Dirichlet uniqueness makes the restriction map $\mathfrak h_{\le m}\to\mathcal T_m$ injective.  Let
\[
\mathcal T_{\mathrm{alg}}=\bigcup_{m\ge0}\mathcal T_m.
\]
Choose a finite positive Borel measure $\mu$ with full support on
$\partial\Om$. Thus every nonempty relatively open subset of the
boundary has positive measure. In particular, if a real polynomial
$p$ satisfies $\int p^2\,d\mu=0$, continuity implies that $p$
vanishes everywhere on $\partial\Om$. We may therefore form the
orthogonal polynomial subspaces of each degree
\[
\mathcal E_m=\mathcal T_m\ominus\mathcal T_{m-1},
\qquad \mathcal T_{-1}=\{0\}.
\]
Thus $\mathcal T_m=\mathcal E_0\oplus\cdots\oplus\mathcal E_m$.  The block dimension is the usual dimension of homogeneous harmonic polynomials,
\[
\dim\mathcal E_m
 =\binom{d+m-1}{d-1}-\binom{d+m-3}{d-1}
\]
with the second binomial interpreted as zero for $m<2$.

Let $M_j$ be multiplication by the real coordinate $x_j$ on $L^2(\partial\Om,\mu)$.  Each $M_j$ is bounded and selfadjoint, and the tuple $(M_1,\ldots,M_d)$ is commuting.  The question is whether it leaves invariant the algebraic harmonic trace space $\mathcal T_{\mathrm{alg}}$.  This is the higher-dimensional substitute for asking whether the planar Bergman shift has finite rows.

\begin{definition}[Algebraic finite-term property]
We say that $\Om$ has the harmonic finite-term property if
\begin{equation}\label{a:eq:FT-harmonic}
M_j\mathcal T_{\mathrm{alg}}\subset\mathcal T_{\mathrm{alg}},
\qquad j=1,\ldots,d.
\end{equation}
Once the actual inclusions \eqref{a:eq:FT-harmonic} hold, orthonormal bases in
the blocks $\mathcal E_m$ give coordinate matrices with finitely many nonzero
blocks in every column.  Selfadjointness then gives row-finiteness.
Conversely, a matrix criterion implies \eqref{a:eq:FT-harmonic} only when
there is no component orthogonal to the closure of $\mathcal T_{\mathrm{alg}}$.
We use the actual multiplication inclusions as the definition, so no density
assumption is hidden in it.
\end{definition}

For example, starting with the trace of $x_1$ we obtain the boundary
function $x_1^2$ by applying $M_1$. The condition requires a harmonic
polynomial having these boundary values. At this stage no upper bound
has been imposed on its degree.

The definition is independent of the auxiliary measure $\mu$: only the matrix expression uses orthogonality; condition \eqref{a:eq:FT-harmonic} is purely algebraic.

Let $\mathcal D_\Om f$ denote the harmonic extension of the boundary data $f$.  For polynomial data the following property is the classical Khavinson--Shapiro property \cite{a:KhavinsonShapiroDirichlet}:\topicmark{khavinson-shapiro-conjecture}
\begin{equation}\tag{KS}\label{a:eq:KS}
\mathcal D_\Om(p|_{\partial\Om})\text{ is a harmonic polynomial for every polynomial }p.
\end{equation}

\begin{proposition}[Finite terms are exactly polynomial Dirichlet solvability]\label{a:prop:FT-KS}
The harmonic finite-term property \eqref{a:eq:FT-harmonic} is equivalent to \eqref{a:eq:KS}.
\end{proposition}

\begin{proof}
If \eqref{a:eq:KS} holds and $h$ is a harmonic polynomial, then the boundary polynomial $x_jh$ has a harmonic polynomial extension.  Hence $M_j(h|_{\partial\Om})\in\mathcal T_{\mathrm{alg}}$.

Conversely, assume \eqref{a:eq:FT-harmonic}.  Start from the constant function $1\in\mathcal T_0$.  For a monomial $x_{i_1}\cdots x_{i_m}$, repeated application of the coordinate multipliers gives
\[
M_{i_m}\cdots M_{i_1}1
 =x_{i_1}\cdots x_{i_m}|_{\partial\Om}\in\mathcal T_{\mathrm{alg}}.
\]
At each multiplication we use only the boundary values of the preceding
harmonic polynomial. Thus we may repeat the operation even though its
ordinary product with the next coordinate need not be harmonic. We have
proved that every monomial is the trace of a harmonic polynomial. The
same follows for every polynomial by linearity, and uniqueness of the
Dirichlet solution proves \eqref{a:eq:KS}.
\end{proof}

This is the direct multivariable analogue of the finite-row theorem in the planar Bergman setting \cite{a:PutinarStylianopoulos}.  It also shows why the unrestricted finite-term problem in higher dimensions meets the full Khavinson--Shapiro conjecture rather than a merely technical question about bases.

\section{Degree preservation and the block three-term relation}

Ellipsoids have a stronger property. Polynomial data of degree at most $m$ possess harmonic polynomial extensions of degree at most $m$. In three dimensions this forward property is explicitly treated by Hobson \cite[Chapter~XI, \S289, pp.~490--492]{h:Hobson1931}; the elementary Fischer-operator proof below works in every dimension (see also \cite{a:RenderSurvey}). We distinguish the classical forward result from the inverse assertion of this memoir.

\smallskip\noindent\emph{B\^ocher's ellipsoidal harmonics and a finite-dimensional reconstruction.}
For a triaxial ellipsoid in $\R^3$, B\^ocher \cite[Part~III, Chapter~III, \S3, pp.~210--218]{h:Bocher1894} treats the eight parity families of Lam\'e functions. On p.~214 the polynomial factor has degree $m+n$; on pp.~217--218 the order is $N=2(m+n)+\epsilon_3+\epsilon_4+\epsilon_5$, where $\epsilon_j\in\{0,1\}$, and the count at order $N$ is $2N+1$. These are classical ingredients. His weighted orthogonality is discussed on pp.~155--157 and applied on p.~211. The following finite-dimensional argument uses this classical construction.

Write $E=\{\sum_{i=1}^3 x_i^2/a_i^2<1\}$ with distinct positive semiaxes. The separated interior Lam\'e products, expressed in Cartesian coordinates, give harmonic polynomials $H_{N,k}$ of degree $N$, $1\le k\le 2N+1$. Their boundary traces are independent by the classical weighted orthogonality. To identify the weight and its relation to the field metric, put
\[
 h_E(x)=x\cdot\nu(x)=\left(\sum_{i=1}^3 x_i^2/a_i^4\right)^{-1/2},\qquad x\in\partial E.
\]
In a confocal parameter $s$ determined locally at the boundary by $\sum_i x_i^2/(a_i^2+s)=1$, implicit differentiation gives $\partial_\nu s=2h_E$. The other confocal coordinates are constant along its normal direction. Hence separation of the radial factor gives $\partial_\nu H_\beta=c_\beta h_E H_\beta$ on the boundary, with $c_\beta$ a real mode-dependent constant; the identity extends across coordinate singularities by continuity. This is the modern geometric expression of the normal scale factor in B\^ocher \cite[p.~233]{h:Bocher1894}. The classical weighted boundary pairing, up to an overall constant, is $\int_{\partial E}h_E fg\,dS$. Hobson \cite[Chapter~XI, \S286, pp.~481--483]{h:Hobson1931} explicitly uses the perpendicular distance from the center to the tangent plane as the weight. Under $x=A_0\omega$, $A_0=\operatorname{diag}(a_1,a_2,a_3)$, $\omega\in\mathbb S^2$, the normal is $A_0^{-T}\omega/|A_0^{-T}\omega|$ and the surface Jacobian is $\det(A_0)|A_0^{-T}\omega|$. Thus, as in Hobson's p.~482,
\[
 h_E(A_0\omega)\,dS(A_0\omega)=a_1a_2a_3\,d\omega.
\]
His corresponding spherical harmonics also explain orthogonality across different degrees. Green's formula now gives
\begin{equation}\label{hist:eq:bocher-gradient}
 \int_E\nabla H_\alpha\cdot\nabla H_\beta\,dx
 =c_\beta\int_{\partial E} h_E H_\alpha H_\beta\,dS.
\end{equation}
Thus the separated orthogonal modes yield an orthogonal system of harmonic gradients after the constant mode is removed. In particular $c_\beta>0$ for a nonconstant mode by the energy identity. The weighted boundary metric is not ordinary surface measure, and the gradient metric is neither the scalar volume Bergman metric nor the Fischer metric.

For completeness, let $\mathcal P_{\le M}$ denote the Cartesian polynomials of degree at most $M$ and set $\mathcal P_{\le M-2}=\{0\}$ for $M<2$. Since $q=\sum_i x_i^2/a_i^2-1$ vanishes on $\partial E$, multiplication by $q$ embeds $\mathcal P_{\le M-2}$ in the kernel of the trace map on $\mathcal P_{\le M}$. Thus
\[
 \dim(\mathcal P_{\le M}|_{\partial E})
 \le \binom{M+3}{3}-\binom{M+1}{3}=(M+1)^2,
\]
where a binomial with top index below $3$ is zero. On the other hand, the independent Lam\'e traces of orders $0,\ldots,M$ already number
\[
 \sum_{N=0}^M(2N+1)=(M+1)^2.
\]
They consequently span the full polynomial trace space through degree $M$. Every polynomial boundary datum through degree $M$ is the trace of a harmonic polynomial of degree at most $M$, and uniqueness of the Dirichlet problem identifies the extension. Its nonconstant gradients span $\FF_M$ and are orthogonal by \eqref{hist:eq:bocher-gradient}. This argument does not require convergence of an infinite Lam\'e expansion; B\^ocher himself discusses the analytical qualifications of such expansions on pp.~157--159 and the conditional higher-dimensional program on pp.~251--252. The independent Fischer proof below covers repeated semiaxes and all dimensions $d\ge2$. Neither the finite reconstruction nor its classical ingredients proves inverse rigidity on an unknown domain.

\smallskip\noindent\emph{Hobson's explicit polynomial Dirichlet expansion.}\topicmark{ellipsoidal-harmonics-hobson}
Unlike the preceding reconstruction from B\^ocher, Hobson's \S289 expressly treats a homogeneous polynomial datum $f$ of degree $p$. The Cartesian polynomial realizations are given in \S\S282--283, pp.~476--478; the decomposition into homogeneous harmonic terms of degrees $n,n-2,\ldots$ is described in \S286. Explicit examples in degrees zero through three appear in \S275, pp.~464--467. On pp.~491--492 he shows that the coefficients in the expansion vanish for $n>p$ or $p-n$ odd. In modern notation, using the above orthogonal modes, the interior solution is therefore
\[
 u_f=\sum_{\substack{0\le n\le p\\ n\equiv p\ (\mathrm{mod}\ 2)}}\ \sum_{k=1}^{2n+1}
 \frac{\int_{\partial E} h_E f H_{n,k}\,dS}
      {\int_{\partial E} h_E H_{n,k}^2\,dS}\,H_{n,k}.
\]
Indeed the affine pullback of $f$ to the unit sphere has a finite spherical harmonic decomposition of these degrees; the pullbacks of the Lam\'e traces at each degree form a basis of the corresponding spherical harmonic space by \S286. Thus the finite expansion has the prescribed trace and, by harmonicity and uniqueness, is the Dirichlet solution. In particular $\deg u_f\le p$; linearity treats a general polynomial by its homogeneous components. This provides a direct classical precedent for degree preservation, in addition to the dimension argument above. Hobson's qualifications about convergence of general infinite expansions on pp.~490--491 are not needed for this finite polynomial argument. The operator filtration theorem, its general-dimensional formulation, and its inverse implication remain separate.

Call this the degree-preserving property:
\begin{equation}\tag{DP}\label{a:eq:DP}
\deg p\le m
\quad\Longrightarrow\quad
\mathcal D_\Om(p|_{\partial\Om})\in\mathfrak h_{\le m}.
\end{equation}

\begin{theorem}[Block three-term criterion]\label{a:thm:block-three-term}
The following are equivalent.
\begin{enumerate}[label=(\roman*)]
\item $\Om$ has the degree-preserving property \eqref{a:eq:DP}.
\item For every $m\ge0$ and $j=1,\ldots,d$,
\begin{equation}\label{a:eq:one-step}
M_j\mathcal T_m\subset\mathcal T_{m+1}.
\end{equation}
\item For every full-support measure $\mu$ as above (equivalently, for one such measure), every $m\ge0$, and every $j$,
\begin{equation}\label{a:eq:block-three}
M_j\mathcal E_m
 \subset
\mathcal E_{m-1}\oplus\mathcal E_m\oplus\mathcal E_{m+1},
\end{equation}
where $\mathcal E_{-1}=\{0\}$.
\end{enumerate}
In an orthonormal column block $\mathbf p_m$ spanning $\mathcal E_m$, condition \eqref{a:eq:block-three} takes the matrix-valued Jacobi form
\begin{equation}\label{a:eq:block-jacobi}
x_j\mathbf p_m
 =A_{j,m}\mathbf p_{m+1}+B_{j,m}\mathbf p_m+A_{j,m-1}^*\mathbf p_{m-1},
\qquad B_{j,m}=B_{j,m}^*.
\end{equation}
\end{theorem}

\begin{proof}
If \eqref{a:eq:DP} holds and $h\in\mathfrak h_{\le m}$, the polynomial $x_jh$ has degree at most $m+1$, so its harmonic extension has degree at most $m+1$.  Since the extension has boundary trace $x_jh$, this is exactly \eqref{a:eq:one-step}.

Conversely, assume \eqref{a:eq:one-step}.  Starting from $1$, iterate the coordinate multipliers as in the proof of Proposition~\ref{a:prop:FT-KS}.  After $m$ multiplications the result lies in $\mathcal T_m$.  Therefore every monomial of degree $m$ has a harmonic extension of degree at most $m$, and linearity gives \eqref{a:eq:DP}.

We now explain why \eqref{a:eq:one-step} gives exactly three possible
degrees in the decomposition \eqref{a:eq:block-three}. The upper bound $m+1$ follows
at once from that condition. To exclude degrees below $m-1$, we use
selfadjointness. For $m\ge2$ take $f\in\mathcal E_m$ and
$g\in\mathcal T_{m-2}$. Then
\[
(M_jf,g)=(f,M_jg)=0,
\]
because $M_jg\in\mathcal T_{m-1}$ and $f\perp\mathcal T_{m-1}$.
The orthogonal complement of $\mathcal T_{m-2}$ in $\mathcal T_{m+1}$
is precisely the sum of the three spaces with indices $m-1,m,m+1$.
For $m=0,1$ the upper bound already suffices.

Conversely, decompose an arbitrary element of $\mathcal T_m$ into its
orthogonal components of degrees $0,\ldots,m$. Applying
\eqref{a:eq:block-three} to each component gives \eqref{a:eq:one-step}.
It suffices to do this for one of the measures in the statement. Indeed,
if two continuous traces agree almost everywhere for a measure of full
support, they agree at every boundary point. Finally, in an orthonormal
basis the two off-diagonal blocks of a selfadjoint operator are adjoints
of one another. This gives \eqref{a:eq:block-jacobi}.
\end{proof}

Thus the ordinary scalar three-term relation is replaced by a commuting \emph{block Jacobi tuple}.  No preferred coordinate is involved: an orthogonal change of variables rotates the tuple $(M_1,\ldots,M_d)$ and the Clifford packaging below makes this covariance explicit.

\begin{remark}[Comparison with the general theory]\label{a:rem:DX-comparison}
Assume \eqref{a:eq:DP}, and write $\mathcal P_{\le m}$ for the real polynomials of degree at most $m$.
\begin{enumerate}[label=(\alph*)]
\item \emph{Quotient ring.}  Degree preservation gives $\mathcal T_m=\mathcal P_{\le m}|_{\partial\Om}$ for every $m$.  Hence $\mathcal E_m$ is the space of orthogonal polynomials of exact degree $m$ for $\mu$ in the quotient ring $\Pi^d/I(\partial\Om)$, where $I(\partial\Om)$ is the ideal of polynomials vanishing on the boundary, and \eqref{a:eq:block-jacobi} is the relation \eqref{a:eq:DX-three-term} read modulo this ideal.  The proof of \cite[Theorem~3.3.1]{a:DunklXu2014} applies verbatim, since it uses only that the filtration is multiplicative and that the Gram matrices of the blocks are invertible.
\item \emph{Commutativity conditions.}  Because $M_iM_j=M_jM_i$, comparison of the blocks of $M_iM_j$ and $M_jM_i$ gives, for $i\ne j$ and $m\ge0$,
\begin{align*}
A_{i,m}A_{j,m+1}&=A_{j,m}A_{i,m+1},\\
A_{i,m}B_{j,m+1}+B_{i,m}A_{j,m}&=A_{j,m}B_{i,m+1}+B_{j,m}A_{i,m},\\
A_{i,m-1}^*A_{j,m-1}+B_{i,m}B_{j,m}+A_{i,m}A_{j,m}^*
 &=A_{j,m-1}^*A_{i,m-1}+B_{j,m}B_{i,m}+A_{j,m}A_{i,m}^*,
\end{align*}
with $A_{i,-1}=0$.  These are the conditions (3.4.2) of \cite[Theorem~3.4.1]{a:DunklXu2014}.
\item \emph{Joint rank condition.}  Since $\mathcal P_{\le m+1}=\mathcal P_{\le m}+\sum_jx_j\mathcal P_{\le m}$, one has $\mathcal T_{m+1}=\mathcal T_m+\sum_jM_j\mathcal T_m$.  As $M_j\mathcal T_{m-1}\subset\mathcal T_m$, projecting onto $\mathcal E_{m+1}$ shows that the ranges of the operators $P_{\mathcal E_{m+1}}M_j|_{\mathcal E_m}$, $1\le j\le d$, span $\mathcal E_{m+1}$.  Equivalently, the joint matrix obtained by stacking $A_{1,m},\ldots,A_{d,m}$ has rank $\dim\mathcal E_{m+1}$, which is the analogue of the joint rank condition of \cite[Theorem~3.3.4]{a:DunklXu2014} with $r^d_{m+1}$ replaced by the dimension of the harmonic block.
\item \emph{The classical model.}  For the unit sphere with surface measure, $\mathcal E_m$ is the space of spherical harmonics of degree $m$, and \eqref{a:eq:block-jacobi} is the classical recurrence for spherical harmonics; see \cite[Chapter~4]{a:DunklXu2014}.  By the identity $h_E\,dS=a_1a_2a_3\,d\omega$ recalled above for $d=3$, the ellipsoid with the weight $h_E$ is its affine image.  For any other full-support measure on an ellipsoid the blocks $\mathcal E_m$ change, but the three-block structure does not.
\end{enumerate}
Without \eqref{a:eq:DP}, the identification in (a) fails for some degree, and the three-block formulas in (b)--(c) need not apply. The underlying multiplication operators still commute; the issue is their action on the harmonic trace filtration. A wider finite bandwidth is not ruled out by this argument; it is discussed in Proposition~\ref{a:prop:wider-bandwidth}.
\end{remark}

\section{Characterization of ellipsoids by three-term recurrence relations}
\sectionmark{Ellipsoids and three-term recurrences}

The preceding criterion gives an elementary rigidity theorem under explicit degree control.  It does not require a classification under the unrestricted property (KS).

\begin{theorem}[Three-block rigidity]\label{a:thm:three-block-rigidity}
Assume in addition that $\partial\Om$ is a connected $C^1$ hypersurface.  Then the following are equivalent:
\begin{enumerate}[label=(\roman*)]
\item $\Om$ is an ellipsoid;
\item $\Om$ has the degree-preserving property \eqref{a:eq:DP};
\item the orthogonal harmonic polynomial blocks satisfy the coordinate three-term relations \eqref{a:eq:block-three}, equivalently \eqref{a:eq:block-jacobi}.
\end{enumerate}
\end{theorem}

\begin{proof}
Suppose first that $E$ is an ellipsoid.  After translation write
\[
E=\{x:\psi_E(x)>0\},
\qquad
\psi_E(x)=1-x^TAx,
\qquad A=A^T>0.
\]
For $m\le1$ the assertion is immediate.  For fixed $m\ge2$, consider the Fischer operator
\[
F_E:q\longmapsto\Delta(\psi_Eq)
\]
on polynomials of degree at most $m-2$.  It maps this finite-dimensional space into itself.  If $F_Eq=0$, then $\psi_Eq$ is harmonic in $E$ and vanishes on $\partial E$; the maximum principle gives $\psi_Eq=0$ in $E$, hence $q=0$.  Therefore $F_E$ is bijective.  Given a polynomial $p$ of degree at most $m$, choose $q$ with
\[
F_Eq=\Delta p.
\]
Then
\[
h=p-\psi_Eq
\]
is harmonic, has degree at most $m$, and agrees with $p$ on $\partial E$.  Thus \eqref{a:eq:DP} holds.  The equivalence with the three-block relation follows from Theorem~\ref{a:thm:block-three-term}.

Conversely, assume \eqref{a:eq:DP}.  Apply it to $p(x)=\abs{x}^2$.  There is a harmonic polynomial $u$ of degree at most two with
\[
u=\abs{x}^2\quad\hbox{on }\partial\Om.
\]
Hence
\[
\psi(x)=\abs{x}^2-u(x)
\]
is a nonzero quadratic polynomial, $\Delta\psi=2d$, and
\[
\partial\Om\subset\{\psi=0\}.
\]
The maximum principle gives $\psi<0$ in $\Om$.  Since
$\partial\Om\subset\{\psi=0\}$, the domain is both open and closed in the
connected component of $\{\psi<0\}$ containing it, and hence is that component.
Write $\psi(x)=x^{\mathsf T}Ax+b\cdot x+c$ with $A=A^{\mathsf T}$.
If a nonzero $v$ satisfied $v^{\mathsf T}Av\le0$, start at any $x_0\in\Om$
and choose the sign of $v$ so that $(2Ax_0+b)\cdot v\le0$.
For this choice we have for every $t\ge0$
\[
 \psi(x_0+tv)=\psi(x_0)+t(2Ax_0+b)\cdot v+t^2v^{\mathsf T}Av
 \le\psi(x_0)<0.
\]
The entire ray is connected and contains $x_0$. Hence it lies in the
component just identified with $\Om$, contradicting boundedness.
Thus $A$ is positive definite.
Completing the square shows that $\{\psi<0\}$ is an ellipsoid, and it equals
$\Om$.
\end{proof}

Observe that in the converse we used only the boundary datum $|x|^2$.
The three-term relation guarantees that its harmonic extension has
degree at most two. If we knew only that this extension were a
polynomial, we could no longer conclude that $\psi$ is quadratic.
This is where the degree restriction enters the proof, as it does in
the planar Bergman setting \cite{a:PutinarStylianopoulos}.

\section{Fischer operators and the hierarchy of finite-term hypotheses}

The distinction between algebraic finiteness and controlled bandwidth is useful.  Proposition~\ref{a:prop:FT-KS} identifies mere algebraic closure of the coordinate tuple with property \eqref{a:eq:KS}.  In arbitrary dimension the conjecture that bounded domains with \eqref{a:eq:KS} are ellipsoids is the Khavinson--Shapiro conjecture.  Render proved, under a natural admissibility condition on the boundary, that \eqref{a:eq:KS} is equivalent to surjectivity of a Fischer operator
\[
F_\psi:q\longmapsto\Delta(\psi q),
\qquad
\partial\Om\subset\{\psi=0\},
\]
for a suitable nonconstant real polynomial $\psi$ \cite{a:RenderFischer}.
Does surjectivity alone imply $\deg\psi\le2$, even if we make no
assumption on the zero set of $\psi$? This is the conjecture of
Chamberland and Siegel \cite{cs:ChamberlandSiegel}. We prove it
for $d=2$ in Theorem~\ref{cs:main}.

Between mere finiteness and the three-block relation lies a useful quantitative regime.  Lundberg--Render proved that a uniform additive degree bound in polynomial Fischer decompositions forces the defining polynomial to have degree at most two in the harmonic case \cite{a:LundbergRender}; Render's survey gives the same argument in the language of degree-preserving decompositions and harmonic divisors \cite{a:RenderSurvey}.  The resulting hierarchy can be read as follows.
\begin{enumerate}
\item Algebraic finite terms are equivalent to polynomial Dirichlet solvability (KS).
\item Uniform additive degree control in the cited Fischer decompositions forces a quadratic defining polynomial.
\item One-step coordinate closure is equivalent to the block three-term relation, to degree preservation, and to the ellipsoid condition.
\end{enumerate}
The third assertion is elementary and requires no classification under the unrestricted property (KS).
A uniform coordinate bandwidth $r>1$ would by iteration give an estimate
of the form $\deg\mathcal D_\Om p\le r\deg p$; it is not the uniform
additive degree bound occurring in the cited Fischer-decomposition theorem.
In Chapter~\ref{ch:planarks} we shall obtain the additive estimate
in the plane from polynomial solvability alone.

The intermediate hypothesis can be analysed further.  For an integer $r\ge1$ consider the coordinate bandwidth condition
\begin{equation}\tag{B$_r$}\label{a:eq:bandwidth-r}
M_j\mathcal T_m\subset\mathcal T_{m+r},\qquad m\ge0,\quad j=1,\ldots,d .
\end{equation}
For $r=1$ this is \eqref{a:eq:one-step}.  As in Theorem~\ref{a:thm:block-three-term}, selfadjointness shows that \eqref{a:eq:bandwidth-r} is equivalent to the block relations $M_j\mathcal E_m\subset\mathcal E_{m-r}\oplus\cdots\oplus\mathcal E_{m+r}$, that is, to coordinate matrices with $2r+1$ block diagonals.

\begin{proposition}[Wider bandwidth]\label{a:prop:wider-bandwidth}
\topicmark{block-jacobi-tuple-wider-bandwidth}
Assume \eqref{a:eq:bandwidth-r} for some $r\ge1$, and let $u_2=\mathcal D_\Om(\abs{x}^2|_{\partial\Om})$.
\begin{enumerate}[label=(\alph*)]
\item Property \eqref{a:eq:KS} holds, $\deg\mathcal D_\Om p\le r\deg p$ for every nonconstant polynomial $p$, and $\deg u_2\le r+1$.  Hence $\partial\Om$ is contained in the zero set of the polynomial $\abs{x}^2-u_2$, of degree at most $r+1$.  If $\partial\Om$ is a connected $C^1$ hypersurface, then $\Om$ is an ellipsoid if and only if $\deg u_2\le2$.
\item Let $d=2$, and let $\Om$ be simply connected with $C^2$ boundary.  Then the Bergman orthogonal polynomials of $\Om$ satisfy an $(r+2)$-term recurrence relation, and $\Om$ is an ellipse.  In particular \eqref{a:eq:bandwidth-r} implies \eqref{a:eq:one-step}.
\end{enumerate}
\end{proposition}

\begin{proof}
(a) Iterating the coordinate multipliers from $1\in\mathcal T_0$, as in the proof of Proposition~\ref{a:prop:FT-KS}, places the trace of every monomial of degree $m$ in $\mathcal T_{rm}$.  This gives \eqref{a:eq:KS} and the degree bound.  Since $x_j\in\mathcal T_1$, each $x_j^2=M_jx_j$ lies in $\mathcal T_{1+r}$, and so does their sum.  The polynomial $\abs{x}^2-u_2$ has Laplacian $2d$, so it is not zero, and it vanishes on $\partial\Om$.  The converse part of the proof of Theorem~\ref{a:thm:three-block-rigidity} uses the hypothesis \eqref{a:eq:DP} only to ensure that $u_2$ is quadratic; this proves the last assertion.

(b) Write $S$ for multiplication by $z$ on $A^2(\Om)$ and
$\Pi_\Om$ for the Bergman projection. By complexifying
\eqref{a:eq:bandwidth-r} we find that $G_n=\mathcal D_\Om(\bar z z^n)$
has degree at most $n+r$. The polynomial $w=\bar z z^n-G_n$
vanishes on $\partial\Om$, so Green's formula gives
\[
 \int_\Om\partial_z w\,\overline f\,dA
  =\frac i2\int_{\partial\Om}w\overline f\,d\overline z=0
\]
for every analytic polynomial $f$. These polynomials are dense in
$A^2(\Om)$. Since $\partial_zG_n$ is analytic, projection gives
$S^*(nz^{n-1})=\Pi_\Om(n\bar z z^{n-1})=\partial_zG_n$.
Thus $S^*$ raises the degree by at most $r$. For the orthonormal
Bergman polynomials $P_k$ this gives
$\ip{zP_n}{P_k}=\ip{P_n}{S^*P_k}=0$ if $k+r<n$.
Consequently $zP_n$ belongs to the span of $P_{\max(0,n-r)},\ldots,
P_{n+1}$. The fixed-width theorem of Khavinson and Stylianopoulos
\cite{a:KhavinsonStylianopoulos2010} now gives the ellipse, hence
\eqref{a:eq:one-step} by Theorem~\ref{a:thm:three-block-rigidity}.
\end{proof}

This proof uses ratio asymptotics of Bergman polynomials
\cite[Chapter~18, Section~3]{a:KhavinsonLundberg2018}.
Chapter~\ref{ch:planarks} begins with invariance of
$\mathcal T_{\rm alg}$ alone.

What remains of the question in higher dimensions? Under our
smooth connected-boundary assumptions, part~(a) shows that a
nonellipsoidal example satisfying \eqref{a:eq:bandwidth-r} would
have to satisfy
\[
                        3\le\deg u_2\le r+1 .
\]
Already for $r=2$ only a cubic is left to consider. Such an
example would satisfy property \eqref{a:eq:KS} and hence disprove
the Khavinson--Shapiro conjecture. We do not know whether one
exists.

\section{Return to the harmonic-gradient and Clifford filtrations}

We have worked on the boundary to retain two properties of multiplication
by the coordinates. The operators commute with one another and each
is selfadjoint. Let us examine what happens if we pass to the gradients
of the corresponding harmonic functions. To match the degree of a
field with that of its potential we put
\[
\mathscr V_m
 =\{\nabla h:h\in\mathfrak h_{\le m+1}\}
 =\FF_{m+1}^{\mathbb R}.
\]
The map $h\mapsto\nabla h$ identifies
$\mathcal T_m/\mathbb R$ algebraically with $\FF_m^{\mathbb R}$.
This is not an identification of the boundary scalar product with the
Dirichlet scalar product.  Furthermore multiplication by $x_j$ does not
descend to the quotient by constants: replacing $h$ by $h+c$ changes the
gradient of its harmonic replacement by $c\,e_j$.
One may choose normalized potentials and define raising maps on gradients,
but those maps need not commute and need not be selfadjoint in the volume
metric.  The literal commuting selfadjoint tuple belongs to the boundary
trace space, with its constants retained.
On an ellipsoid its degree filtration and the reducing filtration for $B_E$
are therefore compatible algebraic structures, not the same orthogonal
operator model.

Clifford analysis provides a corresponding formulation without assuming a commutative algebra of monogenic functions.  With
\[
\cD=\sum_{j=1}^d e_j\partial_j,
\qquad e_je_k+e_ke_j=-2\delta_{jk},
\]
one has
\[
\cD(\nabla h)=-\Delta h=0.
\]
Thus the field blocks are exact monogenic one-fields.  The coordinate tuple can be written covariantly as
\[
\mathbf M=\sum_{j=1}^d e_jM_j,
\]
and the block Jacobi relation becomes
\[
\mathbf M\mathcal E_m
 \subset
\mathrm{Cl}_{0,d}\otimes
 (\mathcal E_{m-1}\oplus\mathcal E_m\oplus\mathcal E_{m+1}).
\]
This Clifford formulation expresses the $d$ scalar coordinate relations without requiring multiplicative closure of monogenic functions. On ellipsoids, the Fischer operator provides the degree-preserving harmonic replacement after multiplication; the first-order Clifford factorization then records its exact monogenic gradient.

We can now state quite precisely the difference between the two
tests. On the boundary we multiply a trace by a coordinate and
allow the degree of its harmonic extension to increase by one.
We impose this requirement at every degree. In the interior we
apply the reflection to a gradient and allow no increase in the
degree of its potential. Here the relation
\[
                         B_E\FF_m\subset\FF_m
\]
holds on an ellipsoid for every $m$, but by
Theorem~\ref{thm:single-level} it suffices to test it at one
positive $m$ to recognize the ellipsoid.

In the plane the two tests bring together Bergman orthogonal
polynomials and the Friedrichs--Schiffer operator. In higher
dimensions the common object is again the increasing family of
harmonic polynomials, now viewed either through boundary
restriction or through differentiation.

\section{The Schwarz potential and the exterior of an ellipsoid}\label{a:sec:schwarz-potential}
\topicmark{schwarz-potential}\topicmark{null-quadrature-domain}

The torsion function arises from the \emph{Dirichlet} problem with the single datum $\abs{x}^2$.  The \emph{Cauchy} problem with the same datum leads to the Schwarz potential, introduced by Khavinson and Shapiro as the higher-dimensional replacement of the Schwarz function of a plane curve \cite{a:KhavinsonShapiro1989}, \cite[Sections~1.5, 4.2 and Chapter~9]{a:Shapiro1992}.  It gives a third potential-theoretic signature of ellipsoids, and this one concerns the exterior domain.

Let $\Gamma=\partial\Om$ be a nonsingular real-analytic hypersurface.  By the Cauchy--Kovalevskaya theorem there is a unique function $w_\Gamma$, real-analytic in a neighbourhood of $\Gamma$, such that
\begin{equation}\label{a:eq:schwarz-potential}
\Delta w_\Gamma=0\ \text{near }\Gamma,\qquad
w_\Gamma=\tfrac12\abs{x}^2,\quad \nabla w_\Gamma=x\quad\text{on }\Gamma .
\end{equation}
This is the \emph{Schwarz potential} of $\Gamma$.  In the plane $2\partial_zw_\Gamma$ is the Schwarz function, the analytic function equal to $\bar z$ on $\Gamma$.  Following Shahgholian \cite{a:Shahgholian1992} we also use the \emph{modified Schwarz potential}
\begin{equation}\label{a:eq:modified-schwarz}
u_\Gamma=\frac{\abs{x}^2-2w_\Gamma}{2d},\qquad
\Delta u_\Gamma=1\ \text{near }\Gamma,\qquad
u_\Gamma=\abs{\nabla u_\Gamma}=0\ \text{on }\Gamma .
\end{equation}
Comparison with \eqref{eq:torsion-harmonic-replacement} below is instructive.  Both $-\tau_\Om$ and $u_\Gamma$ have Laplacian one and vanish on $\Gamma$, and
\[
-\tau_\Om=\frac{\abs{x}^2-u_2}{2d},\qquad
u_\Gamma=\frac{\abs{x}^2-2w_\Gamma}{2d},
\]
so that $u_2$ is the Dirichlet harmonic replacement of $\abs{x}^2$ in $\Om$ and $2w_\Gamma$ is its Cauchy harmonic replacement near $\Gamma$.  The two never coincide, because $\partial_\nu\tau_\Om<0$ on $\Gamma$ by the Hopf lemma.  They also behave differently on ellipsoids: $u_2$ is then a quadratic polynomial, whereas the modified Schwarz potential of a bounded domain is never a polynomial \cite[Theorem~4.8]{a:Shahgholian1992} (stated there for $d\ge3$).  What is special about ellipsoids on the Cauchy side is the domain of existence of $u_\Gamma$.

\begin{lemma}[Newtonian representation]\label{a:lem:schwarz-newton}
Let $\Gamma=\partial\Om$ be real-analytic, and let $U^i$ and $U^e$ denote the restrictions of $U_\Om$ to $\Om$ and to $\R^d\setminus\overline\Om$.  Then $U^i$ extends across $\Gamma$ to a real-analytic solution $\widetilde U^i$ of $-\Delta\widetilde U^i=1$, $U^e$ extends across $\Gamma$ to a harmonic function $\widetilde U^e$, and
\begin{equation}\label{a:eq:schwarz-newton}
u_\Gamma=\widetilde U^e-\widetilde U^i
\end{equation}
in a neighbourhood of $\Gamma$.
\end{lemma}

\begin{proof}
We first continue the interior potential. On the exterior side of
$\Gamma$ put $V=U^e-u_\Gamma$. Since $U^e$ is harmonic and
$\Delta u_\Gamma=1$, we have $-\Delta V=1$. Both $u_\Gamma$ and its
normal derivative vanish on $\Gamma$, so $V$ and $U^e$ have the same
Cauchy data. These are also the Cauchy data of $U^i$, since
$U_\Om\in C^1(\R^d)$.

Define $\widetilde U^i$ to equal $U^i$ inside and $V$ outside near
$\Gamma$. On integrating by parts on the two sides, the boundary terms
cancel because both traces and both normal derivatives agree. Thus
$-\Delta\widetilde U^i=1$ across $\Gamma$ in distributions, and
$\widetilde U^i$ is real-analytic there. Now
$\widetilde U^i+u_\Gamma$ is harmonic and agrees with $U^e$ on the
exterior side. It is the desired continuation $\widetilde U^e$, and
the two continuations satisfy \eqref{a:eq:schwarz-newton}.
\end{proof}

Thus the exterior potential continues harmonically into $\Om$ exactly as far as the Schwarz potential does, and the interior potential continues outward, as a solution of $-\Delta V=1$, exactly as far as the Schwarz potential does.  The first statement is Herglotz's principle \cite{h:Herglotz1914}, \cite[Chapter~2]{a:Shapiro1992}.  The second is the one relevant here: if $U^i$ is a quadratic polynomial, then $\widetilde U^i$ is entire and $u_\Gamma=U_\Om-\widetilde U^i$ exists in the whole exterior.

\begin{proposition}[Modified Schwarz potential in the exterior of an ellipsoid]\label{a:prop:schwarz-ellipsoid}
Let $E=\{\sum_{i=1}^dx_i^2/\ell_i^2<1\}$ and, as in Theorem~\ref{h:thm:ferrers}, put $\Delta_E(s)=\prod_{i=1}^d(\ell_i^2+s)^{1/2}$, and for $y\in\R^d\setminus E$ let $\lambda(y)\ge0$ be the largest root of
\[
\sum_{i=1}^d\frac{y_i^2}{\ell_i^2+\lambda}=1 .
\]
Then
\begin{equation}\label{a:eq:schwarz-ellipsoid}
u_{\partial E}(y)=\frac{\ell_1\cdots\ell_d}{4}\int_0^{\lambda(y)}
 \left(\sum_{i=1}^d\frac{y_i^2}{\ell_i^2+s}-1\right)\frac{ds}{\Delta_E(s)},
 \qquad y\in\R^d\setminus E,
\end{equation}
is real-analytic in $\R^d\setminus\overline E$, belongs to $C^1(\R^d\setminus E)$, and satisfies $\Delta u_{\partial E}=1$ there with $u_{\partial E}=\abs{\nabla u_{\partial E}}=0$ on $\partial E$.  Moreover
\begin{equation}\label{a:eq:schwarz-bounds}
0<u_{\partial E}(y)\le\frac12\sum_{i=1}^dD_iy_i^2,\qquad y\in\R^d\setminus\overline E,
\end{equation}
where $D_i=\tfrac12\ell_1\cdots\ell_d\int_0^\infty(\ell_i^2+s)^{-1}\Delta_E(s)^{-1}\,ds$ are the depolarization factors.  In the exterior of $E$ one has $u_{\partial E}=U_E-Q_E$, where $Q_E$ is the quadratic polynomial equal to $U_E$ in $E$ (for $d=2$, $U_E$ is the logarithmic potential).
\end{proposition}

\begin{proof}
Write $F(y,s)=\sum_iy_i^2/(\ell_i^2+s)$.  For $y\notin\overline E$ the function $s\mapsto F(y,s)$ is strictly decreasing on $[0,\infty)$ from a value greater than one to zero, so $\lambda(y)>0$ is a simple root and depends analytically on $y$ by the implicit function theorem; moreover $F(y,s)>1$ for $0\le s<\lambda(y)$.  This gives analyticity and the strict positivity in \eqref{a:eq:schwarz-bounds}.  The upper bound follows by discarding the term $-1$ and extending the integral to infinity.

Since the integrand vanishes at $s=\lambda(y)$,
\[
\partial_iu_{\partial E}(y)=\frac{\ell_1\cdots\ell_d}{2}\,y_i\int_0^{\lambda(y)}\frac{ds}{(\ell_i^2+s)\Delta_E(s)},
\]
which vanishes on $\partial E$, where $\lambda=0$.  Differentiating once more,
\[
\Delta u_{\partial E}
 =\frac{\ell_1\cdots\ell_d}{2}\left[\int_0^{\lambda}\sum_i\frac1{\ell_i^2+s}\,\frac{ds}{\Delta_E(s)}
 +\frac1{\Delta_E(\lambda)}\sum_i\frac{y_i\,\partial_i\lambda}{\ell_i^2+\lambda}\right].
\]
The identity $\sum_i(\ell_i^2+s)^{-1}/\Delta_E(s)=-2\,(1/\Delta_E)'(s)$ evaluates the integral as $2/\Delta_E(0)-2/\Delta_E(\lambda)$.  Implicit differentiation of $F(y,\lambda)=1$ gives $\partial_i\lambda=2y_i(\ell_i^2+\lambda)^{-1}/\sum_ky_k^2(\ell_k^2+\lambda)^{-2}$, so the last sum equals $2$.  Because $\Delta_E(0)=\ell_1\cdots\ell_d$, we obtain $\Delta u_{\partial E}=1$.  By uniqueness in the Cauchy problem, \eqref{a:eq:schwarz-ellipsoid} is the modified Schwarz potential, and Lemma~\ref{a:lem:schwarz-newton} with $\widetilde U^i=Q_E$ identifies it with $U_E-Q_E$ near $\partial E$, hence in the whole exterior by analyticity.  Alternatively, in the notation of \eqref{eq:ferrers-confocal} the integrand is $-q_s/\Delta_E(s)$, and for $d\ge3$ the case $j=0$ of that formula gives directly
\[
 U_E(y)-Q_E(y)=\frac{\ell_1\cdots\ell_d}{4}\left(\int_{\lambda(y)}^\infty-\int_0^\infty\right)\frac{q_s(y)}{\Delta_E(s)}\,ds
 =u_{\partial E}(y);
\]
for $d=2$ the renormalizing constants in the proof of Theorem~\ref{h:thm:ferrers} cancel in the difference.  The Hessian of $Q_E$ is $-\operatorname{diag}(D_i)$, in agreement with $\Gamma_Ee_i=D_ie_i$.
\end{proof}

Formula \eqref{a:eq:schwarz-ellipsoid} and the positivity of $u_{\partial E}$ are due to Shahgholian \cite[proof of Theorem~4.4]{a:Shahgholian1992}; the direct verification above covers every $d\ge2$.  Extended by zero in $\overline E$, the function $u_{\partial E}$ is a nonnegative $C^{1}$ function on $\R^d$ with $\Delta u=\chi_{\{u>0\}}$, that is, a global solution of the obstacle problem with coincidence set $\overline E$ and quadratic growth.

\begin{remark}[The interior side and the focal ellipsoid]\label{a:rem:focal}
Let $\ell_d$ be the smallest semiaxis and assume $\ell_d<\ell_{d-1}$.  Let $K$ be the focal ellipsoid defined below.  For $y\in E\setminus K$ the equation $\sum_iy_i^2/(\ell_i^2+\lambda)=1$ has a largest root $\lambda(y)\in(-\ell_d^2,0)$, and the same computation shows that \eqref{a:eq:schwarz-ellipsoid} continues $u_{\partial E}$, with positive values, to $E\setminus K$, where
\[
K=\Bigl\{y:\ y_d=0,\ \sum_{j=1}^{d-1}\frac{y_j^2}{\ell_j^2-\ell_d^2}\le1\Bigr\}
\]
Accordingly the exterior potential of $E$ continues harmonically into $E\setminus K$ and no further, and there is a positive measure $\mu_E$ on $K$ with $\int_Eh\,dx=\int_Kh\,d\mu_E$ for integrable harmonic $h$; this is the classical statement that confocal homogeneous ellipsoids of equal mass have the same exterior potential \cite[Remark after Corollary~4.10]{a:Shapiro1992}.  For a ball $K$ is the centre and the identity is the mean value property.  In the complexification the singular set of the Schwarz potential of an ellipsoid is the focal developable, by a theorem of Johnsson \cite[Section~9.4]{a:Shapiro1992}.  There is therefore a marked asymmetry.  Continued inward, the Schwarz potential of an ellipsoid meets its singularities on $K$.  Continued outward, it meets none.  The outward statement is the Cauchy-problem form of the fact that the interior Newtonian potential is a polynomial.
\end{remark}

The exterior statement can be formulated without potentials.  An open set $D\subset\R^d$ is a \emph{null quadrature domain} if $\int_Dh\,dx=0$ for every harmonic function $h$ integrable on $D$.

\begin{theorem}[Exterior characterization]\label{a:thm:null-quadrature}
Let $\Om$ satisfy the standing assumptions and put $\Om^e=\R^d\setminus\overline\Om$.  The following are equivalent:
\begin{enumerate}[label=(\roman*)]
\item $\Om$ is an ellipsoid;
\item $\Om^e$ is a null quadrature domain;
\item for every $y\in\Om$ and every multi-index $\alpha$ with $\abs{\alpha}=3$,
\begin{equation}\label{a:eq:third-moment-exterior}
\int_{\Om^e}\partial_y^\alpha g_d(x-y)\,dx=0 ,
\end{equation}
where $g_d$ is the fundamental solution of $-\Delta$ (the logarithmic kernel when $d=2$).
\end{enumerate}
\end{theorem}

\begin{proof}
The implication (i)$\Rightarrow$(ii) is due to Sakai for $d=2$ \cite{a:Sakai1981} and to Friedman and Sakai in general \cite{a:FriedmanSakai1986}; see also \cite[Theorem~4.2]{a:Shahgholian1992} and \cite[Section~3.3]{a:Shapiro1992}.  For $y\in\Om$ and $\abs{\alpha}=3$ the function $x\mapsto\partial_y^\alpha g_d(x-y)$ is harmonic in $\Om^e$ and $O(\abs{x}^{-d-1})$ at infinity, hence integrable there, so (ii) implies (iii).

Assume (iii).  We claim that for every bounded domain $\Om$, every $y\in\Om$, and $\abs{\alpha}=3$,
\begin{equation}\label{a:eq:third-derivative-identity}
\partial^\alpha U_\Om(y)=-\int_{\Om^e}\partial_y^\alpha g_d(x-y)\,dx .
\end{equation}
Indeed, choose $R$ with $\overline\Om\subset B_R$.  Then $U_{B_R}=U_\Om+U_{B_R\setminus\overline\Om}$, and $U_{B_R}$ is a quadratic polynomial in $B_R$, so its third derivatives vanish at $y$.  The potential of $B_R\setminus\overline\Om$ is smooth near $y$ and may be differentiated under the integral sign; this is the device used in the proof of Lemma~\ref{q:lem:local}, applied to an exterior shell instead of an interior ball.  Letting $R\to\infty$, with the integrable bound above, gives \eqref{a:eq:third-derivative-identity}.  Under (iii) all third derivatives of $U_\Om$ vanish in $\Om$, so $U_\Om$ is quadratic there, which is condition~(iii) of Theorem~\ref{thm:single-level}; the inverse potential theorem \cite{h:DF,h:Dive,h:Karp,h:Nikliborc} (Appendix~\ref{app:external}) shows that $\Om$ is an ellipsoid.
\end{proof}

Identity \eqref{a:eq:third-derivative-identity} places this theorem beside Theorem~\ref{thm:single-level}: by Lemma~\ref{q:lem:local}, invariance of $\FF_L$ forces the third derivatives of $U_\Om$ to vanish in $\Om$, and \eqref{a:eq:third-moment-exterior} is the same condition written as a family of quadrature identities on the exterior domain.  Two refinements should be recorded.  First, the exterior of an ellipsoid satisfies the stronger inequality $\int_{\R^d\setminus E}s\,dx\ge0$ for integrable subharmonic $s$ \cite[Theorem~4.4]{a:Shahgholian1992}; by \cite[Corollary~4.7]{a:Shahgholian1992} this is equivalent to the positivity in \eqref{a:eq:schwarz-bounds}.  Second, Theorem~\ref{a:thm:null-quadrature} concerns exterior domains with bounded complement.  Unbounded complements produce further null quadrature domains, namely half-spaces, the exteriors of paraboloids, and the exteriors of cylinders over ellipsoids or paraboloids, all of them limits of exteriors of ellipsoids.  That there are no others was proved by Sakai in the plane \cite{a:Sakai1981}, conjectured by Shahgholian in higher dimensions \cite{a:Shahgholian1992}, and established by Eberle, Figalli, and Weiss \cite{a:EberleFigalliWeiss2025}.

\section{Equivalent characterizations of ellipsoids}
\topicmark{torsion-function-quadratic-characterization}
We return to the single boundary datum used in the proof of
Theorem~\ref{a:thm:three-block-rigidity}. Let
$u_2=\mathcal D_\Om(|x|^2|_{\partial\Om})$. Since $\Delta |x|^2=2d$
and $u_2$ is harmonic, the difference $u_2-|x|^2$ has Laplacian $-2d$
and zero boundary values. Dirichlet uniqueness therefore gives
\begin{equation}\label{eq:torsion-harmonic-replacement}
 \tau_\Om=\frac{u_2-|x|^2}{2d},\qquad
 -\Delta\tau_\Om=1,\quad \tau_\Om|_{\partial\Om}=0.
\end{equation}
Thus quadratic harmonic replacement of this one boundary datum is precisely
quadratic torsion.  The proof of Theorem~\ref{a:thm:three-block-rigidity}
shows directly that either condition characterizes ellipsoids.
Together with Chapter~\ref{ch:rigidity} and Theorem~\ref{a:thm:null-quadrature},
this gives the following equivalent
descriptions under our smooth connected-boundary assumptions.

\begin{center}
\begin{tabular}{>{\raggedright\arraybackslash}p{0.30\textwidth}p{0.60\textwidth}}
\toprule
Setting & Equivalent ellipsoidal property\\
\midrule
Newtonian potential & $U_\Om$ is quadratic in $\Om$.\\
Bergman operator & $\Gamma_\Om\FF_L\subseteq\FF_L$ for one fixed $L\ge1$.\\
Residual & $\mathcal R_L=0$ for one fixed $L\ge1$.\\
Torsion function & $\tau_\Om$ is quadratic in $\Om$.\\
Polynomial Dirichlet problem & Degree is preserved for every polynomial datum.\\
Boundary coordinates & $M_j\mathcal E_m\subseteq
\mathcal E_{m-1}\oplus\mathcal E_m\oplus\mathcal E_{m+1}$ for every $j,m$.\\
Exterior domain & $\int_{\R^d\setminus\overline\Om}h\,dx=0$ for every integrable harmonic $h$.\\
\midrule
Plane only & Every polynomial trace has a harmonic polynomial representative (Theorem~\ref{ks:main}).\\
\bottomrule
\end{tabular}
\end{center}
One can enter this table, for example, with the value of
$|x|^2$ on the boundary. Subtract its harmonic extension from
$|x|^2$. The difference vanishes on the boundary and has constant
Laplacian, so that multiplication by $-1/(2d)$ gives the torsion
function in the normalization $-\Delta\tau_\Om=1$. The Newtonian
potential has the same Laplacian as $\tau_\Om$, but its boundary
values are determined by the mass in $\Om$. The equivalence
concerns the quadratic character of these two functions.

For the modified Schwarz potential the corresponding assertion is
global existence in the exterior
(Proposition~\ref{a:prop:schwarz-ellipsoid}). Even for an ellipsoid
this potential is not quadratic. The last row of the table calls for a
different argument. By Proposition~\ref{a:prop:FT-KS} its hypothesis
amounts to invariance of $\mathcal T_{\rm alg}$ under the two
coordinate multipliers. Where will the degree bound come from?

% ============================================================================
% Part 3. Spectral Geometry and Isoperimetric Inequalities
% ============================================================================
\memoirpart{Spectral Geometry and Isoperimetric Inequalities}{%
There are two ways of making an error in predicting the first
eigenvalues of an operator from its action on a trial space. The
operator may carry some of the trial vectors out of the space.
Even if it carries none of them out, the eigenvalues we find there
may occur too far down the list.

Take an ellipse with semiaxes $a>b$ and put $q=(a-b)/(a+b)$.
On the constant fields the reduced Neumann--Poincar\'e operator has
eigenvalues $q/2$ and $-q/2$. The two largest positive eigenvalues
on the whole space are $q/2$ and $q^2/2$. Thus
\[
     \tfrac q2-\tfrac q2=0,\qquad
     \tfrac q2+\tfrac{q^2}2>0 .
\]
The constant fields give the correct trace for comparison with a
disk, yet they fail to maximize the trace.

We shall keep both questions of invariance and order before us.
In the Neumann--Poincar\'e problem we compare traces on polynomial
fields and then ask what equality for a sequence of degrees implies
about the boundary. In the problem of Friedrichs and the Cosserats
we must decide whether a linear pressure on an ellipsoid realizes
the minimum among \emph{all} pressures of mean zero. Here we can
settle the question of order by retaining a remainder in an energy
identity. The ellipse will occur again, with the same semiaxes and
a different pair of eigenvalues.
}\label{part:spectral}

% ============================================================================
% Chapter 7
% ============================================================================
\chapter{Isoperimetric Ky Fan Inequalities for the Neumann--Poincar\'e Operator}
\chaptermark{Isoperimetric Ky Fan Inequalities}
\label{ch:kyfan}\label{k:sec:main}

Throughout this chapter $\Omega\subset\mathbb R^d$ is bounded and connected,
with connected smooth boundary $\Gamma$, and $d\ge2$.  Put $m=d-1$.  We use the field
realization on $\cG(\Omega)$ established earlier:
\[
 \Gamma_\Omega=R_\Omega P_\nabla E_\Omega|_{\cG(\Omega)},\qquad
 K_\Omega=\tfrac12I-\Gamma_\Omega=\tfrac12B_\Omega.
\]
The compact selfadjoint operator $K_\Omega$ is unitarily equivalent to the
reduced Neumann--Poincar\'e operator.  With $\omega_j=|\mathbb S^j|$, our
boundary sign convention is
\begin{equation}\label{k:eq:np}
 \K_\Gamma^*\varphi(x)=\frac1{\omega_{d-1}}
 \int_\Gamma\frac{(x-y)\cdot\nu(x)}{|x-y|^d}\varphi(y)\,dS_y.
\end{equation}
In forming spectral sums we omit the equilibrium eigenvalue $1/2$.
We list the positive eigenvalues in decreasing order, repeating each according to its multiplicity. If there are only $r$ of them on the reduced
space, we set $\lambda_j^+=0$ for $j>r$.

We shall compare the sum of the first $N_{d,L}$ positive eigenvalues
with the corresponding sum on a sphere. The reason for this choice
of index is that the first $L$ degrees of spherical harmonics, with
the constants omitted, account for exactly $N_{d,L}$ dimensions.
On a general domain we have at our disposal a space of the same
dimension, namely $\FF_L$. We shall estimate the trace on this
space before applying the maximum principle.
\topicmark{neumann-poincare-operator-isoperimetric-ky-fan-inequalities}

\section{Dimensions of polynomial spaces and spherical eigenvalues}

Write $\mathfrak h_L$ for harmonic polynomials of degree at most $L$,
$\mathcal P_L=\mathfrak h_L/\mathbb R$, and
$\FF_L=\{\nabla h:h\in\mathfrak h_L\}$.  On $\mathcal P_L$ use the Dirichlet
inner product
\[
 (h,g)_D=\int_\Omega\nabla h\cdot\nabla g\,dx.
\]
It is positive definite on the quotient.  The dimension calculation of
Chapter~\ref{ch:fischer} gives
\begin{align}
 N_{d,L}=\dim\FF_L
 &=\binom{L+d-1}{d-1}+\binom{L+d-2}{d-1}-1,\label{k:eq:N}\\
 b_{d,L}&=\binom{L+d-2}{d-1},\notag\\
 B_{d,L}:=N_{d,L}/2-b_{d,L}
 &=\frac12\left(\binom{L+d-2}{d-2}-1\right).\label{k:eq:B}
\end{align}
We reserve $B_{d,L}$ for this scalar threshold; $B_\Omega$ is the field
operator.  Define
\[
 F_{d,L}(\Gamma)=\sum_{j=1}^{N_{d,L}}\lambda_j^+(\K_\Gamma^*).
\]

\subsection{The spherical model}\label{k:sec:sphere}
The dimension of the spherical harmonics of degree $\ell$ on $\mathbb S^{d-1}$ is
\begin{equation}\label{k:eq:mult}
 h_{d,\ell}=\binom{\ell+d-1}{d-1}-\binom{\ell+d-3}{d-1},
\end{equation}
with binomial coefficients understood to vanish when the upper index is less than the lower one, including negative upper indices here. The formula follows by subtracting the dimension of the degree $\ell-2$ polynomial space from that of the degree $\ell$ homogeneous polynomial space, using the harmonic decomposition. Summing it from $\ell=1$ to $L$ gives \eqref{k:eq:N}. For $d\ge3$ the multiplicity also equals $\frac{2\ell+d-2}{d-2}\binom{\ell+d-3}{d-3}$. For $d=2$ it equals $2$ for $\ell\ge1$ and $1$ for $\ell=0$.

For a circle of radius $r$, $(x-y)\cdot\nu(x)=|x-y|^2/(2r)$, so $\K^*\varphi=(4\pi r)^{-1}\int_\Gamma\varphi\,dS$. Its equilibrium eigenvalue is $1/2$, and its mean-zero restriction is zero. Thus $N_{2,L}=2L$, $B_{2,L}=0$, and $F_{2,L}(\mathbb S^1)=0$.

For $d\ge3$, to compute the NP eigenvalues, let $Y_\ell$ be a spherical harmonic of degree $\ell$. The single-layer potential with density $Y_\ell$ has the form $a r^\ell Y_\ell$ in the unit ball and $a r^{-(\ell+d-2)}Y_\ell$ outside, by harmonicity, continuity and decay at infinity. With the positive fundamental solution of $-\Delta$, the interior minus exterior radial derivative equals the density. Hence $a=(2\ell+d-2)^{-1}$. The negative average of the two derivatives is $\K^*Y_\ell$ in the convention \eqref{k:eq:np}. Thus
\begin{equation}\label{k:eq:sphereev}
 \lambda_\ell(\mathbb S^{d-1})=\frac{d-2}{2(2\ell+d-2)},\qquad \ell\geq0.
\end{equation}
The degree zero eigenvalue is $1/2$ and is omitted from our sums. Since \eqref{k:eq:sphereev} decreases strictly with $\ell$, we obtain the exact partial eigenvalue sum for the sphere
\begin{align}
 F_{d,L}(\mathbb S^{d-1})&=\sum_{\ell=1}^L h_{d,\ell}\lambda_\ell(\mathbb S^{d-1})\notag\\
 &=\frac12\sum_{\ell=1}^L\binom{\ell+d-3}{d-3}=B_{d,L}.\label{k:eq:sphereF}
\end{align}
For $d\ge3$ also,
\begin{equation}\label{k:eq:Nasym}
 N_{d,L}=\frac{2}{m!}L^m+O(L^{m-1}),\qquad
 B_{d,L}=\frac{L^{m-1}}{2(m-1)!}+O(L^{m-2}).
\end{equation}
Translation and dilation leave the eigenvalues of \eqref{k:eq:np} unchanged.

\subsection{Volume multipole traces}
Let $P_L$ be the energy-orthogonal projection onto $\FF_L$, and set
\[
 T_L(\Omega)=\operatorname{Tr}_{\FF_L}\Gamma_\Omega.
\]
Equivalently, let $\mathcal E_\ell=\mathcal P_\ell\ominus_D\mathcal P_{\ell-1}$,
choose a Dirichlet-orthonormal basis $h_{\ell,a}$ in each shell, and put
\begin{equation}\label{k:eq:tau}
 \tau_\ell(\Omega)=\sum_{a=1}^{h_{d,\ell}}
       (\partial_\nu h_{\ell,a},\partial_\nu h_{\ell,a})_*;
 \qquad T_L=\sum_{\ell=1}^L\tau_\ell.
\end{equation}
We shall verify the second formula for $T_L$ by computing the energy
of a single field $\nabla h$. Here $\mathcal E_\ell$ consists of
the members of $\mathcal P_\ell$ which are Dirichlet orthogonal to all
members of $\mathcal P_{\ell-1}$. This orthogonality depends on the
domain, so the polynomials in $\mathcal E_\ell$ may have lower degree
terms. Only the finite spaces through degree $L$ enter the two formulas.
\topicmark{multipole-trace}\topicmark{polynomial-filtration-dirichlet-shells}

\section{Clifford trace identities and multipole inequalities}\label{k:sec:clifford}
We use the conventions of Chapter~\ref{ch:hodge} for Clifford multiplication.
Our aim is to bound $T_L$ from above. For this purpose we shall embed
the gradients in a larger space of Clifford-valued fields. The reason
for enlarging the space is that it is then invariant under right
multiplication by Clifford elements. As the following computation
shows, on any such finite-dimensional space the trace of the Fourier
projection is determined by the dimension alone.
\subsection{The Clifford algebra and the Fourier projection}
The real algebra $\mathrm{Cl}_{0,d}$ is generated by $e_1,\ldots,e_d$ subject to $e_i e_j+e_j e_i=-2\delta_{ij}$. Its standard monomial basis is $e_J=e_{j_1}\cdots e_{j_r}$ for ordered subsets $J$, including $e_\varnothing=1$. Clifford conjugation reverses products and sends $e_j$ to $-e_j$. The scalar part pairing $(a,b)_{\mathrm{Cl}}=\operatorname{Sc}(\overline a b)$ makes these $2^d$ monomials orthonormal: $\overline e_J e_J=1$ and a product from distinct subsets has zero scalar part. Identify vectors with the grade-one subspace $\operatorname{span}\{e_j\}$. Right multiplication $R_J a=ae_J$ is orthogonal, since it permutes the monomial basis up to sign.

On $\mathscr L=L^2(\mathbb R^d;\mathrm{Cl}_{0,d})$ let $\Pi$ be the orthogonal Fourier projection whose symbol at $\xi\ne0$ is the projection onto $u(\xi)=\sum_j\xi_j e_j/|\xi|$. Thus $\Pi$ kills grades other than one and agrees on vectors with $P_\nabla$, the Helmholtz projection with symbol $\xi\xi^t/|\xi|^2$. Fourier transforms of real fields are complexified, and the real symmetric multiplier acts complex-linearly. Plancherel shows that it is an orthogonal projection on the real space as well.

\begin{lemma}[Clifford Parseval and trace identities]\label{k:lem:cliff}
One has $\sum_J R_J^*\Pi R_J=I$. If $W\subset\mathscr L$ is finite-dimensional and right-Clifford-invariant, with orthogonal projection $P_W$, then
\[
 \operatorname{Tr}_{\mathbb R}(P_W\Pi)=2^{-d}\dim_{\mathbb R}W.
\]
\end{lemma}
\begin{proof}
Fix $\xi\ne0$ and write $u=u(\xi)$. Since $\overline u u=1$,
left multiplication by $u$ preserves the scalar part pairing. Thus
the $2^d$ elements $ue_J$ form an orthonormal basis. At this frequency
$R_J^*\Pi R_J$ is the projection onto the line spanned by
$ue_J^{-1}=\pm ue_J$. The sum of these projections is the identity
at each nonzero frequency, proving the first assertion.

To prove the second assertion, observe that $R_JW=W$, since both $R_J$
and its inverse leave $W$ invariant. It follows that
$R_JP_WR_J^*=P_W$. Using cyclicity of the trace, we find
\[
 \Tr(P_WR_J^*\Pi R_J)=\Tr(R_JP_WR_J^*\Pi)=\Tr(P_W\Pi).
\]
All these products have finite rank. Summing over $J$, the left side
gives $\Tr P_W=\dim_{\R}W$ by the first assertion, while on the right
we have $2^d$ equal terms. Division by $2^d$ proves the formula.
\end{proof}

\subsection{Monogenic polynomials and a sum of squares}
Define the left Dirac operator $\mathcal D=\sum_j e_j\partial_j$, with $\mathcal D^2=-\Delta$, and the monogenic space $\mathcal M_{L-1}=\{F:\deg F\le L-1,\ \mathcal DF=0\}$ of Clifford-valued polynomials.
By the polynomial Cauchy--Kovalevskaya extension proved in
Lemma~\ref{k:lem:ck},
\[
 \dim_{\mathbb R}\mathcal M_{L-1}=2^db_{d,L}.
\]
This is a real dimension.  The Fourier transform complexifies the
coefficients, but does not change the real trace identity.

Put $\chi=1_\Omega$ and define subspaces of $\mathscr L$ by
\[
 V_L=\{\chi\mathcal D h:h\in\mathcal P_L\},\qquad W_L=\{\chi F:F\in\mathcal M_{L-1}\},\qquad Z_L=W_L\ominus V_L.
\]
Here $\mathcal Dh$ is the vector gradient. Harmonicity gives $V_L\subset W_L$, and $W_L$ is right-invariant. Polynomial restriction to $\Omega$ is injective, so $\dim V_L=N_{d,L}$ and $\dim W_L=2^d b_{d,L}$.
\begin{theorem}[Exact volume sum of squares]\label{k:thm:sos}
For any real orthonormal basis $(f_a)$ of $Z_L$,
\begin{equation}\label{k:eq:sos}
 b_{d,L}-\operatorname{Tr}(P_{V_L}\Pi)=\sum_{a=1}^{2^db_{d,L}-N_{d,L}}\|\Pi f_a\|_2^2\ge0.
\end{equation}
Equality holds precisely if $\Pi Z_L=0$.
\end{theorem}
\begin{proof}
By Lemmas~\ref{k:lem:cliff} and~\ref{k:lem:ck}, the trace on $W_L$
is $2^{-d}\dim_{\R}W_L=b_{d,L}$. To compute the part of this trace
which does not come from $V_L$, complete an orthonormal basis of $V_L$
to one of $W_L$ by adjoining the vectors $f_a$. We then have
\[
 b_{d,L}-\Tr(P_{V_L}\Pi)
 =\Tr(P_{Z_L}\Pi)=\sum_a(f_a,\Pi f_a).
\]
Since $\Pi$ is an orthogonal projection, each summand is
$\|\Pi f_a\|_2^2$. This gives \eqref{k:eq:sos}. The sum vanishes if and only if $\Pi f_a=0$ for
every $a$, or equivalently $\Pi Z_L=0$.
\end{proof}

\subsection{Identification with layer-potential energies}
\begin{lemma}[Coulomb energy identity]\label{k:lem:coulomb}
If $h,g$ are harmonic polynomials, and $n_h=\partial_\nu h$, then
\[
 (\Pi(\chi\nabla h),\Pi(\chi\nabla g))_{L^2(\mathbb R^d)}=(n_h,n_g)_*.
\]
\end{lemma}
\begin{proof}
For a smooth compactly supported test function $v$, integration by parts gives
\[
 \langle\operatorname{div}(\chi\nabla h),v\rangle=-\int_\Gamma n_hv\,dS.
\]
Thus $-\Delta\mathcal S n_h=-\operatorname{div}(\chi\nabla h)$ distributionally. Fourier transformation identifies $\nabla\mathcal S n_h=P_\nabla(\chi\nabla h)$, since both are in $L^2$ and their transforms agree away from the origin. Finite energy follows from Lemma~\ref{k:lem:energy}. Applying its global energy identity to $n_h,n_g$ proves the assertion.
\end{proof}
\begin{corollary}[Cumulative multipole trace]\label{k:cor:multi}
For every $d\ge2$ and $L\ge1$,
\begin{equation}\label{k:eq:multi}
 T_L(\Omega)\le b_{d,L},\qquad b_{d,L}-T_L(\Omega)=\sum_a\|\Pi f_a\|_2^2.
\end{equation}
\end{corollary}
\begin{proof}
The map $h\mapsto\chi\nabla h$ is an isometry from $(\mathcal P_L,(\cdot,\cdot)_D)$ onto $V_L$. A union of the orthonormal shell bases thus computes $\operatorname{Tr}(P_{V_L}\Pi)$; Lemma~\ref{k:lem:coulomb} identifies this trace with \eqref{k:eq:tau}. Apply Theorem~\ref{k:thm:sos}.
\end{proof}
If $f_a=\chi F_a$ and $v_a$ is the grade-one component of $F_a$, the scalar part of $\mathcal DF_a=0$ says $\operatorname{div}v_a=0$. The same distributional calculation identifies $\|\Pi f_a\|^2=(v_a\cdot\nu,v_a\cdot\nu)_*$, a boundary-energy sum of squares. On a unit ball, a degree-$\ell$ spherical harmonic $Y$ with boundary $L^2$ norm one has solid extension $r^\ell Y$ of Dirichlet energy $\ell$ and $\mathcal S Y=Y/(2\ell+d-2)$. Hence
\[
 \tau_\ell(B^d)=\frac{\ell h_{d,\ell}}{2\ell+d-2}=\binom{\ell+d-3}{d-2},\qquad T_L(B^d)=b_{d,L}.
\]
Translation and scaling preserve these trace values, by the change of variables and the corresponding polynomial filtration modulo constants.

\begin{remark}[The first volume trace is universal]\label{rem:first-trace-universal}
For every domain under consideration,
\[
 T_1(\Omega)=1=b_{d,1}.
\]
Indeed, $e_i/|\Omega|^{1/2}$ is an orthonormal basis of the constant fields.
With the unitary Fourier transform, Plancherel gives
\[
 T_1=\frac1{|\Omega|}\sum_{i=1}^d\|P_\nabla(\chi e_i)\|_2^2
 =\frac1{|\Omega|}\int_{\mathbb R^d}|\widehat\chi(\xi)|^2
      \sum_{i=1}^d\frac{\xi_i^2}{|\xi|^2}\,d\xi=1.
\]
Thus equality of this volume trace carries no geometric rigidity by itself.
The invariant-subspace and spectral ordering conditions below are additional
conditions.  The same distinction must be maintained at higher degrees:
$T_L=b_{d,L}$ alone is not classified by the arguments of this memoir.
\end{remark}

\begin{remark}[A Fourier integral form of the trace identity]
Let $M=\mathcal M_{L-1}|_\Omega$ and let $(q_\alpha)$ be a real
$L^2(\Omega)$-orthonormal basis of $\mathfrak h_{L-1}$.  In the complexified
space put
\[
 v_\xi(y)=\sum_\alpha\overline{\widehat{\chi q_\alpha}(\xi)}q_\alpha(y),
 \qquad n(\xi)=\xi/|\xi|.
\]
With the Hermitian inner product linear in its first argument, expansion
of a real orthonormal basis of $M\ominus\FF_L$ gives
\begin{equation}\label{k:eq:fouriersos}
 b_{d,L}-T_L
 =\int_{\mathbb R^d}
   \|P_{M\ominus\FF_L}(n(\xi)v_\xi)\|_{L^2(\Omega)}^2\,d\xi.
\end{equation}
In fact the inner product of a basis vector with $nv_\xi$ is the
longitudinal Fourier coefficient of its zero-extended grade-one component.
Parseval in $M\ominus\FF_L$, followed by Plancherel, gives exactly the sum
in \eqref{k:eq:sos}.  The projection in this display is the complexification
of the real projection.
\end{remark}

\section{Variational proof of the Ky Fan inequalities}
\label{sec:direct-field-kyfan}

Let us make the calculation for the eight fields of the
Introduction. In dimension three, $b_{3,2}=1+2=3$. We already
know that $\tau_1=1$. Consequently $\tau_2\le2$, and on the
five-dimensional orthogonal complement of $\FF_1$ in $\FF_2$ we get
\[
       \Tr_{\FF_2\ominus\FF_1}K_\Om=\tfrac52-\tau_2\ge\tfrac12 .
\]
Adding the contribution of the constants gives one. At this point
it is tempting to identify the last five fields with eigenvectors
numbered four through eight. We have no reason to do so. It is the
trace on the \emph{whole} space of eight fields to which we apply
the maximum principle. Moreover, the subtraction just made uses
the identity $\tau_1=1$. In general, two successive upper bounds
for $T_L$ cannot be subtracted.

\begin{theorem}[Isoperimetric Ky Fan inequalities]\label{k:thm:main-kyfan}
For every $d\ge2$ and $L\ge1$,
\begin{equation}\label{k:eq:main-kyfan}
 F_{d,L}(\Gamma)
 \ge\operatorname{Tr}_{\FF_L}K_\Omega
 =\frac{N_{d,L}}2-T_L(\Omega)
 \ge B_{d,L}.
\end{equation}
The positive reduced NP spectrum weakly majorizes that of the sphere.
The bounds are attained for every degree on balls.
\end{theorem}
\begin{proof}
Since $K_\Om=\tfrac12 I-\Gamma_\Om$ and $\dim\FF_L=N_{d,L}$, we have
\[
 \Tr_{\FF_L}K_\Om=\tfrac12 N_{d,L}-T_L(\Om).
\]
Thus the upper bound $T_L\le b_{d,L}$ of Corollary~\ref{k:cor:multi}
gives a \emph{lower} bound for the trace of $K_\Om$. This proves
the last inequality in \eqref{k:eq:main-kyfan}. On the other hand,
Theorem~\ref{thm:kyfan-compact} bounds this trace from above by the sum
of the first $N_{d,L}$ positive eigenvalues of $K_\Om$. By the unitary
equivalence of Chapter~\ref{ch:bergman} this sum is $F_{d,L}(\Gamma)$.
This proves the first inequality.

The spherical calculation \eqref{k:eq:sphereF}, including the value
zero in the plane, gives equality at both steps. So far we have
compared the sums only at the ranks $N_{d,L}$. Between two successive
such ranks the spherical eigenvalues are constant. Applying
Lemma~\ref{lem:block-majorization} gives the comparison at every
intermediate rank. Finally, for $d\ge3$ we have $B_{d,L}\to\infty$,
so the number of positive eigenvalues must be infinite.
\end{proof}

\begin{theorem}[Ellipsoidal rigidity from equality at a fixed degree]
\label{k:thm:main-finite-rigidity}
If, for some fixed $L\ge1$,
\begin{equation}\label{k:eq:main-finite-rigidity}
 F_{d,L}(\Gamma)=B_{d,L},
\end{equation}
then $\Omega$ is an ellipsoid.  For $d=2$ it is in fact a disk.  No convexity
or symmetry assumption is required.  The converse for an ellipsoid requires
the spectral ordering condition in \eqref{k:eq:order} below.
\end{theorem}
\begin{proof}
If $F_{d,L}(\Gamma)=B_{d,L}$, both inequalities in
\eqref{k:eq:main-kyfan} are equalities. In particular $\FF_L$
attains the upper bound for the compressed trace. It follows from
Theorem~\ref{thm:kyfan-compact} that $K_\Om\FF_L\subset\FF_L$,
even when the last eigenvalue in the sum has multiplicity greater
than one or the sum contains fewer than $N_{d,L}$ positive terms.
Since $\Gamma_\Om=\tfrac12I-K_\Om$, we also have
$\Gamma_\Om\FF_L\subset\FF_L$. Theorem~\ref{thm:single-level}
therefore gives an ellipsoid. We prove the stronger planar conclusion
in Theorem~\ref{k:thm:planar-spectrum}.
\end{proof}

Notice that the two steps use different information. The Clifford
identity bounds the trace on the given subspace. Attainment of the
variational bound tells us that the operator preserves that subspace.
It is this last fact that allows us to apply Theorem~\ref{thm:single-level}.

\section{Schur complements and spectral deficits}\label{k:sec:schur}
Can the estimate be improved by using the densities of the layers
which produce our trial fields? At first sight one might expect
to obtain exactly the same estimate, in view of the unitary
equivalence in Theorem~\ref{h:thm:bergman-realization}. Recall,
however, that restriction to the interior became unitary only
after a change of normalization. Taking the densities of the
given fields before making that change gives a second trial
space. The difference between the resulting traces admits a
useful expression as a sum of squares.

The boundary argument refines the direct field-space bound.  Put $A_\Gamma=\tfrac12I-\K_\Gamma^*$.  For $h\in\mathcal P_L$, $n_h$ has zero integral by harmonicity. Set $\psi_h=A_\Gamma^{-1}n_h$ and define the boundary multipole space $U_L=\{\psi_h:h\in\mathcal P_L\}\subset\mathscr H_0^*$. The jump relation and Neumann uniqueness imply $\mathcal S\psi_h=h+c_h$ inside $\Omega$. The map $h\mapsto\psi_h$ is injective because $n_h=0$ implies $h$ constant. Green's formula gives
\begin{equation}\label{k:eq:mixed}
 (\psi_h,A_\Gamma\psi_g)_*=(\psi_h,n_g)_*=\int_\Gamma(h+c_h)n_g\,dS=(h,g)_D.
\end{equation}
For any real basis $(h_a)$ of $\mathcal P_L$ define matrices
\[
 M_{ab}=(\psi_{h_a},\psi_{h_b})_*,\quad D_{ab}=(h_a,h_b)_D,\quad Q_{ab}=(n_{h_a},n_{h_b})_*,\qquad H_L=\operatorname{Tr}(M^{-1}D).
\]
All three matrices are positive definite by injectivity of the maps and the Dirichlet norm. The number $H_L$ is the trace of the orthogonal compression of $A_\Gamma$ to $U_L$, so it is independent of the basis. The symbol $D$ in this matrix paragraph is not the Dirac operator $\mathcal D$.
\begin{lemma}[Boundary trace and equality]\label{k:lem:schur}
$H_L\le T_L\le b_{d,L}$. Moreover $H_L=T_L$ if and only if $A_\Gamma U_L\subset U_L$.
\end{lemma}
\begin{proof}
For coefficient vectors $x,y$, consider the squared energy norm of
$\sum_a(x_a\psi_{h_a}+y_an_{h_a})$. By \eqref{k:eq:mixed} it equals
\[
 x^{\mathsf T}Mx+2x^{\mathsf T}Dy+y^{\mathsf T}Qy.
\]
For fixed $y$ the minimum in $x$ is attained at $x=-M^{-1}Dy$.
Substituting this value, we obtain
$y^{\mathsf T}(Q-DM^{-1}D)y\ge0$. Thus the Schur complement is
positive semidefinite. Multiplying on both sides by $D^{-1/2}$
and taking traces gives
\[
 H_L=\operatorname{Tr}(M^{-1}D)\le\operatorname{Tr}(D^{-1}Q)=T_L.
\]
For the last equality we have changed to a Dirichlet orthonormal
basis by means of $D^{-1/2}$. The remaining bound follows from
Corollary~\ref{k:cor:multi}.

Let us examine when the minimum just computed is zero for every $y$.
If $Jx=\sum_a x_a\psi_{h_a}$, then $J^*J=M$ and
$P_{U_L}=JM^{-1}J^*$. The minimizing choice of $x$ subtracts the
orthogonal projection of $\sum_a y_an_{h_a}$ onto $U_L$. Hence
$Q-DM^{-1}D$ is the Gram matrix of the vectors $(I-P_{U_L})n_{h_a}$.
A positive semidefinite matrix has trace zero only if it is zero,
and $D^{-1/2}$ is invertible. Consequently $H_L=T_L$ if and only if
every $n_{h_a}=A_\Gamma\psi_{h_a}$ belongs to $U_L$. Since the
$\psi_{h_a}$ span $U_L$, this is precisely the asserted invariance.
\end{proof}
\begin{theorem}[Refined Ky Fan inequalities]\label{k:thm:finite}
For all $d\ge2$ and $L\ge1$,
\begin{equation}\label{k:eq:finite}
 F_{d,L}(\Gamma)\ge N_{d,L}/2-H_L\ge N_{d,L}/2-T_L\ge B_{d,L}.
\end{equation}
All inequalities are equalities on a ball. Equality in the Ky Fan inequality at a fixed degree holds if and only if $T_L=b_{d,L}$, $A_\Gamma U_L\subset U_L$, and $\operatorname{Tr}(P_{U_L}\K_\Gamma^*|_{U_L})=F_{d,L}(\Gamma)$.
\end{theorem}
\begin{proof}
With $J$ as above, $JM^{-1/2}$ is an isometry onto $U_L$, and its compressed matrix for $\K^*$ is $I/2-M^{-1/2}DM^{-1/2}$ by \eqref{k:eq:mixed}. Thus its trace is $N_{d,L}/2-H_L$. The compact-operator Ky Fan bound \eqref{k:eq:fancompact} applies. Explicitly, for any orthonormal family $q_a$ of length $N$ in $\mathscr H_0^*$, the spectral theorem gives
\[
 \sum_a(\K^*q_a,q_a)_*\le\sum_j\lambda_j^+w_j,
 \quad w_j=\sum_a|(q_a,v_j)_*|^2\in[0,1],\quad\sum_jw_j\le N,
\]
where the $v_j$ are orthonormal eigenvectors for the positive eigenvalues.
As in the proof of Theorem~\ref{thm:kyfan-compact}, the last sum cannot
exceed $\sum_{j=1}^N\lambda_j^+$. Taking an orthonormal basis of $U_L$
and using Lemma~\ref{k:lem:schur} gives \eqref{k:eq:finite}.

On a sphere the two ends of the chain agree by the circle calculation
for $d=2$ and \eqref{k:eq:sphereF} for $d\ge3$. More generally, the
ends agree exactly when equality holds at each intervening step.
The first step asks that the chosen subspace attain the maximum.
The middle step requires the invariance in Lemma~\ref{k:lem:schur}, and the last is the
identity $T_L=b_{d,L}$. This proves both directions of the assertion.
For $d\ge3$ the lower bound tends to infinity with $L$, whereas for
$d=2$ it vanishes and gives no information on the number of positive
eigenvalues.
\end{proof}
\begin{remark}[Three nonnegative deficits]\label{k:rem:deficits}
Writing $C_L=P_{U_L}\K_\Gamma^*|_{U_L}$ for the energy-orthogonal compression, the proof yields the exact decomposition
\begin{equation}\label{k:eq:three-deficits}
 \begin{aligned}
 F_{d,L}(\Gamma)-B_{d,L}
 &=\underbrace{F_{d,L}(\Gamma)-\operatorname{Tr}C_L}_{\text{spectral ordering deficit}}\\
 &\quad+\underbrace{T_L-H_L}_{\text{invariance deficit}}
 +\underbrace{b_{d,L}-T_L}_{\text{Clifford trace deficit}}.
 \end{aligned}
\end{equation}
Each summand is nonnegative. Read from the bottom of the formula,
$b_{d,L}-T_L$ is the sum of squares in Corollary~\ref{k:cor:multi}
and $T_L-H_L$ vanishes precisely when $U_L$ is invariant under
$A_\Gamma$. Even when both vanish we still have to compare the
eigenvalues on $U_L$ with those on its orthogonal complement. This
is the question left by the first line of the formula. The ellipse
at the beginning of this part is an example in which just this
last comparison fails.
\end{remark}
\begin{remark}
In the plane, Proposition~\ref{k:prop:planar-volume} gives the exact shell identity. In $d\ge3$, the cumulative inequalities do not assert a separate shell estimate $\tau_\ell(\Omega)\le\tau_\ell(B^d)$ for each $\ell$; subtracting two cumulative inequalities would not be valid.
\end{remark}

\subsection{Equality in the Schur complement is field invariance}
\label{k:sec:finite-rigidity}
The single-layer realization makes the geometric meaning of the middle
inequality explicit.  For $\psi\in\mathscr H_0^*$,
\begin{equation}\label{k:eq:intertwine}
 \Gamma_\Omega\nabla\mathcal S\psi
   =\nabla\mathcal S(A_\Gamma\psi)|_\Omega.
\end{equation}
Indeed, the zero extension of the interior gradient has distributional
divergence $-(A_\Gamma\psi)\delta_\Gamma$.  Applying the longitudinal
projection gives the displayed identity.  The map
$\psi\mapsto\nabla\mathcal S\psi|_\Omega$ is injective on the mean-zero
energy space and maps $U_L$ bijectively onto $\FF_L$.  Consequently
\begin{equation}\label{k:eq:inv}
 H_L=T_L
 \quad\Longleftrightarrow\quad A_\Gamma U_L\subset U_L
 \quad\Longleftrightarrow\quad\Gamma_\Omega\FF_L\subset\FF_L.
\end{equation}
For later comparison with polynomial potentials, the same Fourier formula
can be written
\begin{equation}\label{k:eq:newtonG}
 \Gamma_\Omega\nabla h
 =-\nabla\sum_{j=1}^d\partial_j\mathcal N_\Omega(\partial_jh),
 \qquad h\in\mathfrak h_L,
\end{equation}
where $\mathcal N_\Omega q(x)=\int_\Omega g_d(x-y)q(y)\,dy$.
The identities hold in every dimension $d\ge2$, with the logarithmic kernel
and mean-zero boundary densities in the plane.

\section{Trace identities and spectral ordering on ellipsoids}
\topicmark{ellipsoid-multipole-trace}\topicmark{spectral-ordering}

\begin{theorem}[Boundary trace characterization]
\label{k:thm:main-boundary}\label{k:thm:ellipsoid}
\label{k:thm:ellipsoid-converse}
For every fixed $L\ge1$, the following are equivalent:
\begin{enumerate}
\item $H_L=T_L$;
\item $\Omega$ is an ellipsoid;
\item $H_L=T_L=b_{d,L}$;
\item $H_L=b_{d,L}$.
\end{enumerate}
On an ellipsoid $U_L$ is reducing for $\K_\Gamma^*$ and its restricted trace
is $B_{d,L}$. On such an ellipsoid, equality in the ordered Ky Fan inequality
holds exactly when
\begin{equation}\label{k:eq:order}
 \min\sigma(\K_\Gamma^*|_{U_L})
 \ge\max\{0,\sup\sigma(\K_\Gamma^*|_{U_L^\perp\cap\mathscr H_0^*})\}.
\end{equation}
The corresponding criterion on $\FF_L$ for $K_\Omega$ is equivalent.
\end{theorem}
\begin{proof}
By \eqref{k:eq:inv} and Theorem~\ref{thm:single-level}, (1) implies (2).
The chain $H_L\le T_L\le b_{d,L}$ shows that (4) implies (1), while (3)
implies both (1) and (4).  It remains to prove (2)$\Rightarrow$(3), including
the exact ellipsoid trace.

Translate the ellipsoid and write $E=\{q_0>0\}$, where
$q_0=1-x^tCx$ and $C=C^t>0$.  Let $\mathcal Q_{\le r}$ denote all scalar
polynomials of degree at most $r$, with negative indices interpreted as zero.
The map
\[
 s\longmapsto\Delta(q_0s),\qquad
 \mathcal Q_{\le L-2}\longrightarrow\mathcal Q_{\le L-2},
\]
is injective: if $q_0s$ is harmonic and vanishes on $\partial E$, Dirichlet
uniqueness makes it zero in $E$, and hence $s=0$.  It is therefore bijective.
Subtracting a suitable $q_0s$ from each polynomial gives
\[
 \mathcal Q_{\le L}=\mathfrak h_L\oplus q_0\mathcal Q_{\le L-2}.
\]

Consider $V'=\mathbb R^d\otimes\mathcal Q_{\le L-1}$ in $L^2(E;\mathbb R^d)$.
For $f\in V'$, subtract $\nabla(q_0s)$, with $s$ chosen by the preceding
bijection, so that the residual field is divergence free.  Its normal trace
can next be removed by a harmonic polynomial gradient.  Here are the
finite-dimensional details of that assertion.

Boundary polynomial traces of degree at most $L$ have dimension
$\dim\mathfrak h_L=N_{d,L}+1$.  Indeed, every polynomial vanishing on the
ellipsoid is divisible by $q_0$: transform linearly to the unit sphere and
divide in the last coordinate by $|x|^2-1$.  The remainder has the form
$a(x')x_d+b(x')$.  Substitution of the two opposite square-root values of
$x_d$ for $|x'|<1$ makes both coefficients vanish.  The quotient has degree
at most $L-2$.  Since
$\nu=-\nabla q_0/|\nabla q_0|$, the map
\[
 h\bmod\mathbb R\longmapsto
       (\nabla h\cdot\nabla q_0)|_{\partial E}
\]
from $\mathfrak h_L/\mathbb R$ is injective by Neumann uniqueness.  Its
range lies in the space of polynomial boundary traces of degree at most $L$
with zero integral against $|\nabla q_0|^{-1}\,dS$.  This last space
also has dimension $N_{d,L}$, and the map is onto.  The trace of the
divergence-free residual lies in that space by the divergence theorem.
Subtracting the appropriate harmonic gradient therefore leaves a field
in $V'_0$, the divergence-free polynomial fields with zero normal trace.

Integration by parts gives the orthogonal decomposition
\begin{equation}\label{eq:ellipsoid-polynomial-hodge}
 V'=\nabla(q_0\mathcal Q_{\le L-2})\oplus\FF_L\oplus V'_0.
\end{equation}
In detail, the first summand is orthogonal to every divergence-free field
because its scalar potential vanishes on the boundary.  The last summand
is orthogonal to every gradient because both its divergence and normal trace
vanish.  These observations prove all orthogonality assertions.

For this calculation let
$\widetilde\Gamma_E=R_EP_\nabla E_E$ act on all vector fields, rather than
only on harmonic gradients.  It fixes the first summand of
\eqref{eq:ellipsoid-polynomial-hodge}: zero extension of $q_0s$ has gradient
equal to the zero-extended gradient.  It kills the last summand, whose zero
extension is divergence free.  If $(f_\alpha)$ is an orthonormal scalar basis
of $\mathcal Q_{\le L-1}$ in $L^2(E)$, Plancherel gives
\[
 \operatorname{Tr}_{V'}\widetilde\Gamma_E
 =\sum_{i,\alpha}\|P_\nabla(\chi_Ef_\alpha e_i)\|_2^2
 =\sum_\alpha\int_{\mathbb R^d}
      |\widehat{\chi_Ef_\alpha}|^2\,d\xi
 =\dim\mathcal Q_{\le L-1}.
\]
In the middle equality we used
$\sum_i|\xi\cdot e_i|^2/|\xi|^2=1$ for $\xi\ne0$. Thus each scalar
basis function contributes exactly one after summation over the
coordinate directions. Of the three subspaces in
\eqref{eq:ellipsoid-polynomial-hodge}, the last contributes zero and
the first contributes its dimension. The remaining contribution is
the one we wish to compute.
The gradient map on $q_0\mathcal Q_{\le L-2}$ is injective.  Subtracting the
trace of that summand therefore yields
\[
 T_L(E)=\binom{L+d-1}{d}-\binom{L+d-2}{d}=b_{d,L}.
\]
This argument works for every $d\ge2$, including the plane.  The ellipsoid
part of Theorem~\ref{thm:single-level} gives
$\Gamma_E\FF_L\subset\FF_L$, so \eqref{k:eq:inv} gives $H_L(E)=T_L(E)$.
This proves the four equivalences.

Finally, invariance of $U_L$ under $A_\Gamma$ is equivalent to invariance
under $\K_\Gamma^*$, and selfadjointness makes the complement reducing.
The restricted trace is $N_{d,L}/2-b_{d,L}=B_{d,L}$.  The equality criterion
of Theorem~\ref{thm:kyfan-compact} is exactly \eqref{k:eq:order}.  The field
criterion is equivalent because the intertwining map in
\eqref{k:eq:intertwine} identifies the finite-dimensional restrictions;
its polar unitary does so on these reducing subspaces as well.
\end{proof}

\begin{remark}
The first two quantities in \eqref{k:eq:three-deficits} cannot be discarded.
On a nonellipsoidal domain the invariance deficit $T_L-H_L$ is strictly
positive at every fixed $L$, whereas the volume deficit is identically zero
at $L=1$ and, in the plane, at every degree.  On an ellipsoid the volume and boundary trace deficits vanish, but the
ordered spectral deficit can remain positive.  Nor does subtraction of two cumulative trace inequalities imply
an inequality for individual shells.
\end{remark}

\section{The planar trace identity and equality for disks}\label{k:sec:planar}
In this section $d=2$. The connected smooth boundary is a Jordan curve, and $\Omega$ is its bounded simply connected interior. The fundamental solution is $g_2(z)=-(2\pi)^{-1}\log|z|$. The energy and jump formulas of Section~\ref{k:sec:energy} of Chapter~\ref{ch:bergman} hold on mean-zero densities, irrespective of logarithmic capacity. The single-level ellipse characterization was proved in Chapter~\ref{ch:rigidity}.  Here we prove the additional spectral symmetry and the stronger disk conclusion from equality in a Ky Fan inequality.

\subsection{The exact planar volume trace}
\begin{proposition}[Planar volume trace identity]\label{k:prop:planar-volume}
For every $L\ge1$, $T_L(\Omega)=b_{2,L}=L$, and consequently $\tau_\ell(\Omega)=1$ for every $\ell\ge1$.
\end{proposition}
\begin{proof}
Let $J=\left(\begin{smallmatrix}0&-1\\1&0\end{smallmatrix}\right)$ act on two-component vector fields. For every nonzero frequency $\xi$, the orthogonal projections onto $\mathbb R\xi$ and its perpendicular line sum to the identity. Hence
\[
 P_\nabla+J^tP_\nabla J=I,\qquad
 \Gamma_\Omega+J^t\Gamma_\Omega J=I.
\]
The second identity follows by zero extension and restriction, which commute with constant matrices. If $h$ is a harmonic polynomial,  $J\nabla h$ is a polynomial field with zero curl, because its curl is $\Delta h=0$. The polynomial Poincar\'e lemma gives a polynomial primitive of degree at most $\deg h$ (one can integrate along radial segments). Its Laplacian is zero because $\operatorname{div}(J\nabla h)=0$. Thus  $J\FF_L=\FF_L$; the reverse inclusion follows from $J^{-1}=-J$. Compressing the displayed identity to this $J$-invariant space and taking traces yields $2T_L=\dim\FF_L=2L$. Subtracting successive identities gives the shell assertion, with $T_0=0$.
\end{proof}

\begin{corollary}[Planar boundary equality]\label{k:thm:planar-boundary}
For every fixed $L\ge1$, $H_L(\Omega)=L$ if and only if $\Omega$ is an ellipse,
with circles included.
\end{corollary}
\begin{proof}
The preceding proposition gives $T_L=L$.  Equation~\eqref{k:eq:inv} and
the planar part of Theorem~\ref{thm:single-level} give the assertion.
\end{proof}

\subsection{Spectral symmetry, the disk, and smoothing}
\begin{lemma}[Planar spectral symmetry]\label{k:lem:planar-sym}
On $\mathscr H_0^*$ the spectrum of $\K^*$ is symmetric under $\lambda\mapsto-\lambda$, including multiplicities of nonzero eigenvalues.
\end{lemma}
\begin{proof}
Let $\cG(\Omega)$ be the real Hilbert space of gradients of harmonic $H^1(\Omega)$ functions with the $L^2(\Omega)$ metric. It is closed by the Poincar\'e inequality modulo constants and weak harmonicity. Let $\mathcal R\varphi=\nabla\mathcal S\varphi|_\Omega$ on $\mathscr H_0^*$. Green's formula gives $\mathcal R^*\mathcal R=A_\Gamma$. The map is surjective onto $\cG(\Omega)$: the weak Neumann data of a harmonic $H^1$ function lie in $H^{-1/2}$ and have mean zero, and applying $A_\Gamma^{-1}$ to those data gives a single-layer potential differing from the function by a constant. Thus $\mathcal U=\mathcal R A_\Gamma^{-1/2}$ is unitary onto $\cG(\Omega)$. By \eqref{k:eq:intertwine}, $\Gamma_\Omega$ preserves $\cG(\Omega)$ and $\Gamma_\Omega\mathcal U=\mathcal U A_\Gamma$. Consequently the mean-zero NP operator is unitarily equivalent to $I/2-\Gamma_\Omega|_{\cG(\Omega)}$.

On the simply connected planar domain a harmonic function has a harmonic conjugate, with gradient equal to $J$ times the original gradient (up to the choice of sign). This follows by integrating the closed one-form corresponding to  $J\nabla h$, and the primitive is in $H^1$ modulo constants by the Poincar\'e inequality. Therefore $J$ is unitary on $\cG(\Omega)$ and, by the projection identity in Proposition~\ref{k:prop:planar-volume},
\[
 J^t(I/2-\Gamma_\Omega)J=-(I/2-\Gamma_\Omega)\quad\text{on }\cG(\Omega).
\]
The two operators are unitarily equivalent, proving the symmetry.
\end{proof}

\begin{theorem}[Planar rigidity from equality in a Ky Fan inequality]\label{k:thm:planar-spectrum}
For every $L\ge1$,
\[
 F_{2,L}(\Gamma)=0\quad\Longleftrightarrow\quad \Omega\text{ is a disk}.
\]
\end{theorem}
\begin{proof}
We recall why the trace identity on $\FF_L$ alone cannot give the
conclusion. In the plane this trace for $K_\Omega$ is zero on every
domain under consideration. The hypothesis concerns the sum of the
largest positive eigenvalues, each of which is nonnegative.
The disk calculation in Section~\ref{k:sec:sphere} gives the converse. If $F_{2,L}=0$, nonnegativity and decreasing order imply that there are no positive mean-zero eigenvalues. By Lemma~\ref{k:lem:planar-sym} there are no negative ones either, and compact self-adjointness forces $\K^*|_{\mathscr H_0^*}=0$. For fixed $x\in\Gamma$, the kernel
\[
 k(x,y)=\frac{(x-y)\cdot\nu(x)}{2\pi |x-y|^2}
\]
extends continuously, indeed smoothly, to the diagonal. To see smoothness, in a local arclength parametrization $x=X(s)$, $y=X(t)$ both numerator and denominator vanish to order at least two in $s-t$; dividing by $(s-t)^2$ gives smooth functions, with nonzero denominator on the diagonal. Since integration against every smooth mean-zero function is zero, $k(x,y)$ is constant in $y$ for each $x$ (the operator output is smooth, so the annihilation holds pointwise). Its diagonal limit is $\kappa(x)/(4\pi)$ by the second-order expansion $X''(s)=-\kappa(X(s))\nu(X(s))$. Choose $x_0$ with $\kappa(x_0)\ne0$, which exists since a closed regular curve cannot be a straight line. The constant-kernel identity gives
\[
 (x_0-y)\cdot\nu(x_0)=\tfrac12\kappa(x_0)|x_0-y|^2\quad(y\in\Gamma).
\]
Completing the square places $\Gamma$ on the circle centered at $x_0-\nu(x_0)/\kappa(x_0)$ of radius $1/|\kappa(x_0)|$. A compact regular embedded curve contained in a circle is relatively open by the inverse function theorem and relatively closed by compactness, so it is the whole circle. Its bounded Jordan interior is the disk.
\end{proof}

\begin{proposition}[Planar spectral rigidity and smoothing]\label{k:prop:planar-weyl}
For a smooth planar Jordan boundary, $\K^*$ is smoothing and belongs to every Schatten ideal $\mathfrak S_p$, $p>0$, in the energy realization. For every $M>0$, its nonzero eigenvalues, listed by decreasing absolute value, are $O(j^{-M})$. In particular $\lim_{j\to\infty}j\lambda_j^+=0$ for every such curve. However,
\[
 \lim_{L\to\infty}F_{2,L}(\Gamma)=\operatorname{Tr}_{\mathscr H_0^*}(\K^*)_+\ge0,
\]
and equality holds exactly for circles. For every $p>0$,
\[
 \operatorname{Tr}_{\mathscr H^*}|\K^*|^p\ge 2^{-p},
 \qquad \operatorname{Tr}_{\mathscr H_0^*}|\K^*|^p\ge0,
\]
with equality in either case exactly for circles.
\end{proposition}
\begin{proof}
The diagonal argument just given proves that the kernel is $C^\infty$ on $\Gamma\times\Gamma$, since away from the diagonal there is no singularity. A smoothing operator maps $H^{-1/2}$ boundedly to $H^s$ for every $s$. On the compact one-dimensional boundary the inclusion $H^s\hookrightarrow H^{-1/2}$ has singular values $O(j^{-s-1/2})$, as is seen from Fourier series in periodic arclength coordinates. Composition with the bounded smoothing map gives the same upper bound for its singular values. Equivalent energy norms (Lemma~\ref{k:lem:energy}) preserve these rates by bounded isomorphisms and the singular-value ideal inequality. Taking $s$ arbitrarily large proves the assertion, including Schatten membership for all $p>0$; the finite-rank equilibrium contribution has no effect on the rates. By the spectral theorem the positive eigenvalues are summable, so their partial sums converge to the indicated trace. Its vanishing is equivalent to absence of positive eigenvalues, which characterizes circles by Theorem~\ref{k:thm:planar-spectrum}. The $p$-moments are sums of nonnegative absolute eigenvalue powers; on the full energy space one adds exactly $2^{-p}$. They reach their respective circular values precisely when the mean-zero operator vanishes. The theorem just proved gives the equality condition. For $0<p<1$ the notation $\mathfrak S_p$ refers to the usual Schatten quasi-norm.
\end{proof}
The order $-1$ symbol is identically zero in this dimension (the unique principal curvature cancels its directional curvature). In particular the positive Weyl coefficient inequality cannot have a rigid equality case in dimension two. The quotient $F_{2,L}/B_{2,L}$ is also undefined, since $B_{2,L}=0$. Proposition~\ref{k:prop:planar-weyl} is the appropriate replacement. For every nondisk $F_{2,L}\ge\lambda_1^+>0$ for all $L\ge1$, and the gap converges to a finite strictly positive limit, consistent with the scale $L^{d-2}=1$ in the plane.

\section{Weak majorization and Schatten comparisons}
\begin{theorem}[Weak majorization and moments]\label{k:thm:moment}
Let $a_j=\lambda_j^+(\K_\Gamma^*)$ and $b_j=\lambda_j^+(\K_{\mathbb S^{d-1}}^*)$, with equilibrium eigenvalues removed. Then $\sum_{j\le k}a_j\ge\sum_{j\le k}b_j$ for every $k\ge1$. For every $p>d-1$,
\begin{equation}\label{k:eq:moment}
 \operatorname{Tr}_{\mathscr H^*}|\K_\Gamma^*|^p\ge Z_d(p):=\operatorname{Tr}_{\mathscr H^*}|\K_{\mathbb S^{d-1}}^*|^p.
\end{equation}
Equality forces $a_j=b_j$ for every $j$ and no negative eigenvalues. The equality geometry is established in Chapter~\ref{ch:weyl}.
\end{theorem}
\begin{proof}
Theorem~\ref{k:thm:main-kyfan} already gives weak majorization;
interpolation between the prescribed indices is Lemma~\ref{lem:block-majorization}.
Theorem~\ref{thm:hinge-moments} gives the positive $p$-moment comparison
and the equality criterion for the positive sequences.
For $d\ge3$ the energy realization is unitarily conjugate to an order $-1$ pseudodifferential operator on the $m$-dimensional boundary; hence it is in $\mathfrak S_p$ for $p>m$ (see Corollary~\ref{cor:np-schatten-scale}). In $d=2$ it is smoothing and belongs to all $\mathfrak S_p$, $p>0$, as proved in Section~\ref{k:sec:planar}. Adding the common equilibrium eigenvalue and the nonnegative negative-eigenvalue moments gives \eqref{k:eq:moment}. If equality holds, the positive moment comparison is an equality and
the negative contribution vanishes.  The equality statement of
Theorem~\ref{thm:hinge-moments} therefore gives equality of the positive
sequences, with multiplicity, and absence of negative eigenvalues.
\end{proof}
For $d=2$ the circular moment is $Z_2(p)=2^{-p}$ (including $1/2$). For $d\ge3$ the spherical moment (including $1/2$) is explicitly
\[
 Z_d(p)=\left(\frac{d-2}{2}\right)^p\sum_{\ell=0}^\infty\frac{(\ell+d-3)!}{\ell!(d-2)!(2\ell+d-2)^{p-1}}.
\]
Writing the sum using even or odd integers as appropriate gives
\begin{align*}
 Z_3(p)&=2^{-p}(1-2^{1-p})\zeta(p-1),\\
 Z_4(p)&=2^{-p}\zeta(p-2),\\
 Z_5(p)&=\frac{(3/2)^p}{24}\big[(1-2^{3-p})\zeta(p-3)-(1-2^{1-p})\zeta(p-1)\big],\\
 Z_6(p)&=\tfrac1{12}\big[\zeta(p-4)-\zeta(p-2)\big].
\end{align*}
For instance, in $d=5$ put $q=2\ell+3$, so $h_{5,\ell}=q(q^2-1)/24$ and $\lambda_\ell=3/(2q)$; the omitted odd integer $1$ has zero weight. In $d=6$ put $k=\ell+2$, giving $h_{6,\ell}=(2k)(k+1)k(k-1)/24=k^2(k^2-1)/12$ and $\lambda_\ell=1/k$. The inequality for $L=1$ yields $\lambda_1^+\ge(d-2)/(2d)$. Schatten norms here refer to the energy realization, not to the singular values of the generally non-self-adjoint realization on unweighted $L^2$.

\begin{corollary}[Singular-value dominance]\label{k:cor:singdominance}
In the mean-zero energy realizations,
\[
 \sum_{j=1}^k s_j(\K_{\mathbb S^{d-1}}^*)\le
 \sum_{j=1}^k s_j(\K_\Gamma^*)\qquad(k\ge1).
\]
The same conclusion holds in the full energy realizations. In particular, for each $n$ and each unitarily invariant norm on $M_n(\mathbb C)$, the diagonal matrices formed from the first $n$ singular values obey the corresponding norm comparison.
\end{corollary}
\begin{proof}
On the sphere all reduced eigenvalues are nonnegative. On a general
domain arranging the absolute values of the eigenvalues in decreasing
order can only increase each entry of the positive list, with the
convention of Chapter~\ref{ch:spectral} if that list is finite.
Theorem~\ref{k:thm:main-kyfan} therefore gives the desired comparison.

When we restore the equilibrium eigenvalue $1/2$ to both lists, the
new sum of the first $k$ entries is the larger of two numbers. Either
we retain the previous $k$ entries, or we retain the first $k-1$ and
add $1/2$. The two previous partial-sum inequalities give the new one.
Applying Theorem~\ref{k:thm:fan-dominance} to the first $n$ entries
proves the assertion for unitarily invariant norms.
\end{proof}

\section{A quantitative inequality for the largest positive eigenvalue}
\topicmark{neumann-poincare-operator-largest-positive-eigenvalue}
\topicmark{newtonian-potential-hessian-defect}
The trace identity at degree one yields not only the sharp lower bound for
$\lambda_1^+$ but also a remainder involving the Hessian of the Newtonian
potential. All norms of boundary operators in this section refer to the
mean-zero single-layer energy space.

\begin{theorem}[Newtonian Hessian remainder]\label{thm:iso-hessian}
Under the standing assumptions, let $d\ge2$, $V=|\Omega|$,
$U_\Omega=N\chi_\Omega$ (with the logarithmic kernel in dimension two), and
$a_d=(d-2)/(2d)$. Then
\begin{equation}\label{eq:iso-hessian}
 \boxed{\begin{aligned}
 \lambda_1^+(\K_\Gamma^*)&\ge a_d+
 \frac{1}{(d-1)V}\int_\Omega
 \left|\nabla^2U_\Omega+\frac1dI\right|_F^2\,dx .
 \end{aligned}}
\end{equation}
Here $|\cdot|_F$ is the Frobenius norm. In particular,
$\lambda_1^+(\K_\Gamma^*)\ge a_d$, with equality in this latter bound if
and only if $\Omega$ is a ball. The same lower bound with remainder holds
for the operator norm of the reduced NP operator, with the same spherical
equality case for the bound $a_d$.
\end{theorem}
\begin{proof}
The main point is to use the known trace on the constant fields twice.
It gives their average energy, and it also enables us to estimate the
sum of the squares of the deviations from that average. We first obtain
a quadratic inequality for the operator.
Put $T=K_\Omega$ on $\cG(\Omega)$ and let $c$ be its largest positive
eigenvalue, taking $c=0$ if there is none. Since $0\le\Gamma_\Om\le I$,
the spectrum of $T$ lies in $[-\tfrac12,c]$. The scalar inequality
$(c-x)(x+\tfrac12)\ge0$ on this interval yields, by the spectral theorem,
\[
 (cI-T)(T+\tfrac12I)\ge0,
 \qquad T^2\le(c-\tfrac12)T+\tfrac c2 I.
\]
Let $P_1$ be the orthogonal projection onto $\FF_1$, the $d$-dimensional
space of constant fields. Proposition~\ref{h:prop:depolarization} gives
$\Tr(P_1T)=da_d$. Taking the compressed trace in the preceding inequality
and subtracting the linear and constant terms of $(T-a_dI)^2$, we find
\begin{align*}
 \Tr(P_1(T-a_dI)^2P_1)
 &\le d\bigl((c-\tfrac12)a_d+\tfrac c2-a_d^2\bigr)\\
 &=d(c-a_d)(a_d+\tfrac12)=(d-1)(c-a_d).
\end{align*}
The identity $\Gamma_\Omega e=-\nabla^2U_\Omega e$ on constant fields
and the orthonormal basis $e_i/\sqrt V$ of $\FF_1$ identify the left side as
\[
 \sum_{i=1}^d\left\|(T-a_dI)\frac{e_i}{\sqrt V}\right\|_{L^2(\Omega)}^2
 =\frac1V\int_\Omega\left|\nabla^2U_\Omega+\frac1dI\right|_F^2\,dx.
\]
This proves \eqref{eq:iso-hessian}. If $c=a_d$, the Hessian is the
constant matrix $-I/d$, so Theorem~\ref{thm:single-level} implies that
$\Omega$ is an ellipsoid. In its principal coordinates the depolarization
factors $D_i$ in \eqref{h:eq:depol} all equal $1/d$. The integral formula
there shows that $D_i>D_j$ whenever the semiaxis $\ell_i<\ell_j$:
the common positive weight multiplies $1/(\ell_i^2+s)$ and
$1/(\ell_j^2+s)$, respectively. Thus the semiaxes are all equal.
Conversely, the spherical eigenvalues in \eqref{k:eq:sphereev} (and the
reduced zero operator on a disk) give equality. Finally, the operator norm
is at least $c$ and equals $a_d$ on balls.
\end{proof}

There are two quite different reasons why the matrix
$M(x)=-\nabla^2U_\Omega(x)$ may differ from $I/d$. It may vary
with $x$, or its mean may be anisotropic. Writing
$\overline M=\mathbf P_\Omega$ and integrating the square of
\[
             M(x)-I/d=(M(x)-\overline M)+(\overline M-I/d)
\]
separates the two contributions, since the first parenthesis has
mean zero. On an ellipsoid only the second contribution remains.
We give the operator form of this observation.

\begin{corollary}[Invariance and anisotropy remainders]\label{cor:iso-decomp}
With $T=K_\Omega$, set $Y_1=(I-P_1)TP_1$ and let $\mathbf P_\Omega$ be
the normalized depolarization matrix of Proposition~\ref{h:prop:depolarization}.
Then
\begin{equation}\label{eq:iso-decomp}
 \boxed{\begin{aligned}
 (d-1)(\lambda_1^+(\K_\Gamma^*)-a_d)
 &\ge \|Y_1\|_{\mathfrak S_2}^2
       +\left|\mathbf P_\Omega-\frac1dI\right|_F^2 .
 \end{aligned}}
\end{equation}
The sum on the right equals the normalized Hessian integral in
\eqref{eq:iso-hessian}; it vanishes precisely on balls.
\end{corollary}
\begin{proof}
Split $(T-a_dI)P_1$ into its orthogonal range components
$(I-P_1)TP_1$ and $P_1(T-a_dI)P_1$. The latter is represented on
$\FF_1$ by $I/d-\mathbf P_\Omega$. The squared Hilbert--Schmidt norms
therefore add to the compressed trace in the preceding proof.
\end{proof}
\begin{remark}
In dimension three \eqref{eq:iso-hessian} reads
\[
 \lambda_1^+(\K_\Gamma^*)\ge\frac16+
 \frac1{2|\Omega|}\int_\Omega
 \left|\nabla^2U_\Omega+\frac13I\right|_F^2\,dx.
\]
The remainder is scale invariant and requires no convexity assumption.
A quantitative estimate of this remainder in terms of a geometric
asymmetry is a separate question, discussed in the Epilogue.
\end{remark}

\section{Convex spectral functions and regularized determinants}
\topicmark{weak-majorization-convex-spectral-functions}
\topicmark{regularized-fredholm-determinant}
In the following let $Q_\Gamma$ denote $|\K_\Gamma^*|$ on the reduced
energy space, and let $Q_{\mathrm{sph}}$ denote the corresponding spherical
operator. 

\begin{theorem}[Isoperimetric inequalities for convex spectral functions]\label{thm:iso-convex}
Let $\phi:[0,\infty)\to[0,\infty)$ be a finite nondecreasing convex
function with $\phi(0)=0$. Then
\begin{equation}\label{eq:iso-convex}
 \Tr\phi(Q_\Gamma)\ge \Tr\phi(Q_{\mathrm{sph}}),
\end{equation}
where infinite traces are allowed. If $\phi$ is strictly convex and both
traces are finite, equality holds if and only if $\Gamma$ is a hypersphere.
The same statements hold on the full energy spaces.
\end{theorem}
\begin{proof}
Write $u_j=s_j(\K_\Gamma^*)$ and $v_j=s_j(\K_{\mathbb S^{d-1}}^*)$,
with equilibrium eigenvalues omitted. Corollary~\ref{k:cor:singdominance}
gives $v\prec_w u$. Thus $R_u(t)=\sum_j(u_j-t)_+\ge R_v(t)$ for
$t>0$, by the variational formula for the Riesz mean in
Theorem~\ref{thm:hinge-moments}. Convexity gives the representation
\[
 \phi(x)=b x+\int_{(0,\infty)}(x-t)_+\,d\mu(t),
 \qquad b=\phi'_+(0)\ge0,
\]
where $\mu$ is the nonnegative distributional second derivative of $\phi$
on $(0,\infty)$. Tonelli's theorem, together with weak majorization for
the linear term (which is omitted if $b=0$), proves the inequality.

We explain the role of strict convexity in the equality case. If $\mu$
vanished on an open interval, the derivative of $\phi$ would be constant
there and $\phi$ would be affine on that interval.
If $\phi$ is strictly convex, $\mu$ assigns positive mass to every
nonempty open interval in $(0,\infty)$. Equality of the finite traces
therefore implies $R_u(t)=R_v(t)$ for every $t>0$, by continuity and
nonnegativity of their difference. Taking right derivatives gives equality
of the singular-value counting functions. In $d\ge3$ this implies equality
of a finite Schatten moment for any $p>d-1$, so
Theorem~\ref{k:cor:moment-rigidity} gives spherical rigidity. In $d=2$ the
reduced spherical operator vanishes, and equality of singular values gives
the disk by Theorem~\ref{k:thm:planar-spectrum}. Conversely spheres give
equality. The full spaces have the same additional equilibrium contribution
$\phi(1/2)$, proving the final assertion.
\end{proof}

\begin{corollary}[Weighted resolvent and determinant inequalities]\label{cor:iso-det}
For real $q>d-1$, $q>1$, and $0<r<2$,
\[
 \Tr\bigl(Q_\Gamma^q(I-rQ_\Gamma)^{-1}\bigr)
 \ge \Tr\bigl(Q_{\mathrm{sph}}^q(I-rQ_{\mathrm{sph}})^{-1}\bigr).
\]
For an integer $q>d-1$, $q\ge2$, the regularized Fredholm determinant satisfies
\begin{equation}\label{eq:iso-det}
 \boxed{\det{}_q(I-rQ_\Gamma)\le\det{}_q(I-rQ_{\mathrm{sph}}).}
\end{equation}
In both inequalities equality holds precisely on hyperspheres, and the
same statements hold on the full energy spaces.
\end{corollary}
\begin{proof}
The spectral bounds give $0\le Q_\Gamma\le I/2$ and the same for the
sphere. The functions
\[
 x\longmapsto\frac{x^q}{1-rx},\qquad
 \phi_{q,r}(x)=-\log(1-rx)-\sum_{k=1}^{q-1}\frac{(rx)^k}{k}
             =\sum_{k=q}^\infty\frac{(rx)^k}{k}
\]
(the latter for integral $q$) are strictly convex and nondecreasing on
$[0,1/2]$, vanish at zero, and are $O(x^q)$ there. They can be extended
strictly convexly and nondecreasingly to $[0,\infty)$, for instance by
matching the value and first derivative at $1/2$ and adding a positive
quadratic term to the right. The corresponding traces are finite by the
Schatten membership already established. By the defining eigenvalue product
of the regularized determinant,
\[
 \log\det{}_q(I-rQ_\Gamma)=-\Tr\phi_{q,r}(Q_\Gamma).
\]
Every factor is positive since $r<2$. Apply Theorem~\ref{thm:iso-convex}
and exponentiate, reversing the inequality because of the minus sign.
\end{proof}

% ============================================================================
% Chapter 8
% ============================================================================
\chapter{Weyl Asymptotics and Spectral Geometry of the Neumann--Poincar\'e Operator}
\chaptermark{Weyl Asymptotics and Spectral Geometry}
\label{ch:weyl}

In Chapter~\ref{ch:kyfan} we considered equality in a Ky Fan inequality
for a fixed $L$. We now ask what happens if equality holds for an
unbounded sequence of degrees. When $d\ge3$, we shall show that the
ratio of the two sums has a limit as $L$ tends to infinity and compute
it in terms of the principal curvatures of $\Gamma$. In particular,
equality along even a subsequence determines this limit. The geometric
inequality proved below shows that the limiting value one is attained
only on a sphere. We shall also use this conclusion to determine the
case of equality in the Schatten inequalities.
\topicmark{weyl-law-signed}\topicmark{curvature-positive-weyl-functional}

Except for the explicitly stated planar clauses, assume $d\ge3$ and
write $m=d-1\ge2$.  The connected boundary $\Gamma$ is smooth, the normal is
outward, and the shape operator is $A=d\nu$.  Thus a sphere of radius $r$
has principal curvatures $1/r$.  Let $\omega_j=|\mathbb S^j|$.

\section{The curvature functional and the principal symbol}
Let $\kappa_1(x),\ldots,\kappa_m(x)$ be the principal curvatures of $\Gamma$, let $H=m^{-1}\sum_i\kappa_i$, and let $\mathrm{II}(X,Y)=\langle AX,Y\rangle$. In principal coordinates on the unit cosphere, put
\begin{equation}\label{k:eq:q}
 q(x,\theta)=\operatorname{tr} A(x)-\mathrm{II}_x(\theta^\sharp,\theta^\sharp)
 =\sum_{i=1}^m\kappa_i(x)(1-\theta_i^2).
\end{equation}
Here $\theta^\sharp$ denotes the tangent vector obtained from $\theta$ using the induced metric. Define the scale-invariant functional
\begin{equation}\label{k:eq:W}
 \mathcal W_m^+(\Gamma)=\int_\Gamma\int_{S_x^*\Gamma}[q(x,\theta)]_+^m\,d\theta\,dS_x,
\end{equation}
where $[t]_+=\max\{t,0\}$ and $\,d\theta$ is the standard fiberwise spherical measure.

For instance, in the direction of the $i$th principal vector the
quantity $q$ is the sum of all the principal curvatures except
$\kappa_i$. Under a dilation of factor $r$, this sum is divided by
$r$, whereas the surface element is multiplied by $r^m$. This accounts
for the exponent $m$ in \eqref{k:eq:W}. The reason for retaining the
positive part of $q$ will become clear from the symbol formula.

On a surface in three-dimensional space, write
$\theta=(\cos t,\sin t)$ in principal coordinates. Then
\[
        q(x,\theta)=\kappa_1\sin^2t+\kappa_2\cos^2t .
\]
At a saddle point the sign changes as the direction turns. In
particular, taking the positive part after averaging in $t$ would
discard some of the positive directions. For a sphere of radius
$R$ every direction gives $1/R$, and the two integrations in
\eqref{k:eq:W} give $2\pi\cdot4\pi R^2/R^2=8\pi^2$.

\begin{lemma}\label{k:lem:symbol}
The operator $\K_\Gamma^*$ is a classical pseudodifferential operator of order $-1$. Its principal symbol in the curvature convention above is
\begin{equation}\label{k:eq:symbol}
 p_{-1}(x,\xi)=\frac{1}{4|\xi|}\left(\operatorname{tr}A(x)-\frac{\mathrm{II}_x(\xi^\sharp,\xi^\sharp)}{|\xi|^2}\right).
\end{equation}
\end{lemma}
\begin{proof}
Fix a point and choose Euclidean coordinates so that it is the origin, its outward normal is $e_{m+1}$, and its tangent coordinates are orthonormal principal coordinates. Locally the hypersurface is the graph
\[
 y=(z,f(z)),\qquad f(z)=-\frac12\sum_{i=1}^m\kappa_i z_i^2+O(|z|^3).
\]
The leading homogeneous kernel of \eqref{k:eq:np} at this point, including the surface measure factor, is
\[
 \frac{1}{2\omega_m}\sum_{i=1}^m\kappa_i\frac{z_i^2}{|z|^{m+1}}.
\]
Its degree is $1-m$, corresponding to pseudodifferential order $-1$. The smooth graph expansion gives the usual classical conormal kernel expansion, with successive terms of lower order. We compute its leading Fourier transform in the convention $\widehat u(\xi)=\int e^{-iz\cdot\xi}u(z)\,dz$.

The Riesz kernel formula gives, in the sense of tempered distributions,
\[
 \widehat{|z|^{-(m-1)}}=a_m|\xi|^{-1},\qquad
 a_m=\frac{2\pi^{(m+1)/2}}{\Gamma((m-1)/2)}=\frac{m-1}{2}\omega_m.
\]
Using
\[
 (m-1)\frac{z_i^2}{|z|^{m+1}}=|z|^{-(m-1)}-\partial_{z_i}\big(z_i|z|^{-(m-1)}\big),
\]
we find, away from $\xi=0$,
\[
 \widehat{\frac{z_i^2}{|z|^{m+1}}}
 =\frac{a_m}{m-1}\left(|\xi|^{-1}-\xi_i^2|\xi|^{-3}\right).
\]
Multiplication by $\kappa_i/(2\omega_m)$ and summation prove \eqref{k:eq:symbol} at the chosen point. Its invariant form holds at every point.
\end{proof}

By Lemma~\ref{k:lem:energy}, $\mathcal S$ is positive elliptic and invertible and $\K^*$ is self-adjoint in the energy inner product. Plemelj symmetrization is the identity $\mathcal S\K^*=\K\mathcal S$. Equivalently,
\[
 P=\mathcal S^{1/2}\K^*\mathcal S^{-1/2}
\]
is a compact self-adjoint classical operator of order $-1$ on $L^2(\Gamma)$, by elliptic complex powers and pseudodifferential composition. The conjugation is unitary from the energy space onto $L^2$, and the scalar leading symbols of the conjugating factors cancel, so that $\sigma_{-1}(P)=p_{-1}$. Nonzero eigenfunctions are smooth by the order $-1$ regularity gain, so the nonzero eigenvalues also agree with those of the usual $L^2$ realization of $\K^*$.

\section{Weyl asymptotics for positive and negative eigenvalues}
\begin{proposition}[Signed Weyl law]\label{k:prop:signed}
For $t>0$, let $n_+(t)$ count the positive eigenvalues of $\K^*$ greater than $t$, omitting $1/2$. Then
\begin{equation}\label{k:eq:count}
 \lim_{t\downarrow0}t^m n_+(t)=D_+(\Gamma),\qquad
 D_+(\Gamma)=\frac{\mathcal W_m^+(\Gamma)}{m(2\pi)^m4^m}.
\end{equation}
If $D_+(\Gamma)>0$, then
\begin{equation}\label{k:eq:weyl}
 \lambda_j^+(\K^*)=D_+(\Gamma)^{1/m}j^{-1/m}+o(j^{-1/m}).
\end{equation}
\end{proposition}
\begin{proof}
Apply the signed Birman--Solomyak Weyl law for self-adjoint negative-order classical pseudodifferential operators on a closed manifold (see \cite{h:BS,h:Ponge}, in particular \cite[Theorem 6.1]{h:Ponge}). For an order $-1$ operator on an $m$-dimensional manifold the positive counting coefficient is
\[
 \frac{1}{m(2\pi)^m}\int_\Gamma\int_{S_x^*\Gamma}(p_{-1}(x,\theta)_+)^m\,d\theta\,dS_x.
\]
To see how the factor $1/m$ enters, fix a unit covector $\theta$.
The inequality $p_{-1}(x,r\theta)>1$ holds for
$0<r<p_{-1}(x,\theta)$ when $p_{-1}(x,\theta)>0$, and for no $r>0$
otherwise. Integrating $r^{m-1}$ over this interval gives
$[p_{-1}(x,\theta)]_+^m/m$. On the unit cosphere the symbol is $q/4$
by Lemma~\ref{k:lem:symbol}. Removing the equilibrium eigenvalue changes
the counting function by at most one, which proves \eqref{k:eq:count}.

For clarity, suppose $D_+=D_+(\Gamma)>0$ and fix $0<\eps<D_+$. Put
$t_\pm=((D_+\pm\eps)/j)^{1/m}$. By \eqref{k:eq:count},
$n_+(t_\pm)/j\to D_+/(D_+\pm\eps)$. For sufficiently large $j$ we
therefore have $n_+(t_+)<j<n_+(t_-)$. In terms of the ordered
eigenvalues this means $t_-<\lambda_j^+\le t_+$. Multiplying by
$j^{1/m}$ and then letting $\eps$ tend to zero proves \eqref{k:eq:weyl}.
\end{proof}

\begin{corollary}[The Schatten scale]\label{cor:np-schatten-scale}
For $d\ge3$, in the energy realization,
\[
 s_j(\K_\Gamma^*)=O(j^{-1/m}),\qquad
 \K_\Gamma^*\in\mathfrak S_{m,\infty}\cap
                    \bigcap_{p>m}\mathfrak S_p.
\]
Here $\mathfrak S_{m,\infty}$ means
$\sup_{j\ge1}j^{1/m}s_j<\infty$.  The same statements hold for $K_\Omega$,
and for $B_\Omega=2K_\Omega$ with the corresponding factor two.
\end{corollary}
\begin{proof}
The symmetrized order $-1$ operator $P$ maps $L^2(\Gamma)$ boundedly into
$H^1(\Gamma)$.  The inclusion $H^1(\Gamma)\hookrightarrow L^2(\Gamma)$
has singular values $O(j^{-1/m})$, by the standard Laplace--Beltrami
spectral estimate on the compact $m$-manifold.  Factoring $P$ through this
inclusion and using the singular-value ideal inequality gives the bound.
Summing $j^{-p/m}$ proves the stated Schatten membership.  Unitary
conjugation and $B_\Omega=2K_\Omega$ give the remaining assertions.
\end{proof}

\section{The sharp geometric inequality}
If all principal curvatures were positive everywhere, one could use
the Gauss map on the whole boundary. We have made no convexity
assumption. We first show that the portion where all curvatures are
positive already supplies the lower bound needed for the argument.

\begin{lemma}[Gauss map on the strictly elliptic part]\label{k:lem:gauss}
Let $E=\{x\in\Gamma:A(x)>0\}$ and $G=\det A=\prod_i\kappa_i$. Then
\begin{equation}\label{k:eq:gauss}
 \int_E G(x)\,dS_x\geq\omega_m.
\end{equation}
\end{lemma}
\begin{proof}
For each $v\in\mathbb S^m$, let $x_v$ maximize the height function $x\mapsto x\cdot v$ on $\overline\Omega$. Such a point exists by compactness of $\overline\Omega$ and necessarily lies on $\Gamma$. Its outward normal is $v$, since the entire domain lies in the supporting half-space $\{x:x\cdot v\leq x_v\cdot v\}$. The Hessian of the height function restricted to the tangent space at $x_v$ is $-\mathrm{II}_{x_v}$: indeed the normal component of the ambient acceleration of a surface curve is $-\mathrm{II}(X,X)\nu$. Thus $A(x_v)\geq0$. If $v$ is a regular value of the Gauss map $\nu:\Gamma\to\mathbb S^m$, then $d\nu(x_v)=A(x_v)$ is invertible and hence positive definite. In particular, $x_v\in E$.

Sard's theorem shows that almost every $v$ is a regular value. For almost every $v$, consequently, $\#(E\cap\nu^{-1}(v))\geq1$. The area formula, applied to the restriction of the smooth Gauss map to the measurable set $E$, yields
\[
 \int_E G\,dS=\int_E|\det d\nu|\,dS
 =\int_{\mathbb S^m}\#(E\cap\nu^{-1}(v))\,dv\geq\omega_m.
\]
Notice that no convexity, topological degree assumption, or global injectivity of the Gauss map has been used.
\end{proof}

\begin{theorem}[Geometric inequality and equality case]\label{k:thm:geom}
For every connected smooth boundary $\Gamma$ as above with $d\ge3$,
\begin{equation}\label{k:eq:geom}
 \boxed{\mathcal W_m^+(\Gamma)\geq(m-1)^m\omega_{m-1}\omega_m.}
\end{equation}
Equality holds if and only if $\Gamma$ is a hypersphere.
\end{theorem}
\begin{proof}
We first average over the directions at a fixed point. We then integrate
only over the part of the surface considered in Lemma~\ref{k:lem:gauss}.
In the equality case we must also explain why this part exhausts the
surface.

\medskip\noindent\textbf{Step 1: Pointwise estimate.}
For $x\in E$ all the principal curvatures are positive, and $q(x,\theta)>0$ because $m\geq2$. The average of $\theta_i^2$ on the unit cosphere is $1/m$. Consequently,
\[
 \frac{1}{\omega_{m-1}}\int_{S_x^*\Gamma}q(x,\theta)\,d\theta=(m-1)H(x).
\]
By Jensen's inequality for the convex function $s\mapsto s^m$ on $[0,\infty)$,
\begin{equation}\label{k:eq:jensen}
 \int_{S_x^*\Gamma}q(x,\theta)^m\,d\theta\geq\omega_{m-1}(m-1)^m H(x)^m.
\end{equation}
The arithmetic--geometric mean inequality for the positive principal curvatures gives
\begin{equation}\label{k:eq:agm}
 H(x)^m\geq G(x),\qquad x\in E,
\end{equation}
with equality exactly when all the principal curvatures coincide at $x$.

\medskip\noindent\textbf{Step 2: Global inequality.}
The integrand in \eqref{k:eq:W} is nonnegative everywhere. Restricting the integral to $E$, then using \eqref{k:eq:jensen}, \eqref{k:eq:agm} and Lemma~\ref{k:lem:gauss}, gives
\begin{align}
 \mathcal W_m^+(\Gamma)&\geq\int_E\int_{S_x^*\Gamma}q(x,\theta)^m\,d\theta\,dS_x\notag\\
 &\geq\omega_{m-1}(m-1)^m\int_E H^m\,dS\notag\\
 &\geq\omega_{m-1}(m-1)^m\int_E G\,dS\notag\\
 &\geq\omega_{m-1}\omega_m(m-1)^m.\label{k:eq:chain}
\end{align}
For a sphere of radius $r$, $q=(m-1)/r$ and $|\Gamma|=r^m\omega_m$, so the right-hand side of \eqref{k:eq:chain} is attained.

\medskip\noindent\textbf{Step 3: Rigidity.}
Assume equality in \eqref{k:eq:geom}. All inequalities in \eqref{k:eq:chain} are then equalities. In particular,
\[
 \int_E(H^m-G)\,dS=0.
\]
The integrand is continuous and nonnegative on the open set $E$; therefore it vanishes pointwise on $E$. By the equality condition in \eqref{k:eq:agm}, $A(x)=\kappa(x)I$ for every $x\in E$, with $\kappa(x)>0$.

By Lemma~\ref{k:lem:gauss}, $E$ is nonempty. Let $U$ be one of its connected components. The Codazzi identity $(\nabla_X A)Y=(\nabla_Y A)X$ becomes
\[
 (X\kappa)Y=(Y\kappa)X.
\]
Since $m\geq2$, taking $Y$ perpendicular to each nonzero tangent vector $X$ and taking the inner product with $Y$ gives $X\kappa=0$. Thus $\kappa$ is a constant $c>0$ on $U$.

By continuity of the shape operator, $A=cI$ on the closure of $U$ relative to $\Gamma$. Hence $\overline U\subset E$. Connected components are closed relative to their ambient space, so $\overline U=U$. They are also open in $E$ because $E$ is an open subset of a smooth manifold. Thus $U$ is both open and closed in the connected manifold $\Gamma$, and $U=\Gamma$.

Let $X:\Gamma\to\mathbb R^{m+1}$ denote the inclusion map. From $d\nu=c\,dX$, it follows that $d(X-c^{-1}\nu)=0$. Connectedness gives a fixed $a\in\mathbb R^{m+1}$ with $X-c^{-1}\nu=a$. Therefore $|X-a|=c^{-1}$ on $\Gamma$. The image is an open subset of the sphere of radius $c^{-1}$ centered at $a$ by the inverse function theorem, since the tangent spaces coincide. It is also closed by compactness. The sphere is connected, so this image is the entire sphere. This proves the equality characterization.
\end{proof}

\section{The sharp positive Weyl coefficient}
\begin{theorem}[Sharp positive Weyl coefficient inequality]\label{k:thm:weyl}
For a bounded connected domain with connected smooth boundary in dimension $d\ge3$, the limit
\begin{equation}
 C_+(\Gamma)=\lim_{j\to\infty}j^{1/m}\lambda_j^+(\K_\Gamma^*)
\end{equation}
exists and satisfies
\begin{equation}\label{k:eq:Cineq}
 \boxed{C_+(\Gamma)\geq \frac{m-1}{4}\left(\frac{2}{m!}\right)^{1/m}.}
\end{equation}
Equality holds if and only if $\Gamma$ is a hypersphere. More precisely,
\begin{equation}\label{k:eq:ratio}
 \boxed{\lim_{L\to\infty}\frac{F_{d,L}(\Gamma)}{B_{d,L}}
 =\left(\frac{\mathcal W_m^+(\Gamma)}{(m-1)^m\omega_{m-1}\omega_m}\right)^{1/m}\geq1.}
\end{equation}
\end{theorem}

\begin{proof}[Proof of Theorem~\ref{k:thm:weyl}]
Theorem~\ref{k:thm:geom} implies $D_+(\Gamma)>0$, and Proposition~\ref{k:prop:signed} gives
\begin{equation}\label{k:eq:C}
 C_+(\Gamma)=\left(\frac{\mathcal W_m^+(\Gamma)}{m(2\pi)^m4^m}\right)^{1/m}.
\end{equation}
In particular there are infinitely many positive eigenvalues. Using the sphere area formula $\omega_k=2\pi^{(k+1)/2}/\Gamma((k+1)/2)$ and the duplication formula for the Gamma function gives
\[
 \frac{\omega_{m-1}\omega_m}{m(2\pi)^m}=\frac{2}{m!}.
\]
Combining this identity with Theorem~\ref{k:thm:geom} proves \eqref{k:eq:Cineq}, including its equality characterization.

We now sum the asymptotic formula \eqref{k:eq:weyl} over $j$. The coefficient
$C_+(\Gamma)$ is independent of the summation index. For the remaining
factor $j^{-1/m}$, comparison with the integral of $x^{-1/m}$ gives
\[
 \sum_{j=1}^N j^{-1/m}=\frac{m}{m-1}N^{(m-1)/m}+O(1).
\]
If $r_j=o(j^{-1/m})$, then for each $\varepsilon>0$ there is $J$ such that $|r_j|\leq\varepsilon j^{-1/m}$ for $j\geq J$. Therefore
\[
 \left|\sum_{j=1}^N r_j\right|\leq\sum_{j=1}^{J-1}|r_j|+\varepsilon\sum_{j=J}^N j^{-1/m}
 =O_J(1)+O(\varepsilon N^{(m-1)/m}).
\]
Dividing by $N^{(m-1)/m}$ and then letting $N\to\infty$ and $\varepsilon\downarrow0$ shows that this remainder sum is $o(N^{(m-1)/m})$. Consequently,
\begin{equation}\label{k:eq:partial}
 \sum_{j=1}^N\lambda_j^+(\K^*)=\frac{m}{m-1}C_+(\Gamma)N^{(m-1)/m}+o(N^{(m-1)/m}).
\end{equation}
Substitute $N=N_{d,L}$ and use \eqref{k:eq:Nasym} to obtain
\[
 F_{d,L}(\Gamma)=\frac{m}{m-1}\left(\frac{2}{m!}\right)^{(m-1)/m}C_+(\Gamma)L^{m-1}+o(L^{m-1}).
\]
The same formula on the sphere, together with \eqref{k:eq:sphereF} and \eqref{k:eq:C}, gives
\[
 \lim_{L\to\infty}\frac{F_{d,L}(\Gamma)}{B_{d,L}}
 =\frac{C_+(\Gamma)}{C_+(\mathbb S^m)}
 =\left(\frac{\mathcal W_m^+(\Gamma)}{(m-1)^m\omega_{m-1}\omega_m}\right)^{1/m}.
\]
Theorem~\ref{k:thm:geom} completes the proof.
\end{proof}

\section{Spherical rigidity from infinitely many Ky Fan equalities}
For a fixed $L$ we saw in Chapter~\ref{ch:kyfan} that it matters
where the eigenvalues belonging to $\FF_L$ occur in the ordered
list. Suppose now that equality holds at arbitrarily large degrees.
There may be long intervals between these degrees. Nevertheless,
\eqref{k:eq:ratio} determines the limiting quotient on every
subsequence, however sparse. This enables us to dispense with the
ordering problem on individual ellipsoids.

\begin{theorem}[Rigidity from infinitely many equalities]\label{k:thm:rigidity}
Let $\Omega\subset\mathbb R^d$, $d\geq2$, be a bounded domain with connected $C^\infty$ boundary $\Gamma$. The following conditions are equivalent:
\begin{enumerate}
\item There exists a sequence of integers $L_k\to\infty$ such that $F_{d,L_k}(\Gamma)=B_{d,L_k}$.
\item $\Gamma$ is a hypersphere, up to translation and scaling.
\item $F_{d,L}(\Gamma)=B_{d,L}$ for every integer $L\geq1$.
\item If $d\ge3$, $\displaystyle\lim_{L\to\infty}F_{d,L}(\Gamma)/B_{d,L}=1$; if $d=2$, $\displaystyle\lim_{L\to\infty}F_{2,L}(\Gamma)=0$.
\end{enumerate}
In particular, convexity and central symmetry are not required.
\end{theorem}

\begin{proof}[Proof of Theorem~\ref{k:thm:rigidity}]
Suppose first that $d\ge3$. Under (1) the quotient
$F_{d,L}(\Gamma)/B_{d,L}$ equals one along a subsequence. The point of
Theorem~\ref{k:thm:weyl} is that the limit exists along the full
sequence. Hence the limit must be one, which proves (4). By the
formula for the limit, (4) gives equality in Theorem~\ref{k:thm:geom},
so $\Gamma$ is a hypersphere. Conversely, on a hypersphere the
calculation \eqref{k:eq:sphereF} gives (3), since translation and
dilation leave the eigenvalues unchanged. Clearly (3) implies (1).

In the plane the comparison sum on the circle is zero and we cannot
form this quotient. Instead, $F_{2,L}$ is nonnegative and nondecreasing.
It tends to zero if and only if every term is zero. By
Theorem~\ref{k:thm:planar-spectrum}, vanishing at even one degree
characterizes a disk. This proves all four equivalences in the plane.
\end{proof}

\begin{corollary}[Asymptotic strictness]\label{k:cor:strict}
Assume $d\ge3$. If $\Gamma$ is not a hypersphere, put
\[
 R_\Gamma=\left(\frac{\mathcal W_m^+(\Gamma)}{(m-1)^m\omega_{m-1}\omega_m}\right)^{1/m}>1.
\]
Then
\begin{equation}\label{k:eq:gap}
 \boxed{\lim_{L\to\infty}\frac{F_{d,L}(\Gamma)-B_{d,L}}{L^{d-2}}=\frac{R_\Gamma-1}{2(d-2)!}>0.}
\end{equation}
In particular, there is $L_0=L_0(\Gamma)$ such that for every $L\geq L_0$,
\[
 F_{d,L}(\Gamma)\geq B_{d,L}+c_\Gamma L^{d-2},\qquad
 c_\Gamma=\frac{R_\Gamma-1}{4(d-2)!}>0.
\]
Thus equality can occur for only finitely many degrees.
\end{corollary}
\begin{proof}
Write the quotient in \eqref{k:eq:gap} as
\[
 \frac{B_{d,L}}{L^{d-2}}\left(\frac{F_{d,L}(\Gamma)}{B_{d,L}}-1\right).
\]
Use \eqref{k:eq:Nasym} and \eqref{k:eq:ratio}. The eventual lower bound follows from the strictly positive limit.
\end{proof}

\section{Equality cases in Schatten norm inequalities}
\begin{theorem}[Schatten $p$-norm inequality and rigidity]\label{k:cor:moment-rigidity}
For every $d\ge2$ and $p>d-1$, the Neumann--Poincar\'e operator belongs to the Schatten class $\mathfrak S_p$ in the single-layer energy realization, and
\begin{equation}\label{k:eq:main-schatten}
 \boxed{\|\K_\Gamma^*\|_{\mathfrak S_p(\mathscr H^*)}
 \ge \|\K_{\mathbb S^{d-1}}^*\|_{\mathfrak S_p(\mathscr H^*)}.}
\end{equation}
Equality holds if and only if $\Gamma$ is a hypersphere, up to translation and scaling. The same sharp inequality and equality characterization hold for the restriction to the mean-zero energy space $\mathscr H_0^*$, with the spherical comparison taken in the corresponding mean-zero space. In dimension two both conclusions extend to every $p>0$, with the usual Schatten quasi-norm for $0<p<1$.
\end{theorem}

\begin{proof}[Proof of Theorem~\ref{k:cor:moment-rigidity}]
The bound follows from Theorem~\ref{k:thm:moment}. To see why a
single equality suffices, recall that the positive moment on the
sphere bounds the corresponding positive moment on $\Gamma$ from
below. The latter is bounded above by the sum of the absolute
$p$th powers on $\Gamma$. On the sphere all the reduced eigenvalues
are nonnegative. Thus equality for the absolute moments implies
equality already for the positive moments. The equality argument with
the Riesz means in Theorem~\ref{k:thm:moment} now gives the same
positive eigenvalues, with multiplicities, as on the sphere. In
particular $F_{d,L}=B_{d,L}$ for every $L$. Theorem~\ref{k:thm:rigidity}
proves the assertion, and the converse follows from the spherical
calculation.
The same sharp inequality and equality condition hold in the mean-zero energy space, with the circular or spherical moment $Z_d(p)-2^{-p}$ replacing $Z_d(p)$, since the full energy space is the orthogonal direct sum of that space and the equilibrium line. In the plane, Proposition~\ref{k:prop:planar-weyl} extends both versions to every $p>0$.
\end{proof}

\section{The three-dimensional Weyl coefficient}
When $d=3$ and $m=2$, $N_{3,L}=L(L+2)$ and $B_{3,L}=L/2$. Thus we recover the three-dimensional rigidity statement from equality for infinitely many degrees, without invoking any rigidity theorem at a fixed degree. In fact
\[
 \lim_{j\to\infty}\sqrt j\,\lambda_j^+(\K^*)\geq\frac14,
\]
with equality precisely on spheres, independently of the negative spectrum. For a convex smooth surface, $q\geq0$ and the angular integral evaluates to
\[
 \int_{S_x^*\Gamma}q(x,\theta)^2\,d\theta=\pi(3H^2-G).
\]
Using Gauss--Bonnet in \eqref{k:eq:C} yields the familiar three-dimensional coefficient
\[
 C_+(\Gamma)^2=\frac{3W(\Gamma)-2\pi\chi(\Gamma)}{128\pi},\qquad
 W(\Gamma)=\int_\Gamma H^2\,dS,
\]
consistent with the signed Weyl law of Miyanishi and Rozenblum \cite{h:MR}. For nonconvex surfaces one must retain the positive part in \eqref{k:eq:W}; the full absolute-eigenvalue Weyl coefficient need not coincide with the positive one.

\begin{remark}[Independence from the finite-degree Ky Fan inequalities]
One can arrive at the inequality for the Weyl coefficient in
two ways. Passing to the limit in the finite inequalities, using
the signed Weyl law, gives the lower bound. This passage would
allow every finite inequality to be strict and the quotient
still to tend to one. It is the geometric argument above which
settles equality. For $d\ge3$ it proves both assertions
independently of Theorems~\ref{k:thm:finite} and~\ref{k:thm:ellipsoid}.
\end{remark}

\section{Critical trace and spectral zeta inequalities}
\topicmark{dixmier-trace-isoperimetric-inequality}
\topicmark{spectral-zeta-function-critical-coefficient}
Assume $d\ge3$ throughout this section, with $m=d-1$. Write $T_\Gamma$
for the reduced NP operator on the single-layer energy space. The same
critical limits hold if the equilibrium eigenvalue is included, since its
contribution is of finite rank.

\begin{lemma}[Absolute-eigenvalue Weyl coefficient]\label{lem:iso-absolute-weyl}
Define
\[
 \mathcal W_m^-(\Gamma)=\int_\Gamma\int_{S_x^*\Gamma}
 [-q(x,\theta)]_+^m\,d\theta\,dS_x,
 \qquad D_\pm(\Gamma)=\frac{\mathcal W_m^\pm(\Gamma)}{m(2\pi)^m4^m}.
\]
Here $q(x,\theta)$ is given by \eqref{k:eq:q}. Then, putting
$D(\Gamma)=D_+(\Gamma)+D_-(\Gamma)$, one has
\begin{equation}\label{eq:iso-absolute-weyl}
 s_j(T_\Gamma)=D(\Gamma)^{1/m}j^{-1/m}+o(j^{-1/m}),\qquad
 D(\Gamma)\ge D_{\mathrm{sph}}:=\frac2{m!}\left(\frac{m-1}{4}\right)^m .
\end{equation}
Equality in the coefficient inequality holds precisely on hyperspheres.
\end{lemma}
\begin{proof}
Apply Proposition~\ref{k:prop:signed} and the same signed Weyl theorem to
$-T_\Gamma$ (equivalently, to the negative of its symmetrization).
The resulting counting functions for positive and negative eigenvalues
add to the counting function of singular values above $t>0$. Thus its
leading coefficient is $D(\Gamma)$, including when $D_-=0$. By
Theorem~\ref{k:thm:weyl}, $D_+>0$ and $D_+\ge D_{\mathrm{sph}}$, with
equality only for hyperspheres. Monotone inversion proves the asymptotic
formula. On a sphere the reduced spectrum is nonnegative and $D_-=0$,
so the lower bound is attained.
\end{proof}

\begin{theorem}[Isoperimetric inequality for the Dixmier trace]\label{thm:iso-dixmier}
The positive operator $|T_\Gamma|^m$ belongs to weak trace class and is
Dixmier measurable. For every normalized Dixmier trace,
\begin{equation}\label{eq:iso-dixmier}
 \boxed{\begin{aligned}
 \Tr_\omega(|T_\Gamma|^m)
 &=\frac{\mathcal W_m^+(\Gamma)+\mathcal W_m^-(\Gamma)}{m(2\pi)^m4^m}\\
 &\ge\frac2{(d-1)!}\left(\frac{d-2}{4}\right)^{d-1} .
 \end{aligned}}
\end{equation}
Equality holds if and only if $\Gamma$ is a hypersphere. The same sharp
bound and equality case hold for $\Tr_\omega((T_\Gamma)_+^m)$, whose value
is $D_+(\Gamma)$.
\end{theorem}
\begin{proof}
The singular values of $|T_\Gamma|^m$ are $s_j(T_\Gamma)^m$.
By Lemma~\ref{lem:iso-absolute-weyl},
$s_j(T_\Gamma)^m=D(\Gamma)/j+o(j^{-1})$. Hence
\[
 \lim_{N\to\infty}\frac1{\log(1+N)}\sum_{j=1}^N s_j(T_\Gamma)^m
 =D(\Gamma).
\]
Indeed, given $\eps>0$, the error in the $j$th term is at most
$\eps/j$ in absolute value once $j$ is sufficiently large. After
division by $\log(1+N)$ the finitely many earlier errors tend to zero,
and the remaining errors have upper limit in absolute value at most
$\eps$.
In particular, the logarithmic means converge in the ordinary sense,
which implies measurability and the claimed value for any normalized
Dixmier trace. No ellipticity of the absolute-value operator is needed
for this argument. The positive-part assertion follows from the positive
Weyl law in Proposition~\ref{k:prop:signed} in exactly the same way.
The coefficient inequalities and equality cases follow from
Lemma~\ref{lem:iso-absolute-weyl} and Theorem~\ref{k:thm:weyl}.
\end{proof}

\begin{remark}[Low-dimensional constants]\label{rem:iso-critical-constants}
For $d=3,4,5$ the sharp constants in \eqref{eq:iso-dixmier} are
$1/16$, $1/24$, and $27/1024$, respectively. In dimension three the
absolute-value coefficient can be evaluated even on a nonconvex smooth
surface: $[q]_+^2+[-q]_+^2=q^2$. The angular integral in the preceding
section and Gauss--Bonnet therefore give
\[
 \Tr_\omega(|T_\Gamma|^2)=\frac{3W(\Gamma)-2\pi\chi(\Gamma)}{128\pi}
 \ge\frac1{16}.
\]
This is an absolute-spectrum formula, not a formula for the positive
coefficient alone on nonconvex surfaces. The two-dimensional NP operator
is smoothing, so its first-power Dixmier trace vanishes on every smooth
curve and does not distinguish disks.
\end{remark}

\begin{theorem}[Sharp inequality for the critical spectral zeta coefficient]\label{thm:iso-zeta}
For $p>m$ set $Z_\Gamma(p)=\Tr|T_\Gamma|^p$. Then
\begin{equation}\label{eq:iso-zeta}
 \boxed{\begin{aligned}
 \lim_{p\downarrow m}(p-m)Z_\Gamma(p)
 &=mD(\Gamma)\\
 &\ge\frac2{(d-2)!}\left(\frac{d-2}{4}\right)^{d-1} .
 \end{aligned}}
\end{equation}
Equality holds if and only if $\Gamma$ is a hypersphere. Moreover, if
$\Gamma$ is not a hypersphere, then
\begin{equation}\label{eq:iso-norm-divergence}
 \lim_{p\downarrow m}\left(\|T_\Gamma\|_{\mathfrak S_p}
       -\|T_{\mathrm{sph}}\|_{\mathfrak S_p}\right)=+\infty.
\end{equation}
\end{theorem}
\begin{proof}
Set $c=D(\Gamma)^{1/m}>0$. For each $0<\varepsilon<c$ and all sufficiently
large $j$ one has
$(c-\varepsilon)j^{-1/m}\le s_j(T_\Gamma)\le(c+\varepsilon)j^{-1/m}$.
Multiplying the resulting $p$-moment bounds by $p-m$ makes the finite
initial sum tend to zero. Since
\[
 \lim_{p\downarrow m}(p-m)\zeta(p/m)=m,
\]
the lower and upper limits lie between $m(c-\varepsilon)^m$ and
$m(c+\varepsilon)^m$. Letting $\varepsilon\downarrow0$ proves the identity
and Lemma~\ref{lem:iso-absolute-weyl} gives the inequality and rigidity.
For $\Gamma$ nonspherical, $D(\Gamma)>D_{\mathrm{sph}}>0$. The identity
just proved yields
\[
 \lim_{p\downarrow m}(p-m)^{1/m}\|T_\Gamma\|_{\mathfrak S_p}
       =(mD(\Gamma))^{1/m},
\]
where $(p-m)^{1/m-1/p}\to1$. Subtract the analogous spherical limit;
the difference has a strictly positive normalized limit, proving
\eqref{eq:iso-norm-divergence}. Adding $2^{-p}$ to either zeta function
leaves both conclusions unchanged on the full energy space.
\end{proof}
\begin{remark}
The real one-sided limit in \eqref{eq:iso-zeta} requires only Weyl
asymptotics; no meromorphic continuation of the zeta function is assumed.
\end{remark}

% ============================================================================
% Chapter 9
% ============================================================================
\chapter{Friedrichs--Velte Inequalities and the Cosserat Spectrum}\label{ch:cosserat}\label{h:sec:friedrichs}

All spaces in this chapter are real; complex versions follow by splitting into real and imaginary parts. The vector Dirichlet energy is $\int_\Om\abs{\nabla u}^2$, each matrix entry counted once. Let $\Om\subset\R^d$, $d\ge2$, be bounded and connected, and let $L^2_0(\Om)$ be the mean-zero functions.

Given a scalar function $p$ of mean zero, we ask how small the
Dirichlet energy of a vector field $u$ with $\diver u=p$ and zero
boundary values can be. The answer leads to an operator acting on
scalar functions. We shall see that on the orthogonal complement of
the harmonic functions this operator is simply the identity. This is
the reason harmonic functions enter a problem in which the original
datum $p$ is arbitrary.

\section{Friedrichs--Velte and Babu\v{s}ka--Aziz constants}\topicmark{friedrichs-velte-constant}\topicmark{babuska-aziz-constant}

The Babu\v{s}ka--Aziz constant $\CBA(\Om)$ is the least $C$ such that every $p\in L^2_0(\Om)$ has
\begin{equation}\label{h:eq:BA}
 u\in H^1_0(\Om;\R^d),\qquad \diver u=p,\qquad \norm{\nabla u}_2^2\le C\norm p_2^2 .
\end{equation}
The normalization of $p$ is necessary, since the integral of the
divergence of every $u\in H^1_0(\Om;\R^d)$ vanishes. We next compare
$p$ with a two-form $g$ satisfying the conjugacy equation of
Chapter~\ref{ch:hodge}.
The Friedrichs--Velte constant $\Gamma_{\mathrm{FV}}(\Om)$ is the least $\gamma$ such that
\begin{equation}\label{h:eq:FV}
 \norm p_2^2\le\gamma\norm g_2^2\quad\text{whenever}\quad p\in L^2_0(\Om),\ g\in L^2(\Om;\Lambda^2),\ \delta g=dp .
\end{equation}
The least-norm solution $g$ of $\delta g=dp$ is orthogonal to $\ker\delta$ and is consequently closed, as proved in Chapter~\ref{ch:hodge}. Thus it suffices to test \eqref{h:eq:FV} on monogenic pairs \eqref{h:eq:conjugate-pair}. Let $\cMon_{02}(\Om)$ be the monogenic Bergman space of fields $F=p-g$ with mean-zero scalar part. The ratio $(\norm p^2-\norm g^2)/(\norm p^2+\norm g^2)$ is an increasing function of $\norm p^2/\norm g^2$. Therefore
\begin{equation}\label{h:eq:beta}
 \begin{aligned}
 \beta(\Om)&:=\sup_{0\ne F\in\cMon_{02}(\Om)}\frac{\ip{J_{02}F}F}{\norm F^2},\\
 \Gamma_{\mathrm{FV}}(\Om)&=\frac{1+\beta(\Om)}{1-\beta(\Om)},\qquad
 \CBA(\Om)=\frac{2}{1-\beta(\Om)}.
 \end{aligned}
\end{equation}
where the last equality follows from Proposition~\ref{h:prop:constant-identity}
below. Indeed, if $r=\|p\|^2/\|g\|^2$, then the quotient defining
$\beta(\Om)$ is $(r-1)/(r+1)$. Solving for $r$ gives the formula for
$\Gamma_{\mathrm{FV}}$. Thus the optimal constant is determined by the
upper endpoint of the numerical range of the compressed grading
reflection.

\begin{remark}[Friedrichs' original Bergman formulation]\label{h:rem:planar-friedrichs}
For $d=2$, write $F\leftrightarrow f=u+iv\in A^2(\Om)$. Then $\norm u^2-\norm v^2=\mathrm{Re}\int_\Om f^2\,dA$, and the least-norm normalization of $v$ is $\int v=0$. Hence
\[
 \beta(\Om)=\sup\Bigl\{\frac{\abs{\int_\Om f^2\,dA}}{\int_\Om\abs f^2\,dA}:\ 0\ne f\in A^2(\Om),\ \int_\Om f\,dA=0\Bigr\},
\]
which is the norm of the compression of complex conjugation to the mean-zero Bergman space. This is Friedrichs' form of the problem \cite{h:Friedrichs}. For the ellipse with semiaxes $a\ge b$, Theorem~\ref{h:thm:ellipsoid} gives $\beta=(a^2-b^2)/(a^2+b^2)=2q/(1+q^2)$, where $q=(a-b)/(a+b)$ is twice the top NP eigenvalue of the ellipse. So on ellipses the two planar invariants are related by $\mathrm{artanh}\,\beta=2\,\mathrm{artanh}\,q$.
\end{remark}

\paragraph{Historical placement.} Friedrichs' paper treats inequalities for analytic functions and the associated characteristic value problems \cite{h:Friedrichs}; Velte developed the three-dimensional conjugate-field formulation and made the link with Cosserat spectral endpoints explicit \cite{h:Velte}. The differential-form extension and the identity $\CBA=\Gamma_{\mathrm{FV}}+1$ are in \cite{h:Costabel2017}, and the planar theory is in \cite{h:CostabelDauge}. The older Cosserat calculation and its precise relation with Theorem~\ref{h:thm:ellipsoid} are discussed separately in \S\ref{h:sec:cosserat-history}.

\section{The pressure Schur complement and the Babu\v{s}ka--Aziz identity}\topicmark{pressure-schur-operator}
\sectionmark{The Schur complement and the Babu\v{s}ka--Aziz identity}

There is a simple reason for introducing a second scalar function
when the divergence $p$ is already prescribed. At the minimum the
vector field is orthogonal in Dirichlet energy to every field of
divergence zero. We therefore look for it in the form
$u=\mathsf D^*q$, where $\mathsf D$ denotes divergence with the
Hilbert space structures specified below. The equation to be
solved for the unknown $q$ is then $\mathsf D\mathsf D^*q=p$.
The lower bound for this product will tell us when the procedure
works for every $p$.

Let $V=H^1_0(\Om;\R^d)$ with $\ip uv_V=\int\nabla u:\nabla v$, $Q=L^2_0(\Om)$, and $\mathsf D u=\diver u$. With $G=(-\Delta_D)^{-1}$ componentwise,
\begin{equation}\label{h:eq:B-S}
 \begin{aligned}
 \mathsf D^*p&=-Gdp,\qquad
       S=\mathsf D\mathsf D^*=\delta Gd=-\diver G\nabla,\\
 0&\le S\le I,\qquad\ip{Sp}p=\norm{\nabla Gdp}_2^2 .
 \end{aligned}
\end{equation}
Here $G$ acts from $H^{-1}(\Om;\R^d)$ to $H^1_0(\Om;\R^d)$, so the formulas make sense for every $p\in Q$. Integration by parts gives
\[
 \ip{\mathsf D u}p_{L^2}=-\ip{u}{dp}
 =\ip{u}{-Gdp}_{V},
\]
which proves the adjoint formula. The energy identity \eqref{h:eq:hodge-energy} yields $\norm{\mathsf D u}_2\le\norm u_V$. Hence $S=\mathsf D\mathsf D^*$ is a positive contraction. For $w=Gdp$, the distributional equation $-\Delta w=dp$ gives
\[
 \Delta(Sp)=\Delta(\delta w)=\delta(-dp)=\Delta p.
\]
Thus $I-S$ has harmonic range. With $\Hcal_0=\{p\in Q:\Delta p=0\}$, the harmonic Bergman space of mean-zero pressures, selfadjointness gives
\begin{equation}\label{h:eq:harmonic-reduction}
 S\Hcal_0\subseteq\Hcal_0,\qquad S=I\ \text{on }\Hcal_0^\perp .
\end{equation}
Indeed, $p\in\Hcal_0$ implies $Sp=p-(I-S)p\in\Hcal_0$. If $p\perp\Hcal_0$, then for every $q\in Q$ selfadjointness gives $\ip{(I-S)p}q=\ip p{(I-S)q}=0$, proving the second assertion. The operator $S$ is generally not an orthogonal projection: on a ball its nontrivial eigenvalues are $\ell/(2\ell+d-2)$, as computed in \eqref{h:eq:ball-S}.

It follows that in looking for spectral values of $S$ below one we
may restrict our attention to the harmonic pressures. The connection
with the inf--sup constant can also be seen directly. For fixed $p\in Q$
the supremum of $|\langle\diver u,p\rangle|$ over $\|u\|_V=1$ is
$\|\mathsf D^*p\|_V$. Squaring and taking the infimum over pressures
of unit norm gives $\beta_{\mathrm{is}}(\Om)^2=\inf\sigma(S)$.
If $S\ge s_0 I$ for some $s_0>0$, the minimum-energy right inverse
of the divergence is
\begin{equation}\label{h:eq:Rmin}
 R_{\min}=-GdS^{-1},\qquad\norm{\nabla R_{\min}p}_2^2=\ip{S^{-1}p}p .
\end{equation}
To see this, write $R_{\min}=\mathsf D^*S^{-1}$. Then
$\mathsf D R_{\min}=I$, and $R_{\min}p$ is orthogonal in $V$ to
$\ker\mathsf D$. Every other solution differs from $R_{\min}p$ by
an element of this kernel. Thus its squared norm is the sum of the
squared minimum norm and the squared norm of the difference.
Conversely, if \eqref{h:eq:BA} holds, choose $u$ as in that inequality.
Then
\[
 \|p\|^2=|\langle\mathsf D^*p,u\rangle_V|
 \le\langle Sp,p\rangle^{1/2}\sqrt C\,\|p\|.
\]
It follows that $S\ge C^{-1}I$. Combining the two estimates, we obtain
\begin{equation}\label{h:eq:BA-spectral}
 \CBA=\beta_{\mathrm{is}}^{-2}=(\inf\sigma S)^{-1}.
\end{equation}
For example, if $Sp=\mu p$ with $\mu>0$, the choice
$u=\mu^{-1}\mathsf D^*p$ gives $\mathsf Du=p$ and
$\|u\|_V^2=\mu^{-1}\|p\|^2$. The smaller the pressure eigenvalue,
the more energy the divergence equation requires. This reversal
of order is worth keeping in mind when comparing the parameters
in the older literature.

Let
\begin{equation}\label{h:eq:cosserat-vector-operator}
 \mathcal C_\Om:=\mathsf D^*\mathsf D=-G\nabla\diver\qquad\text{on }V.
\end{equation}
The zero eigenspace of $\mathcal C_\Om$ is $\ker\diver$. On its orthogonal complement the operator is positive and has the same spectrum as $S=\mathsf D\mathsf D^*$ away from zero.

\topicmark{cosserat-spectrum}\begin{proposition}[Cosserat--Schur correspondence]\label{h:prop:cosserat-schur}
Let $0<\mu\le1$. The following are equivalent, with equal multiplicities:
\begin{enumerate}[label=(\roman*)]
\item $Sp=\mu p$ for some $0\ne p\in L^2_0(\Om)$;
\item $\mathcal C_\Om u=\mu u$ for some $0\ne u\in(\ker\diver)^\perp$;
\item $u$ solves the Cosserat eigenvalue problem
\begin{equation}\label{h:eq:cosserat-positive}
 \Delta u=\lambda\nabla\diver u,\qquad u|_{\partial\Om}=0,
 \qquad \lambda=\mu^{-1}.
\end{equation}
\end{enumerate}
More precisely, $u=\mathsf D^*p$ in one direction and $p=\mu^{-1}\mathsf D u$ in the other. Consequently, whenever $\mathsf D$ has closed range,
\begin{equation}\label{h:eq:BA-cosserat-endpoint}
 \CBA(\Om)=\frac1{\inf\sigma(S)}
 =\sup\sigma\!\left(\mathcal C_\Om^{-1}\big|_{(\ker\diver)^\perp}\right),
\end{equation}
that is, $\CBA(\Om)$ is the upper endpoint of the finite Cosserat spectrum in the convention \eqref{h:eq:cosserat-positive}.
\end{proposition}

\begin{proof}
If $Sp=\mu p$, then $u=\mathsf D^*p\ne0$, since $\norm{\mathsf D^*p}_V^2=\mu\norm p^2$, and
\[
 \mathcal C_\Om u=\mathsf D^*\mathsf D\mathsf D^*p=\mathsf D^*Sp=\mu u.
\]
Conversely, suppose $\mathcal C_\Om u=\mu u$ with $\mu>0$. Applying
$\mathsf D$ gives $S\mathsf D u=\mu\mathsf D u$. Moreover
$\mathsf D u\ne0$ since otherwise $\mathcal C_\Om u=0$. We set
$p=\mu^{-1}\mathsf D u$, so that $\mathsf D^*p=u$. The factor
$\mu^{-1}$ makes the two correspondences inverse to one another.
In particular, the eigenspaces have the same dimension. To recover
the differential equation, we write $\mathcal C_\Om u=\mu u$ as
\[
 -G\nabla\diver u=\mu u.
\]
Applying $-\Delta_D$ gives $-\nabla\diver u=-\mu\Delta u$, hence \eqref{h:eq:cosserat-positive}. The converse follows by applying $G$ and using the zero boundary condition. Formula \eqref{h:eq:BA-cosserat-endpoint} is then \eqref{h:eq:BA-spectral} in reciprocal spectral coordinates.
\end{proof}

In the original Cosserat convention $\Delta u+k\nabla\diver u=0$, the parameter is $k=-\lambda$. Thus the condensation point $-2$ in Mikhlin's notation becomes $\lambda=2$, and the exceptional eigenvalue $k=-1$ becomes $\lambda=1$.

\begin{proposition}[Babu\v{s}ka--Aziz/Friedrichs--Velte identity]\label{h:prop:constant-identity}
Either both constants are infinite, or $\CBA(\Om)=\Gamma_{\mathrm{FV}}(\Om)+1$.
\end{proposition}

\begin{proof}
Suppose first that \eqref{h:eq:BA} holds with constant $C$. Given a
pair $\delta g=dp$, choose $u$ as in \eqref{h:eq:BA}. Since
$\delta u=-\diver u=-p$, integration by parts gives
\[
 \langle g,du\rangle=\langle dp,u\rangle
 =\langle p,\delta u\rangle=-\|p\|^2.
\]
By \eqref{h:eq:hodge-energy},
$\|du\|^2=\|\nabla u\|^2-\|p\|^2\le(C-1)\|p\|^2$.
Thus $\|p\|^2\le\|g\|\sqrt{C-1}\,\|p\|$ by Cauchy--Schwarz.
This proves $\Gamma_{\mathrm{FV}}\le\CBA-1$ and explains the
subtraction of one in the relation between the two constants.

Conversely, suppose $\gamma=\Gamma_{\mathrm{FV}}(\Om)<\infty$ and let $p\in Q$. Put $w=Gdp$, $s=\delta w=Sp$ and $g=dw$. Then
\[
 \delta g=d(p-Sp),\qquad\norm g^2=\ip{Sp}p-\norm{Sp}^2 .
\]
The first identity follows by writing $\delta dw=-\Delta w-d\delta w$.
For the second we subtract $\|\delta w\|^2$ from $\|\nabla w\|^2$,
using \eqref{h:eq:hodge-energy}. Thus the scalar function to which
we can apply \eqref{h:eq:FV} is $p-Sp$, which has mean zero. We get
\[
 \|p\|^2-2\langle Sp,p\rangle+\|Sp\|^2
 \le\gamma\bigl(\langle Sp,p\rangle-\|Sp\|^2\bigr).
\]
For $p\ne0$ put $r=\langle Sp,p\rangle/\|p\|^2\in[0,1]$.
Since $\|Sp\|^2\ge r^2\|p\|^2$, division by $\|p\|^2$ gives
\[
 1-(\gamma+2)r+(\gamma+1)r^2
 =(1-r)(1-(\gamma+1)r)\le0 .
\]
If $r<1$ we may divide by $1-r$ to obtain $r\ge1/(\gamma+1)$,
and the same bound holds for $r=1$. We have proved
$S\ge(\gamma+1)^{-1}I$. Formula \eqref{h:eq:Rmin} gives
$\CBA\le\gamma+1$ and completes the proof.
\end{proof}

The identity is known \cite{h:Costabel2017,h:CostabelDauge,h:Velte}. We include the proof because the moment argument of Section~\ref{h:sec:moments} of Chapter~\ref{ch:sharp} uses its spectral form.

The two directions of this proof use different vector fields. In
the first we may take any solution of the divergence equation with
the stated bound. In the second the choice $w=Gdp$ is essential to
produce the conjugate pair from the given pressure.
\section{The Cosserats' 1898 ellipsoid calculation and its aftermath}\label{h:sec:cosserat-history}

The preceding correspondence makes the 1898 note \emph{Sur la d\'eformation infiniment petite d'un ellipso\"ide \'elastique} unexpectedly close to our proof. We record the translation because it separates very clearly what was already known from what is proved here.

\paragraph{The quadratic modes.}
Let
\[
 E=\left\{x\in\R^3:\frac{x_1^2}{a_1^2}+\frac{x_2^2}{a_2^2}+\frac{x_3^2}{a_3^2}<1\right\},
 \qquad \alpha_i=a_i^{-2},\qquad t=\alpha_1+\alpha_2+\alpha_3,
\]
and put
\[
 \psi_E(x)=\alpha_1x_1^2+\alpha_2x_2^2+\alpha_3x_3^2-1.
\]
The Cosserats write the homogeneous elastic equation as
\begin{equation}\label{h:eq:cosserat-original}
 \Delta u+k\nabla\theta=0,
 \qquad \theta=\diver u,
 \qquad u|_{\partial E}=0.
\end{equation}
Among the first polynomial systems printed in their note are
\begin{equation}\label{h:eq:cosserat-quadratic-fields}
 u_i=\psi_E e_i,\qquad i=1,2,3.
\end{equation}
Since
\[
 \Delta u_i=2t\,e_i,\qquad \nabla\diver u_i=2\alpha_i e_i,
\]
substitution in \eqref{h:eq:cosserat-original} gives exactly
\begin{equation}\label{h:eq:cosserat-1898-values}
 k_i=-\frac{t}{\alpha_i}=-a_i^2\left(a_1^{-2}+a_2^{-2}+a_3^{-2}\right).
\end{equation}
These are the three degree-two values displayed by the Cosserats. With the positive modern parameter $\lambda_i=-k_i$, they become
\begin{equation}\label{h:eq:cosserat-modern-values}
 \lambda_i=\frac{t}{\alpha_i}.
\end{equation}
On the pressure side take $p_i=x_i$. Since $\rho=1-x^{\mathsf T}Ax=-\psi_E$ and $G\nabla x_i=\rho e_i/(2t)$,
\begin{equation}\label{h:eq:cosserat-adjoint-identification}
 \mathsf D^*p_i=-G\nabla p_i=\frac{\psi_E}{2t}e_i=\frac1{2t}u_i,
 \qquad
 S_Ep_i=\frac{\alpha_i}{t}p_i.
\end{equation}
Thus the three quadratic elastic fields of 1898 are literally the vector-side images of the three linear pressure modes in our Schur formulation, and their parameters are reciprocal:
\[
 \lambda_i=\left(\frac{\alpha_i}{t}\right)^{-1}.
\]
If $a_1\ge a_2\ge a_3$, then $\alpha_1=m=\lambda_{\min}(A)$ and the longest-axis mode already gives
\begin{equation}\label{h:eq:cosserat-candidate}
 \lambda_1=\frac tm,
 \qquad S_Ex_1=\frac mt x_1.
\end{equation}
In this precise sense the \emph{candidate} for our sharp constant was present in 1898.

\paragraph{Higher polynomial blocks and the Green-function formulation.}
The note goes considerably further than the three values \eqref{h:eq:cosserat-1898-values}. The Cosserats seek eigenfields as the defining quadratic polynomial $\psi_E$ times polynomial vectors. At each order the coefficients satisfy a finite homogeneous linear system; after the ubiquitous exceptional root $k=-1$, the remaining roots are real, and in degree $k+1$ the construction yields $2k+1$ polynomial systems, the dimension of the harmonic homogeneous polynomials of degree $k$ in three variables. They work out the first two orders explicitly. Mikhlin's historical reconstruction gives a clean modern account of this polynomial scheme \cite{h:Mikhlin1973}.

The final paragraph of the 1898 note is especially relevant to the present Bergman viewpoint. Writing $\theta_i=\diver u_i$, the Cosserats observe that the $\theta_i$ are harmonic polynomials and, up to their normalization of the Green function, satisfy a volume integral eigen-equation involving
\[
 \nabla_xG(x,x')\cdot\nabla\theta_i(x').
\]
They also record the orthogonality of distinct $\theta_i$ in the volume integral and state that these polynomials are closely connected with Lam\'e polynomials. In modern language, the spectral object has already moved from the elastic vector field to a Hilbert space of harmonic scalar functions. Proposition~\ref{h:prop:cosserat-schur} identifies that harmonic-space operator with the nontrivial part of $S_E$.

\paragraph{Mikhlin and Maz'ya: from polynomial algebra to spectral theory.}
The Cosserat papers were short computational notes. The abstract spectral structure was developed in the 1960s and early 1970s by Mikhlin and by Maz'ya--Mikhlin \cite{h:MazyaMikhlin1967,h:Mikhlin1973}. For a smooth bounded domain, in the first boundary-value problem, Mikhlin obtains a complete orthogonal system of eigenfields; apart from the exceptional values corresponding in the positive convention to $\lambda=1,2,\infty$, the eigenvalues have finite multiplicity and can accumulate only at $\lambda=2$. In the pressure coordinate $\mu=1/\lambda$, this says that the nontrivial harmonic-pressure spectrum can accumulate only at $\mu=1/2$. For ellipsoids Mikhlin emphasizes the Cosserats' construction of polynomial eigenvectors of arbitrary degree, while only the first blocks are written explicitly. Kozhevnikov later gave a detailed historical and pseudodifferential account of this development \cite{h:Kozhevnikov1999}.

\paragraph{Velte and the extremal constants.}
Velte's work closes the conceptual gap between the elasticity spectrum and the functional inequalities used here \cite{h:Velte}. In his variational notation the Cosserat problem is
\[
 D(w,\varphi)=\lambda\,d(w,\varphi),
 \qquad
 D(w)=\int_\Om|\nabla w|^2,
 \quad d(w)=\int_\Om|\diver w|^2.
\]
He shows that the smallest interval containing the nontrivial Cosserat eigenvalues is determined by the optimal Friedrichs/Babu\v{s}ka--Aziz constants; in particular its upper endpoint is the optimal Babu\v{s}ka--Aziz constant. This is precisely \eqref{h:eq:BA-cosserat-endpoint}. On a ball the finite eigenvalues are
\[
 \lambda_\ell=\frac{2\ell+d-2}{\ell};
\]
in dimension three, $\lambda_\ell=2+1/\ell$, the classical Cosserat sequence, and the upper endpoint $\lambda_1=3$ is the Babu\v{s}ka--Aziz constant.

\paragraph{The pressure operator, Uzawa, and reproducing kernels.}
The pressure-side operator was subsequently studied directly. Crouzeix used it in connection with the convergence of Uzawa's algorithm for the Stokes equations \cite{h:Crouzeix1997}. Simader and von Wahl formulate the weak $L^q$ Cosserat problem through an operator $Z_q$ on mean-zero pressures: for $q=2$ their $Z_2$ is exactly our $S$, and the Cosserat equation is $\lambda Z_2p=p$ \cite{h:SimaderWahl2006}. The work of Weyers and of Simader--Weyers shows, on the harmonic-pressure component, the compact-perturbation structure around $\frac12 I$ and develops the corresponding $L^q$ theory on bounded and exterior domains \cite{h:SimaderWeyers2006,h:Weyers2006}. Particularly suggestive for this memoir is Weyers' relation between the Green function and the reproducing kernel for harmonic functions, explicitly highlighted by Simader and von Wahl. Thus the reproducing-kernel viewpoint is not foreign to the later Cosserat theory; our contribution is to place it inside the Hodge-reflection/Bergman architecture and to exploit it for shape extremals.

\paragraph{Lezaun--Maeztu and the missing ordering.}
Lezaun and Maeztu studied the same selfadjoint pressure operator
\[
 T=-\diver(-\Delta_D)^{-1}\nabla=S
\]
and determined its spectrum for a planar ellipse \cite{h:LezaunMaeztu}. For a three-dimensional ellipsoid with semiaxes $a\ge b\ge c$ they observed that the higher-degree systems become difficult to solve explicitly and conjectured that the eigenvalue associated with the pressure $x$,
\begin{equation}\label{h:eq:LM-conjecture}
 \frac{b^2c^2}{a^2b^2+a^2c^2+b^2c^2}
\end{equation}
is the smallest spectral value of $T$. Since $m=a^{-2}$ and $t=a^{-2}+b^{-2}+c^{-2}$, \eqref{h:eq:LM-conjecture} is exactly $m/t$. Equivalently, they conjectured that the reciprocal Cosserat value $t/m$ furnished by the 1898 longest-axis mode is the \emph{largest finite Cosserat eigenvalue}.

It is worth isolating the question of priority here. The value
$t/m$ and the corresponding quadratic eigenfield go back to the
Cosserats. The question posed by Lezaun and Maeztu concerns their
place in the spectrum. Even the calculation of the next several
polynomial blocks would leave open the possibility of a larger
value in a later block. We know of no proof in the Cosserat
literature which excludes this possibility. In
Theorem~\ref{h:thm:ellipsoid} we use a remainder independent of
degree, obtained in Proposition~\ref{h:prop:remainder}, to prove
in every dimension that
\[
 S_E\ge\frac mt I
 \quad\Longleftrightarrow\quad
 \lambda_{\mathrm{Cos}}\le\frac tm
\]
on the nontrivial spectral branch. The same remainder determines
the full equality space. In this way the proof of the
Lezaun--Maeztu conjecture also answers the question of which
fields realize the endpoint.

% ============================================================================
% Chapter 10
% ============================================================================
\chapter{Sharp Friedrichs--Velte and Babu\v{s}ka--Aziz Inequalities and Ellipsoidal Rigidity}\label{ch:sharp}
\chaptermark{Sharp Inequalities and Ellipsoidal Rigidity}
\topicmark{ellipsoid-friedrichs-constants}\topicmark{torsion-function}

We now determine the best constants in the two inequalities of
Chapter~\ref{ch:cosserat} when the domain is an ellipsoid. The action
of the pressure operator on linear functions is easy to compute. This
gives a candidate for the least spectral value, but leaves open the
possibility that some other pressure has a smaller Rayleigh quotient.
To settle this point we construct a right inverse of the divergence
on polynomial pressures. We shall keep the remainder in the energy
estimate, since its vanishing will also determine all the extremal
pressures. Finally we return to a general domain and ask what
information can be obtained by testing on linear pressures alone.

Throughout the ellipsoid calculation $E=\{x\in\R^d:x^{\mathsf T}Ax<1\}$, $A=A^{\mathsf T}>0$, $m=\lambda_{\min}(A)$ and $t=\operatorname{tr}A$. Translations and rotations reduce a general ellipsoid to this form without changing the constants.

\section{Sharp constants and equality statements}
\begin{theorem}[Sharp ellipsoid constants]\label{h:thm:ellipsoid}
Let $E=\{x\in\R^d:x^{\mathsf T}Ax<1\}$, $A=A^{\mathsf T}>0$, $m=\lambda_{\min}(A)$, $t=\tr A$. Then
\begin{equation}\label{h:eq:main-constants}
 \boxed{\begin{aligned}
 \CBA(E)&=\frac tm, & \inf\sigma(S_E)&=\frac mt,\\
 \Gamma_{\mathrm{FV}}(E)&=\frac tm-1, & \beta(E)&=1-\frac{2m}t.
 \end{aligned}}
\end{equation}
If $d\ge3$, or if $d=2$ and $E$ is not a disk, the eigenspace of $S_E$ on $L^2_0(E)$ at the bottom of its spectrum is exactly $\{b\cdot x:\ b\in\ker(A-mI)\}$, and the nonzero equality pairs in \eqref{h:eq:FV} are exactly
\begin{equation}\label{h:eq:extremal-pair}
 p=b\cdot x,\qquad g=\frac{b^\flat\wedge(Ax)^\flat}{t-m},\qquad 0\ne b\in\ker(A-mI).
\end{equation}
For the disk the equality space is the larger space of normalized conjugate pairs.
\end{theorem}

Here $b^\flat$ denotes the one-form $\sum_i b_i\,dx_i$ associated
with $b$. Observe that the smallest eigenvalue of $A$ corresponds to
the longest semiaxis. Thus an extremal linear pressure is allowed to
vary in any of the directions of maximal length if this semiaxis is
repeated.
In terms of ordered semiaxes $\ell_1\ge\cdots\ge\ell_d$, $\Gamma_{\mathrm{FV}}(E)=\sum_{j=2}^d\ell_1^2/\ell_j^2$; the ball has $\Gamma_{\mathrm{FV}}=d-1$.

For a first comparison suppose that $d=2$ and the semiaxes are
$a$ and $b$, with $a\ge b$. The theorem gives
$\Gamma_{\mathrm{FV}}=a^2/b^2$. One can read this ratio directly
from the domain, without knowing its equation, by comparing
the second moments about its principal axes. Indeed, changing variables from the unit disk
gives
\[
     \int_E x_1^2\,dx=\tfrac{\pi}{4}a^3 b,\qquad
     \int_E x_2^2\,dx=\tfrac{\pi}{4}a b^3 .
\]
What becomes of this rule on a domain for which only the moments
are known?

\begin{theorem}[Second-moment equality]\label{h:thm:moment}
Let $\Om\subset\R^d$, $d\ge2$, be bounded and connected with $C^2$ boundary, with centroid $c$ and $M=\int_\Om(x-c)(x-c)^{\mathsf T}dx$. Then
\begin{equation}\label{h:eq:moment-bound}
 \Gamma_{\mathrm{FV}}(\Om)\ge\lambda_{\max}(M)\tr(M^{-1})-1 .
\end{equation}
Equality holds if and only if $\Om$ is an ellipsoid. Consequently $\Gamma_{\mathrm{FV}}(\Om)\ge d-1$, with equality if and only if $\Om$ is a ball.
\end{theorem}

\section{Polynomial filtrations}\label{h:sec:filtrations}

Let $\Pcal_N$ be the polynomials of degree at most $N$ and $\Pcal^0_N$ the mean-zero ones.

\emph{The Dirichlet polynomial inverse on an ellipsoid.} Let $\rho(x)=1-x^{\mathsf T}Ax$. The map $r\mapsto-\Delta(\rho r)$ sends $\Pcal_N$ to itself. It is injective, because $\rho r$ harmonic and vanishing on $\partial E$ forces $\rho r=0$. Hence it is an isomorphism, and the Dirichlet inverse of a polynomial of degree at most $N$ is $\rho r$ with $r\in\Pcal_N$. Applying this to the components of $\nabla p$, and using $\Delta Sp=\Delta p$,
\begin{equation}\label{h:eq:S-poly-invariance}
 S_E\Pcal^0_N\subseteq\Pcal^0_N,\qquad S_E(\Pcal^0_N\cap\ker\Delta)\subseteq\Pcal^0_N\cap\ker\Delta .
\end{equation}
Indeed, for $p$ of degree at most $N$, the components of $\nabla p$
have degree at most $N-1$. Application of $G$ raises this bound by
two, and the final divergence lowers it by one. The identity
$\Delta Sp=\Delta p$ then gives the assertion concerning harmonic
pressures. As in Corollary~\ref{h:cor:ell-invariance}, this tells us
which subspaces are invariant. We still have to compare the eigenvalues
on different subspaces.

\emph{The weighted ball operator.} On the unit ball $B$ put $q(y)=1-\abs y^2$ and $Lz=-\diver_y(q\nabla_yz)$. Then $L\Pcal_N\subseteq\Pcal_N$, and
\begin{equation}\label{h:eq:L-energy}
 \int_BLz=0,\qquad\ip{Lz}w=\int_Bq\nabla z\cdot\nabla w .
\end{equation}

\begin{lemma}[Polynomial solvability]\label{h:lem:polysolv}
For every $\widetilde p\in\Pcal^0_N(B)$ there is a unique $z\in\Pcal^0_N(B)$ with $Lz=\widetilde p$. The solutions for different $N$ are compatible.
\end{lemma}

\begin{proof}
By \eqref{h:eq:L-energy}, $L$ maps $\Pcal_N^0(B)$ into itself.
Taking $w=z$ in that identity, we see that $Lz=0$ implies
$\int_B q|\nabla z|^2=0$. The weight is strictly positive in the
interior of $B$. Hence $z$ is constant, and its mean is zero.
This proves injectivity and therefore surjectivity in this finite
dimensional space. If we increase $N$, the solution already obtained
still solves the same equation in the larger space. Uniqueness there
proves compatibility.
\end{proof}

No degenerate elliptic boundary value problem needs to be realized; the completion in \S\ref{h:sec:completion} is by continuity.

\section{Weighted integral identities and exact remainders}\label{h:sec:remainder}

Write $z_i=\partial_iz$, $z_{ij}=\partial_i\partial_jz$, $\abs{\nabla^2z}^2=\sum_{i,j}z_{ij}^2$, with all integrals over $B$.

\begin{lemma}[Weighted energy identities]\label{h:lem:weighted}
For every polynomial $z$ and all $i,j$,
\begin{align}
 \int_B\abs{\partial_j(qz_i)}^2&=\int_Bq^2z_{ij}^2+2\int_Bqz_i^2,\label{h:eq:dir-identity}\\
 \norm{Lz}^2_{L^2(B)}&=\frac12\int_Bq^2\bigl[(\Delta z)^2+\abs{\nabla^2z}^2\bigr]+2\int_Bq\abs{\nabla z}^2.\label{h:eq:div-identity}
\end{align}
\end{lemma}

\begin{proof}
For \eqref{h:eq:dir-identity}, $\partial_j(qz_i)=qz_{ij}-2y_jz_i$, and the cross term is $-4\int qy_jz_iz_{ij}=-2\int qy_j\partial_j(z_i^2)=2\int(q-2y_j^2)z_i^2$. The terms in $y_j^2z_i^2$ cancel.

For \eqref{h:eq:div-identity}, let $a=\nabla z$, $H=\nabla^2z$. Two integrations by parts give
\begin{align*}
 \int q^2(\Delta z)^2
   &=4\int q(y\cdot a)\Delta z-\int q^2a\cdot\nabla\Delta z,\\
 \int q^2\abs H^2
   &=4\int q\,a\cdot Hy-\int q^2a\cdot\nabla\Delta z.
\end{align*}
so $I:=\int q^2[(\Delta z)^2-\abs H^2]=4\int q[(y\cdot a)\Delta z-a\cdot Hy]$. Since $Lz=-q\Delta z+2y\cdot a$,
\begin{align*}
 \norm{Lz}^2
   &=\int q\,a\cdot\nabla Lz\\
   &=\int q^2\abs H^2+2\int q\abs a^2
      +2\int q[(y\cdot a)\Delta z-a\cdot Hy]\\
   &=\int q^2\abs H^2+2\int q\abs a^2+\tfrac12I .
\end{align*}
Every boundary term carries a factor $q$ or $q^2$ and vanishes.
\end{proof}

We are now ready to transfer the construction to $E$. The change of
variables from $E$ to $B$ rescales each coordinate differently. In
order to preserve the divergence we must compensate for this rescaling
in the corresponding component of the vector field.
Diagonalize $A=\diag(\alpha_1,\dots,\alpha_d)$ by a rotation, and keep $m=\min\alpha_i$, $t=\sum\alpha_i$, $C=t/m$. For a polynomial $p\in L^2_0(E)$, set
\begin{equation}\label{h:eq:transport}
 \begin{aligned}
 y&=A^{1/2}x,\quad\widetilde p(y)=p(A^{-1/2}y),\quad Lz=\widetilde p,\\
 R_Ap(x)&=u(x)=-A^{-1/2}(q\nabla z)(A^{1/2}x).
 \end{aligned}
\end{equation}
Then $u$ is a polynomial vanishing on $\partial E$, $\diver_xu=-\diver_y(q\nabla z)=p$, and $\partial_{x_j}u_i=-\sqrt{\alpha_j/\alpha_i}\,\partial_{y_j}(qz_i)$. With $J_A=(\det A)^{-1/2}$, $\norm p^2_{L^2(E)}=J_A\norm{Lz}^2_{L^2(B)}$, and \eqref{h:eq:dir-identity} gives
\begin{equation}\label{h:eq:affine-energy}
 \mathcal E_A[z]:=J_A^{-1}\norm{\nabla R_Ap}^2_{L^2(E)}
 =\int_Bq^2\sum_{i,j}\frac{\alpha_j}{\alpha_i}z_{ij}^2+2t\int_Bq\sum_i\frac{z_i^2}{\alpha_i}.
\end{equation}

\topicmark{sum-of-squares-ellipsoid-remainder}\begin{proposition}[Exact positive remainder]\label{h:prop:remainder}
$C\norm{Lz}_2^2-\mathcal E_A[z]=\mathcal R_A[z]$, where
\begin{align}
 \mathcal R_A[z]={}&\int_Bq^2\Bigl\{\frac C2(\Delta z)^2+\Bigl(\frac C2-1\Bigr)\sum_iz_{ii}^2
 +\sum_{i<j}\Bigl(C-\frac{\alpha_i}{\alpha_j}-\frac{\alpha_j}{\alpha_i}\Bigr)z_{ij}^2\Bigr\}\notag\\
 &+2t\int_Bq\sum_i\Bigl(\frac1m-\frac1{\alpha_i}\Bigr)z_i^2\ \ \ge0.\label{h:eq:remainder}
\end{align}
Consequently $\norm{\nabla R_Ap}^2_{L^2(E)}\le\frac tm\norm p^2_{L^2(E)}$.
\end{proposition}

\begin{proof}
We subtract \eqref{h:eq:affine-energy} from $C$ times
\eqref{h:eq:div-identity}. In the squared Hessian norm the mixed
derivative $z_{ij}=z_{ji}$ occurs twice. In
\eqref{h:eq:affine-energy} its two coefficients are $\alpha_j/\alpha_i$
and $\alpha_i/\alpha_j$. Combining these terms for $i<j$ gives exactly
the mixed derivative coefficient in \eqref{h:eq:remainder}. It is
nonnegative since
\[
 \frac{\alpha_j}{\alpha_i}+\frac{\alpha_i}{\alpha_j}
 \le\frac{\alpha_i+\alpha_j}{m}\le\frac tm=C .
\]
The other coefficients are nonnegative by $C\ge d\ge2$ and
$\alpha_i\ge m$. Multiplying by $J_A$ and using \eqref{h:eq:transport}
gives the asserted estimate on $E$.
\end{proof}

The coefficients of the squares depend on the axes of $E$. None
depends on the degree of the pressure. This gives us two uses for
the identity. Dropping the squares gives a bounded right inverse
on a dense subspace. Keeping them will allow us to decide which
pressures give equality after completion. We treat these two
passages to the limit separately.

\section{Optimal constants and equality cases}\label{h:sec:completion}

\emph{The right inverse on $L^2_0(E)$.} Let $p\in L^2_0(E)$ and
choose mean-zero polynomials $p_k$ converging to $p$ in $L^2(E)$.
Such polynomials are obtained by subtracting the mean from ordinary
polynomial approximants. By Proposition~\ref{h:prop:remainder},
\[
 \|\nabla(R_Ap_k-R_Ap_l)\|_2^2\le (t/m)\|p_k-p_l\|_2^2 .
\]
Thus $R_Ap_k$ converges in $H^1_0(E;\R^d)$, and the same estimate
shows that its limit is independent of the approximants. We denote
the limit by $R_Ap$. Passing to the limit in $\diver R_Ap_k=p_k$ and
in the energy estimate gives $\diver R_Ap=p$ and
$\|\nabla R_Ap\|^2\le(t/m)\|p\|^2$. Hence $\CBA(E)\le t/m$.

For the equality statement we also need to know what becomes of the
derivatives of the auxiliary polynomial $z$ in this limiting process.

\emph{The completed potential.} If $Lz_k=\widetilde p_k\to\widetilde p$ in $L^2_0(B)$, identity \eqref{h:eq:div-identity} applied to $z_k-z_l$ shows that $q\nabla^2z_k$, $q\Delta z_k$ and $\sqrt q\nabla z_k$ are Cauchy in $L^2(B)$. Normalize $z_k$ by its mean over $B(0,\tfrac12)$. On each $B(0,r)$, $r<1$, the weight is bounded below, so Poincar\'e's inequality makes $z_k$ Cauchy in $H^2(B(0,r))$. The limit $z\in H^2_{\mathrm{loc}}(B)$ is defined modulo constants and solves $Lz=\widetilde p$ in distributions. Since $q^2\le q$, $q\nabla z_k$ converges in $L^2(B)$, identifying $R_Ap$ with \eqref{h:eq:transport}. No boundary trace of $z$ is needed. All terms of \eqref{h:eq:remainder} pass to the limit, so
\begin{equation}\label{h:eq:completed-remainder}
 C\norm p^2_{L^2(E)}-\norm{\nabla R_Ap}^2_{L^2(E)}=J_A\mathcal R_A[z],\qquad p\in L^2_0(E).
\end{equation}

\emph{The linear block attains the bound.} Since $-\Delta\rho=2t$, $G\nabla x_i=\frac{\rho}{2t}e_i$ and
\[
 S_Ex_i=\frac{\alpha_i}{t}x_i,
\]
in agreement with \eqref{h:eq:S-linear} and \eqref{h:eq:depol}. Combined with the completed bound and \eqref{h:eq:BA-spectral}, this proves $S_E\ge m/t$, $\inf\sigma(S_E)=m/t$ and $\CBA(E)=t/m$. For $b\in\ker(A-mI)$, $R_A(b\cdot x)=-\frac{\rho}{2m}b$. Its Laplacian is a constant vector, hence a gradient, so it is $V$-orthogonal to $\ker\mathsf D$ and is the minimum-energy inverse, with energy exactly $\frac tm\norm{b\cdot x}^2$.

\emph{Equality for arbitrary pressures.} For $d\ge3$ the Hessian coefficients in \eqref{h:eq:remainder} satisfy
\begin{equation}\label{h:eq:strict}
 \frac C2-1\ge\frac{d-2}2>0,\qquad C-\frac{\alpha_i}{\alpha_j}-\frac{\alpha_j}{\alpha_i}\ge\frac1m\sum_{k\ne i,j}\alpha_k\ge d-2>0 .
\end{equation}
Thus $\mathcal R_A[z]=0$ forces $\nabla^2z=0$, i.e.\ $z=a\cdot y+a_0$. The gradient term then forces $a\in\ker(A-mI)$, and transport gives $p=b\cdot x$ with $Ab=mb$. For $d=2$ with $\alpha_1=m<\alpha_2$, strictness persists: $\frac C2-1=\frac12(\frac{\alpha_2}m-1)>0$ and $C-\frac{\alpha_2}m-\frac m{\alpha_2}=1-\frac m{\alpha_2}>0$. If $\ip{S_Ep}p=\frac mt\norm p^2$, let $w=Gdp$ and $u=R_Ap$. Then
\[
 \norm p^2=\abs{\ip{\nabla w}{\nabla u}}\le\ip{S_Ep}p^{1/2}\norm{\nabla u}\le\norm p^2,
\]
so $\norm{\nabla R_Ap}^2=C\norm p^2$ and $\mathcal R_A[z]=0$. This proves the spectral equality statement of Theorem~\ref{h:thm:ellipsoid}. For the disk, $A=mI$, $C=2$ and $\mathcal R_A[z]=\int q^2(\Delta z)^2$. Thus the remainder vanishes for harmonic $z$. Conversely it can vanish only for harmonic $z$; since $Lz=2y\cdot\nabla z$ in that case, the corresponding pressure is harmonic. Formula \eqref{h:eq:ball-S}, and the orthogonal decomposition into harmonic pressures and its complement from \eqref{h:eq:harmonic-reduction}, show that the full bottom eigenspace is the mean-zero harmonic Bergman space.

\emph{An identity for the inverse Schur operator.} $R_{\min}p$ is $V$-orthogonal to $R_Ap-R_{\min}p\in\ker\mathsf D$, so
\begin{equation}\label{h:eq:Schur-certificate}
 \boxed{C\norm p^2-\ip{S_E^{-1}p}p=J_A\mathcal R_A[z]+\norm{\nabla(R_A-R_{\min})p}^2 .}
\end{equation}
For $d\ge3$, $\mathcal R_A[z]\ge\frac{d-2}2\int q^2\abs{\nabla^2z}^2+2t\int q\sum_i(\frac1m-\frac1{\alpha_i})z_i^2$, a weighted defect estimate in the potential variables.

\section{Extremal conjugate fields}\label{h:sec:conjugate}

We have identified the pressures at the bottom of the spectrum.
We now determine which two-forms can occur with them in a pair
attaining equality. There are two inequalities to examine, one coming
from Cauchy--Schwarz and the other from the energy estimate for $R_A$.
For $\delta g=dp$ choose $u=R_Ap$. By \eqref{h:eq:hodge-energy} and the completed bound,
\begin{equation}\label{h:eq:direct-FV}
 \norm p^2=\abs{\ip g{du}}\le\norm g\norm{du}\le\sqrt{C-1}\,\norm g\norm p,
\end{equation}
so $\norm p^2\le(C-1)\norm g^2$. The $1$ is removed because $\norm{\delta u}^2=\norm p^2$ is already accounted for in the Hodge energy. Now let $\alpha_i=m$, $p=x_i$, and
\[
 g=\frac1{t-m}\sum_{j\ne i}\alpha_jx_j\,dx_i\wedge dx_j=\frac{dx_i\wedge(Ax)^\flat}{t-m}.
\]
Then $\delta g=dx_i$ by \eqref{h:eq:d-delta}, and $dg=0$ since $(Ax)^\flat$ is exact. The moments $\int_Ex_j^2=\abs E/((d+2)\alpha_j)$ give $\norm p^2=\abs E/((d+2)m)$ and $\norm g^2=\abs E/((d+2)(t-m))$, with ratio $C-1$. Equality in \eqref{h:eq:direct-FV} forces, outside the disk case, $p=b\cdot x$ with $Ab=mb$, and $g=-du/(C-1)=b^\flat\wedge(Ax)^\flat/(t-m)$. This $g$ is orthogonal to $\ker\delta$, so adding a nonzero element of $\ker\delta$ strictly increases its norm. This proves \eqref{h:eq:extremal-pair}. In the Bergman language of \eqref{h:eq:beta}, the extremal monogenic fields are $F=b\cdot x-b^\flat\wedge(Ax)^\flat/(t-m)$.

On a disk, normalize both the harmonic scalar $p$ and its conjugate $v$ to have zero mean. The holomorphic function $f=p+iv$ then vanishes at the center by the mean-value property, so $\int_E f^2=0$. Taking real parts gives $\norm p_2^2=\norm v_2^2$. Thus every normalized conjugate pair is extremal. Conversely, adding a nonzero constant to $v$ strictly increases its norm, so equality requires precisely this normalization. This completes all equality cases in Theorem~\ref{h:thm:ellipsoid}.

\emph{Three-dimensional quaternionic form.} For $d=3$, the pair is $p=b\cdot x$, $\mathbf q=(Ax\times b)/(t-m)$. Then $\diver\mathbf q=0$, $\curl\mathbf q=-\nabla p$, and $\mathbf q\cdot\nu=0$ on $\partial E$, since $\nu\parallel Ax$. Hence $(i\partial_1+j\partial_2+k\partial_3)(p+\mathbf q)=0$. With the standard orientation, $\mathbf q^\flat=-*g$.

\emph{Ball check.} For a harmonic homogeneous $h_\ell$ of degree $\ell\ge1$ on the unit ball,
\begin{equation}\label{h:eq:ball-S}
 G\nabla h_\ell=\frac{(1-\abs x^2)\nabla h_\ell}{2(2\ell+d-2)},\qquad S_Bh_\ell=\frac{\ell}{2\ell+d-2}h_\ell .
\end{equation}
To verify the first formula, each $\partial_jh_\ell$ is harmonic of degree $\ell-1$, and Euler's identity gives
\[
 -\Delta\bigl((1-|x|^2)\partial_jh_\ell\bigr)
 =2(2\ell+d-2)\partial_jh_\ell.
\]
The numerator vanishes on the sphere, so Dirichlet uniqueness identifies the inverse. Taking minus the divergence and using $x\cdot\nabla h_\ell=\ell h_\ell$ proves the second formula. The harmonic homogeneous decomposition of the ball's harmonic $L^2$ space is complete, and $S=I$ on its orthogonal complement. Consequently the least value is $1/d$, attained only at $\ell=1$ when $d>2$; for $d=2$ every degree gives $\tfrac12$. In the reciprocal Cosserat parameter this is
\[
 \lambda_\ell=\frac{2\ell+d-2}{\ell};
\]
for $d=3$ one recovers $2+1/\ell$, and $\lambda_1=d=\CBA(B)$ is the upper endpoint.

\begin{remark}[A coincidence on the ball]\label{h:rem:ball-coincidence}
On the unit ball the Neumann--Poincar\'e eigenvalue on degree-$\ell$ harmonics is $(d-2)/(2(2\ell+d-2))$, so $\Gamma_B=\tfrac12I-K_B$ acts on $\nabla\mathcal H_\ell$ by $\ell/(2\ell+d-2)$. By \eqref{h:eq:ball-S}, this is exactly the eigenvalue of the Dirichlet operator $S_B$ on $\mathcal H_\ell$. On the ball, the free compression on harmonic gradients and the Dirichlet compression on harmonic pressures are isospectral, degree by degree. On a general ellipsoid they are not: on degree one the former has the depolarization factors $D_i$ and the latter the Dirichlet factors $\alpha_i/t$, by \eqref{h:eq:depol}.
For instance, if an ellipse has semiaxes $2$ and $1$, the
two numbers for $\Gamma_E$ on the constants are $1/3$ and $2/3$.
For $S_E$ on the linear pressures they are $1/5$ and $4/5$.
Thus in this example each of the two operators has trace one on
its first block, although even their least eigenvalues on these
blocks differ.
\end{remark}

\section{Torsion functions, second moments, and geometric rigidity}\topicmark{moment-matrix-torsion-bound}\label{h:sec:moments}

On an ellipsoid a linear pressure in the direction of a longest
semiaxis gives the optimal constant. For an arbitrary domain we can
still choose a direction in which a linear pressure of unit slope has
largest $L^2$ norm. We shall see that its energy under $S$ is independent
of the direction.
Let $\Om$ be bounded and connected with $C^2$ boundary, centroid $c$, $y=x-c$, $M=\int_\Om yy^{\mathsf T}$, and $\mu=\lambda_{\max}(M)$. Let $\tau=\tau_\Om$ be the torsion function and $T=\int_\Om\tau=\int_\Om\abs{\nabla\tau}^2$. For a unit eigenvector $e$ of $M$ with eigenvalue $\mu$, the pressure $p=e\cdot y$ has $\norm p^2=\mu$, $Gdp=\tau e$ and $\ip{Sp}p=T$, by \eqref{h:eq:S-linear}. Proposition~\ref{h:prop:constant-identity} and \eqref{h:eq:BA-spectral} give
\begin{equation}\label{h:eq:torsion-bound}
 \Gamma_{\mathrm{FV}}(\Om)+1\ge\mu/T .
\end{equation}

To eliminate $T$ from this estimate we approximate $\nabla\tau$
by linear fields. Integration by parts gives
$\int_\Om(\partial_i\tau)y_j=-T\delta_{ij}$. Hence the normal
equations for the best approximation $Cy$ read $CM=-TI$.
The next identity is the squared error of this approximation.
\par
\begin{lemma}[A torsion remainder identity]\label{h:lem:torsion-defect}
$\mathcal D_\tau:=\norm{\nabla\tau+TM^{-1}y}^2=T-T^2\tr(M^{-1})\ge0$.
\end{lemma}

\begin{proof}
Since $\tau=0$ on $\partial\Om$, integration by parts yields
\[
 \int_\Om\nabla\tau\cdot M^{-1}y
 =-\int_\Om\tau\,\diver(M^{-1}y)=-T\tr(M^{-1}).
\]
For the last term of the square we use the definition of $M$ to obtain
\[
 \int_\Om |M^{-1}y|^2
 =\tr\left(M^{-2}\int_\Om yy^{\mathsf T}\right)=\tr(M^{-1}).
\]
Using also $\|\nabla\tau\|^2=T$, we obtain
$T-2T^2\tr(M^{-1})+T^2\tr(M^{-1})$, as asserted.
\end{proof}

In particular $1/T\ge\tr(M^{-1})$, while every eigenvalue of $M$ is
at most $\mu$. Combining these observations with
\eqref{h:eq:torsion-bound}, we obtain
\begin{equation}\label{h:eq:moment-chain}
 \boxed{\Gamma_{\mathrm{FV}}(\Om)+1\ge\frac\mu T\ge\mu\tr(M^{-1})\ge d,}
\end{equation}
and, with $\mu_1,\dots,\mu_d$ the eigenvalues of $M$,
\begin{equation}\label{h:eq:quant-moment}
 \boxed{\Gamma_{\mathrm{FV}}(\Om)-(d-1)\ge\sum_{j=1}^d\Bigl(\frac\mu{\mu_j}-1\Bigr)+\frac\mu{T^2}\mathcal D_\tau .}
\end{equation}
The first term measures anisotropy of the second moments. The second is the squared failure of $\nabla\tau$ to be the affine field $-TM^{-1}y$, that is, the failure of $\tau$ to be quadratic.

\begin{proof}[Proof of Theorem~\ref{h:thm:moment}]
The inequality is \eqref{h:eq:moment-chain}. Equality in \eqref{h:eq:moment-bound} forces $\mathcal D_\tau=0$, so $\nabla\tau=-TM^{-1}(x-c)$. By connectedness, $\tau=a_0-\frac T2(x-c)^{\mathsf T}M^{-1}(x-c)$. Since $\tau>0$ in $\Om$ and $\tau=0$ on $\partial\Om$, we have $a_0>0$, $\Om\subseteq E_0:=\{x:a_0-\frac T2(x-c)^{\mathsf T}M^{-1}(x-c)>0\}$, an ellipsoid, and $\partial\Om\subseteq\partial E_0$. So $\Om$ is open and relatively closed in the connected set $E_0$, hence $\Om=E_0$; this also excludes holes. Conversely, for a centered ellipsoid $M=\frac{\abs E}{d+2}A^{-1}$, so $\mu\tr(M^{-1})=t/m=\Gamma_{\mathrm{FV}}(E)+1$. Finally, $\mu\tr(M^{-1})=\sum_j\mu/\mu_j\ge d$, with equality exactly when $M$ is scalar. For an ellipsoid this means a ball.
\end{proof}

\begin{remark}
The torsion function enters here exactly as the Newtonian potential $N\chi_\Om$ enters the degree-one NP analysis (Proposition~\ref{h:prop:depolarization}). The Friedrichs equality case reduces to the elementary statement \emph{quadratic torsion $\Rightarrow$ ellipsoid}. The NP equality case reduces to the deep converse of Newton's theorem, \emph{quadratic interior Newtonian potential $\Rightarrow$ ellipsoid}. The moment statement characterizes equality; it does not assert that second moments determine $\Gamma_{\mathrm{FV}}(\Om)$ for a general domain.
\end{remark}

% ============================================================================
% Part 4. Operator Approximation and Reproducing Kernels
% ============================================================================
\memoirpart{Operator Approximation and Reproducing Kernels}{%
Let $F$ be a harmonic field of norm one, and suppose that we know
its inner products with the members of an orthonormal family
$e_1,\ldots,e_n$. The number
\[
                1-\sum_{j=1}^n|\langle F,e_j\rangle|^2
\]
measures exactly what we have lost in replacing $F$ by its
projection. If we are permitted to choose the family, we might
simply take $e_1=F$. Our families, however, have to serve for many
fields at once. They will be chosen among polynomial gradients.

Suppose, more particularly, that the field to be projected is
$B_\Om f$, with $f$ itself in the trial space. The matrix of the
compression supplies the inner products. To calculate the error we
also need the norm of $B_\Om f$. This small observation accounts
for the presence of two matrices in the approximation problem and
for the choice of the sampling space in Chapter~\ref{ch:steklov}.

There is a second use for the same orthonormal family. Evaluate
its members at two points $x$ and $y$ and form
\[
                     \sum_{j=1}^n e_j(x)e_j(y)^* .
\]
This matrix is independent of the basis of the trial space. We
shall see what it reproduces and how it changes when the space is
enlarged. We shall return to the choice of polynomial fields on
an ellipse in Part~\ref{part:planar}.
}\label{part:approximation}

% ============================================================================
% Chapter 11
% ============================================================================
\chapter{Polynomial Approximation of Compact Operators in Schatten Classes}
\chaptermark{Polynomial Approximation in Schatten Classes}
\label{ch:approximation}
\topicmark{approximation-polynomial-finite-sections}
\topicmark{harmonic-gradient-space-polynomial-approximation}

Suppose that we wish to approximate $B=B_\Om=I-2\Gamma_\Om$ by an
operator of rank at most $N$. By Chapter~\ref{ch:bergman}, $B$ is a
real selfadjoint operator acting on the complexification of $\cG(\Om)$.
If we knew its eigenvectors, we could retain those corresponding to
the $N$ largest eigenvalues in absolute value. In general we do not
know these vectors. We shall look for approximating fields among the
gradients of harmonic polynomials.

Let $\FF_m$ consist of the gradients of harmonic polynomials of degree
at most $m$ and let $P_m$ be the orthogonal projection onto $\FF_m$
in the volume energy norm. We first compress $B$ to $\FF_m$ and then
retain at most $N$ modes of the compression. Thus we can increase the
degree $m$, and hence the size of the matrix to be diagonalized, while
keeping the rank bound $N$ fixed. How close can we come in this way
to the error of best approximation of rank at most $N$?

We first prove that harmonic polynomial gradients are dense in $\cG(\Om)$
exactly when the complement of $\overline\Om$ is connected; this covers every
domain satisfying the standing assumptions.
The finite-section identities themselves require no density assumption.
For $d\ge3$, the natural global errors are measured in
$\Schat p$, $p>d-1$, together with the operator-norm endpoint.  The
planar scale and its additional complex structure are developed in
Chapter~\ref{ch:planar}.  The zero residual at any one fixed degree is
interpreted geometrically by Theorem~\ref{thm:single-level}.

\section{Density and dimension of harmonic polynomial spaces}

For $m\ge1$ define
\[
\FF_m^{\mathbb R}=\{\nabla p:\Delta p=0,\ \deg p\le m\},
\qquad
\FF_m=\FF_m^{\mathbb R}\otimes\mathbb C.
\]

What kind of approximation is needed here? Uniform approximation of
a harmonic function on compact subsets of $\Om$ gives convergence
of its gradients on those subsets. It leaves the energy in a thin
neighborhood of the boundary uncontrolled. In the following theorem
the norm is taken over the entire domain. This is the point of using
an orthogonality argument in the energy space itself.

\begin{theorem}[Polynomial density]\label{a:thm:density}\label{a:lem:density}
\topicmark{polynomial-density}
Let $\Om\subset\R^d$, $d\ge2$, be a bounded Lipschitz domain.  The union
$\bigcup_{m\ge1}\FF_m$ is dense in $\cG(\Om)$ if and only if
$\R^d\setminus\overline\Om$ is connected.  In that case $P_m\to I$ strongly
on $\cG(\Om)$.
\end{theorem}

\begin{proof}
For the first implication we argue by orthogonality. Given a field
orthogonal to the polynomial gradients, we associate a potential with
it. Orthogonality will first give information about this potential far
from $\Om$. The connectedness hypothesis enters when we carry that
information back to the boundary.

\emph{Sufficiency.}  Assume that $\R^d\setminus\overline\Om$ is connected and
let $F=\nabla u\in\cG(\Om)$ be orthogonal to every $\FF_m$.  Put
\[
v=-\diver N(E_\Om F),\qquad
v(x)=\int_\Om\nabla_y\bigl[g_d(x-y)\bigr]\cdot F(y)\,dy .
\]
By \eqref{h:eq:free-grad}, $\nabla v=P_\nabla E_\Om F\in L^2(\R^d)$, and
$-\Delta v=-\diver(E_\Om F)$ in the sense of distributions.  Since $F$ is
divergence free in $\Om$ and $E_\Om F$ vanishes outside $\overline\Om$, the
function $v$ is harmonic in $\Om$ and in $\R^d\setminus\overline\Om$.

\emph{Step 1: $v$ vanishes near infinity.}  Choose $R$ with
$\overline\Om\subset\{\abs y<R\}$ and fix $x$ with $\abs x>R$.  The function
$y\mapsto g_d(x-y)$ is harmonic in the ball $\{\abs y<\abs x\}$.  Its
expansion in homogeneous harmonic polynomials of $y$ converges, together with
all derivatives, uniformly on $\{\abs y\le R\}$; this includes the logarithmic
kernel in the plane.  Hence $\nabla_y[g_d(x-\cdot)]$ is the limit in
$L^2(\Om)$ of elements of $\bigcup_m\FF_m$, and the orthogonality of $F$ gives
$v(x)=0$.

\emph{Step 2: $v$ vanishes outside $\overline\Om$.}  The open set
$\R^d\setminus\overline\Om$ is connected, $v$ is harmonic there, and $v=0$
on $\{\abs x>R\}$.  Unique continuation gives $v=0$ on
$\R^d\setminus\overline\Om$.

\emph{Step 3: $v$ has zero trace.}  By Steps~1 and~2, $v$ is a compactly
supported distribution with gradient in $L^2(\R^d)$, so $v\in H^1(\R^d)$.
The Lipschitz boundary has measure zero; thus $v=0$ almost everywhere outside
$\Om$.  On a Lipschitz domain this implies $v|_\Om\in H^1_0(\Om)$
\cite[Chapter~3]{h:McLean}.

\emph{Step 4: $P_\nabla E_\Om F=0$.}  The restriction $\nabla v|_\Om$ is the
gradient of a harmonic function of finite energy, and also the gradient of an
element of $H^1_0(\Om)$.  The orthogonal decomposition
$\nabla H^1(\Om)=\cG(\Om)\oplus\nabla H^1_0(\Om)$ of
Chapter~\ref{ch:hodge} gives $\nabla v=0$ in $\Om$.  With Step~2,
$P_\nabla E_\Om F=\nabla v=0$ in $L^2(\R^d)$.

\emph{Step 5: $F=0$.}  For every $\varphi\in C_c^\infty(\R^d)$,
\[
\int_\Om\nabla u\cdot\nabla\varphi\,dx
=\int_{\R^d}E_\Om F\cdot\nabla\varphi\,dx
=\int_{\R^d}P_\nabla E_\Om F\cdot\nabla\varphi\,dx=0 ,
\]
because $\nabla\varphi$ is a gradient field and $P_\nabla$ is a real symmetric
projection.  Restrictions of test functions are dense in $H^1(\Om)$ because
$\Om$ is Lipschitz.  Letting $\varphi|_\Om\to\overline u$ in $H^1(\Om)$ gives
$\norm{\nabla u}_{L^2(\Om)}=0$.

This last step used test functions which need not vanish on
$\partial\Om$. Testing only against functions supported in $\Om$
would merely recover the harmonicity of $u$, which we knew to begin with.

\emph{Necessity.}  Suppose that $\R^d\setminus\overline\Om$ has a bounded
component $D$, and fix $a\in D$.  Near each boundary point the complement of
$\overline\Om$ lies on one side of a Lipschitz graph, so $\partial D$ is a
union of components of $\partial\Om$, the set $\Om\cup\overline D$ is open,
and $\overline D$ has positive distance from the rest of $\R^d\setminus\Om$.
Choose $\chi\in C_c^\infty(\Om\cup\overline D)$ with $\chi=1$ on a
neighborhood of $\overline D$, and define the bounded functional
\[
\ell(F)=\int_\Om F\cdot\nabla\chi\,dx,\qquad F\in\cG(\Om).
\]
If $h$ is harmonic on a neighborhood of $\overline\Om\cup\overline D$, in
particular if $h$ is a harmonic polynomial, then $\nabla\chi=0$ on $D$ and
\[
\ell(\nabla h)=\int_{\Om\cup\overline D}\nabla h\cdot\nabla\chi\,dx
=-\int_{\Om\cup\overline D}\chi\,\Delta h\,dx=0 .
\]
The field $F_a=\nabla g_d(\cdot-a)|_\Om$ is smooth on $\overline\Om$ and
belongs to $\cG(\Om)$.  Since $\nabla\chi$ vanishes near $a$ and
$-\Delta g_d(\cdot-a)=\delta_a$,
\[
\ell(F_a)=\int_{\R^d}\nabla g_d(x-a)\cdot\nabla\chi(x)\,dx=\chi(a)=1 .
\]
Thus $\ell$ annihilates $\bigcup_m\FF_m$ and not $\cG(\Om)$.  Up to sign,
$\ell(F)$ is the flux of $F$ through $\partial D$.

Finally, the projections $P_m$ are nested, so they converge strongly to the
projection onto the closure of $\bigcup_m\FF_m$.
\end{proof}

A domain satisfying the standing assumptions is bounded, smooth, and has
connected boundary $\Ga$.  By the Jordan--Brouwer separation theorem,
$\R^d\setminus\Ga$ has exactly two components; one is $\Om$, and the other is
$\R^d\setminus\overline\Om$.  Theorem~\ref{a:thm:density} therefore gives the
polynomial density property
\begin{equation}\tag{PD}\label{a:eq:PD}
\overline{\bigcup_{m\ge1}\FF_m}^{\,L^2(\Om)}=\cG
\end{equation}
on every such domain, without convexity or any other geometric restriction.
Every assertion below that polynomial sections converge to the full operator
or kernel rests on \eqref{a:eq:PD}.  Finite-section identities and error
inequalities do not use it.

\begin{remark}[The obstruction: bounded complementary components]
\label{a:rem:density-obstruction}
The proof identifies the orthogonal complement of the polynomial gradients on
an arbitrary bounded Lipschitz domain.  For $F\in\cG(\Om)$ let
$v_F=-\diver N(E_\Om F)$.  Then $F\perp\bigcup_m\FF_m$ if and only if $v_F$
vanishes on the unbounded component of $\R^d\setminus\overline\Om$.  One
direction is Steps~1 and~2.  For the other, the terms of the multipole
expansion of $v_F$ at infinity have distinct degrees of homogeneity, and
their coefficients are the pairings of $F$ with gradients of homogeneous
harmonic polynomials; if $v_F=0$ near infinity, all pairings vanish.

The smooth annulus $\{a<\abs x<b\}\subset\R^d$, $d\ge3$, has disconnected
boundary and displays the obstruction explicitly.  The field
$F=\nabla\abs x^{2-d}$ is orthogonal to every harmonic polynomial gradient:
Green's identity reduces the pairing to the difference of two spherical
means, both equal to the polynomial's value at zero.  Moreover
\[
S(\partial_\nu\abs x^{2-d})=\abs x^{2-d}-b^{2-d}
\quad\hbox{inside the annulus},
\]
so $B_\Om F=-F$.  Thus $P_mF=0$ and $\norm{B_\Om-P_mB_\Om P_m}\ge1$ for
every $m$.

When $\R^d\setminus\overline\Om$ has bounded components $D_1,\dots,D_k$, the
polynomial filtration is completed by poles in the holes, as in Runge's
theorem.  Fix $a_j\in D_j$.  The gradients of the functions
$\partial^\alpha g_d(\cdot-a_j)$, for all multi-indices $\alpha$ and
$1\le j\le k$, together with the polynomial gradients, span a dense subspace
of $\cG(\Om)$.  Indeed, orthogonality to these fields forces all derivatives
of $v_F$ to vanish at $a_j$, hence $v_F=0$ on $D_j$ by real analyticity, and
Steps~3--5 apply without change.
\end{remark}

\begin{remark}[Regularity of the boundary]
\label{a:rem:density-regularity}
Connectedness of $\R^d\setminus\overline\Om$ is a topological condition, but
Step~3 uses the boundary regularity: a function in $H^1(\R^d)$ which vanishes
outside $\overline\Om$ must belong to $H^1_0(\Om)$.  This stability property
is of the type studied by Keldysh for the Dirichlet problem, and it cannot be
omitted.  Let $\Om$ be the unit disc with a radial slit removed.  The
complement of $\overline\Om$ is connected.  Limits in $L^2(\Om)$ of polynomial
gradients are gradients of harmonic functions in $H^1$ of the full disc, since
the slit has measure zero.  A finite-energy harmonic function on $\Om$ with
different boundary values on the two sides of the slit, such as a branch of
$\operatorname{Im}\sqrt{z-z_0}$ with $z_0$ the tip of the slit, has a gradient
in $\cG(\Om)$ outside this closed subspace.
\end{remark}

\begin{remark}[Relation to classical approximation theorems]
\label{a:rem:density-literature}
\topicmark{polynomial-density-history}
In the plane, let $\Om$ be simply connected.  The map
$\nabla u\mapsto \partial_xu-i\,\partial_yu$ is a real-linear isometry of the
real harmonic gradients onto the Bergman space of square-integrable analytic
functions on $\Om$, and it carries $\FF_m^{\R}$ onto the complex polynomials
of degree at most $m-1$.  Theorem~\ref{a:thm:density} then becomes the
statement that polynomials are dense in the Bergman space of a Lipschitz
Jordan domain.  This is Carleman's theorem \cite{a:Carleman1923}, valid for
all Jordan domains and extended by Farrell \cite{a:Farrell1934} and
Markushevich to Carath\'eodory domains.  Approximation in the mean by analytic
functions and by solutions of elliptic equations on general sets was
characterized in capacitary terms by Havin \cite{a:Havin1968} and Hedberg
\cite{a:Hedberg1973}.

In higher dimensions the first-order system $dF=0$, $\delta F=0$ defining
harmonic fields is overdetermined and has no fundamental solution acting from
the right.  Runge-type and Hartogs--Rosenthal-type theorems for uniform
approximation on compact sets by harmonic vector fields and harmonic
differential forms were obtained by Havin and his collaborators
\cite{a:PresaHavin1995,a:Havin1996,a:MalinnikovaHavin1997,a:SmirnovHavin1998};
see also \cite{a:Dubashinskiy2011}.  In that theory the admissible singular
sets of the approximants are governed by the homology of the complement of
the compact set.  The fields approximated here are exact: they are gradients
of single-valued harmonic potentials.  For such fields the question reduces
to the scalar Laplace equation, a Newtonian fundamental solution is
available, and only the bounded components of the complement enter.  The
proof above, in the volume energy norm up to the boundary, requires nothing
beyond the Helmholtz projection.  On convex and star-shaped domains a dilation
argument combined with harmonic Runge--Walsh approximation gives another
proof, with quantitative rates
\cite{a:BagbyBosLevenberg,a:HiptmairEtAl,a:Bogovskii}.
A closed and co-closed field which is not a gradient, as on a solid torus,
lies outside $\cG(\Om)$ and outside the scope of
Theorem~\ref{a:thm:density}.
\end{remark}

Let $\mathcal H_\ell$ denote homogeneous harmonic polynomials of degree $\ell$. Then
\[
h_{d,\ell}:=\dim\mathcal H_\ell
 =\binom{d+\ell-1}{d-1}-\binom{d+\ell-3}{d-1}.
\]
Summing and removing the one-dimensional kernel of the gradient gives
\[
\boxed{\begin{aligned}
d_m:=\dim\FF_m
 &=\binom{d+m}{d}-\binom{d+m-2}{d}-1\\
 &=\binom{d+m-1}{d-1}+\binom{d+m-2}{d-1}-1.
\end{aligned}}
\]
Thus
\[
d_m\sim\frac{2}{(d-1)!}m^{d-1}.
\]
The polynomial degree and the retained rank are therefore genuinely different parameters.

\section{Schatten--von Neumann class estimates}\label{a:sec:schatten}
\topicmark{schatten-ideal-2}

We recall only the ideal facts needed below. For $1\le p<\infty$, the Schatten class $\Schat p$ consists of compact operators $T$ with
\[
\norm T_{\Schat p}^p=\sum_{j\ge1}s_j(T)^p<\infty.
\]
We set $\Schat\infty=\mathcal K$ with the operator norm. The weak class $\weakS q$ consists of compact operators satisfying
\[
\sup_{j\ge1}j^{1/q}s_j(T)<\infty.
\]

On a smooth boundary $\Ga$ of dimension $d-1$, the NP operator is pseudodifferential of order $-1$ for $d\ge3$. Therefore
\[
s_j(B_\Om)=O(j^{-1/(d-1)}),
\]
and hence
\[
\boxed{\quad B_\Om\in\weakS{d-1}\cap\bigcap_{p>d-1}\Schat p.\quad}
\]
A convenient way to see that the same ideal statement holds in the energy realization is to symmetrize on the full boundary space. For $d\ge3$, the single layer $S$ is positive elliptic of order $-1$, and
\[
U_S=S^{1/2}:H^{-1/2}(\Ga)_S\longrightarrow L^2(\Ga)
\]
is unitary. Put $h=S^{-1/2}1$ and $\mathcal L=h^\perp$. Since $\ip{\varphi}{1}=\ip{U_S\varphi}{h}_{L^2}$, the restriction $U_S:\mathscr H_0^*\to\mathcal L$ is unitary. Plemelj symmetrization gives
\[
\widetilde K= S^{1/2}K^*S^{-1/2},
\]
a selfadjoint pseudodifferential operator of order $-1$ on $L^2(\Ga)$. The identity $K1=\tfrac12 1$ gives $\widetilde K h=\tfrac12 h$, so $\mathcal L$ is reducing. Theorem~\ref{a:prop:unitary} identifies $B_\Om$ unitarily with $2\widetilde K|_{\mathcal L}$. Thus the Schatten membership and weak critical estimate concern the actual singular numbers of the harmonic-field realization. The same conclusion is also encoded in the Carleman factorization of the layer operators.

\subsection{Strong polynomial compression in \texorpdfstring{$\Schat p$}{S-p}}

There is a small difficulty in applying the density theorem to an
operator. However large we take $m$, a field of norm one orthogonal
to $\FF_m$ has error one under projection. The situation changes
if we first apply a compact operator to the unit ball. Its image is
relatively compact and the convergence is uniform there. To obtain
the corresponding assertion in a Schatten norm we shall use the
same idea on a finite-dimensional image and estimate the rest in
the ideal norm.

\begin{lemma}[Ideal convergence of compressions]\label{a:lem:Spcompression}
\topicmark{compression-convergence-in-schatten-ideal}
Let $T\in\Schat p$, $1\le p<\infty$, and let $P_m$ be orthogonal projections converging strongly to $I$. Then
\[
\norm{T-P_mTP_m}_{\Schat p}\longrightarrow0.
\]
Moreover, if the projections are increasing and $T_m=P_mTP_m$, then
\[
s_j(T_m)\le s_j(T_{m+1})\le s_j(T)
\]
for every fixed $j$, and $s_j(T_m)\uparrow s_j(T)$.
\end{lemma}

\begin{proof}
Fix $\delta>0$ and choose a finite-rank operator $F$ with
$\|T-F\|_{\Schat p}<\delta$. On the finite-dimensional spaces
$\ran F$ and $\ran F^*$, the convergence $P_m\to I$ is uniform on
the unit ball. Consequently both $(I-P_m)F$ and $F(I-P_m)$ tend to
zero in operator norm. Their ranks are bounded by $\rank F$, so the
convergence holds in $\Schat p$ as well. Writing
$F-P_mFP_m=(I-P_m)F+P_mF(I-P_m)$ gives convergence for $F$.
To pass to $T$ we use the ideal inequality and obtain
\[
\norm{T-P_mTP_m}_{\Schat p}
\le 2\norm{T-F}_{\Schat p}+\norm{F-P_mFP_m}_{\Schat p}.
\]
This proves convergence. The singular-value inequalities follow from the ideal compression inequality $s_j(PTP)\le s_j(T)$. Nestedness gives $T_m=P_mT_{m+1}P_m$, hence monotonicity. The $\Schat p$ convergence implies convergence of each singular number to the corresponding singular number of $T$.
\end{proof}

By \eqref{a:eq:PD}, application to $T=B_\Om$ and the polynomial projections gives
\[
\eps_{m,p}:=\norm{B_\Om-B_m}_{\Schat p}\to0,
\qquad B_m=P_mB_\Om P_m.
\]
This is the geometric compression error in the polynomial approximation theorem.

\subsection{Best rank error in \texorpdfstring{$\Schat p$}{S-p}}

For a compact operator $T$ define
\[
E_{N,p}(T)=\inf_{\rank R\le N}\norm{T-R}_{\Schat p},
\qquad1\le p<\infty.
\]
\begin{proposition}[Best rank error]\label{a:prop:best-rank}
\topicmark{approximation-best-rank-error}
For $1\le p<\infty$,
\[
\boxed{\quad
E_{N,p}(T)=\left(\sum_{j>N}s_j(T)^p\right)^{1/p}.
\quad}
\]
For $p=\infty$ the corresponding formula is
$E_{N,\infty}(T)=s_{N+1}(T)$.
\end{proposition}

\begin{proof}
Truncating a Schmidt expansion after $N$ terms gives an operator of rank
at most $N$ with the stated error.  Conversely, if $\rank R\le N$,
the min--max characterization of singular numbers gives
$s_{j+N}(T)\le s_j(T-R)$ for every $j\ge1$.  Indeed, a subspace on
which $T-R$ is small can be intersected with $\Ker R$, losing at most
$N$ dimensions.  Raising this inequality to the power $p$ and summing
proves the lower bound.  Taking $j=1$ gives the operator-norm lower
bound.  See also \cite{a:Simon}.
\end{proof}

When $T$ is real selfadjoint, the signed spectral truncation
\[
T_N=\sum_{j=1}^N\lambda_jv_j\otimes v_j,
\qquad \abs{\lambda_1}\ge\abs{\lambda_2}\ge\cdots,
\]
attains this infimum simultaneously for every $p\in[1,\infty]$. Thus the optimum does not require leaving the real selfadjoint class.

\section{Polynomial approximation in Schatten classes via Takagi factorization}\label{a:sec:schattenTakagi}
\sectionmark{Approximation via Takagi factorization}
\topicmark{takagi-expansion}

Let $C$ be coefficient conjugation on the complexified field space and $A=BC$. Since multiplication by a conjugation preserves singular values and every Schatten norm, the linear and antilinear formulations are equivalent for approximation purposes.

\begin{proposition}[Compact Takagi expansion]
Let $A$ be compact and symmetric antilinear on a complex Hilbert space. There are orthonormal vectors $u_j$ and nonnegative numbers $s_j\downarrow0$ such that
\[
Au_j=s_ju_j,
\qquad
Af=\sum_js_j\ip{u_j}{f}u_j.
\]
For every $p\in[1,\infty]$, truncation after $N$ terms is a best rank-$N$ approximation in $\Schat p$ among all antilinear operators, and also among symmetric antilinear operators.
\end{proposition}

\begin{proof}
The square $A^2$ is linear, compact, positive and selfadjoint. Let
$H_s$ be its eigenspace for $s^2>0$. Since $A$ commutes with its
square and $s^2$ is real, $A$ maps $H_s$ into itself. On this space
$J=A/s$ satisfies $J^2=I$ and
$\|Jf\|^2=s^{-2}\langle A^2f,f\rangle=\|f\|^2$.
Thus $J$ is a conjugation. Every $f\in H_s$ can be written as
\[
 f=\tfrac12(f+Jf)+i\,\tfrac{f-Jf}{2i}.
\]
Both $(f+Jf)/2$ and $(f-Jf)/(2i)$ are fixed by $J$.
The fixed vectors form a real Hilbert space.
A real orthonormal basis of it is therefore a complex orthonormal basis
of $H_s$. For every vector $u$ of this basis we have $Au=su$.

We carry out this construction on each positive eigenspace. Since
$\ker A^2=\ker A$, the spectral decomposition of $A^2$ and antilinearity
give the stated expansion. Its coefficients $s_j$ are the singular
values. Composing with a conjugation reduces the best rank problem
to the linear one, and the truncated expansion is itself symmetric.
Hence imposing symmetry does not increase the optimal error.
\end{proof}

For the real selfadjoint finite section $B_m$, choose real orthonormal eigenfields satisfying
\[
B_mv_{j,m}=\beta_{j,m}v_{j,m},
\qquad
\abs{\beta_{1,m}}\ge\cdots\ge\abs{\beta_{d_m,m}}.
\]
Set
\[
R_{N,m}=\sum_{j=1}^{\min(N,d_m)}\beta_{j,m}v_{j,m}\otimes v_{j,m}.
\]
The sign of a real eigenvalue is easily incorporated in the choice of
a Takagi vector. Indeed, if $\beta_{j,m}<0$, then
\[
 A_m(iv_{j,m})=-iB_mv_{j,m}=|\beta_{j,m}|\,iv_{j,m}.
\]
For $\beta_{j,m}\ge0$ we keep $v_{j,m}$. Thus we may use a real
symmetric eigensolver and arrange the eigenvalues in decreasing order
of their absolute values. In forming $R_{N,m}$ for the linear operator
$B_m$ we retain their original signs.

\begin{theorem}[Polynomial approximation in Schatten classes via Takagi factorization]\label{a:thm:SpTakagi}
\topicmark{approximation-signed-spectral-truncation}\label{a:thm:intro-main}
Let $d\ge3$, let $p>d-1$, and let $B=B_\Om$. Then for every $m$ and $N$,
\[
E_{N,p}(B)
\le \norm{B-R_{N,m}}_{\Schat p}
\le E_{N,p}(B_m)+\eps_{m,p}
\le E_{N,p}(B)+\eps_{m,p}.
\]
The same error is obtained for $A=BC$ and the Takagi approximant $R_{N,m}C$.
\end{theorem}

\begin{proof}
The lower bound follows because $R_{N,m}$ has rank at most $N$. Since $R_{N,m}$ is the exact signed spectral truncation of $B_m$,
\[
\norm{B_m-R_{N,m}}_{\Schat p}=E_{N,p}(B_m).
\]
Hence
\[
\norm{B-R_{N,m}}_{\Schat p}
\le\norm{B-B_m}_{\Schat p}+E_{N,p}(B_m).
\]
Compression gives $s_j(B_m)\le s_j(B)$ for every $j$, so $E_{N,p}(B_m)\le E_{N,p}(B)$. Composition on the right by $C$ preserves rank and every Schatten norm.
\end{proof}

\begin{corollary}[Fixed and increasing ranks]\label{a:cor:ranklimits}
For fixed $N$,
\[
\norm{B-R_{N,m}}_{\Schat p}\longrightarrow E_{N,p}(B).
\]
Uniformly in $N$,
\[
0\le \norm{B-R_{N,m}}_{\Schat p}-E_{N,p}(B)\le\eps_{m,p}.
\]
If $N=N(m)\to\infty$, then
\[
\norm{B-R_{N(m),m}}_{\Schat p}\to0.
\]
If in addition $\eps_{m,p}=o(E_{N(m),p}(B))$, then the ratio of the actual error to the best rank error tends to one.
\end{corollary}

\begin{remark}[Operator norm as endpoint]
The operator-norm endpoint is the case $p=\infty$:
\[
s_{N+1}(B)
\le\norm{B-R_{N,m}}
\le s_{N+1}(B)+\norm{B-B_m}.
\]
This remains useful when one wants worst-mode control, but it no longer carries the whole spectral tail.
\end{remark}

\subsection{Stability of retained singular subspaces}

When a singular value is multiple, individual singular vectors can
change even under an arbitrarily small perturbation. We therefore
compare the subspaces spanned by the retained vectors. To separate
that subspace from the discarded one, suppose that
\[
s_N(B)^2>s_{N+1}(B)^2
\]
and put
\[
\alpha=s_N(B)^2,\qquad \beta=s_{N+1}(B)^2,\qquad g=\alpha-\beta>0.
\]
Set $T=B^2$, $T_m=B_m^2$, and
\[
\delta_m=\norm{T-T_m}.
\]
Since
\[
B_m^2-B^2=(B_m-B)B_m+B(B_m-B),
\]
one has
\[
\delta_m\le(\norm{B_m}+\norm B)\norm{B_m-B}\le2\norm B\norm{B_m-B}.
\]
If $\delta_m<g/2$, define the spectral projections
\[
E=1_{((\alpha+\beta)/2,\infty)}(B^2),
\qquad
E_m=1_{((\alpha+\beta)/2,\infty)}(B_m^2).
\]
Both projections have rank $N$ by the min--max principle.  Their
separation can be estimated directly.  Write $Q_m=I-E_m$ and regard
$Q_mE$ as an operator from $E\cG$ into $Q_m\cG$.  The relation
\[
(T_m|_{Q_m\cG})(Q_mE)-(Q_mE)(T|_{E\cG})
=Q_m(T_m-T)E
\]
is a Sylvester equation.  The spectrum of the first coefficient lies
below $\beta+\delta_m$ and that of the second above $\alpha$.
The integral formula for the inverse Sylvester operator therefore gives
$\norm{Q_mE}\le\delta_m/(g-\delta_m)$.  For example, after subtracting
$\beta+\delta_m$ from both coefficients, its inverse is the convergent
integral of the two contractive semigroups, with decay
$e^{-t(g-\delta_m)}$.  Interchanging $T$ and $T_m$ gives the same
bound for $(I-E)E_m$.  The identity
$\norm{E_m-E}=\max\{\norm{(I-E_m)E},\norm{(I-E)E_m}\}$ now yields
\[
\norm{E_m-E}\le\frac{\delta_m}{g-\delta_m}.
\]
Consequently, for the retained signed operator $B_mE_m$,
\[
\norm{B_mE_m-BE}
\le\norm{B_m-B}+\norm B\frac{\delta_m}{g-\delta_m}.
\]
The same estimate holds after composition with the conjugation $C$. Working with $B^2$ treats a singular cluster containing both $+s$ and $-s$ simultaneously. If $s_N(B)=s_{N+1}(B)$, an individual cut through the cluster is not canonical; retaining the whole cluster restores a stable spectral projection.

\section{Critical weak Schatten classes and spectral asymptotics}\label{a:sec:critical}
\topicmark{weak-schatten-ideal}

Assume throughout this section that $d\ge3$. The estimate $s_j(B)=O(j^{-1/(d-1)})$ places the operator at the critical weak class $\weakS{d-1}$. Thus
\[
\abs B^{d-1}\in\weakS1,
\]
and under the smooth connected-boundary hypotheses $\abs B^{d-1}$ is not
of trace class, since its leading Weyl coefficient is strictly positive.
Indeed, the singular values of this power are then asymptotic to a
positive constant divided by $j$, so their sum diverges logarithmically.

For the smooth connected-boundary domains considered in Chapter~\ref{ch:weyl},
Lemma~\ref{lem:iso-absolute-weyl} gives the Weyl law
\[
s_j(B)\sim c_\Om j^{-1/(d-1)},\qquad
c_\Om=2D(\Gamma)^{1/(d-1)}.
\]
Thus for every $p>d-1$,
\[
\begin{aligned}
E_{N,p}(B)^p
&\sim c_\Om^p\sum_{j>N}j^{-p/(d-1)}\\
&\sim c_\Om^p\frac{d-1}{p-d+1}
N^{1-p/(d-1)}.
\end{aligned}
\]
Therefore
\[
\boxed{\quad
E_{N,p}(B)
\sim c_\Om
\left(\frac{d-1}{p-d+1}\right)^{1/p}
N^{1/p-1/(d-1)}.
\quad}
\]
Since $d_m\asymp m^{d-1}$, the optimal error at polynomial rank is of scale
\[
E_{d_m,p}(B)\asymp m^{-1+(d-1)/p}.
\]
This is the reference value against which any degree-$m$ polynomial compression should be compared.

At the critical exponent the same Weyl law gives
\[
\sum_{j\le N}s_j(B)^{d-1}\sim c_\Om^{d-1}\log N.
\]
Theorem~\ref{thm:iso-dixmier} identifies this coefficient with the
Dixmier trace of $|B|^{d-1}$, equal to $2^{d-1}D(\Gamma)$, and proves
its sharp spherical lower bound. The ordinary convergence of the
logarithmic means does not require an ellipticity assumption.

\section{Schatten block errors and the residual Gram matrix}\label{a:sec:blockSp}
\topicmark{residual-block-error-estimate}

Fix $m$, let $P=P_m$, $Q=I-P$, and let $R=R_{N,m}$. Relative to $\cG=P\cG\oplus Q\cG$,
\[
B-R=
\begin{pmatrix}
D&X^*\\
X&Y
\end{pmatrix},
\]
where
\[
D=PBP-R,\qquad X=QBP,\qquad Y=QBQ.
\]
Define
\[
\rho_p=\norm D_{\Schat p},
\qquad
\eta_p=\norm X_{\Schat p},
\qquad
\theta_p=\norm Y_{\Schat p}.
\]
The first quantity is explicit from the discarded finite-section eigenvalues:
\[
\rho_p=\left(\sum_{j>N}\abs{\beta_{j,m}}^p\right)^{1/p}.
\]

\begin{proposition}[Schatten block bound]\label{a:prop:blockSp}
For $1\le p<\infty$,
\[
\norm{B-R}_{\Schat p}
\le (\rho_p^p+\theta_p^p)^{1/p}+2^{1/p}\eta_p.
\]
For the compression error,
\[
\eps_{m,p}
\le \theta_p+2^{1/p}\eta_p.
\]
If $P\cG$ is invariant under $B$, then $X=0$ and
\[
\norm{B-R}_{\Schat p}^p=\rho_p^p+\theta_p^p,
\qquad
\eps_{m,p}=\theta_p.
\]
\end{proposition}

\begin{proof}
Split the error into its diagonal and off-diagonal blocks:
\[
\begin{pmatrix}D&0\\0&Y\end{pmatrix}
+
\begin{pmatrix}0&X^*\\X&0\end{pmatrix}.
\]
The Schatten $p$ norm of the first matrix is
$(\rho_p^p+\theta_p^p)^{1/p}$. To compute the norm of the second,
observe that its square is
\[
 \begin{pmatrix}X^*X&0\\0&XX^*\end{pmatrix}.
\]
The two diagonal entries have the same nonzero eigenvalues with the
same multiplicities. Thus each nonzero singular value of $X$ occurs
twice in the off-diagonal matrix, accounting for the factor $2^{1/p}$
in its norm $2^{1/p}\eta_p$. The triangle inequality proves the bound.
For $B-PBP$ we take $D=0$. If $X=0$, only the diagonal matrix remains
and we obtain the asserted equalities.
\end{proof}

The coupling operator has the positive identity
\[
X^*X=P BQBP=PB^2P-(PBP)^2\ge0.
\]
Thus the square $B^2$ remains structurally important even though it need not be trace class. It measures precisely the failure of the polynomial flag to reduce the operator.

\section{Energy matrices and Schatten residuals}\label{a:sec:matrices}
\topicmark{gram-matrix-energy-normalization}

Choose a real harmonic polynomial basis $p_1,\dots,p_n$ modulo constants, with $n=d_m$, and put
\[
g_a=\nabla p_a,
\qquad
h_a=\partial_\nu p_a.
\]
Let $G:\mathbb R^n\to\FF_m$ be the synthesis map. Its energy Gram matrix is
\[
D=G^*G,
\qquad
D_{ab}=\int_\Om g_b\cdot g_a\,dx.
\]
The interaction matrix is
\[
C_{ab}=\ip{P_\nabla E_\Om g_b}{P_\nabla E_\Om g_a}_{L^2(\mathbb R^d)}
=\ip{Sh_b}{h_a}_{\Ga},
\]
or explicitly
\[
C_{ab}=\iint_{\Ga\times\Ga}g_d(x-y)h_a(x)h_b(y)\,d\sigma(x)d\sigma(y).
\]
Set
\[
Q=G^*BG=D-2C.
\]
Then
\[
0\le C\le D,
\qquad
-D\le Q\le D.
\]

Let $D=LL^T$ be a Cholesky factorization and define $V=GL^{-T}$. Then $V$ is an isometry onto $\FF_m$, and the orthonormal finite-section matrix is
\[
M=V^*BV=L^{-1}QL^{-T}.
\]
It is real symmetric with $-I\le M\le I$. Solving
\[
Mw_j=\beta_jw_j
\]
is equivalent to the generalized eigenproblem
\[
Qc_j=\beta_jDc_j,
\qquad c_j^TDc_k=\delta_{jk},
\qquad c_j=L^{-T}w_j.
\]

\subsection{The residual Gram matrix and Schatten norm identities}

For a single unit vector $g$ the quantity we would compute is
\[
           \|Bg\|^2-|\langle Bg,g\rangle|^2.
\]
For several vectors it matters that an image may have a component
along \emph{another} trial vector. For instance, if $B$ interchanges
two orthonormal vectors, each of the two scalar expressions is one,
whereas the error for their span is zero. We must therefore project
each image onto the entire space before taking the inner products.

Define
\[
H^{(2)}_{ab}=\ip{Bg_b}{Bg_a},
\qquad
R_m=H^{(2)}-QD^{-1}Q.
\]
To see what has been subtracted here, recall that $P_m=GD^{-1}G^*$.
Thus $QD^{-1}Q$ is the Gram matrix of the projected fields $P_mBg_a$.
Resolving each $Bg_a$ into two orthogonal components gives
\[
(R_m)_{ab}=\ip{(I-P_m)Bg_b}{(I-P_m)Bg_a},
\qquad R_m\ge0.
\]
In orthonormal coordinates put
\[
\widehat R_m=L^{-1}R_mL^{-T}.
\]
This is exactly the matrix of $X^*X$ on $\FF_m$, where $X=(I-P_m)BP_m$.

\begin{proposition}[Residual spectral moments]\label{a:prop:residualSp}
\topicmark{residual-spectral-moments}
For every $p\ge1$,
\[
\boxed{\quad
\norm{(I-P_m)BP_m}_{\Schat p}^p
=\Tr\big(\widehat R_m^{p/2}\big).
\quad}
\]
In particular,
\[
\norm{(I-P_m)BP_m}^2=\norm{\widehat R_m},
\]
while
\[
\norm{(I-P_m)BP_m}_{\Schat2}^2=\Tr\widehat R_m.
\]
For the natural approximation exponents $p>d-1$, the same matrix therefore measures the coupling in precisely the Schatten ideal used by Theorem~\ref{a:thm:SpTakagi}.
\end{proposition}

\begin{corollary}[Ellipsoidal rigidity from invariance residuals]
\label{a:cor:residual-rigidity}
\topicmark{ellipsoid-residual-characterization}
Under the standing smoothness and connected-boundary hypotheses, for
each fixed $m\ge1$ the following are equivalent:
\[
R_m=0,\qquad \widehat R_m=0,\qquad
(I-P_m)BP_m=0,\qquad \Om\text{ is an ellipsoid}.
\]
\end{corollary}

\begin{proof}
The Cholesky factors are invertible, and $\widehat R_m$ is the matrix of
$X_m^*X_m$ for $X_m=(I-P_m)BP_m$.  Its vanishing is therefore exactly
the invariance $B\FF_m\subset\FF_m$.  Theorem~\ref{thm:single-level}
identifies this condition with ellipsoidal geometry, in every dimension
$d\ge2$.  Conversely every polynomial subspace $\FF_m$ reduces the operator on an
ellipsoid.
\end{proof}

\begin{remark}[Fixed degree and increasing degree]
The corollary detects geometry at any one prescribed degree.  It does not
give a quantitative estimate of distance to the set of ellipsoids.  By
polynomial density (Theorem~\ref{a:thm:density}), compactness already implies
$\norm{(I-P_m)BP_m}\to0$ for every admissible domain, and
$\norm{(I-P_m)BP_m}_{\Schat p}\to0$ whenever $B\in\Schat p$.
Consequently a geometric stability question must fix the degree or
specify a degree-dependent normalization and a controlled class of
domains.  On the other hand $X_m$ has finite rank for each $m$, so its
Hilbert--Schmidt norm and $\Tr\widehat R_m$ are always well-defined,
even when $B$ itself is not Hilbert--Schmidt.
\end{remark}

\section{Finite-dimensional approximation and error bounds in \texorpdfstring{$\Schat p$}{S-p}}

The finite-section procedure can now be summarized as follows.

\begin{enumerate}[label=\arabic*.]
\item Choose the potential degree $m$ and a harmonic polynomial basis modulo constants.
\item Assemble $D$ and $C$, then $Q=D-2C$. Check symmetry and $0\le C\le D$.
\item Normalize by $M=L^{-1}QL^{-T}$ or use a stable symmetric generalized eigensolver.
\item Order the signed eigenvalues by decreasing absolute value. Retain the desired rank $N$, preserving complete singular clusters when an additional symmetry requires it.
\item The finite-section Schatten tail is
\[
\rho_{N,p,m}=\left(\sum_{j>N}\abs{\beta_{j,m}}^p\right)^{1/p}.
\]
If a proved bound $\eps_{m,p}\le\overline\eps_{m,p}$ is available, then
\[
\norm{B-R_{N,m}}_{\Schat p}
\le \rho_{N,p,m}+\overline\eps_{m,p}.
\]
\item If $H^{(2)}$ is available, compute $\widehat R_m$. Then
\[
\eta_{m,p}=\Tr(\widehat R_m^{p/2})^{1/p}
\]
quantifies the resolved coupling in the same ideal.
\end{enumerate}

A larger polynomial section supplies a posteriori lower bounds. Let $L\ge m$ and
\[
e^{(p)}_{L;m,N}=\norm{P_L(B-R_{N,m})P_L}_{\Schat p}.
\]
Since the projections are nested, $e^{(p)}_{L;m,N}$ is nondecreasing in $L$. By \eqref{a:eq:PD}, the ideal compression lemma shows that it converges to the full $\Schat p$ error. If $\eps_{L,p}\le\overline\eps_{L,p}$, then
\[
e^{(p)}_{L;m,N}
\le\norm{B-R_{N,m}}_{\Schat p}
\le e^{(p)}_{L;m,N}+\overline\eps_{L,p}.
\]
Likewise
\[
E_{N,p}(B_L)\le E_{N,p}(B)\le E_{N,p}(B_L)+\overline\eps_{L,p}.
\]
These inequalities give rigorous bounds for the approximation error whenever a rigorous compression-tail bound is available.

\section{From harmonic approximation to Schatten compression rates}\label{a:sec:rates}
\topicmark{approximation-degree-estimates}

The convergence $\eps_{m,p}\to0$ in \eqref{a:eq:PD} does not specify
how large a degree is needed for a given accuracy. To estimate the
error, we first ask how well a field of the form $Bf$, $\|f\|\le1$,
can be approximated by polynomial gradients in the energy norm.
The answer controls the operator norm of $(I-P_m)B$. We then use
summability of the singular values at a smaller exponent to obtain a
Schatten norm estimate.

Suppose
\[
\norm{(I-P_m)B}\le\delta_m,
\qquad \delta_m\to0.
\]
For a smooth domain, regularity of the layer potentials gives $Bf=\nabla v$ with $v$ harmonic and one derivative smoother than the original field in the boundary scale. Quantitative harmonic polynomial approximation then supplies concrete estimates for $\delta_m$.

\begin{proposition}[One smoothing step for the field block]\label{a:prop:smoothing}
For a fixed $C^\infty$ domain, every $g\in\cG$ can be written
\[
Bg=\nabla v,\qquad \Delta v=0,
\]
with
\[
\norm{v}_{H^2(\Om)/\mathbb C}\le C_\Om\norm g_{L^2(\Om)}.
\]
\end{proposition}

\begin{proof}
Write $g=\nabla u$ and normalize $u$ modulo constants. Its weak normal derivative belongs to $H^{-1/2}(\Ga)$ with norm controlled by $\norm g_{L^2}$. In the notation of Theorem~\ref{a:prop:unitary}, write $g=W\varphi$ with $\varphi=A_\Gamma^{-1}\partial_\nu u$. Since the smooth-boundary NP operator has order $-1$,
\[
K^*:H^{-1/2}(\Ga)\to H^{1/2}(\Ga)
\]
is bounded. The single layer raises regularity by one order on the boundary, and harmonic interior regularity gives $SK^*\varphi\in H^2(\Om)$. Since $Bg=2WK^*\varphi$, the estimate follows.
\end{proof}

Define the harmonic approximation number
\[
a_m(\Om)=\sup_{\substack{\Delta v=0\\ \norm v_{H^2/\mathbb C}\le1}}
\inf_{\substack{\Delta q=0\\ \deg q\le m}}
\norm{\nabla(v-q)}_{L^2(\Om)}.
\]
Then the best-approximation property of $P_m$ and Proposition~\ref{a:prop:smoothing} give
\[
\delta_m:=\norm{(I-P_m)B}\le C_\Om a_m(\Om).
\]
This identifies the required harmonic polynomial approximation estimate. A theorem for unrestricted algebraic polynomials cannot simply be substituted: the harmonic projection of a polynomial need not remain a polynomial.

The exponent used for summability must be large enough that $B$
belongs to the corresponding ideal, and strictly smaller than $p$
so that a positive power of the operator norm remains in the estimate.
Fix
\[
d-1<q<p.
\]
For every compact operator $T$,
\[
\norm T_{\Schat p}^p
=\sum_js_j(T)^{p-q}s_j(T)^q
\le\norm T^{p-q}\norm T_{\Schat q}^q.
\]
Thus
\[
\norm T_{\Schat p}
\le\norm T^{1-q/p}\norm T_{\Schat q}^{q/p}.
\]
Applying this to $T=(I-P_m)B$ gives
\[
\norm{(I-P_m)B}_{\Schat p}
\le\delta_m^{1-q/p}\norm B_{\Schat q}^{q/p}.
\]
Since $B$ is selfadjoint,
\[
B-P_mBP_m=(I-P_m)B+P_mB(I-P_m),
\]
and therefore
\[
\boxed{\quad
\eps_{m,p}
\le2\delta_m^{1-q/p}\norm B_{\Schat q}^{q/p},
\qquad d-1<q<p.
\quad}
\]

Consequently, any operator-norm degree estimate $\delta_m=O(m^{-\lambda})$ implies
\[
\eps_{m,p}=O\big(m^{-\lambda(1-q/p)}\big)
\]
for every $q\in(d-1,p)$. This interpolation estimate need not be sharp, but it converts harmonic approximation estimates into a valid Schatten rate without assuming a stronger theorem than is available.

For analytic individual modes one may have exponential polynomial approximation, but this does not imply exponential convergence of the whole operator in $\Schat p$. The ball model below shows that the global spectral tail remains algebraic because the number of modes grows with degree.

\section{Exact spectral formulas on balls in \texorpdfstring{$d\ge3$}{dimension at least three}}\label{a:sec:ball}
\topicmark{ball-explicit-schatten-approximation-formulas}

Let $\Om=B_R(0)\subset\mathbb R^d$, $d\ge3$. For a spherical harmonic $Y_\ell$ of degree $\ell\ge1$, take the boundary density $\varphi(R\theta)=Y_\ell(\theta)$. Separation of variables gives
\[
S\varphi(r\theta)=
\begin{cases}
a_\ell r^\ell Y_\ell(\theta),&r<R,\\
b_\ell r^{-(\ell+d-2)}Y_\ell(\theta),&r>R.
\end{cases}
\]
Continuity and the normal-derivative jump imply
\[
a_\ell=\frac{R^{1-\ell}}{2\ell+d-2},
\qquad
K^*\varphi=\frac{d-2}{2(2\ell+d-2)}\varphi.
\]
Therefore, with the normalization $B\simeq2K^*$,
\[
\boxed{\quad
B_{B_R}\big|_{\nabla\mathcal H_\ell}
=\frac{d-2}{2\ell+d-2}I.
\quad}
\]
The eigenvalue is positive, independent of $R$, and strictly decreasing in $\ell$. The multiplicity is
\[
h_{d,\ell}=\binom{d+\ell-1}{d-1}-\binom{d+\ell-3}{d-1}.
\]
Homogeneous harmonic polynomials of different degrees are orthogonal in gradient energy, so this is the complete reduced spectral decomposition.

The polynomial space $\FF_m$ is exactly the span of the first $m$ orthogonal polynomial subspaces. Consequently the degree compression is an exact spectral truncation. In operator norm,
\[
\norm{B_{B_R}-P_mB_{B_R}P_m}=\frac{d-2}{2m+d}.
\]
For every $p>d-1$,
\[
\boxed{\quad
\norm{B_{B_R}-P_mB_{B_R}P_m}_{\Schat p}^p
=\sum_{\ell>m}h_{d,\ell}
\left(\frac{d-2}{2\ell+d-2}\right)^p.
\quad}
\]
Since
\[
h_{d,\ell}\sim\frac{2}{(d-2)!}\ell^{d-2},
\qquad
\frac{d-2}{2\ell+d-2}\sim\frac{d-2}{2\ell},
\]
we obtain
\[
\norm{B_{B_R}-P_mB_{B_R}P_m}_{\Schat p}
\sim C_{d,p}\,m^{-1+(d-1)/p},
\]
where
\[
\boxed{\quad
C_{d,p}
=\left[
\frac{2}{(d-2)!(p-d+1)}
\left(\frac{d-2}{2}\right)^p
\right]^{1/p}.
\quad}
\]
These explicit formulas give sharp comparison values in Schatten classes and shows that the exponent $-1+(d-1)/p$ cannot be improved in general at degree $m$.

Since
\[
d_m\sim\frac{2}{(d-1)!}m^{d-1},
\]
the same computation yields
\[
s_j(B_{B_R})\asymp j^{-1/(d-1)},
\]
so
\[
B_{B_R}\in\Schat p\iff p>d-1,
\qquad
B_{B_R}\in\weakS{d-1}\setminus\Schat{d-1}.
\]
The ball therefore demonstrates sharply that the Schatten threshold is intrinsic rather than technical.

\section{Weyl asymptotics and optimal finite-rank approximation in dimension three}\label{a:sec:d3}
\sectionmark{Weyl asymptotics and finite-rank approximation}
\topicmark{weyl-law-best-rank-tails}

For a smooth closed surface $\Ga\subset\mathbb R^3$, the symmetrized NP operator obeys the Weyl law of Miyanishi and Rozenblum \cite{h:MR}. With our normalization $B\simeq2K^*$,
\[
s_j(B_\Om)\sim c_\Ga j^{-1/2},
\]
where
\[
c_\Ga=
\left(\frac{3W(\Ga)-2\pi\chi(\Ga)}{32\pi}\right)^{1/2},
\qquad
W(\Ga)=\int_\Ga H_{\mathrm{mean}}^2\,d\sigma.
\]
Hence for every $p>2$,
\[
\boxed{\quad
E_{N,p}(B_\Om)
\sim c_\Ga\left(\frac{2}{p-2}\right)^{1/p}
N^{1/p-1/2}.
\quad}
\]
At polynomial degree $m$, $d_m=m(m+2)\sim m^2$, so every rank-at-most-$d_m$ approximation satisfies
\[
\norm{B_\Om-R}_{\Schat p}
\ge E_{d_m,p}(B_\Om)
\asymp m^{-1+2/p}.
\]
This is the correct three-dimensional lower bound for any polynomial or non-polynomial approximation scheme measured in $\Schat p$.

At the critical exponent $p=2$,
\[
\sum_{j\le N}s_j(B_\Om)^2\sim c_\Ga^2\log N,
\]
so $B_\Om^2$ lies at weak trace class and is generally not trace class. This explains why the square is excellent for local positivity and residual identities but is not a trace-class operator for the global kernel trace formula in dimension three. For any $p>2$, by contrast, $\abs B^p$ is trace class and Theorem~\ref{a:thm:Mercer} applies directly.

\section{Asymptotic isoperimetric inequality for finite-rank approximation}
\topicmark{approximation-isoperimetric-inequality}
\begin{theorem}[Optimal finite-rank approximation and spherical rigidity]\label{thm:iso-rank}
Suppose $d\ge3$, $m=d-1$, and $p>m$. Let $T_\Gamma$ denote the NP
operator on the mean-zero energy space. With the notation of
Proposition~\ref{a:prop:best-rank},
\begin{equation}\label{eq:iso-rank-limit}
 \boxed{\begin{aligned}
 \lim_{N\to\infty}N^{1/m-1/p}E_{N,p}(T_\Gamma)
 &=D(\Gamma)^{1/m}\left(\frac{m}{p-m}\right)^{1/p}\\
 &\ge\frac{m-1}{4}\left(\frac2{m!}\right)^{1/m}
                     \left(\frac{m}{p-m}\right)^{1/p}.
 \end{aligned}}
\end{equation}
Equivalently,
\begin{equation}\label{eq:iso-rank-ratio}
 \lim_{N\to\infty}\frac{E_{N,p}(T_\Gamma)}{E_{N,p}(T_{\mathrm{sph}})}\ge1.
\end{equation}
Equality in either lower bound holds precisely on hyperspheres. The same
conclusions hold for the full energy spaces. In the field realization
$B_\Omega=2K_\Omega$ the constant in \eqref{eq:iso-rank-limit} is doubled,
while the ratio is unchanged. No polynomial-density hypothesis is needed.
\end{theorem}
At a fixed degree the polynomial approximation uses the specific
subspace $\FF_m$. In the following result the rank is prescribed
and the approximating subspace is allowed to vary. This is why only
the ordered singular values enter the calculation.

\begin{proof}
By Proposition~\ref{a:prop:best-rank} and
Lemma~\ref{lem:iso-absolute-weyl},
\[
 E_{N,p}(T_\Gamma)^p=\sum_{j>N}s_j(T_\Gamma)^p
 \sim D(\Gamma)^{p/m}\frac{m}{p-m}N^{1-p/m}.
\]
The last relation follows by comparison of the tail with
$\sum_{j>N}j^{-p/m}$ and the integral test. Taking the $p$th root
and applying \eqref{eq:iso-absolute-weyl} gives both inequalities and
the equality characterization. Adding the equilibrium eigenvalue is a
finite change to the eigenvalue counting function and does not affect the
leading asymptotic. Unitary equivalence and homogeneity give the assertion
for $B_\Omega$.
\end{proof}
\begin{remark}
For each fixed nonspherical boundary, \eqref{eq:iso-rank-ratio}
gives a strict inequality for all sufficiently large $N$, with the
threshold depending on the domain and on $p$. Can we omit this
qualification? Consider the two lists $(3,0)$ and $(2,1)$.
Every initial sum for the first is at least the corresponding sum
for the second. After the first entry is removed the remaining
terms are ordered the other way. Thus a comparison of the errors
at every rank would require information beyond weak majorization.
We return to this question in the Epilogue.
\end{remark}

% ============================================================================
% Chapter 12
% ============================================================================
\chapter{Reproducing Kernels and Spectral Representations}
\label{ch:kernels}
\topicmark{reproducing-kernel-harmonic-gradient-space}

Fix a point $y\in\Om$ and a vector $c\in\C^d$. Given a harmonic
gradient $F$, we wish to recover $\langle F(y),c\rangle$ by taking
the inner product of $F$ with a field in $\cG$. Which field should
we take? As we shall see, the answer is $\Kop_\Om(\,\cdot\,,y)c$,
where $\Kop_\Om$ is a $d\times d$ matrix-valued kernel. Since we
evaluate the gradient, the additive constant in its potential does
not enter the definition of the kernel.

If we only wish to reproduce polynomial fields of a prescribed degree,
the same question leads to the energy Gram matrix of
Chapter~\ref{ch:approximation}. We shall first relate the resulting
polynomial kernels to $\Kop_\Om$. We then consider the kernels
representing $B_\Om$ and $|B_\Om|^p$. The latter are positive
semidefinite, a property we shall use in passing from their diagonal
values to traces.

\section{The harmonic-field reproducing kernel}\label{a:sec:rkhs}
\topicmark{bergman-schiffer-kernel-viewpoint}

The Bergman space $\cG$ of harmonic gradients is a vector-valued reproducing-kernel Hilbert space in the interior of $\Om$. This realizes the kernel-function viewpoint of Bergman and Schiffer in the field setting; see \cite{a:Aronszajn,h:BergmanSchiffer1951,a:BergmanSchiffer1953}. For scalar harmonic reproducing kernels and systems of harmonic functions, see \cite{a:Auchmuty2009,h:Djrbashian1993,h:KoranyiVagi1972,h:SteinWeiss1960}.

For $x\in\Om$, define the evaluation operator
\[
E_x:\cG\longrightarrow\mathbb C^d,
\qquad E_xF=F(x).
\]

\begin{lemma}[Bounded point evaluations]\label{a:lem:evaluation}
\topicmark{point-evaluation-boundedness}
For every compact set $K\Subset\Om$ there exists $C_K$ such that
\[
\sup_{x\in K}\abs{F(x)}\le C_K\norm F_{L^2(\Om)},
\qquad F\in\cG.
\]
Moreover $x\mapsto E_x$ is norm-continuous on compact subsets of $\Om$.
\end{lemma}

\begin{proof}
Write $F=\nabla u$. Each component $\partial_j u$ is harmonic,
since $\Delta\partial_j u=\partial_j\Delta u=0$. Fix
$0<r<\dist(K,\Ga)/2$. The same radius can be used for every $x\in K$.
Applying the mean-value inequality to $|\partial_j u|^2$ on $B(x,r)$
and summing over $j$, we obtain
\[
\abs{F(x)}^2\le C r^{-d}\int_{B(x,r)}\abs{F(y)}^2\,dy.
\]
Interior derivative estimates applied to the components give a uniform Lipschitz estimate for $F$ on $K$ in terms of $\norm F_{L^2(\Om)}$. This is exactly norm-continuity of $E_x$.
\end{proof}

\begin{definition}[Harmonic-field kernel]
The matrix-valued reproducing kernel is
\[
\Kop_\Om(x,y)=E_xE_y^*\in\mathbb C^{d\times d}.
\]
\end{definition}

For $c\in\mathbb C^d$, the vector field $E_y^*c$ is the unique element of $\cG$ satisfying
\[
\ip{F}{E_y^*c}_{\cG}=\ip{F(y)}c_{\mathbb C^d}.
\]
In particular, taking $c$ successively equal to the $d$ coordinate
vectors shows that the columns of $\Kop_\Om(\cdot,y)$ represent
the $d$ scalar components of evaluation at $y$. Applying these
identities at $x$ gives the reproducing formula
\[
F(x)=\int_\Om\Kop_\Om(x,y)F(y)\,dy,
\qquad F\in\cG,
\]
where the integral formula is understood as the orthogonal projection of the ambient $L^2$ field onto $\cG$.

\begin{proposition}[Basis expansion]\label{a:prop:Kexpansion}
\topicmark{reproducing-kernel-basis-expansion}
If $(e_j)$ is an orthonormal basis of $\cG$, then
\[
\Kop_\Om(x,y)=\sum_{j\ge1}e_j(x)e_j(y)^*.
\]
The series converges in matrix norm uniformly on $K\times K$ for every $K\Subset\Om$.
\end{proposition}

\begin{proof}
Let $P_N$ be the orthogonal projection onto $\operatorname{span}\{e_1,\dots,e_N\}$. Then
\[
\sum_{j=1}^Ne_j(x)e_j(y)^*=E_xP_NE_y^*.
\]
To obtain uniform convergence we must allow $y$ to vary while applying
$P_N$. The set $\{E_y^*c:y\in K,\ |c|\le1\}$ is compact in $\cG$ by
Lemma~\ref{a:lem:evaluation}. Given $\eps>0$, cover it by finitely many
balls of radius $\eps$. By strong convergence, $\|(I-P_N)g\|<\eps$
for every center $g$ once $N$ is sufficiently large.
Since $\|I-P_N\|\le1$, the image of any member of the set has norm
at most $2\eps$. Applying $E_x$, uniformly bounded for $x\in K$, proves
the assertion.
\end{proof}

One may also formulate a scalar potential kernel on harmonic functions modulo constants with the Dirichlet inner product
\[
\ip uv_D=\int_\Om\nabla u\cdot\overline{\nabla v}\,dx.
\]
After a normalization such as zero boundary mean, the scalar Dirichlet kernel $H_D(x,y)$ satisfies
\[
\Kop_\Om(x,y)=\nabla_x\nabla_y^*H_D(x,y).
\]
The vector formulation avoids choosing a normalization of the potential and is intrinsic to the NP field realization. Proposition~\ref{a:prop:boundary-factorization} proves this mixed-gradient identity through the Poisson and Dirichlet-to-Neumann operators.

\smallskip\noindent\emph{A classical spherical prototype.}\topicmark{reproducing-kernel-spherical-harmonics}
Hobson \cite[Chapter~IV, \S94, p.~145, equation~(30$'$)]{h:Hobson1931} gives the zonal integral reproducing identity for spherical harmonics of a fixed degree. On the unit sphere in $\R^3$, with ordinary area measure, it states in kernel notation that the orthogonal projector onto spherical harmonics of degree $n$ has kernel
\[
 Z_n(\xi,\eta)=\frac{2n+1}{4\pi}P_n(\xi\cdot\eta),
 \qquad \xi,\eta\in\mathbb S^2,
\]
where $P_n$ is the Legendre polynomial normalized by $P_n(1)=1$. The identity is a scalar boundary reproducing formula, not the volume harmonic-gradient kernel. To make the connection explicit, take real spherical harmonics $Y_{n,k}$ orthonormal for area measure, and their solid extensions $h_{n,k}(r\xi)=r^nY_{n,k}(\xi)$. For $n\ge1$, Green's identity makes $n^{-1/2}\nabla h_{n,k}$ orthonormal in the unit ball. The corresponding field block kernel is consequently
\[
 \frac{1}{n}\nabla_x\nabla_y^{T}
 \left[|x|^n|y|^n Z_n\left(\frac{x}{|x|},\frac{y}{|y|}\right)\right],
\]
with polynomial continuation at the origin. This formula is expressed in the Dirichlet energy inner product and will also be used in Chapter~\ref{ch:steklov}.

\subsection{Polynomial Christoffel kernels}

For the constants the answer can be written down at once.
The projection of a field onto $\FF_1$ is its average, so that
\[
       E_xP_1E_y^*=\frac{I_d}{|\Om|},\qquad
       \int_\Om\tr(E_xP_1E_x^*)\,dx=d .
\]
The factor $|\Om|^{-1}$ comes from normalizing the coordinate
fields. At higher degrees its place will be taken by an inverse
matrix. The second formula will persist, with $d$ replaced by
the dimension of the trial space.

Choose any basis $p_1,\dots,p_{d_m}$ of harmonic polynomials modulo constants of degree at most $m$, set $g_a=\nabla p_a$, and let
\[
G_m:\mathbb C^{d_m}\to\FF_m,
\qquad G_mc=\sum_a c_ag_a.
\]
Its Gram matrix is
\[
D_m=G_m^*G_m,
\qquad
(D_m)_{ab}=\int_\Om g_b\cdot\overline{g_a}\,dx.
\]
Given $F\in\cG$, write its orthogonal projection as $G_mc$. The
residual $F-G_mc$ must be orthogonal to every column of $G_m$, that
is, $G_m^*(F-G_mc)=0$. Since the gradients are linearly independent,
$D_m$ is invertible and we obtain $c=D_m^{-1}G_m^*F$. Thus
\[
P_m=G_mD_m^{-1}G_m^*.
\]
Writing $G_m(x)$ for the $d\times d_m$ matrix with columns $g_a(x)$ gives the finite reproducing kernel
\[
\boxed{\quad
\Kop_m(x,y)=G_m(x)D_m^{-1}G_m(y)^*.
\quad}
\]
This is the vector-valued Christoffel--Darboux kernel of the harmonic
polynomial gradients. A change of basis replaces $G_m$ by $G_mS$ and
$D_m$ by $S^*D_mS$ with $S$ invertible. Substitution shows that both
factors $S$ cancel. The kernel is therefore independent of the basis.

\smallskip
\noindent\emph{Which moments do the scalar products give?}
\topicmark{moment-problem-energy-gram-matrices}
Write
\[
  \mathfrak e_\Om(u,v)=\int_\Om \nabla u\cdot\overline{\nabla v}\,dx ,
  \qquad (D_m)_{ab}=\mathfrak e_\Om(p_b,p_a).
\]
How could one obtain an entry of this matrix from outside $\Om$?
Suppose that $\Om$ is an inclusion in a body $\Theta$ and that
$u,v$ are harmonic in $\Theta$. In the notation of
\cite[\S\S5.2--5.3]{a:MMPextremal}, $P$ is multiplication by
$\chi_\Om$ and $Q$ is the orthogonal projection onto the
divergence-free fields in $\Theta$. Since $Q\nabla v=\nabla v$,
the normalized scalar product in that paper gives
\[
 (QP\nabla u,\nabla v)_\Theta=(P\nabla u,\nabla v)_\Theta
                  =\frac{1}{|\Theta|}\mathfrak e_\Om(u,v).
\]
To estimate the left-hand side one prescribes the time dependence
of the boundary potential with spatial part $u$. At the chosen
instant one subtracts the flux for the homogeneous reference body
and tests the difference against $v$, with the known normalization
of \cite[Eq.~(5.19)]{a:MMPextremal}.

Take $u=x_i$, which would produce a constant field in the
homogeneous body. We can use the same flux measurement twice.
For $j\ne i$ the two harmonic test potentials $x_i$ and $x_ix_j$
give access, respectively, to
\[
 \frac{\mathfrak e_\Om(x_i,x_i)}{|\Theta|}
       =\frac{|\Om|}{|\Theta|},\qquad
 \frac{\mathfrak e_\Om(x_i,x_ix_j)}{|\Theta|}
       =\frac{1}{|\Theta|}\int_\Om x_j\,dx .
\]
The first quantity is the volume fraction considered in
\cite[\S2.4]{a:MMPvolume}. Dividing the second by the first gives
the $j$th coordinate of the centroid. Here the moment is taken
with respect to volume on $\Om$. In \cite[Eq.~(3.12)]{a:MMPvolume}
a change in the time dependence singles out the first moment
of the spectral measure.

\begin{proposition}[Kernel convergence]\label{a:prop:Kmconv}
\topicmark{christoffel-darboux-kernel-polynomial-convergence}
The union of the spaces $\FF_m$ is dense in $\cG$ by
Theorem~\ref{a:thm:density}.  Consequently
\[
\Kop_m(x,y)\longrightarrow\Kop_\Om(x,y)
\]
uniformly on $K\times K$ for every $K\Subset\Om$.
\end{proposition}

\begin{proof}
Exactly as in Proposition~\ref{a:prop:Kexpansion}, write $\Kop_m(x,y)=E_xP_mE_y^*$ and use strong convergence $P_m\to I$ uniformly on the compact set of evaluation representers.
\end{proof}

The diagonal
\[
\kappa_m(x)=\operatorname{tr}\Kop_m(x,x)
\]
is the diagonal trace of the harmonic-gradient reproducing kernel. The conventional Christoffel quantity is reciprocal; in the vector setting its precise variational form is directional, as in \eqref{a:eq:directional-Christoffel}. Chapters~\ref{ch:boundary}--\ref{ch:steklov} develop the geometric information contained in this diagonal.

\section{Integral kernels associated with \texorpdfstring{$B_\Om$}{B-Omega} and its absolute powers}\label{a:sec:mercer}
\topicmark{positive-operator-power-integral-kernel}

The reproducing kernel of Section~\ref{a:sec:rkhs} turns every bounded operator on $\cG$ into an interior matrix kernel. For $T\in\mathcal L(\cG)$ define
\[
\Kop_T(x,y)=E_xTE_y^*.
\]
In particular,
\[
\cB_\Om(x,y):=E_xB_\Om E_y^*.
\]
This should be distinguished from the ambient Calderon--Zygmund kernel of $I-2P_\nabla$. The latter is singular on the full volume space and is not compact; $\cB_\Om$ is the intrinsic kernel of the compact operator on harmonic gradients.

Let
\[
Bv_j=\beta_jv_j,
\qquad s_j=\abs{\beta_j},
\]
with $(v_j)$ orthonormal eigenfields for the nonzero eigenvalues ordered by decreasing modulus. A basis of the kernel can be added separately when needed.

\begin{proposition}[Interior spectral kernel]\label{a:prop:Bkernel}
\topicmark{intrinsic-kernel-compact-operator-on-harmonic-gradients}
For $x,y\in\Om$,
\[
\cB_\Om(x,y)=\sum_j\beta_jv_j(x)v_j(y)^*.
\]
The series converges absolutely in matrix norm, locally uniformly on $\Om\times\Om$. Moreover, for $F\in\cG$,
\[
(BF)(x)=\int_\Om\cB_\Om(x,y)F(y)\,dy.
\]
\end{proposition}

\begin{proof}
For a compact $K\Subset\Om$, Proposition~\ref{a:prop:Kexpansion} gives
\[
\sup_{x\in K}\sum_j\abs{v_j(x)}^2<\infty.
\]
For the tail beginning at $N+1$,
\[
\sum_{j>N}s_j\abs{v_j(x)}\abs{v_j(y)}
\le s_{N+1}
\left(\sum_{j>N}\abs{v_j(x)}^2\right)^{1/2}
\left(\sum_{j>N}\abs{v_j(y)}^2\right)^{1/2}.
\]
The right-hand side tends uniformly to zero on $K\times K$. For fixed $x$, each row of the kernel as a function of $y$ is an $L^2$ field: it is the conjugate transpose of the representer $B E_x^*c$.  The integral formula follows by the Hilbert-space pairing, or by convergence of the spectral expansion in $L^2$ before evaluation.  No global absolute-integrability claim for the unweighted pointwise series is needed.
\end{proof}

We have used the signed eigenvalues to represent $B$. For the purpose
of integrating on the diagonal it is useful to have a positive
operator. We therefore keep the eigenfields and replace each eigenvalue
$\beta$ by $|\beta|^p$. This amounts to applying the functional
calculus to $B$ before taking its kernel.

\begin{definition}[Integral kernel of a positive operator power]
For $p>0$ define
\[
T_p=\abs B^p,
\qquad
\cM_p(x,y)=E_xT_pE_y^*.
\]
\end{definition}

For a finite orthonormal system of eigenfields $u_j$ with
eigenvalues $\beta_j$, the trace of the corresponding diagonal
sum is $\sum_j|\beta_j|^p|u_j(x)|^2$. Each $|u_j(x)|^2$ has
integral one. Thus in the finite case integration simply removes
the eigenfields from the formula. Positivity allows us to make
the same calculation for the whole series even before we know
whether its integral is finite.

\begin{theorem}[Spectral representation and trace formula for positive operator powers]\label{a:thm:Mercer}
\topicmark{trace-formula-diagonal-trace-integral}
For every $p>0$,
\[
\cM_p(x,y)=\sum_js_j(B)^p v_j(x)v_j(y)^*,
\]
with absolute and locally uniform convergence on $\Om\times\Om$. The kernel is matrix-valued positive semidefinite:
\[
\sum_{\alpha,\beta}c_\alpha^*\cM_p(x_\alpha,x_\beta)c_\beta\ge0.
\]
If $p>d-1$ (or $p>0$ when $d=2$), then $T_p\in\Schat1$ and
\[
\boxed{\quad
\int_\Om\operatorname{tr}\cM_p(x,x)\,dx
=\Tr\abs B^p
=\norm B_{\Schat p}^p.
\quad}
\]
Furthermore
\[
(T_pF)(x)=\int_\Om\cM_p(x,y)F(y)\,dy,
\qquad F\in\cG.
\]
\end{theorem}

\begin{proof}
The local convergence is proved exactly as in Proposition~\ref{a:prop:Bkernel}, replacing $s_j$ by $s_j^p$. Positivity follows from
\[
\sum_{\alpha,\beta}c_\alpha^*\cM_p(x_\alpha,x_\beta)c_\beta
=\norm{\abs B^{p/2}\sum_\alpha E_{x_\alpha}^*c_\alpha}^2.
\]
This identity establishes positivity for an arbitrary finite set of
points. For the trace calculation we take $x=y$ and observe that
the trace of $v_j(x)v_j(x)^*$ is $|v_j(x)|^2$. All terms are now
nonnegative, so Tonelli's theorem applies even though the domain of
integration extends to the boundary. In the stated range
$\sum_j s_j^p<\infty$, and normalization of the $v_j$ gives
\[
\int_\Om\operatorname{tr}\cM_p(x,x)\,dx
=\sum_js_j^p\int_\Om\abs{v_j(x)}^2\,dx
=\sum_js_j^p.
\]
The integral representation follows from the spectral expansion in $L^2$, equivalently from pairing $F$ with the representers $T_pE_x^*c$.
\end{proof}

\begin{remark}[Literal even powers]
For every positive integer $k$,
\[
\abs B^{2k}=B^{2k}.
\]
Hence the positive semidefinite kernel may be associated with an actual even power of the field operator (with an integrable diagonal if $2k>d-1$, or in dimension two):
\[
\cM_{2k}(x,y)=E_xB^{2k}E_y^*.
\]
This is especially convenient if one wishes to avoid fractional functional calculus in a numerical implementation.
\end{remark}

\begin{remark}[Classical Mercer theorem on interior compacta]
On a compact set $K\Subset\Om$ the classical vector-valued Mercer
theorem applies to the continuous positive kernel $\cM_p$ on
$K\times K$ with volume measure. There is a subtlety concerning the
functions in the two expansions. If $u_i,u_j$ are orthogonal
eigenfields on $\Om$, then
\[
       \int_K u_i\cdot\overline{u_j}
          =-\int_{\Om\setminus K}u_i\cdot\overline{u_j}.
\]
There is no reason for either integral to vanish. Orthogonalizing
on $K$ and diagonalizing the resulting integral operator is a
new spectral problem. In Theorem~\ref{a:thm:Mercer} we keep the
global eigenfields throughout.
\end{remark}

Thus one can calculate a global Schatten sum from a local quantity
at each point, provided the diagonal is integrated over all of
$\Om$. In the next section we ask how much of this calculation can
be made with the matrices of Chapter~\ref{ch:approximation}.

\subsection{Polynomial approximations of positive semidefinite kernels}

Let $B_m=P_mBP_m$ and choose its orthonormal signed eigenfields $v_{j,m}$. Define
\[
\cM_{p,m}(x,y)
=\sum_{j=1}^{d_m}\abs{\beta_{j,m}}^p v_{j,m}(x)v_{j,m}(y)^*.
\]
Then
\[
\int_\Om\operatorname{tr}\cM_{p,m}(x,x)\,dx
=\norm{B_m}_{\Schat p}^p.
\]
By \eqref{a:eq:PD} and the Schatten ideal approximation property, $B_m\to B$ in $\Schat p$ for $p>d-1$ (and for every $p>0$ when $d=2$), and hence
\[
\norm{B_m}_{\Schat p}\to\norm B_{\Schat p}.
\]
Thus the finite polynomial sections recover the integral of the diagonal trace even before one asks for pointwise convergence of the powered kernels themselves.

\begin{proposition}[Convergence of polynomial approximations of positive semidefinite kernels]
\label{a:prop:polynomial-mercer-convergence}
\topicmark{positive-operator-power-convergence-of-kernel-approximations}
Fix $p>0$.  Then
\[
\cM_{p,m}(x,y)\longrightarrow\cM_p(x,y)
\quad\text{in }C^\infty_{\mathrm{loc}}(\Om\times\Om).
\]
When $B\in\Schat p$, their diagonal trace integrals converge as well.
\end{proposition}

\begin{proof}
Compactness and polynomial density (Theorem~\ref{a:thm:density}) give
$B_m\to B$ in operator norm.
All these selfadjoint operators lie in the fixed interval
$[-\norm B,\norm B]$.  Uniform polynomial approximation of the
continuous function $t\mapsto|t|^p$ on this interval, followed by the
continuous functional calculus, gives
$|B_m|^p\to|B|^p$ in operator norm.  Every fixed derivative evaluation
on a compact subset of $\Om$ is bounded, uniformly in its evaluation
point.  Apply the operator-norm convergence between these derivative
evaluations to obtain the asserted local smooth convergence.  For the
mass statement we need an additional argument, because convergence
on compact subsets alone does not control the integral near $\Ga$.
The compression inequalities and nestedness give
$s_j(B_m)\uparrow s_j(B)$ for each $j$. Monotone convergence of
$\sum_j s_j(B_m)^p$ and the trace formulas give convergence of the
diagonal trace integrals for every $p>0$ for which the limiting sum is
finite.
\end{proof}

% ============================================================================
% Part 5. Analysis of Harmonic Fields in Two Dimensions
% ============================================================================
\memoirpart{Analysis of Harmonic Fields in Two Dimensions}{%
Put $z=x+iy$ and $w=x-iy$. Can we keep $z$ fixed and vary $w$?
On the real plane, of course, $w=\overline z$. For complex
$x,y$ the two coordinates are independent. Since
$\Delta=4\partial_z\partial_w$, every harmonic polynomial has the form
\[
                         h=A(z)+B(w).
\]
Suppose that on an algebraic curve we know the values of $h$.
Over the same $z$ we may have several values of $w$. Subtracting
any two of the corresponding values of $h$ eliminates $A$.
How much does the difference tell us about the degree of $B$?

To find out, we follow the branches of the curve to infinity.
The resulting estimate of the degree will enable us to prove
the planar Khavinson--Shapiro theorem. With one change in the
argument we shall also prove the Chamberland--Siegel conjecture
in two variables. This is the subject of Chapter~\ref{ch:planarks}.

Return now to the real plane and let $h$ be real. This time
differentiate instead of subtracting. We obtain
\[
                         h_x-ih_y=2A'(z).
\]
Thus a harmonic gradient is represented by a single analytic
function, and its energy is the squared Bergman norm of that
function. On an ellipse the Bergman polynomials serve two purposes.
They satisfy a three-term recurrence and they give the singular
vectors of the Schiffer operator. In Chapter~\ref{ch:planar} we shall see what
becomes of this coincidence when we change the exterior conformal
map.
}\label{part:planar}

% ============================================================================
% Chapter 13
% ============================================================================
\chapter{The Planar Khavinson--Shapiro Conjecture}
\label{ch:planarks}
\chaptermark{The Planar Khavinson--Shapiro Conjecture}
\topicmark{khavinson-shapiro-conjecture-planar-case}
\topicmark{dirichlet-problem-polynomial-data-2}

In Chapter~\ref{ch:dirichlet} we recognized the
ellipsoid from the degree of the harmonic extension of a single
boundary function, $|X|^2$. Suppose we know only that the extension
is a polynomial, but allow ourselves to prescribe
\emph{every} polynomial on the boundary. Can we still recognize
the ellipsoid? This is the question of Khavinson and Shapiro
\cite{a:KhavinsonShapiroDirichlet}. We answer it here in the plane.

In the Dirichlet problem $\Om$ denotes a nonempty bounded connected
open set in $\R^2$ and $\Gamma=\partial\Om$. We drop the standing
assumptions on the smoothness and connectedness of $\Gamma$.
Write $\Pcal=\R[x,y]$ and let $\Pcal_m$ consist of its members of
degree at most $m$, with $\Pcal_m=0$ for $m<0$ and $\deg 0=-\infty$.
By \eqref{a:eq:KS} we mean that for each $p\in\Pcal$ there is a
harmonic polynomial $h$ such that
\[
                    h(X)=p(X)\qquad (X\in\Gamma).
\]
The maximum principle determines $h$ in $\Om$, hence as a
polynomial. We write $h=\mathcal D_\Om p$, suppressing restriction
to $\Gamma$. There is no need to solve the Dirichlet problem for
arbitrary continuous data.

\begin{theorem}[Planar Khavinson--Shapiro theorem]\label{ks:main}
For a bounded domain $\Om$ in the plane the following conditions
are equivalent.
\begin{enumerate}[label=(\roman*)]
\item Every polynomial on $\Gamma$ has a harmonic polynomial
extension in the pointwise sense of \eqref{a:eq:KS}.
\item The extension can always be taken of degree at most that of
the datum, as in \eqref{a:eq:DP}.
\item $\Om$ is the interior of an ellipse, possibly a circle.
\end{enumerate}
\end{theorem}

Shao and Zhan \cite[Theorem~1.1]{ks:ShaoZhan} prove the assertion
when $\Gamma$ is a finite union of pairwise disjoint Jordan curves.
We shall indicate below how their algebraic theorem also applies
in the present setting. Our proof proceeds by estimating the degree
of the extension. It will suffice to find one integer $C_\Om\ge0$
for which
\begin{equation}\label{ks:additive}
             \deg\mathcal D_\Om p\le\deg p+C_\Om
                     \qquad(p\in\Pcal).
\end{equation}
To see why, imagine that the polynomials vanishing on $\Gamma$
are the multiples of a polynomial of degree $k$. In passing from
degree $m-1$ to degree $m$ we then gain, for large $m$, exactly $k$
independent polynomial traces. We gain only two harmonic ones.
The fixed allowance $C_\Om$ cannot compensate for this difference
if $k>2$.

In Section~\ref{cs:section} we shall see that the same argument
applies to an arbitrary real polynomial $Q$ in place of the
generator of the boundary ideal. The point there is to replace
Dirichlet uniqueness by a choice of least degree.

\section{The polynomial ideal of the boundary}\label{ks:ideal}
\topicmark{boundary-ideal}

Assume \eqref{a:eq:KS}. We begin, as in Chapter~\ref{ch:dirichlet},
with the torsion function. In the present normalization
\begin{equation}\label{ks:torsion}
  Q_0=x^2+y^2-\mathcal D_\Om(x^2+y^2)=-4\tau_\Om,\qquad
  \Delta Q_0=4 .
\end{equation}
Thus $Q_0$ is zero on $\Gamma$ and strictly negative in $\Om$.
The sign follows from the maximum principle. For this observation
and the next lemma we require polynomial solvability only for
$x^2+y^2$.

\begin{lemma}\label{ks:generator}
There is a nonconstant square-free real divisor $Q$ of $Q_0$ such
that
\begin{equation}\label{ks:ideal-eq}
          I(\Gamma)=\{p\in\Pcal:p|_\Gamma=0\}=Q\Pcal.
\end{equation}
The same assertion holds with complex coefficients.
\end{lemma}

\begin{proof}
First, $\Gamma$ has no isolated point. Indeed, if $a$ were such
a point, a sufficiently small punctured disk about $a$ would meet
$\Om$ and miss $\Gamma$. By connectedness the punctured disk
would lie in $\Om$. Then $Q_0$ would have a local maximum at $a$,
contrary to $\Delta Q_0(a)=4$. In particular $\Gamma$ is infinite.

Factor $Q_0$ over $\R$ and retain, once each, those irreducible
factors which vanish at infinitely many points of $\Gamma$.
Let $Q$ be their product. This selection of factors occurs also
in \cite[\S\S2--3]{ks:ShaoZhan}. The discarded factors account
for at most finitely many boundary points. The complement in
$\Gamma$ of this finite set is dense in $\Gamma$, by the first
observation. Consequently $Q$ vanishes everywhere on $\Gamma$.

Let $F$ be a retained factor and $p$ any polynomial vanishing on
$\Gamma$. Among the common zeros of $F$ and $p$ there are
infinitely many with distinct first coordinates, after interchanging
$x$ and $y$ if necessary. In particular $F$ has positive degree in
$y$. If $F$ did not divide $p$, Gauss's lemma would make $F$ and
$p$ relatively prime in $\R(x)[y]$. Clearing denominators in
B\'ezout's identity would give
\[
         UF+Vp=d(x),\qquad U,V\in\Pcal,\quad 0\ne d\in\R[x].
\]
This forces $d$ to have infinitely many zeros. Thus each retained
factor divides $p$, and so does their product. Finally, we can
apply the same argument to the real and imaginary parts of a
polynomial with complex coefficients.
\end{proof}

Let $k=\deg Q$. For $X=(x,y)$ introduce the independent variables
\[
                 z=x+iy,\qquad w=x-iy
\]
and obtain $\C[x,y]=\C[z,w]$ and $\Delta=4\partial_z\partial_w$.
Only on the real plane do we put $w=\overline z$. We keep the
same letters for polynomials in the new coordinates. A harmonic
polynomial contains no mixed monomial $z^a w^b$ with $a,b>0$,
so the Dirichlet problem has become the problem of writing
\begin{equation}\label{ks:separate}
          p(z,w)\equiv A(z)+B(w)\pmod Q.
\end{equation}
Here $A,B$ are polynomials in one variable. By taking real and
imaginary parts we see that \eqref{a:eq:KS} supplies this
representation for every $p\in\C[z,w]$. Its sum is unique by
the maximum principle, and a constant can be transferred from
one summand to the other.

\begin{lemma}[Directions at infinity]\label{ks:directions}
Let $Q\in\Pcal$ have degree $k\ge1$. Suppose that $p,h\in\Pcal$,
$\Delta h=0$, $Q\mid h-p$ and $D=\deg h>\deg p$. Then the highest
homogeneous part of $Q$ has the form
\begin{equation}\label{ks:slopes}
 Q_k(z,w)=c_0\prod_{j=1}^k(w-\lambda_j z),\qquad
 c_0\ne0,\qquad (\lambda_j/\lambda_1)^D=1 ,
\end{equation}
where the $\lambda_j$ are distinct and nonzero.
\end{lemma}

\begin{proof}
Since $Q$ divides $h-p$, $Q_k$ divides $h_D$. Reality and harmonicity give
\[
              h_D=\alpha z^D+\overline\alpha w^D,\qquad
              \alpha\ne0.
\]
The roots of $\alpha+\overline\alpha u^D$ are simple and nonzero,
and any two have ratio a $D$th root of unity. Homogenizing gives
the assertion.
\end{proof}

If the degree never increases, \eqref{ks:additive} holds with
$C_\Om=0$ and we can go directly to Section~\ref{ks:count}.
Otherwise fix \emph{one} such datum. The integer $D$ and the
directions in \eqref{ks:slopes} will remain fixed as we vary the
boundary values. We now need more than the directions. We need to
know how the branches approach them.

\section{The branches at infinity}\label{ks:branches}
\topicmark{laurent-series-branches-at-infinity}

Divide $Q$ in complex coordinates by $c_0$ when performing
polynomial division. This makes it monic of degree $k$ in $w$,
since its total degree is $k$. Put $t=1/z$ and $\eta=w/z$.
The polynomial
\[
        \mathcal Q(t,\eta)=t^k Q(1/t,\eta/t)
\]
satisfies $\mathcal Q(0,\eta)=Q_k(1,\eta)$. For every $j$ we
have $\partial_\eta\mathcal Q(0,\lambda_j)\ne0$. Hence
$\mathcal Q(t,\eta)=0$ has a unique power series solution
$\eta_j(t)$ with constant term $\lambda_j$. Indeed, once the
coefficients through order $m-1$ are known, the coefficient of
$t^m$ in the equation is affine in the next unknown, with slope
$\partial_\eta\mathcal Q(0,\lambda_j)$. We obtain the $k$ branches
\begin{equation}\label{ks:series}
   w_j(z)=z\eta_j(1/z)=\lambda_j z+c_{j,0}+c_{j,1}z^{-1}+\cdots,
   \qquad Q(z,w_j(z))=0 .
\end{equation}

We shall use the field $\C((u^{-1}))$ of formal Laurent series
$f=\sum_{i\le J}a_i u^i$. Write $\deg_\infty f$ for the largest
exponent occurring in $f$ and $[f]_+$ for its polynomial part,
including the constant term. Thus $f=O(u^n)$ means simply that
$\deg_\infty f\le n$, with $\deg_\infty 0=-\infty$. A series
\[
          g(u)=\mu(g)u+c+O(u^{-1}),\qquad \mu(g)\ne0,
\]
admits an inverse under composition. In fact $1/g(1/t)$ is a
power series with a simple zero at the origin. Substitution in a
Laurent series is well defined and
\begin{equation}\label{ks:substitution}
                \deg_\infty(f\circ g)=\deg_\infty f ,
\end{equation}
since the leading term $a_J u^J$ contributes
$a_J\mu(g)^J u^J$ and all other terms have lower degree.

\subsection{Changing the branch}\label{ks:group-section}
\topicmark{branch-group-at-infinity}
Start from the value $u=w_1(z)$ and ask for the values of $w$
over the same $z$. The transformations which give them are
\begin{equation}\label{ks:group}
       \phi_j=w_j\circ w_1^{-1},\qquad
       G=\langle\phi_1,\ldots,\phi_k\rangle .
\end{equation}
The group operation is composition. Taking $w_r$ as reference
replaces $\phi_j$ by $\phi_j\circ\phi_r^{-1}$. Since $\phi_1$
is the identity, these transformations generate the same group.
We call $G$ the \emph{branch group} of $Q$ at infinity.

The coefficient $\mu$ is multiplicative under composition. Thus
\begin{equation}\label{ks:mult}
       \mu(G)=\langle\lambda_j/\lambda_1:1\le j\le k\rangle
            \subseteq\{\zeta\in\C:\zeta^D=1\}.
\end{equation}
Does the finiteness of this group of numbers imply the finiteness
of $G$? For the boundary of a bounded domain the answer will
always be negative under \eqref{ks:slopes}.

\subsection{The two projections of the curve}\label{ks:normalization}
\topicmark{algebraic-curve-normalization}
There is a geometric description of \eqref{ks:group}. Normalize
the projective closure of $Q=0$, component by component if
necessary, and call the resulting surface $X$. The coordinate
functions give two meromorphic maps $\pi_z,\pi_w:X\to\mathbb P^1$.
In homogeneous coordinates $[Z:W:T]$ the points at infinity are
\[
                    P_j=[1:\lambda_j:0].
\]
In the chart $Z=1$ the equation of the curve is just
$\mathcal Q(t,\eta)=0$. The same nonzero derivative used in
\eqref{ks:series} shows that the curve is smooth there and meets
$T=0$ transversely. Both coordinates have simple poles at $P_j$,
since $z=1/t$ and $w=\eta_j(t)/t$ with $\eta_j(0)\ne0$.
In particular both projections are unramified over infinity.
The holomorphic implicit function theorem also gives convergence
of the series near these points.

If $s_j$ denotes the inverse branch of $\pi_z$ at $P_j$, then
$w_j=\pi_w\circ s_j$. Thus $\phi_j$ lifts $u$ to the first branch,
retains the $z$-coordinate, and reads off the $w$-coordinate on
the $j$th branch. The transformations act as germs on the
$w$-sphere at infinity. They need not act on $X$ by global
automorphisms. This accounts for the possibility of an infinite
group even though the permutation group of the sheets of $\pi_z$
is finite. We shall use only the formal expansions.

\section{A harmonic multiple or a degree estimate}\label{ks:alternative}

The next observation allows us to pass from a computation at
infinity to an identity on the whole algebraic curve. In it we
use only the distinctness of the slopes.

\begin{lemma}\label{ks:division}
If $H\in\C[z,w]$ satisfies $H(z,w_j(z))=O(z^{-1})$ on every
branch in \eqref{ks:series}, then $Q$ divides $H$ in $\C[z,w]$.
\end{lemma}

\begin{proof}
Divide by the monic associate of $Q$ in $\C[z][w]$. Write the
remainder as $\sum_{i=0}^{k-1}a_i(z)w^i$. On putting
$b_i(z)=z^ia_i(z)$ we have
\[
   \sum_{i=0}^{k-1}\left(\frac{w_j(z)}{z}\right)^i b_i(z)
                 =O(z^{-1}),\qquad 1\le j\le k.
\]
The matrix on the left has entries in $\C[[z^{-1}]]$ and its
constant term is the invertible Vandermonde matrix
$(\lambda_j^i)_{j,i}$. Its inverse therefore has entries in
the same power series ring. It follows that each $b_i$ is
$O(z^{-1})$. Since $b_i$ is a polynomial it is zero. The
remainder vanishes.
\end{proof}

\subsection{Averaging over the group}
\topicmark{harmonic-polynomial-multiple-of-a-boundary-polynomial}
Suppose for a moment that $G$ is finite. An invariant series is
easy to obtain by averaging. What we need, however, is a
polynomial. The preceding lemma explains why we may discard all
negative powers.

\begin{lemma}\label{ks:average}
Suppose $G$ is finite and $N$ is a positive integer such that
$\mu(g)^N=1$ for all $g\in G$. There is a nonzero real harmonic
polynomial of degree $N$ divisible by $Q$.
\end{lemma}

\begin{proof}
Form the average of the ordinary $N$th powers
\begin{equation}\label{ks:mean}
             F(u)=\frac1{|G|}\sum_{g\in G}g(u)^N.
\end{equation}
Each summand has leading term $u^N$. Right multiplication permutes
the group, so $F\circ a=F$ for every $a\in G$. Let $B=[F]_+$.
Since $F-B=O(u^{-1})$, \eqref{ks:substitution} gives
\[
                B\circ\phi_j-B=O(u^{-1}).
\]
Substitute $u=w_1(z)$. We find that $B(w_j(z))$ has the same
polynomial part on every branch. Denote its negative by $A(z)$.
Then
\[
                H(z,w)=A(z)+B(w)
\]
is harmonic and $H(z,w_j(z))=O(z^{-1})$ for every $j$.
Lemma~\ref{ks:division} gives $Q\mid H$. The term $w^N$ cannot
cancel with a term of $A(z)$, and $\deg A\le N$, so $\deg H=N$.
Returning to $x,y$, at least one of the real and imaginary parts
has degree $N$. Both are divisible by the original real $Q$.
\end{proof}

\begin{corollary}\label{ks:tangent}
For the boundary polynomial of Lemma~\ref{ks:generator} under
\eqref{ks:slopes}, the group $G$ is infinite. It contains a
transformation
\begin{equation}\label{ks:germ}
           g(u)=u+c u^{-\ell}+O(u^{-\ell-1}),
            \qquad c\ne0,\quad \ell\ge0 .
\end{equation}
\end{corollary}

\begin{proof}
If $G$ were finite we could take $N=|G|$ in
Lemma~\ref{ks:average}. The harmonic multiple would vanish on
$\Gamma$, hence in $\Om$ by the maximum principle, and therefore
identically. This contradiction proves infinitude. By
\eqref{ks:mult} the image of $\mu$ is finite. Choose a
nonidentity element $g$ of its kernel and read off the first
nonzero term of $g(u)-u$.
\end{proof}

Here is the geometric meaning of the integer $\ell$. In the local
coordinate $v=1/u$ at infinity the transformation becomes
\[
          \frac{1}{g(1/v)}=v-cv^{\ell+2}+O(v^{\ell+3}).
\]
The order of contact with the identity is $\ell+2$. We fix this
one transformation for the remainder of the proof. The estimate
below involves only its order of contact.

\subsection{The loss of degree under subtraction}
\topicmark{dirichlet-problem-additive-degree-estimate}
\begin{proposition}\label{ks:degree}
Suppose $Q$ satisfies \eqref{ks:slopes} and its group $G$ contains
an element $g$ as in \eqref{ks:germ}. Let $p$ have degree $n$ and
let $h=A(z)+B(w)$ satisfy $Q\mid h-p$. Then
\[
                         \deg h\le n+\ell+1.
\]
\end{proposition}

\begin{proof}
Since $Q$ divides $h-p$, the difference vanishes on each
branch. In particular
\begin{equation}\label{ks:branch-eq}
           A(z)+B(w_j(z))=p(z,w_j(z)),\qquad 1\le j\le k .
\end{equation}
The right side has degree at infinity at most $n$. Subtract
the identity for $j=1$ to eliminate $A$ and then substitute
$z=w_1^{-1}(u)$. We obtain
\begin{equation}\label{ks:difference}
                B\circ\phi_j-B=O(u^n).
\end{equation}
For a given $B$ this estimate passes to every word in the
generators and their inverses. Indeed,
\begin{align*}
 B\circ(a\circ b)-B&=(B\circ a-B)\circ b+(B\circ b-B),\\
 B\circ a^{-1}-B&=-(B\circ a-B)\circ a^{-1},
\end{align*}
and substitution preserves the degree at infinity. In particular
\begin{equation}\label{ks:upper}
                        B\circ g-B=O(u^n).
\end{equation}

How much of the leading term of $B$ is lost in this subtraction?
For $j\ge1$ the binomial formula gives
\[
     g(u)^j-u^j=jc\,u^{j-\ell-1}+O(u^{j-\ell-2}).
\]
If $B(u)=b_Mu^M+\cdots$, with $M\ge1$ and $b_M\ne0$, it follows
that
\begin{equation}\label{ks:leading}
  B(g(u))-B(u)=M b_M c\,u^{M-\ell-1}+O(u^{M-\ell-2}).
\end{equation}
All the lower powers in $B$ contribute only to the remainder.
Thus \eqref{ks:upper} gives $M-\ell-1\le n$. The bound
$\deg B\le n+\ell+1$ also holds for constant $B$. Finally,
\eqref{ks:branch-eq} on the first branch gives
$\deg A\le\max(n,\deg B)$.
\end{proof}

For the Dirichlet problem, Lemma~\ref{ks:generator} gives
$Q\mid\mathcal D_\Om p-p$. This proves \eqref{ks:additive}.
If the degree ever increases
we can take $C_\Om=\ell+1$. Otherwise we take $C_\Om=0$.
Observe that Proposition~\ref{ks:degree} estimates each solvable
datum individually. We use solvability for \emph{all} data in
the next step.

\section{Counting traces and identifying the ellipse}\label{ks:count}
\topicmark{ellipse-polynomial-dirichlet-problem}

\begin{proof}[Completion of the proof of Theorem~\ref{ks:main}]
For $m\ge k$, the kernel of restriction to $\Gamma$ on
$\Pcal_m$ is $Q\Pcal_{m-k}$, by \eqref{ks:ideal-eq} and additivity
of degree under multiplication. Hence
\begin{equation}\label{ks:count-eq}
 \dim(\Pcal_m|_\Gamma)
  =\binom{m+2}{2}-\binom{m-k+2}{2}
  =km+\frac{3k-k^2}{2}.
\end{equation}
On the other hand $\dim\mathcal T_s=2s+1$. Indeed, besides the
constant we have the real and imaginary parts of $z^j$,
$1\le j\le s$, and harmonic restriction is injective.
By \eqref{ks:additive} we have
$\Pcal_m|_\Gamma\subseteq\mathcal T_{m+C_\Om}$. Thus
\[
                 km+\frac{3k-k^2}{2}\le 2(m+C_\Om)+1 .
\]
Letting $m$ tend to infinity gives $k\le2$.

We include the geometric conclusion since we have made no
assumption on the topology of $\Gamma$. Recall that $Q$ divides
$Q_0$ and $Q_0<0$ in $\Om$. Hence $Q$ has constant sign there,
which we take to be negative. The domain is a whole connected
component of $\{Q<0\}$. Indeed it is relatively closed as well
as open in the component containing it, since $Q=0$ on $\Gamma$.

Write $Q(X)=X^{\mathsf T}AX+b^{\mathsf T}X+c$, where $A$ is real
symmetric. If $A$ is not positive definite, choose $e\ne0$ with
$e^{\mathsf T}Ae\le0$. At a fixed $X_0\in\Om$ choose the sign
of $e$ so that $(2AX_0+b)\cdot e\le0$. Then
\[
  Q(X_0+te)=Q(X_0)+t(2AX_0+b)\cdot e+t^2e^{\mathsf T}Ae
                          \le Q(X_0)<0\qquad(t\ge0).
\]
The whole ray would lie in $\Om$. This excludes also the linear
case. Completing the square now shows that $\{Q<0\}$ is the
interior of an ellipse, hence connected and equal to $\Om$.

Conversely, on an ellipse the Fischer operator
$q\mapsto\Delta(Qq)$ maps $\Pcal_{m-2}$ into itself. Its kernel
is zero by the maximum principle applied to $Qq$. Thus, for
$p\in\Pcal_m$, we can solve $\Delta(Qq)=\Delta p$ in that space.
The polynomial $p-Qq$ has the required boundary values and degree
at most $m$. This is the argument of
Theorem~\ref{a:thm:three-block-rigidity}. It proves (iii)$\Rightarrow$(ii),
and (ii)$\Rightarrow$(i) is immediate.
\end{proof}

\subsection{Two other ways to finish the argument}
The count \eqref{ks:count-eq} is the planar instance of a general
principle of Lundberg and Render \cite[Theorem~1.3]{a:LundbergRender}.
In the decomposition $p=Qq+h$ our estimate gives, for $q\ne0$,
\[
                      \deg q\le\deg p+C_\Om-k.
\]
This is the degree hypothesis of their theorem for the Laplacian,
which gives $\deg Q\le2$ in any dimension admitting such a
decomposition and estimate.

One can also start immediately after Lemma~\ref{ks:generator}.
If $\deg Q_0\le2$ there is nothing to estimate. Otherwise
$Q_0=zw+P(z)+R(w)$ with $\deg P=\deg R=\deg Q_0\ge3$ by reality.
The divisor $Q$ is square-free also over $\C$, since the leading
form of $Q_0$ has distinct linear factors. By \eqref{ks:separate}
every class modulo $Q$ has a separated representative. These are
precisely the hypotheses of the algebraic theorem of Shao and Zhan
\cite[Theorem~1.2]{ks:ShaoZhan}, which yields $k\le2$ directly.
The component argument above then applies without any Jordan
curve assumption. In \cite[\S\S4--7]{ks:ShaoZhan} the group of
slope ratios leads to a degree descent in one case and to a common
polynomial parameter and a rank comparison in the other. By keeping
the full transformations in \eqref{ks:group} we obtain a bound
on the degree of the solution before identifying the curve.

\subsection{A quadratic datum with a cubic extension}

\begin{example}\label{ks:cubic}
\topicmark{dirichlet-problem-cubic-example}
For $0<\varepsilon<1/4$ consider the component containing the
origin of the set
\[
        Q_0(x,y)=x^2+y^2-1+\varepsilon(x^3-3xy^2)<0 .
\]
It is bounded since $Q_0>0$ on $\abs z=2$. On its boundary the
quadratic datum $\abs z^2$ agrees with the harmonic cubic
$1-\varepsilon\operatorname{Re}z^3$. This is the example of
Khavinson and Stylianopoulos
\cite[\S4, remark~(iv)]{a:KhavinsonStylianopoulos2010}.
Can we exhibit a datum for which the procedure fails? We claim
that already $x\abs z^2$ has no harmonic polynomial extension.

By Lemma~\ref{ks:generator} the boundary ideal has a generator
dividing $Q_0$. If its degree were at most two, the component
argument just given would make the domain an ellipse. Uniqueness
would then contradict the cubic extension of $\abs z^2$.
Consequently we may take $Q=Q_0$.

In complex coordinates the equation is
$zw-1+\varepsilon(z^3+w^3)/2=0$. Comparing first the cubic
and then the quadratic terms gives the three expansions
\[
 w_\lambda(z)=\lambda z-\frac{2}{3\varepsilon\lambda}
                        +O(z^{-1}),\qquad \lambda^3=-1 .
\]
Fix $\lambda_1$ and put $b=-2/(3\varepsilon\lambda_1)$.
For $\rho^3=1$ write $\phi_\rho=w_{\rho\lambda_1}\circ
w_{\lambda_1}^{-1}$, indexing here by the slope ratio. Thus
\[
       \phi_\rho(u)=\rho u+b(\rho^{-1}-\rho)+O(u^{-1}).
\]
If $\rho\ne1$, composition gives
\[
          (\phi_\rho\circ\phi_{\rho^2})(u)
                      =u+3b\rho^2+O(u^{-1}).
\]
Here $\ell=0$. By Proposition~\ref{ks:degree}, a harmonic
representative of $x\abs z^2$ could have degree at most four.
Degree four is excluded by Lemma~\ref{ks:directions}, since a
primitive cube root of unity is not a fourth root. Up to degree
three the only possible correction to $x\abs z^2$ is a constant
multiple of $Q_0$. Its cubic part cannot remove the mixed terms
$(z^2w+zw^2)/2$. This proves the claim.
\end{example}

\section{The Chamberland--Siegel conjecture in two variables}
\label{cs:section}
\topicmark{chamberland-siegel-conjecture}
\topicmark{fischer-operator-surjectivity}

How much of the argument survives if we dispense with the domain?
Let $Q$ be an arbitrary nonzero member of $\Pcal=\R[x,y]$. A class
modulo $Q$ may now have many harmonic representatives. For example,
when $Q=y$ we may add any real multiple of $\operatorname{Im}z^n$,
$n\ge1$, to a given representative. We shall need to make a choice
for just one class, that of $x^2+y^2$.

We return to the question of Chamberland and Siegel
\cite{cs:ChamberlandSiegel} in the formulation of
Render \cite[conjecture (CS)]{a:RenderFischer}.

\begin{theorem}[Chamberland--Siegel conjecture in the plane]\label{cs:main}
Let $0\ne Q\in\R[x,y]$. If the Fischer operator
\[
             F_Q:\Pcal\longrightarrow\Pcal,\qquad
             F_Q(q)=\Delta(Qq)
\]
is surjective, then $\deg Q\le2$.
\end{theorem}

\begin{proof}
Given $p\in\Pcal$, solve $F_Q(q)=\Delta p$. Then $h=p-Qq$ is a
harmonic representative of $p$ modulo $Q$. Suppose that
$k=\deg Q\ge3$.

Among the harmonic representatives of $p_0=x^2+y^2$ choose one,
$h_0$, of least degree. Since $\Delta p_0=4$, the difference
$p_0-h_0$ is a nonzero multiple of $Q$. Hence
$D=\deg h_0\ge k>2$. In the coordinates $z,w$ the leading form
of $h_0$ satisfies
\[
           (h_0)_D=\alpha z^D+\overline\alpha w^D,\qquad
           \alpha\ne0,\qquad Q_k\mid (h_0)_D .
\]
Lemma~\ref{ks:directions} gives the distinct slopes
$\lambda_j$ of \eqref{ks:slopes}. In particular
$\lambda_1^D=-\alpha/\overline\alpha$. Form the group $G$ of
\eqref{ks:group}.

Suppose first that $G$ is finite. We need a harmonic multiple
of $Q$ with a prescribed leading form. Since $\mu(g)^D=1$ for
every $g\in G$, we may take $N=D$ in \eqref{ks:mean}. In the
proof of Lemma~\ref{ks:average}, $B$ is then monic of degree $D$
and $A=-[B(w_1(z))]_+$. The complex harmonic multiple
$H=A(z)+B(w)$ therefore satisfies
\[
        H_D=w^D-\lambda_1^D z^D,\qquad
        \overline\alpha H_D=(h_0)_D .
\]
Returning to the real coordinates $x,y$, put
$L=\operatorname{Re}(\overline\alpha H)$. Since $Q$ is real,
$L$ is a real harmonic multiple of $Q$, and $L_D=(h_0)_D$.
Thus $h_0-L$ represents the same class as $h_0$ and has smaller
degree. This contradicts our choice of $h_0$.

Consequently $G$ is infinite. Its multiplier image is finite by
\eqref{ks:mult}, so we may fix a nonidentity element of the kernel
of $\mu$ as in \eqref{ks:germ}. Proposition~\ref{ks:degree} now
gives
\[
               \deg h\le\deg p+C,\qquad C=\ell+1,
\]
for every nonzero $p$ and every harmonic $h$ congruent to $p$
modulo $Q$. The integer $C$ was fixed before $p$ was chosen.

Let $\pi:\Pcal\to\Pcal/(Q)$ be the quotient map. For $m\ge k$
the kernel of $\pi$ on $\Pcal_m$ is $Q\Pcal_{m-k}$. On the other
hand, $\pi(\Pcal_m)$ is contained in the image of the harmonic
polynomials of degree at most $m+C$. Thus, as in \eqref{ks:count-eq},
\[
        km+\frac{3k-k^2}{2}
        =\dim\pi(\Pcal_m)\le 2(m+C)+1 .
\]
Only an upper bound for the dimension of the harmonic image is
needed. Division by $m$ and passage to the limit give $k\le2$,
a contradiction.
\end{proof}

Under \eqref{a:eq:KS}, every class modulo the boundary polynomial
of Lemma~\ref{ks:generator} has a harmonic representative by
\eqref{ks:separate}.
Since $\Delta$ maps $\Pcal$ onto itself, $F_Q$ is then surjective.
Indeed, given $f=\Delta p$, write $p=h+Qq$ and obtain $f=F_Q(q)$.
To find such a $p$, integrate $f/4$ successively in $z$ and
$w$ and take the real part in $x,y$. Thus
Theorem~\ref{cs:main} also gives the degree bound needed in
Section~\ref{ks:count}.

Which part of the argument is confined to the plane? In any
dimension the comparison of dimensions becomes available as
soon as one has suitable control of the degree. Here we obtained
that control by subtracting two identities over the same $z$.
The entire summand $A(z)$ then disappeared. It is this use of
the two independent variables in \eqref{ks:separate} that calls
for a substitute in higher dimensions.

\section{Harmonic multiples and zero sets}\label{ks:multiples}
\topicmark{branch-group-at-infinity-finite-groups}
\topicmark{harmonic-polynomial-zero-sets}

The maximum principle in Theorem~\ref{ks:main} and the choice
of least degree in Theorem~\ref{cs:main} both excluded a finite
group when the degree increased. For which algebraic curves is
the group finite?

\begin{proposition}\label{ks:criterion}
Let $Q\in\R[x,y]$ have degree $k\ge1$ and suppose
\[
      Q_k(z,w)=c_0\prod_{j=1}^k(w-\lambda_jz)
\]
with $c_0\ne0$ and distinct nonzero $\lambda_j$. Form the group
$G$ of \eqref{ks:group}. Then $G$ is finite if and only if $Q$
divides a nonzero real harmonic polynomial. In that case the
least degree of such a multiple is $|G|$. In particular
\begin{equation}\label{ks:harmonic}
                    \Delta Q=0\quad\Longleftrightarrow\quad |G|=k.
\end{equation}
\end{proposition}

\begin{proof}
Neither the construction of the branches nor
Lemmas~\ref{ks:division} and~\ref{ks:average} require a condition
on the ratios of the slopes. Thus if $G$ is finite,
Lemma~\ref{ks:average} with $N=|G|$ supplies the required multiple.

Conversely suppose $Q$ divides a real harmonic polynomial
$A(z)+B(w)$ of degree $s\ge1$. Both summands have degree $s$.
On each branch $B(w_j(z))=-A(z)$, whence $B\circ g=B$ for all
$g\in G$. Write $B(u)=b_su^s+\cdots$. In the local coordinate
\[
               \xi=(B(u)/b_s)^{-1/s}=u^{-1}+O(u^{-2})
\]
at infinity, the germs preserving $B$ are precisely the rotations
$\xi\mapsto\zeta\xi$ with $\zeta^s=1$. Indeed the quotient of
the new coordinate by the old one has $s$th power one and is
therefore constant. Thus $G$ is cyclic and its order divides $s$.
This proves the assertion about the least degree.

There are at least $k$ elements in $G$, since the generators have
distinct multipliers. Taking the multiple to be $Q$ itself proves
one direction of \eqref{ks:harmonic}. For the converse a multiple
of degree $k$ must be a nonzero constant times $Q$.
\end{proof}

It is worth recording how to read the order of a finite group
from the slopes. A nonidentity element with multiplier one has
the form \eqref{ks:germ}. Its $m$th iterate is
\[
           u+mc u^{-\ell}+O(u^{-\ell-1}),
\]
as follows by induction. No positive iterate is the identity.
Consequently $\mu$ is injective on every finite group of these
transformations. In particular, in the finite case $|G|$ equals
the order of the group generated by the slope ratios.

\subsection{Containment and equality}
Suppose in addition that $Q$ generates the vanishing ideal of its
real zero set $Z(Q)$. Finiteness of $G$ means that $Z(Q)$ is
contained in the zero set of a nonzero harmonic polynomial.
For equality with such a zero set the precise condition is
$|G|=k$.

To see the necessity, let $Z(Q)=Z(H)$ for a real nonconstant
harmonic polynomial $H$ of degree $s$. Its leading form is a
product of $s$ distinct real linear factors, by taking the real
part of a constant times $z^s$. Thus $H$ is square-free, and
each real irreducible factor has a simple real point at infinity.
At that point its projective curve is transverse to the line at
infinity. The real implicit function theorem supplies infinitely
many real affine zeros of the factor. The divisibility argument of
Lemma~\ref{ks:generator} now shows that $H$ itself generates the
ideal of $Z(H)$. The two generators differ by a nonzero constant.
The assertion follows in both directions from \eqref{ks:harmonic}.

There is an illuminating comparison with the topology of nodal
sets. A bounded cycle in $Z(H)$ is excluded by the maximum
principle. At a zero of order $m$ the first nonzero term gives
$m$ lines meeting at successive angles $\pi/m$, and at infinity
the leading form gives $2s$ equally spaced ends.
Eremenko, Jakobson and Nadirashvili \cite[Theorem~1.3]{ks:EJN}
show that any finite forest with $2s$ leaves, properly embedded
in the plane after removal of the leaves and with even valency at
every remaining vertex, is equivalent by a homeomorphism of the
plane to the zero set of a harmonic polynomial of degree $s$.
Prescribing the algebraic curve itself is a more restrictive
problem.

\begin{example}\label{ks:hyperbola}
Consider the line and the two branches of a hyperbola given by
\[
              Q(x,y)=(y-\tfrac12)(3x^2-y^2+1).
\]
They are disjoint, have six equally spaced ends and have no
finite singularities. The cubic part is $\operatorname{Im}z^3$,
so the multiplier image has order three. If $G$ were finite it
would also have order three. By \eqref{ks:harmonic}, $Q$ would
then be harmonic, whereas $\Delta Q=-2$. Both irreducible factors
have infinitely many real zeros. Hence every polynomial vanishing
on this curve is divisible by $Q$, and no nonzero harmonic
polynomial vanishes on the whole curve.
\end{example}

\section{Coordinate multiplication and the Poisson problem}
\label{ks:poisson}
\topicmark{block-jacobi-tuple-planar-case}
We return to the spaces $\mathcal T_m$ of
Chapter~\ref{ch:dirichlet}. In the plane the first and last
conditions of the hierarchy discussed there have the same
geometric content.

\begin{corollary}\label{ks:coordinate}
Let $M_1,M_2$ be multiplication by $x,y$ on $\Gamma$. Each of the
following conditions is equivalent to $\Om$ being an ellipse
interior.
\begin{enumerate}[label=(\roman*)]
\item Both multipliers leave $\mathcal T_{\rm alg}=\bigcup_m
\mathcal T_m$ invariant.
\item There is an integer $r\ge1$ such that $M_j\mathcal T_m
\subseteq\mathcal T_{m+r}$ for all $m\ge0$ and $j=1,2$.
\item The inclusions in (ii) hold with $r=1$.
\end{enumerate}
\end{corollary}

\begin{proof}
Starting with $1$ and applying the two multipliers in succession
gives all monomial traces. Thus (i) implies \eqref{a:eq:KS}, as
in Proposition~\ref{a:prop:FT-KS}. This uses only pointwise
equalities. Even before the dimension count, applying
\eqref{ks:additive} to $x_jh$ gives (ii) with $r=1+C_\Om$.
Theorem~\ref{ks:main} gives the ellipse and degree preservation,
hence (iii). Clearly (iii) implies (ii) and (ii) implies (i).
\end{proof}

\topicmark{poisson-problem-polynomial-solutions}
Let $G_D f$ denote the solution of $-\Delta u=f$ in $\Om$,
$u=0$ on $\Gamma$, whenever it exists in
$C^2(\Om)\cap C(\overline\Om)$. On an arbitrary domain the
assertion $G_D\Pcal\subseteq\Pcal$ includes existence with
pointwise zero boundary values for each polynomial $f$.

\begin{corollary}\label{ks:green}
The inclusion $G_D\Pcal\subseteq\Pcal$ holds precisely for
ellipse interiors. In that case
\[
                 \deg G_Df=\deg f+2\qquad(0\ne f\in\Pcal).
\]
\end{corollary}

\begin{proof}
If the inclusion holds, $p+G_D(\Delta p)$ is a harmonic
polynomial agreeing with $p$ on $\Gamma$. Conversely, given
$f\in\Pcal_n$, choose $p\in\Pcal_{n+2}$ with $-\Delta p=f$.
In complex coordinates a preimage of $z^a w^b$ is
\[
               -\frac{z^{a+1}w^{b+1}}{4(a+1)(b+1)} .
\]
Apply this formula term by term and take the real part in $x,y$.
Under \eqref{a:eq:KS} we then have
\[
                 G_Df=p-\mathcal D_\Om p .
\]
Thus \eqref{ks:additive} first gives $\deg G_D f\le n+2+C_\Om$.
By Theorem~\ref{ks:main} the domain is an ellipse and we may
take $C_\Om=0$. If $f\ne0$, applying $-\Delta$ shows that the
degree must be at least $\deg f+2$.
\end{proof}

Here the pointwise convention matters. Remove the origin from
the unit disk. The harmonic extension of $\abs z^2$ from the outer
circle is the constant one, which takes the wrong value at the
origin. On the other hand a point has zero Sobolev capacity in
the plane. For instance the cutoff which is zero for
$\abs z\le\delta^2$, one for $\abs z\ge\delta$ and linear in
$\log\abs z$ in between has Dirichlet integral
$2\pi/\log(1/\delta)$. Multiplying smooth test functions by these
cutoffs shows that the puncture leaves $H^1_0$ unchanged.
Accordingly the weak Poisson inverse on this punctured disk still
gives polynomial solutions for all polynomial right hand sides.

\section{The Bergman shift and the number of terms}\label{ks:shift}
\topicmark{bergman-shift-finite-rows}
\topicmark{bergman-shift-uniform-bandwidth}

Let $P_n$ be the Bergman orthonormal polynomial of degree $n$ with
positive leading coefficient, for area measure on $\Om$. Put
\[
                 a_{k,n}=\ip{zP_n}{P_k}_{L^2(\Om)} .
\]
Each column ends at row $n+1$, simply by degree. The question
concerns the rows. Putinar and Stylianopoulos
\cite[\S3, Theorem~1]{a:PutinarStylianopoulos} proved that on
a bounded simply connected domain with analytic polynomials dense
in the Bergman space, \eqref{a:eq:KS} is equivalent to
\begin{equation}\label{ks:rows}
        \text{for each }k\text{ there is }N(k)\text{ such that }
               a_{k,n}=0\quad(n\ge N(k)).
\end{equation}
They obtained the ellipse conclusion for a three-term recurrence
and also under \eqref{ks:rows} when $\Gamma$ lies in the zero set
of a real polynomial whose \emph{entire} real zero set is bounded
\cite[Corollaries~1 and~2]{a:PutinarStylianopoulos}.

In the recurrence of Khavinson and Stylianopoulos
\cite[Definition~2.1]{a:KhavinsonStylianopoulos2010} one integer
$N$ serves at every degree, in the form
\[
             zP_n\in\operatorname{span}\{P_{n-N+1},\ldots,P_{n+1}\}
                         \qquad(n\ge N-1).
\]
The definition in \eqref{ks:rows} puts no bound on $N(k)-k$. Let us see where the
estimate \eqref{ks:additive} enters in passing from one formulation
to the other.

\subsection{Havin's lemma}\label{ks:havin}
\topicmark{havin-s-lemma}
Write $A^2(\Om)$ for the space of square-integrable analytic
functions, $\Pi_\Om$ for the orthogonal projection onto $A^2(\Om)$,
and $S$ for multiplication by $z$ on this space. Then
$S^*f=\Pi_\Om(\overline z f)$. With
$\partial_z=(\partial_x-i\partial_y)/2$, Havin's lemma
\cite{a:Havin1968}, in the form of
\cite[Lemma~1]{a:PutinarStylianopoulos}, reads
\begin{equation}\label{ks:orthogonal}
                 A^2(\Om)^\perp=\partial_z H^1_0(\Om).
\end{equation}
Indeed integration by parts on test functions, followed by
density, gives $4\|\partial_z v\|_2^2=\|\nabla v\|_2^2$ on
$H^1_0(\Om)$. Poincar\'e's inequality makes the range closed.
Its orthogonal complement is the distributional kernel of
$\partial_{\bar z}$ in $L^2(\Om)$, which is $A^2(\Om)$.

What information does the first row alone give? If the polynomials
are complete and this row ends before column $d$, then $S^*1=q$
is a polynomial of degree less than $d$. Take a polynomial
primitive $R$ of $q$. By \eqref{ks:orthogonal} there exists
$v\in H^1_0(\Om)$ with $\partial_z v=\bar z-q(z)$. Applying
$4\partial_{\bar z}$ gives $\Delta v=4$. Uniqueness of the weak
solution shows that $v$ is real. The real function
$v-\abs z^2+2\operatorname{Re}R$ has zero $z$-derivative,
so it is constant. Thus, for a real $c$,
\[
                   v=\abs z^2-2\operatorname{Re}R(z)-c .
\]
Where the zero trace gives pointwise vanishing of this polynomial,
for instance on a Lipschitz domain, we recover the boundary
relation for $\abs z^2$ of
\cite[Proposition~1]{a:PutinarStylianopoulos}. The cubic of
Example~\ref{ks:cubic} illustrates the limitation of this one
relation.

\subsection{From degree to bandwidth}
\begin{proposition}\label{ks:band}
Suppose that \eqref{a:eq:KS} and \eqref{ks:additive} hold.
Then the Bergman polynomials satisfy
\begin{equation}\label{ks:recurrence}
        zP_n\in\operatorname{span}
          \{P_{\max(0,n-1-C_\Om)},\ldots,P_{n+1}\}.
\end{equation}
This implication requires no density assumption in $A^2(\Om)$.
\end{proposition}

\begin{proof}
Extend $\mathcal D_\Om$ by complex linearity. For $m,n\ge1$ write
\[
     \mathcal D_\Om(\bar z^{\,m}z^n)=A_{m,n}(z)+B_{m,n}(\bar z).
\]
The difference $v$ between the datum and its harmonic extension
is a polynomial vanishing on $\Gamma$. Hence $v\in H^1_0(\Om)$
even for the domains of the present chapter. Indeed, for either
real component $f$ the functions
$\operatorname{sgn}(f)(|f|-\delta)_+$ have compact support in
$\Om$ and converge to $f$ in $H^1$. For the gradients this follows
by dominated convergence, since $\nabla f=0$ almost everywhere
on $\{f=0\}$.

Now $\Pi_\Om\partial_z v=0$ by \eqref{ks:orthogonal}. Projecting
the two derivatives separately gives
\begin{equation}\label{ks:adjoint}
 (S^*)^m z^{n-1}=\Pi_\Om(\bar z^{\,m}z^{n-1})
                       =\frac1n A_{m,n}'(z),
\end{equation}
where we have used $(S^*)^m=(S^m)^*$. In particular $S^*$ maps
analytic polynomials to analytic polynomials. This already gives
\eqref{ks:rows}, by testing $P_n$ against $S^*P_k$.

Taking $m=1$ and $n=j+1$ in \eqref{ks:adjoint} and using
\eqref{ks:additive} now gives
\[
          \deg S^*z^j\le j+1+C_\Om,\qquad
          \deg S^*P_k\le k+1+C_\Om .
\]
Thus $a_{k,n}=\ip{P_n}{S^*P_k}=0$ for $n>k+1+C_\Om$.
The opposite end of \eqref{ks:recurrence} follows from
$\deg(zP_n)=n+1$.
\end{proof}

The recurrence has at most $C_\Om+3$ terms. In the notation of
\cite[Proposition~2.1]{a:KhavinsonStylianopoulos2010} we can
take $N=C_\Om+2$, since for $m,n\ge1$ the common bound
$m+n+C_\Om$ on the two degrees implies
\[
       \deg A_{m,n}\le m(N-1)+n,\qquad
       \deg B_{m,n}\le n(N-1)+m .
\]
For a $C^2$ Jordan boundary the fixed-width classification of
Khavinson and Stylianopoulos
\cite[Theorems~2.1--2.2]{a:KhavinsonStylianopoulos2010}
then gives the ellipse by way of ratio asymptotics and the Schwarz
function. Stylianopoulos extended this conclusion to piecewise
analytic Jordan boundaries without cusps
\cite[Theorems~2.4--2.5]{ks:Styl2010},
\cite[Theorems~7.3--7.4]{ks:Styl2013}.
The count in Section~\ref{ks:count} applies directly to polynomial
traces and dispenses with these boundary hypotheses.

\subsection{When the rows are finite}
Let us recall why the converse from finite rows to polynomial
solvability involves a boundary condition. Assume that the
polynomials are dense in $A^2(\Om)$ and \eqref{ks:rows} holds.
Then $S^*$ preserves the analytic polynomials. For a mixed
monomial $p=\bar z^{\,m}z^n$, \eqref{ks:orthogonal} gives
\[
 \partial_z v=\partial_z p-q(z),\qquad
 \partial_z u=\partial_z\bar p-r(z),\qquad u,v\in H^1_0(\Om),
\]
where $q=n(S^*)^mz^{n-1}$ and $r=m(S^*)^nz^{m-1}$ are
polynomials. Now $\Delta v=\Delta p=\Delta\bar u$. Thus
$v=\bar u$ by uniqueness. Both derivatives of $p-v$ are known,
one equal to $q$ and the other to $\bar r$. Taking primitives
shows that $p-v$ is a harmonic polynomial. It remains to know
that the polynomial representing $v$ vanishes at every boundary
point.

For a bounded simply connected domain we can see this last fact
directly. If $v(a)\ne0$ at $a\in\Gamma$, take a disk about $a$
on which the polynomial has no zeros. Divide compactly supported
smooth approximants to $v$ by this polynomial in the disk and
extend them by zero off $\Om$. They converge in $H^1$ of the
disk to a function with gradient zero, equal to one in the part
of the disk in $\Om$. Indeed, in $\Om$ this follows by division,
and off $\Om$ all approximants and their derivatives vanish.
The limit must therefore be one almost everywhere in the disk. Yet the
connected complement in the sphere meets every circle about $a$
of sufficiently small radius. On almost every such circle a
subsequence converges in $H^1$ of the circle, by integration in
polar coordinates on an annulus, hence uniformly. Each approximant
vanishes somewhere on the circle, a contradiction. This proves
the required boundary assertion and gives the reverse implication in
\cite[Theorem~1]{a:PutinarStylianopoulos}.

Returning to \eqref{ks:rows}, we can now conclude that on the
simply connected domains with polynomial density of
\cite[Theorem~1]{a:PutinarStylianopoulos}, finiteness of each
row already implies that three terms suffice. Indeed
Theorem~\ref{ks:main} gives $C_\Om=0$ in \eqref{ks:recurrence}.
On a disk of center $a$ the orthogonal polynomials are multiples
of $(z-a)^n$, so two terms suffice.

\subsection{The monic Bergman polynomials of an ellipse}
\topicmark{ellipse-bergman-polynomials}
For an ellipse $E$ centered at the origin with semiaxes $a>b$
along the axes, the recurrence has a particularly simple form. Write
$\alpha=(a^2-b^2)/4$. As we shall see in Chapter~\ref{ch:planar},
the monic Bergman polynomials are $p_j=F_{j+1}'/(j+1)$, where
$F_j$ are the monic Faber polynomials. Differentiating
$F_{j+1}(w+\alpha/w)=w^{j+1}+(\alpha/w)^{j+1}$ gives
\[
       p_j(w+\alpha/w)=
            \frac{w^{j+1}-(\alpha/w)^{j+1}}{w-\alpha/w}.
\]
Multiplication by $w+\alpha/w$ now gives
\[
       zp_j=p_{j+1}+\alpha p_{j-1},\qquad p_{-1}=0,\quad p_0=1 .
\]
The backward coefficient vanishes in the circular limit.

Can we recover the ellipse from this recurrence? The coefficient
$\alpha$ gives the foci $\pm2\sqrt{\alpha}$. Thus all the ellipses
of a confocal family have the same \emph{monic} Bergman polynomials.
To distinguish them it suffices to restore the norm of the very
first polynomial,
\[
                    \|p_0\|_{A^2(E)}^2=|E|=\pi ab .
\]
Indeed, if $q=(a-b)/(a+b)$, then
\[
               \frac{\pi\alpha}{|E|}=\frac{q}{1-q^2}.
\]
The right side increases strictly from zero to infinity as $q$
runs from zero to one. We shall meet the successive powers of
this number $q$ in the spectrum of the Schiffer operator.

% ============================================================================
% Chapter 14
% ============================================================================
\chapter{Schiffer Operators, Faber Polynomials, and Grunsky Matrices}
\chaptermark{Schiffer Operators and Grunsky Matrices}
\label{ch:planar}
\topicmark{planar-theory}

What does the Neumann--Poincar\'e operator do to the fields
corresponding to the Bergman polynomials of the ellipse in
Chapter~\ref{ch:planarks}? Each polynomial will give us a pair
of eigenvalues of opposite signs.

There are two ways of counting the rank of an approximation in the
plane. An analytic function $f\ne0$ and its multiple $if$ span a
single complex line. In the real space of harmonic gradients this
line corresponds to a two-dimensional subspace. We first explain how this correspondence
affects the eigenvalues and the rank. We then compute the approximation
on an ellipse, where the derivatives of the Faber polynomials are
orthogonal. Finally we examine what changes on a general domain, where
one must take account of their inner products. An explicit strictly
convex example will illustrate the effect of increasing the degree of
the trial polynomials while keeping the rank of the approximation fixed.

\section{Complex analytic structure in dimension two}\label{a:sec:planar}
\topicmark{schiffer-operator-antilinear-realization}

On a $C^\infty$ planar curve the NP operator is smoothing
\cite{h:AKMP}.  To see the local cancellation directly, write a regular
arclength parametrization as $\gamma(s)$.  The numerator
$(\gamma(s)-\gamma(t))\cdot\nu(s)$ of the NP kernel vanishes to
second order at $s=t$, since $\gamma'(s)$ is tangent.  The denominator
$|\gamma(s)-\gamma(t)|^2$ also vanishes to second order, with a strictly
positive smooth quotient after division by $(s-t)^2$.  Hadamard's
lemma therefore extends their quotient smoothly across the diagonal.
Away from the diagonal the kernel is smooth.  A finite partition of
unity shows that the operator maps every Sobolev space into every
higher Sobolev space.  Sobolev embedding singular-value estimates on
the compact curve then imply decay faster than any algebraic power.
Thus $B_\Om$ belongs to $\Schat p$ for every $p>0$, including the
quasi-norm range $0<p<1$.

The plane also has an intrinsic complex structure unavailable in higher dimensions. Let $\Om\subset\mathbb C$ be simply connected and smooth. The map
\[
\mathcal I:\cG_{\mathbb R}\to A^2(\Om),
\qquad
\mathcal I(\nabla u)=u_x-iu_y,
\]
is a real-linear isometric isomorphism onto the scalar holomorphic Bergman space, viewed temporarily as a real Hilbert space. If
\[
J(v_1,v_2)=(-v_2,v_1),
\]
then $J^2=-I$ and $\mathcal I J=-i\mathcal I$.

Indeed, $\partial_{\bar z}(u_x-iu_y)=\Delta u/2=0$ and
$|u_x-iu_y|^2=|\nabla u|^2$. Conversely, an analytic function in
$A^2(\Om)$ has a primitive since $\Om$ is simply connected. Taking
the real part of the primitive gives the required potential. Its
additive constant disappears upon differentiation.

The full-plane Beurling transform is
\[
(\mathcal B_{\mathbb C}h)(z)
=-\frac1\pi\operatorname{p.v.}\int_{\mathbb C}
\frac{h(w)}{(z-w)^2}\,dA(w).
\]
Encoding the vector reflection $I-2P_\nabla$ by the scalar field $v_1-iv_2$ gives the intrinsic planar realization
\[
S_\Om=\mathcal I B_\Om \mathcal I^{-1},
\qquad
(S_\Om f)(z)
=\frac1\pi\operatorname{p.v.}\int_\Om
\frac{\overline{f(w)}}{(z-w)^2}\,dA(w).
\]
This is the symmetric antilinear Schiffer area operator.

If
\[
S_\Om e_j=s_je_j,
\qquad s_j>0,
\]
is a scalar Takagi system, then the corresponding real gradient vectors $v_j=\mathcal I^{-1}e_j$ satisfy
\[
B_\Om v_j=s_jv_j,
\qquad
B_\Om Jv_j=-s_jJv_j.
\]
To verify the second identity, observe that
$S_\Om(-ie_j)=iS_\Om e_j=is_je_j$ by antilinearity, while
$\mathcal I(Jv_j)=-ie_j$. Thus the real plane spanned by $v_j,Jv_j$
carries the two eigenvalues $s_j,-s_j$ of $B_\Om$, and the corresponding
NP eigenvalues are $\pm s_j/2$. Retaining $r$ scalar Takagi vectors
therefore retains $2r$ signed modes in the complexification of the
real gradient space.

We shall use this correspondence twice. First we compute the
error on an ellipse, where degree and singular value put the
vectors in the same order. We then change one coefficient of the
exterior map. The resulting example will require us to distinguish
the dimension used for the computation from the rank kept in the
answer. In both calculations we use the classical planar theory
of Bergman, Schiffer and Grunsky.

\section{Explicit spectral formulas for ellipses}\topicmark{ellipse-schiffer-spectrum}

Let
\[
E=\{(x,y):x^2/a^2+y^2/b^2<1\},
\qquad a>b>0,
\]
and define
\[
\gamma=\frac{a+b}{2},
\qquad
\alpha=\frac{a^2-b^2}{4},
\qquad
q=\frac{\alpha}{\gamma^2}=\frac{a-b}{a+b}\in(0,1).
\]
The normalized exterior conformal map is
\[
\Psi(w)=w+\frac\alpha w,
\qquad |w|>\gamma.
\]
For $k\ge1$ the monic Faber polynomial satisfies
\[
F_k(\Psi(w))=w^k+\alpha^kw^{-k}.
\]
On putting $w=\gamma e^{i\theta}$, the two terms have frequencies
$k$ and $-k$. Thus, in the boundary integral in Green's formula,
different degrees are orthogonal. For equal degrees the two frequencies
contribute with opposite signs upon tangential differentiation.
Complex Green's identity consequently gives
\[
\int_EF_k'(z)\overline{F_\ell'(z)}\,dA(z)
=\delta_{k\ell}\,\pi k\gamma^{2k}(1-q^{2k}).
\]
Hence
\[
e_k(z)=\frac{F_k'(z)}{\sqrt{\pi k}\,\gamma^k\sqrt{1-q^{2k}}}
\]
is an orthonormal basis of $A^2(E)$. In the notation of
Chapter~\ref{ch:planarks}, $e_k=P_{k-1}$. Thus the Bergman
polynomials of the three-term recurrence also diagonalize the
antilinear Schiffer operator.

\topicmark{grunsky-matrix}The normalized Grunsky matrix is diagonal,
\[
C=\diag(q,q^2,q^3,\dots),
\]
and the Schiffer operator satisfies
\[
S_Ee_k=q^ke_k.
\]
Since $F_k'$ has degree $k-1$ with leading coefficient $k$, the first
$m$ functions $e_k$ span all analytic polynomials of degree at most
$m-1$. Moreover, $0<q<1$ implies that $q^k$ decreases with $k$.
Thus the polynomial space of potential degree $m$ contains exactly
the first $m$ Takagi vectors in their required order. We obtain
\[
S_{E,m}f=\sum_{k=1}^mq^k\ip{e_k}{f}e_k,
\qquad
\norm{S_E-S_{E,m}}=q^{m+1}.
\]
More generally, for every $p>0$,
\[
\norm{S_E-S_{E,m}}_{\Schat p}^p
=\sum_{k>m}q^{kp}
=\frac{q^{(m+1)p}}{1-q^p}.
\]
Thus
\[
\boxed{\quad
\norm{S_E-S_{E,m}}_{\Schat p}
=\frac{q^{m+1}}{(1-q^p)^{1/p}}.
\quad}
\]
Recall the ellipse at the beginning of Part~\ref{part:spectral}.
The span of the two constant fields failed to maximize the signed
trace. Yet these same two fields are an optimal choice for a
rank-two approximation of the real operator. Indeed the two
largest singular values of $B_E$ are both $q$, coming from the
eigenvalues $q$ and $-q$. Each further degree adds a complete
pair. On the scalar side the formula above gives a particularly
simple rule for refining the approximation. Raising $m$ by one
multiplies the error by $q$, independently of $p$.

\section{Faber--Grunsky coordinates and the polynomial inner product}\label{a:sec:faber}
\sectionmark{Faber--Grunsky coordinates}
\topicmark{faber-polynomials}

Let $\Om$ be a bounded simply connected smooth planar domain and normalize the exterior conformal map by
\[
\Psi(w)=w+a_0+\frac{a_1}{w}+\frac{a_2}{w^2}+\cdots,
\qquad |w|>\gamma.
\]
The monic Faber polynomials satisfy
\[
F_m(\Psi(w))=w^m+\sum_{k\ge1}c_{mk}w^{-k},
\]
and the normalized Grunsky matrix is
\[
C_{km}=\sqrt{\frac{k}{m}}\,\frac{c_{mk}}{\gamma^{m+k}}.
\]
The reciprocity $kc_{mk}=mc_{km}$ gives $C^T=C$.

Set
\[
f_{m-1}=\frac{F_m'}{\sqrt{\pi m}\,\gamma^m},
\qquad
Fa=\sum_{m\ge1}a_mf_{m-1}.
\]
The Cauchy calculation for the Schiffer operator, with the present convention, yields \cite{a:BeckermannStylianopoulos,a:JungLim2021,h:Schiffer1981}
\[
S_\Om(Fa)=F(\overline C\,\overline a).
\]
\topicmark{gram-matrix-faber-grunsky-coordinates}The exact Gram identity is
\[
M:=F^*F=I-C^*C.
\]
For a quasidisk, $\norm C<1$, so $F$ is boundedly invertible onto $A^2(\Om)$. Writing $C_0a=\overline a$, the antilinear coefficient operator is
$A_0=\overline C\,C_0$.  The conjugation of $C$ is fixed by our
positive Schiffer kernel convention.  For example, a rotated ellipse
$\Psi(w)=w+\alpha/w$ gives $S_\Om1=\overline\alpha/\gamma^2$.
Since $C^T=C$, one has
$M=I-\overline C C$ and
$M\overline C=\overline C\,\overline M$.  The same intertwining
identity holds for continuous functions of the positive operators $M$
and $\overline M$.  Therefore the polar unitary
\[
U=FM^{-1/2}
\]
satisfies
\[
U^*S_\Om U=\overline C\,C_0.
\]
Thus the scalar Schiffer singular values are exactly the Grunsky singular values.

We turn now to the finite-dimensional problem. One might try to keep
the first $m$ rows and columns of $C$. To see why this need not give
the orthogonal polynomial compression, let $\iota_m:\C^m\to\ell^2$
be the coordinate embedding and put $F_m=F\iota_m$. Denote by $\Pi_m$
the Bergman projection onto polynomials of degree at most $m-1$.
The Gram matrix of the columns of $F_m$ is
\[
D_m=F_m^*F_m
=I_m-(C\iota_m)^*(C\iota_m).
\]
In particular, the $j$th diagonal entry is
$1-\sum_{k\ge1}|C_{kj}|^2$ for $1\le j\le m$. Even to compute the
norm of the first basis function we may therefore need entries in
rows beyond $m$. If
\[
F_m^*S_\Om F_ma=Q_m\overline a,
\]
then
\[
Q_m=\iota_m^*M\overline C\,\iota_m,
\qquad Q_m^T=Q_m.
\]
With $D_m=L_mL_m^*$, the orthonormal finite Takagi matrix is
\[
A_m=L_m^{-1}Q_mL_m^{-T},
\qquad A_m^T=A_m.
\]
Equivalently,
\[
Q_m\overline v=sD_mv,
\qquad v^*D_mv=1.
\]
Indeed, the columns of $F_mL_m^{-*}$ are orthonormal. The transpose
in the right factor of $A_m$ comes from conjugating the input
coefficients of an antilinear map. The two descriptions therefore
give the same compression in orthonormal and original coordinates,
respectively. In the diagonal case of an ellipse this normalization
recovers the first $m$ diagonal entries of $C$.

Let $J_m=\iota_m\iota_m^*$ be the coordinate projection on the first $m$ entries of $\ell^2$. The intertwining identity transfers coefficient tails to polynomial approximation errors in the energy norm. Since $(I-\Pi_m)F\iota_m=0$,
\[
\norm{(I-\Pi_m)S_\Om}
\le\norm F\norm{F^{-1}}\norm{(I-J_m)C},
\]
and by symmetry
\[
\norm{S_\Om-\Pi_mS_\Om\Pi_m}
\le2\norm F\norm{F^{-1}}\norm{(I-J_m)C}.
\]
The same comparison can be made in Schatten norms whenever the corresponding Grunsky tail belongs to the ideal under consideration.

\section[A strictly convex domain other than an ellipse]{A strictly convex domain other than an ellipse: exact finite sections and controlled tails}\label{a:sec:nonellipse}
\topicmark{examples-strictly-convex-domain-other-than-an-ellipse}

The ellipse gives no indication of what we may gain by taking
$m$ larger than the desired scalar rank $r$. To see this effect
let us add just one Laurent term to its exterior map. We shall
keep strict convexity and estimate the contribution of the
coefficients left out of the computation.

Let $\Om_0$ be the bounded region enclosed by the image of $|w|=1$ under
\[
\Psi(w)=w+\frac{a}{w}+\frac{b}{w^2},
\qquad
a=\frac15,
\qquad b=\frac1{25}.
\]
For distinct $w_1,w_2$ with $|w_1|,|w_2|\ge1$,
\[
\frac{\Psi(w_1)-\Psi(w_2)}{w_1-w_2}
=1-\frac{a}{w_1w_2}-b\frac{w_1+w_2}{w_1^2w_2^2}.
\]
The modulus of the correction to $1$ is at most $a+2b=7/25<1$, so the map is injective on the closed exterior disk. Moreover
\[
|\Psi'(w)|\ge\frac{18}{25},
\qquad
|w\Psi''(w)|\le\frac{16}{25}
\]
on $|w|=1$, and therefore
\[
\operatorname{Re}\left(1+\frac{w\Psi''(w)}{\Psi'(w)}\right)
\ge\frac19>0.
\]
The boundary is analytic and strictly convex. Since a normalized exterior ellipse map has no $w^{-2}$ term, $\Om_0$ is not an ellipse.

Using $u=w^{-1}$ and $v=\zeta^{-1}$, the Grunsky generating function is
\[
-\log\bigl(1-auv-buv(u+v)\bigr)
=\sum_{j,k\ge1}b_{jk}u^jv^k.
\]
The exact finite formula is
\[
b_{jk}
=\sum_{r=\lceil(j+k)/3\rceil}^{\min(j,k)}
\frac{(r-1)!\,a^{3r-j-k}b^{j+k-2r}}
{(3r-j-k)!(j-r)!(k-r)!},
\]
and at capacity one
\[
C_{jk}=\sqrt{jk}\,b_{jk}.
\]
The support condition is
\[
C_{jk}=0\quad\text{if }j>2k\text{ or }k>2j.
\]
Thus the first $m$ polynomial Gram and interaction matrices are determined by a finite Grunsky corner. If
\[
X_m=C_{1:2m,1:m},
\]
then
\[
D_m=I-X_m^TX_m,
\qquad
Q_m=C_m-X_m^TC_{2m}X_m.
\]
These are exact, not truncated, formulas for the required polynomial-energy section.

Let us check the effect of the Gram matrix in the simplest possible
case, $m=1$. The trial space consists only of constants. Since
\[
S_{\Om_0}1=\frac15+\frac{2}{25}z,
\]
the constant-field space is not invariant. Direct calculation gives
\[
D_1=\frac{598}{625},
\qquad
Q_1=\frac{2978}{15625},
\qquad
M_1=\frac{1489}{7475}=0.1991973244\ldots,
\]
whereas $C_{11}=1/5$.

For an analytic tail bound choose $R=8/5$. On $|u|,|v|\le R$,
\[
|auv+buv(u+v)|\le\frac{2624}{3125}<1.
\]
Cauchy's estimate yields
\[
|b_{jk}|\le2R^{-j-k},
\qquad
|C_{jk}|^2\le4jk\,t^{j+k},
\qquad t=\frac{25}{64}.
\]
Hence the complete row tail satisfies
\[
\sum_{j>L}\sum_{k\ge1}|C_{jk}|^2
\le T_L
:=\frac{4t^{L+2}((L+1)-Lt)}{(1-t)^4}.
\]
In particular $C$ is Hilbert--Schmidt. The first twelve rows and the analytic tail give the uniform estimate $\norm C<1/4$, so
\[
\norm F\norm{F^{-1}}<\frac4{\sqrt{15}}.
\]
Therefore
\[
\norm{S_{\Om_0}-\Pi_LS_{\Om_0}\Pi_L}
\le\overline\eps_L:=\frac8{\sqrt{15}}\sqrt{T_L}.
\]
The same explicit coefficient tail can be converted into every planar Schatten norm, since the planar operator is smoothing and the Grunsky tail is rapidly summable.

For a retained rank $r$ from a smaller trial dimension $m$, embed the exact polynomial modes into a larger exact section of dimension $L\ge m$. If $D_L=L_LL_L^T$, $M_L=L_L^{-1}Q_LL_L^{-T}$, and $Z$ contains the embedded retained orthonormal columns, then
\[
e_{L;m,r}=\norm{M_L-Z\diag(\beta_1,\dots,\beta_r)Z^T}
\]
differs from the error for the full operator by at most
$\overline\eps_L$, by the triangle inequality. We can use the
same tolerance when comparing the optimal errors of rank $r$
for the section and the full operator. Indeed, for each fixed
approximant the two errors differ by at most this amount, and
we may then take the infimum on both sides.

\newpage
\noindent\emph{Reading the numerical results.}
We can now make two comparisons.
In one we vary the trial dimension and keep the rank fixed.
In the other we retain additional modes of a fixed section.

In the first three rows of the following table we keep $r=2$ and
increase $m$. The last column is the best error at the prescribed
rank for the larger section, so it is unchanged in these three rows.
We use $L=64$ throughout. The bound on the error due to the omitted
tail is $\overline\eps_{64}<2.374\times10^{-12}$.
\[
\begin{array}{c|c|c|c}
\text{trial dimension }m&\text{retained rank }r&e_{64;m,r}&s_{r+1}(M_{64})\\ \hline
2&2&0.028541207151&0.005594729957\\
4&2&0.005634378403&0.005594729957\\
8&2&0.005594729957&0.005594729957\\
8&4&0.000799412178&0.000799412167
\end{array}
\]
At rank two the excess over the last column falls from about
$2.29\times10^{-2}$ to $3.96\times10^{-5}$ when we enlarge the
trial space from dimension two to dimension four. At dimension
eight the two entries agree to the precision displayed. The
output still uses just two vectors. The gain comes from having
more freedom in choosing them.

The last row illustrates a different point. The rank-four
truncation from dimension eight contains a negative signed mode,
\[
\beta_4=-0.003297127474416239,
\]
which becomes a positive Takagi value only after multiplying its mode by $i$. The sign must be retained when reconstructing the original linear operator.

% ============================================================================
% Part 6. Boundary Asymptotics and Geometric Reconstruction
% ============================================================================
\memoirpart{Boundary Asymptotics and Geometric Reconstruction}{%
A polynomial field on a bounded domain stays bounded as we approach
the boundary. The same is true of the sum of the squares of any
finite number of such fields. Nevertheless it is by examining
precisely these sums that we propose to locate the boundary.

Let $e_1,e_2,\ldots$ be an orthonormal basis of harmonic gradients
obtained by orthogonalizing polynomial fields in order of degree.
For an interior point $x$ write
\[
                k_N(x)=\sum_{j=1}^N |e_j(x)|^2 .
\]
Each summand has integral one. At a fixed interior point, on the
other hand, the series converges, uniformly on compact subsets.
Where, then, is the mass of $k_N/N$? As $N$ increases it must leave
every compact subset of the interior.

To find the distance to the boundary we first sum the entire series
and then let $x$ approach the boundary. To find the distribution
of the mass we must understand the two limits together. We can do
this for a basis ordered by the Steklov eigenvalue. On a ball its
ordering by complete eigenspaces agrees with the ordering by degree.
For a general domain the passage from one ordering to the other is
itself a problem. We shall indicate precisely where it enters.
}\label{part:boundary}\label{a:part:boundary}

% ============================================================================
% Chapter 15
% ============================================================================
\chapter{Boundary Asymptotics of Reproducing Kernels and Geometric Reconstruction}
\chaptermark{Boundary Asymptotics and Reconstruction}
\label{ch:boundary}
\topicmark{boundary-reconstruction}

Suppose that we know the matrix $\Kop_\Om(x,x)$ of
Chapter~\ref{ch:kernels} at an interior point $x$ close to the boundary.
Can we tell how far $x$ is from the boundary? Can we also determine
the normal at the nearest boundary point? To answer the first question
we shall use the trace of the matrix. For the second we shall compare
its action in the normal and tangential directions. In doing so we
follow the kernel method of Bergman and Schiffer
\cite{h:BergmanSchiffer1951,a:BergmanSchiffer1953}.
Throughout this chapter $\Om\subset\mathbb R^d$ is bounded and
connected, $d\ge3$, and $\Ga=\partial\Om$ is connected and $C^\infty$, except
where a weaker hypothesis is stated explicitly.  Set
\[
\kappa_\Om(x)=\operatorname{tr}\Kop_\Om(x,x),\qquad
\omega_{d-1}=|S^{d-1}|,\qquad n=d-1.
\]
Convergence of polynomial sections to the full kernel rests on the
polynomial density \eqref{a:eq:PD}, which holds on every domain satisfying
the standing assumptions by Theorem~\ref{a:thm:density}.  Neither this
convergence nor the boundary asymptotics of the full kernel require
convexity.

The full matrix diagonal yields a normalized boundary distance and the
unoriented normal direction.  Polynomial kernels give boundary concentration and, on
convex domains, a characterization by bounded evaluations.  Positive
level surfaces then recover the boundary qualitatively.  A precise
comparison of polynomial degree with distance to the boundary is
developed on the ball in Chapter~\ref{ch:steklov}; on general domains
it remains an additional approximation problem.

\section[Boundary singularities of the field kernel]{Boundary singularities of the reproducing kernel of harmonic gradients}\label{a:sec:boundary-kernel}
\topicmark{dirichlet-to-neumann-operator}

\subsection{Poisson extension and the Dirichlet-to-Neumann map}

Let $\mathcal P$ denote harmonic extension from $\Ga$ and let
\[
\Lambda f=\partial_\nu(\mathcal P f)|_\Ga
\]
be the Dirichlet-to-Neumann operator. Here $\nu$ is the outward unit normal. The kernel of $\Lambda$ consists of constants. Let $\Pi_{\mathrm c}$ be the $L^2(\Ga,d\sigma)$ projection onto constants, and let $\Lambda^\dagger$ be the inverse of $\Lambda$ on $L^2_0(\Ga)$, extended by zero on constants. The operator
\[
T=\Lambda+\Pi_{\mathrm c}
\]
is positive elliptic of order one, with principal symbol $\abs\xi_{g_\Ga}$, and
\[
T^{-1}=\Lambda^\dagger+\Pi_{\mathrm c}.
\]
The pseudodifferential description of $\Lambda$, including its relation to the boundary Laplacian, is recalled in \cite[Section~1.2]{a:GKLP}.

Normalize a harmonic potential by $\int_\Ga u\,d\sigma=0$. Its Dirichlet norm is a genuine Hilbert norm, and Green's identity gives
\[
\int_\Om\nabla\mathcal P f\cdot\overline{\nabla\mathcal P g}\,dx
=\ip{\Lambda f}{g}_{L^2(\Ga)}.
\]
Thus
\[
\mathcal U=\nabla\mathcal P\Lambda^{-1/2}:
L^2_0(\Ga)\longrightarrow\cG
\]
is unitary. The inverse square root here acts only on the positive spectral subspace.

\begin{proposition}[Boundary representation of the field kernel]\label{a:prop:boundary-factorization}
\topicmark{reproducing-kernel-poisson-factorization}
Let $H_D(x,y)$ be the reproducing kernel for boundary-mean-zero harmonic potentials with the Dirichlet norm. Then $H_D$ is the integral kernel of
\[
\mathcal P\Lambda^\dagger\mathcal P^*,
\]
and
\begin{equation}\label{a:eq:field-mixed-gradient}
\boxed{\quad
\Kop_\Om(x,y)=\nabla_x\nabla_y^* H_D(x,y).
\quad}
\end{equation}
Equivalently, the ambient volume projection onto $\cG$ is
\begin{equation}\label{a:eq:gradient-projection-factor}
\Pi_{\cG}
=(\nabla\mathcal P)\Lambda^\dagger(\nabla\mathcal P)^*
=(\nabla\mathcal P)T^{-1}(\nabla\mathcal P)^*.
\end{equation}
These identities are interpreted first on smooth data and then by the bounded projection $\mathcal U\mathcal U^*$.
\end{proposition}

\begin{proof}
Let $f$ be the boundary value of a harmonic potential normalized to
have boundary mean zero. Its squared Dirichlet norm is
$\langle\Lambda f,f\rangle$. The functional giving its value at $y$
is obtained by pairing $f$ with the Poisson kernel at $y$. To represent
this functional in the Dirichlet inner product we must apply the
inverse of $\Lambda$ on the mean-zero subspace. The constant part of
the Poisson kernel pairs to zero with $f$. Harmonic extension of the
representer gives precisely the kernel of
$\mathcal P\Lambda^\dagger\mathcal P^*$.

Differentiation in $y$ now represents the evaluation of a derivative
of the potential. Taking the gradient in $x$ gives the representing
field, which proves \eqref{a:eq:field-mixed-gradient}. Equivalently,
the orthogonal projection onto $\cG$ is $\mathcal U\mathcal U^*$.
Substitution of the expression for $\mathcal U$ gives the first
factorization in \eqref{a:eq:gradient-projection-factor}. To obtain
the second, observe that $T^{-1}-\Lambda^\dagger=\Pi_{\mathrm c}$.
The added scalar kernel is the constant $1/|\Ga|$, whose mixed
gradient vanishes.
\end{proof}

This factorization puts the field kernel into the harmonic Sobolev kernel calculus. In the notation of Engli\v{s} \cite[Section~7.3]{a:Englis}, $\mathcal P T^{-1}\mathcal P^*$ is a singular Green operator of order $-2$. The matrix kernel is obtained by its mixed gradient. The calculation below extracts the leading tensor explicitly.

\subsection{The half-space calculation}

For $\mathbb R^d_+=\{x_d>0\}$ set $\widetilde y=(y',-y_d)$ and
\[
g_d(z)=\frac{\abs z^{2-d}}{(d-2)\omega_{d-1}}.
\]
The homogeneous harmonic-potential reproducing kernel for the Dirichlet energy is
\begin{equation}\label{a:eq:halfspace-potential}
H_D^+(x,y)=2g_d(x-\widetilde y)
=\frac1{(2\pi)^n}\int_{\mathbb R^n}
e^{i(x'-y')\cdot\xi}\frac{e^{-(x_d+y_d)\abs\xi}}{\abs\xi}\,d\xi.
\end{equation}
For $d\ge3$ the scalar integral is locally integrable at $\xi=0$.
We differentiate once in each variable and then put $x=y=(x',t)$.
A pair of normal derivatives supplies the factor $|\xi|^2$, while
a pair of tangential derivatives supplies $\xi_i\xi_j$. The mixed
terms integrate to zero by oddness. On averaging over directions each
$\xi_i^2$ contributes $|\xi|^2/(d-1)$. This explains the different
normal and tangential coefficients in the formula
\begin{equation}\label{a:eq:halfspace-field}
\Kop_+(x,x)
=\frac{2^{1-d}}{\omega_{d-1}}t^{-d}
\bigl(P_T+(d-1)P_N\bigr),
\end{equation}
where $P_N=e_d\otimes e_d$ and $P_T=I-P_N$.

For completeness, the same coefficient follows from the principal Fourier amplitude
\[
\frac1{(2\pi)^n}\int_{\mathbb R^n}
e^{-2t\abs\xi}\frac{v(\xi)v(\xi)^*}{\abs\xi}\,d\xi,
\qquad v(\xi)=(i\xi,-\abs\xi).
\]
The tangential angular average is $\abs\xi^2 I_n/n$, while the normal entry is $\abs\xi^2$. Thus the normal coefficient is $n$ times each tangential coefficient; the total tangential and normal traces are equal.

\subsection{Boundary distance and the unoriented normal direction}

In a fixed tubular neighborhood write
\[
x=\zeta-t\nu(\zeta),\qquad
t=\dist(x,\Ga)>0,\qquad \zeta\in\Ga,
\]
and put
\[
P_N(\zeta)=\nu(\zeta)\otimes\nu(\zeta),\quad
P_T(\zeta)=I-P_N(\zeta),\quad
A(\zeta)=P_T(\zeta)+(d-1)P_N(\zeta).
\]

\begin{theorem}[Leading boundary tensor]\label{a:thm:boundary-tensor}
\topicmark{boundary-singularity-leading-tensor}
Uniformly in $\zeta\in\Ga$ as $t\downarrow0$,
\begin{equation}\label{a:eq:boundary-tensor}
\boxed{\quad
\Kop_\Om(\zeta-t\nu,\zeta-t\nu)
=\alpha_d t^{-d}A(\zeta)+O(t^{1-d}),
\qquad \alpha_d=\frac{2^{1-d}}{\omega_{d-1}}.
\quad}
\end{equation}
The remainder is a matrix estimate. In local boundary coordinates its derivatives satisfy
\[
\partial_\zeta^\alpha\partial_t^j
\left[\Kop_\Om(\zeta-t\nu,\zeta-t\nu)-\alpha_dt^{-d}A(\zeta)\right]
=O(t^{1-d-j})
\]
for each fixed $\alpha$ and $j$.
\end{theorem}

\begin{proof}
Apply the boundary calculus to \eqref{a:eq:gradient-projection-factor}. In boundary normal coordinates, the leading Poisson symbol is $e^{-t\abs\xi}$ and the leading symbol of $T^{-1}$ is $\abs\xi^{-1}$. Freezing the metric and coefficients at $\zeta$ therefore gives exactly \eqref{a:eq:halfspace-field}, transported to the tangential and normal spaces at $\zeta$.

The next homogeneous terms have one less degree in tangential frequency. Their diagonal integrals after two gradient factors are $O(t^{1-d})$; each normal derivative introduces one additional frequency factor. Tangential derivatives preserve this order. The localized smooth remainder is harmless. The singular Green kernel expansions, with their differentiated homogeneous and possible logarithmic terms, justify these estimates uniformly; see \cite[Theorem~10, Corollary~12, and Section~7.3]{a:Englis}. Compactness of $\Ga$ completes the passage from local charts. Thus the displayed field tensor is a deduction from that calculus and the explicit half-space computation.
\end{proof}

How much can we recover without knowing the nearest boundary
point $\zeta$? In dimension three, for example, the leading
matrix has eigenvalues in the ratio $1:1:2$. Its trace measures
the common scale. After division by the trace, the eigenspace
corresponding to the largest eigenvalue gives the normal line to
leading order. An eigenvector on this line can of course be taken
with either sign. In dimension two the two eigenvalues would be
equal, so this way of finding the normal would fail.

We first remove the scale in arbitrary dimension $d\ge3$. Taking
the trace in \eqref{a:eq:boundary-tensor} suggests the definitions
\begin{equation}\label{a:eq:distance-kernel-constant}
c_d=2(d-1)\alpha_d=\frac{2^{2-d}(d-1)}{\omega_{d-1}},\qquad
\rho_\Om(x)=\left(\frac{c_d}{\kappa_\Om(x)}\right)^{1/d}.
\end{equation}
Constant vector fields belong to $\cG$, so $\kappa_\Om\ge d/\abs\Om$ and this inverse power is well-defined.

\begin{corollary}[Kernel defining function and normal recovery]\label{a:cor:distance-normal}
\topicmark{unoriented-normal-direction-recovery-from-kernel}
Uniformly in the collar,
\begin{align}
\kappa_\Om(\zeta-t\nu)&=c_dt^{-d}(1+O(t)),\label{a:eq:trace-boundary}\\
\rho_\Om(\zeta-t\nu)&=t+O(t^2),\label{a:eq:rho-boundary}\\
\nabla\rho_\Om(\zeta-t\nu)&=-\nu(\zeta)+O(t).\label{a:eq:rho-gradient}
\end{align}
In particular $\rho_\Om$, extended by zero to $\Ga$, is $C^1$ up to the boundary and is a positive interior defining function there. Moreover
\begin{equation}\label{a:eq:normal-tensor-recovery}
\boxed{\quad
\frac{2(d-1)\Kop_\Om(x,x)/\kappa_\Om(x)-I}{d-2}
=P_N(\zeta)+O(t).
\quad}
\end{equation}
\end{corollary}

\begin{proof}
There are $d-1$ tangential directions, each with coefficient one,
and one normal direction with coefficient $d-1$. Hence
$\tr A=2(d-1)$ and the trace of the tensor expansion gives
\eqref{a:eq:trace-boundary}. Taking the inverse $d$th root gives
$\rho_\Om=t(1+O(t))$, which is \eqref{a:eq:rho-boundary}. By the differentiated estimates on the remainder,
$\partial_\zeta\rho_\Om=O(t^2)$ and $\partial_t\rho_\Om=1+O(t)$.
Since $t$ increases in the inward direction, the gradient has the
minus sign in \eqref{a:eq:rho-gradient}.

To recover the normal line we divide the matrix by its trace. The
common scalar factor cancels, leaving $A/(2(d-1))+O(t)$. Substituting
$P_T=I-P_N$ gives $A=I+(d-2)P_N$. Solving for $P_N$ proves
\eqref{a:eq:normal-tensor-recovery}. Here the assumption $d\ge3$
is essential since in two dimensions the two coefficients coincide.
\end{proof}

The matrix diagonal determines the unoriented normal direction. The outward orientation is given by $-\nabla\rho_\Om/\abs{\nabla\rho_\Om}$. Later logarithmic terms in the full kernel expansion can limit the boundary regularity of $\rho_\Om$; the assertion above is $C^1$, without an automatic $C^\infty$ extension. In dimension two the leading tensor is isotropic and the denominator $d-2$ in \eqref{a:eq:normal-tensor-recovery} vanishes. This geometric distinction is consistent with the planar theory in Chapter~\ref{ch:planar}.

\section{Polynomial kernels, moments, and qualitative reconstruction}\label{a:sec:polynomial-geometry}
\sectionmark{Polynomial kernels and reconstruction}

\subsection{Diagonal kernels and Christoffel quantities}

For the energy Gram matrix $D_m$ and gradient evaluation matrix $G_m(x)$ of Section~\ref{a:sec:rkhs} of Chapter~\ref{ch:kernels}, the formula
\begin{equation}\label{a:eq:cd-geometry}
\Kop_m(x,y)=G_m(x)D_m^{-1}G_m(y)^*,\qquad
\kappa_m(x)=\operatorname{tr}\Kop_m(x,x)
\end{equation}
makes sense for all $x,y\in\mathbb R^d$. The scalar $\kappa_m$ is the diagonal trace of the reproducing kernel. The usual Christoffel convention uses its reciprocal; in a vector-valued space the precise variational statement is directional. For $a\in\mathbb C^d\setminus\{0\}$,
\begin{equation}\label{a:eq:directional-Christoffel}
\lambda_m(x;a):=
\inf\left\{\norm F_{\cG}^2:F\in\FF_m,\ a^*F(x)=1\right\}
=\frac1{a^*\Kop_m(x,x)a}.
\end{equation}
This follows by Cauchy--Schwarz with the evaluation representer, with equality for its normalized scalar multiple. Constants in $\FF_1$ make every denominator positive. The reciprocal $\kappa_m^{-1}$ combines directions and need not coincide with the Christoffel quantity for a single scalar evaluation.

In real coordinates the entries of $D_m$ involve volume moments through degree $2m-2$. Thus the entire polynomial kernel, and the geometric constructions below, are determined by these finitely many moments once a harmonic polynomial basis is chosen. This connects the construction with the moment-based support inference developed in \cite{a:LasserrePauwels,a:LasserrePauwelsPutinarBook,a:PauwelsPutinarLasserre}. The harmonic-gradient trial space and its energy norm require the separate arguments given here.

\begin{proposition}[Smooth interior convergence]\label{a:prop:cd-smooth}
By polynomial density in $\cG$ (Theorem~\ref{a:thm:density}),
\[
\Kop_m\longrightarrow\Kop_\Om
\quad\hbox{in }C^\infty_{\mathrm{loc}}(\Om\times\Om).
\]
For every interior $x$,
\[
0\le\Kop_m(x,x)\le\Kop_{m+1}(x,x)\le\Kop_\Om(x,x),
\qquad \kappa_m(x)\uparrow\kappa_\Om(x).
\]
\end{proposition}

\begin{proof}
All derivative evaluations are bounded by interior estimates for harmonic fields. On a compact set, their representers depend continuously on the evaluation point in $\cG$. Strong convergence $P_m\to I$ is uniform on each of these compact families, so the proof of Proposition~\ref{a:prop:Kmconv} applies after arbitrary fixed derivatives in both variables. Positivity and monotonicity follow from the nested orthogonal projections. The upper bound by the full kernel holds even without polynomial density.
\end{proof}

\subsection{Boundary concentration without a local degree law}

\begin{theorem}[Normalized polynomial kernel mass]\label{a:thm:polynomial-concentration}
\topicmark{boundary-measure-polynomial-concentration}
For the polynomial spaces on any bounded smooth domain,
\begin{equation}\label{a:eq:kernel-mass}
\int_\Om\kappa_m(x)\,dx=d_m.
\end{equation}
Every weak limit on $\overline\Om$ of the probability measures
\[
d\mu_m(x)=\frac{\kappa_m(x)}{d_m}\,dx
\]
is supported on $\Ga$. The same assertion holds for the positive matrix-valued measures $\Kop_m(x,x)\,dx/d_m$, whose total trace is one.
\end{theorem}

\begin{proof}
If $f_1,\ldots,f_{d_m}$ is an energy-orthonormal basis of $\FF_m$,
then $\kappa_m(x)=\sum_j|f_j(x)|^2$. Each term has integral one,
which gives \eqref{a:eq:kernel-mass}. On any fixed compact set
$K\Subset\Om$ we can estimate this increasing sum by the full
reproducing kernel, independently of $m$. Consequently
\[
0\le\mu_m(K)\le\frac1{d_m}\int_K\kappa_\Om(x)\,dx\longrightarrow0,
\]
since $d_m\to\infty$. Weak compactness on $\overline\Om$ and testing against functions supported in the interior prove the support assertion. A positive matrix measure is controlled by its trace measure, giving the matrix statement.
\end{proof}

For example, choose a small open patch on $\Ga$ and a collar of
fixed width over that patch. The proof tells us that the mass of
a collar around the \emph{entire} boundary tends to one. It gives
no value for the fraction over our patch, even when the patch has
a smooth edge. We shall calculate that fraction for the Steklov
filtration and for polynomial fields on a ball in
Sections~\ref{a:sec:steklov-kernels} and~\ref{a:sec:ball-kernels}
of Chapter~\ref{ch:steklov}.

\subsection{A polynomial characterization of a convex domain}

So far we have followed points of $\Om$ as they approach $\Ga$.
Suppose instead that the only data given to us are the integrals
of products of polynomial fields over $\Om$. From their Gram
matrices we can form the polynomials $\kappa_m$ and evaluate them
at any chosen point of $\mathbb R^d$, without having to decide
first whether that point belongs to $\Om$. For a convex domain
this observation gives a membership test.

\begin{theorem}[Bounded-evaluation locus]\label{a:thm:bounded-evaluation-locus}
\topicmark{convex-domain-bounded-evaluation-characterization}
Let $\Om\subset\mathbb R^d$, $d\ge2$, be a nonempty bounded convex open set. Form $\kappa_m$ using its volume-energy Gram matrices. Then
\begin{equation}\label{a:eq:domain-locus}
\boxed{\quad
\Om=\left\{x\in\mathbb R^d:\sup_{m\ge1}\kappa_m(x)<\infty\right\}.
\quad}
\end{equation}
Moreover $\kappa_m\to+\infty$ uniformly on every compact subset of $\mathbb R^d\setminus\Om$.
\end{theorem}

\begin{proof}
Interior mean-value estimates bound the polynomial evaluation maps uniformly in $m$ at every $x\in\Om$.

Fix $x\notin\Om$. By convexity we can choose a supporting or separating
hyperplane with unit normal $a$ such that $a\cdot(y-x)<0$ for every
$y\in\Om$. We want an exponential which decreases in this direction
and is at the same time harmonic. For this purpose choose a real unit
vector $b\perp a$ and put $v=a+ib$. The bilinear product satisfies
$v\cdot v=|a|^2-|b|^2+2i\,a\cdot b=0$. Thus the entire function
\[
u_t(y)=\exp\bigl(t v\cdot(y-x)\bigr),\qquad t>0,
\]
is harmonic. Its gradient has evaluation-to-energy ratio
\begin{equation}\label{a:eq:harmonic-exponential-test}
\frac{\abs{\nabla u_t(x)}^2}{\int_\Om\abs{\nabla u_t(y)}^2\,dy}
=\left(\int_\Om e^{2t a\cdot(y-x)}\,dy\right)^{-1}
\longrightarrow+\infty.
\end{equation}
Indeed, the integrand in the denominator is bounded by one and tends
to zero at every $y\in\Om$. This proves the limit by dominated
convergence, even when $x\in\partial\Om$.

To pass to polynomials, first fix $t$ so large that the quotient exceeds
a prescribed bound. Since $v\cdot v=0$, each power of $v\cdot(y-x)$
is harmonic. The Taylor polynomials of $u_t$ are therefore harmonic,
and their gradients converge uniformly on $\overline\Om\cup\{x\}$.
For sufficiently large degree the same strict bound holds for the
polynomial quotient. The supremum of this quotient on $\FF_m$ is the
largest eigenvalue of $\Kop_m(x,x)$, which is at most $\kappa_m(x)$.
Since the prescribed bound was arbitrary, this proves divergence.

For a compact exterior set $Z_0$ and a threshold $T$, the increasing open sets $\{x:\kappa_m(x)>T\}$ cover $Z_0$. Compactness gives one index after which the whole set is covered. This proves uniform divergence.
\end{proof}

\smallskip
\noindent\emph{Two uses of the harmonic exponential.}
\topicmark{moment-problem-fourier-and-laplace-transforms}
Let us return to the experiment of Chapter~\ref{ch:kernels}.
What happens if we keep the applied potential of the preceding
proof and change only the test potential? Omit the translation
by $x$ for the moment and put
\[
            u_\pm(y)=e^{\pm t(a+ib)\cdot y},\qquad t>0 ,
\]
where $a,b$ are orthogonal unit vectors. Both potentials are
harmonic since $(a+ib)\cdot(a+ib)=0$. On taking the two scalar
products we find
\[
 \begin{aligned}
  -\frac{\mathfrak e_\Om(u_+,u_-)}{2t^2}
       &=\int_\Om e^{2it b\cdot y}\,dy,\\
   \frac{\mathfrak e_\Om(u_+,u_+)}{2t^2}
       &=\int_\Om e^{2t a\cdot y}\,dy .
 \end{aligned}
\]
In the first pairing the real exponentials cancel and we obtain
a value of the Fourier transform of $\chi_\Om$, as in
\cite[\S5.3]{a:MMPextremal}. In the second the oscillations
cancel and we obtain its Laplace transform. Multiplying the latter integral by $e^{-2t a\cdot x}$
gives the denominator in \eqref{a:eq:harmonic-exponential-test}.

For fixed $t$ the Taylor polynomials of $u_\pm$ are harmonic.
Consequently the same sequence of energy Gram matrices gives
both transforms by passage to the limit. Conversely, the
coefficient of $(2t)^k/k!$ in the Laplace integral is
$\int_\Om(a\cdot y)^k\,dy$. As $a$ runs over the unit sphere,
polarization gives all volume moments of order $k$.

\begin{corollary}[Recovery by polynomial sublevel sets]\label{a:cor:sublevel-reconstruction}
\topicmark{boundary-reconstruction-polynomial-sublevel-sets}
Assume additionally that $\Ga$ is smooth. Fix a closed ball $Z$ with $\overline\Om\subset\operatorname{int}Z$, and put
\[
\Om_{-\eps}=\{x\in\Om:\dist(x,\Ga)\ge\eps\}.
\]
For every sufficiently small $\eps>0$ one can choose $T_\eps<\infty$ and $m_\eps$ so that, for all $m\ge m_\eps$,
\begin{equation}\label{a:eq:sublevel-sandwich}
\Om_{-\eps}\subset
D_{m,T_\eps}:=\{x\in Z:\kappa_m(x)\le T_\eps\}
\subset\Om,
\end{equation}
and
\[
d_H(\partial D_{m,T_\eps},\Ga)\le\eps.
\]
Here $d_H$ denotes Hausdorff distance. Thresholds may be chosen regular for each selected finite degree, producing smooth algebraic level hypersurfaces.
\end{corollary}

\begin{proof}
Choose $T_\eps>\sup_{\Om_{-\eps}}\kappa_\Om$. The upper kernel bound puts the inner core strictly inside the sublevel set. Theorem~\ref{a:thm:bounded-evaluation-locus}, applied to the compact set $Z\setminus\Om$, excludes all exterior and boundary points once $m$ is large. Thus every boundary point of $D_{m,T_\eps}$ lies in the collar $0<\dist(x,\Ga)<\eps$. Conversely, for each $\zeta\in\Ga$ the inward normal segment from $\zeta$ to $\zeta-\eps\nu(\zeta)$ crosses $\partial D_{m,T_\eps}$. This proves the Hausdorff estimate. For regular thresholds choose a short open interval above the inner-core bound, make the exterior bound exceed the entire interval, and apply Sard's theorem to the polynomial $\kappa_m$.
\end{proof}

The containing region $Z$ is part of this reconstruction rule. It avoids interpreting unrelated behavior of polynomial level sets at infinity. The theorem is qualitative: it supplies a degree after a tolerance and threshold are chosen, without a universal degree-versus-error estimate.

\section{Inverse powers and iterated limits}\label{a:sec:inverse-power-reconstruction}
\topicmark{boundary-distance-inverse-kernel-power}

The boundary singularity \eqref{a:eq:trace-boundary} singles out the exponent $-1/d$. Define
\begin{equation}\label{a:eq:rho-polynomial}
\boxed{\quad
\rho_m(x)=\left(\frac{c_d}{\kappa_m(x)}\right)^{1/d}.
\quad}
\end{equation}
By polynomial density, $\rho_m\downarrow\rho_\Om$ in the interior, with convergence in $C^\infty$ on compact subsets. Each $\kappa_m$ is positive everywhere, so each $\rho_m$ is positive at every finite point. Boundary reconstruction therefore uses positive levels of $\rho_m$, or equivalently sublevels of $\kappa_m$.

\subsection{Relative kernel tails}

We know that $\kappa_m(x)$ tends to $\kappa_\Om(x)$ for fixed
$x\in\Om$. For reconstruction we would like to let $x$ approach $\Ga$
as $m$ increases. Since the limiting kernel itself becomes unbounded,
it is useful to measure the relative size of the omitted terms.
For $x\in\Om$ set
\[
e_m(x)=\frac{\kappa_\Om(x)-\kappa_m(x)}{\kappa_\Om(x)}\in[0,1).
\]
Then the exact identity
\begin{equation}\label{a:eq:relative-distance-tail}
\frac{\rho_m(x)}{\rho_\Om(x)}=(1-e_m(x))^{-1/d}
\end{equation}
shows what is required along a sequence approaching the boundary. If $x_m=\zeta_m-t_m\nu(\zeta_m)$, $t_m\to0$, and $e_m(x_m)\to0$, then
\[
\frac{\rho_m(x_m)}{t_m}\longrightarrow1.
\]
Interior convergence alone places no restriction on $e_m$ along such a moving sequence.

There is also a matrix estimate. Positivity of $\Kop_\Om-\Kop_m$ and $\norm M\le\operatorname{tr}M$ for $M\ge0$ give
\begin{equation}\label{a:eq:normalized-matrix-tail}
\left\lVert\frac{\Kop_m(x,x)}{\kappa_m(x)}
-\frac{\Kop_\Om(x,x)}{\kappa_\Om(x)}\right\rVert
\le\frac{2e_m(x)}{1-e_m(x)}.
\end{equation}
Consequently the tensor obtained by substituting $\Kop_m/\kappa_m$ in \eqref{a:eq:normal-tensor-recovery} differs from $P_N(\zeta)$ by
\[
O(t)+O\left(\frac{e_m(x)}{1-e_m(x)}\right).
\]
The finite tensor need not itself be a projection. Its leading eigenspace, when the error is small, gives an approximation to the unoriented normal direction.

\subsection{A convergent sequence of level hypersurfaces}

\begin{proposition}[Diagonal choice of level and degree]\label{a:prop:level-graph-convergence}
\topicmark{boundary-reconstruction-normal-graphs}
There exist $\eps_j\downarrow0$ and $m_j\uparrow\infty$ such that the portion of
\[
\{x:\rho_{m_j}(x)=\eps_j\}
\]
in the interior collar $\{x\in\Om:\eps_j/2\le\dist(x,\Ga)\le2\eps_j\}$ is a smooth normal graph
\[
\Ga_j=\{\zeta-t_j(\zeta)\nu(\zeta):\zeta\in\Ga\},
\]
with
\[
t_j(\zeta)=\eps_j+O(\eps_j^2),\qquad
\norm{\nabla_\Ga t_j}_{L^\infty}=O(\eps_j^2).
\]
In particular the hypersurfaces converge to $\Ga$ in $C^1$ through their normal parametrizations.
\end{proposition}

\begin{proof}
The differentiated boundary estimates give $\partial_t\rho_\Om=1+O(t)$ and $\partial_\zeta\rho_\Om=O(t^2)$. Fix a sufficiently small $\eps_j$. Its closed collar
\[
C_j=\{x\in\Om:\eps_j/2\le\dist(x,\Ga)\le2\eps_j\}
\]
is compactly contained in $\Om$. Choose $m_j$ increasing so that
\[
\norm{\rho_{m_j}-\rho_\Om}_{C^1(C_j)}\le\eps_j^2.
\]
On each normal segment $\partial_t\rho_{m_j}=1+O(\eps_j)$, so the
function is strictly increasing for large $j$. Its values at
$t=\eps_j/2$ and $t=2\eps_j$ lie on opposite sides of $\eps_j$.
There is therefore exactly one point of the level set on the segment.
Since $\rho_{m_j}=t+O(\eps_j^2)$ there, the point has distance
$\eps_j+O(\eps_j^2)$ from the boundary. Implicit differentiation
divides a tangential derivative of order $O(\eps_j^2)$ by a normal
derivative bounded away from zero, giving the claimed derivative
estimate.
\end{proof}

Notice the order of the choices. We prescribe a distance
$\eps_j$ and then take $m_j$ sufficiently large on the
corresponding collar. If we were given a finite moment matrix of
degree $m$ to begin with, how close to the boundary could we go?
To get an idea of the scales involved we turn to a filtration
for which a frequency has a direct interpretation as an inverse
length.

% ============================================================================
% Chapter 16
% ============================================================================
\chapter{Steklov Spectral Projectors and Boundary Asymptotics}
\label{ch:steklov}
\topicmark{steklov-operator-spectral-sections}

How many modes do we have to retain in order to observe the kernel at
a given distance from the boundary? We first consider this question
for the eigenfunctions of the Dirichlet-to-Neumann operator. If all
Steklov eigenvalues up to $\tau$ are retained, the natural distance
from the boundary is of order $1/\tau$. We compute the leading term
of the kernel at this scale and use it to determine the limiting
distribution of its mass. On a ball of radius $R$ we can repeat the
calculation with harmonic polynomials, since the Steklov eigenvalue
of degree $\ell$ is exactly $\ell/R$.

The third section separates these proved formulas from proposed local
laws for polynomial degree on a general domain.  In that setting the
frequency region may depend on direction, and a local law needs an
additional tightness estimate before it determines a limiting measure.
The final section uses the diagonal as a probability density to obtain
relative quadrature for energy and residual matrices, with degree-dependent
node counts.

\section{Boundary asymptotics of Steklov spectral projector kernels}
\sectionmark{Steklov spectral projectors near the boundary}
\label{a:sec:steklov-kernels}
\topicmark{christoffel-darboux-kernel-steklov-filtration}

The Steklov filtration provides an intrinsic comparison model for polynomial
Christoffel--Darboux kernels.  Throughout this section, $\Om\subset\mathbb R^d$
is bounded and connected with $C^\infty$ boundary $\Ga$, $d\ge3$, and
$n=d-1$.  Write $\nu$ for the outward unit normal and set
\[
 P_N(\zeta)=\nu(\zeta)\nu(\zeta)^*,\qquad
 P_T(\zeta)=I-P_N(\zeta),\qquad \omega_{d-1}=|S^{d-1}|.
\]
We derive the following results from the weighted local Weyl law and the
Poisson operator calculus.

\subsection{Energy normalization and the spectral Christoffel kernel}

Let $\mathcal P$ denote harmonic extension from $\Ga$ and let
$\Lambda f=\partial_\nu\mathcal P f$ be the Dirichlet-to-Neumann operator.
Choose an orthonormal basis of its positive spectral subspace,
\[
 \Lambda\varphi_j=\sigma_j\varphi_j,\qquad
 0<\sigma_1\le\sigma_2\le\cdots,\qquad
 \langle\varphi_j,\varphi_k\rangle_{L^2(\Ga)}=\delta_{jk}.
\]
The omitted zero eigenspace consists of constants.  Green's identity gives
\[
 \int_\Om\nabla\mathcal P\varphi_j\cdot
       \overline{\nabla\mathcal P\varphi_k}\,dx
   =\sigma_j\delta_{jk}.
\]
Thus a boundary eigenfunction of norm one gives a gradient of squared
norm $\sigma_j$ in the domain. Dividing by the square root of this
number, we find that
\begin{equation}
 e_j=\sigma_j^{-1/2}\nabla\mathcal P\varphi_j
 \label{a:eq:steklov-energy-basis}
\end{equation}
is an orthonormal basis of the harmonic-gradient space $\cG$.  Completeness
follows by expanding the boundary trace of a finite-energy harmonic
potential in the form domain of $\Lambda$, modulo constants.
The finite-rank orthogonal projection $\Pi_\tau$ onto
$\operatorname{span}\{e_j:0<\sigma_j\le\tau\}$ has kernel
\begin{equation}
 \Kop_\tau^{\mathrm{St}}(x,y)
   =\sum_{0<\sigma_j\le\tau}e_j(x)e_j(y)^*,\qquad
 N(\tau)=\rank\Pi_\tau.
 \label{a:eq:steklov-kernel-definition}
\end{equation}
In particular,
\begin{equation}
 \int_\Om\operatorname{tr}\Kop_\tau^{\mathrm{St}}(x,x)\,dx
   =\Tr\Pi_\tau=N(\tau).
 \label{a:eq:steklov-exact-mass}
\end{equation}
Here $\operatorname{tr}$ denotes the matrix trace and $\Tr$ the Hilbert-space
trace.  The principal symbol of $\Lambda$ is $|\xi|_{g_\Ga}$, so the usual
Steklov Weyl law is
\begin{equation}
 N(\tau)=c_n|\Ga|\tau^n+O(\tau^{n-1}),\qquad
 c_n=\frac{|B^n|}{(2\pi)^n}
     =\frac{2}{\omega_{d-1}(d-1)!}.
 \label{a:eq:steklov-counting-law}
\end{equation}
See \cite{a:GKLP,a:Rivera} for the pseudodifferential setting and Weyl estimates.

\subsection{The boundary diagonal and a universal layer profile}

A boundary frequency of size $\tau$ has a harmonic extension
which, in the flat model, decreases by a factor $e^{-1}$ at
depth $1/\tau$. At depth $s/\tau$ a mode of frequency $r\tau$
therefore contributes the factor $e^{-2sr}$ to a squared norm.
The modes included in the projector have $0<r\le1$. This explains
both the interval of integration and the exponential in the
profile below. The power of $r$ comes from the density of
frequencies and the energy normalization.

\begin{lemma}[Weighted local Weyl asymptotics]\label{a:lem:weighted-weyl-input}
\topicmark{local-weyl-law-weighted-and-differentiated}
Let $P$ and $Q$ be fixed scalar differential operators on $\Ga$ of
orders $p,q\in\{0,1\}$, with principal symbols $p_p$ and $q_q$.
For the positive eigenpairs of $\Lambda$ and
$r=1-p-q\in\{-1,0,1\}$, uniformly in $\zeta\in\Ga$,
\[
\sum_{0<\sigma_j\le\tau}\sigma_j^r
(P\varphi_j)(\zeta)\overline{(Q\varphi_j)(\zeta)}
=\frac1{(2\pi)^n}\int_{|\xi|_{g_\Ga}\le\tau}
|\xi|_{g_\Ga}^r p_p(\zeta,\xi)
\overline{q_q(\zeta,\xi)}\,d\xi+O(\tau^n).
\]
The statement also applies componentwise to vector-valued operators.
\end{lemma}

This is the weighted, differentiated local Weyl estimate in the cases
used here; see \cite[Theorem~2.6]{a:Rivera}.  The principal degree is
$n+p+q+r=n+1$, and $n\ge2$ ensures that the displayed weighted
integrals and their lower-frequency remainders are admissible.  The
zero eigenspace is omitted before using the negative weight.

\begin{theorem}[Boundary and boundary-layer limits]
\label{a:thm:steklov-layer}
\topicmark{boundary-layer-steklov-profile}
Define
\begin{equation}
 a_d(s)=c_n\int_0^1 r^{d-1}e^{-2sr}\,dr,\qquad s\ge0.
 \label{a:eq:steklov-layer-profile}
\end{equation}
Uniformly for $\zeta\in\Ga$,
\begin{equation}
 \Kop_\tau^{\mathrm{St}}(\zeta,\zeta)
 =\frac{2\tau^d}{\omega_{d-1} d!}
       \bigl(P_T(\zeta)+(d-1)P_N(\zeta)\bigr)
       +O(\tau^{d-1}).
 \label{a:eq:steklov-boundary-law}
\end{equation}
For each fixed $S<\infty$, set
$x_\tau(\zeta,s)=\zeta-(s/\tau)\nu(\zeta)$.
Then, uniformly for $\zeta\in\Ga$ and $0\le s\le S$,
\begin{equation}
 \tau^{-d}\Kop_\tau^{\mathrm{St}}
       (x_\tau(\zeta,s),x_\tau(\zeta,s))
 \longrightarrow
 a_d(s)\bigl(P_T(\zeta)+(d-1)P_N(\zeta)\bigr).
 \label{a:eq:steklov-layer-limit}
\end{equation}
The remainder in \eqref{a:eq:steklov-boundary-law} is in any matrix norm.
\end{theorem}

\begin{proof}[Derivation from local Weyl and Poisson calculus]
At the boundary,
$\nabla\mathcal P\varphi_j
=\nabla_\Ga\varphi_j+\sigma_j\varphi_j\nu$.
Thus the tangential, normal, and mixed blocks are respectively the
diagonal values of
\[
 \sum_{\sigma_j\le\tau}\sigma_j^{-1}
   \nabla_\Ga\varphi_j(x)(\nabla_\Ga\varphi_j(y))^*,\qquad
 \sum_{\sigma_j\le\tau}\sigma_j
   \varphi_j(x)\overline{\varphi_j(y)},\qquad
 \sum_{\sigma_j\le\tau}
   \nabla_\Ga\varphi_j(x)\overline{\varphi_j(y)}.
\]
In particular the two normal derivatives contribute two factors of
$\sigma_j$, one of which is canceled by the normalization in
\eqref{a:eq:steklov-energy-basis}. Two tangential derivatives leave
the weight $\sigma_j^{-1}$ unchanged, while a mixed derivative leaves
no power of $\sigma_j$. This accounts for the three choices below.
Apply Lemma~\ref{a:lem:weighted-weyl-input} to $\Lambda$,
with weight exponent and differential order $(-1,2)$, $(1,0)$, and
$(0,1)$, respectively.  Each block has principal degree $n+1=d$ and
remainder $O(\tau^n)$.  In orthonormal tangential coordinates, the
principal matrix integral is
\begin{equation}
 \frac{1}{(2\pi)^n}\int_{|\xi|\le\tau}
 \frac{1}{|\xi|}
 \begin{pmatrix}
   \xi\xi^T&i\xi|\xi|\\
   -i|\xi|\xi^T&|\xi|^2
 \end{pmatrix}\,d\xi.
 \label{a:eq:steklov-boundary-symbol-integral}
\end{equation}
The mixed integral vanishes by oddness.  Angular integration gives the
tangential coefficient $|S^{n-1}|/[n(n+1)(2\pi)^n]$ and a normal
coefficient $n$ times as large.  Since $a_d(0)=c_n/d=2/(\omega_{d-1} d!)$,
this proves \eqref{a:eq:steklov-boundary-law}.

For the layer, put $h=\tau^{-1}$ and use inward normal coordinates
$(\zeta,t)$.  The Poisson parametrix has leading amplitude
\[
 \exp\left(-\int_0^t |\xi|_{g_v}\,dv\right);
\]
its symbol expansion and parameter estimates are given in
\cite[Section~4, Lemma~2]{a:WangZhang}.  With $t=sh$ and $\xi=\eta/h$,
this amplitude equals $e^{-s|\eta|}(1+O(h))$, uniformly for bounded $s$
and $\eta$ in a fixed annulus.  For
$\nabla\mathcal P\Lambda^{-1/2}$, where the inverse is zero on constants,
the rescaled principal vector symbol in the outward normal frame is
\[
 W_s(\eta)=e^{-s|\eta|}
       \frac{(i\eta,|\eta|)}{\sqrt{|\eta|}}.
\]
Here the actual operator symbol carries an additional factor $h^{-1/2}$.
For a smooth spectral weight $g(h\Lambda)$ supported away from zero,
the local symbol calculus consequently yields
\begin{equation}
 h^d\sum_j g(h\sigma_j)
 e_j(x_{1/h}(\zeta,s))e_j(x_{1/h}(\zeta,s))^*
 \longrightarrow
 \frac{1}{(2\pi)^n}\int_{\mathbb R^n}
 g(|\eta|)W_s(\eta)W_s(\eta)^*\,d\eta.
 \label{a:eq:steklov-smooth-cutoff}
\end{equation}
The coordinate densities and changes of frame contribute only lower
orders, uniformly on the stated compact parameter set.

To recover the sharp cutoff, fix a small $\varepsilon>0$.  Away from
$[0,\varepsilon]$, bound the indicator of $(0,1]$ above and below by
nonnegative smooth spectral weights whose discrepancy is confined to a
thin shell around $1$.  Spectral positivity preserves these bounds after
application of each vector-valued evaluation map.  The normalized
principal integral over the shell tends to zero with its width.
For the remaining low frequencies, the function
\[
 x\longmapsto
 \sum_{0<\sigma_j\le\varepsilon\tau}|e_j(x)|^2
\]
is subharmonic: every component of each $e_j$ is harmonic.  Its boundary
supremum, by the already proved boundary law, is
$O(1+(\varepsilon\tau)^d)$.  The maximum principle therefore bounds its
normalized contribution throughout $\overline\Om$ by
$O(\varepsilon^d)+O(\tau^{-d})$.  First let $\tau\to\infty$, then let
the shell width and $\varepsilon$ tend to zero.  Positivity and
polarization prove uniform matrix convergence.  Finally, angular
integration in \eqref{a:eq:steklov-smooth-cutoff}, now with
$g=\mathbf1_{(0,1]}$, gives \eqref{a:eq:steklov-layer-profile} and
\eqref{a:eq:steklov-layer-limit}.
\end{proof}

The trace coefficient in \eqref{a:eq:steklov-boundary-law} is
$4(d-1)/(\omega_{d-1} d!)$.  The normal direction has $d-1$ times the
weight of each individual tangential direction; its weight equals that
of all tangential directions together.  The normalized profile satisfies
\begin{equation}
 \frac{a_d(s)}{a_d(0)}
   =d\int_0^1r^{d-1}e^{-2sr}\,dr,
 \qquad
 \frac{a_d(s)}{a_d(0)}\sim\frac{d!}{(2s)^d}
 \quad(s\to\infty).
 \label{a:eq:steklov-normalized-profile}
\end{equation}
The last asymptotic describes the limiting profile.  It does not assert
uniformity of \eqref{a:eq:steklov-layer-limit} for unbounded $s$.

\subsection{Recovery of surface measure}

\begin{corollary}[Scalar and matrix boundary measures]
\label{a:cor:steklov-boundary-measures}
\topicmark{surface-measure-recovery-from-steklov-kernels}
As finite measures on $\overline\Om$,
\begin{align}
 \frac{\operatorname{tr}\Kop_\tau^{\mathrm{St}}(x,x)}{N(\tau)}\,dx
 &\rightharpoonup\frac{d\sigma}{|\Ga|},
 \label{a:eq:steklov-scalar-measure}\\
 \frac{\Kop_\tau^{\mathrm{St}}(x,x)}{N(\tau)}\,dx
 &\rightharpoonup
 \frac{P_T+(d-1)P_N}{2(d-1)}\,\frac{d\sigma}{|\Ga|}.
 \label{a:eq:steklov-matrix-measure}
\end{align}
The second convergence is entrywise, or equivalently against continuous
matrix-valued test functions.
\end{corollary}

\begin{proof}
The order of the two limits is important. We first keep $S$ fixed
and let $\tau$ tend to infinity. Only after computing the mass captured
in this collar do we let $S$ increase.
In a collar of width $S/\tau$, normal coordinates give
$dx=\tau^{-1}(1+O(S/\tau))\,ds\,d\sigma$.
Theorem~\ref{a:thm:steklov-layer} and
\eqref{a:eq:steklov-counting-law} therefore determine the limiting measure
in this collar for each fixed $S$.  The elementary identity
\begin{equation}
 \int_0^\infty a_d(s)\,ds
 =c_n\int_0^1\frac{r^{d-1}}{2r}\,dr
 =\frac{c_n}{2(d-1)}
 \label{a:eq:steklov-layer-mass}
\end{equation}
shows that the limiting collar trace mass tends to one as $S\to\infty$.
Indeed $\operatorname{tr}(P_T+(d-1)P_N)=2(d-1)$.
The exact identity \eqref{a:eq:steklov-exact-mass} and positivity imply
that the normalized trace mass outside the collar tends to zero in this
successive limit.  This is the required tightness at the boundary.

For a continuous test function, uniform continuity replaces its value
at $\zeta-(s/\tau)\nu$ by its value at $\zeta$ in each fixed collar.
Integrating the layer limit and then using
\eqref{a:eq:steklov-layer-mass} proves
\eqref{a:eq:steklov-scalar-measure}.  The same argument proves the matrix
statement: the contribution of the omitted region against a bounded
matrix test is bounded by its operator norm times the omitted trace
mass.  No estimate for the layer profile at $s$ growing with $\tau$ is
needed.
\end{proof}

\subsection{Curvature terms and the distinction from polynomial degree}

The sharp cutoff has a universal leading term, but an unqualified second
term is inappropriate.  On the unit ball the positive Steklov
eigenvalues are the integers.  Thus $\Kop_\tau^{\mathrm{St}}$ is constant
between consecutive integers, while its boundary diagonal has order
$\tau^d$.  The resulting floor-function oscillation occurs at order
$\tau^{d-1}$, the same order as a putative curvature correction.  Hence
the remainder in \eqref{a:eq:steklov-boundary-law} cannot generally be
replaced by a universal curvature coefficient times $\tau^{d-1}$ and
an $o(\tau^{d-1})$ error.

To study curvature, one should use smooth spectral weights, heat
weights, or suitably averaged cutoffs, and derive their symbol
expansions.  The Steklov heat invariants provide the relevant precedent:
their first coefficients include the mean curvature and higher local
geometric invariants \cite[Theorems~1.3.1 and~1.4.1]{a:PolterovichSher}.
Those scalar heat formulas do not themselves supply the corresponding
tensor coefficients for the harmonic-gradient kernel; that calculation
must also include the Poisson and gradient symbols.  Additional
hypotheses could support sharper unsmoothed spectral statements, but
none are assumed here.

Finally, the phase-space ball $|\xi|\le\tau$ is intrinsic to the Steklov
filtration.  A harmonic-polynomial degree cutoff on a general domain
has not thereby been identified with an isotropic Steklov cutoff.
On a ball the two filtrations agree after the radius normalization;
elsewhere their comparison is a separate approximation problem.
In particular, replacing the spectral scale by a scalar function of the
boundary point requires proof and may overlook directional dependence.
The present theorem supplies a rigorous reference model and a surface
measure reconstruction law for the spectral Christoffel kernel, while
leaving that polynomial comparison explicit.

\section{Exact Christoffel--Darboux kernels on a ball}\label{a:sec:ball-kernels}
\topicmark{ball-exact-reproducing-kernel}

The ball permits a complete comparison between polynomial degree, the full reproducing kernel, and the Steklov cutoff. It also fixes every dimensional constant above independently.

Let $\Om=B_R\subset\mathbb R^d$, $q=r/R$, and let $Y_{\ell,a}$, $1\le a\le h_{d,\ell}$, be a real orthonormal basis of spherical harmonics of degree $\ell$ on the unit sphere. Green's identity gives the energy-normalized fields
\begin{equation}\label{a:eq:ball-energy-basis}
e_{\ell,a}(r\theta)=
\frac{\nabla(r^\ell Y_{\ell,a}(\theta))}
{\sqrt{\ell R^{2\ell+d-2}}},\qquad \ell\ge1.
\end{equation}
The scalar addition theorem and its derivatives imply
\begin{align*}
\sum_aY_{\ell,a}(\theta)^2&=\frac{h_{d,\ell}}{\omega_{d-1}},\\
\sum_aY_{\ell,a}(\theta)\nabla_S Y_{\ell,a}(\theta)&=0,\\
\sum_a\nabla_SY_{\ell,a}(\theta)\otimes\nabla_SY_{\ell,a}(\theta)
&=\frac{\ell(\ell+d-2)h_{d,\ell}}{(d-1)\omega_{d-1}}P_T(\theta).
\end{align*}
For the last identity, rotational symmetry makes the tangential tensor a scalar multiple of $P_T$; its trace is determined by the spherical Laplacian eigenvalue $\ell(\ell+d-2)$.

\begin{proposition}[Exact degree blocks]\label{a:prop:ball-kernel-blocks}
\topicmark{christoffel-darboux-kernel-exact-degree-blocks}
For $0<r\le R$,
\begin{equation}\label{a:eq:ball-kernel-block}
\Kop^{[\ell]}(r\theta,r\theta)
=\frac{h_{d,\ell}}{\omega_{d-1}R^d}q^{2\ell-2}
\left[\frac{\ell+d-2}{d-1}P_T(\theta)+\ell P_N(\theta)\right].
\end{equation}
Therefore
\begin{equation}\label{a:eq:ball-trace-finite}
\kappa_m(r)=\frac1{\omega_{d-1}R^d}
\sum_{\ell=1}^m h_{d,\ell}(2\ell+d-2)q^{2\ell-2}.
\end{equation}
At the center, $\Kop_m(0,0)=I/\abs{B_R}$ for all $m\ge1$.
\end{proposition}

\begin{proof}
In radial and tangential components,
\[
\nabla(r^\ell Y)=r^{\ell-1}(\ell Y\theta+\nabla_SY).
\]
When we take the outer product and sum over a basis of degree $\ell$,
the mixed terms contain $\sum_aY_{\ell,a}\nabla_SY_{\ell,a}$. This
is half the tangential gradient of $\sum_aY_{\ell,a}^2$, which is
constant by the addition formula. Hence the mixed terms vanish. The
other two addition identities, together with the normalization in
\eqref{a:eq:ball-energy-basis}, give \eqref{a:eq:ball-kernel-block}.
Taking traces gives \eqref{a:eq:ball-trace-finite}. At the center
every gradient of degree $\ell-1>0$ vanishes, leaving only the
normalized constant fields.
\end{proof}

\subsection{The full diagonal and its first scalar correction}

For $z=q^2$ write
\[
H(z)=\sum_{\ell\ge0}h_{d,\ell}z^\ell
=\frac{1+z}{(1-z)^{d-1}},\qquad
H'(z)=\frac{d+(d-2)z}{(1-z)^d}.
\]
Summing \eqref{a:eq:ball-kernel-block} gives
\begin{equation}\label{a:eq:ball-full-matrix}
\Kop_{B_R}(r\theta,r\theta)
=\frac1{\omega_{d-1}R^d}
\left[
\frac{H'(z)+(d-2)(H(z)-1)/z}{d-1}P_T
+H'(z)P_N
\right],
\end{equation}
where $(H(z)-1)/z$ is continued at $z=0$. Its trace is
\[
\kappa_{B_R}(r)
=\frac{2H'(z)+(d-2)(H(z)-1)/z}{\omega_{d-1}R^d}.
\]
With $\delta=R-r$, expansion of this exact expression gives
\begin{align}
\kappa_{B_R}(r)&=c_d\delta^{-d}
\left(1+\frac d{2R}\delta+O(\delta^2/R^2)\right),\label{a:eq:ball-curvature-check}\\
\rho_{B_R}(r)&=\delta-\frac{\delta^2}{2R}+O(\delta^3/R^2).
\end{align}
This is a useful normalization check for a future curvature calculation. A spherical calculation alone does not identify all coefficients of the first correction on a general boundary.

\subsection{Degree, boundary layer, and a finite-resolution offset}

On a ball of radius $R$ the normal derivative of a solid harmonic
of degree $\ell$ is $\ell/R$ times its boundary value. Thus a
degree cutoff $m$ is exactly a Steklov cutoff $\tau=m/R$.
The point at depth $s/\tau$ has radius $R(1-s/m)$. We can now
obtain the profile a second time, directly from a sum of
polynomials.

We evaluate the sum at $r=R(1-s/m)$. For $0\le s\le S$ and
$1\le\ell\le m$, expansion of $\log(1-s/m)$ gives
\[
 (1-s/m)^{2\ell-2}=e^{-2s\ell/m}(1+O_S(m^{-1})).
\]
Thus the variable in the limiting integral is $u=\ell/m$. Since
\[
h_{d,\ell}=\frac{2}{(d-2)!}\ell^{d-2}+O(\ell^{d-3}),
\]
the sums in \eqref{a:eq:ball-kernel-block} become Riemann sums. For bounded $s\ge0$,
\begin{equation}\label{a:eq:ball-polynomial-layer}
\left(\frac Rm\right)^d
\Kop_m\bigl(R(1-s/m)\theta,R(1-s/m)\theta\bigr)
\longrightarrow a_d(s)A(\theta),
\end{equation}
uniformly in $\theta$ and $s$ in compact intervals, where
\begin{equation}\label{a:eq:ball-profile}
a_d(s)=\frac{2}{\omega_{d-1}(d-1)!}
\int_0^1 u^{d-1}e^{-2su}\,du.
\end{equation}
In particular,
\[
m^{-d}\Kop_m(R\theta,R\theta)
\longrightarrow\frac{2}{\omega_{d-1} d!R^d}A(\theta).
\]
In particular, the direct calculation gives the same coefficient
and the same tensor as Theorem~\ref{a:thm:steklov-layer} at
$\tau=m/R$, as was required by the identity of the two projectors.

At any finite degree the polynomial kernel is finite even on the
sphere. Consequently the inverse power which represented distance
for the full kernel is strictly positive there. Taking the inverse
$d$th root of the preceding trace asymptotic gives its size,
\begin{equation}\label{a:eq:finite-boundary-offset}
\rho_m(R\theta)\sim\frac{(d!)^{1/d}}2\frac Rm.
\end{equation}
For a fixed $s>0$, comparison with the full diagonal at $\delta=sR/m$ also gives the relative-tail limit
\begin{equation}\label{a:eq:ball-relative-tail}
e_m\bigl(R(1-s/m)\theta\bigr)
\longrightarrow e^{-2s}\sum_{k=0}^{d-1}\frac{(2s)^k}{k!}.
\end{equation}
Indeed the ratio of the truncated and full limiting radial integrals is
\[
\frac{\int_0^1u^{d-1}e^{-2su}\,du}
{\int_0^\infty u^{d-1}e^{-2su}\,du}.
\]
For example, in dimension three at depth $R/m$ the limiting
relative defect is $5e^{-2}$, about $0.68$. Thus even as the
degree tends to infinity more than half the full diagonal is
missing at these moving points. At a fixed interior point the
relative defect tends to zero. The distinction is important in
using the inverse power of the diagonal to estimate distance.
Letting $s$ tend to infinity in the profile gives an iterated
limit. A simultaneous limit requires an estimate uniform in the
tail.

\subsection{Boundary measures on the ball}

The scalar density is radial. Direct integration of \eqref{a:eq:ball-trace-finite} gives
\[
\mu_m(B_{qR})=
\frac1{d_m}\sum_{\ell=1}^m h_{d,\ell}q^{2\ell+d-2},\qquad 0\le q\le1.
\]
It follows, by radial concentration and rotational symmetry, that
\begin{equation}\label{a:eq:ball-weak-scalar}
\frac{\kappa_m(x)}{d_m}\,dx
\rightharpoonup\frac{d\sigma}{\omega_{d-1}R^{d-1}}.
\end{equation}
The tensor version is
\begin{equation}\label{a:eq:ball-weak-matrix}
\frac{\Kop_m(x,x)}{d_m}\,dx
\rightharpoonup
\frac{P_T+(d-1)P_N}{2(d-1)}
\frac{d\sigma}{\omega_{d-1}R^{d-1}}.
\end{equation}
For example, the fraction of a degree-$\ell$ block's integrated trace in its normal component is $\ell/(2\ell+d-2)\to1/2$. Each tangential component has fraction tending to $1/[2(d-1)]$. Low fixed degrees carry a vanishing fraction of $d_m$, which proves \eqref{a:eq:ball-weak-matrix} directly and also agrees with the Steklov result.

\section[Polynomial kernel asymptotics]{Conjectures on polynomial kernel asymptotics and geometric reconstruction}\label{a:sec:polynomial-boundary-program}
\topicmark{polynomial-boundary-laws-conditional-models}

\subsection{A conditional phase-space description}

On a ball there were two explanations for the same limiting
integral, one by counting boundary frequencies and one by adding
squares of polynomials. The first explanation survives on a
smooth domain. To carry over the second we would have to know
which tangential frequencies are represented, near a specified
point $\zeta$, by harmonic polynomials of degree at most $m$ with
controlled energy on the whole domain. The following description
is conditional. The results on sampling later in the chapter do
not depend on it.

A possible local polynomial law should allow direction dependence. To state one concrete research target, choose a bounded centrally symmetric region
\[
D_\zeta\subset T_\zeta^*\Ga
\]
containing a neighborhood of zero. A phase-space law of the following form would describe the scaled diagonal, in an orthonormal tangential--normal frame:
\begin{equation}\label{a:eq:conditional-phase-space}
m^{-d}\Kop_m(\zeta-s\nu/m,\zeta-s\nu/m)
\longrightarrow
\frac1{(2\pi)^n}\int_{D_\zeta}e^{-2s\abs\xi}
\begin{pmatrix}
\xi\otimes\xi/\abs\xi&0\\
0&\abs\xi
\end{pmatrix}\,d\xi.
\end{equation}
Central symmetry removes the odd mixed terms. A nonradial region allows an anisotropic tangential tensor. Formula~\eqref{a:eq:conditional-phase-space} is a conditional model for further investigation; existence of such a region for a given polynomial filtration is part of the problem.

The isotropic special case $D_\zeta=\{\abs\xi\le\beta_\Om(\zeta)\}$ would give
\[
\frac{2}{\omega_{d-1}(d-1)!}
\left(\int_0^{\beta_\Om(\zeta)}r^{d-1}e^{-2sr}\,dr\right)A(\zeta)
\]
as the limit in \eqref{a:eq:conditional-phase-space}. On a ball $\beta_{B_R}=R^{-1}$. A scalar $\beta_\Om$ is an additional isotropy hypothesis on a general domain.

There is also a global requirement. To pass from a local law uniform for bounded $s$ to a boundary probability measure, one needs tightness on the $1/m$ distance scale, for example
\begin{equation}\label{a:eq:conditional-tightness}
\lim_{S\to\infty}\limsup_{m\to\infty}
\mu_m\{x:\dist(x,\Ga)>S/m\}=0.
\end{equation}
Assume that $\beta_\Om$ is positive and continuous, that the isotropic local law holds uniformly in $\zeta\in\Ga$ and $s$ in every bounded interval, and that \eqref{a:eq:conditional-tightness} holds. Then the same integration argument as for Steklov sections yields
\begin{equation}\label{a:eq:conditional-measure}
d\mu_\Om(\zeta)
=\frac{\beta_\Om(\zeta)^{d-1}}{\omega_{d-1}}\,d\sigma(\zeta),
\qquad
\int_\Ga\beta_\Om^{d-1}\,d\sigma=\omega_{d-1}.
\end{equation}
The identity follows from the exact dimension asymptotic $d_m\sim2m^{d-1}/(d-1)!$ and total mass one. Without the tightness hypothesis, a bounded-$s$ local law can account for only part of the mass. The unconditional result remains Theorem~\ref{a:thm:polynomial-concentration}.

\subsection{Curvature: the next coefficient}

Theorem~\ref{a:thm:boundary-tensor} determines distance and the unoriented normal direction from the leading singularity. At the next order, invariance allows tensors involving the mean curvature, the tangential second fundamental form, and the normal projector. To decide which of these can be recovered, their coefficients must be calculated.

The Dirichlet-to-Neumann symbol offers a starting point. With the curvature conventions of \cite[Section~2.1]{a:GKLP}, its order-zero correction is
\[
\frac12\left(\frac{\mathrm{II}(\xi,\xi)}{\abs\xi^2}-(d-1)H\right),
\qquad H=\frac{1}{d-1}\operatorname{tr}\mathrm{II}.
\]
The next field-kernel coefficient also uses the next Poisson symbol, coordinate Jacobians, and composition terms. Invariance by itself does not show that the coefficient of the anisotropic second fundamental form is nonzero. The ball expansion \eqref{a:eq:ball-curvature-check} supplies one scalar check, while the full tensor calculation is left as a further problem. Heat or smoothly weighted spectral kernels are appropriate for isolating further local coefficients; the Steklov heat invariants in \cite{a:PolterovichSher} provide a related model.

\subsection{Relation to Schatten norms and positive semidefinite kernels}

Two different uses of a power now occur naturally:
\[
\begin{array}{c|c}
\text{Power or normalization}&\text{Quantity it measures}\\ \hline
\abs{B_\Om}^{p},\ p>d-1&\text{Schatten spectral mass through }\cM_p\\[2pt]
(c_d/\kappa_\Om)^{1/d}&\text{distance to the boundary to first order}\\[2pt]
(c_d/\kappa_m)^{1/d}&\text{polynomial approximation of the defining function}
\end{array}
\]
The first line is an operator power defined by spectral calculus. The last two are pointwise scalar inverse powers of kernel diagonals. Taking a pointwise power of $\Kop_\Om(x,y)$ does not produce the integral kernel of $\abs{B_\Om}^p$.

The positive semidefinite kernel of Section~\ref{a:sec:mercer} of Chapter~\ref{ch:kernels} satisfies
\[
\cM_p(x,y)=E_x\abs{B_\Om}^pE_y^*,\qquad
\int_\Om\operatorname{tr}\cM_p(x,x)\,dx
=\norm{B_\Om}_{\Schat p}^p<\infty.
\]
The unweighted reproducing kernel corresponds to the identity on an infinite-dimensional space and has an infinite diagonal trace integral. Its polynomial sections have diagonal trace integral exactly $d_m$ and develop a boundary concentration after division by $d_m$. These facts place spectral approximation and geometric reconstruction in the same reproducing-kernel framework, with their respective normalizations kept explicit.

The resulting research program is concrete: calculate the first lower-order field tensor, establish an effective polynomial boundary law with any necessary directional dependence, and quantify the degree needed for the level surfaces of Proposition~\ref{a:prop:level-graph-convergence}. The preceding results supply the full-kernel geometry, qualitative polynomial reconstruction, and an exact spectral and spherical model for those questions.

\section[Christoffel-weighted quadrature]{Christoffel-weighted quadrature and randomized approximation of harmonic fields}\label{a:sec:christoffel-sampling}
\topicmark{christoffel-function-weighted-sampling}
\topicmark{quadrature-energy-and-residual-matrices}
\topicmark{random-sampling-matrix-chernoff-inequality}

We have been asking where the measure with density
$\kappa_m/d_m$ goes in the limit. Let us now keep $m$ fixed
and draw points from that very measure. The object is to replace
a volume integral by a weighted sum of values at the points
drawn, with the same points serving for every field in $\FF_m$.
The scalar weighted least-squares method of
\cite{a:CohenMigliorati2017} extends to fields by the matrix
Chernoff inequality \cite{a:Tropp2012}. For the residuals we shall
make one change in the choice of the measure.

\subsection{A field-valued sampling lemma}

Let $W$ be an $r$-dimensional real Hilbert subspace of square-integrable fields on $\Om$, with the volume energy inner product. Choose measurable representatives of an orthonormal basis $e_1,\ldots,e_r$ and write $E_W(x)$ for the matrix with columns $e_a(x)$. Define
\[
 k_W(x)=\tr(E_W(x)^*E_W(x)),\qquad
 d\mu_W(x)=\frac{k_W(x)}r\,dx,\qquad w_W(x)=\frac r{k_W(x)}.
\]
These expressions are independent of the orthonormal basis. Since $\int_\Om k_W=r$, $\mu_W$ is a probability measure; weights need only be defined on $\{k_W>0\}$. Assume $r\ge1$. For independent samples $x_i$ from $\mu_W$ put
\[
 \|f\|_N^2=\frac1N\sum_{i=1}^N w_W(x_i)|f(x_i)|^2.
\]

\begin{lemma}[Christoffel sampling of fields]\label{a:lem:field-sampling}
For $0<\eps,\delta<1$, if
\begin{equation}\label{a:eq:field-sampling-count}
 N\ge \frac{3r}{\eps^2}\log\frac{2r}{\delta},
\end{equation}
then with probability at least $1-\delta$ the inequalities
\begin{equation}\label{a:eq:field-sampling-embedding}
 (1-\eps)\|f\|^2\le\|f\|_N^2\le(1+\eps)\|f\|^2
 \qquad(f\in W)
\end{equation}
hold simultaneously.
\end{lemma}
\begin{proof}
Write $Y_i=w_W(x_i)E_W(x_i)^*E_W(x_i)$. The significance of the
choice of weight is that it cancels the sampling density. Hence
\[
 \mathbb E Y_i=\int_\Om E_W(x)^*E_W(x)\,dx=I_r
\]
by orthonormality. Also $\tr Y_i=w_W(x_i)k_W(x_i)=r$ almost surely.
Every eigenvalue of a positive matrix is bounded by its trace. Thus
$0\preceq Y_i\preceq rI_r$, where the order means that the difference
of the larger and smaller matrices is positive semidefinite. Applying
the matrix Chernoff inequality to these independent matrices gives,
for $0<\eps<1$,
\[
 \mathbb P\left\{\left\|N^{-1}\sum_i Y_i-I_r\right\|\ge\eps\right\}
 \le 2r\exp(-N\eps^2/(3r)).
\]
For $f=\sum_a c_ae_a$, the quadratic form of $N^{-1}\sum_iY_i$ at
$c$ is exactly $\|f\|_N^2$, while $|c|^2=\|f\|^2$. On the event that
the matrix norm above is less than $\eps$, the desired inequalities
therefore hold for all $c$ at once. The stated choice of $N$ bounds
the probability of the exceptional event by $\delta$. The same proof
applies to complex fields and to fields in a finite-rank metric vector
bundle with its volume measure.
\end{proof}

\subsection{Energy quadrature and the augmented residual space}

Use the notation of Section~\ref{a:sec:matrices} of Chapter~\ref{ch:approximation}, with potential degree $m\ge1$, $n=d_m=\dim\FF_m$, and synthesis map $G$ with columns $g_a=\nabla p_a$. In point evaluations $G(x)$ denotes its matrix of columns. Thus $D=G^*G>0$, $Q=G^*B_\Om G$, and $H^{(2)}=(B_\Om G)^*B_\Om G$. Write $B=B_\Om$ and $R_m=H^{(2)}-Q^*D^{-1}Q$.

\begin{theorem}[Relative energy quadrature]\label{a:thm:energy-sampling}
Use $W=\FF_m$ in Lemma~\ref{a:lem:field-sampling}, so that $k_W=\kappa_m=\tr(G(x)D^{-1}G(x)^*)$. If $N\ge3n\eps^{-2}\log(2n/\delta)$, the random energy matrix
\[
 D_N=\frac1N\sum_i w_W(x_i)G(x_i)^*G(x_i)
\]
satisfies $(1-\eps)D\preceq D_N\preceq(1+\eps)D$ with probability at least $1-\delta$.
\end{theorem}
\begin{proof}
Apply \eqref{a:eq:field-sampling-embedding} to $Gc$ for arbitrary coefficient vectors $c$. The identity for $k_W$ follows by orthonormalizing the columns by $D^{-1/2}$, or from the polynomial kernel in Chapter~\ref{ch:kernels}.
\end{proof}

Suppose, for instance, that $Bf$ lies very close to $\FF_m$.
Computing $\|Bf\|^2$ and $\|P_mBf\|^2$ separately to a small
relative error need not give even one significant digit in their
difference. We want instead to estimate $\|Bf-g\|^2$ for every
$g\in\FF_m$, before minimizing over $g$. As $f$ and $g$ vary,
the fields whose energies we need constitute exactly the space
\begin{equation}\label{a:eq:augmented-sampling-space}
 W_m=\FF_m+B\FF_m,\qquad r_m=\dim W_m\le2d_m.
\end{equation}
Equivalently $W_m=\FF_m\oplus (I-P_m)B\FF_m$, an orthogonal sum, so $r_m=d_m+\rank R_m$. The augmented diagonal is the sum of the polynomial diagonal and the diagonal of the reproducing kernel of the latter residual space. It can be defined by an orthonormal basis even when the augmented columns are linearly dependent.

\begin{theorem}[Simultaneous relative energy and residual quadrature]\label{a:thm:residual-sampling}
\topicmark{residual-matrix-relative-quadrature}
Let $F(x)=[G(x),(BG)(x)]$ and let $\mathbb A=\int_\Om F(x)^*F(x)\,dx$. Sample from $\mu_{W_m}$, with weights $w_{W_m}$. Write
\[
 \mathbb A=\begin{pmatrix}D&Q\\Q^*&H^{(2)}\end{pmatrix},\qquad
 \mathbb A_N=\frac1N\sum_i w_{W_m}(x_i)F(x_i)^*F(x_i)
 =\begin{pmatrix}D_N&Q_N\\Q_N^*&H_N^{(2)}\end{pmatrix}.
\]
If $N\ge6d_m\eps^{-2}\log(4d_m/\delta)$, then with probability at least $1-\delta$,
\begin{align}
 (1-\eps)\mathbb A&\preceq\mathbb A_N\preceq(1+\eps)\mathbb A,\label{a:eq:augmented-relative}\\
 (1-\eps)R_m&\preceq R_{m,N}\preceq(1+\eps)R_m,\label{a:eq:residual-relative}
\end{align}
where $R_{m,N}=H_N^{(2)}-Q_N^*D_N^{-1}Q_N$. In particular $D_N>0$ and $\ker R_{m,N}=\ker R_m$ on this event.
\end{theorem}
\begin{proof}
Apply Lemma~\ref{a:lem:field-sampling} to $W_m$ and use $r_m\le2d_m$.
Each field with coefficient vector $(b,c)$ is of the form $Gb+BGc$.
The bounds on its squared norm are precisely
\eqref{a:eq:augmented-relative}. Taking $c=0$ gives the bound for
$D_N$ and shows in particular that $D_N$ is invertible.

Now fix $c$ and approximate $BGc$ by $Gb$. In the continuous norm the
minimizing coefficient satisfies $Db=Qc$, while in the sampled norm
it satisfies $D_Nb=Q_Nc$. Substituting these two coefficients gives
\[
 c^*R_mc=\min_b\|BGc-Gb\|^2,\qquad
 c^*R_{m,N}c=\min_b\|BGc-Gb\|_N^2.
\]
The two minimizers may be different. However, the estimate
\eqref{a:eq:field-sampling-embedding} of Lemma~\ref{a:lem:field-sampling} holds simultaneously for every
difference $BGc-Gb$, since each belongs to $W_m$. We may therefore
take the infimum over $b$ on both sides of each inequality. This proves
\eqref{a:eq:residual-relative}. As $1-\eps>0$, one of the two minima
is zero precisely when the other is zero. The two residual matrices
are positive semidefinite and hence have the same kernel. Only $D$
and $D_N$ have been inverted in this argument, so dependence among
the augmented columns causes no difficulty.
\end{proof}

\begin{corollary}[Stability of invariance residuals under random sampling]\label{a:cor:sampled-rigidity}
Under the hypotheses of Corollary~\ref{a:cor:residual-rigidity}, on the event of Theorem~\ref{a:thm:residual-sampling}, $R_{m,N}=0$ if and only if $\Om$ is an ellipsoid. Moreover, if
\[
 \eta_p=\|(I-P_m)BP_m\|_{\Schat p},\qquad
 \eta_{p,N}=\left\{\Tr(D_N^{-1/2}R_{m,N}D_N^{-1/2})^{p/2}\right\}^{1/p},
\]
then simultaneously for $1\le p\le\infty$,
\begin{equation}\label{a:eq:sampled-schatten}
 \sqrt{\frac{1-\eps}{1+\eps}}\,\eta_p
 \le\eta_{p,N}\le
 \sqrt{\frac{1+\eps}{1-\eps}}\,\eta_p.
\end{equation}
At $p=\infty$ the sampled quantity is the square root of the largest generalized residual eigenvalue.
\end{corollary}
\begin{proof}
Use equality of kernels and Corollary~\ref{a:cor:residual-rigidity}. The generalized Rayleigh quotient $c^*R_{m,N}c/(c^*D_Nc)$ is bounded by the corresponding exact quotient times $(1\pm\eps)/(1\mp\eps)$. The min--max principle compares every generalized eigenvalue, including zeros. Taking square roots and then the $\ell^p$ norm proves \eqref{a:eq:sampled-schatten} by Proposition~\ref{a:prop:residualSp}.
\end{proof}

These are exact-evaluation, exact-arithmetic statements. In particular, a zero numerical residual in floating point is not an unconditional certificate of ellipsoidal geometry. A stable implementation forms the weighted evaluation matrices $A$ and $C$ of $G$ and $BG$ (stacking the vector components at each node, with weights $\sqrt{w_{W_m}(x_i)/N}$). With $\Pi_A$ the orthogonal projector onto the columns of $A$, the discrete residual is $C^*(I-\Pi_A)C$. A QR factorization followed by singular-value computations avoids subtraction of two nearly equal Gram matrices. This does not remove the need to bound numerical errors in $BG$ itself.

\subsection{Positive deterministic quadrature}
\topicmark{cubature-positive-exact-rules}

\begin{proposition}[Exact energy and augmented cubature]\label{a:prop:exact-field-cubature}
There exist positive weights and nodes in $\Om$ giving the exact energy matrix $D$ with at most $\binom{2m+d-2}{d}$ nodes. There also exist (possibly different) positive weights and nodes giving the exact augmented Gram matrix $\mathbb A$, hence the exact residual, with at most $r_m(r_m+1)/2$ nodes for real fields.
\end{proposition}
\begin{proof}
Every scalar entry $g_a\cdot g_b$ has polynomial degree at most $2m-2$. Apply the positive cubature theorem of Tchakaloff in the form of \cite{a:BayerTeichmann2006} to volume measure on $\Om$. For the augmented space, take the products $e_a\cdot e_b$, $1\le a\le b\le r_m$, of an orthonormal real basis. These are integrable by Cauchy--Schwarz. The finite-moment version of the same theorem (apply it to the measurable map given by these products and its first moments) represents the integral vector by a positive combination of at most $r_m(r_m+1)/2$ values of the map. By a change of coordinates this integrates all entries of $\mathbb A$ exactly. The finite-moment theorem allows nodes from the original domain, not just its closure. Neither assertion is an algorithmic complexity bound for finding such nodes.
\end{proof}

For fixed $d,\eps,\delta$, the identity $d_m\sim 2m^{d-1}/(d-1)!$ gives the following upper bounds on the number of nodes:
\[
\begin{array}{ll}
\text{exact polynomial energy cubature}&O_d(m^d),\\
\text{exact augmented cubature}&O_d(m^{2d-2}),\\
\text{random energy or augmented quadrature}&O_{d,\eps,\delta}(m^{d-1}\log(2m)).
\end{array}
\]
More precisely the random bounds are of order $\eps^{-2}d_m\log(2d_m/\delta)$. For $d=3$ the trial dimension is $m(m+2)$, and the random bound is $O(m^2\log(2m))$ for fixed error and confidence. The bounds concern the number of nodes, not the total cost of generating them and evaluating the fields.

\subsection{The explicit ball sampler and approximate densities}

On $B_R$ the diagonal \eqref{a:eq:ball-trace-finite} is a radial mixture. Choose $\ell\in\{1,\ldots,m\}$ with probability $h_{d,\ell}/d_m$, a uniform direction $\theta\in\Sph^{d-1}$, and an independent uniform $U\in(0,1)$. Then
\begin{equation}\label{a:eq:ball-sampler}
 x=R U^{1/(2\ell+d-2)}\theta
\end{equation}
has law $\kappa_m(x)\,dx/d_m$. Indeed the radial cumulative distribution in the degree-$\ell$ component is $(r/R)^{2\ell+d-2}$. This is precisely the boundary-layer probability measure of \eqref{a:eq:ball-weak-scalar}. On a ball $B\FF_m\subset\FF_m$, so the same density also serves the augmented space. By contrast the trace-based uniform-volume leverage bound $|B_R|\max\kappa_m$ is of order $m^d$, since \eqref{a:eq:ball-trace-finite} attains its maximum at $r=R$. The corresponding Christoffel bound is $d_m$.

The ideal densities depend on the unknown Gram matrices. The following robust version specifies what an independently constructed density must provide.
\begin{proposition}[Sampling with a dominating density]\label{a:prop:surrogate-sampling}
If $q$ is a probability density with respect to volume, with $q(x)\ge \gamma k_W(x)/r$ almost everywhere for some $0<\gamma\le1$, then sampling from $q$ with weight $1/q$ gives \eqref{a:eq:field-sampling-embedding} with probability at least $1-\delta$ whenever
\[
 N\ge\frac{3r}{\gamma\eps^2}\log\frac{2r}{\delta}.
\]
In particular, if $c k_W\le\widehat k\le C k_W$ with $0<c\le C$, use $q=\widehat k/\int\widehat k$ and $\gamma=c/C$.
\end{proposition}
\begin{proof}
In the proof of Lemma~\ref{a:lem:field-sampling}, use $Y_i=E_W(x_i)^*E_W(x_i)/q(x_i)$. Its expectation is still the identity, and its largest eigenvalue is at most $r/\gamma$. The final assertion follows by integrating the upper bound on $\widehat k$.
\end{proof}

For $W=W_m$, this yields all residual conclusions with the same factor $1/\gamma$ in the sample bound. A comparable density for $\FF_m$ alone need not dominate the augmented density, especially close to an invariant domain where normalized residual fields need not be small. The geometric construction of such majorants, uniformly in degree, is a separate problem. The ball example does not prove a general distance-and-curvature formula.

\subsection{Riemannian and spectral sections}

The field-valued lemma applies with $dx$ replaced by $dV_g$ and with the pointwise metric in the Gram matrix. It therefore applies to the finite-dimensional harmonic filtrations of Chapter~\ref{ch:riemannian}, and to the Steklov sections of Section~\ref{a:sec:steklov-kernels}. For a space-form single-center filtration the dimension is $d_m$, and for a sum of $J$ such spaces it is at most $Jd_m$; the augmented dimension is at most twice the corresponding dimension. The same degree-dependent random bounds follow when the fields are well defined and square integrable. The Euclidean exact polynomial cubature count does not carry over automatically, whereas the finite-moment augmented cubature argument does. This extension is a finite-dimensional sampling statement and implies no new inverse rigidity in curved spaces.

% ============================================================================
% Part 7. Riemannian Geometry, Spectral Zeta Functions, and Determinants
% ============================================================================
\memoirpart{Riemannian Geometry, Spectral Zeta Functions, and Determinants}{%
On a Euclidean sphere the radius disappears from the eigenvalues
of the Neumann--Poincar\'e operator. On a geodesic sphere in a space
of nonzero constant curvature we ought to be able to detect the
radius. Before doing any computation, consider the equator of the
round sphere. Reflection interchanges the two hemispheres and leaves
each boundary point fixed. Every boundary value therefore has the
same Dirichlet energy on the two sides. Poincar\'e's quotient is
zero for every nonconstant boundary value.

This argument uses only the two harmonic extensions of the same
function. We take these extensions as our starting point on a
Riemannian manifold. The comparison of the resulting spectra raises
a question even for the simplest examples. How much of a spectrum
can one recover from its absolute values?

A hyperbolic disk and a Euclidean ellipse, suitably chosen, have
the same absolute spectral data. At each nonzero magnitude the disk
has two positive eigenvalues and the ellipse has one of each sign.
Thus even powers give the same traces, while odd powers distinguish
the two domains. This is one reason for keeping two series in the
theory of spectral zeta functions. The same distinction appears in
the zeros of the Fredholm determinant when we pass from an operator
to its absolute value.
}\label{part:curved}

% ============================================================================
% Chapter 17
% ============================================================================
\chapter{Harmonic Bergman Spaces and Spectral Geometry on Space Forms}
\chaptermark{Harmonic Fields on Space Forms}
\label{ch:riemannian}

Let us return to the construction of Chapter~\ref{ch:bergman}. We
extended a harmonic gradient by zero, projected the resulting field
onto the gradients in the ambient space, and restricted it back to
the domain. Each of these operations makes sense on a Riemannian
manifold once the ambient space of gradients has been specified.
We shall describe the resulting operator in terms of the two
Dirichlet-to-Neumann maps of the boundary. In this description the
role of the exterior problem, in particular its normalization at
infinity, will be explicit.

We are especially interested in what becomes of the spectrum of a
ball when we change the curvature of the ambient space. To this end
we consider the three simply connected space forms $\R^d$, $\mathbb H^d$
and $\Sph^d$ of curvature $0,-1$ and $1$, respectively. For background
on hyperbolic function theory we refer to \cite{h:Stoll2016}.

Imagine increasing the radius of a ball and following one angular
mode. In Euclidean space its eigenvalue stays fixed. In hyperbolic
space it tends to $1/2$. On the round sphere, increasing the
radius beyond $\pi/2$ amounts to interchanging the roles of the
smaller ball and its complement. The eigenvalue passes through
zero and changes sign. To see why, it is convenient to compare
the two energies before solving the radial equations.

Sections~\ref{sec:riem-realization} and~\ref{sec:riem-weyl}
give the operator and its signed Weyl laws. The Gauss equation
in dimension three shows just where the ambient curvature enters
the absolute critical trace. The calculations for individual
modes occupy Sections~\ref{sec:sf-balls}--\ref{sec:sph-spectrum}.

There is a further difficulty if we pose the inverse question
of Chapter~\ref{ch:rigidity}. In which sense is a harmonic
function on a curved space to have degree at most $L$? We shall
have to name a point as well as a degree. Our conclusions in
Sections~\ref{sec:sf-critical}--\ref{sec:sf-local} range from the
characterization of hemispheres by $K=0$ to local rigidity for
an invariant space based at a given point.
Section~\ref{sec:sf-table} compares the three geometries. The
spectral zeta functions are studied in Chapter~\ref{ch:zeta}.

\section{Realization by interior and exterior Dirichlet-to-Neumann operators}
\label{sec:riem-realization}
Let $(M^d,g)$ be a connected smooth Riemannian manifold, $d\ge2$, and let
$\Omega\Subset M$ be a connected smooth domain with connected boundary
$\Gamma$ and connected exterior $M\setminus\overline\Omega$. Write $\Delta_0=\delta d$ for the
nonnegative scalar Laplacian. Two ambient situations are allowed.
\begin{enumerate}[label=(\roman*)]
\item $M$ is closed. Then $G=\Delta_0^\dagger$ is the inverse on the
 orthogonal complement of the constants, extended by zero on constants.
\item $M$ is complete, noncompact, and the scalar Laplacian has a positive
 spectral gap, as on $\mathbb H^d$. Then $G$ is the positive inverse with
 the finite-energy normalization (the $L^2$ Green inverse, with zero data at infinity in the hyperbolic model).
\end{enumerate}
In both cases $P=dG\delta$ is the orthogonal projection of $L^2$ one-forms onto
the closure of exact forms $du$, $u\in C_c^\infty(M)$. Euclidean space, whose Laplacian has no positive spectral gap, is included
separately through the whole-space gradient projection $P_\nabla$ of
Chapter~\ref{ch:hodge}; its reduced boundary realization is the one already
proved in Chapter~\ref{ch:bergman}.

Define the space of harmonic gradients and the compressed projection
\[
 \mathcal G_g(\Omega)=\{du:u\in H^1(\Omega),\ \Delta_0u=0\},\qquad
 C=R_\Omega P E_\Omega|_{\mathcal G_g},\qquad K=\tfrac12 I-C,
\]
where $E_\Omega$ is extension by zero and $R_\Omega$ restriction. The space
is closed by the Poincar\'e inequality modulo constants. Let
$\Lambda_i,\Lambda_e$ be the interior and exterior Dirichlet-to-Neumann
(DtN) maps of $\Gamma$, each computed with the outward normal of its own
region, and put $T=\Lambda_i+\Lambda_e$. In case~(i) both DtN maps
annihilate constants, and inverses are taken on $L^2_0(\Gamma)$. In
case~(ii) the exterior extension is the finite-energy one with zero ideal
boundary values, so $\Lambda_e$ is positive on constants and $T$ is
invertible on all of $L^2(\Gamma)$.

It is helpful to test the convention on the boundary value $1$.
The interior extension costs no energy in either case. On a
closed manifold the exterior extension is also constant. In the
hyperbolic model the exterior extension has to go from one on
$\Gamma$ to zero at infinity, and this costs energy. This is
why a direction of zero total energy in the first case becomes
an equilibrium mode in the second.

\begin{theorem}[Dirichlet-to-Neumann realization of the Neumann--Poincar\'e operator]\label{thm:riem-realization}
The compression $C$ is a positive contraction of $\mathcal G_g(\Omega)$,
unitarily equivalent to $\Lambda_i^{1/2}T^{-1}\Lambda_i^{1/2}$ on
$L^2_0(\Gamma)$. The field operator $K$ is unitarily equivalent to the
symmetrized reduced NP operator
\begin{equation}\label{eq:riem-ktilde}
 \widetilde K=\tfrac12 I-T^{-1/2}\Lambda_iT^{-1/2},
\end{equation}
acting on $L^2_0(\Gamma)$ in case~(i) and on $(T^{1/2}1)^\perp$ in
case~(ii). In case~(ii) the removed direction carries the equilibrium eigenvalue $1/2$;
in case~(i) constants are quotiented out before forming $T^{-1}$.
\end{theorem}
\begin{proof}
Let $u$ be harmonic in $\Omega$ with boundary trace $f$. For every
smooth test function $\varphi$ of compact support in $M$ we have
\[
 \langle\delta(E_\Omega du),\varphi\rangle
 =\int_\Omega\langle du,d\varphi\rangle_g\,dV_g
 =\langle\Lambda_i f,\varphi|_\Gamma\rangle .
\]
Thus the source is supported on $\Gamma$ and has total mass zero.
Let $W=G\delta(E_\Omega du)$ and denote its common trace from the
two sides by $h$. To find $h$, integrate by parts separately in the
interior and exterior. Since each normal is outward for its own
region, the boundary terms add. Comparing with the preceding identity
gives
\[
 (\Lambda_i+\Lambda_e)h=\Lambda_i f.
\]
Consequently $C\,du=dW|_\Omega=d\mathcal P_iT^{-1}\Lambda_i f$,
where $\mathcal P_i$ denotes interior harmonic extension. In case~(i)
the trace $h$ is determined only up to a constant, which disappears
on differentiation.

As a compression of an orthogonal projection, $C$ is a positive
contraction. By Green's formula $\|du\|^2=\langle\Lambda_if,f\rangle$.
Thus $U_i=d\mathcal P_i\Lambda_i^{-1/2}$ is unitary from
$L^2_0(\Gamma)$ onto $\mathcal G_g(\Omega)$. Substitution in the
expression for $C\,du$ yields
\[
 U_i^*CU_i=\Lambda_i^{1/2}T^{-1}\Lambda_i^{1/2}=VV^*,
 \qquad V=\Lambda_i^{1/2}T^{-1/2}.
\]
We now interchange the factors, as in Chapter~\ref{ch:bergman}.
The polar decomposition of $V$ identifies $VV^*$ with $V^*V$
on the orthogonal complement of $\ker V$. To determine this kernel,
observe that $Vg=0$ precisely when $T^{-1/2}g$ is constant. In
case~(i) the only such element of the mean-zero space is zero. In
case~(ii) the kernel is spanned by $T^{1/2}1$. On this line
$\tfrac12I-V^*V$ acts as multiplication by $\tfrac12$. Removing the
line gives exactly the realization in \eqref{eq:riem-ktilde}.
\end{proof}

In Euclidean space $T^{-1}$ is the single-layer operator, the identity
$K^*=\frac12I-\Lambda_iT^{-1}$ is the interior jump relation, and
\eqref{eq:riem-ktilde} is the familiar symmetrization of the NP operator in
the single-layer energy (Theorem~\ref{h:thm:bergman-realization}). The formula shows
two facts that will recur. First, $K$ depends on the exterior metric through
$\Lambda_e$, not only on the intrinsic geometry of $\Omega$. Second, any
isometry interchanging $\Omega$ and its exterior forces $\Lambda_i=\Lambda_e$
and therefore $K=0$.

\section{Weyl asymptotics and the curvature-corrected critical trace}
\sectionmark{Weyl asymptotics and the critical trace}
\label{sec:riem-weyl}
Assume $d\ge3$ and put $m=d-1$. Let $A(X)=\nabla_X\nu$ be the shape operator
of $\Gamma$ for the outward normal, $\mathrm{II}$ its second fundamental form,
$H=m^{-1}\tr A$ the mean curvature, and
\[
 q(x,\theta)=\tr A(x)-\mathrm{II}_x(\theta^\sharp,\theta^\sharp),
 \qquad |\theta|=1,\quad q_\pm=\max(\pm q,0).
\]
This is the Euclidean symbol function of Chapter~\ref{ch:weyl}; for a
sphere of radius $\rho$ in $\mathbb R^d$ it equals $(m-1)/\rho$.

\begin{theorem}[Riemannian Weyl asymptotics for positive and negative eigenvalues]\label{thm:riem-weyl}
$\widetilde K$ is a selfadjoint pseudodifferential operator of order $-1$
with principal symbol
\[
 p_{-1}(x,\xi)=\frac{q(x,\xi/|\xi|)}{4|\xi|}.
\]
Its positive and negative eigenvalue counting functions satisfy
\begin{equation}\label{eq:riem-weyl}
 \lim_{t\downarrow0}t^mn_\pm(t)=D_\pm,\qquad
 D_\pm=\frac1{m(2\pi)^m4^m}\int_\Gamma\int_{S_x^*\Gamma}q_\pm^m\,d\theta\,dS_g.
\end{equation}
Consequently $K\in\mathfrak S_{m,\infty}\cap\bigcap_{p>m}\mathfrak S_p$,
$\Tr_\omega|K|^m=D_++D_-$ for every normalized Dixmier trace, and
$\lim_{p\downarrow m}(p-m)\Tr|K|^p=m(D_++D_-)$.
\end{theorem}
\begin{proof}
The sum and the difference of the two Dirichlet-to-Neumann maps
play different roles in the computation. The leading terms add in
$T$ and cancel in $\Lambda_e-\Lambda_i$, so in the latter we must
retain the next term.
On boundary half-densities both DtN maps have principal symbol $|\xi|$.
Their subprincipal symbols are $-q/2$ and $+q/2$ respectively, since reversing
the normal reverses the second fundamental form \cite{a:GKLP}. Thus $T$ has
symbol $2|\xi|$ modulo order $-1$, and
$\widetilde K=\frac12T^{-1/2}(\Lambda_e-\Lambda_i)T^{-1/2}$ has the displayed
principal symbol. The Birman--Solomyak law \cite{h:Ponge} gives
\eqref{eq:riem-weyl}. Order $-1$ and the Sobolev embedding give the ideal
membership. Since $s_j(K)^m=(D_++D_-)/j+o(1/j)$, the logarithmic means of
$\sum_{j\le N}s_j^m$ converge, which gives the Dixmier trace. The last limit
is proved exactly as Theorem~\ref{thm:iso-zeta}.
\end{proof}

\begin{theorem}[Ambient curvature correction in dimension three]
\label{thm:riem-curvature}
Let $d=3$, $A^\circ=A-HI$, and let $c_T(x)$ be the ambient sectional
curvature of the tangent plane $T_x\Gamma$. Then
\begin{align}
 \Tr_\omega|K|^2=D_++D_-
 &=\frac1{128\pi}\left(3\int_\Gamma H^2\,dS_g-2\pi\chi(\Gamma)
   +\int_\Gamma c_T\,dS_g\right)\notag\\
 &=\frac{\chi(\Gamma)}{32}-\frac1{64\pi}\int_\Gamma c_T\,dS_g
   +\frac3{256\pi}\int_\Gamma|A^\circ|^2\,dS_g.\label{eq:riem-curvature}
\end{align}
If $A\ge0$, then $D_-=0$ and the identities hold for $D_+$ alone.
\end{theorem}
\begin{proof}
With principal curvatures $\kappa_1,\kappa_2$, one has
$q=\kappa_1\sin^2\theta+\kappa_2\cos^2\theta$ and
$\int_0^{2\pi}q^2\,d\theta=\pi(3H^2-\det A)$. Since $q_+^2+q_-^2=q^2$,
\eqref{eq:riem-weyl} gives $D_++D_-=(128\pi)^{-1}\int(3H^2-\det A)$. The Gauss
equation $\det A=K_\Gamma-c_T$ and Gauss--Bonnet give the first line;
$H^2=\det A+|A^\circ|^2/2$ gives the second. If $A\ge0$ then $q\ge0$.
\end{proof}

\begin{corollary}[Fixed-area comparison in space forms]\label{cor:riem-spaceform}
Let the ambient space have constant curvature $c$, and let $\Gamma$ be a
topological two-sphere of area $a$. Then
\begin{equation}\label{eq:riem-spaceform}
 \Tr_\omega|K|^2\ge\frac1{16}-\frac{ca}{64\pi},
\end{equation}
with equality exactly when $\Gamma$ is totally umbilical, that is, a
geodesic sphere (in $\mathbb S^3$ the equator included). If $A\ge0$ the same
holds for $\Tr_\omega K_+^2$.
\end{corollary}
\begin{proof}
Put $\chi=2$ and $c_T=c$ in \eqref{eq:riem-curvature}. Equality means
$A^\circ=0$. By Codazzi the umbilicity factor is then constant. In the
standard models ($\mathbb R^3$, the hyperboloid in Minkowski space, or
$\mathbb S^3\subset\mathbb R^4$) the vector $\nu-Hx$ is constant along
$\Gamma$, so $\Gamma$ lies in a hyperplane section; by compactness and
connectedness it is a whole geodesic sphere. For a geodesic sphere of radius
$r$ the values $a=4\pi\sinh^2r$, $A=\coth r\,I$ (hyperbolic) and
$a=4\pi\sin^2r$, $A=\cot r\,I$ (spherical) give equality directly.
\end{proof}

For $c=0$ this is the sharp Euclidean bound $1/16$ of
Remark~\ref{rem:iso-critical-constants}. Negative curvature raises the
bound linearly in the area, positive curvature lowers it, and on the unit
sphere it reaches zero exactly at the equator, where indeed $K=0$
(Theorem~\ref{thm:sph-zero}).

\section{Geodesic balls in a space form}
\label{sec:sf-balls}
\topicmark{space-form-geodesic-ball-spectrum}
Fix $c\in\{0,-1,+1\}$ and let $M_c$ be $\mathbb R^d$, $\mathbb H^d$ or
$\mathbb S^d$. In geodesic polar coordinates $(r,\theta)$ about a point $o$,
\[
 g=dr^2+S(r)^2g_{\mathbb S^{d-1}},\qquad
 S(r)=r,\ \sinh r,\ \sin r,
\]
with $0<r<\infty$, except $0<r<\pi$ on the sphere. Throughout,
$\omega_j=|\mathbb S^j|$, $D=d-2$, and $\mu_\ell=\ell(\ell+D)$ is the
eigenvalue of $-\Delta_{\mathbb S^{d-1}}$ on the space $\mathscr H_\ell$ of
spherical harmonics of degree $\ell$, whose dimension is
\[
 h_{d,\ell}=\binom{\ell+d-1}{d-1}-\binom{\ell+d-3}{d-1}.
\]
The ambient Green kernels are radial functions of the distance $\rho=d_g(x,y)$:
\begin{equation}\label{eq:lob-green}
 G^{\mathbb R}(\rho)=\frac{\rho^{2-d}}{(d-2)\omega_{d-1}},\qquad
 G^{\mathbb H}(\rho)=\frac1{\omega_{d-1}}\int_\rho^\infty\frac{dt}{\sinh^{d-1}t},
\end{equation}
for $d\ge3$ in the Euclidean case, and the reduced spherical Green kernel
solves $-\Delta_gG^{\mathbb S}=\delta_y-|\mathbb S^d|^{-1}$. For instance
\[
 G^{\mathbb H}_2(\rho)=\frac1{2\pi}\log\coth\frac\rho2,\qquad
 G^{\mathbb H}_3(\rho)=\frac{\coth\rho-1}{4\pi}.
\]
The hyperbolic formula follows since its radial derivative is
$-1/(\omega_{d-1}\sinh^{d-1}\rho)$, so that the flux through every geodesic
sphere is one, and it vanishes at infinity.

\subsection{Radial modes and basepoint filtrations}
A harmonic function of the form $f(r)Y(\theta)$, $Y\in\mathscr H_\ell$,
satisfies the radial equation
\begin{equation}\label{eq:sf-ode}
 \mathscr D_\ell f=f''+(d-1)\frac{S'}Sf'-\frac{\mu_\ell}{S^2}f=0,
 \qquad\text{equivalently}\qquad
 (S^{d-1}f')'=\mu_\ell S^{d-3}f.
\end{equation}
Let $u_\ell$ be the solution regular at $o$, normalized by
$u_\ell(r)\sim r^\ell$. By the divergence form it is positive and increasing
on the whole radial range. Let $v_\ell$ be the positive solution regular at the
other end: the one tending to zero at infinity in $\mathbb R^d$ and
$\mathbb H^d$, and $v_\ell(r)=u_\ell(\pi-r)$ on the sphere.
In computing the exterior normal derivative at $r=R$ one has to
differentiate toward decreasing $r$. This accounts for the minus sign
in the second logarithmic derivative below.
For a ball of radius $R$ the interior and exterior DtN eigenvalues on degree
$\ell$ are
\[
 a_\ell(R)=\frac{u_\ell'(R)}{u_\ell(R)},\qquad
 b_\ell(R)=-\frac{v_\ell'(R)}{v_\ell(R)}.
\]
In Euclidean space $u_\ell=r^\ell$, $v_\ell=r^{2-d-\ell}$, $a_\ell=\ell/R$ and
$b_\ell=(\ell+D)/R$. In $\mathbb H^2$ one checks directly that
$u_\ell=2^\ell\tanh^\ell(r/2)$.

\begin{definition}[Basepoint harmonic filtration]\label{def:sf-filtration}
For $o\in M_c$, put $H_{\ell,k}=u_\ell(r)Y_{\ell,k}(\theta)$, where
$Y_{\ell,k}$ is an orthonormal basis of $\mathscr H_\ell$, and for a domain
$\Omega$ (on the sphere with $-o\notin\overline\Omega$) let
\[
 \mathcal F_{o,L}(\Omega)=\operatorname{span}_{\mathbb R}
 \{dH_{\ell,k}|_\Omega:\ 1\le\ell\le L\}.
\]
\end{definition}
The functions $H_{\ell,k}$ are harmonic on $\mathbb R^d$ and $\mathbb H^d$,
and on $\mathbb S^d\setminus\{-o\}$. In Euclidean space they are the
homogeneous harmonic polynomials centered at $o$, and
$\mathcal F_{o,L}=\mathcal F_L$ is the polynomial filtration of
Chapter~\ref{ch:fischer}, which does not depend on $o$. In the curved space
forms the filtration genuinely depends on $o$; it is covariant under
isometries and invariant under the isotropy group of $o$. Its dimension is
\[
 N_{d,L}=\sum_{\ell=1}^Lh_{d,\ell}=\binom{L+d}d-\binom{L+d-2}d-1,
\]
since a combination with zero differential on $\Omega$ is constant there,
hence everywhere by unique continuation, and spherical orthogonality on a
small sphere about $o$ forces zero coefficients.

\subsection{The ball spectrum}
Consider a spherical harmonic $Y$ of degree $\ell\ge1$ as
boundary value on the geodesic sphere of radius $R$. Rotational
symmetry reduces the two Dirichlet-to-Neumann maps on its space
to scalar multiplication. Thus the two energies are respectively
$a_\ell(R)\|Y\|^2$ and $b_\ell(R)\|Y\|^2$, with the same norm
on the geodesic sphere. This common factor cancels in
Poincar\'e's quotient. We give two expressions for the result,
the second requiring only the regular interior solution.

\begin{theorem}[Ball spectrum in a space form]\label{thm:lob-ball}
\label{thm:sf-ball}
Let $B_R=B_R(o)$, with $R<\pi$ on the sphere. The reduced NP operator of
$B_R$ is diagonal on the subspaces of fixed spherical harmonic degree $d\mathcal H_\ell=\{d(u_\ell Y):
Y\in\mathscr H_\ell\}$, $\ell\ge1$, which are complete. Its eigenvalue on
the $\ell$-th block, of multiplicity $h_{d,\ell}$, is
\begin{equation}\label{eq:lob-eigenvalue}
 \lambda_\ell(R)=\frac{b_\ell(R)-a_\ell(R)}{2(b_\ell(R)+a_\ell(R))}.
\end{equation}
Equivalently, with $r_\infty=\infty$ (or $\pi$ on the sphere),
\begin{equation}\label{eq:lob-quadrature}
 \lambda_\ell(R)=\frac12-S(R)^{d-1}u_\ell(R)u_\ell'(R)\int_R^{r_\infty}
 \frac{dt}{S(t)^{d-1}u_\ell(t)^2}.
\end{equation}
Every level $\mathcal F_{o,L}(B_R)$ reduces $K$.
\end{theorem}
\begin{proof}
Both DtN maps of a geodesic sphere commute with the isotropy group of $o$,
so they act on $\mathscr H_\ell$ as the scalars $a_\ell,b_\ell$; both are
positive for $\ell\ge1$ by the energy identity. Hence $T^{-1/2}\Lambda_i
T^{-1/2}=a_\ell/(a_\ell+b_\ell)$ there, and \eqref{eq:riem-ktilde} gives
\eqref{eq:lob-eigenvalue}. The energy isometry $U_i$ of
Theorem~\ref{thm:riem-realization} maps $\mathscr H_\ell$ onto
$d\mathcal H_\ell$, and the spherical harmonics are complete.
It remains to express the eigenvalue in terms of the interior radial
solution alone. For this we construct an exterior solution from
$u_\ell$ and compute its logarithmic derivative at $R$.
For \eqref{eq:lob-quadrature}, reduction of order gives the second solution
$v=u_\ell I_\ell$, $I_\ell(r)=\int_r^{r_\infty}dt/(S^{d-1}u_\ell^2)$.
The integral converges: at infinity because $u_\ell$ is increasing and
$S^{1-d}u_\ell^{-2}$ is integrable, and at the antipode because $u_\ell(t)$ blows up like
$(\pi-t)^{-(\ell+D)}$. The function $v$ is positive and has the required behavior at
the far end (it decays at infinity, and behaves like $(\pi-r)^\ell$ at the
antipode), so $v$ is a multiple of $v_\ell$. Its logarithmic derivative
is $u_\ell'/u_\ell+I_\ell'/I_\ell$. The first term cancels when we add
the two normal derivatives. We obtain
\[
 a_\ell+b_\ell=-\frac{I_\ell'(R)}{I_\ell(R)}
 =\frac{1}{S(R)^{d-1}u_\ell(R)^2I_\ell(R)}.
\]
Substitution into $\lambda_\ell=\tfrac12-a_\ell/(a_\ell+b_\ell)$
proves \eqref{eq:lob-quadrature}.
\end{proof}

\begin{example}[The Euclidean ball]\label{ex:sf-euclid-ball}
For $c=0$, $d\ge3$, formula \eqref{eq:lob-eigenvalue} gives
$\lambda_\ell=D/(2(2\ell+D))$, independent of $R$; this is the spherical model
of Section~\ref{k:sec:sphere}. In the plane $\lambda_\ell=0$ for all $\ell$:
the reduced NP operator of a disk vanishes. The quadrature
\eqref{eq:lob-quadrature} reproduces both values, with
$I_\ell(R)=R^{-(2\ell+D)}/(2\ell+D)$.
\end{example}

\section{The hyperbolic plane}
\label{sec:hyp-plane}
\topicmark{hyperbolic-plane-bergman-correction}
In dimension two the Dirichlet integral and harmonicity are conformally
invariant. Let $\mathbb D$ carry the Poincar\'e metric
$4|dz|^2/(1-|z|^2)^2$ and let $\Omega\Subset\mathbb D$ be smooth and simply
connected. The space of harmonic gradients and its norm are the same for the
Euclidean and the hyperbolic metric, so the Euclidean operator $K_0$ of
Chapter~\ref{ch:planar} and the hyperbolic operator $K_h$ act on one Hilbert
space. Only the ambient Green function changes. Let $Q$ be the orthogonal
projection of $L^2(\mathbb D;\mathbb R^2)$ onto $\mathcal G(\mathbb D)$.

\begin{theorem}[Hyperbolic comparison and area trace]\label{thm:hyp-area}
On $\mathcal G(\Omega)$,
\begin{equation}\label{eq:hyp-area}
 K_h=K_0+\tfrac12R_\Omega QE_\Omega,\qquad K_h\ge K_0.
\end{equation}
$K_h$ is trace class, indeed in every $\mathfrak S_p$, $p>0$, and
\[
 \Tr K_h=\frac{\operatorname{Area}_h(\Omega)}{4\pi}.
\]
\end{theorem}
\begin{proof}
Although the Dirichlet integral in two dimensions is conformally
invariant, the two Green functions satisfy different conditions at
the outer boundary of the disk. We compute the contribution of their
difference to the compressed projection.
The Euclidean Green function and the hyperbolic one with zero ideal boundary
values are
\[
 G_0(z,w)=-\frac1{2\pi}\log|z-w|,\qquad
 G_h(z,w)=G_0(z,w)+\frac1{2\pi}\log|1-z\bar w|.
\]
In the common energy metric the kernel of the gradient projection is the
mixed real gradient $\nabla_z\nabla_w^{\mathsf T}$ of the Green function.
Since $-\log|1-z\bar w|=\sum_{n\ge1}\operatorname{Re}(z^n\bar w^n)/n$ and
$\{\nabla\operatorname{Re}z^n,\nabla\operatorname{Im}z^n\}/\sqrt{\pi n}$ is an
orthonormal basis of $\mathcal G(\mathbb D)$, the mixed gradient of
$G_0-G_h$ is one half of the reproducing kernel of $\mathcal G(\mathbb D)$.
This proves \eqref{eq:hyp-area}. The correction has a smooth kernel on
$\overline\Omega\times\overline\Omega$, and $K_0$ is smoothing
(Section~\ref{a:sec:planar}). The planar symmetry of
Lemma~\ref{k:lem:planar-sym} gives $\Tr K_0=0$. The diagonal trace of the
kernel of $Q$ is $\sum_n2n^2|z|^{2n-2}/(\pi n)=2/(\pi(1-|z|^2)^2)$; integrating
one half of it over $\Omega$ gives $\int_\Omega dA/(\pi(1-|z|^2)^2)=
\operatorname{Area}_h(\Omega)/(4\pi)$.
\end{proof}
In the upper half-plane with metric $|dz|^2/y^2$ the same Green function reads
$G_h=(2\pi)^{-1}\log|(z-\bar w)/(z-w)|=(2\pi)^{-1}\log\coth(d_h/2)$, in
agreement with \eqref{eq:lob-green}, and $\Tr K_h=(4\pi)^{-1}\int_\Omega
y^{-2}\,dx\,dy$. The correction kernel is the classical Schiffer--Bergman
comparison kernel \cite{h:Schiffer1981,h:SchippersStaubachSurvey}.

\begin{theorem}[Geodesic disk spectrum]\label{thm:hyp-disk}
For the geodesic disk of radius $R$, put $r=\tanh(R/2)$. The reduced field
spectrum is
\[
 \lambda_n=\tfrac12r^{2n},\qquad n=1,2,\ldots,\qquad\text{each of multiplicity two}.
\]
Hence $\sum_{j\le2L}\lambda_j=r^2(1-r^{2L})/(1-r^2)$,
$\Tr|K_h|^s=2^{1-s}r^{2s}/(1-r^{2s})$ for $s>0$, and
$\operatorname{Area}_h=4\pi r^2/(1-r^2)=4\pi\Tr K_h$.
\end{theorem}
\begin{proof}
Center the disk at $0$, so $\Omega=r\mathbb D$. The Euclidean operator $K_0$
of a disk vanishes. The normalized real ambient fields $\nabla\operatorname{Re}z^n/\sqrt{\pi n}$
and $\nabla\operatorname{Im}z^n/\sqrt{\pi n}$, restricted to $r\mathbb D$,
each have squared norm $r^{2n}$; these restricted modes are orthogonal and complete. Equation~\eqref{eq:hyp-area} gives the
eigenvalues. (Alternatively, $u_n=2^n\tanh^n(r/2)$ in \eqref{eq:lob-quadrature}
gives $\lambda_n=\frac12\tanh^{2n}(R/2)$ directly.)
\end{proof}

\begin{theorem}[Rigidity under invariance at a fixed degree in the hyperbolic plane]\label{thm:hyp-rigidity}
Let $\Omega\Subset\mathbb H^2$ be a simply connected smooth domain,
$p\in\mathbb H^2$ and $L\ge1$. Then $K_h\mathcal F_{p,L}\subseteq
\mathcal F_{p,L}$ if and only if $\Omega$ is a geodesic disk centered at $p$.
\end{theorem}
\begin{proof}
Use the disk coordinate in which $p=0$. Then $u_\ell(r)Y(\theta)$ ranges over
$\operatorname{Re}z^\ell$ and $\operatorname{Im}z^\ell$, and under the
isometry $\nabla u\mapsto u_x-iu_y$ of Chapter~\ref{ch:planar} the level
$\mathcal F_{p,L}$ becomes the space of holomorphic polynomials of degree at
most $L-1$. There $K_0$ is antilinear, while the correction in
\eqref{eq:hyp-area} is complex linear: it is one half of the Bergman
projection of $\mathbb D$ applied to the zero extension, restricted to
$\Omega$. If $K_h$ preserves the polynomial space, then so do both parts
(apply $K_h$ to $f$ and $if$). Projecting $z^j1_\Omega$ to the polynomials
then yields
\[
 \int_\Omega z^n\bar z^j\,dA(z)=0,\qquad n\ge L,\quad 0\le j<L.
\]
For such $j$ consider the Cauchy transform
$C_j(w)=\pi^{-1}\int_\Omega\bar z^j(w-z)^{-1}dA(z)$. Its expansion at
infinity terminates at $w^{-L}$, so in the connected exterior $C_j$ equals a
rational function $R_j$ with a pole of order at most $L$ at $0$. For $j=0$ the
coefficient of $w^{-1}$ is $|\Omega|/\pi\ne0$; continuity of $C_0$ and its
holomorphy outside $\overline\Omega$ force $0\in\Omega$. Inside,
$\partial_{\bar w}C_j=\bar w^j$, so $H_j=C_j-\bar w^{j+1}/(j+1)$ is holomorphic
in $\Omega$ and continuous up to $\Gamma$. The meromorphic function
$S=R_0-H_0$ has its only possible pole at $0$ and equals $\bar w$ on $\Gamma$.
The function $L(R_{L-1}-H_{L-1})$ has the same boundary values as $S^L$; their
difference times $w^{L^2}$ is holomorphic and vanishes on $\Gamma$, hence
vanishes. So $S^L$ has a pole of order at most $L$ and $S$ at most a simple
pole. The pole is present, since otherwise
$\int_\Gamma\bar w\,dw=2i|\Omega|$ would vanish. If $\phi:\mathbb D\to\Omega$ is
the Riemann map with $\phi(0)=0$, then $S\circ\phi$ has only a simple pole at
$0$ and equals $\overline\phi$ on the circle. Hence the Taylor coefficients of
$\phi$ of order at least two vanish, $\phi(w)=aw$, and $\Omega$ is a centered
disk. The converse is Theorem~\ref{thm:hyp-disk}.
\end{proof}
The theorem is the exact analogue of the planar case of
Theorem~\ref{thm:single-level}, with one difference: in the Euclidean plane the
invariant domains are the ellipses, in the hyperbolic plane only the disks
centered at the basepoint.

\section{Geodesic balls in hyperbolic space}
\label{sec:lobachevsky-spectrum}
\topicmark{hyperbolic-space-geodesic-ball-spectrum}
Let $d\ge3$, $M=\mathbb H^d$, and write $\lambda_\ell^{(d)}(R)$ for the
eigenvalues of Theorem~\ref{thm:sf-ball}.

\begin{proposition}[Legendre representation in dimension three]
\label{prop:lob-legendre}
\topicmark{legendre-functions-hyperbolic-np-spectrum}
Let $d=3$, $t=\coth R>1$, and let $P_\ell,Q_\ell$ be the Legendre functions on
$(1,\infty)$ with $P_\ell(1)=1$ and $Q_0(t)=\frac12\log\frac{t+1}{t-1}$. Then
\begin{equation}\label{eq:lob-legendre}
 \lambda_\ell^{(3)}(R)=-\frac{t^2-1}2\,\frac d{dt}\bigl(P_\ell(t)Q_\ell(t)\bigr).
\end{equation}
In particular, with multiplicity three,
\begin{equation}\label{eq:lob-lambda1}
 \lambda_1^{(3)}(R)=\frac12+\frac{1-R\coth R}{\sinh^2R}.
\end{equation}
\end{proposition}
\begin{proof}
The substitution $t=\coth r$ transforms \eqref{eq:sf-ode} into
$(t^2-1)f_{tt}=\ell(\ell+1)f$. If $y$ solves Legendre's equation, then
$g=(t^2-1)y'$ satisfies $g'=\ell(\ell+1)y$ and hence this equation. Thus
$u_\ell\propto-(t^2-1)Q_\ell'$, regular at the center ($t\to\infty$), and
$v_\ell\propto(t^2-1)P_\ell'$, decaying at infinity ($t\downarrow1$). Since
$dt/dr=-(t^2-1)$,
\[
 a_\ell=-\ell(\ell+1)\frac{Q_\ell}{Q_\ell'},\qquad
 b_\ell=\ell(\ell+1)\frac{P_\ell}{P_\ell'},\qquad
 P_\ell Q_\ell'-P_\ell'Q_\ell=-\frac1{t^2-1}
\]
(the last is the Legendre Wronskian \cite[Ch.~II]{h:Hobson1931}). Then
$a_\ell+b_\ell=-\ell(\ell+1)/((t^2-1)P_\ell'Q_\ell')$ and
$b_\ell-a_\ell=\ell(\ell+1)(P_\ell Q_\ell)'/(P_\ell'Q_\ell')$, which gives
\eqref{eq:lob-legendre}. With $P_1=t$, $Q_1=t\operatorname{arccoth}t-1$ and
$\operatorname{arccoth}(\coth R)=R$ one obtains \eqref{eq:lob-lambda1}.
\end{proof}
For instance $\lambda_1^{(3)}(R)=\frac16+\frac{2R^2}{15}+O(R^4)$ as
$R\downarrow0$: the Euclidean value with a positive curvature correction.

\begin{theorem}[Comparison with the Euclidean ball]\label{thm:lob-comparison}
For $d\ge3$, $\ell\ge1$, $R>0$,
\[
 \frac{d-2}{2(2\ell+d-2)}<\lambda_\ell^{(d)}(R)<\frac12,
\]
each $\lambda_\ell^{(d)}$ is strictly increasing in $R$, and
\[
 \lim_{R\downarrow0}\lambda_\ell^{(d)}(R)=\frac{d-2}{2(2\ell+d-2)},\qquad
 \lim_{R\to\infty}\lambda_\ell^{(d)}(R)=\frac12.
\]
\end{theorem}
\begin{proof}
We choose a variable in which the Euclidean comparison solutions
are exponentials. Put $s=\log\tanh(r/2)$. Since $ds/dr=1/\sinh r$,
multiplying \eqref{eq:sf-ode} by $\sinh^2r$ gives
$\mathcal Lf=f_{ss}+D\cosh r\,f_s-\mu_\ell f=0$.
Normalize $u_\ell,v_\ell$ to equal one at $R$, and put $s_R=\log\tanh(R/2)$.

\emph{Strict bounds.} The function $w_i=e^{\ell(s-s_R)}$ satisfies
$\mathcal Lw_i=D\ell(\cosh r-1)w_i\ge0$ and vanishes at $s=-\infty$. Since
$\mathcal L$ has a negative zeroth-order coefficient, the maximum principle
gives $w_i\le u_\ell$ on $(-\infty,s_R]$, hence $\sinh R\,a_\ell\le\ell$.
Similarly $w_e=e^{-(\ell+D)(s-s_R)}$ satisfies
$\mathcal Lw_e=-D(\ell+D)(\cosh r-1)w_e\le0$, has a positive limit at $s=0$
($r=\infty$), where $v_\ell\to0$; the maximum principle and the boundary
point lemma give $\sinh R\,b_\ell>\ell+D$. Since \eqref{eq:lob-eigenvalue}
increases with $b_\ell$ and decreases with $a_\ell$, the lower bound follows;
the upper bound is $a_\ell>0$.

\emph{Monotonicity.} Put $A=\sinh r\,u_\ell'/u_\ell$ and
$B=-\sinh r\,v_\ell'/v_\ell$, so that $b_\ell/a_\ell=B/A$ at $r=R$. In the
variable $s$ they satisfy the Riccati equations
\begin{equation}\label{eq:lob-riccati}
 A_s=\mu_\ell-A^2-D\cosh r\,A,\qquad B_s=B^2-D\cosh r\,B-\mu_\ell.
\end{equation}
Differentiating the first, $w=A_s$ satisfies
$w_s+(2A+D\cosh r)w=-D\sinh^2r\,A<0$ with $w\to0$ at $s=-\infty$, so $A_s<0$.
Let $\beta=\frac12(D\cosh r+(D^2\cosh^2r+4\mu_\ell)^{1/2})$, the positive zero of
the right side of the $B$ equation; $\beta$ increases with $r$. Since
$b_\ell\to d-1$ at infinity (the decaying indicial root), $B\sim(d-1)\sinh r
>\beta$ for large $r$; at any zero of $B-\beta$ its derivative is
$-\beta_s<0$, so $B>\beta$ throughout and $B_s>0$. Thus $B/A$, hence
$\lambda_\ell^{(d)}$, increases strictly.

\emph{Limits.} As $R\downarrow0$, $u_\ell\sim r^\ell$ gives $a_\ell\sim\ell/R$
and $I_\ell(R)\sim R^{-(2\ell+D)}/(2\ell+D)$ in \eqref{eq:lob-quadrature},
which yields the Euclidean value. As $R\to\infty$, $a_\ell\le\ell/\sinh R\to0$,
while comparison with the supersolution $e^{-(d-1)(r-R)}$ (its residual
divided by itself is $(d-1)^2(1-\coth r)-\mu_\ell/\sinh^2r\le0$) gives
$b_\ell\ge d-1$; hence $\lambda_\ell^{(d)}\to\frac12$.
\end{proof}

\begin{corollary}[Strict Euclidean endpoint comparison]
\label{cor:lob-endpoint}
For every $L\ge1$ and $R>0$,
\[
 \sum_{j=1}^{N_{d,L}}\lambda_j^+(K_{B_R,h})>\sum_{\ell=1}^Lh_{d,\ell}
 \frac{d-2}{2(2\ell+d-2)}=B_{d,L},
\]
the Euclidean Ky Fan bound of Chapter~\ref{ch:kyfan}; for $d=3$ the right side is $L/2$.
\end{corollary}
\begin{proof}
$\mathcal F_{o,L}$ reduces $K$ (Theorem~\ref{thm:sf-ball}); apply the Ky Fan
maximum principle to it and Theorem~\ref{thm:lob-comparison} on each block.
\end{proof}

\section{Geodesic balls in the sphere}
\label{sec:sph-spectrum}
\topicmark{spherical-space-geodesic-ball-spectrum}
\topicmark{hemisphere-vanishing-np-operator}
Let $d\ge3$ and $M=\mathbb S^d$, with the reduced Green inverse. Here
$v_\ell(r)=u_\ell(\pi-r)$, so $b_\ell(R)=a_\ell(\pi-R)$.

\begin{theorem}[Spherical ball spectrum]\label{thm:sph-spectrum}
For $0<R<\pi$,
\[
 \lambda_\ell(R)=\frac{a_\ell(\pi-R)-a_\ell(R)}{2(a_\ell(\pi-R)+a_\ell(R))},
 \qquad\text{multiplicity }h_{d,\ell}.
\]
Each $\lambda_\ell$ is strictly decreasing in $R$, and
\[
 \lambda_\ell(\pi-R)=-\lambda_\ell(R),\qquad
 \lim_{R\downarrow0}\lambda_\ell(R)=\frac D{2(2\ell+D)}=
 -\lim_{R\uparrow\pi}\lambda_\ell(R).
\]
In particular the spectrum is positive for $R<\pi/2$, zero for the hemisphere,
and negative for $R>\pi/2$.
\end{theorem}
\begin{proof}
The complement of a geodesic ball of radius $R$ is, up to its boundary,
the ball of radius $\pi-R$ centered at the antipodal point. Thus
$b_\ell(R)=a_\ell(\pi-R)$. Substitution in \eqref{eq:lob-eigenvalue}
gives the formula. Interchanging $R$ and $\pi-R$ reverses the sign
of the numerator and leaves the denominator unchanged. In particular
$\lambda_\ell(\pi/2)=0$.

To establish monotonicity, put $s=\log\tan(r/2)$, so $dr/ds=\sin r$,
and let $c=\cos r$. With $A=\sin r\,u_\ell'/u_\ell$ we have
\begin{equation}\label{eq:sph-riccati}
 A_s=\mu_\ell-A^2-DcA,\qquad B(r)=A(\pi-r).
\end{equation}
For $w=A_s$ one finds $w_s+(2A+Dc)w=D\sin^2r\,A>0$ with $w\to0$ at
$s=-\infty$, so $A_s>0$. Hence $B/A$ is strictly decreasing, and so is
$\lambda_\ell$. The endpoint limits follow from the Frobenius exponents
$\ell$ and $-(\ell+D)$ at the two poles; the singular coefficient of $u_\ell$
at the antipode is nonzero, since otherwise $u_\ell Y$ would be a nonconstant
harmonic function on the whole sphere.
\end{proof}

For $d=3$, $t=\cot r$ transforms \eqref{eq:sf-ode} into
$(1+t^2)f_{tt}=\ell(\ell+1)f$. For $\ell=1$ the regular solution is
$U(t)=(1+t^2)\operatorname{arccot}t-t$, with $\operatorname{arccot}$ valued in
$(0,\pi)$; the exterior solution is $V(t)=U(-t)=\pi(1+t^2)-U(t)$. This gives
\begin{equation}\label{eq:sph-lambda1}
 \lambda_1^{(3)}(R)=\frac12-\frac{1-R\cot R}\pi
 \left(\frac{\pi-R}{\sin^2R}+\cot R\right),
\end{equation}
with multiplicity three. Near $R=0$ it equals
$\frac16-\frac{2R^2}{15}+\frac{2R^3}{9\pi}+O(R^4)$. The quadratic term is the
hyperbolic one with the opposite sign; the cubic term, which has no hyperbolic
counterpart, comes from the compact exterior.

In dimension two the sphere is conformally the plane. Under stereographic
projection with metric $4|dz|^2/(1+|z|^2)^2$ the reduced Green function is
\[
 G(z,w)=-\frac1{2\pi}\log|z-w|+\frac1{4\pi}\log(1+|z|^2)+\frac1{4\pi}
 \log(1+|w|^2)+C_0,
\]
and the one-variable terms disappear in the mixed derivative. Hence the
spherical field operator of a domain equals the Euclidean planar operator of
its stereographic image. In particular every spherical cap has $K=0$, and the
Schiffer--Faber--Grunsky theory of Chapter~\ref{ch:planar} applies verbatim.

\begin{theorem}[Zero-operator rigidity]\label{thm:sph-zero}
Let $d\ge3$ and let $\Omega\subset\mathbb S^d$ be a smooth connected domain
with connected boundary. Then $K=0$ if and only if $\Omega$ is a hemisphere.
\end{theorem}
\begin{proof}
The reflection in the equator exchanges a hemisphere and its complement, so
$\Lambda_i=\Lambda_e$ and $K=0$. Conversely, if $K=0$ the principal symbol of
Theorem~\ref{thm:riem-weyl} vanishes. In the principal direction $e_j$,
$q=\sum_i\kappa_i-\kappa_j=0$; summing over $j$ gives $(d-2)\sum_i\kappa_i=0$,
hence every $\kappa_j=0$. A closed connected totally geodesic hypersurface of
the round sphere is a great sphere, and its complementary domains are
hemispheres.
\end{proof}
The same argument shows that $K\ne0$ for every smooth domain in
$\mathbb R^d$ or $\mathbb H^d$, $d\ge3$, since these spaces contain no closed
totally geodesic hypersurfaces. The theorem also shows that every positive lower bound for Ky Fan sums on the sphere
must depend on the geometry, as in \eqref{eq:riem-spaceform}.

\section{Isoperimetric inequalities for critical traces}
\label{sec:sf-critical}
\topicmark{dixmier-trace-hyperbolic-isoperimetric-inequality}
\topicmark{horospherical-convexity}
In dimension three Corollary~\ref{cor:riem-spaceform} gives a sharp critical
trace inequality in every space form. In hyperbolic space it extends to all
dimensions under a convexity hypothesis. Let $d\ge3$, $m=d-1$, let
$\Omega\Subset\mathbb H^d$ have smooth connected boundary $\Gamma$ of area $a$,
and call $\Gamma$ \emph{horospherically convex} if all its principal curvatures
satisfy $\kappa_i\ge1$. Put
\[
 C_d=\frac{\omega_{m-1}\omega_m}{m(2\pi)^m}\left(\frac{m-1}4\right)^m
 =\frac2{m!}\left(\frac{m-1}4\right)^m,
\]
which is the Euclidean sharp constant $D_{\mathrm{sph}}$ of
Lemma~\ref{lem:iso-absolute-weyl}.

\begin{theorem}[Sharp fixed-area critical trace inequality]
\label{thm:lob-critical}
For horospherically convex $\Gamma$,
\begin{equation}\label{eq:lob-critical}
 \Tr_\omega|K_h|^m=\Tr_\omega(K_h)_+^m\ge C_d
 \left[1+\left(\frac a{\omega_m}\right)^{2/m}\right]^{m/2},
\end{equation}
with equality if and only if $\Omega$ is a geodesic ball.
\end{theorem}
\begin{proof}
Under the curvature assumption, $q=\sum_i\kappa_i(1-\theta_i^2)$
is at least $m-1$ on the unit cosphere. Consequently $D_-=0$ and the
two critical traces agree. This conclusion concerns the leading
coefficient and by itself does not exclude negative eigenvalues.
As in the Euclidean proof, the spherical average of $q$ is $(m-1)H$.
Applying Jensen's inequality in \eqref{eq:riem-weyl} gives
$\Tr_\omega|K_h|^m\ge\frac{\omega_{m-1}}{m(2\pi)^m}(\frac{m-1}4)^m\int_\Gamma
H^m\,dS_g$. The hyperbolic Alexandrov--Fenchel inequality of Ge, Wang and Wu
\cite{h:GeWangWuAFII} gives $\int_\Gamma\sigma_2(\kappa)/\binom m2\ge
a+\omega_m^{2/m}a^{(m-2)/m}$ (for $m=2$ this is Gauss--Bonnet). With
Newton--Maclaurin $H^2\ge\sigma_2/\binom m2$ and H\"older's inequality,
\[
 \int_\Gamma H^m\,dS_g\ge a^{1-m/2}\Bigl(\int_\Gamma H^2\,dS_g\Bigr)^{m/2}
 \ge\omega_m\bigl[1+(a/\omega_m)^{2/m}\bigr]^{m/2}.
\]
A geodesic sphere ($\kappa_i=\coth R$, $a=\omega_m\sinh^mR$) gives equality in
every step. Conversely equality in Jensen forces $\Gamma$ to be umbilical, and
the argument of Corollary~\ref{cor:riem-spaceform} in the hyperboloid model
shows that a compact connected umbilical hypersurface is a geodesic sphere.
\end{proof}

The bounds in low dimensions are
\[
\begin{array}{c|c}
 d & \text{right side of \eqref{eq:lob-critical}}\\\hline
 3 & \frac1{16}\bigl(1+\frac a{4\pi}\bigr)\\[3pt]
 4 & \frac1{24}\bigl[1+(\frac a{2\pi^2})^{2/3}\bigr]^{3/2}\\[3pt]
 5 & \frac{27}{1024}\bigl[1+(\frac{3a}{8\pi^2})^{1/2}\bigr]^{2}
\end{array}
\]
and in $d=3$ the identity \eqref{eq:riem-curvature} sharpens the first line to
the exact remainder formula
$\Tr_\omega|K_h|^2=\frac1{16}+\frac a{64\pi}+\frac3{256\pi}\int_\Gamma|A^\circ|^2$,
valid for every embedded sphere.

\begin{corollary}[Asymptotic Ky Fan rigidity]\label{cor:lob-asymptotic}
\topicmark{ky-fan-inequalities-hyperbolic-asymptotic-rigidity}
Under the hypotheses of Theorem~\ref{thm:lob-critical}, let $B_R$ be the
geodesic ball with the same boundary area. Then
\[
 \lim_{N\to\infty}\frac{\sum_{j=1}^N\lambda_j^+(K_{\Omega,h})}
 {\sum_{j=1}^N\lambda_j^+(K_{B_R,h})}
 =\left(\frac{D_+(\Omega)}{D_+(B_R)}\right)^{1/m}\ge1,
\]
with equality if and only if $\Omega$ is a geodesic ball.
\end{corollary}
\begin{proof}
By \eqref{eq:riem-weyl}, $\lambda_j^+\sim(D_+/j)^{1/m}$ with $D_+>0$, whence
$\sum_{j\le N}\lambda_j^+\sim\frac m{m-1}D_+^{1/m}N^{1-1/m}$. Divide and apply
Theorem~\ref{thm:lob-critical}.
\end{proof}

\section{Moment identities and geometric rigidity}
\label{sec:spaceform-moments}
\topicmark{harmonic-filtration-nonlinear-moments}
Throughout this and the next section $M=\mathbb H^d$ or $\mathbb S^d$ with
$d\ge3$, and $\Omega$ is a smooth domain, star-shaped about $o$, with boundary
$r=\mathcal R(\theta)$; on the sphere also $\max\mathcal R<\pi$. The question
is the curved version of Theorem~\ref{thm:single-level}: which domains have an
invariant level $\mathcal F_{o,L}$? By Theorem~\ref{thm:sf-ball} the centered
balls do, and by Theorem~\ref{thm:sph-zero} so does every hemisphere containing
$o$. Put $A_\ell=Su_\ell'/u_\ell$ and $B_n=-Sv_n'/v_n$, and fix
$0<R_0<\min\mathcal R$.

For $L=1$ the lowest possible coupling between an input and
an excluded output has $\ell=1$ and $n=2$. The product of a
linear and a quadratic spherical harmonic splits into degrees
three and one. We shall meet precisely these two angular degrees
in the corresponding moment equations. For general $\ell$ and
$n$ we need the analogous decomposition with the gradients
included. We begin with this calculation on the unit sphere.

\begin{lemma}[Angular contraction]\label{lem:sf-angular}
Let $P\in\mathscr H_j$ and let $Y_{\ell,k}$ be a real orthonormal basis of
$\mathscr H_\ell$. If $|\ell-n|\le j\le\ell+n$ and $j\equiv\ell+n\pmod2$, put
$Q_k=\Pi_n(PY_{\ell,k})$. Then, for some $c_{\ell,n,j}>0$,
\[
 \sum_kY_{\ell,k}Q_k=c_{\ell,n,j}P,\qquad
 \sum_k\nabla Y_{\ell,k}\cdot\nabla Q_k=\frac{\mu_\ell+\mu_n-\mu_j}2
 c_{\ell,n,j}P.
\]
\end{lemma}
\begin{proof}
The map $P\mapsto\sum_kY_{\ell,k}\Pi_n(PY_{\ell,k})$ is rotation equivariant,
hence a scalar on the irreducible space $\mathscr H_j$; pairing with $P$ shows
the scalar is $\sum_k\|Q_k\|^2/\|P\|^2>0$, because $\mathscr H_\ell\cdot
\mathscr H_n$ contains $\mathscr H_j$ for these degrees \cite{h:DaiXu2013}.
Applying $\Delta_{\mathbb S^{d-1}}$ to the first identity and using
$\Delta(fg)=f\Delta g+g\Delta f+2\nabla f\cdot\nabla g$ gives the second.
\end{proof}

For $P\in\mathscr H_j$ define the moment functional
\begin{equation}\label{eq:sf-M}
 \mathcal M_{j,P}[f]=\frac12\int_{\mathbb S^{d-1}}P(\theta)
 \int_{R_0}^{\mathcal R(\theta)}\mathscr D_jf(r)\,S(r)^{d-1}\,dr\,d\theta.
\end{equation}

\begin{theorem}[Exact moment characterization]\label{thm:sf-moments}
$\mathcal F_{o,L}$ is invariant under $K$ if and only if
\begin{equation}\label{eq:sf-moments}
 \begin{gathered}
 \mathcal M_{j,P}[u_\ell v_n]=0\quad\text{for}\quad1\le\ell\le L<n,\\
 |\ell-n|\le j\le\ell+n,\quad j\equiv\ell+n\ (\mathrm{mod}\ 2),\quad
 P\in\mathscr H_j.
 \end{gathered}
\end{equation}
Equivalently $\Pi_j[\mathcal W_{\ell,n,j}(\mathcal R)]=0$ for the same indices,
where $\mathcal W_{\ell,n,j}$ is any primitive of
\begin{equation}\label{eq:sf-weight}
 \mathcal W_{\ell,n,j}'=S^{d-3}u_\ell v_n\Bigl[\frac{\mu_\ell+\mu_n-\mu_j}2
 -A_\ell B_n\Bigr].
\end{equation}
\end{theorem}
\begin{proof}
We fix an input degree $\ell\le L$ and ask whether any output of
degree $n>L$ can occur. It suffices to answer this question on a small
ball about $o$. Indeed, if there the potential agrees up to a constant
with a linear combination of the allowed modes, the same equality
holds throughout the connected domain by unique continuation.

For $H=u_\ell Y$ the potential $W_H=G\delta(E_\Omega dH)$ satisfies
$K\,dH=\frac12dH-dW_H$ in $\Omega$. Split $\Omega$ into $B_{R_0}$ and the
shell. The ball contributes a potential of degree $\ell$ by isotropy. For $x$
in the ball the shell contribution is obtained from the separated expansion of
the Green kernel, a sum of $u_n(r_x)v_n(r_y)Y_{n,k}(\theta_x)Y_{n,k}(\theta_y)$
with nonzero Wronskian constants. After differentiation in $y$ and integration
by parts in the shell, the output coefficient of degree $n>L$ vanishes exactly
when the shell integral of
$u_\ell'v_n'Y_\ell Y_n+S^{-2}u_\ell v_n\nabla Y_\ell\cdot\nabla Y_n$ against
$S^{d-1}dr\,d\theta$ vanishes for all $Y_\ell\in\mathscr H_\ell$,
$Y_n\in\mathscr H_n$. Decomposing the angular product with
Lemma~\ref{lem:sf-angular} and using
$\frac12\mathscr D_j(u_\ell v_n)=u_\ell'v_n'+\frac{\mu_\ell+\mu_n-\mu_j}{2S^2}
u_\ell v_n$ gives \eqref{eq:sf-moments}. If the high-degree output vanishes on
the small ball, unique continuation extends this to $\Omega$. Finally
$-u_\ell'v_n'=S^{-2}A_\ell B_nu_\ell v_n$ gives \eqref{eq:sf-weight}.
\end{proof}
For a centered ball the shell is empty and all moments vanish. The theorem
replaces the invariance problem by a nonlinear moment problem for the radial
function $\mathcal R$, with explicit weights built from the two radial modes.
The Euclidean polynomial structure that led to ellipsoids is absent: the
weights are generally nonpolynomial. The following results show how the
moment equations single out balls under additional hypotheses.

\section{Global rigidity theorems}
\label{sec:lob-global}
\topicmark{hyperbolic-space-first-level-rigidity}

\subsection{Hyperbolic space}
\begin{theorem}[Rigidity at degree one under reflection symmetry]
\label{thm:lob-reflection}
Let $\Omega\Subset\mathbb H^d$, $d\ge3$, be a smooth domain containing $o$ and
invariant under the reflections in the coordinate hyperplanes and under the
permutations of coordinates in normal coordinates at $o$. If
$\mathcal F_{o,1}$ is invariant, then $\Omega=B_R(o)$.
\end{theorem}
\begin{proof}
Let $H_i=u_1(r)\theta_i$, $1\le i\le d$. In the basis $dH_i$ a
coordinate reflection changes the sign of exactly one basis vector.
Since $C=\tfrac12 I-K$ commutes with every such reflection, all
off-diagonal entries of its restriction to the invariant first level
are zero. The permutations of the coordinates then show that all
diagonal entries coincide. Denote their common value by $c$.
We have $0<c<1$. Indeed, $C$ is injective on nonconstant
harmonic gradients, and $Cf=f$ would make $E_\Omega f$ an ambient gradient,
whose potential would have zero exterior energy. The interior potential is
$cH_i$ and the exterior potential $U_i=W^e_{H_i}/c$ satisfies $U_i=H_i$ and
$\partial_\nu U_i=-\gamma\partial_\nu H_i$ on $\Gamma$, $\gamma=(1-c)/c$,
and tends to zero at infinity. Let $R_-$ and $R_+$ be the least and greatest
distances from $o$ to $\Gamma$, and $k=u_1/v_1$, which is increasing. On the
exterior half-domain $\{\theta_i>0\}$ the maximum principle, oddness and decay
give
\[
 k(R_-)v_1\theta_i\le U_i\le k(R_+)v_1\theta_i.
\]
At a nearest boundary point with $\theta_i>0$ the normal is radial and the
lower bound is attained, so comparing normal derivatives gives
$\gamma\le b_1(R_-)/a_1(R_-)$. At a farthest point the upper bound gives
$\gamma\ge b_1(R_+)/a_1(R_+)$. Since $b_1/a_1$ increases strictly with the
radius (proof of Theorem~\ref{thm:lob-comparison}), $R_-=R_+$.
\end{proof}
The same proof works under a single reflection, provided a nearest and a
farthest boundary point can be chosen off the mirror.

\begin{theorem}[Klein ellipsoids in dimension three]\label{thm:lob-ellipsoid}
\topicmark{ellipsoid-klein-model}
Let $E=\{x:x^{\mathsf T}Ax+b\cdot x<1\}$, $A>0$, be an ellipsoid in the Klein
model of $\mathbb H^3$, compactly contained in the model ball and containing
$o=0$. Then $\mathcal F_{o,1}$ is invariant if and only if $b=0$ and
$A=aI$, that is, $E$ is a ball centered at $o$.
\end{theorem}
The proof rests on an explicit form of the moment weights.
Let $t=\coth r$, $T=\coth\mathcal R$, $p=t^2-1$ and
$U=t-p\operatorname{arccoth}t$; by Proposition~\ref{prop:lob-legendre}
one may take $u_1=U$ and $v_n=pP_n'$, with $U'=-2Q_1$ and
$(pP_n')'=n(n+1)P_n$ (primes are $t$ derivatives). For $L=1$ the moments of
Theorem~\ref{thm:sf-moments} with $n=j\pm1$ become $\Pi_j[M_j^\pm(T)]=0$, where
\[
 (M_j^-)'=2jQ_1P_{j-1}+UP_{j-1}'\ (j\ge3),\qquad
 (M_j^+)'=2(j+1)Q_1P_{j+1}-UP_{j+1}'\ (j\ge1).
\]
\begin{lemma}[Monotone Legendre weights]\label{lem:lob-monotone}
With $Q_2$ the second Legendre function of the second kind,
\[
 (M_j^-)'=2jQ_2P_j-pQ_2'P_j',\qquad (M_j^+)'=2(j+1)Q_2P_j+pQ_2'P_j'.
\]
The weight $\mathcal W_j=M_j^+$ for $j=1,2$ and $\mathcal W_j=M_j^-$ for $j\ge3$ has
$\mathcal W_j'>0$ on $(1,\infty)$, and invariance of $\mathcal F_{o,1}$ implies
$\Pi_j[\mathcal W_j(T)]=0$ for all $j\ge1$.
\end{lemma}
\begin{proof}
The identities follow from $2tQ_1-U=2Q_2$, $tU-2pQ_1=-pQ_2'$ and the Legendre
recurrences $P_{j-1}=tP_j-pP_j'/j$, $P_{j+1}=tP_j+pP_j'/(j+1)$,
$P_{j-1}'=tP_j'-jP_j$ and $P_{j+1}'=tP_j'+(j+1)P_j$ \cite{h:Hobson1931}. For
$j\ge3$, $Q_2>0>Q_2'$ and $P_j,P_j'>0$ give $\mathcal W_j'>0$. For $j=1,2$ expand
$Q_2=\sum_{k\ge1}c_kt^{-2k-1}$ with $c_k=2k/((2k+1)(2k+3))$, positive and
strictly decreasing; then
\begin{align*}
 (M_1^+)'&=c_1t^{-2}+\sum_{k\ge2}[(2k-1)(c_{k-1}-c_k)+2c_k]t^{-2k},\\
 (M_2^+)'&=6\sum_{k\ge2}(k-1)(c_{k-1}-c_k)t^{1-2k},
\end{align*}
both positive.
\end{proof}
\begin{proof}[Proof of Theorem~\ref{thm:lob-ellipsoid}]
We use two of the moment equations in succession. The first will
eliminate the linear part of the equation of the ellipsoid. Once
this is done, the second will show that its quadratic part is a
multiple of the identity.
In the Klein model $\coth r$ is the reciprocal Euclidean radius, so
\[
 T(\theta)=\tfrac12b\cdot\theta+\sqrt{\theta^{\mathsf T}A\theta
 +(b\cdot\theta)^2/4}=E(\theta)+Y_1(\theta),
\]
with $E$ even and $Y_1=\frac12b\cdot\theta$. Pairing antipodal points, the
degree-one moment equals $\frac12\int Y_1[\mathcal W_1(E+Y_1)-\mathcal W_1(E-Y_1)]$, which
is positive unless $Y_1=0$ because $\mathcal W_1$ is strictly increasing. Hence
$b=0$ and $T=\sqrt{a+Y_2}$ with $a=\tr A/3$ and $Y_2=\theta^{\mathsf T}(A-aI)
\theta\in\mathscr H_2$. Testing the degree-two moment against $Y_2$ and
subtracting the constant $\mathcal W_2(\sqrt a)$ gives
$\int Y_2[\mathcal W_2(\sqrt{a+Y_2})-\mathcal W_2(\sqrt a)]=0$, an integral of a
nonnegative function vanishing only where $Y_2=0$. So $A=aI$. The converse is
Theorem~\ref{thm:sf-ball}.
\end{proof}
In contrast with Euclidean space, where every ellipsoid has an invariant
first level, in hyperbolic space the round balls are the only invariant Klein
ellipsoids.

\subsection{The sphere}
\topicmark{rigidity-basepoint}
\begin{theorem}[Basepoint rigidity among spherical balls]
\label{thm:sph-center-ball}
Let $\Omega=B_R(p)\subset\mathbb S^d$, $d\ge3$, with $o\in\Omega$ and
$-o\notin\overline\Omega$. Then $\mathcal F_{o,L}$ is invariant for some
$L\ge1$ if and only if $p=o$ or $R=\pi/2$.
\end{theorem}
\begin{proof}
If $R=\pi/2$ then $K=0$; if $p=o$ use Theorem~\ref{thm:sf-ball}. Otherwise all
eigenvalues are nonzero (Theorem~\ref{thm:sph-spectrum}). A finite-dimensional
invariant subspace is spanned by eigenfields, each a finite sum of modes
centered at $p$ whose potentials extend harmonically to
$\mathbb S^d\setminus\{-p\}$. Every nonconstant element of $\mathcal F_{o,L}$
has a potential with a nonremovable singularity at $-o$ (otherwise it would be
harmonic on the whole sphere). By analytic continuation the two descriptions
are incompatible unless $p=o$.
\end{proof}

\section{Local rigidity near geodesic balls}
\label{sec:sf-local}
\topicmark{rigidity-local-harmonic-filtration}
The moment equations can be linearized at a centered ball. For a radial
perturbation $r=R+\rho(\theta)$ the derivative of the invariance condition is
computed from the transmission problem: the interior and exterior Eulerian
derivatives of the potential satisfy
\[
 \dot W_i-\dot W_e=-\rho\,u_\ell'Y_\ell,\qquad
 \partial_r\dot W_i-\partial_r\dot W_e=\frac{u_\ell}{S^2}
 \bigl(\mu_\ell\rho Y_\ell-\nabla\rho\cdot\nabla Y_\ell\bigr).
\]
Eliminating the exterior part with its DtN eigenvalue and applying
Lemma~\ref{lem:sf-angular} gives:

\begin{lemma}[Linearized moment obstruction]\label{lem:sf-linear}
If $\rho=\rho_j\in\mathscr H_j$ lies in the kernel of the linearized
invariance condition at $B_R(o)$, then
\begin{equation}\label{eq:sf-linear}
 \Bigl[A_\ell B_n-\frac{\mu_\ell+\mu_n-\mu_j}2\Bigr]\Pi_n(\rho_jY_\ell)=0,
 \qquad\ell\le L<n,\ Y_\ell\in\mathscr H_\ell.
\end{equation}
The kernel is rotation invariant, so each harmonic component of a kernel
element lies in the kernel.
\end{lemma}

We describe the analytic step linking the linearized moments to local
rigidity. For small $\rho\in C^{k,\alpha}(\mathbb S^{d-1})$, $k\ge3$, pull
the boundary back by the radial graph $\theta\mapsto(R+\rho(\theta),\theta)$.
For each basis input $H=u_\ell Y$, let $\Phi_H(\rho)$ be the trace of the
interior Green potential $W_H$, with its projection onto the span of the
pulled-back traces of $1$ and all $u_jY_{j,a}$ with $1\le j\le L$ subtracted.
Use the fixed spherical $L^2$ metric for this finite-dimensional projection.
Dirichlet uniqueness identifies $\Phi(\rho)=0$ (for every basis input)
with invariance. The finite-dimensional Gram matrix is invertible at the
ball and hence remains so for small $\rho$.
Pulling the transmission equations back by a diffeomorphism supported
in a collar of the boundary gives a smooth map $\Phi$ between the corresponding
$C^{k,\alpha}$ spaces (with normalization modulo constants in the spherical
case): the coefficients and the jump data depend smoothly on the graph,
and the elliptic transmission inverse depends smoothly on these data.
Outside the collar the exterior problem and its condition at the far end
are unchanged.

At the ball the motion of the traces of the low modes cancels the motion
of the trace of the unperturbed interior potential. Thus
$D\Phi_H(0)\rho$ is the boundary trace of $\dot W_i$ with modes of degrees
$0,\ldots,L$ removed. In the two jump equations above, write
$\Lambda_i,\Lambda_e$ for the DtN operators on the reference sphere and
$f=\dot W_i|_{r=R}$. Eliminating the exterior trace gives
\[
 (\Lambda_i+\Lambda_e)f
 =\frac{u_\ell}{S^2}(\mu_\ell\rho Y-\nabla\rho\cdot\nabla Y)
   -\Lambda_e(\rho\,u_\ell'Y).
\]
On the sphere the inverse of the left side is understood modulo constants.
The principal symbol of $D\Phi_H(0)$, in orthonormal tangential coordinates
on the reference boundary, is the order-zero scalar symbol
\[
 -\frac12\left(\partial_\nu H+
    i\frac{\langle\xi,\nabla_\Gamma H\rangle}{|\xi|}\right).
\]
In particular the degree-one inputs $H_i=u_1(r)\theta_i$ already give an
injectively elliptic system: the sum of the squares of the absolute values
of these symbols is bounded below by $(u_1'(R))^2/4>0$.
Indeed, the sum of the squares of the real parts alone is
$\tfrac14(u_1'(R))^2\sum_i\theta_i^2=\tfrac14(u_1'(R))^2$.
Finite-dimensional projections do not affect this symbol. Equivalently,
applying a tangential derivative to the trace residual gives a system
of order one.

For clarity, let $A_0=D\Phi(0)$ and let $P_0$ project onto its finite-dimensional
kernel. The normal operator $A_0^*A_0$ is elliptic of order zero, so
$A_0^*A_0+P_0$ is invertible and its inverse is bounded on the relevant
H\"older spaces; see the elliptic estimates in \cite{a:TaylorPDEII}.
The left inverse
$\mathcal L=(A_0^*A_0+P_0)^{-1}A_0^*$ satisfies
$\mathcal L A_0=I-P_0$. The implicit function theorem for
$\mathcal L\Phi=0$, restricted to the complement of $\ker A_0$, gives a unique
small correction as a smooth function of the kernel variables.
Every solution of $\Phi=0$ must have this correction. At this point
we have solved only the equation obtained after applying $\mathcal L$.
We must substitute the correction into the original equations to find
out which values of the kernel variables are permissible. First we
determine these variables by the following radial inequalities.

\begin{lemma}[Spherical radial inequalities]\label{lem:sph-two}
\label{lem:sph-one}
On $\mathbb S^d$, $d\ge3$, for $0<r<\pi$:
\begin{enumerate}[label=(\alph*)]
\item $A_\ell(r)B_{\ell+j}(r)>\ell(\ell+j+D)$ for all $\ell\ge1$, $j\ge2$;
\item $A_\ell(r)B_{\ell+1}(r)-\ell(\ell+1+D)$ has the sign of $r-\pi/2$, with a
 simple zero at $\pi/2$;
\item consequently the absolute eigenvalues of a nonhemispherical ball strictly
 decrease with the degree $\ell$.
\end{enumerate}
\end{lemma}
\begin{proof}
(a) For $j=2$ let $n=\ell+2$ and $C=\ell(n+D)/A_\ell$. Using
\eqref{eq:sph-riccati},
\[
 C_s-(C^2-DcC-\mu_n)=\frac{2(n+D)}{A_\ell^2}\bigl[(\ell+1)A_\ell^2+D\ell cA_\ell
 -\ell^2(\ell+D+1)\bigr].
\]
The bracket is positive: if $y_*>1$ is the positive root of
$(\ell+1)y^2+Dcy-(\ell+D+1)=0$, then $\ell y_*$ is a strict subsolution of the
$A_\ell$ equation with the same limit at the regular pole, so $A_\ell>\ell y_*$.
Hence $C$ is a strict subsolution of the $B_n$ equation; at the far pole
$B_n-C\to2D/(\ell+D)>0$, and $B_n-C$ can only cross zero downward, so
$B_n>C$. For general $j$, $Z=A_\ell/(\ell+D)$ satisfies
$(\partial_\ell Z)_s+[2(\ell+D)Z+Dc]\partial_\ell Z=1-Z^2>0$ with positive
initial value, so $A_\ell/(\ell+D)$, and by reflection $B_\ell/(\ell+D)$,
increase with $\ell$.

(b), (c) Treat $\mu=\ell(\ell+D)$ as a continuous parameter and put
$\alpha=\partial_\mu\log A_\ell$. Then
$\alpha_s=(\mu/A_\ell+A_\ell)\bigl((\mu+A_\ell^2)^{-1}-\alpha\bigr)$, which
gives $\alpha>(\mu+A_\ell^2)^{-1}$ and $\alpha_s<0$. Therefore
$\partial_\mu\log(B_\ell/A_\ell)=\alpha(-s)-\alpha(s)$ has the sign of $s$,
which is (c). The raising relation $u_{\ell+1}\propto u_\ell'-\ell\cot r\,u_\ell$
gives $A_{\ell+1}=(\ell+D+1)(\ell-cA_\ell)/(A_\ell-\ell c)$ and the reflected
formula for $B_{\ell+1}$, from which $A_\ell B_{\ell+1}-\ell(\ell+1+D)$ has
the sign of $\ell(A_\ell-B_\ell)+c(A_\ell B_\ell-\ell^2)$, the sign of the
adjacent ratio difference. Indeed, the difference
$B_{\ell+1}/A_{\ell+1}-B_\ell/A_\ell$ is the displayed expression
times a positive factor from the raising relations. Its derivative at
the equator is positive: integrate
$\partial_\mu\log(B_\ell/A_\ell)=\alpha(-s)-\alpha(s)$ between the two
adjacent values of $\mu$ and use $\alpha_s(0)<0$. This also gives the
claimed simple zero.
\end{proof}

\begin{theorem}[Local rigidity]\label{thm:lob-local}\label{thm:sph-local}
Let $d\ge3$, $L\ge1$, $k\ge3$, $0<\alpha<1$, and consider domains
$r<R+\rho(\theta)$ with $\rho$ small in $C^{k,\alpha}$ and invariant
$\mathcal F_{o,L}$.
\begin{enumerate}[label=(\alph*)]
\item In $\mathbb H^d$ there is a locally finite set
 $\mathcal E_{d,L}\subset(0,\infty)$ such that for $R\notin\mathcal E_{d,L}$
 every such domain is a centered ball. For $d=3$, $L=1$ the set is empty.
\item In $\mathbb S^d$, for $R\ne\pi/2$ every such domain is a centered ball.
 For $R=\pi/2$ these domains are exactly the centered balls and the
 hemispheres with nearby centers.
\end{enumerate}
\end{theorem}
\begin{proof}
By Lemma~\ref{lem:sf-linear} it suffices to show that the bracket in
\eqref{eq:sf-linear} is nonzero for a coupling detecting each degree $j\ge1$.

(a) For $j\ge L+2$ take $\ell=1$, $n=j-1$: the bracket is
$A_1B_{j-1}+(j-1)>0$. For $1\le j\le L+1$ take $\ell=L$, $n=L+j$, and let
$D_{d,L,j}(R)=A_LB_{L+j}-L(L+j+D)$, a real-analytic function of $R$. With
$t=\tanh(R/2)$ the Riccati equations give
$A_L=L-\frac{2DL}{2L+d}t^2+o(t^2)$ and
$B_n=n+D+\frac{2D(n+D)}{2n+d-4}t^2+o(t^2)$, so $D_{d,L,j}\not\equiv0$ for
$j\ne2$; for $j=2$, $D_{d,L,2}\to2L(L+1)/(d-3)$ as $R\to\infty$ if $d>3$, and
it grows like $2\mu_LR$ if $d=3$. Their zeros form $\mathcal E_{d,L}$. For
$d=3$, $L=1$ the factors $A_1B_2-3$ and $A_1B_3-4$ are positive by
Lemma~\ref{lem:lob-monotone}.

(b) Take $\ell=L$, $n=L+j$. Lemma~\ref{lem:sph-two}(a) excludes $j\ge2$ and
(b) excludes $j=1$ unless $R=\pi/2$.

Outside the exceptional radii the kernel consists of the constants, which
change the radius. In the reduction above, $\rho=a+w$ with mean-zero $w$.
Since each nearby centered ball is an exact solution, uniqueness of the
correction gives $w=0$.

At $R=\pi/2$ the kernel is $\mathscr H_0\oplus\mathscr H_1$.
Write $\rho=a+b\cdot\theta+w$, where $w\perp\mathscr H_0\oplus\mathscr H_1$.
The reduction gives a unique smooth equivariant correction $w=w(a,b)$.
The exact families are centered balls ($b=0$) and nearby hemispheres
($\rho=\arctan(q\cdot\theta)$, with $a=0$). The first-harmonic coefficients of
the latter are local coordinates for their centers, since their derivative
at $q=0$ is $q\cdot\theta$. Thus these two families exhaust the axes of
the kernel variables.

To test the remaining equations, use the degree-one contraction in
Lemma~\ref{lem:sf-angular} for the input block $\ell=L$ and output block
$n=L+1$ in the residual $\Phi(a+b\cdot\theta+w(a,b))$. This gives a vector
equation $g(a,b)=0$ in $\mathscr H_1\cong\mathbb R^d$ which is necessary
for invariance. It vanishes on both axes. At a centered ball the contraction
of the derivative is a nonzero smooth factor times
$A_LB_{L+1}-L(L+1+D)$ on $\mathscr H_1$, by
\eqref{eq:sf-linear} and the transmission elimination above. Equivariance
excludes first-harmonic contributions from $D_bw(a,0)$ (which lies in
the orthogonal complement of the kernel). Consequently
$D_aD_bg(0,0)=c\,I$, $c\ne0$, by the simple zero in
Lemma~\ref{lem:sph-two}(b). Integrating the mixed derivative on the
rectangle from $(0,0)$ to $(a,b)$ and using the vanishing on both axes,
we obtain
\[
 g(a,b)=a\int_0^1\!\!\int_0^1
        D_aD_bg(sa,tb)[b]\,dt\,ds
       =cab+o(|a|\,|b|).
\]
For sufficiently small $a,b$ the error has norm at most
$|c|\,|a|\,|b|/2$. Hence $g(a,b)$ cannot vanish when both $a$ and $b$
are nonzero. We conclude that the two exact families described above
exhaust the small solutions.
\end{proof}

\section{Spectral comparison of the three space forms}
\label{sec:sf-table}
\topicmark{space-form-comparison-table}
Table~\ref{tab:sf-compare} collects the results of this chapter next to the
Euclidean theory of the earlier chapters. Throughout $d\ge3$ unless stated,
$D=d-2$, $B_R$ is a geodesic ball, and $a$ is a boundary area.
\begin{table}[ht]
\centering\small
\renewcommand{\arraystretch}{1.35}
\setlength{\tabcolsep}{4pt}
\begin{tabular}{@{}>{\raggedright\arraybackslash}p{2.45cm}
 >{\raggedright\arraybackslash}p{2.95cm}
 >{\raggedright\arraybackslash}p{3.05cm}
 >{\raggedright\arraybackslash}p{3.05cm}@{}}
\toprule
 & Euclidean $\mathbb R^d$ & Hyperbolic $\mathbb H^d$ & Sphere $\mathbb S^d$\\
\midrule
Warping $S(r)$ & $r$ & $\sinh r$ & $\sin r$, $r<\pi$\\
Ambient inverse & Newton kernel & $\omega_{d-1}^{-1}\!\int_\rho^\infty\!\sinh^{1-d}$ & reduced (mod constants)\\
Filtration & polynomial, center-free & basepoint $\mathcal F_{o,L}$ & basepoint, $-o\notin\overline\Omega$\\
Ball eigenvalue $\lambda_\ell(R)$ & $\frac D{2(2\ell+D)}$ & $\uparrow$ in $R$, from $\frac D{2(2\ell+D)}$ to $\frac12$ & $\downarrow$ in $R$, odd about $\frac\pi2$\\
$\lambda_1(R)$, $d=3$ & $\frac16$ & \eqref{eq:lob-lambda1} & \eqref{eq:sph-lambda1}\\
Plane, $d=2$ & disk: $K=0$ & disk: $\frac12\tanh^{2n}\frac R2$ (twice) & conformal to $\mathbb R^2$; caps: $K=0$\\
Sign on balls & $>0$ & $>0$ & sign of $\frac\pi2-R$\\
$K=0$ & never & never & iff hemisphere\\
Known invariant domains & ellipsoids (all $L$) & centered balls & centered balls, hemispheres\\
Rigidity at a fixed degree & ellipsoids (Ch.~\ref{ch:rigidity}) & $d=2$: centered disks; symmetric domains; Klein ellipsoids ($d=3$); local & balls in a family; local\\
$\Tr_\omega|K|^2$, $d=3$ & $\ge\frac1{16}$ & $\ge\frac1{16}+\frac a{64\pi}$ & $\ge\frac1{16}-\frac a{64\pi}$\\
Equality & round spheres & geodesic spheres & geodesic spheres, equator\\
$\Tr_\omega|K|^m$, $m=d-1$ & $\ge D_{\mathrm{sph}}$ & $\ge C_d[1+(\frac a{\omega_m})^{\frac2m}]^{\frac m2}$ (h-convex) & ---\\
Ky Fan sums on balls & $=B_{d,L}$ & $>B_{d,L}$ & $\to0$ as $R\to\frac\pi2$\\
Critical zeta residue, $d=3$ & $\frac18$ & $\frac18\cosh^2R$ & $\frac18\cos^2R$\\
\bottomrule
\end{tabular}
\caption{Neumann--Poincar\'e geometry of the three space forms. The last row
is proved in Chapter~\ref{ch:zeta}.}
\label{tab:sf-compare}
\end{table}

One can read the last row of the table without solving a radial
equation. For a geodesic sphere in dimension three the product
of its area and the square of its mean curvature is $4\pi$,
$4\pi\cosh^2 R$ or $4\pi\cos^2 R$, respectively. In particular
the zero in the spherical column at $R=\pi/2$ is already visible
in the curvature. Reflection gives the stronger assertion that
the whole operator vanishes there.

The table concerns balls. For a general domain, recognition of
an ellipsoid from a single invariant polynomial space is a
Euclidean result. In the curved cases we have obtained rigidity
under the symmetry or local hypotheses specified above. Global
rigidity at a fixed degree and sharp comparisons of finite
spectral sums in general remain open.

% ============================================================================
% Chapter 18
% ============================================================================
\chapter{Spectral Zeta Functions of the Neumann--Poincar\'e Operator}
\label{ch:zeta}
\topicmark{spectral-zeta-function}

Several quantities studied in the preceding chapters can be recovered
from a single series if we allow the exponent of the absolute value
of an eigenvalue to vary. For real exponents in the interval of
convergence we obtain the Schatten moments of Chapter~\ref{ch:kyfan}.
For $d\ge3$, as the exponent decreases to the boundary dimension,
we recover the Weyl coefficient and the Dixmier trace of
Chapter~\ref{ch:weyl}, and hence the curvature expressions of
Chapter~\ref{ch:riemannian}. To recover traces of odd powers as
well, we must remember which
eigenvalues are negative. We shall therefore consider two series,
one for each sign, and study both their sum and their difference.

A useful test of what the two series remember is provided by
the ellipse of Chapter~\ref{ch:planar}. We can match all its
absolute moments with those of a single hyperbolic disk. Yet
the first signed moment of the ellipse is zero, while that of
the disk gives its area up to a universal factor.

We shall approach the series in three ways. The counting
functions in Section~\ref{sec:zeta-def} give the behavior at
the critical exponent in Section~\ref{sec:zeta-critical} and
the geometric comparisons of Section~\ref{sec:zeta-iso}.
The integral equation gives the integer moments directly in
Section~\ref{sec:zeta-integer}, including the planar identities
which extend the turning number formula. Finally, the explicit
spectra give closed expressions for balls and for our two planar
examples in Sections~\ref{sec:zeta-balls} and~\ref{sec:zeta-planar}.
Section~\ref{sec:zeta-selberg} explains when one can bring the
Laplace and Selberg zeta functions into the calculation.

\emph{Conventions.} $K$ is the reduced NP operator in its selfadjoint energy
realization (Theorem~\ref{h:thm:bergman-realization} in Euclidean space,
Theorem~\ref{thm:riem-realization} in general), so the Euclidean equilibrium eigenvalue
$1/2$ is excluded. When an equilibrium eigenvalue is present in the full
realization, restoring it adds $2^{-s}$ to $Z_K^+$, $Z_K$, and $\eta_K$,
but leaves $Z_K^-$ unchanged. The closed-manifold convention is that of
Theorem~\ref{thm:riem-realization}.
Eigenvalues $\lambda_j$ are repeated according to multiplicity, zero
eigenvalues are omitted, and $\abs{\lambda}^s=e^{s\log\abs\lambda}$. We write
$m=d-1$ for the boundary dimension.

\section{Spectral zeta functions and spectral asymmetry}
\label{sec:zeta-def}
\label{sec:riem-zeta}
For $\operatorname{Re}s>m$ (for $\operatorname{Re}s>0$ when $d=2$) define
\[
 Z_K^\pm(s)=\sum_{\pm\lambda_j>0}\abs{\lambda_j}^s,\qquad
 Z_K=Z_K^++Z_K^-=\Tr\abs K^s,\qquad \eta_K=Z_K^+-Z_K^-.
\]
The series converge absolutely and locally uniformly by the Schatten estimates
(Theorem~\ref{thm:riem-weyl} for $d\ge3$; for the planar models see
Proposition~\ref{k:prop:planar-weyl}, Theorem~\ref{thm:hyp-area}, and the
stereographic comparison in Chapter~\ref{ch:riemannian}), so these are holomorphic functions. $Z_K$ is the \emph{absolute} and
$\eta_K$ the \emph{spectral asymmetry function} (or signed zeta function).
The positive powers of $|K|$ are natural for a compact operator with nonzero
eigenvalues accumulating at zero. For a positive elliptic operator $A$ of
positive order, the usual convention is $\zeta_A(s)=\operatorname{Tr}(A^{-s})$
on its nonzero spectral subspace. Likewise, our $\eta_K(s)$ uses the opposite
power convention to the usual eta function for a selfadjoint elliptic operator
of positive order. At integer arguments,
\begin{equation}\label{eq:zeta-integer-traces}
 \Tr K^n=\begin{cases}Z_K(n),&n\ \text{even},\\ \eta_K(n),&n\ \text{odd},\end{cases}
 \qquad n>m\ \text{(or }n\ge1\text{ if }d=2\text{)}.
\end{equation}
A second expression for the same series will be useful near the
critical exponent. We first count eigenvalues whose absolute value
exceeds a given number $t$, keeping the two signs separate. In terms
of $n_\pm(t)=\#\{j:\pm\lambda_j>t\}$ we have
\begin{equation}\label{eq:riem-zeta-count}
 Z_K^\pm(s)=s\int_0^{1/2}t^{s-1}n_\pm(t)\,dt,
\end{equation}
since $s\int_0^{|\lambda|}t^{s-1}dt=|\lambda|^s$ and the spectrum lies in
$[-\frac12,\frac12]$ by the contraction property of
Theorem~\ref{thm:riem-realization} (with strict bounds for the reduced
Euclidean operator by Corollary~\ref{h:cor:spectral-facts}).

\begin{proposition}[Elementary properties]\label{prop:zeta-elementary}
On the real half-line of convergence:
\begin{enumerate}[label=(\alph*)]
\item If $K\ne0$, $\log Z_K$ is convex; in all cases, $s\mapsto2^sZ_K(s)$ is nonincreasing;
\item $Z_K(s)^{1/s}=\norm K_{\mathfrak S_s}$ decreases to $\norm K$ as
 $s\to\infty$;
\item for $\abs z\norm K<1$ and an integer $p>m$,
\[
 \log\det\nolimits_p(I-zK)=-\sum_{n\ge p}\frac{z^n}n\Tr K^n,
\]
 where $\det_p$ is the regularized Fredholm determinant, so the integer values
 \eqref{eq:zeta-integer-traces} determine it.
\end{enumerate}
\end{proposition}
\begin{proof}
(a) For real $s,t$ in the interval of convergence and $0<\theta<1$,
H\"older's inequality gives
\[
 Z_K(\theta s+(1-\theta)t)
 \le Z_K(s)^\theta Z_K(t)^{1-\theta}.
\]
This proves the log-convexity when $K\ne0$. Moreover, each summand
$(2|\lambda_j|)^s$ of $2^sZ_K(s)$ is nonincreasing since
$2|\lambda_j|\le1$.

(b) The quantity $Z_K(s)^{1/s}$ is the $\ell^s$ norm of the sequence
$(|\lambda_j|)$ and is nonincreasing. To identify its limit, fix
$s_0$ in the interval of convergence. For $s>s_0$ we have
\[
 \|K\|^s\le Z_K(s)\le \|K\|^{s-s_0} Z_K(s_0).
\]
Taking $s$th roots proves the assertion.

(c) In the logarithm of each factor of the regularized determinant
the first $p-1$ powers cancel. We are left with
\[
 \log\det\nolimits_p(I-zK)
 =-\sum_j\sum_{n\ge p}\frac{(z\lambda_j)^n}{n}.
\]
For fixed $j$ the sum of the absolute values is bounded by
$|z\lambda_j|^p/(1-|z|\|K\|)$. These bounds are summable in $j$.
Interchanging the two sums gives the formula in (c).
\end{proof}

The Ky Fan inequalities of Chapter~\ref{ch:kyfan} compare these functions on
a whole half-line: for a smooth domain $\Omega\subset\mathbb R^d$, $d\ge3$,
$Z_{K_\Omega}(s)\ge Z_{K_{\mathrm{ball}}}(s)$ for every real $s>m$
(Theorem~\ref{k:thm:moment}), with equality only for balls.

\section{Integral representations of spectral moments}
\label{sec:zeta-integer}
\topicmark{spectral-zeta-function-integer-values}
In Euclidean space the NP operator has an explicit kernel
\[
 k(x,y)=\frac{(x-y)\cdot\nu(x)}{\omega_{d-1}|x-y|^d},\qquad x,y\in\Gamma,
\]
and it is natural to ask for its iterates
\[
 k^{(1)}=k,\qquad k^{(n+1)}(x,y)=\int_\Gamma k^{(n)}(x,z)k(z,y)\,dS(z).
\]

Here a small adjustment is necessary. The kernel $k$ still
acts on the equilibrium density, whereas in defining $Z_K$ and
$\eta_K$ we have removed this direction. After $n$ iterations
its contribution to the trace is $(1/2)^n$. This accounts for
the term subtracted in the next formula.

\begin{theorem}[Trace formula for integer values]\label{thm:zeta-trace}
Let $\Omega\subset\mathbb R^d$ be a bounded $C^\infty$ domain with connected
boundary, and let $n>m$ be an integer ($n\ge1$ if $d=2$). Then $k^{(n)}$ is
continuous on $\Gamma\times\Gamma$, and
\begin{equation}\label{eq:zeta-trace}
 \Tr K^n=\int_\Gamma k^{(n)}(x,x)\,dS(x)-2^{-n}.
\end{equation}
\end{theorem}
\begin{proof}
The iterated kernel is most conveniently computed in $L^2(\Gamma)$,
whereas the eigenvalues in the statement are those of the reduced
energy realization. We first compute the trace on the full space and
then account for the change of realization and the omitted eigenvalue.
On $L^2(\Gamma)$ the operator $K^*$ with kernel $k$ is a classical
pseudodifferential operator of order $-1$, and smoothing when $d=2$. Hence
$(K^*)^n$ has order $-n<-m$, is trace class on $L^2(\Gamma)$, and has a
continuous kernel, which is $k^{(n)}$; its trace is the integral of the
diagonal \cite{a:TaylorPDEII}. By Lidskii's theorem this trace is the sum of
the $n$-th powers of the nonzero eigenvalues of $K^*$ on $L^2(\Gamma)$,
counted with algebraic multiplicity. An eigenfunction or generalized
eigenfunction of $K^*$ for $\lambda\ne0$ is smooth, by iterating the
regularity gain of the order $-1$ operator (or by its smoothing property
in dimension two), hence lies in the energy space $H^{-1/2}(\Gamma)$, where $K^*$ is
selfadjoint for the energy inner product of Lemma~\ref{k:lem:energy} (including its full planar normalization). Therefore there are no Jordan
blocks, and the eigenvalues with multiplicities are the same as in the energy
realization. If $K^*\varphi=\lambda\varphi$ with $\lambda\ne\frac12$, then
$\lambda\langle\varphi,1\rangle=\langle\varphi,K1\rangle=\frac12\langle
\varphi,1\rangle$ forces mean zero; so the $L^2$ spectrum consists of the
reduced spectrum and the simple equilibrium eigenvalue $\frac12$, whose
contribution $2^{-n}$ is subtracted.
\end{proof}

\begin{corollary}[Planar trace identities]\label{cor:zeta-planar-traces}
\topicmark{turning-number}
Let $\Gamma\subset\mathbb R^2$ be a smooth Jordan curve with curvature
$\kappa$. Then $\eta_K\equiv0$, and for every odd $n\ge1$
\begin{equation}\label{eq:zeta-odd}
 \int_\Gamma k^{(n)}(x,x)\,ds(x)=2^{-n},
\end{equation}
while for every even $n\ge2$
\begin{equation}\label{eq:zeta-even}
 Z_K(n)=\int_\Gamma k^{(n)}(x,x)\,ds(x)-2^{-n}.
\end{equation}
In particular $Z_K(2)=\iint_{\Gamma\times\Gamma}k(x,y)k(y,x)\,ds\,ds-\frac14$.
\end{corollary}
\begin{proof}
By Lemma~\ref{k:lem:planar-sym} the reduced spectrum is symmetric, so
$\eta_K=0$; Theorem~\ref{thm:zeta-trace} and \eqref{eq:zeta-integer-traces}
give the identities.
\end{proof}
For $n=1$, since $k(x,x)=\kappa(x)/(4\pi)$ (proof of
Theorem~\ref{k:thm:planar-spectrum}), identity \eqref{eq:zeta-odd} reads
$\int_\Gamma\kappa\,ds=2\pi$, the theorem on the turning number of a Jordan
curve. The identities for $n=3,5,\ldots$ are nonlocal higher analogues of it,
valid for every smooth Jordan curve. For the ellipse with semiaxes $a>b$ the
reduced spectrum is $\pm q^k/2$, $k\ge1$, $q=(a-b)/(a+b)$
(Chapter~\ref{ch:planar}), so \eqref{eq:zeta-even} gives
\[
 \iint_{\Gamma\times\Gamma}k(x,y)k(y,x)\,ds\,ds=\frac14+\frac{q^2}{2(1-q^2)}.
\]
A direct quadrature of the double integral for $a=2$, $b=1$ returns
$\frac14+\frac1{16}$ to machine precision. In higher dimensions the first
admissible odd value is $\eta_K(m+1)$ or $\eta_K(m+2)$; for the unit sphere in
$\mathbb R^3$, $\eta_K(3)=\frac18\sum_{\ell\ge1}(2\ell+1)^{-2}=
\frac18(\frac{\pi^2}8-1)$, so \eqref{eq:zeta-trace} evaluates a triple
integral over the sphere.

\section{Meromorphic continuation and residues}
\label{sec:zeta-critical}
\topicmark{wodzicki-residue}
Let $d\ge3$. The behavior at the critical exponent $s=m$ is governed by the
Weyl coefficients $D_\pm$ of Theorem~\ref{thm:riem-weyl}.

Two assertions at $s=m$ should be distinguished. Approaching
$m$ along the real axis from the right, we can determine the
coefficient of $(s-m)^{-1}$ directly from the counting function.
To speak of a residue in the complex plane we must also continue
the function through this line. We give the hypothesis for the
second assertion separately.

\begin{theorem}[Critical coefficients and complex powers]
\label{thm:riem-zeta-residue}
In the setting of Theorem~\ref{thm:riem-weyl},
\begin{equation}\label{eq:riem-zeta-critical}
 \lim_{s\downarrow m}(s-m)Z_K^\pm(s)=mD_\pm,\qquad
 \lim_{s\downarrow m}(s-m)Z_K(s)=m\Tr_\omega\abs K^m.
\end{equation}
If the principal symbol $q/(4|\xi|)$ is elliptic, that is $q$ never vanishes,
then $Z_K$ and $\eta_K$ extend meromorphically to $\mathbb C$, with at most
simple poles at $s=m,m-1,m-2,\ldots$, and
\begin{equation}\label{eq:riem-zeta-wres}
 \operatorname{Res}_{s=m}Z_K=\operatorname{Wres}\bigl(\abs{\widetilde K}^m\bigr)
 =m\Tr_\omega\abs K^m.
\end{equation}
\end{theorem}
\begin{proof}
We first prove the limit on the real axis. Given $\eps>0$, choose
$t_0>0$ such that $|t^mn_\pm(t)-D_\pm|<\eps$ whenever $0<t<t_0$.
In \eqref{eq:riem-zeta-count} the integral from $t_0$ to $1/2$
remains bounded as $s\downarrow m$. Its contribution after multiplication
by $s-m$ therefore tends to zero. For the other part observe that
\[
 (s-m)s\int_0^{t_0} t^{s-m-1}\,dt=s t_0^{s-m}\longrightarrow m .
\]
Replacing $t^mn_\pm(t)$ by $D_\pm$ in this integral makes an error
of at most $\eps s t_0^{s-m}$. Letting $\eps$ decrease to zero proves
\eqref{eq:riem-zeta-critical}, including the case $D_\pm=0$.

So far we have used only the counting asymptotic. To continue the
function across the line of convergence we now invoke the ellipticity
assumption. Extend $\widetilde K$ by zero on the
excluded finite-dimensional space and let $P_0$ be its null projection, which
is smoothing. Then $D_K=(\widetilde K^2+P_0)^{-1/2}$ is a positive elliptic
operator of order one and $Z_K(s)=\Tr D_K^{-s}-\rank P_0$. Seeley's theory of
complex powers \cite{a:Seeley1967} gives the meromorphic continuation of
$\Tr D_K^{-s}$ with simple poles at $s=m-j$ and residues given by the Wodzicki
residue of $D_K^{-s}$; at $s=m$ the residue is the integral of the order $-m$
symbol, which equals $m(D_++D_-)$ \cite{h:Ponge}. An elliptic symbol has a
fixed sign, so the opposite-sign eigenvalues are finite in number and the
corresponding signed zeta function is a finite sum of exponentials; hence
$Z_K^\pm$ and $\eta_K$ continue as well.
\end{proof}
For Euclidean domains in $d\ge3$ the symbol $q$ is positive when the
boundary is strictly convex ($A>0$), so Theorem~\ref{thm:riem-zeta-residue}
applies to all strictly convex domains; the critical limit \eqref{eq:riem-zeta-critical} itself is
Theorem~\ref{thm:iso-zeta}. In the elliptic case $s=0$ is a regular point,
because $\operatorname{Wres}(I)=0$, and the \emph{zeta determinant} of the
positive operator $\abs K^{-1}$ (on the nonzero spectral subspace) is
$\det_\zeta\abs K^{-1}=\exp(-Z_K'(0))$. The integer values of $Z_K$ and $\eta_K$ determine the regularized Fredholm
determinant of Proposition~\ref{prop:zeta-elementary}, while $Z_K'(0)$
determines the regularized product of reciprocal eigenvalues.
The shifted determinant identity in Theorem~\ref{ch18:thm-shift}
relates these constructions through finite parts and residues of the spectral zeta function.

\section{Balls in the three space forms}
\label{sec:zeta-balls}
\topicmark{riemann-zeta-function}\topicmark{hurwitz-zeta-function}

\subsection{Euclidean balls}
Let $d\ge3$, $D=d-2$ and $\nu_\ell=\ell+D/2$. The Euclidean ball has
$\lambda_\ell=D/(4\nu_\ell)$ with multiplicity
\[
 h_{d,\ell}=\frac{2\nu_\ell}{D!}\prod_{j=1}^{D-1}\Bigl(\nu_\ell+j-\frac D2\Bigr)
 =\sum_{k=0}^Dc_{d,k}\nu_\ell^k,
\]
a polynomial in $\nu_\ell$ of the parity of $D$ (its factors other than
$\nu_\ell$ come in pairs symmetric about $0$). Summing over $\ell\ge1$,
\begin{equation}\label{eq:riem-hurwitz}
 Z_{0,d}(s)=\Bigl(\frac D4\Bigr)^s\sum_{k=0}^Dc_{d,k}\,
 \zeta_{\mathrm H}\Bigl(s-k,1+\frac D2\Bigr),
\end{equation}
where $\zeta_{\mathrm H}(s,b)=\sum_{n\ge0}(n+b)^{-s}$ is the Hurwitz zeta
function \cite[Ch.~25]{a:NIST2010}. Since $1+D/2$ is an integer or a
half-integer, everything reduces to the Riemann zeta function
$\zeta_{\mathrm R}$. The function $Z_{0,d}$ is meromorphic with simple poles
only at $s=D+1-k$ for the $k$ with $c_{d,k}\ne0$; as $c_{d,D-1}=0$ by parity,
there is no pole at $s=d-2$. The first cases are listed in
Table~\ref{tab:zeta-balls}.
\begin{table}[ht]
\centering
\renewcommand{\arraystretch}{1.5}
\begin{tabular}{@{}cccc@{}}
\toprule
$d$ & $Z_{0,d}(s)$ & $\operatorname{Res}_{s=d-1}$ & $Z_{0,d}(0)$, $Z_{0,d}'(0)$\\
\midrule
$3$ & $2^{-s}\bigl[(1-2^{1-s})\zeta_{\mathrm R}(s-1)-1\bigr]$ & $\frac18$ &
 $-\frac{11}{12}$,\ \ $\frac34\log2-\zeta_{\mathrm R}'(-1)$\\
$4$ & $2^{-s}\bigl[\zeta_{\mathrm R}(s-2)-1\bigr]$ & $\frac18$ &
 $-1$,\ \ $\log2-\frac{\zeta_{\mathrm R}(3)}{4\pi^2}$\\
$5$ & $\bigl(\frac34\bigr)^s\bigl[\frac13\zeta_{\mathrm H}(s-3,\frac52)
 -\frac1{12}\zeta_{\mathrm H}(s-1,\frac52)\bigr]$ & $\frac{27}{256}$ & $-\frac{2897}{2880}$\\
\bottomrule
\end{tabular}
\caption{Reduced NP zeta functions of Euclidean balls.}
\label{tab:zeta-balls}
\end{table}

The residues $\frac18,\frac18,\frac{27}{256}$ are $m D_{\mathrm{sph}}$ for
$D_{\mathrm{sph}}=\frac1{16},\frac1{24},\frac{27}{1024}$, as they must be by
Theorem~\ref{thm:riem-zeta-residue} and Remark~\ref{rem:iso-critical-constants}.
The special values in the last column follow from $\zeta_{\mathrm R}(-1)=
-\frac1{12}$, $\zeta_{\mathrm R}(-2)=0$ and $\zeta_{\mathrm R}'(-2)=
-\zeta_{\mathrm R}(3)/(4\pi^2)$. For instance, the zeta determinant of the
inverse NP operator of the unit ball in $\mathbb R^3$ is
\[
 \det\nolimits_\zeta\abs K^{-1}=2^{-3/4}\exp\bigl(\zeta_{\mathrm R}'(-1)\bigr)
 =2^{-3/4}e^{1/12}A_{\mathrm G}^{-1},
\]
with $A_{\mathrm G}$ the Glaisher--Kinkelin constant. Including the equilibrium
eigenvalue gives the full moments $Z_d$ of Chapter~\ref{ch:kyfan}, for example
$Z_3(s)=2^{-s}(1-2^{1-s})\zeta_{\mathrm R}(s-1)$.

\subsection{Curved balls}
\begin{proposition}[Comparison with the Euclidean zeta function]
\label{prop:riem-ball-zeta-diff}
Let $d\ge3$ and let $B_R$ be a geodesic ball in $\mathbb H^d$ or in
$\mathbb S^d$ ($0<R<\pi$, $R\ne\pi/2$). Put $f(r)=\sinh r$ or $\sin r$ and
$c_R=f'(R)$, that is $\cosh R$ or $\cos R$. Then
\begin{equation}\label{eq:riem-zeta-mode-exp}
 \lambda_\ell(R)=\frac{Dc_R}{4\nu_\ell}+O_R(\nu_\ell^{-3}),
\end{equation}
and consequently
\begin{equation}\label{eq:riem-zeta-diff}
 Z_{K_{B_R}}(s)=\abs{c_R}^sZ_{0,d}(s)+H_R(s),\qquad
 H_R(s)=\sum_{\ell\ge1}h_{d,\ell}\Bigl[\abs{\lambda_\ell(R)}^s-
 \Bigl(\frac{D\abs{c_R}}{4\nu_\ell}\Bigr)^s\Bigr],
\end{equation}
where $H_R$ is holomorphic for $\operatorname{Re}s>d-3$. In particular the
pole at $s=d-1$ has residue $\abs{c_R}^{d-1}$ times the Euclidean one, and
there is no pole at $s=d-2$.
\end{proposition}
\begin{proof}
Use the variable $\tau$ with $dr/d\tau=f(r)$ and put $c=f'(r)$, so
$dc/d\tau=c^2-1$ in both geometries. With $A=fu_\ell'/u_\ell$ and
$B=-fv_\ell'/v_\ell$ the radial Riccati equations become
\[
 A_\tau=\nu^2-\tfrac{D^2}4-A^2-DcA,\qquad
 B_\tau=B^2-DcB-\nu^2+\tfrac{D^2}4,\qquad \nu=\nu_\ell.
\]
With $g=D(D+2)(c^2-1)/8$, the functions $A_*=\nu-\frac{Dc}2+\frac g\nu$ and
$B_*=\nu+\frac{Dc}2+\frac g\nu$ satisfy these equations up to $O(\nu^{-1})$,
uniformly on compact radial intervals. The true $A,B$ are positive and
$O(\nu)$ there (compare the radial energies with an exponential trial function
of decay scale $\nu^{-1}$). The differences $A-A_*$ and $B-B_*$ solve linear
equations whose integrating factors decay at rate at least $\nu/2$, forward
for $A$ and backward for $B$; integrating from the ends of a slightly larger
interval gives $A-A_*,B-B_*=O(\nu^{-2})$ at $R$. Then
the common term $g/\nu$ cancels in $B-A$, giving
\[
 B-A=Dc_R+O_R(\nu^{-2}),\qquad B+A=2\nu+O_R(\nu^{-1}).
\]
Substituting in $\lambda_\ell=(B-A)/(2(B+A))$ proves
\eqref{eq:riem-zeta-mode-exp}. For $c_R\ne0$ the relative error is
$O_R(\nu^{-2})$. Raising the absolute value to the power $s$ and
multiplying by the multiplicity $h_{d,\ell}=O(\nu^{d-2})$ gives
$O(\nu^{d-2-\operatorname{Re}s-2})$ for each summand of $H_R$,
locally uniformly in $s$. The exponent is less than $-1$ for
$\operatorname{Re}s>d-3$, proving holomorphy there. The remaining
statements follow from
\eqref{eq:riem-hurwitz}.
\end{proof}

For $d=3$ the critical residue is $\frac18\cosh^2R$ in $\mathbb H^3$ and
$\frac18\cos^2R$ in $\mathbb S^3$. Since the areas are $4\pi\sinh^2R$ and
$4\pi\sin^2R$, these are $\frac18\pm\frac a{32\pi}$, in agreement with the
curvature formula of Corollary~\ref{cor:riem-zeta-curvature} below. The
regularized difference at the critical point is an absolutely convergent
series; in $\mathbb H^3$, by \eqref{eq:lob-legendre} with $t=\coth R$,
\[
 H_R(2)=\sum_{\ell\ge1}(2\ell+1)\Bigl\{\Bigl[\frac{t^2-1}2
 (P_\ell Q_\ell)'(t)\Bigr]^2-\frac{\cosh^2R}{4(2\ell+1)^2}\Bigr\}.
\]
On the sphere, complementary balls have the same absolute zeta function and
exchange $Z^+$ and $Z^-$ (Theorem~\ref{thm:sph-spectrum}), so
$\eta_{K_{B_{\pi-R}}}=-\eta_{K_{B_R}}$. At $R=\pi/2$ all zeta functions vanish
identically.

\section{Isoperimetric inequalities for zeta functions}
\label{sec:zeta-iso}
\topicmark{spectral-zeta-function-isoperimetric-inequalities}
\begin{corollary}[Curvature-corrected zeta rigidity]\label{cor:riem-zeta-curvature}
For $d=3$, in the notation of Theorem~\ref{thm:riem-curvature},
\begin{equation}\label{eq:riem-zeta-curvature}
 \lim_{s\downarrow2}(s-2)Z_K(s)=\frac{\chi(\Gamma)}{16}-\frac1{32\pi}
 \int_\Gamma c_T\,dS_g+\frac3{128\pi}\int_\Gamma\abs{A^\circ}^2\,dS_g.
\end{equation}
For a topological sphere of area $a$ in a space form of curvature $c$ the
coefficient is at least $\frac18-\frac{ca}{32\pi}$, with equality exactly for
geodesic spheres.
\end{corollary}
\begin{proof}
Multiply \eqref{eq:riem-curvature} by $m=2$ and use
\eqref{eq:riem-zeta-critical}; the equality case is
Corollary~\ref{cor:riem-spaceform}.
\end{proof}

\begin{corollary}[Strict zeta and Schatten separation]
\label{cor:lob-zeta-divergence}
Let $\Omega\Subset\mathbb H^d$ be as in Theorem~\ref{thm:lob-critical} and let
$B_R$ be the ball with the same boundary area. Then
\[
 \lim_{s\downarrow m}(s-m)Z_{K_\Omega}(s)\ge mC_d\bigl[1+(a/\omega_m)^{2/m}
 \bigr]^{m/2},
\]
with equality only for balls. If $\Omega$ is not a ball, then
\begin{equation}\label{eq:lob-zeta-divergence}
 \lim_{s\downarrow m}\bigl(Z_{K_\Omega}(s)-Z_{K_{B_R}}(s)\bigr)=+\infty,
 \qquad
 \lim_{s\downarrow m}\bigl(\norm{K_\Omega}_{\mathfrak S_s}-
 \norm{K_{B_R}}_{\mathfrak S_s}\bigr)=+\infty;
\end{equation}
more precisely, multiplied by $s-m$ and by $(s-m)^{1/m}$ respectively, the two
differences tend to $m(D_\Omega-D_{B_R})>0$ and
$(mD_\Omega)^{1/m}-(mD_{B_R})^{1/m}>0$, where $D=\Tr_\omega\abs K^m$.
\end{corollary}
\begin{proof}
Combine Theorem~\ref{thm:lob-critical} with \eqref{eq:riem-zeta-critical},
and use $\norm K_{\mathfrak S_s}=Z_K(s)^{1/s}$ with
$(s-m)^{1/m-1/s}\to1$.
\end{proof}
Consequently, for every nonspherical domain in this class,
$Z_{K_\Omega}(s)>Z_{K_{B_R}}(s)$ for all $s>m$ close enough to $m$. In Euclidean
space the corresponding comparison holds for every $s>m$
(Theorem~\ref{k:thm:moment}); in hyperbolic space the finite-level Ky Fan
inequalities that would give it are not available, and only the critical
comparison is proved.

\section{Planar zeta functions}
\label{sec:zeta-planar}
\topicmark{spectral-zeta-function-hyperbolic-disk}
For the smooth Euclidean and hyperbolic planar domains considered here,
the NP operator is smoothing (Chapter~\ref{ch:planar} and
Theorem~\ref{thm:hyp-area}). Thus $Z_K$ and $\eta_K$ are holomorphic in
$\operatorname{Re}s>0$; the order $-1$ critical Weyl exponent of the
higher-dimensional setting does not apply.
For Euclidean domains $\eta_K\equiv0$ (Corollary~\ref{cor:zeta-planar-traces}),
and the ellipse has
\begin{equation}\label{eq:zeta-ellipse}
 Z_{K_E}(s)=2\sum_{k\ge1}\Bigl(\frac{q^k}2\Bigr)^s=\frac{2^{1-s}q^s}{1-q^s},
 \qquad q=\frac{a-b}{a+b}.
\end{equation}
In the hyperbolic plane the correction of Theorem~\ref{thm:hyp-area} breaks
the symmetry: $\eta_{K_h}(1)=\Tr K_h=\operatorname{Area}_h(\Omega)/(4\pi)>0$.

\begin{theorem}[Zeta functions of a hyperbolic disk]\label{thm:hyp-disk-zeta}
Let $B_R\subset\mathbb H^2$ have area $a$ and put
$\alpha=-2\log\tanh(R/2)=\log(1+4\pi/a)$. Then $\eta_K=Z_K$ and
\begin{equation}\label{eq:hyp-disk-zeta}
 Z_K(s)=\frac{2^{1-s}}{e^{\alpha s}-1}=\frac{2^{1-s}a^s}{(a+4\pi)^s-a^s}.
\end{equation}
Its meromorphic continuation has exactly the simple poles
$s_k=2\pi ik/\alpha$, $k\in\mathbb Z$, with residues $2^{1-s_k}/\alpha$. In
particular $Z_K(1)=a/(4\pi)$, and the residue $2/\alpha$ at $s=0$ determines
the area. If $\Lambda_i$ is the interior DtN map with the constants removed,
then
\begin{equation}\label{eq:hyp-disk-heat}
 K\cong\tfrac12e^{-\alpha\sinh R\,\Lambda_i},\qquad
 2^sZ_K(s)=\Tr'e^{-s\alpha\sinh R\,\Lambda_i},
\end{equation}
and for $\operatorname{Re}w>1$
\begin{equation}\label{eq:hyp-disk-mellin}
 \int_0^\infty s^{w-1}2^sZ_K(s)\,ds=2\Gamma(w)\alpha^{-w}\zeta_{\mathrm R}(w),
\end{equation}
equivalently, the Steklov zeta function of the disk is
$\sum'\sigma_j^{-w}=2(\sinh R)^w\zeta_{\mathrm R}(w)$.
\end{theorem}
\begin{proof}
By Theorem~\ref{thm:hyp-disk} the spectrum is $\frac12e^{-\alpha n}$, $n\ge1$,
twice each; summing the geometric series gives \eqref{eq:hyp-disk-zeta}, and
the poles are the zeros of $e^{\alpha s}-1$. The DtN eigenvalue of the $n$-th
angular mode is $n/\sinh R$, because the radial factor is $\tanh^n(r/2)$ with
logarithmic derivative $n/\sinh r$; this gives \eqref{eq:hyp-disk-heat}.
Integrating $2e^{-\alpha ns}$ against $s^{w-1}$ gives $2\Gamma(w)(\alpha n)^{-w}$,
and summation over $n$ is justified for $\operatorname{Re}w>1$.
\end{proof}

The Fredholm determinant is a squared $q$-Pochhammer product,
\[
 \det(I-zK)=\prod_{n\ge1}\Bigl(1-\frac z2e^{-\alpha n}\Bigr)^2,
 \qquad -\log\det(I-zK)=\sum_{k\ge1}\frac{z^k}kZ_K(k),
\]
whose logarithm is a Lambert series for $|z|\norm K<1$, on the branch
vanishing at zero. Unlike the elliptic case of
Theorem~\ref{thm:riem-zeta-residue}, $Z_K$ has a pole at $s=0$, so
$Z_K'(0)$ is not defined without an additional finite-part prescription.

\begin{proposition}[An ellipse and a disk with the same absolute spectrum]
\label{prop:zeta-ellipse-disk}
Let $E\subset\mathbb R^2$ be an ellipse with $q=(a-b)/(a+b)$, and let
$B_R\subset\mathbb H^2$ be the geodesic disk with $\tanh^2(R/2)=q$. Then
\[
 Z_{K_E}=Z_{K_{B_R}},\qquad\text{but}\qquad\eta_{K_E}=0\ne\eta_{K_{B_R}}.
\]
Thus $\abs{K_E}$ and $\abs{K_{B_R}}$ are unitarily equivalent, while
$K_E$ and $K_{B_R}$ are not.
\end{proposition}
\begin{proof}
The choice of $R$ makes $e^{-\alpha}=\tanh^2(R/2)=q$. At each
$k\ge1$ the ellipse contributes $q^k/2$ and $-q^k/2$, whereas the
hyperbolic disk contributes $q^k/2$ twice. Taking absolute values
leaves the same pair, with multiplicity two, in both cases. In the
difference of the two signed sums the contributions from the ellipse
cancel, while those from the disk add. This gives the assertion by
\eqref{eq:zeta-ellipse} and \eqref{eq:hyp-disk-zeta}.
\end{proof}
For a numerical instance take the ellipse of semiaxes $2$ and
$1$, so $q=1/3$. The required hyperbolic disk has area $2\pi$.
Both operators have trace norm $1/2$, as follows by summing
$\sum_{k\ge1}3^{-k}$. Their traces are respectively zero and
$1/2$. Thus within each of these two families the absolute zeta
function gives the parameter, while it takes signed information
to tell the families apart.

\section{Relations to Laplace and Selberg zeta functions}
\label{sec:zeta-selberg}
\topicmark{selberg-zeta-function}\topicmark{spectral-zeta-function-laplace}
On a closed manifold $M$ with Laplace eigenpairs $\Delta_0\phi_j=\eta_j\phi_j$,
$\eta_0=0$, the Laplace spectral zeta function is
\[
 Z_{\Delta_0}(w)=\sum_{j\ge1}\eta_j^{-w}=\frac1{\Gamma(w)}\int_0^\infty
 t^{w-1}\bigl(\Tr e^{-t\Delta_0}-1\bigr)\,dt,\qquad\operatorname{Re}w>\frac d2.
\]
The NP operator of a domain $\Omega\subset M$ is built from the same spectral
data, but not from their zeta function. Since $d\phi_j/\sqrt{\eta_j}$ is an
orthonormal basis of exact one-forms,
\begin{equation}\label{eq:riem-zeta-green}
 \ip{CF}F=\sum_{j\ge1}\eta_j^{-1}\abs{\ip{E_\Omega F}{d\phi_j}_M}^2,
 \qquad F\in\mathcal G_g(\Omega),\quad K=\tfrac12I-C,
\end{equation}
a series that converges by Bessel's inequality. The NP operator thus depends on
the restrictions of the eigenfunctions to $\Omega$, information invisible to
$Z_{\Delta_0}$.

For a closed hyperbolic surface $X=\mathcal D\backslash\mathbb H^2$, the Selberg
zeta function is
\[
 Z_{\mathrm{Sel}}(u)=\prod_{[\gamma]}\prod_{k\ge0}\bigl(1-e^{-(u+k)\ell_\gamma}
 \bigr),\qquad\operatorname{Re}u>1,
\]
the product over primitive classes, with lengths $\ell_\gamma$
\cite{h:Buser1992}. The heat form of the Selberg trace formula writes
$\Tr e^{-t\Delta_0}=I_X(t)+G_X(t)$ with
\[
 I_X(t)=\frac{\abs Xe^{-t/4}}{4\pi}\int_{\mathbb R}e^{-tr^2}r\tanh(\pi r)\,dr,
 \qquad
 G_X(t)=\frac{e^{-t/4}}{\sqrt{4\pi t}}\sum_{[\gamma]}\sum_{n\ge1}
 \frac{\ell_\gamma e^{-n^2\ell_\gamma^2/(4t)}}{2\sinh(n\ell_\gamma/2)}.
\]
The Mellin transform of $I_X+G_X-1$ is $\Gamma(w)Z_{\Delta_0}(w)$, while the
Laplace transform of the geodesic part is the logarithmic derivative of the
Selberg zeta function: for real $u>1$,
\begin{equation}\label{eq:riem-selberg-laplace}
 \int_0^\infty e^{-u(u-1)t}G_X(t)\,dt=\frac1{2u-1}
 \frac{Z_{\mathrm{Sel}}'(u)}{Z_{\mathrm{Sel}}(u)}.
\end{equation}
Indeed $\int_0^\infty e^{-(u-1/2)^2t}e^{-x^2/(4t)}(4\pi t)^{-1/2}dt=
e^{-(u-1/2)x}/(2u-1)$, and summing over $x=n\ell_\gamma$ gives the logarithmic
derivative of the Euler product. For the hyperbolic disk of
Theorem~\ref{thm:hyp-disk-zeta} the NP zeta function is elementary, although
the plane has no closed geodesics; for a domain in a compact quotient, an
NP analogue of \eqref{eq:riem-selberg-laplace} would have to use the boundary
data in \eqref{eq:riem-zeta-green}.

\section{Further directions}
\label{sec:zeta-further}
The critical coefficient gives a comparison as $s$ approaches
$d-1$ from above. It is natural to ask whether the comparison persists
throughout the interval of convergence. A separate question arises
when the zeta function can be continued to the left of this interval.
\begin{question}[Global zeta comparison in hyperbolic space]
\label{q:lob-zeta-global}
For horospherically convex $\Omega\Subset\mathbb H^d$ and the ball $B_R$ of
the same boundary area, is $Z_{K_\Omega}(s)\ge Z_{K_{B_R}}(s)$ for every
$s>d-1$, with equality only for balls?
\end{question}
\begin{question}[Lower residues]\label{q:riem-zeta-lower}
For elliptic NP operators, which combinations of intrinsic and ambient
curvature are recorded by the residues of $Z_K$ at $s=m-1,m-2,\ldots$?
\end{question}

% ============================================================================
% Chapter 19
% ============================================================================
\chapter{Spectral Determinants and Geometric Invariants of the Neumann--Poincar\'e Operator}
\label{ch18:main}
\chaptermark{NP determinants}

Let $Q$ be the absolute value of the reduced Neumann--Poincar\'e
operator and let $L=Q^{-1}$ on the orthogonal complement of its
kernel. For matrices with $Q$ invertible we would simply write
\[
 \frac{\det(L-zI)}{\det L}=\det(I-zQ).
\]
What becomes of this elementary identity when the determinants have
to be regularized? We shall use the zeta determinant on the left and
the regularized Fredholm determinant on the right. The correction
needed to relate the two is the exponential of a polynomial. Its
coefficients involve both finite parts and residues of the spectral
zeta function. For the Neumann--Poincar\'e (NP) operator
these residues contain extrinsic curvature information. In particular, in
three dimensions the coefficient of the leading logarithmic term in the
large-parameter Fredholm determinant is a Willmore-type invariant.

We develop this relation, give the complete Euclidean spherical model,
and derive determinant comparisons from the weak majorization of Chapter~\ref{ch:kyfan}.
We also give a Selberg trace representation of the Fredholm determinant in
a Fuchsian model, where the NP operator is a function of the Laplacian on a
closed hyperbolic surface. The abstract determinant correspondence is an
application of the theorem of Hartmann and Lesch \cite{a:HartmannLesch2022}; the NP determinant theory
itself is also discussed in \cite[Section~5.8]{h:AKMP}. We distinguish the general
operator-theoretic identities from their geometric consequences and from
the open variational problems.

\paragraph{Historical background.}
Fredholm determinants already occur in early work on symmetrizable kernels
and on the Neumann--Poincar\'e problem. In his paper on symmetrizable integral
kernels, Privalov \cite[pp.~186--189]{h:Privalov1914} studies biorthogonal
systems for a kernel and its transpose. On pp.~188--189 he uses the iterated
kernel and the Taylor coefficients of the logarithm of the Fredholm
determinant to obtain a canonical product of genus at most one. In modern
notation, if $\mu_j$ are the nonzero operator eigenvalues (the reciprocals
of his characteristic parameters), the product on p.~189 has the form
\[
 D(z)=e^{az}\prod_j(1-z\mu_j)e^{z\mu_j}.
\]
The product is precisely the canonical product underlying $\det_2(I-zT)$
today; the exponential prefactor records the first-order normalization.
Privalov's hypotheses concern symmetrizable integral kernels, not the
full range of nonsmooth NP operators.

Carleman's dissertation \cite[Part~I, \S2, pp.~12, 19--23]{h:Carleman1916}
addresses the NP problem on domains with corners. He separates the singular
corner kernel $G$ from a bounded remainder $H$, solves the equation for
$G$ by successive approximations in a disk of the spectral parameter,
and applies Fredholm's method to the resulting parameter-dependent kernel
$\Omega(s,t;z)$. The determinant and its first minor are written explicitly
on p.~20; their quotient enters the resolvent formulas on pp.~23--24.
Formally, in operator notation, this is the factorization
\[
 I-z(G+H)=(I-zG)\bigl(I-z(I-zG)^{-1}H\bigr),
\]
where the first factor is invertible in the indicated region. This is an
early use of a determinant after isolating a noncompact singular part.
It is not an ordinary trace-class determinant of the entire corner operator.
The regularized determinants below concern the compact, smooth-boundary
realization; the distinction between these two settings is essential.
Together these historical constructions explain why symmetrization,
resolvent identities, and canonical products are natural in the spectral
theory of layer potentials.

\section{Regularized Fredholm determinants and zeta determinants}
\label{ch18:definitions}

Throughout the Euclidean sections let $\Omega\subset\mathbb R^d$, $d\geq3$,
be a bounded connected smooth domain with connected boundary $\Gamma$.
Write $m=d-1$, and let $K=K_\Omega=\frac12 B_\Omega$ be the reduced,
selfadjoint NP operator of Chapter~\ref{ch:bergman}. The equilibrium mode is omitted.
Set $Q=|K|$, and denote the nonzero eigenvalues of $K$ by $\lambda_j$, with
multiplicity. Thus $Q$ has positive eigenvalues $q_j=|\lambda_j|$;
$\|Q\|\leq1/2$. We use $\mathfrak S_p$ for the Schatten ideal, as in the
preceding chapters. For $p\in\mathbb N$, $p>m$, the Weyl estimates imply
$K,Q\in\mathfrak S_p$.

For a compact $T\in\mathfrak S_p$, its regularized Fredholm determinant is
\begin{equation}\label{ch18:fredholm}
 \det_p(I-zT)=\prod_j\left[(1-z\lambda_j(T))
 \exp\left(\sum_{k=1}^{p-1}\frac{z^k\lambda_j(T)^k}{k}\right)\right].
\end{equation}
The exponential factor is chosen so that in the logarithm of each
factor the powers of $z\lambda_j(T)$ of degrees $1,\ldots,p-1$ cancel.
The remaining series begins with the $p$th power, for which we have
absolute summability by the assumption $T\in\mathfrak S_p$.
For the selfadjoint operators used here the product converges locally
uniformly in $z\in\mathbb C$. It is entire, equals one at the origin,
and its zeros are the reciprocals of the nonzero eigenvalues, counted with
multiplicity. On the branch of the logarithm vanishing at zero,
\begin{equation}\label{ch18:fredholm-series}
 \log\det_p(I-zT)=-\sum_{k=p}^{\infty}
 \frac{z^k}{k}\operatorname{Tr}T^k,\qquad |z|\|T\|<1.
\end{equation}
For $T=K$ the even moments are $Z_K(k)$ and the odd moments
are $\eta_K(k)$ in the notation of Chapter~\ref{ch:zeta}. For
$T=Q$ all moments are $Z_K(k)$. Recall, for instance, the planar
examples of Proposition~\ref{prop:zeta-ellipse-disk}, where even
the ordinary Fredholm products converge. Write $u=q^k/2$ for
one of their common magnitudes. The contributions to the two
signed determinants are
\[
               (1-zu)(1+zu)\quad\hbox{and}\quad(1-zu)^2 .
\]
Passing to absolute values moves a zero from $-1/u$ to $1/u$
in the first product and leaves the second unchanged.

On $\mathcal H_*=(\ker K)^\perp$ define the positive selfadjoint inverse
$L=Q^{-1}$ by spectral calculus. Its spectral zeta function is
\begin{equation}\label{ch18:zeta}
 Z(s)=\operatorname{Tr}_{\mathcal H_*}L^{-s}
 =\sum_j q_j^s,\qquad \operatorname{Re}s>m.
\end{equation}
When $Z$ continues regularly to zero, put
\begin{equation}\label{ch18:zetadet}
 \det_\zeta L=\exp[-Z'(0)].
\end{equation}
Here it is the positive operator $L$ whose eigenvalues we multiply
in the regularized sense. If a vector belongs to $\ker K$, its factor
in \eqref{ch18:fredholm} is one. On this vector $Q$ cannot be inverted,
which explains the restriction to $\mathcal H_*$ in \eqref{ch18:zeta}.

In the zeta-determinant sections we assume that the NP principal symbol is
elliptic (for example, all principal curvatures of $\Gamma$ are positive).
By the complex-power construction of Theorem~\ref{thm:riem-zeta-residue}, $Z$ is meromorphic,
with at most simple poles at $m,m-1,\ldots$, and is regular at zero.
One may work on the full boundary bundle by extending the reduced energy
realization by zero on the excluded equilibrium mode and replacing the
zero eigenvalues by one in the inverse construction. Removing these
finitely many auxiliary modes changes the zeta function only by an entire
function. In particular, it does not change its residues.

\section{Relations between Fredholm and zeta-regularized determinants}
\sectionmark{Fredholm and zeta-regularized determinants}
\label{ch18:shift}

To see which coefficients have to be compared, take a finite
positive matrix $L$ with inverse $Q$. Applying
\eqref{ch18:fredholm} to its finitely many factors gives
\[
 \frac{\det(L-zI)}{\det L}
 =\det_p(I-zQ)\exp\left(-\sum_{k=1}^{p-1}
                    \frac{z^k}{k}\Tr Q^k\right).
\]
Thus even in finite dimensions the polynomial appears as soon
as we regularize one side. In our problem the very traces in
this polynomial may be divergent. Their replacements can be
read from the first two coefficients of a Laurent expansion.

For positive integers $k$ write
\begin{equation}\label{ch18:resfinite}
 Z(k+w)=\frac{R_k}{w}+C_k+O(w),\quad
 R_k=\operatorname*{Res}_{s=k}Z(s),\quad
 C_k=\operatorname*{FP}_{s=k}Z(s).
\end{equation}
At regular points $R_k=0$ and $C_k=Z(k)$. Let $H_0=0$ and
$H_j=\sum_{a=1}^j a^{-1}$.

\begin{theorem}[Relation between zeta and regularized Fredholm determinants]\label{ch18:thm-shift}
Under the ellipticity assumption above and for an integer $p>m$,
\begin{equation}\label{ch18:shiftformula}
\begin{split}
 \frac{\det_\zeta(L-z)}{\det_\zeta L}
 &=\det_p(I-zQ)\exp[-P_p(z)],\\
 P_p(z)&=\sum_{k=1}^{p-1}\frac{z^k}{k}
             (C_k+H_{k-1}R_k).
\end{split}
\end{equation}
The equality holds initially for $|z|\|Q\|<1$, with the spectral cut along
the negative real axis. In particular it holds for every real $z\leq0$,
by continuation in the slit plane $\mathbb C\setminus[\|Q\|^{-1},\infty)$.
The right side defines the entire continuation of the normalized shifted
zeta determinant.
\end{theorem}

\begin{proof}
This is the determinant comparison of Hartmann and Lesch applied to
$L=Q^{-1}$ (\emph{Zeta and Fredholm determinants of self-adjoint operators},
J. Funct. Anal. 283 (2022), no.~1, art.~109491). We give the direct
calculation to fix the normalization and the signs of the correction terms.
On the eigenvector corresponding to $q_j>0$ the shifted inverse
power has eigenvalue $q_j^w(1-zq_j)^{-w}$. Expanding the second
factor by the binomial theorem and summing over $j$, we obtain,
for $|z|\|Q\|<1$ and initially $\operatorname{Re}w>m$,
\begin{equation}\label{ch18:binomial}
 \operatorname{Tr}(L-z)^{-w}
 =Z(w)+\sum_{k=1}^\infty\frac{(w)_k}{k!}z^kZ(w+k),
\end{equation}
where $(w)_k=w(w+1)\cdots(w+k-1)$. Split the sum at $k=p$.
The tail is normally convergent in a neighborhood of $w=0$,
locally uniformly for $|z|\|Q\|<1$, by the Schatten estimate and
$|Z(w+k)|\leq\sum_j q_j^{k+\operatorname{Re}w}$.
For $1\le k<p$, the function $Z(w+k)$ may have a simple pole at
$w=0$. To compute the coefficient of $w$ in the product we must
therefore retain the quadratic term in the other factor. Factoring
out $w/k$ leaves $\prod_{a=1}^{k-1}(1+w/a)$, so that
\[
 \frac{(w)_k}{k!}=\frac{w}{k}
       +\frac{H_{k-1}}{k}w^2+O(w^3).
\]
The product of the linear term with the finite part and the product
of the quadratic term with the pole both contribute to the derivative.
In the notation of \eqref{ch18:resfinite}, we obtain
\[
 \left.\frac{d}{dw}\left(\frac{(w)_k}{k!}Z(w+k)\right)\right|_{w=0}
 =\frac{C_k+H_{k-1}R_k}{k}.
\]
For $k\ge p$ the function $Z$ is regular at $k$, and the derivative
is $\Tr Q^k/k$. Thus on taking the negative derivative of
\eqref{ch18:binomial}, the term $Z(w)$ gives $\log\det_\zeta L$,
the finite sum gives $-P_p(z)$, and the tail gives
$\log\det_p(I-zQ)$ by \eqref{ch18:fredholm-series}. This proves
\eqref{ch18:shiftformula} locally. On the slit plane the shifted
elliptic realization admits the same spectral cut; holomorphic
continuation proves the remaining assertion. The entire continuation
follows from the regularized product.
\end{proof}

The correction polynomial is not purely local: its residues are local
symbol invariants, while its finite parts generally depend on the full
spectrum. In particular the equality of two zeta determinants at a single
point does not imply isospectrality. The normalized shifted determinant,
by contrast, has the same zero divisor as $\det_p(I-zQ)$.

If the principal symbol of $K$ is positive, its negative spectral subspace
is finite dimensional by ellipticity and the sharp G\aa rding inequality
(or by comparison with a positive elliptic realization). The signed
Fredholm determinant can then be recovered from the absolute one:
\begin{equation}\label{ch18:signed}
 \det_p(I-zK)=\det_p(I-zQ)
 \prod_{\lambda_j<0}\left\{\frac{1+zq_j}{1-zq_j}
 \exp\left[-2\sum_{\substack{1\leq k<p\\k\ \mathrm{odd}}}
                      \frac{z^kq_j^k}{k}\right]\right\}.
\end{equation}
Here the apparent poles cancel corresponding zeros in the absolute
product, so the equality is understood by continuation. Formula
\eqref{ch18:signed} follows by dividing the individual factors in
\eqref{ch18:fredholm}; the finite correction must not be discarded merely
because the principal symbol is positive.

\section{Geometric coefficients in dimension three}
\label{ch18:willmore}

In $d=3$ one may take $p=3$. Write $W(\Gamma)=\int_\Gamma H^2\,dS$,
where $H=(\kappa_1+\kappa_2)/2$, and let $\chi(\Gamma)$ be the Euler
characteristic. Theorems~\ref{thm:iso-dixmier} and~\ref{thm:iso-zeta} give
\begin{equation}\label{ch18:R2}
 R_2=2\operatorname{Tr}_\omega Q^2
     =\frac{3W(\Gamma)-2\pi\chi(\Gamma)}{64\pi}.
\end{equation}
For a positive principal symbol, $R_1=0$ as well. Indeed the local kernel
of the Euclidean NP operator is a smooth numerator divided by a power
of the Euclidean chord length. In boundary coordinates its expansion in
the distance to the diagonal consists of homogeneous terms without a
logarithmic term of degree zero. The coefficient of the logarithmic
singularity is the residue density of a classical pseudodifferential
operator, so $\operatorname{Wres}K=0$ on the boundary realization.
Conjugation to the energy realization preserves the residue, and replacing
finitely many negative eigenvalues by their moduli is a smoothing
perturbation. Thus $R_1=\operatorname{Wres}Q=0$. This argument does not
assert that $C_1=Z(1)$ vanishes.

\begin{theorem}[Willmore correction to the determinant]\label{ch18:thm-willmore}
Suppose $d=3$ and the principal symbol of $K$ is positive. Then
\begin{equation}\label{ch18:willmore-correction}
\begin{split}
 \frac{\det_\zeta(L-z)}{\det_\zeta L}
 &=\det_3(I-zQ)\exp\bigg[-zC_1-\frac{z^2}{2}C_2\\
 &\hspace{37mm}-\frac{3W(\Gamma)-2\pi\chi(\Gamma)}{128\pi}z^2\bigg].
\end{split}
\end{equation}
\end{theorem}
\begin{proof}
Take $p=3$ in Theorem~\ref{ch18:thm-shift}, use $H_0=0$, $H_1=1$,
and substitute \eqref{ch18:R2}.
\end{proof}

More generally, in arbitrary dimension the logarithmic counterterms are
controlled by $R_k=\operatorname{Wres}Q^k$ for $1\leq k\leq m$, by
Seeley's complex powers. In particular the lower residues investigated
in Question~\ref{q:riem-zeta-lower} occur naturally in the polynomial $P_p$. Their explicit
curvature formulas are not required for the determinant correspondence.

\section{Explicit determinant formulas on balls}
\label{ch18:sphere}

For the ball $B\subset\mathbb R^3$, with the equilibrium eigenvalue omitted,
$\lambda_\ell=1/[2(2\ell+1)]$ with multiplicity $2\ell+1$, $\ell\geq1$.
Multiplying the $s$th power of each eigenvalue by its multiplicity
leaves $2^{-s}(2\ell+1)^{1-s}$. We must therefore sum over the odd
integers beginning with three. Removing the term corresponding to
$1$ gives the formula obtained in Chapter~\ref{ch:zeta},
Section~\ref{sec:zeta-balls},
\begin{equation}\label{ch18:spherezeta}
 Z_B(s)=2^{-s}\big[(1-2^{1-s})\zeta_{\mathrm R}(s-1)-1\big].
\end{equation}
Using $\zeta_{\mathrm R}(0)=-1/2$,
$\zeta_{\mathrm R}(-1)=-1/12$, and the Laurent expansion at one gives
\begin{equation}\label{ch18:spherevalues}
\begin{gathered}
 C_1=-\tfrac12,\qquad R_2=\tfrac18,\qquad
 C_2=\tfrac{\gamma}{8}-\tfrac14,\\
 Z_B(0)=-\tfrac{11}{12},\qquad
 Z_B'(0)=\tfrac34\log2-\zeta_{\mathrm R}'(-1),
\end{gathered}
\end{equation}
where $\gamma$ is Euler's constant. In the computation of $C_2$, the
first derivative of $2^{-s}(1-2^{1-s})$ at $s=2$ is zero. The Glaisher--
Kinkelin constant $A_G$ satisfies $\log A_G=1/12-\zeta_{\mathrm R}'(-1)$,
whence
\begin{equation}\label{ch18:spheredet}
 \det_\zeta L_B=2^{-3/4}\exp(\zeta_{\mathrm R}'(-1))
              =\frac{e^{1/12}}{2^{3/4}A_G}.
\end{equation}
Consequently the exact shifted identity becomes
\begin{equation}\label{ch18:sphereshift}
 \det_\zeta(L_B-z)=\frac{e^{1/12}}{2^{3/4}A_G}
       e^{z/2+(1-\gamma)z^2/16}\det_3(I-zK_B).
\end{equation}
The remaining factor has the convergent product
\[
 \det_3(I-zK_B)=\prod_{\ell=1}^\infty
 \left[\left(1-\frac{z}{2(2\ell+1)}\right)
 \exp\left(\frac{z}{2(2\ell+1)}+
            \frac{z^2}{8(2\ell+1)^2}\right)\right]^{2\ell+1}.
\]
All these quantities are independent of the radius, in accordance with
the Euclidean dilation invariance of the NP spectrum.

Adding the equilibrium eigenvalue adds $2^{-s}$ to $Z_B(s)$ and to the
zeta function of any domain under the standing connectedness assumptions.
It leaves the residues unchanged, multiplies $\det_\zeta L$ by two, and
multiplies $\det_p(I-zQ)$ by the factor for $q=1/2$ in
\eqref{ch18:fredholm}. This explains why the full and reduced formulas
must not be mixed.

\section{Large-parameter asymptotics and finite parts}
\label{ch18:large}

Let $D_p(t)=\det_p(I+tQ)$ for $t>0$. The following expansion shows how the
curvature and the zeta determinant are encoded by a single Fredholm
determinant. The hypotheses here include ellipticity, unlike the
majorization inequalities of the next section.

\begin{theorem}[Large-parameter determinant expansion]\label{ch18:thm-asymp}
For $m=d-1$, $p=m+1$ and $Q$ elliptic as above,
\begin{equation}\label{ch18:generalasymp}
\begin{split}
 \log D_p(t)={}&\sum_{k=1}^{m}(-1)^kt^k
       \left[\frac{R_k}{k}\log t+\frac{C_k}{k}-\frac{R_k}{k^2}\right]\\
 &+Z(0)\log t+Z'(0)+o(1),\qquad t\longrightarrow\infty.
\end{split}
\end{equation}
In particular
\begin{equation}\label{ch18:finitepart}
 \operatorname*{FP}_{t\to\infty}\log D_p(t)=Z'(0),\qquad
 \det_\zeta L=\exp\left[-\operatorname*{FP}_{t\to\infty}\log D_p(t)\right],
\end{equation}
where the finite part is the constant coefficient after all displayed
positive-power and logarithmic terms have been subtracted.
\end{theorem}

\begin{proof}
We begin by taking the logarithm of one factor of the regularized
product. The sum of these logarithms at $x=tq_j$ is $\log D_p(t)$.
For this purpose put
\[
 f_p(x)=\log(1+x)+\sum_{k=1}^{p-1}(-1)^kx^k/k.
\]
Since $f_p'(x)=(-1)^{p-1}x^{p-1}/(1+x)$, integration by parts and the beta
integral give, for $p-1<\operatorname{Re}s<p$,
\[
 \int_0^\infty f_p(x)x^{-s-1}\,dx=\frac{\pi}{s\sin\pi s}.
\]
By Mellin inversion and absolute convergence of the spectral sum, for
$m<c<p$,
\begin{equation}\label{ch18:mellin}
 \log D_p(t)=\frac1{2\pi i}\int_{c-i\infty}^{c+i\infty}
       \frac{\pi}{s\sin\pi s}\,Z(s)t^s\,ds.
\end{equation}
The usual sectorial heat calculus for a positive classical elliptic
operator of order one justifies moving this line to
$\operatorname{Re}s=-\epsilon$, $0<\epsilon<1$. More explicitly, apply the
Mellin representation of $Z(s)\Gamma(s)$ to the heat trace of the
positive elliptic extension of $L$, subtract finitely many small-time
asymptotic terms, and rotate the heat integration ray by a fixed angle
of absolute value less than $\pi/2$. The sectorial heat expansion and
Stirling's formula give on fixed vertical strips, away from poles, a
polynomial bound times $e^{\delta|\operatorname{Im}s|}$ for any fixed
$\delta>0$. Finite spectral corrections are harmless. Taking
$\delta<\pi$ gives absolute convergence on the shifted line and an
$O(t^{-\epsilon})$ remainder. Equivalently one may use the large-parameter
expansion theorem of Hartmann and Lesch in the classical elliptic case.

At a positive integer $k$ one has
\[
 \frac{\pi}{s\sin\pi s}=
 (-1)^k\left[\frac1{k(s-k)}-\frac1{k^2}+O(s-k)\right].
\]
When $R_k\ne0$, multiplication by $Z(s)$ introduces a double pole.
The coefficient of $(s-k)^{-1}$ therefore receives a contribution
from the linear term in
$t^s=t^k(1+(s-k)\log t+O((s-k)^2))$. By \eqref{ch18:resfinite}
the residue of the integrand is
\[
 (-1)^kt^k\left(\frac{R_k}{k}\log t+
                  \frac{C_k}{k}-\frac{R_k}{k^2}\right).
\]
This formula includes the case $R_k=0$. At zero the factor
$\pi/(s\sin\pi s)$ itself has expansion $s^{-2}+O(1)$, while $Z$
is regular. The residue there is consequently $Z(0)\log t+Z'(0)$.
There are no other poles between the two lines, which proves
\eqref{ch18:generalasymp}.
\end{proof}

For $d=3$ and a positive principal symbol this reads
\begin{equation}\label{ch18:3asymp}
\begin{split}
 \log\det_3(I+tQ)={}&\frac{R_2}{2}t^2\log t
     +\left(\frac{C_2}{2}-\frac{R_2}{4}\right)t^2\\
 &-C_1t+Z(0)\log t+Z'(0)+o(1).
\end{split}
\end{equation}
In particular,
\begin{equation}\label{ch18:willmorelimit}
 \lim_{t\to\infty}\frac{\log\det_3(I+tQ)}{t^2\log t}
       =\frac{3W(\Gamma)-2\pi\chi(\Gamma)}{128\pi}.
\end{equation}
For the sphere \eqref{ch18:3asymp} becomes
\begin{equation}\label{ch18:ballasymp}
\begin{split}
 \log\det_3(I+tK_B)={}&\frac{t^2}{16}\log t
   +\frac{2\gamma-5}{32}t^2+\frac t2\\
 &-\frac{11}{12}\log t+\frac34\log2-\zeta_{\mathrm R}'(-1)+o(1).
\end{split}
\end{equation}
The sign in \eqref{ch18:finitepart} is important: the constant term of the
logarithm of the Fredholm determinant is the \emph{negative} logarithm
of the zeta determinant of the inverse modulus.

\section{Isoperimetric determinant inequalities}
\label{ch18:iso}

The comparison with the ball can be made directly on the
Fredholm side. Here we may drop the ellipticity assumption,
since the products converge on every smooth Euclidean domain
under our standing hypotheses. Put $Q_B=|K_B|$ for a ball in
$\mathbb R^d$. By Corollary~\ref{k:cor:singdominance} we have
$s(Q_B)\prec_w s(Q)$. To apply Theorem~\ref{thm:iso-convex} we
must determine for each sign of the parameter which logarithm
of a regularized factor is convex. This will account for the
dependence on the parity of $p$.

\begin{theorem}[Sharp inequalities for regularized determinants]\label{ch18:thm-iso}
Let $p>m$ be an integer. For every $t>0$,
\begin{equation}\label{ch18:isoplus}
 (-1)^{p-1}\log\det_p(I+tQ)
 \geq(-1)^{p-1}\log\det_p(I+tQ_B).
\end{equation}
For $0<z<2$ one also has
\begin{equation}\label{ch18:isominus}
 \det_p(I-zQ)\leq\det_p(I-zQ_B).
\end{equation}
Equality in either comparison, at any one allowed positive parameter,
holds precisely for balls.
\end{theorem}
\begin{proof}
The negative-shift comparison is Corollary~\ref{cor:iso-det}. For the
positive shift we wish to apply the comparison for increasing convex
functions to the logarithm of each factor. Its sign depends on the
parity of $p$, as is seen from the derivative of $f_p$ computed above.
Accordingly, set $F(x)=(-1)^{p-1}f_p(tx)$. Direct differentiation gives
\[
 F'(x)=\frac{t^p x^{p-1}}{1+tx},\qquad
 F''(x)=\frac{t^p x^{p-2}[(p-1)+(p-2)tx]}{(1+tx)^2}.
\]
Thus $F$ is increasing and strictly convex for $x>0$, with $F(0)=0$
and $F(x)=O(x^p)$ at zero. Its traces are finite. Theorem~\ref{thm:iso-convex} gives
\eqref{ch18:isoplus}, including the equality case. In odd regularization
order the inequality is in the increasing direction for the determinant
itself, and in even order it is reversed.
\end{proof}

In dimension three, \eqref{ch18:isoplus} says
$\det_3(I+tQ)\geq\det_3(I+tQ_B)$ for all $t>0$.
For elliptic domains the large-parameter limit in
\eqref{ch18:willmorelimit} gives another route from the Ky Fan hierarchy
to the inequality $3W(\Gamma)-2\pi\chi(\Gamma)\geq8\pi$.
Even without ellipticity, the leading limit follows from the singular
value Weyl law by integrating the counting function against $f_3'$.
Indeed if $n_Q(u)\sim D u^{-2}$ as $u\downarrow0$, then
\[
 \log D_3(t)=\int_0^{\|Q\|}\frac{t^3u^2}{1+tu}n_Q(u)\,du,
 \qquad \frac{\log D_3(t)}{t^2\log t}\longrightarrow D.
\]
To see the limit, split at a fixed small $u_0$ and use the two-sided
bounds $(D-\varepsilon)u^{-2}\leq n_Q(u)\leq(D+\varepsilon)u^{-2}$
on $(0,u_0)$; the contribution above $u_0$ is $O(t^2)$.
The coefficient agrees with \eqref{ch18:R2} since $R_2=2D$ in the
elliptic case. Here the critical coefficient is understood as a real
one-sided limit if meromorphic continuation is not available.

\subsection{A quantitative determinant deficit}
In the notation of Theorem~\ref{thm:iso-hessian} put
\[
 a_d=\frac{d-2}{2d},\qquad
 E(\Omega)=\frac1{(d-1)|\Omega|}\int_\Omega
        \left|\nabla^2U_\Omega+\frac1dI\right|_F^2\,dx.
\]
That theorem gives $\lambda_1^+(K)\geq a_d+E(\Omega)$, whereas
$\|Q_B\|=a_d$. Define the nonnegative Riesz-mean deficit
\[
 \mathcal R(u)=\operatorname{Tr}(Q-uI)_+
              -\operatorname{Tr}(Q_B-uI)_+,\qquad u>0.
\]
Weak majorization gives $\mathcal R(u)\geq0$ and, for $u\geq a_d$,
$\mathcal R(u)\geq(a_d+E(\Omega)-u)_+$.
The convex trace representation in Theorem~\ref{thm:iso-convex} therefore yields
\begin{equation}\label{ch18:quantitative}
\begin{split}
 &(-1)^{p-1}\log\frac{\det_p(I+tQ)}{\det_p(I+tQ_B)}\\
 &\quad=\int_0^\infty F''(u)\mathcal R(u)\,du\\
 &\quad\geq F(a_d+E(\Omega))-F(a_d)-F'(a_d)E(\Omega),
\end{split}
\end{equation}
where $F(x)=(-1)^{p-1}f_p(tx)$ as in the proof above.
In particular the deficit controls $E(\Omega)^2$ with a positive constant
depending only on $d,p,t$, since $F''$ has a positive minimum on
$[a_d,1/2]$. This is a quantitative spectral-to-potential estimate, not
yet a geometric distance estimate from the domain to a ball.

\section[NP determinants in a Fuchsian model]{Neumann--Poincar\'e determinants and the Selberg trace formula in a Fuchsian model}
\label{ch18:selberg}

Let $X$ be a closed connected hyperbolic surface, $X=G\backslash\mathbb H^2$,
with $G$ torsion free and cocompact. Equip $M=\mathbb R\times X$ with
$dr^2+\cosh^2r\,g_X$. Fix $R\in\mathbb R$ and separate the two ends by
$X_R=\{R\}\times X$. Unlike the preceding Euclidean setting both sides
are noncompact; we impose zero data at the respective conformal infinities
for the harmonic Dirichlet problems. Denote the two positive DtN operators
by $A_R$ (left) and $B_R$ (right). Define the two-sided NP realization by
\begin{equation}\label{ch18:fuchsianK}
 K_R=\tfrac12(A_R+B_R)^{-1/2}(B_R-A_R)(A_R+B_R)^{-1/2}.
\end{equation}
This is the analogue of Chapter~\ref{ch:riemannian} for the stated choice of end conditions.
In this model we initially retain all modes, including the constant one.
There is no equilibrium eigenvalue $1/2$ to remove by the Euclidean rule.

Our purpose in making this choice of ambient manifold is that on each
slice the same eigenfunctions of $-\Delta_X$ can be used for both
Dirichlet problems. We first calculate the scalar by which $K_R$ acts
on one such eigenfunction. This will provide the test function needed
in the Selberg trace formula.

\subsection{The exact spectral multiplier}
Let $-\Delta_X\phi_j=\mu_j\phi_j$, with $\mu_j=1/4+\rho_j^2$, using
imaginary $\rho_j$ for eigenvalues below $1/4$. Separation of variables
reduces the harmonic equation to
\[
 f''+2\tanh r\,f'-\mu_j\operatorname{sech}^2r\,f=0.
\]
Introduce $t=\arcsin(\tanh r)$, $T=\arcsin(\tanh R)$, and
$f=(\cos t)^{1/2}v$. The resulting one-dimensional equation is
\[
 (\mathcal H+\rho_j^2)v=0,\qquad
 \mathcal H=-\frac{d^2}{dt^2}+\frac{3}{4\cos^2t},\quad
 -\tfrac\pi2<t<\tfrac\pi2.
\]
Use the Friedrichs realization of $\mathcal H$, so the selected solutions
behave as $(\cos t)^{3/2}$ at the corresponding endpoint. Put
$D_\rho(t)=(\mathcal H+\rho^2)^{-1}(t,t)$, the diagonal Green function.
Then
\begin{equation}\label{ch18:multiplier}
 K_R\phi_j=k_R(\rho_j)\phi_j,\qquad
 k_R(\rho)=\tfrac12\big[\tan T\,D_\rho(T)-D_\rho'(T)\big].
\end{equation}
Here $D_\rho'$ is the derivative of the diagonal function. Indeed, if
$p_\pm=v_\pm'/v_\pm$ are the logarithmic derivatives of the right and
left endpoint solutions (with $p_-$ corresponding to the left), then
$D=1/(p_--p_+)$ and $D'=(p_-+p_+)D$. The two DtN eigenvalues are
$\cos T(p_--\tfrac12\tan T)$ and
$\cos T(-p_++\tfrac12\tan T)$, giving \eqref{ch18:multiplier}.
For $\mu_0=0$ the original radial equation has solutions proportional to
$1\pm\tanh r$, so $k_R(i/2)=\tfrac12\tanh R$.

\subsection{Admissibility and the trace formula}
The factorization
$\mathcal H=(\partial_t+\tfrac32\tan t)^*(\partial_t+\tfrac32\tan t)+9/4$
shows that its resolvent, and hence the even multiplier $k_R$, is
holomorphic in $|\operatorname{Im}\rho|<3/2$. On every closed smaller
strip the interior high-energy Green function expansion gives, for
$\operatorname{Re}\rho\to+\infty$,
\[
 D_\rho(T)=\frac1{2\rho}+O_R(|\rho|^{-3}),\qquad
 D_\rho'(T)=O_R(|\rho|^{-2}).
\]
These estimates are local in $T$: one constructs the resolvent parametrix
near $T$ with leading kernel $e^{-\rho|t-u|}/(2\rho)$, iterates the smooth
potential on a slightly larger interior interval, and controls the
cutoff error by the resolvent bound and interior elliptic estimates.
Equivalently they follow from the parameter-dependent one-dimensional
elliptic calculus away from the endpoints. The evenness handles the other
end of the strip. In particular
\begin{equation}\label{ch18:kdecay}
 k_R(\rho)=\frac{\sinh R}{4\rho}+O_R(|\rho|^{-2})
 \quad(\operatorname{Re}\rho\to+\infty).
\end{equation}
The Weyl law on $X$ implies $K_R\in\mathfrak S_p$ for $p>2$.

For a fixed $1/2<\sigma<3/2$, let
$M_\sigma=\sup_{|\operatorname{Im}\rho|\leq\sigma}|k_R(\rho)|$.
For $|z|M_\sigma<1$ set
\begin{equation}\label{ch18:hz}
 h_z(\rho)=\log(1-zk_R(\rho))+zk_R(\rho)
                 +\tfrac12z^2k_R(\rho)^2,
 \quad \widehat h_z(u)=\frac1{2\pi}\int_{\mathbb R}e^{i\rho u}h_z(\rho)\,d\rho.
\end{equation}
If $R=0$, the multiplier vanishes identically and the formulas are
trivial. Otherwise the chosen logarithm is the convergent power series
at the origin. It is even and holomorphic in the strip, and
$h_z(\rho)=O((1+|\rho|)^{-3})$. Shifting the Fourier contour gives
$|\widehat h_z(u)|\leq C_{R,z,\sigma}e^{-\sigma|u|}$.
Thus this is an admissible Selberg test function (in the convention of
Buser's \emph{Geometry and spectra of compact Riemann surfaces}, cited
in Chapter~\ref{ch:zeta}).

\begin{theorem}[Selberg trace formula for the determinant in the Fuchsian model]\label{ch18:thm-selberg}
For the Fuchsian realization \eqref{ch18:fuchsianK}, and for $z$ in the
neighborhood of zero just specified,
\begin{equation}\label{ch18:selbergformula}
\begin{split}
 \log\det_3(I-zK_R)={}&\frac{|X|}{4\pi}
    \int_{\mathbb R}\rho\tanh(\pi\rho)h_z(\rho)\,d\rho\\
 &+\sum_{\gamma\ \mathrm{primitive}}\sum_{a=1}^\infty
    \frac{\ell_\gamma}{2\sinh(a\ell_\gamma/2)}
    \widehat h_z(a\ell_\gamma).
\end{split}
\end{equation}
The geodesic sum is absolutely convergent, with primitive conjugacy
classes counted in the standard Selberg convention. Equivalently, for
$1/2<\sigma<3/2$ and $|z|M_\sigma<1$, its second line equals
\begin{equation}\label{ch18:selberglogder}
 \frac1{2\pi}\int_{\mathbb R}h_z(\rho+i\sigma)
 \frac{\mathcal Z_X'(1/2+\sigma-i\rho)}
      {\mathcal Z_X(1/2+\sigma-i\rho)}\,d\rho,
\end{equation}
where $\mathcal Z_X$ denotes the Selberg zeta function.
\end{theorem}
\begin{proof}
The spectral sum $\sum_j h_z(\rho_j)$ equals the logarithm of the
regularized determinant by \eqref{ch18:fredholm} and
\eqref{ch18:multiplier}. Apply the Selberg trace formula to $h_z$.
To check convergence of the geodesic sum, note that the Fourier
transform at a length $u$ supplies a factor $O(e^{-\sigma u})$,
and the reciprocal hyperbolic sine in the denominator supplies a
further factor $O(e^{-u/2})$ for large $u$. Since $\sigma+1/2>1$,
these factors suffice for absolute convergence in view of the growth
rate of the number of primitive geodesics. For
\eqref{ch18:selberglogder} we use the shifted Fourier contour in each
term and the absolutely convergent expansion
\[
 \frac{\mathcal Z_X'(w)}{\mathcal Z_X(w)}
 =\sum_\gamma\sum_{a\geq1}
   \frac{\ell_\gamma e^{-wa\ell_\gamma}}{1-e^{-a\ell_\gamma}},
 \qquad\operatorname{Re}w>1.
\]
Absolute convergence justifies exchanging the sum and integral.
\end{proof}

Replacing $h_z$ by $k_R^n$, $n\geq3$, gives the NP--Selberg trace identity
for $\operatorname{Tr}K_R^n$. If one chooses to exclude the constant mode, the corresponding formula
is obtained by subtracting $h_z(i/2)$ from the right side of
\eqref{ch18:selbergformula}. The local logarithmic identity determines
an entire Fredholm determinant by analytic continuation, but its
geodesic series is only asserted in the domain of admissibility above.
In particular no global branch of the logarithm is asserted.

For $R\ne0$, the leading multiplier \eqref{ch18:kdecay} gives the
critical coefficient
\begin{equation}\label{ch18:fuchsian-res}
 \lim_{s\downarrow2}(s-2)\operatorname{Tr}|K_R|^s
       =\frac{|X|\sinh^2R}{32\pi}
       =\frac{g-1}{8}\sinh^2R,
\end{equation}
where $g$ is the genus. This follows from the surface Weyl law
$\mu_j\sim4\pi j/|X|$ and Gauss--Bonnet. Thus for a known nonzero $R$
the NP spectrum determines the genus. If $R=0$, reflection symmetry
instead gives $K_0=0$. The inverse question of recovery of the full
Laplace spectrum requires additional information, for example injectivity
of the multiplier as a function of $\mu\geq0$.

\section{Further directions}
\label{ch18:questions}

\paragraph{The zeta determinant and isoperimetric problems.}
Theorem~\ref{ch18:thm-iso} gives a sharp comparison of Fredholm
determinants, but it does not give an inequality for
$\det_\zeta |K|^{-1}$. Subtracting different divergent polynomials in
\eqref{ch18:generalasymp} need not preserve an ordering. The following
question is therefore independent of the already established Fredholm
comparison: among smooth domains with positive principal curvatures,
does the ball extremize $\det_\zeta |K|^{-1}$? Even the sign of the second
variation merits investigation. For a normal graph
$\Gamma_\varepsilon=\{(1+\varepsilon f(\theta))\theta:\theta\in S^{d-1}\}$,
one may study
\[
 \left.\frac{d^2}{d\varepsilon^2}\right|_{\varepsilon=0}
       \log\det_\zeta |K_{\Omega_\varepsilon}|^{-1}.
\]
A rigorous variation formula requires control of the meromorphic
continuation under shape variation and of possible kernel crossings.
Dilation and translation invariance impose null directions at the ball;
no definite sign is claimed here.

\paragraph{Higher curvature coefficients.}
In \eqref{ch18:generalasymp}, the coefficient of $t^k\log t$ is
\[
 (-1)^kR_k/k.
\]
Computing these lower Wodzicki residues in terms of the
second fundamental form, its covariant derivatives, and ambient
curvature would provide a sequence of local invariants in higher
dimension. The finite parts $C_k$ contain additional nonlocal data.
This problem is a determinant formulation of Question~\ref{q:riem-zeta-lower}.

\paragraph{Nonelliptic and planar operators.}
In the Schatten range, Fredholm determinants exist even when
the NP symbol has zeros, while complex powers of the inverse modulus
may fail to have the regular meromorphic behavior used here. In the
planar ellipse model of Chapter~\ref{ch:zeta}, Section~\ref{sec:zeta-planar}, $Z(s)=2^{1-s}q^s/(1-q^s)$,
$0<q<1$, has a pole at zero. One may define a finite-part determinant
$\exp[-\operatorname*{FP}_{s=0}Z'(s)]$ under a fixed convention, but
this is a different renormalization and needs its own shift and
large-parameter formulas. No such convention is needed for
$\det_1(I-zK)$ in this trace-class model.

\paragraph{Length spectra and higher-dimensional models.}
Theorem~\ref{ch18:thm-selberg} links NP determinants to closed geodesics
on a surface in a separable Fuchsian geometry. In higher dimensions a
corresponding warped product leads to a one-dimensional resolvent with
potential $(n^2-1)/(4\cos^2t)$ for an $n$-dimensional hyperbolic base.
A higher-dimensional Selberg formula would also record the normal
holonomy of closed geodesics. Extensions beyond this separable geometry,
and recovery of length spectra from NP data alone, remain open here.

\medskip
Let us finally return to the parameter in the integral equation.
A nonzero eigenvalue $\lambda$ singles out the value $z=1/\lambda$
at which $I-zK$ ceases to be invertible. The regularizing
exponentials leave all these points and their multiplicities
unchanged. In comparing two domains, however, we have compared
values of the determinants away from their zeros. For this
purpose the exponentials matter. The correction terms in
\eqref{ch18:shiftformula} help explain why the variational question
for the zeta determinant is still open.

% ============================================================================
% Open problems and further directions
% ============================================================================
\chapter*{Open Problems and Further Directions}\label{ch:epilogue}\label{h:sec:questions}
\markboth{EPILOGUE: FURTHER DIRECTIONS}{EPILOGUE: FURTHER DIRECTIONS}

We began with the identity $-\Delta U_\Om=1$. Its most elementary
consequence for us was that the sum of the diagonal entries of
$-\nabla^2U_\Om$ is the same for every body. At the opposite
extreme, constancy of the whole matrix identifies the ellipsoids.
What if the matrix is nearly constant? For definiteness we could
subtract its mean and measure the remainder in mean square.
Corollary~\ref{cor:iso-decomp} tells us what this would mean in
operator language. It asks how far the operator carries the
constant fields out of their own space.

This question suggests several others. We group them according
to the data one is given, beginning with measurements on a
single space of polynomial fields. We also include two estimates
bearing on the approximation and kernel questions below.

\section*{Polynomial invariance and quantitative geometric stability}
\topicmark{rigidity-quantitative}
Let $P_L$ be the orthogonal projection onto $\FF_L$, and write
$X_L=(I-P_L)B_\Om P_L$. For a fixed $L$, vanishing of $X_L$ or
$\mathcal R_L$ characterizes ellipsoids. We have two ways to
measure a departure from this situation. Proposition~\ref{prop:interior-defect}
controls the third derivatives of the Newtonian potential in the
interior by $\|X_L\|$. In \eqref{h:eq:quant-moment} it is the
gradient of the torsion function that we compare with a linear
field. Can either estimate be converted into a bound for the
distance to the family of ellipsoids, after normalization of the
domain? In the first approach one has to pass from estimates on
interior sets to information about the boundary itself.

Suppose, for example, that we keep a smooth nonellipsoidal domain
fixed and let $L$ increase. Polynomial density
(Theorem~\ref{a:thm:density}) and compactness of $B_\Om$ imply that
$\|X_L\|\to0$. The distance of the domain to the family of ellipsoids
has of course remained unchanged. Thus any proposed stability estimate
must specify the degree as well as the distance, the normalization of
scale and the geometric restrictions on the domains.

One must also specify which quantity is to be small. The volume trace
alone is insufficient, since $T_1=1$ for every domain and $T_L=L$ at
every degree in the plane. It would be useful to compare quantitatively
the boundary Schur complement, the part of $B_\Om\FF_L$ orthogonal to
$\FF_L$, and the difference between the two ordered eigenvalue sums.

\section*{The degree of a harmonic extension}
\topicmark{khavinson-shapiro-conjecture-higher-dimensions}
Suppose that every polynomial on the boundary has a harmonic
polynomial extension. Let $s(m)$ be the least integer for which
$\Pcal_m|_\Gamma\subseteq\mathcal T_{s(m)}$, where $\Pcal_m$
denotes the polynomials of degree at most $m$ in $d$ variables.
Chapter~\ref{ch:planarks} obtains $s(m)\le m+C_\Om$ in the plane.
How much of this estimate is really needed in higher dimensions?

Suppose, for instance, that the boundary ideal is generated by
a polynomial of degree $k$. Subtracting dimensions as in
\eqref{ks:count-eq}, we have, for $m\ge k$,
\[
 \binom{m+d}{d}-\binom{m-k+d}{d}
 \le \binom{s(m)+d}{d}-\binom{s(m)+d-2}{d}.
\]
The right side counts harmonic polynomials. Comparing the
leading terms gives
\[
           \liminf_{m\to\infty}\frac{s(m)}m
                 \ge (k/2)^{1/(d-1)} .
\]
Thus even an estimate $s(m)\le m+o(m)$ along a subsequence
would force $k\le2$. Can one obtain such an estimate from
polynomial solvability when $d\ge3$? The difficulty already
appears in trying to improve the bound $s(m)\le rm$ supplied
by the coordinate condition \eqref{a:eq:bandwidth-r}.

\section*{Quantitative isoperimetric inequalities}
\topicmark{rigidity-quantitative-isoperimetric-inequalities}
For background on convex geometric estimates and geometric normalization, see \cite{h:Schneider2014}.
Normalize the volume and consider a geometrically controlled class of
smooth convex domains, for example with uniform boundary regularity and
uniform interior and exterior size bounds. Define the Fraenkel asymmetry
\[
 \mathcal A(\Omega)=\inf_{|B|=|\Omega|,\ B\,\mathrm{ball}}
 \frac{|\Omega\triangle B|}{|\Omega|}.
\]
Theorem~\ref{thm:iso-hessian} gives a sufficient potential-theoretic
estimate for quantitative spherical stability. Can one establish, on
such a class,
\[
 \frac1{|\Omega|}\int_\Omega\left|\nabla^2U_\Omega+\frac1d I\right|_F^2
 dx\ge C\mathcal A(\Omega)^2?
\]
This would imply the conjectural bound
$\lambda_1^+(\K_\Gamma^*)-(d-2)/(2d)\ge c\mathcal A(\Omega)^2$.
The geometric estimate is not supplied by the qualitative inverse Newtonian
potential theorem. Similarly, for $p>d-1$ it is natural to ask whether
\[
 \|\K_\Gamma^*\|_{\mathfrak S_p}^p-
 \|\K_{\mathbb S^{d-1}}^*\|_{\mathfrak S_p}^p
 \ge c_p\mathcal A(\Omega)^2
\]
holds on an appropriate class (with the same energy normalization on
both sides). Both estimates are proposed problems, not proved here.

For ellipsoidal stability, set
\[
 \mathcal A_{\mathrm{ell}}(\Omega)=\inf_{|E|=|\Omega|,\ E\,\mathrm{ellipsoid}}
 \frac{|\Omega\triangle E|}{|\Omega|}.
\]
For each fixed $L\ge1$, one may seek $c_L>0$ and $\alpha>0$ such that
$\|(I-P_L)K_\Omega P_L\|\ge c_L\mathcal A_{\mathrm{ell}}(\Omega)^\alpha$
on a specified normalized class. Theorem~\ref{thm:single-level} proves
only the zero-defect equivalence, not this modulus of stability.

Finally, Theorem~\ref{thm:iso-rank} gives a sharp asymptotic comparison
for best finite-rank approximation when $d\ge3$ and $p>d-1$. Does
$E_{N,p}(T_\Gamma)\ge E_{N,p}(T_{\mathrm{sph}})$ hold at every finite
rank $N\ge0$, at least on a restricted geometric class? Weak majorization
alone cannot establish this tail comparison.

\section*{Higher-order spectral properties of the Cosserat operator}
\topicmark{cosserat-spectrum-higher-blocks}
The remainder in Chapter~\ref{ch:sharp} determines the least pressure
eigenvalue on an ellipsoid without requiring the diagonalization of
every polynomial block. Once the corresponding eigenspace has been
removed, does the same identity give information about the next
eigenvalue? More generally, do the eigenvalues of successive blocks
interlace? The classical Lam\'e calculations suggest that one might
obtain explicit algebraic formulas. On a general domain polynomial
pressures of low degree still provide trial spaces even when the
operator does not preserve them. One may ask how
well these spaces approximate the infimum of the spectrum on convex domains,
and when that endpoint is attained.

Costabel's differential-form inequalities \cite{h:Costabel2017} also suggest
computing sharp ellipsoid constants in higher form degrees.  The essential
missing ingredient is an explicit polynomial right inverse with a positive
remainder comparable to the one in Chapter~\ref{ch:sharp}; formal grading
alone does not supply it.

\section*{Relations between Neumann--Poincar\'e and Cosserat spectral problems}
The whole-space gradient compression and the Dirichlet pressure Schur complement act on different field spaces and encode
different potentials.  On a ball their harmonic blocks have related
eigenvalues, while a general ellipsoid already separates the depolarization
factors from the rational Dirichlet factors.  A joint extremal formulation
would therefore have to specify an ambient space and maps between the graded
pieces before a product or an anticommutator is meaningful.

In the plane there is a more concrete comparison.  For ellipses the
Friedrichs Bergman number $\beta$ and the doubled reduced NP spectral radius
$r=2\sup\sigma(K_\Om)$ satisfy
\[
 \operatorname{artanh}\beta=2\operatorname{artanh}r.
\]
For example, applying the hyperbolic tangent to both sides gives
$\beta=2r/(1+r^2)$. Thus the relation compares two dimensionless
numbers which can each be computed from the semiaxes of the ellipse.
Both arise from antilinear operators on Bergman spaces, but the normalization
of the scalar space differs.  Is there a corresponding sharp inequality for
general simply connected domains, with ellipses as equality cases?

\section*{Polynomial approximation rates and structured approximation}
\topicmark{approximation-open-rate-problem}
Write $n=d-1\ge2$ and $B=B_\Om$. The weak Schatten estimate in
Chapter~\ref{ch:approximation} improves the interpolation argument there
without a loss in the exponent. Set
$\delta_L=\|(I-P_L)B\|$ and
$W=\sup_{j\ge1}j^{1/n}s_j(B)$. By the ideal property,
\[
 s_j((I-P_L)B)\le\min\{\delta_L,Wj^{-1/n}\}.
\]
For $\delta_L>0$, the two bounds agree at $J=(W/\delta_L)^n\ge1$.
We use $\delta_L$ for $j\le J$ and $Wj^{-1/n}$ for the remaining
terms. The first part of the sum of $p$th powers is bounded by
$J\delta_L^p$. The second is at most $C_{n,p}W^pJ^{1-p/n}$ by
comparison with an integral, provided $p>n$. Substituting $J$ in
these two bounds gives
\[
 \sum_{j\ge1}\min\{\delta_L,Wj^{-1/n}\}^p
 \le C_{n,p}W^n\delta_L^{p-n}.
\]
The estimate is immediate when $\delta_L=0$. Self-adjointness and
$B-P_LBP_L=(I-P_L)B+P_LB(I-P_L)$ yield
\begin{equation}\label{eq:epilogue-weak-endpoint}
 \|B-P_LBP_L\|_{\mathfrak S_p}
 \le C_{n,p}W^{n/p}\delta_L^{1-n/p}.
\end{equation}
Consequently, a harmonic polynomial Jackson estimate
\[
 \inf_{\substack{\Delta q=0\\\deg q\le L}}
 \|\nabla(v-q)\|_{L^2(\Omega)}
 \le C_\Omega L^{-1}\|v\|_{H^2(\Omega)/\mathbb C},
 \qquad \Delta v=0,
\]
combined with Proposition~\ref{a:prop:smoothing}, would establish the sharp
order $L^{-1+n/p}$ for the polynomial compression. This approximation
hypothesis is the remaining geometric problem; the ideal-theoretic estimate
\eqref{eq:epilogue-weak-endpoint} is unconditional under the smoothness
assumptions. The exponent cannot be improved on the ball, and the Weyl law
also supplies a lower bound of this order when the leading singular-value
coefficient is positive, since $P_LBP_L$ has rank $O(L^n)$.
The Jackson estimate for harmonic, rather than unrestricted algebraic,
polynomials is the appropriate question on smooth strictly convex domains.

The signed Takagi construction is optimal in the class of all finite-rank
operators of the given symmetry.  A Clifford analogue of the stronger
Adamyan--Arov--Krein theory \cite{a:AAK} would require a specified structured
class preserved by the approximation: for example a displacement identity,
a boundary transmission condition, or a relation among compressed
coordinates.  Schatten optimality alone does not furnish that extra
structure.

\section*{Reproducing kernels and critical Schatten ideals}
\topicmark{positive-operator-power-boundary-asymptotics-of-its-kernel}
For $p>n=d-1$, the diagonal trace $\operatorname{tr}\mathcal M_p(x,x)$
is integrable. At the critical exponent the same definition makes sense
at each interior point, although its integral diverges for the smooth
Euclidean domains in $d\ge3$ by the positive Weyl lower bound. There is a
local formula for the critical coefficient when $n$ is even, in particular
in ambient dimension three. The argument also applies if the scalar
boundary principal symbol of $B$ is elliptic, by the calculus of complex
powers.

Let $\mathcal P$ denote harmonic extension and let $\Lambda$ denote the
Dirichlet-to-Neumann operator on the orthogonal complement of constants.
The map $V=\nabla\mathcal P\Lambda^{-1/2}$ is unitary from this boundary
space to $\mathcal G(\Omega)$. Put $T=V^*BV$ and denote its homogeneous
principal symbol of order $-1$ by $b_{-1}(\zeta,\xi)$. It is the same scalar
principal symbol as that of twice the energy-symmetrized NP operator:
the boundary conjugation from the single layer and $\Lambda^{1/2}$ has
scalar elliptic principal symbol. Finite-dimensional projections do not
contribute to the leading local term. If $n$ is even, $|T|^n=T^n$ is
classical of order at most $-n$, with symbol $|b_{-1}|^n$. In the elliptic
case the same statement follows from complex powers, with the kernel removed.

At $x=\zeta-t\nu(\zeta)$, the leading Poisson symbol of $V$ is
$|\xi|^{-1/2}e^{-t|\xi|}(i\xi,|\xi|)$ in orthonormal boundary-normal
coordinates (the sign of the normal component is irrelevant to the trace).
The squared length of the symbol is $2|\xi|e^{-2t|\xi|}$. In the leading
trace of $V|T|^nV^*$, the radial integral is therefore
\[
 2\int_0^\infty e^{-2tr}\,dr=t^{-1}.
\]
In this expression $r^{n-1}$ from polar integration cancels the factor
$r^{1-n}$ from the two Poisson factors and $|T|^n$. The lower homogeneous
terms are $O(1+|\log t|)$ after tangential integration; this follows by
integrating the order-one-lower symbol with the exponential Poisson decay,
as in the boundary kernel calculus of Chapter~\ref{ch:boundary}. Thus,
with $dS_\zeta$ the unit cosphere measure,
\begin{equation}\label{eq:epilogue-critical-density}
 \lim_{t\downarrow0}t\operatorname{tr}\mathcal M_n(\zeta-t\nu,\zeta-t\nu)
 =\frac1{(2\pi)^n}\int_{S^*_\zeta\Gamma}|b_{-1}(\zeta,\theta)|^n\,dS_\zeta(\theta).
\end{equation}
The estimates are uniform in $\zeta$ on a smooth compact boundary. In
particular the collar Jacobian $1+O(t)$ does not affect the logarithmic
coefficient, and the Weyl formula gives
\begin{equation}\label{eq:epilogue-critical-log}
 \lim_{\varepsilon\downarrow0}\frac{1}{\log(1/\varepsilon)}
 \int_{\{x:\operatorname{dist}(x,\Gamma)>\varepsilon\}}
 \operatorname{tr}\mathcal M_n(x,x)\,dx
 =n\operatorname{Tr}_\omega(|B|^n).
\end{equation}
In dimension three the right side is $8\operatorname{Tr}_\omega(|K_\Omega|^2)$,
since $B=2K_\Omega$. Hence Theorem~\ref{thm:iso-dixmier} gives the sharp
lower bound $1/2$, attained on balls. Equations
\eqref{eq:epilogue-critical-density}--\eqref{eq:epilogue-critical-log}
provide a local realization of the critical trace in the harmonic-gradient
Bergman space. Extending the symbol argument to odd $n$ with a nonelliptic
symbol, to nonsmooth boundaries, and to polynomial cutoffs with simultaneous
degree and boundary-distance limits remains open in this formulation.

\section*{Boundary asymptotics, curvature invariants, and polynomial approximation}
\markright{BOUNDARY ASYMPTOTICS AND POLYNOMIAL APPROXIMATION}
\topicmark{boundary-reconstruction-quantitative}
On the ball of radius $R$ we can pass from the polynomial degree $L$
to the Steklov parameter by putting $\tau=L/R$. For a nonspherical
convex domain, what region in the tangential frequency variables
corresponds to the condition that the degree be at most $L$? Even
if one can identify this region and prove the local limit proposed
in Chapter~\ref{ch:steklov}, one must still estimate the mass outside
the shrinking boundary neighborhood. Can these two steps be carried
out together? An estimate for the degree needed at a given interior
distance $\varepsilon$ would also make the reconstruction by level
surfaces in Chapter~\ref{ch:boundary} quantitative.

The leading full-kernel tensor gives the unoriented normal direction for $d\ge3$.
The next tensor coefficient may carry the second fundamental form, whereas a
scalar trace can lose directional information.  Heat-kernel curvature
invariants \cite{a:PolterovichSher} provide useful comparisons, but do not
replace the required field-kernel calculation.

\newpage
\section*{How many moments can be measured?}
\topicmark{moment-problem-accuracy-of-boundary-measurements}
Suppose now that the moment data themselves come from measurements
on the boundary of a larger body, as in
\cite{a:MMPextremal,a:MMPvolume}. A polynomial field of unit
energy on the inclusion may be very large on the outer boundary.
If we bound the size of the applied fields and allow a given
error in the measured flux, up to what degree can we recover
the energy Gram matrix to a prescribed relative accuracy in the
sense of quadratic forms?
This question precedes the choice of a level surface in
Chapter~\ref{ch:boundary}.

There is also a question about the information needed to choose
the sample points. Section~\ref{a:sec:christoffel-sampling} of Chapter~\ref{ch:steklov} gives
simultaneous relative bounds for energy and residual quadrature
with $O(L^{d-1}\log(2L))$ nodes at fixed accuracy and confidence.
The construction uses the diagonal for $\FF_L+B_\Om\FF_L$.
It complements the moment and Christoffel methods of
\cite{a:LasserrePauwels,a:LasserrePauwelsPutinarBook,a:PauwelsPutinarLasserre}.

Can one find a comparable sampling density from approximate
geometric data alone, before assembling the very Gram matrices
one wishes to compute? A bound for the polynomial fields by
themselves would leave the normalized residual fields uncontrolled.
One would also need estimates for errors in evaluating layer
potentials and for the effect of finite precision.

To see the issue in its simplest form, return to the experiment
of applying a constant field. On an ellipsoid the exact response
is constant. On a nearby domain the part we must detect may be
much smaller than either the response or its mean. How accurately
must we know these fields in order to make a reliable assertion
about the shape of the body?

\appendix

% ============================================================================
% Appendix A. Clifford algebra
% ============================================================================
\chapter{Clifford Algebra, Trace Identities, and Pl\"ucker Coordinates}
\label{app:clifford}
\topicmark{clifford-algebra-finite-point-identity}
\topicmark{plucker-coordinates}

In the proof of the trace identity in Chapter~\ref{ch:kyfan} we
summed orthogonal projections at each frequency and then took the
trace on a space of monogenic polynomials. We show here what this
argument gives when we evaluate the polynomials at finitely many
points. There is one additional issue. A polynomial which vanishes
on an open set is identically zero, whereas a nonzero polynomial
may vanish at all the selected points. We shall keep track of the
dimension lost in passing to these evaluations.

\section{Weighted evaluations and the projection identity}

Choose points $c_j\in\mathbb R^d$, weights $w_j>0$, and unit vectors
$\nu_j\in\mathbb S^{d-1}$, for $j=1,\ldots,J$.  The vectors need not be normals
to a prescribed surface.  On
\[
 \mathscr L_{\mathrm{disc}}=(\mathrm{Cl}_{0,d})^J
\]
use the real inner product
\[
 (a,b)_{\mathrm{disc}}=\sum_{j=1}^Jw_j(a_j,b_j)_{\mathrm{Cl}}.
\]
Let $V^{\mathrm{disc}}$ and $W^{\mathrm{disc}}$ be the images, under evaluation
at the $c_j$, of the harmonic polynomial gradients of potential degree at
most $L$ and of the monogenic polynomials of degree at most $L-1$,
respectively.  Then
\[
 V^{\mathrm{disc}}\subset W^{\mathrm{disc}},\qquad
 \dim W^{\mathrm{disc}}\le2^db_{d,L}.
\]
Evaluation may have a kernel; no injectivity is assumed.  Define $P_\nu$ to
be the orthogonal projection which, at site $j$, projects the entire Clifford
coefficient onto the grade-one line $\mathbb R\nu_j$.

As a first example take a single site. Since constant polynomials
are monogenic, every Clifford value occurs at the site. Every
vector occurs as the gradient of a linear polynomial as well.
Hence the two evaluation spaces have dimensions $2^d$ and $d$,
respectively, whatever the prescribed $L\ge1$. The projection
onto the line $\mathbb R\nu_1$ has trace one on either space.
For $L>1$ all the loss in comparison with $b_{d,L}$ in this
example comes from evaluation. With several sites a second
source of loss appears.

\begin{proposition}[Finite-point trace and defect]
\label{prop:finite-clifford-certificate}
Put $r=2^{-d}\dim W^{\mathrm{disc}}$.  Then
\[
 \operatorname{Tr}(P_{W^{\mathrm{disc}}}P_\nu)=r\le b_{d,L}.
\]
For every orthonormal basis $(f_a)$ of
$W^{\mathrm{disc}}\ominus V^{\mathrm{disc}}$,
\begin{equation}\label{eq:finite-clifford-defect}
 b_{d,L}-\operatorname{Tr}(P_{V^{\mathrm{disc}}}P_\nu)
 =b_{d,L}-r+\sum_a\|P_\nu f_a\|_{\mathrm{disc}}^2\ge0.
\end{equation}
Equality holds precisely when the monogenic evaluation is injective and
$P_\nu$ annihilates $W^{\mathrm{disc}}\ominus V^{\mathrm{disc}}$.
\end{proposition}
\begin{proof}
Right Clifford multiplication acts at every site and preserves the weighted
inner product.  It preserves $W^{\mathrm{disc}}$, because evaluation commutes
with right multiplication by a constant and the monogenic equation has that
invariance.  At each site the orthonormal family
$\{\nu_je_I:I\subset\{1,\ldots,d\}\}$ gives the Parseval identity
\[
 \sum_I R_I^*P_\nu R_I=I
 \quad\hbox{on }\mathscr L_{\mathrm{disc}}.
\]
At a fixed point the same weight $w_j$ multiplies the squared norm
of every Clifford component. Thus the orthogonality of the lines and
the identity just proved are unaffected by the weights. Since
$P_{W^{\mathrm{disc}}}$ commutes with every $R_I$, cyclicity gives
\[
 \Tr(P_{W^{\mathrm{disc}}}R_I^*P_\nu R_I)
 =\Tr(P_{W^{\mathrm{disc}}}P_\nu).
\]
Consequently each of the $2^d$ summands makes the same contribution
to the trace. Summing over $I$ yields
\[
 \dim W^{\mathrm{disc}}
 =2^d\operatorname{Tr}(P_{W^{\mathrm{disc}}}P_\nu).
\]
Subtract the trace on $V^{\mathrm{disc}}$.  Since $P_\nu$ is an orthogonal
projection, its diagonal quadratic forms on the orthonormal $f_a$ equal
$\|P_\nu f_a\|^2$.  This proves \eqref{eq:finite-clifford-defect}.
Both terms on its right are nonnegative.  The first vanishes exactly when
$\dim W^{\mathrm{disc}}=2^db_{d,L}$, which is precisely injectivity of the
monogenic evaluation map.  The second vanishes exactly under the stated
annihilation condition.
\end{proof}

The number $r$ is a normalized real dimension; the argument does not require
that $W^{\mathrm{disc}}$ be a free Clifford module.  Rank loss is explicitly
recorded in $b_{d,L}-r$.

\section{A determinant form of the identity}

Let $N=N_{d,L}$ and choose a basis of the harmonic polynomial gradients.
At each site choose an orthonormal coordinate system whose first vector is
$\nu_j$.  Form the real $dJ\times N$ gradient evaluation matrix $B$, multiplying
all rows at site $j$ by $w_j^{1/2}$.  Let $P$ be the diagonal projection onto
the first, or normal, row at each site.  The weighted trace in
\eqref{eq:finite-clifford-defect} is then the ordinary Euclidean trace of
the compression of $P$ to $\operatorname{ran}B$.

We next introduce a parameter $t$ which changes the weight of each
normal component while leaving all the tangential components unchanged.
Differentiation at $t=1$ will recover the trace of the normal
projection.
Assume for the moment that $B$ has full column rank, and define
\[
 D(t)=I+(t-1)P,
 \qquad f(t)=\det(B^tD(t)B).
\]
In particular $f(1)=\det(B^tB)>0$.

\begin{proposition}[Determinant and Pl\"ucker forms]
\label{prop:plucker-certificate}
With the preceding notation,
\begin{equation}\label{eq:plucker-log-derivative}
 \frac{f'(1)}{f(1)}
 =\operatorname{Tr}\big((B^tB)^{-1}B^tPB\big)
 =\operatorname{Tr}(P_{V^{\mathrm{disc}}}P_\nu)
 \le b_{d,L}.
\end{equation}
For a row subset $I$ of cardinality $N$, let $B_I$ be the corresponding
square minor and let $\nu(I)$ be the number of selected normal rows.  Then
\begin{align}
 f(t)&=\sum_{|I|=N}t^{\nu(I)}(\det B_I)^2,
       \label{eq:plucker-polynomial}\\
 b_{d,L}f(1)-f'(1)
 &=\sum_{|I|=N}(b_{d,L}-\nu(I))(\det B_I)^2\ge0.
       \label{eq:plucker-defect}
\end{align}
The last sum is nonnegative as a whole; its individual coefficients need
not be nonnegative.
\end{proposition}
\begin{proof}
Since $D(1)=I$ and $D'(1)=P$, the Gram matrix at $t=1$ is $B^tB$
and its derivative is $B^tPB$. The full rank assumption makes the
first matrix invertible. Jacobi's determinant formula therefore gives
\[
 f'(1)=f(1)\operatorname{Tr}\big((B^tB)^{-1}B^tPB\big).
\]
The matrix $B(B^tB)^{-1}B^t$ is the orthogonal projection onto the evaluated
gradient space.  Cyclicity identifies the trace with the one in
\eqref{eq:finite-clifford-defect}, proving \eqref{eq:plucker-log-derivative}.
For $t>0$, Cauchy--Binet applied to $D(t)^{1/2}B$ gives
\[
 \det(B^tD(t)B)
 =\sum_{|I|=N}\det\big((D(t)^{1/2}B)_I\big)^2.
\]
Each selected normal row contributes $t^{1/2}$ to its determinant, so the
squared contribution is $t^{\nu(I)}(\det B_I)^2$.  This proves
\eqref{eq:plucker-polynomial} for positive $t$, and then for all $t$ as an
identity of polynomials.  Evaluation and differentiation at one give
\eqref{eq:plucker-defect}.  Its sign follows from
\eqref{eq:plucker-log-derivative}, not from the sign of each coefficient.
\end{proof}

The minors are the Pl\"ucker coordinates of the evaluated gradient
plane. For example, replacing the chosen basis by one related to it by
an invertible matrix $S$ replaces $B$ by $BS$. Every maximal minor is
then multiplied by $\det S$, so both $f(1)$ and $f'(1)$ acquire the
same factor $(\det S)^2$. Thus the quotient in
\eqref{eq:plucker-log-derivative} is independent of the basis. The sign in \eqref{eq:plucker-defect}
uses the fact that these rows are evaluations of harmonic polynomial
gradients. Dimensions alone would give no such conclusion.

If $B$ is rank deficient, the projection identity
\eqref{eq:finite-clifford-defect} remains valid, but $f(1)=0$ and the
logarithmic derivative is not used.  One may select an independent set of
columns and apply the determinant identity to that smaller evaluated plane,
still with the same trace bound $b_{d,L}$.

\section[Dimension formulas and quaternionic realization]{Dimension formulas in three dimensions and the quaternionic realization}

For $d=3$ and $L=4$,
\[
 b_{3,4}=10,\qquad N_{3,4}=24,\qquad
 \dim_{\mathbb R}\mathcal M_3=8\cdot10=80.
\]
With twelve sites, if the two evaluation maps have full rank, the full
Clifford complement has dimension $80-24=56$.  Formula
\eqref{eq:finite-clifford-defect} then has fifty-six square terms and no rank
defect.  Full rank is an assumption about the chosen configuration, not a
consequence of the number of sites alone.

In dimension three there is also a quaternionic coefficient realization.
Take $\mathbb H=\operatorname{span}_{\mathbb R}\{1,i,j,k\}$ and
\[
 \mathcal D_{\mathbb H}=i\partial_1+j\partial_2+k\partial_3.
\]
Its square is $-\Delta$, and the real gradients embed as purely imaginary
quaternions.  Polynomial Cauchy--Kovalevskaya extension from two variables
gives monogenic degree-at-most-three dimension $4\binom52=40$.
For a unit imaginary quaternion $u$, the four vectors $u,ui,uj,uk$ are an
orthonormal basis.  Their rank-one projections sum to the identity, so the
same trace proof now divides dimension by four rather than by eight.
The normalized trace is again $40/4=10$.
\topicmark{quaternionic-realization}

At full ranks, the quaternionic complement consequently has dimension
$40-24=16$ and gives sixteen squares for the same evaluated gradient trace.
This does not identify the full eight-dimensional algebra
$\mathrm{Cl}_{0,3}$ with the quaternions.  It uses a smaller coefficient
representation whose separate Parseval identity has just been verified.
Neither realization requires a passage from the discrete configurations to
a geometric domain.

% ============================================================================
% Appendix B. Potential theory and microlocal analysis
% ============================================================================
\chapter{Background in Potential Theory and Microlocal Analysis}\label{app:external}

We collect here the potential-theoretic and spectral results used in
the main text, indicating where their hypotheses enter our arguments.
For example, in the proof of ellipsoidal rigidity we first deduced a
polynomial identity in the interior of the domain. To infer the shape
of the boundary from that identity we used the inverse potential
theorem stated below. The direct Newton--Ferrers construction, the
Clifford trace calculation and the geometric estimate for the Weyl
coefficient are proved in the corresponding chapters.

\section{The inverse Newtonian potential theorem}
\topicmark{inverse-potential-theorem}
\begin{theorem}[Inverse potential theorem, smooth-domain form]
Let $d\ge3$ and let $\Om$ be a bounded connected smooth domain whose exterior
$\R^d\setminus\overline\Om$ is connected.  If
\[
 U_\Om(x)=\int_\Om
 \frac{|x-y|^{2-d}}{(d-2)\omega_{d-1}}\,dy
\]
agrees with a quadratic polynomial throughout $\Om$, then $\Om$ is an
ellipsoid.
\end{theorem}

The classical converse is due to Dive and Nikliborc in the Newtonian
three-dimensional setting \cite{h:Dive,h:Nikliborc}; see
\cite{h:DF,h:Karp} for formulations and higher-dimensional extensions.
Karp's compact-set version assumes that the compact set is the closure of its
interior and that its complement is connected.  Our standing smooth
connected-boundary hypotheses put the application in that setting; continuity
extends the interior polynomial identity to the closure.
No convexity hypothesis is supplied to the theorem.  Convexity is part of the
ellipsoidal conclusion.  The planar rigidity needed here is proved directly
in Chapter~\ref{ch:rigidity}, so it does not require a planar extension of
this auxiliary theorem.

\section{Layer potentials and symmetrization}
\topicmark{plemelj-symmetrization}
For a smooth boundary the single-layer operator is elliptic of order
$-1$. Its reduced energy form is positive and the jump relations and
Plemelj symmetrization hold in the Sobolev trace spaces. In applying
these facts in Chapter~\ref{ch:bergman} we also use solvability of the
interior Neumann problem for data of mean zero and uniqueness up to
a constant. In fact, once the normal derivatives of two harmonic
potentials agree, testing their difference against itself in Green's
identity shows that their gradients agree. This is the precise
uniqueness assertion needed for the passage to fields. For the
layer-potential results we refer to \cite{h:AKMP,h:KPS,h:McLean}.
The normalization of the full planar energy space is recorded explicitly in
Lemma~\ref{k:lem:energy}.  The equilibrium eigenvalue is not folded into
the mean-zero field realization.

\section{Weyl asymptotics for positive and negative eigenvalues}
\topicmark{pseudodifferential-operator-signed-weyl-law}
Let $T$ be a selfadjoint classical pseudodifferential operator of order $-1$
on a closed $m$-dimensional manifold, with real principal symbol
$t_{-1}(x,\xi)$ homogeneous of degree $-1$ in $\xi$. For $s>0$ let
$n_+(s;T)$ denote the number of eigenvalues of $T$ greater than $s$,
with multiplicity. Writing $\Gamma$ for the manifold and $S^*\Gamma$
for its unit cosphere bundle, the signed Weyl law takes the form
\[
 \lim_{s\downarrow0}s^m n_+(s;T)
 =\frac1{m(2\pi)^m}\int_{S^*\Gamma}[t_{-1}(x,\theta)]_+^m
                         \,dx\,d\theta.
\]
Replacing $T$ by $-T$ counts eigenvalues of $T$ below $-s$, so the
negative coefficient is obtained by replacing $t_{-1}$ by $-t_{-1}$.
If one of the integrals is zero, the conclusion for that counting
function is $o(s^{-m})$. In particular, the vanishing of the integral
alone does not imply that there are only finitely many eigenvalues
of that sign.
This is the signed negative-order Weyl theory of Birman--Solomyak, with the
modern formulation cited in \cite{h:BS,h:Ponge}.  The three-dimensional NP
normalization is also checked against \cite{h:MR}.
For the application in Chapter~\ref{ch:weyl} the symbol on the
unit cosphere is $q/4$. Inserting it here gives the analytic
coefficient, including the factor $4^{-m}$. The further assertion
that the integral of the $m$th power of the positive part has a sharp lower bound is a geometric
statement. This is where the argument with the Gauss map in that
chapter enters.

\section{Poisson, Dirichlet-to-Neumann, and local Weyl calculus}
The constant boundary values give zero normal derivative, so they
must be removed before inverting the Dirichlet-to-Neumann map. On
nonzero cotangent vectors its principal symbol is $|\xi|$.
Its reduced inverse has order $-1$, and in inward boundary normal coordinates
the leading Poisson factor is $e^{-t|\xi|}$.  The singular Green kernel
calculus yields the corresponding local boundary expansion.  We use these
facts in the smooth category; see \cite{a:Englis,a:GKLP,a:WangZhang}.
Their mixed derivatives give the field reproducing kernel, whose leading
tensor is computed explicitly in Chapter~\ref{ch:boundary}.

The weighted and differentiated local Weyl law used for the energy-normalized
Steklov sections is stated at the required weights and derivative orders in
Chapter~\ref{ch:steklov}; its source is \cite{a:Rivera}.  Low modes are removed
before applying negative spectral weights.  In the boundary layer the Poisson
factor must be handled uniformly on the rescaled collar, and the resulting
local limit needs global mass control before it gives a surface-measure
limit.  These steps are included in that chapter.
No theorem relating a general-domain harmonic polynomial degree cutoff to a
Steklov spectral cutoff is assumed.  The exact ball identification and the
conditional statements for other domains are explicitly separated.

\section{Further background and operator comparisons}
The harmonic-gradient norm is a Dirichlet norm on scalar potentials, whereas
the scalar harmonic Bergman norm is a volume norm on the potentials
themselves.  Work on scalar harmonic Bergman projections, such as
\cite{a:HarmonicBergman}, is therefore related background rather than an
identification of these two spaces.  The positive semidefinite kernel constructions also
fit the classical reproducing-kernel and Mercer traditions
\cite{a:Aronszajn,a:Mercer}.

Complex symmetric operator theory supplies a general setting for the
antilinear Takagi representative \cite{a:GarciaPutinar1,a:GarciaPutinar2}.
Finite approximation of compact singular expansions is developed in
\cite{a:Crane}; harmonic approximation estimates and operator-adapted
polynomial methods are studied in \cite{a:BagbyBosLevenberg,a:HiptmairEtAl,a:Melenk}.
The Grunsky descriptions of layer operators and spectral decay in
\cite{a:CKL,a:JungLim2020,a:JungLim2021} complement the explicit planar
coordinate calculations of Chapter~\ref{ch:planar}.

Vekua's potential operators for generalized analytic functions
\cite{h:Vekua} have Clifford counterparts in the spatial $\Pi$-operator
literature \cite{h:Abreu2016,h:GK1996,h:GKS1999}.
Clifford singular integrals and boundary spaces are developed in
\cite{a:LiMcIntoshQian,h:McIntoshMitrea,a:Mitrea}.
These constructions help in comparing the various meanings of a
$\Pi$-transform. Several questions arise in making such a
comparison. Which Dirac operator is inverted, and which operator
is applied to the resulting potential? One must also specify
whether the potential is formed in the whole space after extension
by zero, or with a boundary condition in the domain.

An $L^p$ theory for the whole-space Hodge reflection is developed in
\cite{h:IwaniecMartin,h:PSW}.  An intrinsic Hodge--Dirac realization on a domain
requires boundary conditions and the appropriate finite-dimensional harmonic
space; see \cite{h:McIntoshMonniaux}.  Our shape arguments use the $L^2$
free compression and the Dirichlet pressure operator.  The Maxwell and
elasticity connections motivate their comparison, but no intrinsic inverse
of the full domain Hodge--Dirac operator is used in the polynomial rigidity
proof.
\backmatter

% ============================================================================
% Bibliography
% ============================================================================

% ============================================================================
% Subject index
% ============================================================================
\begin{theindex}

  \item algebraic curve
    \subitem normalization, \topicpage{algebraic-curve-normalization}
  \item apolarity, \topicpage{apolarity}
  \item approximation
    \subitem best rank error, \topicpage{approximation-best-rank-error}
    \subitem degree estimates, \topicpage{approximation-degree-estimates}
    \subitem isoperimetric inequality, \topicpage{approximation-isoperimetric-inequality}
    \subitem open rate problem, \topicpage{approximation-open-rate-problem}
    \subitem polynomial finite sections, \topicpage{approximation-polynomial-finite-sections}
    \subitem signed spectral truncation, \topicpage{approximation-signed-spectral-truncation}

  \indexspace

  \item Babu\v{s}ka--Aziz constant, \topicpage{babuska-aziz-constant}
  \item ball
    \subitem exact reproducing kernel, \topicpage{ball-exact-reproducing-kernel}
    \subitem explicit Schatten approximation formulas, \topicpage{ball-explicit-schatten-approximation-formulas}
  \item Bargmann--Fock space, \topicpage{bargmann-fock-space}
  \item Bergman shift
    \subitem finite rows, \topicpage{bergman-shift-finite-rows}
    \subitem uniform bandwidth, \topicpage{bergman-shift-uniform-bandwidth}
  \item Bergman space
    \subitem harmonic gradients, \topicpage{bergman-space-harmonic-gradients}
  \item Bergman--Schiffer kernel viewpoint, \topicpage{bergman-schiffer-kernel-viewpoint}
  \item block Jacobi tuple, \topicpage{block-jacobi-tuple}
    \subitem planar case, \topicpage{block-jacobi-tuple-planar-case}
    \subitem wider bandwidth, \topicpage{block-jacobi-tuple-wider-bandwidth}
  \item Bombieri inequality, \topicpage{bombieri-inequality}
  \item Bombieri norm, \topicpage{bombieri-norm}
  \item boundary distance
    \subitem inverse kernel power, \topicpage{boundary-distance-inverse-kernel-power}
  \item boundary ideal, \topicpage{boundary-ideal}
  \item boundary layer
    \subitem finite-resolution offset, \pageref{a:eq:finite-boundary-offset}
    \subitem relative truncation defect, \pageref{a:eq:ball-relative-tail}
    \subitem Steklov profile, \topicpage{boundary-layer-steklov-profile}
  \item boundary measure
    \subitem polynomial concentration, \topicpage{boundary-measure-polynomial-concentration}
  \item boundary reconstruction, \topicpage{boundary-reconstruction}
    \subitem normal graphs, \topicpage{boundary-reconstruction-normal-graphs}
    \subitem polynomial sublevel sets, \topicpage{boundary-reconstruction-polynomial-sublevel-sets}
    \subitem quantitative, \topicpage{boundary-reconstruction-quantitative}
  \item boundary singularity
    \subitem leading tensor, \topicpage{boundary-singularity-leading-tensor}
  \item branch group at infinity, \topicpage{branch-group-at-infinity}
    \subitem finite groups, \topicpage{branch-group-at-infinity-finite-groups}

  \indexspace

  \item Carleman's example, \topicpage{carleman-s-example}
  \item Cauchy integral
    \subitem Clifford, \topicpage{cauchy-integral-clifford}
  \item Cauchy--Kovalevskaya extension
    \subitem polynomial, \topicpage{cauchy-kovalevskaya-extension-polynomial}
  \item Chamberland--Siegel conjecture, \topicpage{chamberland-siegel-conjecture}
  \item Christoffel function
    \subitem directional version, \pageref{a:eq:directional-Christoffel}
    \subitem weighted sampling, \topicpage{christoffel-function-weighted-sampling}
  \item Christoffel--Darboux kernel
    \subitem exact degree blocks, \topicpage{christoffel-darboux-kernel-exact-degree-blocks}
    \subitem polynomial convergence, \topicpage{christoffel-darboux-kernel-polynomial-convergence}
    \subitem Steklov filtration, \topicpage{christoffel-darboux-kernel-steklov-filtration}
  \item Clifford algebra, \topicpage{clifford-algebra}
    \subitem finite-point identity, \topicpage{clifford-algebra-finite-point-identity}
  \item Clifford analysis, \topicpage{clifford-analysis}
  \item complex conjugation, \topicpage{complex-conjugation}
  \item compression
    \subitem convergence in Schatten ideal, \topicpage{compression-convergence-in-schatten-ideal}
  \item convex domain
    \subitem bounded-evaluation characterization, \topicpage{convex-domain-bounded-evaluation-characterization}
  \item Cosserat spectrum, \topicpage{cosserat-spectrum}
    \subitem higher blocks, \topicpage{cosserat-spectrum-higher-blocks}
  \item cubature
    \subitem positive exact rules, \topicpage{cubature-positive-exact-rules}
  \item curvature
    \subitem positive Weyl functional, \topicpage{curvature-positive-weyl-functional}

  \indexspace

  \item de Rham complex, \topicpage{de-rham-complex}
  \item Dirac operator, \topicpage{dirac-operator}
  \item Dirichlet problem
    \subitem additive degree estimate, \topicpage{dirichlet-problem-additive-degree-estimate}
    \subitem cubic example, \topicpage{dirichlet-problem-cubic-example}
    \subitem polynomial data, \topicpage{dirichlet-problem-polynomial-data}, \topicpage{dirichlet-problem-polynomial-data-2}
  \item Dirichlet-to-Neumann operator, \topicpage{dirichlet-to-neumann-operator}
  \item Dixmier trace
    \subitem hyperbolic isoperimetric inequality, \topicpage{dixmier-trace-hyperbolic-isoperimetric-inequality}
    \subitem isoperimetric inequality, \topicpage{dixmier-trace-isoperimetric-inequality}

  \indexspace

  \item ellipse
    \subitem Bergman polynomials, \topicpage{ellipse-bergman-polynomials}
    \subitem polynomial Dirichlet problem, \topicpage{ellipse-polynomial-dirichlet-problem}
    \subitem Schiffer spectrum, \topicpage{ellipse-schiffer-spectrum}
  \item ellipsoid
    \subitem Friedrichs constants, \topicpage{ellipsoid-friedrichs-constants}
    \subitem Klein model, \topicpage{ellipsoid-klein-model}
    \subitem multipole trace, \topicpage{ellipsoid-multipole-trace}
    \subitem polynomial invariance, \topicpage{ellipsoid-polynomial-invariance}
    \subitem residual characterization, \topicpage{ellipsoid-residual-characterization}
  \item ellipsoidal harmonics
    \subitem Hobson, \topicpage{ellipsoidal-harmonics-hobson}
  \item examples
    \subitem strictly convex domain other than an ellipse, \topicpage{examples-strictly-convex-domain-other-than-an-ellipse}

  \indexspace

  \item Faber polynomials, \topicpage{faber-polynomials}
  \item Fischer decomposition, \topicpage{fischer-decomposition}
    \subitem general, \topicpage{fischer-decomposition-general}
  \item Fischer operator, \topicpage{fischer-operator}
    \subitem surjectivity, \topicpage{fischer-operator-surjectivity}
  \item Fischer scalar product, \topicpage{fischer-scalar-product}
  \item Fock space, \topicpage{fock-space}
  \item Friedrichs--Velte constant, \topicpage{friedrichs-velte-constant}

  \indexspace

  \item gram matrix
    \subitem energy normalization, \topicpage{gram-matrix-energy-normalization}
    \subitem Faber--Grunsky coordinates, \topicpage{gram-matrix-faber-grunsky-coordinates}
  \item Grunsky matrix, \topicpage{grunsky-matrix}

  \indexspace

  \item half-space
    \subitem Dirichlet kernel, \pageref{a:eq:halfspace-potential}
  \item harmonic filtration
    \subitem nonlinear moments, \topicpage{harmonic-filtration-nonlinear-moments}
  \item harmonic form, \topicpage{harmonic-form}
  \item harmonic polynomial
    \subitem dimension, \topicpage{harmonic-polynomial-dimension}
    \subitem multiple of a boundary polynomial, \topicpage{harmonic-polynomial-multiple-of-a-boundary-polynomial}
    \subitem zero sets, \topicpage{harmonic-polynomial-zero-sets}
  \item harmonic projection, \topicpage{harmonic-projection}
  \item harmonic-gradient space
    \subitem polynomial approximation, \topicpage{harmonic-gradient-space-polynomial-approximation}
  \item Havin's lemma, \topicpage{havin-s-lemma}
  \item Helmholtz projection, \topicpage{helmholtz-projection}
  \item hemisphere
    \subitem vanishing NP operator, \topicpage{hemisphere-vanishing-np-operator}
  \item Hilbert--Schmidt class, \topicpage{hilbert-schmidt-class}
  \item Hobson integral formula, \topicpage{hobson-integral-formula}
  \item Hodge theory, \topicpage{hodge-theory}
  \item Hodge--Beurling reflection, \topicpage{hodge-beurling-reflection}
  \item Hodge--Dirac operator, \topicpage{hodge-dirac-operator}
  \item horospherical convexity, \topicpage{horospherical-convexity}
  \item Hurwitz zeta function, \topicpage{hurwitz-zeta-function}
  \item hyperbolic plane
    \subitem Bergman correction, \topicpage{hyperbolic-plane-bergman-correction}
  \item hyperbolic space
    \subitem first-level rigidity, \topicpage{hyperbolic-space-first-level-rigidity}
    \subitem geodesic ball spectrum, \topicpage{hyperbolic-space-geodesic-ball-spectrum}

  \indexspace

  \item index theorem, \topicpage{index-theorem}
  \item intrinsic kernel
    \subitem compact operator on harmonic gradients, \topicpage{intrinsic-kernel-compact-operator-on-harmonic-gradients}
  \item inverse potential theorem, \topicpage{inverse-potential-theorem}

  \indexspace

  \item Khavinson--Shapiro conjecture, \topicpage{khavinson-shapiro-conjecture}
    \subitem higher dimensions, \topicpage{khavinson-shapiro-conjecture-higher-dimensions}
    \subitem planar case, \topicpage{khavinson-shapiro-conjecture-planar-case}
  \item Ky Fan inequalities
    \subitem hyperbolic asymptotic rigidity, \topicpage{ky-fan-inequalities-hyperbolic-asymptotic-rigidity}
  \item Ky Fan maximum principle, \topicpage{ky-fan-maximum-principle}
  \item Ky Fan norm, \topicpage{ky-fan-norm}

  \indexspace

  \item Laurent series
    \subitem branches at infinity, \topicpage{laurent-series-branches-at-infinity}
  \item Legendre functions
    \subitem hyperbolic NP spectrum, \topicpage{legendre-functions-hyperbolic-np-spectrum}
  \item Lidskii's theorem, \topicpage{lidskii-s-theorem}
  \item Lipschitz domain, \topicpage{lipschitz-domain}
  \item local Weyl law
    \subitem weighted and differentiated, \topicpage{local-weyl-law-weighted-and-differentiated}

  \indexspace

  \item moment matrix
    \subitem torsion bound, \topicpage{moment-matrix-torsion-bound}
  \item moment problem
    \subitem accuracy of boundary measurements, \topicpage{moment-problem-accuracy-of-boundary-measurements}
    \subitem energy Gram matrices, \topicpage{moment-problem-energy-gram-matrices}
    \subitem Fourier and Laplace transforms, \topicpage{moment-problem-fourier-and-laplace-transforms}
  \item monogenic polynomial, \topicpage{monogenic-polynomial}
  \item multipole trace, \topicpage{multipole-trace}

  \indexspace

  \item Neumann--Poincar\'e operator, \topicpage{neumann-poincare-operator}
    \subitem Isoperimetric Ky Fan inequalities, \topicpage{neumann-poincare-operator-isoperimetric-ky-fan-inequalities}
    \subitem largest positive eigenvalue, \topicpage{neumann-poincare-operator-largest-positive-eigenvalue}
  \item Newton--Ferrers theorem, \topicpage{newton-ferrers-theorem}
  \item newtonian potential
    \subitem field representation, \topicpage{newtonian-potential-field-representation}
    \subitem Hessian defect, \topicpage{newtonian-potential-hessian-defect}
    \subitem third derivatives, \topicpage{newtonian-potential-third-derivatives}
  \item null quadrature domain, \topicpage{null-quadrature-domain}

  \indexspace

  \item planar theory, \topicpage{planar-theory}
  \item Plemelj symmetrization, \topicpage{plemelj-symmetrization}
  \item Pl\"ucker coordinates, \topicpage{plucker-coordinates}
  \item point evaluation
    \subitem boundedness, \topicpage{point-evaluation-boundedness}
  \item Poisson problem
    \subitem polynomial solutions, \topicpage{poisson-problem-polynomial-solutions}
  \item polarization tensor, \topicpage{polarization-tensor}
  \item polynomial
    \subitem homogeneous, \topicpage{polynomial-homogeneous}
  \item polynomial boundary laws
    \subitem conditional models, \topicpage{polynomial-boundary-laws-conditional-models}
  \item polynomial density, \topicpage{polynomial-density}
    \subitem history, \topicpage{polynomial-density-history}
  \item polynomial filtration, \topicpage{polynomial-filtration}
    \subitem density condition, \pageref{a:eq:PD}
    \subitem Dirichlet shells, \topicpage{polynomial-filtration-dirichlet-shells}
    \subitem rigidity, \topicpage{polynomial-filtration-rigidity}
  \item positive eigenvalues
    \subitem zero padding, \topicpage{positive-eigenvalues-zero-padding}
  \item positive operator power
    \subitem boundary asymptotics of its kernel, \topicpage{positive-operator-power-boundary-asymptotics-of-its-kernel}
    \subitem convergence of kernel approximations, \topicpage{positive-operator-power-convergence-of-kernel-approximations}
    \subitem integral kernel, \topicpage{positive-operator-power-integral-kernel}
  \item pressure Schur operator, \topicpage{pressure-schur-operator}
  \item pseudodifferential operator
    \subitem signed Weyl law, \topicpage{pseudodifferential-operator-signed-weyl-law}

  \indexspace

  \item quadrature
    \subitem energy and residual matrices, \topicpage{quadrature-energy-and-residual-matrices}
  \item quaternionic realization, \topicpage{quaternionic-realization}

  \indexspace

  \item random sampling
    \subitem matrix Chernoff inequality, \topicpage{random-sampling-matrix-chernoff-inequality}
  \item regularized Fredholm determinant, \topicpage{regularized-fredholm-determinant}
  \item reproducing kernel
    \subitem basis expansion, \topicpage{reproducing-kernel-basis-expansion}
    \subitem harmonic-gradient space, \topicpage{reproducing-kernel-harmonic-gradient-space}
    \subitem Poisson factorization, \topicpage{reproducing-kernel-poisson-factorization}
    \subitem spherical harmonics, \topicpage{reproducing-kernel-spherical-harmonics}
  \item residual
    \subitem block error estimate, \topicpage{residual-block-error-estimate}
    \subitem polynomial invariance, \topicpage{residual-polynomial-invariance}
    \subitem spectral moments, \topicpage{residual-spectral-moments}
  \item residual matrix
    \subitem relative quadrature, \topicpage{residual-matrix-relative-quadrature}
  \item Riemann zeta function, \topicpage{riemann-zeta-function}
  \item rigidity
    \subitem basepoint, \topicpage{rigidity-basepoint}
    \subitem local harmonic filtration, \topicpage{rigidity-local-harmonic-filtration}
    \subitem quantitative, \topicpage{rigidity-quantitative}
    \subitem quantitative isoperimetric inequalities, \topicpage{rigidity-quantitative-isoperimetric-inequalities}

  \indexspace

  \item Schatten ideal, \topicpage{schatten-ideal}, \topicpage{schatten-ideal-2}
  \item Schiffer operator
    \subitem antilinear realization, \topicpage{schiffer-operator-antilinear-realization}
  \item Schwarz potential, \topicpage{schwarz-potential}
  \item Selberg zeta function, \topicpage{selberg-zeta-function}
  \item single-layer energy, \topicpage{single-layer-energy}
  \item singular values, \topicpage{singular-values}
  \item space form
    \subitem comparison table, \topicpage{space-form-comparison-table}
    \subitem geodesic ball spectrum, \topicpage{space-form-geodesic-ball-spectrum}
  \item spectral ordering, \topicpage{spectral-ordering}
  \item spectral zeta function, \topicpage{spectral-zeta-function}
    \subitem critical coefficient, \topicpage{spectral-zeta-function-critical-coefficient}
    \subitem hyperbolic disk, \topicpage{spectral-zeta-function-hyperbolic-disk}
    \subitem integer values, \topicpage{spectral-zeta-function-integer-values}
    \subitem isoperimetric inequalities, \topicpage{spectral-zeta-function-isoperimetric-inequalities}
    \subitem Laplace, \topicpage{spectral-zeta-function-laplace}
  \item spherical space
    \subitem geodesic ball spectrum, \topicpage{spherical-space-geodesic-ball-spectrum}
  \item spinor, \topicpage{spinor}
  \item Steklov eigenfunctions
    \subitem energy normalization, \pageref{a:eq:steklov-energy-basis}
  \item Steklov operator
    \subitem spectral sections, \topicpage{steklov-operator-spectral-sections}
  \item sum of squares
    \subitem ellipsoid remainder, \topicpage{sum-of-squares-ellipsoid-remainder}
  \item surface measure
    \subitem recovery from Steklov kernels, \topicpage{surface-measure-recovery-from-steklov-kernels}

  \indexspace

  \item Takagi expansion, \topicpage{takagi-expansion}
  \item Takagi representation, \topicpage{takagi-representation}
  \item tensor
    \subitem harmonic contraction, \topicpage{tensor-harmonic-contraction}
    \subitem symmetric trace-free, \topicpage{tensor-symmetric-trace-free}
  \item tightness
    \subitem boundary layer, \pageref{a:eq:conditional-tightness}
  \item torsion function, \topicpage{torsion-function}
    \subitem quadratic characterization, \topicpage{torsion-function-quadratic-characterization}
  \item trace
    \subitem spectral, \topicpage{trace-spectral}
  \item trace class, \topicpage{trace-class}
    \subitem continuous kernels, \topicpage{trace-class-continuous-kernels}
  \item trace formula
    \subitem diagonal trace integral, \topicpage{trace-formula-diagonal-trace-integral}
  \item turning number, \topicpage{turning-number}

  \indexspace

  \item unoriented normal direction
    \subitem recovery from kernel, \topicpage{unoriented-normal-direction-recovery-from-kernel}

  \indexspace

  \item weak majorization, \topicpage{weak-majorization}
    \subitem convex spectral functions, \topicpage{weak-majorization-convex-spectral-functions}
  \item weak Schatten ideal, \topicpage{weak-schatten-ideal}
  \item Weyl inequality, \topicpage{weyl-inequality}
  \item Weyl law
    \subitem best rank tails, \topicpage{weyl-law-best-rank-tails}
    \subitem signed, \topicpage{weyl-law-signed}
  \item Wodzicki residue, \topicpage{wodzicki-residue}

\end{theindex}
\end{document}